%% file: main.tex
\documentclass{article}

\usepackage{fontspec}
\usepackage{amsmath}
\usepackage{amsthm}
\usepackage{amssymb}
\usepackage{amsfonts}
\usepackage{mathrsfs}
\usepackage{mathtools}
\usepackage{bbold}
\usepackage{tikz}
\usepackage{tikz-cd}
\usepackage{graphicx}
\usepackage{float}
\usepackage{wrapfig}
\usepackage[backend=biber, style=alphabetic]{biblatex}
\usepackage{import}
\usepackage{hyperref}
\usepackage{cleveref}
\usepackage{thmtools}
\usepackage[skins,breakable]{tcolorbox}
\usepackage[left=3cm,right=3cm,top=4.5cm,bottom=4.5cm]{geometry}
\usepackage{tensor}

\input{mathmacros.tex}

\title{Two-dimensional localizations}
\author{Xiaomin Chu}
\date{December 15, 2026}

\begin{document}
\maketitle
\begin{abstract}
We develop a formalism of two-dimensional localizations of
$(\infty,2)$-categories, an analogue of Bousfield localizations with adjoints
replacing inverses. In short, a two-dimensional localization is a left adjoint
that freely adds adjoints to chosen $1$-morphisms, together with inverses to the
(double) Beck--Chevalley transformations of chosen squares. Two-dimensional
localizations are typically not idempotent as monads, but with a compatible
symmetric monoidal structure they become localizations one categorical level
up.

Our guiding application is the theory of six-functor formalisms, which becomes
a two-dimensional sheaf theory. The main difference from the literature is our
choice of the $(\infty,2)$-category that envelops the geometric objects. We use
presheaves of $\infty$-categories instead of correspondences. The flexibility of
(two-dimensional) sheaves allows two innovations, namely a coherent packaging of
the projection formulas as multilinearity, and a canonical definition of the
exceptional pushforward through dualizability.
\end{abstract}
\tableofcontents

\input{intro.tex}
\input{llm.tex}

\input{llm-6ff.tex}

\input{preliminaries.tex}

\input{mates.tex}

\input{hybrid.tex}

\input{6ff.tex}

\input{comparison.tex}

\input{appendix.tex}

\printbibliography
\typeout{get arXiv to do 4 passes: Label(s) may have changed. Rerun}
\end{document}

%% file: mathmacros.tex
\declaretheoremstyle[headfont=\bfseries, notefont=\normalfont,
  bodyfont=\normalfont, headpunct={.}, spaceabove=0pt,
  spacebelow=0pt]{statement}
\newlength{\statementparindent}
\tcbset{marginrule/.style={blanker, breakable,
  before skip=10pt plus 2pt, after skip=10pt plus 2pt,
  grow to left by=6pt, left=6pt,
  borderline west={0.4pt}{0pt}{black},
  before upper={\setlength{\parindent}{\statementparindent}}}}
\makeatletter
\@ifundefined{newcounteralias}{}{%
  \renewcommand\thmt@autorefsetup{%
    \@xa\def\csname\thmt@envname autorefname\@xa\endcsname\@xa{\thmt@thmname}}}
\makeatother
\declaretheorem[style=statement, name=Theorem, numberwithin=section, refname={Theorem,Theorems}]{thm}

\declaretheorem[style=statement, name=Proposition, sibling=thm, refname={Proposition,Propositions}]{prop}
\declaretheorem[style=statement, name=Lemma, sibling=thm, refname={Lemma,Lemmas}]{lem}
\declaretheorem[style=statement, name=Corollary, sibling=thm, refname={Corollary,Corollaries}]{cor}

\declaretheorem[style=statement, name=Example, sibling=thm, refname={Example,Examples}]{exmp}
\declaretheorem[style=statement, name=Definition, sibling=thm, refname={Definition,Definitions}]{defi}
\declaretheorem[style=statement, name=Construction, sibling=thm, refname={Construction,Constructions}]{constru}
\declaretheorem[style=statement, name=Remark, sibling=thm, refname={Remark,Remarks}]{rmk}
\tcolorboxenvironment{thm}{marginrule}
\tcolorboxenvironment{prop}{marginrule}
\tcolorboxenvironment{lem}{marginrule}
\tcolorboxenvironment{cor}{marginrule}
\tcolorboxenvironment{conj}{marginrule}
\tcolorboxenvironment{exmp}{marginrule}
\tcolorboxenvironment{defi}{marginrule}
\tcolorboxenvironment{constru}{marginrule}
\tcolorboxenvironment{rmk}{marginrule}
\newcommand{\prooflabel}[1]{\phantomsection\label{proof:#1}}
\newcommand{\proofref}[1]{\hyperref[proof:#1]{\cref*{#1}}}
\newcommand{\presh}[1]{\prescript{\mathrm{p}}{}{#1}}

\newcommand{\citestacks}[1]%
{\cite[\href{https://stacks.math.columbia.edu/tag/#1}{Tag #1}]{stacks-project}}

\newcommand{\citekerodon}[1]%
{\cite[\href{https://kerodon.net/tag/#1}{Tag #1}]{kerodon}}

\DeclareMathOperator{\colim}{colim}

\DeclareMathOperator{\Hom}{Hom}

\DeclareMathOperator{\Homs}{\underline{Hom}}

\DeclareMathOperator{\mapp}{Map}

\DeclareMathOperator{\func}{Fun}

\newcommand{\modcat}[2]{{\operatorname{Mod}_{#1}\left(#2\right)}}

\newcommand{\opcat}{^{\mathrm{op}}}

\newcommand{\D}{\mathcal{D}}

\newcommand{\finstar}{\operatorname{Fin}_{*}}
\newcommand{\prl}{\operatorname{Pr}^{\operatorname{L}}}

\newcommand{\Cat}{\mathrm{Cat}}
\newcommand{\twoCat}{{\mathrm{Cat}_{2}}}
\newcommand{\ucat}{\mathbb{U}}
\newcommand{\fgt}[1]{{#1}^{\flat}}
\newcommand{\fgtomit}[1]{#1}
\newcommand{\expo}[2]{{#1}^{#2}}
\newcommand{\Spc}{\mathcal{S}}
\newcommand{\Adj}{\mathrm{Adj}}
\newcommand{\adjsp}[1]{\mathrm{Adj}_{#1}}

\newcommand{\tprl}{\operatorname{2Pr}^{\operatorname{L}}}

\DeclareMathOperator{\PSh}{PSh}
\DeclareMathOperator{\Alg}{Alg}
\DeclareMathOperator{\Lan}{Lan}

\newcommand{\monhyb}[3]{[{#1}^{\mathrm{ladj}},{#2}^{\mathrm{radj}},{#3}^{\mathrm{dBC}}]}

\newcommand{\sal}{\mathrm{sal}}
\newcommand{\kilib}{\mathrm{kilib}}
\newcommand{\twoFF}{2FF}
\newcommand{\threeFF}{3FF}
\newcommand{\twoFFcat}{\mathrm{\twoFF}}
\newcommand{\threeFFcat}{\mathrm{\threeFF}}
\newcommand{\sixFFcat}{\mathrm{6FF}}
\newcommand{\FMLZ}{\mathrm{Int}}
\newcommand{\prk}{\operatorname{Pr}^{\operatorname{L}}_{\kappa}}
\newcommand{\prs}{\mathrm{Pr}}
\newcommand{\catrex}{{\Cat^{\mathrm{Rex}(\kappa)}}}
\DeclareMathOperator{\Ind}{Ind}
\newcommand{\GS}{\mathrm{GS}}

\newcommand{\A}{\mathcal{A}}
\newcommand{\B}{\mathcal{B}}
\newcommand{\C}{\mathcal{C}}
\newcommand{\E}{\mathcal{E}}
\newcommand{\Pc}{\mathcal{P}}

\newcommand{\dBC}{double Beck--Chevalley}

\newcommand{\lmate}[1]{{#1}^{\curvearrowleft}}
\newcommand{\rmate}[1]{{#1}^{\curvearrowright}}
\newcommand{\wtc}{\mathsf{C}_{2}}
\newcommand{\bwtc}{\partial\mathsf{C}_{2}}
\definecolor{cubeaxisone}{RGB}{255,0,0}
\definecolor{cubeaxistwo}{RGB}{0,170,0}
\definecolor{cubeaxisthree}{RGB}{0,0,255}

%% file: intro.tex
\section{Introduction}
\label{sec:intro}

A Bousfield localization of an $\infty$-category makes the morphisms of a class
invertible, universally, with an idempotent monad
\cite[Prop.~5.2.7.4, Prop.~5.2.7.12]{htt}. We
introduce \emph{two-dimensional localizations} of $(\infty,2)$-categories, which
make $1$-morphisms left or right adjoints instead of invertible, universally.
Unlike a Bousfield localization, a two-dimensional localization is idempotent
only one categorical level up, for classes compatible with a symmetric monoidal
structure (\cref{thm:intro-monoidal}). Six-functor formalisms are the
application that guided our construction.

\begin{defi}[\cref{def:hybrid}]
\label{def:intro-localization}
Let $\D$ be an $(\infty,2)$-category, let $I$,
$P \subset \func(\Delta^{1},\D)$
be locally full sub-$(\infty,2)$-categories, whose $1$-morphisms are commutative
squares of $\D$, and let $Q$ be a class of commutative squares of $\D$ that are
$1$-morphisms of $P$ and, transposed, of $I$. A functor $F$ out of $\D$
\emph{makes $I$ left adjoints} if $F$ sends the objects of $I$ to left adjoints
and the $1$-morphisms of $I$ to right Beck--Chevalley squares, and dually
\emph{makes $P$ right adjoints}. The \emph{two-dimensional localization} of $\D$
at $(I,P,Q)$ is a left adjoint
$L\colon \D \to \D\langle I,P,Q\rangle$
universally making $I$ left adjoints, $P$ right adjoints and $Q$ \dBC{}.
\end{defi}

The classes $I$, $P$ and $Q$ are the only conditions that comparisons between
the walking adjunction $\Adj$ and $\Delta^{1}$ can impose. Restriction along a
product
$(\Delta^{1})^{N} \to \Adj^{N}$
of the functors $\Delta^{1} \to \Adj$ that select the left or the right adjoint
is a locally full inclusion, with image described by adjoints on the edges and
by Beck--Chevalley and \dBC{} conditions on the $2$-faces only
(\cref{cor:mates-cubes}).

\begin{thm}[\cref{prop:hybrid-mon-adjoin,thm:hybrid-presentable}]
\label{thm:intro-localization}
Let $\D \in \tprl$, and let $I$, $P$ and $Q$ be essentially small classes as in
\cref{def:intro-localization}. Then the two-dimensional localization
$L\colon \D \to \D\langle I,P,Q\rangle$
exists, given by a pushout in $\tprl$, and the right adjoint $\iota$ of $L$ is a
locally full inclusion.
\end{thm}

In other words, $\iota$ exhibits
$\D\langle I,P,Q\rangle$
as a locally full sub-$(\infty,2)$-category of $\D$, usually not full, unlike
for a Bousfield localization, as morphisms of adjunctions satisfy a mate
condition (\cref{lem:unit-cube}). So the monad $\iota L$ is usually not
idempotent (\cref{rmk:hybrid-compare-bousfield}). The objects and $1$-morphisms
in the image of $\iota$ are called local objects and local morphisms, which are
suitable for calculations. Much like for a Bousfield localization, the locality
of an object $z$ of $\D$ is tested against $I$, $P$ and $Q$ via $\Hom_{\D}(-,z)$
(\cref{def:hybrid-local-ip,def:hybrid-local}). For example, for
$u\colon \emptyset \to \mathrm{pt}$,
an $\infty$-category $z$ is $(\{u\},\emptyset)$-local if and only if the
precomposition
$u^{\natural}\colon \Hom_{\Cat}(\mathrm{pt},z) \to \Hom_{\Cat}(\emptyset,z)$
has a left adjoint, i.e.\ $z$ has an initial object (\cref{ex:hybrid-pointed}).

\subsubsection*{Symmetric monoidal structures}

Let $\D$ be a commutative algebra of $\tprl$, with tensor product $\otimes$. We
isolate a notion of compatibility (\cref{def:hybrid-compatible}) between the
classes $I$, $P$, $Q$ and the tensor product.

\begin{thm}[\cref{thm:hybrid-monoidal}]
\label{thm:intro-monoidal}
Let
$\D \in \mathrm{CAlg}(\tprl)$,
let $I$, $P$ and $Q$ be essentially small classes as in
\cref{def:intro-localization}, and let
$L\colon \D \to \D\langle I,P,Q\rangle$
be the two-dimensional localization. Then
$\D\langle I,P,Q\rangle$
inherits a symmetric monoidal structure $\circledast$ for which $L$ refines to a
symmetric monoidal functor
$(\D,\otimes) \to (\D\langle I,P,Q\rangle,\circledast)$
if and only if $(I,P,Q)$ is compatible with $\otimes$. In this case the space of
refinements of $L$ is contractible, and every refinement of $L$ exhibits
$\D\langle I,P,Q\rangle$
as an idempotent algebra over $\D$.
\end{thm}

In other words, $L$ is idempotent one categorical level up, and being a
$\D\langle I,P,Q\rangle$-module
is a property of a $\D$-module in $\tprl$
\cite[Prop.~4.8.2.10]{ha}. For example, for an uncountable regular cardinal
$\kappa$, the presheaf functor $\Cat \to \prk$ corresponds to a two-dimensional
localization under $\catrex \simeq \prk$ and exhibits $\prk$, with the Lurie
tensor product, as an idempotent algebra over $\Cat$ (\cref{ex:hybrid-prk}).

\subsubsection*{Six-functor formalisms as two-dimensional sheaves}

Our slogan is that six-functor formalisms are two-dimensional sheaves. A sheaf
on a site is a presheaf of spaces local for the inclusions of covering
sieves, and sheafification is the Bousfield localization onto these local
objects \cite[Def.~6.2.2.6, Prop.~6.2.2.7]{htt}. In a
six-functor formalism, the exceptional pushforward along an open morphism is a
left adjoint of the pullback, the exceptional pushforward along a proper
morphism is a right adjoint of the pullback, and both satisfy base change.
These conditions are locality conditions for a two-dimensional localization.

In \cref{sec:6ff}, $\C$ is a small $\infty$-category with wide
subcategories
$\sal$ and $\kilib$\footnote{Sumerian for ``to spread out'' and ``entire''.}
closed under base change, in the roles of the open and the proper morphisms
(\cref{def:6ff-setup}). By the Yoneda lemma, the pullback
$f^{*}$
of a presheaf of $\infty$-categories on $\C$ along
$f\colon X \to Y$
is precomposition with the $1$-morphism
$h_{f}\colon h_{X} \to h_{Y}$
between representable presheaves. Making $h_{f}$ a left adjoint asks for a
left adjoint of $f^{*}$, making it a right adjoint asks for a right adjoint,
and the Beck--Chevalley conditions along the $h_{\sigma}$ of pullback squares
$\sigma$ ask for base change. We expect the \dBC{} conditions of six-functor
formalisms to come from the \dBC{} condition of compatibility with the
cartesian product. This leads to the definition of \twoFF{}s as
two-dimensional sheaves.

\begin{defi}[\cref{def:6ff-2ff-classes,def:6ff-2ff}]
Let
\begin{itemize}
\item $J_{\sal}$ be the class of the $h_{f}$, $f \in \sal$, and of the
$h_{\sigma}$ of their pullback squares $\sigma$,
\item $K_{\kilib}$ the class of those for $\kilib$, and
\item $Q$ the class of the $h_{\sigma}$ of the pullback squares $\sigma$ of
morphisms of $\kilib$ along morphisms of $\sal$.
\end{itemize}
Let
$L\colon \func(\C\opcat,\Cat) \to \twoFFcat(\C)$
be the two-dimensional localization at
$(J_{\sal},K_{\kilib},Q)$,
which exists (\cref{cor:6ff-hybrid}). We call $\twoFFcat(\C)$ the
$(\infty,2)$-category of \emph{\twoFF{}s} on $\C$. The right adjoint $\iota$
of $L$ is a locally full inclusion (\cref{thm:intro-localization}). A
\emph{\twoFF{}} on $\C$ is an object of
$\twoFFcat(\C)$.
\end{defi}

We choose the name \twoFF{} because, informally, a \twoFF{} is a $3$-functor
formalism in the sense of Scholze \cite[Def.~2.4]{scholze2025sixfunctors}
without its symmetric monoidal structure. Concretely, a presheaf lies in the
image of $\iota$ if and only if its pullbacks have left adjoints $f_{\sharp}$
for $f \in \sal$
and right adjoints $f_{*}$ for $f \in \kilib$, both satisfying base change, and
for every pullback square of $f \in \kilib$ along $b \in \sal$, with base
changes $f'$ of $f$ and $a$ of $b$, the \dBC{} map
$b_{\sharp}f'_{*} \Rightarrow f_{*}a_{\sharp}$
is invertible. A $1$-morphism
$\alpha\colon F \to G$
between presheaves in the image of $\iota$ lies in the image of $\iota$ if and
only if the mates
$f_{\sharp}\alpha_{X} \Rightarrow \alpha_{Y}f_{\sharp}$
for $f \in \sal$ and
$\alpha_{Y}f_{*} \Rightarrow f_{*}\alpha_{X}$
for $f \in \kilib$ of its naturality squares are invertible
(\cref{rmk:6ff-presheaves}). We call $L$ the two-dimensional
sheafification. If $\C$ has finite products, the classes
$(J_{\sal},K_{\kilib},Q)$
are compatible with the cartesian product (\cref{prop:6ff-compatible}), so
\cref{thm:intro-monoidal} gives the following.

\begin{thm}[\cref{thm:hybrid-monoidal,prop:6ff-compatible,cor:6ff-circledast}]
Suppose that $\C$ has finite products. Then $\twoFFcat(\C)$ inherits a
symmetric monoidal structure $\circledast$ from the pointwise cartesian
product $\times$ of presheaves, i.e.\ the two-dimensional sheafification
refines to a $1$-morphism
$L\colon (\func(\C\opcat,\Cat),\times) \to (\twoFFcat(\C),\circledast)$
of $\mathrm{CAlg}(\tprl)$.
\end{thm}

The rest of the theory becomes two-dimensional sheaf theory. \twoFF{}s are the
two-dimensional sheaves, \threeFF{}s are commutative algebras in them,
six-functor formalisms are commutative algebras with presentable coefficients,
and kernel $(\infty,2)$-categories consist of modules. Indeed, if $\C$ has
finite products, the \threeFF{}s, after the $3$-functor formalisms of Scholze,
are defined as the commutative algebras for $\circledast$ (\cref{def:6ff-3ff}),
as sheaves of rings are the commutative algebras in sheaves, and the six-functor
formalisms as the commutative algebras for the tensor product of presentable
\twoFF{}s (\cref{def:6ff-6ff}). If $\C$ has finite limits and $\sal$ and
$\kilib$ are closed under diagonals, $\iota$ identifies the \threeFF{}s with the
presheaves of symmetric monoidal $\infty$-categories whose underlying presheaves
lie in the image of $\iota$ and whose pushforwards satisfy the projection
formula (\cref{cor:6ff-3ff}). If $\C$ has finite limits, the kernel
$(\infty,2)$-category of a \threeFF{} $F$ is defined as the
$(\infty,2)$-category of $F$-modules (\cref{def:6ff-kernel}). If $\C$ has finite
products, the two-dimensional sheafification behaves like a sheafification one
categorical level up, as $L$ exhibits $\twoFFcat(\C)$ as an idempotent algebra
over $\func(\C\opcat,\Cat)$ (\cref{thm:intro-monoidal}). For example, for a
presheaf $A$ of symmetric monoidal $\infty$-categories, the
$(\infty,2)$-category of modules over the \threeFF{} $LA$ is equivalent to the
base change along $L$ of the $(\infty,2)$-category of $A$-modules
(\cref{prop:hybrid-modules}). So constructing a six-functor formalism is
sometimes not necessary.

Finally, the theory categorifies. If $\C$ has finite limits and $\sal$ and
$\kilib$ are closed under diagonals,
$X \mapsto \twoFFcat(\C_{/X})$
lies in the image of $\iota$, in a larger universe, for all morphisms in place
of $\sal$ and the class $E$ generated by $\sal \cup \kilib$ in place of
$\kilib$. So along a morphism $e$ of $E$, the pullback $e^{*}$ has a left
adjoint $e_{\sharp}$ and a right adjoint $e_{*}$ (\cref{thm:6ff-2ff-of-2ffs}).
Every factorization of $e$ into morphisms of $\sal \cup \kilib$ gives a
(non-canonical) equivalence between $e_{\sharp}$ and $e_{*}$
(\cref{cor:6ff-ambidexterity}). We define the exceptional pushforward
canonically through duality, without any factorization or truncatedness.
For a morphism
$e\colon X \to Y$ of $E$, the representable \twoFF{} $L_{Y}h_{e}$ on the slice
$\C_{/Y}$ is dualizable (\cref{prop:6ff-dualizable}) and even self-dual
(\cref{rmk:6ff-shriek-classical-shape}). Let $y_{\sharp}$ be the left adjoint
of the pullback along the morphism $y$ from $Y$ to the terminal object of $\C$.
The exceptional pushforward $e_{!}$ of a \twoFF{} $F$ is the precomposition
with the image under $y_{\sharp}$ of the dual of the $1$-morphism from
$L_{Y}h_{e}$ to
$L_{Y}h_{\mathrm{id}_{Y}}$,
on homs into $F$ (\cref{def:6ff-shriek}). By the self-duality, $e_{!}$ has
the shape of the classical exceptional pushforward. For a
suitable decomposition (\cref{def:6ff-suitable}) and for $e$ in $\sal$ or in
$\kilib$, $e_{!}$ agrees with the exceptional pushforward of Mann and Scholze
only up to a non-canonical equivalence
(\cref{thm:6ff-shriek-adjoints}). As $e_{!}$ tests on a
dualizable object, our definition explains why exceptional pushforwards have to
do with compact supports.

\subsubsection*{Correspondences as a calculus of fractions}

Under the analogy with Bousfield localizations, the correspondences of
Liu--Zheng and Gaitsgory--Rozenblyum
\cite{liuzheng2012enhanced,gaitsgoryrozenblyum2017} play the role of a calculus
of fractions. Indeed, a presheaf of spaces on $\C$ is local for the Yoneda
images of a class $W$ of morphisms exactly if it inverts $W$, i.e.\ if it is a
presheaf on the localization $\C[W^{-1}]$, whose morphisms a calculus of
fractions describes by spans \cite{gabrielzisman1967fractions}. Likewise,
restriction along the universal $(\sal,\kilib)$-biadjointable functor of
Cnossen--Lenz--Linskens \cite{cnossenlenzlinskens2025universal} identifies the
functors from its target to $\Cat$ with the presheaves in the image of
$\iota$ (\cref{thm:6ff-cll}).
For a suitable decomposition, Cnossen--Lenz--Linskens describe this target by
spans
$X \leftarrow W \to Y$
with
$W \to Y$
in $E$ \cite[Thm.~4.20]{cnossenlenzlinskens2025universal}, and the images
under $\iota$ of the \threeFF{}s extend to $3$-functor formalisms in the sense
of Mann and Scholze (\cref{thm:6ff-scholze}). Our constructions use neither
correspondences nor truncatedness, which enter only in these comparisons
(\cref{sec:comparison}).

\subsubsection*{Geometric objects}

As in the literature on six-functor formalisms, our geometric setups start from
an $\infty$-category of geometric objects, instead of an
$ (\infty, 2) $-category of such.
However this restriction has its problems.
For example, it
forces the lax pullbacks of representable presheaves to be pullbacks, as
representable presheaves take values in spaces. Two-dimensional localizations
work just as well in $\func(\C\opcat,\Cat)$ for an $(\infty,2)$-category $\C$,
but the two-dimensional sheaf theory needs to be redeveloped for an
$(\infty,2)$-category of geometric objects, which we plan for a future project.

We leave descent, and two-dimensional descent, i.e.\ descent along open--closed
decompositions, to a future project.

\subsection{Related work}
\label{subsec:intro-literature}

\subsubsection*{Six-functor formalisms}

In the language of $\infty$-categories, six-functor formalisms and their
encoding by correspondences go back to Liu and Zheng, who construct them for
higher Artin stacks by gluing restricted nerves
\cite{liuzheng2012enhanced,liuzheng2012gluing}, and to Gaitsgory and
Rozenblyum, who work with $(\infty,2)$-categories of correspondences
\cite{gaitsgoryrozenblyum2017}. Mann and Scholze define $3$- and six-functor
formalisms as lax symmetric monoidal functors out of $\infty$-categories of
correspondences \cite{mann2022padic,scholze2025sixfunctors}, and Mann
constructs them from pullbacks and tensor products, given a suitable
decomposition \cite[Prop.~A.5.10]{mann2022padic}. The universal property of
$(\infty,2)$-categories of correspondences for one class of adjoints,
conjectured by Gaitsgory and Rozenblyum, was proved by Macpherson
\cite{macpherson2022bivariant} and Stefanich
\cite{stefanich2020correspondences}, and Cnossen, Lenz and Linskens prove one
for two classes, in the generality of Mann's construction
\cite{cnossenlenzlinskens2025universal}. Dauser and Kuijper prove that the
extension to correspondences is unique if all morphisms of the two classes are
truncated, as conjectured by Scholze \cite{dauserkuijper2024uniqueness}. Our
exceptional pushforward is canonical, as its definition through duality
chooses no factorization (\cref{def:6ff-shriek}). So it needs no such
uniqueness argument, and no truncatedness. Our
comparisons (\cref{thm:6ff-cll,thm:6ff-scholze}) rest on the universal property
of Cnossen, Lenz and Linskens.

\subsubsection*{Integral transforms}

After Lu and Zheng \cite{luzheng2020traces}, Scholze attaches to a $3$-functor
formalism $D$ a $2$-category of kernels, whose morphism categories are the
$D(S \times T)$ and whose composition is the convolution of kernels
\cite[Lecture~V]{scholze2025sixfunctors}. He characterizes cohomological
smoothness, which he had introduced in \cite[Def.~23.8]{scholze2017diamonds},
by an adjunction in it \cite[Thm.~5.5]{scholze2025sixfunctors}. Heyer and Mann
call an object of $D(X)$ suave, resp.\ prim, over $S$ if it is a left, resp.\
right, adjoint $1$-morphism from $X$ to $S$ in the $2$-category of kernels over
$S$, and a morphism
$X \to S$
suave, resp.\ prim, if the unit of $D(X)$ is
\cite[Def.~4.4.1, Def.~4.5.1]{heyermann2024smooth}. The names ``suave'' and
``prim'' were suggested by Scholze and Hansen, respectively
\cite[Rem.~1.3.6]{heyermann2024smooth}. The suave morphisms with invertible
dualizing complex are the cohomologically smooth ones
\cite[Rem.~4.5.2]{heyermann2024smooth}, and Rodr\'{\i}guez Camargo calls the
prim morphisms with invertible codualizing complex cohomologically co-smooth
\cite[Def.~3.1.17]{rodriguezcamargo2024derham}. We do not compare
the kernel $(\infty,2)$-category of a \threeFF{} (\cref{def:6ff-kernel}) with
Scholze's $2$-category of kernels here.

%% file: llm.tex
\section{Disclaimer}

This paper originated from the author's pursuit of structural beauty
in higher category theory.
It does not solve any open problem, or aim at solving such.
The author believes that problem solving is NOT the
ultimate purpose of mathematical creativity,
and would like to thank the development of LLMs for the ongoing paradigm
shift away from problem solving.

This paper was written with Claude, a large language model by Anthropic, used
through Claude Code. At the author's request, Claude drafted text and proofs,
searched the literature and checked proofs.
The author provides the main ideas of the project,
has understood and checked the material,
and takes full responsibility for the
correctness and the understandability of the paper.

%% file: llm-6ff.tex
Nearly all technical arguments were obtained by Claude alone.
The author then performed rounds of improvements, including
abstraction and encapsulation, with the help of Claude.
Automation of the problem-solving tasks
allowed the author to focus on the creative aspect of mathematical work,
the conceptual and structural insight.

%% file: preliminaries.tex
\section{Preliminaries}
\label{sec:prelim}

We fix our conventions on $(\infty,2)$-categories, which are those of
Gepner--Haugseng, and recall adjunctions, monads and presentability. We keep
the main line as model independent as the available foundational results
allow. However, we have to cite some results proved in models, which
\cref{sec:appendix-models} discusses. An adjunction is a functor out of the
free adjunction $\Adj$ of Riehl--Verity, and it is determined by its left
adjoint, as well as by its unit (\cref{thm:adj-lifting}). Presentable
$(\infty,2)$-categories are the $\Cat$-modules in $\prl$, and we end with
symmetric monoidal structures on them, the setting of the
tensor products of \cref{sec:hybrid,sec:6ff}.

\input{preliminaries-01-conventions.tex}
\input{preliminaries-02-adjunctions.tex}
\input{preliminaries-03-monads.tex}
\input{preliminaries-04-presentable.tex}
\input{preliminaries-05-monoidal.tex}

%% file: preliminaries-01-conventions.tex
\subsection{$(\infty,2)$-categories}
\label{subsec:prelim-2cat}

\subsubsection*{Definitions and notation}
$\Cat$ is the $\infty$-category of small $(\infty,1)$-categories and $\Spc
\subset \Cat$ the full subcategory of spaces.
An \emph{$(\infty,2)$-category} is a $\Cat$-enriched $\infty$-category in the
sense of Gepner--Haugseng \cite{gepnerhaugseng2015enriched};
$\twoCat$ is the $\infty$-category of small ones.
For objects $x,y$ of $\A$ we write
$\Hom_{\A}(x,y) \in \Cat$
for the hom-category and
$\mapp_{\A}(x,y) = \Hom_{\A}(x,y)^{\simeq}$
for the mapping space of the underlying $\infty$-category $\ucat\A$.
Via $\Spc \subset \Cat$, every $\infty$-category, e.g.\ $\Delta^{n}$,
is an $(\infty,2)$-category. The \emph{walking $2$-cell} $\wtc$ has objects
$0,1$ and
$\Hom(0,1) = \Delta^{1}$,
$\Hom(1,0) = \emptyset$,
$\Hom(0,0) = \Hom(1,1) = \mathrm{pt}$;
$\bwtc \subset \wtc$ is the sub-$(\infty,2)$-category with
$\Hom(0,1) = \partial\Delta^{1}$.

$\twoCat$ is presentable \cite[Cor.~5.4.5]{gepnerhaugseng2015enriched} and
cartesian closed, with internal hom $\func(\A,\B)$, whose objects are
functors, whose $1$-morphisms
$\Delta^{1} \to \func(\A,\B)$
are \emph{natural transformations} (their naturality squares are filled by
\emph{invertible} $2$-morphisms), and whose $2$-morphisms are modifications.
Indeed, the tensor product of $\Cat$-enriched $\infty$-categories
\cite[Prop.~5.7.9, Cor.~5.7.12]{gepnerhaugseng2015enriched}, for which
$\twoCat$ is presentably symmetric monoidal
\cite[Ex.~7.4.11]{gepnerhaugseng2015enriched}, and the cartesian product both
have the pairs of objects as objects and
$\Hom_{\A}(x,x') \times \Hom_{\B}(y,y')$
as hom-$\infty$-categories, compatibly with the projections, so they agree.
For the product this follows by applying
$\mapp(\mathsf{C}_{A},-)$,
where
$\mathsf{C}_{A}$ is the $(\infty,2)$-category with objects $0,1$ and
$\Hom(0,1) = A \in \Cat$
(for example,
so that
$\wtc = \mathsf{C}_{\Delta^{1}}$).

The involution $(-)\opcat$ of $\twoCat$ reverses $1$-morphisms, and the
involution $(-)^{\mathrm{co}}$ reverses $2$-morphisms. Results proved in other
models of $(\infty,2)$-categories, or resting on constructions made in other
models, will be collected in \cref{sec:appendix-models}, with the comparisons
with $\twoCat$ that the proofs need. We point to the appendix wherever we use
such a result.

\textbf{Notation.} For a $1$-morphism $f\colon x \to y$ of $\A$ and $t \in \A$
we write
\begin{equation*}
f_{\natural} := f \circ -\colon \Hom_{\A}(t,x) \to \Hom_{\A}(t,y) \ ,
\qquad f^{\natural} := - \circ f\colon \Hom_{\A}(y,t) \to \Hom_{\A}(x,t)
\end{equation*}
for postcomposition and precomposition, and $(-)^{L}$,
$(-)^{R}$ for left and right adjoints, e.g.\ $(f^{\natural})^{R}$.
We write composites of $1$-morphisms as $gf$ or $g \circ f$, and the value of a
functor $F$ at $f$ as $Ff$. Whiskerings are values of $(-)_{\natural}$ and
$(-)^{\natural}$, and composites of $2$-morphisms are written with $\cdot$.
So for
$\sigma\colon f \Rightarrow f'$
and
$\tau\colon f' \Rightarrow f''$
in $\Hom_{\A}(x,y)$ and $1$-morphisms
$e\colon w \to x$
and
$h\colon y \to z$
we write
\begin{equation*}
h_{\natural}\sigma\colon hf \Rightarrow hf' \ , \qquad
e^{\natural}\sigma\colon fe \Rightarrow f'e \ , \qquad
\tau \cdot \sigma\colon f \Rightarrow f'' \ .
\end{equation*}
Whiskerings by functors between hom-$\infty$-categories, such as
$h_{\natural}$, are written with juxtaposition, as in
$h_{\natural}\alpha e_{\natural}$
for a natural transformation $\alpha$ of functors
$\Hom_{\A}(t,x) \to \Hom_{\A}(t,y)$.
The notation $(-)^{*}$, $(-)_{\sharp}$, $(-)_{*}$, $(-)_{!}$ will be reserved
for the values
$f^{*} := F(f)$
of presheaves $F$ at morphisms $f$, such as the pullbacks of the presheaves
of \twoFF{}s, \threeFF{}s and six-functor formalisms, and for the
pushforwards built from
their adjoints.

\subsubsection*{Functor $(\infty,2)$-categories}
We regard $\Cat$, and in a larger universe $\widehat{\Cat}$, as an
$(\infty,2)$-category through its internal hom,
$\Hom_{\Cat}(A,B) = \func(A,B)$
\cite[Cor.~7.4.10]{gepnerhaugseng2015enriched}; likewise
$\widehat{\twoCat}$, with
$\Hom_{\widehat{\twoCat}}(\A,\B) = \ucat\func(\A,\B)$,
by change of enrichment along $\ucat$
\cite[Prop.~5.7.17]{gepnerhaugseng2015enriched}. For a natural transformation
$\alpha\colon F \Rightarrow F'$
of functors
$B \to C$
and functors
$G\colon A \to B$
and
$H\colon C \to E$
in $\Cat$ or $\widehat{\twoCat}$, the whiskerings $H_{\natural}\alpha$ and
$G^{\natural}\alpha$ have components $H\alpha_{b}$ and $\alpha_{Gk}$ at
$b \in B$ and $k \in A$. We also write
$H_{\natural} := \func(B,H)\colon \func(B,C) \to \func(B,E)$
and
$G^{\natural} := \func(G,C)\colon \func(B,C) \to \func(A,C)$
for postcomposition and precomposition as functors of
$(\infty,2)$-categories, with underlying functors those of
$\widehat{\twoCat}$, and $(-)^{L}$, $(-)^{R}$ for their adjoints, e.g.\ the
Kan extensions $(G^{\natural})^{L}$ and $(G^{\natural})^{R}$ along $G$;
likewise for the induced maps of mapping spaces.

\begin{lem}[enriched Yoneda lemma]
\label{lem:yoneda}
Let $\A$ be a small $(\infty,2)$-category.
\begin{enumerate}
\item The \emph{Yoneda embedding}
$\A \to \func(\A\opcat,\Cat)$,
$x \mapsto \Hom_{\A}(-,x)$,
$f \mapsto f_{\natural}$,
is fully faithful \cite[6.2.7]{hinich2020yoneda},
\cite[Prop.~5.19]{heine2023enriched}.
\item There is an equivalence
\begin{equation*}
\Hom_{\func(\A\opcat,\Cat)}\bigl(\Hom_{\A}(-,x),F\bigr) \simeq F(x)
\end{equation*}
natural in $x \in \A$ and
$F \in \func(\A\opcat,\Cat)$
\cite[Cor.~5.8.5]{abellanhaugsengmartini2026free}
(\cref{prop:models-yoneda}); for fixed $x$, Hinich and Heine construct such
an equivalence natural in $F$ \cite[6.2.7]{hinich2020yoneda},
\cite[Rem.~5.6]{heine2023enriched}.
\end{enumerate}
For large $\A$, both hold with $\widehat{\Cat}$ in place of $\Cat$. Applied to
$\A\opcat$, (1) says that
$\A\opcat \to \func(\A,\Cat)$,
$x \mapsto \Hom_{\A}(x,-)$,
$f \mapsto f^{\natural}$,
is fully faithful.
\end{lem}

\subsubsection*{Tensors, cotensors and $(\infty,2)$-(co)limits}
Let $x$ be an object of an $(\infty,2)$-category $\A$, and let $J$ be a small
$\infty$-category. A \emph{tensor} of $x$ by $J$ is an object
$J \odot x$
with a functor
$\kappa\colon J \to \Hom_{\A}(x,J \odot x)$
such that
\begin{equation*}
\Hom_{\A}(J \odot x,e) \xrightarrow{\ \kappa^{\natural} \circ (-)_{\natural}\ }
\func(J,\Hom_{\A}(x,e))
\end{equation*}
is an equivalence for every $e \in \A$, so that
$\Hom_{\A}(J \odot x,-) \simeq \func(J,\Hom_{\A}(x,-))$.
For a small $\infty$-category $I$, a colimit of a functor
$F\colon I \to \ucat\A$
is an \emph{$(\infty,2)$-colimit} if
$\Hom_{\A}(\colim F,e) \to \lim_{i \in I}\Hom_{\A}(F(i),e)$
is an equivalence for every $e \in \A$, e.g.\ an $(\infty,2)$-pushout. We
write tensors by $\infty$-categories with $\odot$ throughout, and keep
$\otimes$ for tensor products, such as the Lurie and Gray tensor products, and
for actions of monoidal $\infty$-categories other than $\Cat$.

Dually, a \emph{cotensor} of $x$ by $J$ is an object $x^{J}$ with a functor
$\lambda\colon J \to \Hom_{\A}(x^{J},x)$
such that
\begin{equation*}
\Hom_{\A}(e,x^{J}) \xrightarrow{\ \lambda^{\natural} \circ (-)^{\natural}\ }
\func(J,\Hom_{\A}(e,x))
\end{equation*}
is an equivalence for every $e \in \A$, so that
$\Hom_{\A}(-,x^{J}) \simeq \func(J,\Hom_{\A}(-,x))$.
For a small $\infty$-category $I$, a limit of a functor
$F\colon I \to \ucat\A$
is an \emph{$(\infty,2)$-limit} if
$\Hom_{\A}(e,\lim F) \to \lim_{i \in I}\Hom_{\A}(e,F(i))$
is an equivalence for every $e \in \A$, e.g.\ an $(\infty,2)$-pullback.

\Cref{prop:models-weighted-limits} gives the tensors and cotensors by small
$\infty$-categories and the small $(\infty,2)$-limits and
$(\infty,2)$-colimits of $\Cat$, and computes those of functor
$(\infty,2)$-categories pointwise. In particular, for an $(\infty,2)$-category
$K$, $\func(K,\Cat)$ has the pointwise tensors
$(J \odot G)(k) \simeq J \times G(k)$
and cotensors
$G^{J}(k) \simeq \func(J,G(k))$
by small $\infty$-categories $J$.

For an $\infty$-category $K$, an $(\infty,2)$-category $\E$ and functors
$\varphi,\psi\colon K \to \E$,
the hom-$\infty$-category of $\func(K,\E)$ is the end
\begin{equation}
\label{eq:prelim-end}
\Hom_{\func(K,\E)}(\varphi,\psi) \simeq \int_{k \in
K}\Hom_{\E}(\varphi(k),\psi(k)) \ ,
\end{equation}
the limit over the twisted arrow $\infty$-category of $K$ of
$(k \to k') \mapsto \Hom_{\E}(\varphi(k),\psi(k'))$,
naturally in $\varphi$ and $\psi$ as functors
$\ucat\func(K,\E)\opcat \times \ucat\func(K,\E) \to \Cat$.
Indeed, suppose first that $\E$ has
cotensors by small $\infty$-categories and small $(\infty,2)$-limits. Then
$\func(K,\E)$ has pointwise cotensors by small $\infty$-categories, and for a
small $\infty$-category $A$
\begin{equation*}
\begin{split}
\func\bigl(A,\Hom_{\func(K,\E)}(\varphi,\psi)\bigr)^{\simeq}
&\simeq \mapp_{\func(K,\E)}(\varphi,\psi^{A}) \\
&\simeq \mapp_{\func(K,\ucat\E)}(\varphi,\psi^{A}) \\
&\simeq \lim_{k \to k'}\mapp_{\E}(\varphi(k),\psi(k')^{A}) \\
&\simeq \func\Bigl(A,\int_{k \in K}\Hom_{\E}(\varphi(k),\psi(k))\Bigr)^{\simeq}
\end{split}
\end{equation*}
naturally in $A$, $\varphi$ and $\psi$. Here
$\ucat\func(K,\E) \simeq \func(K,\ucat\E)$,
as $\ucat$ is right adjoint to the inclusion
$\Cat \subset \twoCat$
\cite[Def.~5.1.10, Prop.~5.7.17, Thm.~5.4.6]{gepnerhaugseng2015enriched} and
$J \times K$
is an $\infty$-category for every $\infty$-category $J$; and the mapping
spaces of $\func(K,\ucat\E)$ are the ends of the mapping spaces
\cite[Prop.~5.1]{gepnerhaugsengnikolaus2017lax}. The claim follows by the
Yoneda lemma.

In general, the Yoneda embedding
$\E \to \func(\E\opcat,\widehat{\Cat})$
is fully faithful (\cref{lem:yoneda}(1)). The fully faithful functors, i.e.\
the $(-1)$-faithful functors, are the right class of a factorization system
compatible with products
\cite[Ex.~5.3.2, Thm.~5.3.7]{liumazelgeereutterstroppelwedrich2024soergel},
and
$\mapp(J,\func(K,-)) \simeq \mapp(J \times K,-)$.
So
$\func(K,\E) \to \func(K,\func(\E\opcat,\widehat{\Cat}))$
is fully faithful as well. As
$\func(\E\opcat,\widehat{\Cat})$
has cotensors by small $\infty$-categories and small $(\infty,2)$-limits, the
fully faithful functor
$\func(K,\E) \to \func(K,\func(\E\opcat,\widehat{\Cat}))$
reduces \eqref{eq:prelim-end} to the previous case.

\subsubsection*{Locally fully faithful functors and locally full sub-$(\infty,2)$-categories}
We follow Abell\'an, Gagna and Haugseng, whose proofs use models of
$(\infty,2)$-categories; \cref{rmk:models-locally-full} will give the
references.
A functor $G\colon \A \to \B$ is \emph{locally fully faithful} if every
$\Hom_{\A}(x,x') \to \Hom_{\B}(Gx,Gx')$
is fully faithful, and a \emph{monomorphism} if every
$\mapp_{\twoCat}(K,\A) \to \mapp_{\twoCat}(K,\B)$
is a monomorphism of spaces; it suffices to test $K = \Delta^{0}$, $\Delta^{1}$,
$\wtc$, which detect equivalences.
The fold map
$\mathrm{pt} \sqcup \mathrm{pt} \to \mathrm{pt}$
is locally fully faithful but not a monomorphism,
and $\ucat\B \to \B$ is a monomorphism but in general not locally fully
faithful, so neither condition implies the other.

Over a pair of parallel $1$-morphisms $f,g\colon x \to x'$ of
$\A$, the map on vertical fibres of the square
\begin{equation}
\label{eq:lff-square}
\begin{tikzcd}
\mapp(\wtc,\A) \ar[r] \ar[d] & \mapp(\wtc,\B) \ar[d] \\
\mapp(\bwtc,\A) \ar[r] & \mapp(\bwtc,\B)
\end{tikzcd}
\end{equation}
is
$\mapp_{\Hom_{\A}(x,x')}(f,g) \to \mapp_{\Hom_{\B}(Gx,Gx')}(Gf,Gg)$.
So $G$ is locally fully faithful if and only if \eqref{eq:lff-square} is a
pullback.
If $G$ is a monomorphism, then so is the map from $\mapp(\wtc,\A)$ to the
pullback, and \eqref{eq:lff-square} is a pullback if and only if every
$2$-morphism of $\B$ between $1$-morphisms in the image of $G$ lies in the
image of $G$.

\begin{defi}
\label{def:locally-full}
A \emph{locally full inclusion} is a locally fully faithful monomorphism
$G\colon \A \to \B$; equivalently, a locally fully faithful $G$ with
$\A^{\simeq} \to \B^{\simeq}$
a monomorphism.
We then say that $G$ exhibits $\A$ as a \emph{locally full
sub-$(\infty,2)$-category} of $\B$.
\end{defi}

\begin{rmk}[monomorphisms of $\infty$-categories]
\label{rmk:monomorphisms}
A morphism
$f\colon x \to y$
of an $\infty$-category $\C$ is a \emph{monomorphism} if it is
$(-1)$-truncated, i.e.\ if for every object $z$ of $\C$ the homotopy fibres of
$\mapp_{\C}(z,x) \to \mapp_{\C}(z,y)$
are empty or contractible \cite[Def.~5.5.6.8, Ex.~5.5.6.13]{htt}. So
monomorphisms are tested on mapping spaces. A map of spaces is a
monomorphism if and only if the homotopy fibres of the map are empty or
contractible \cite[Def.~5.5.6.8, Rem.~5.5.6.9]{htt}. By the long exact
sequence of homotopy groups, a map of spaces has empty or contractible
homotopy fibres if and only if the map is an equivalence onto a union of
components of the target. If $\C$ has
finite limits, then $f$ is a monomorphism if and only if its diagonal
$x \to x \times_{y} x$
is an equivalence \cite[Lemma~5.5.6.15]{htt}. The monomorphisms of
$(\infty,2)$-categories defined above are those of $\twoCat$.

A monomorphism
$G\colon \A \to \B$
of $\infty$-categories is a locally full inclusion. The map
$\A^{\simeq} \to \B^{\simeq}$
is a monomorphism of spaces, as
$\A^{\simeq} \simeq \mapp(\Delta^{0},\A)$
naturally in $\A$. The functor $G$ is locally fully faithful, as the
diagonal
$\A \to \A \times_{\B} \A$
is an equivalence, and mapping spaces of a pullback of $\infty$-categories
are pullbacks, so the diagonal of every
$\Hom_{\A}(x,x') \to \Hom_{\B}(Gx,Gx')$
is an equivalence. So this map is a monomorphism of spaces, i.e.\ an
equivalence onto a union of components, which is fully faithful as a functor
of $\infty$-categories. This fails for $(\infty,2)$-categories, as the
monomorphism $\ucat\B \to \B$ shows.
\end{rmk}

Let
$G\colon \A \to \B$
be a locally full inclusion. The monomorphism
$\A^{\simeq} \to \B^{\simeq}$
of spaces is fully faithful \cite[Ex.~5.5.6.13, Lemma~5.5.6.15]{htt}
(\cref{rmk:monomorphisms}). So every equivalence of $\B$ between objects in
the image of $G$ lies in the image of $G$. A $1$-morphism $g$ of $\A$ with
$Gg$ invertible is then equivalent to an equivalence of $\A$, as $G$ is
locally fully faithful. So $G$ is conservative on $1$-morphisms, and $G$ is
conservative on $2$-morphisms, again as $G$ is locally fully faithful. The
components of
$\B^{\simeq}$
and of
$\mapp(\Delta^{1},\B)$
in the image of $G$ form a class $O$ of objects of $\B$, closed under
equivalence, and a class $M$ of $1$-morphisms between objects of $O$, closed
under equivalence in
$\func(\Delta^{1},\B)$.
The class $M$ contains the identities of the objects of $O$, as $G$ preserves
identities. The class $M$ is closed under composition,
as $G$ preserves composition and,
since
$\A^{\simeq} \to \B^{\simeq}$
is a monomorphism, every composable pair in $M$ is the image of a composable
pair of $\A$. By \cref{lem:locally-full-sub}, which we will state next, a
locally full sub-$(\infty,2)$-category is determined by its image, the classes
$O$ and $M$, and every such pair of classes is the image of a locally full
inclusion, unique up to a contractible space of choices.
A class $M$ as in \cref{lem:locally-full-sub} contains every equivalence
$e\colon x \to y$
of $\B$ between objects of $O$, as the commutative square with components
$\mathrm{id}_{x}$ and $e$ is an equivalence from $\mathrm{id}_{x}$ to $e$ in
$\func(\Delta^{1},\B)$.
For the classes that we will define by Beck--Chevalley conditions, the
equivalences will satisfy these conditions by \cref{rmk:mates-equivalences}.

\begin{lem}[locally full sub-$(\infty,2)$-categories, \cref{rmk:models-locally-full}]
\label{lem:locally-full-sub}
Let $\B$ be an $(\infty,2)$-category, $O$ a class of objects of $\B$ closed
under equivalence, and $M$ a class of $1$-morphisms between objects of $O$,
closed under equivalence in $\func(\Delta^{1},\B)$ and under composition and
containing the identities of the objects of $O$. Then there is a locally full
inclusion
$G\colon \A \to \B$
such that
$\A^{\simeq} \to \B^{\simeq}$
is the inclusion of the components of $O$ and every
$\Hom_{\A}(x,y) \to \Hom_{\B}(Gx,Gy)$
is the inclusion of the full subcategory on the $1$-morphisms in $M$. The
space of such $G$, the full subspace of
$(\twoCat_{/\B})^{\simeq}$
on them, is contractible. For such $G$ and every $(\infty,2)$-category $K$,
$G_{\natural}\colon \mapp(K,\A) \to \mapp(K,\B)$
is the inclusion of the components of the functors sending the objects of $K$
into $O$ and its $1$-morphisms into $M$.
\end{lem}

\begin{lem}[limits of locally full inclusions, \cref{rmk:models-locally-full}]
\label{lem:locally-full-pullback}
Locally full inclusions are closed under composition and under limits in
$\func(\Delta^{1},\twoCat)$.
\begin{enumerate}
\item Let
$G\colon \A \to \B$
be a locally full inclusion whose image consists of the classes $O$ and $M$ of
\cref{lem:locally-full-sub}, and let
$F\colon \E \to \B$
be a functor. Then the pullback
$G'\colon \A \times_{\B} \E \to \E$
of $G$ along $F$ is a locally full inclusion. Its image consists of the
objects of $\E$ that $F$ sends into $O$ and the $1$-morphisms of $\E$ that $F$
sends into $M$.
\item A product
$\prod_{s}G_{s}\colon \prod_{s}\A_{s} \to \prod_{s}\B_{s}$
of locally full inclusions is a locally full inclusion. Its image consists of
the objects and $1$-morphisms of
$\prod_{s}\B_{s}$
whose projections lie in the images of the $G_{s}$.
\end{enumerate}
\end{lem}

\begin{lem}[functor $(\infty,2)$-categories and locally full inclusions, \cref{rmk:models-locally-full}]
\label{lem:fun-locally-full}
Let
$G\colon \A \to \B$
be a locally full inclusion whose image consists of the classes $O$ and $M$ of
\cref{lem:locally-full-sub}, and let $K$ be an $(\infty,2)$-category. Then
$G_{\natural}\colon \func(K,\A) \to \func(K,\B)$
is a locally full inclusion. Its image consists of the functors
$K \to \B$
sending the objects of $K$ into $O$ and its $1$-morphisms into $M$, and of the
natural transformations between these whose components lie in $M$.
\end{lem}

\subsubsection*{Invertibility}
Let
$c\colon \wtc \to \Delta^{1}$
collapse the $2$-morphism. For an $(\infty,2)$-category $\B$,
$\mapp(\wtc,\B)$ is the space of objects $x,y \in \B$ with a morphism of
$\Hom_{\B}(x,y)$, and
$c^{\natural}\colon \mapp(\Delta^{1},\B) \to \mapp(\wtc,\B)$
sends $f$ to $\mathrm{id}_{f}$. As
$C^{\simeq} \to \func(\Delta^{1},C)^{\simeq}$
is a monomorphism onto the equivalences for every $\infty$-category $C$,
$c^{\natural}$ is a monomorphism onto the invertible $2$-morphisms;
so $\B$ is an $\infty$-category if and only if $c^{\natural}$ is an equivalence.
A $1$-morphism, resp.\ $2$-morphism, of $\func(\A,\B)$ is invertible if and
only if its components at the objects of $\A$ are.
Indeed, for an essentially surjective
$\coprod_{S}\Delta^{0} \to \A$,
restriction is conservative on $1$-morphisms of $\func(\A,\B)$
\cite[Lemma~3.3.8]{abellanhaugsengmartini2026free}, and on $2$-morphisms
already on the $(\infty,2)$-categories of colax transformations
\cite[Prop.~4.1.7(iii)]{abellanhaugsengmartini2026free}, which contain
$\func(\A,\B)$ locally fully faithfully
\cite[Cor.~2.7.12]{abellangagnahaugseng2024straightening}
(\cref{prop:models-lax-transformations}(1) and (2)).
In particular, $\func(\A,\B)$ is an $\infty$-category if $\B$ is.

\subsubsection*{Interchange}
For $1$-morphisms $a,a'\colon y \to z$ and $b,b'\colon x \to y$ of $\A$ and
$2$-morphisms
$\sigma\colon a \Rightarrow a'$
and
$\tau\colon b \Rightarrow b'$,
the pair $(\sigma,\tau)$ is a functor
$\Delta^{1} \times \Delta^{1} \to \Hom_{\A}(y,z) \times \Hom_{\A}(x,y)$,
whose composite with the composition functor is a commutative square
\begin{equation}
\label{eq:interchange}
\begin{tikzcd}
ab \ar[r, Rightarrow, "a_{\natural}\tau"] \ar[d, Rightarrow,
"b^{\natural}\sigma"'] & ab' \ar[d, Rightarrow, "b'^{\natural}\sigma"] \\
a'b \ar[r, Rightarrow, "a'_{\natural}\tau"'] & a'b'
\end{tikzcd}
\end{equation}
in $\Hom_{\A}(x,z)$. We call it the \emph{interchange square} of
$\sigma$ and $\tau$; ``moving $\sigma$ past $\tau$'' means replacing one
composite in \eqref{eq:interchange} by the other, i.e.\ using
$a'_{\natural}\tau \cdot b^{\natural}\sigma \simeq b'^{\natural}\sigma \cdot
a_{\natural}\tau$.
Identities between $2$-morphisms, such as the triangle identities, are
equivalences in the mapping spaces of the hom-$\infty$-categories, i.e.\
invertible $3$-morphisms, and we write them with $\simeq$.

%% file: preliminaries-02-adjunctions.tex
\subsection{Adjunctions}
\label{subsec:prelim-adjunctions}

Let $\Adj$ be the free homotopy coherent adjunction of Riehl--Verity \cite[\S
3.1]{riehlverity2016adjunctions}, a simplicial category whose hom-simplicial
sets are quasi-categories, regarded as an $(\infty,2)$-category
\cite{haugseng2015rectification} (\cref{sec:appendix-models}).
In low dimensions, it has objects $-$ and $+$,
$1$-morphisms $l\colon - \to +$, $r\colon + \to -$ and $2$-morphisms
$\eta\colon \mathrm{id}_{-} \Rightarrow rl$,
$\varepsilon\colon lr \Rightarrow \mathrm{id}_{+}$
with
$l^{\natural}\varepsilon \cdot l_{\natural}\eta = \mathrm{id}_{l}$
and
$r_{\natural}\varepsilon \cdot r^{\natural}\eta = \mathrm{id}_{r}$,
the triangle identities. By
\cite[Cor.~3.3.5]{riehlverity2016adjunctions} it is isomorphic to the
Schanuel--Street free adjunction \cite{schanuelstreet1986free},
so its hom-simplicial sets are nerves of categories. Let
$\ell,\rho\colon \Delta^{1} \to \Adj$
select $l$ and $r$.

\begin{defi}
\label{def:adjunction}
An \emph{adjunction} in an $(\infty,2)$-category $\A$ is a functor $A\colon \Adj
\to \A$. We write it as $A(l) \dashv A(r)$,
with \emph{unit} $A(\eta)$ and \emph{counit} $A(\varepsilon)$.
A $1$-morphism of $\A$ is a \emph{left adjoint}, resp.\ a \emph{right adjoint},
if it lies in the image of
\begin{equation*}
\ell^{\natural},\ \rho^{\natural}\colon \mapp_{\twoCat}(\Adj,\A) \longrightarrow
\mapp_{\twoCat}(\Delta^{1},\A) \ ,
\end{equation*}
respectively.
\end{defi}

Functors preserve adjunctions. In particular, for $t \in \A$ the functors
$\Hom_{\A}(t,-)\colon \A \to \Cat$
and
$\Hom_{\A}(-,t)\colon \A\opcat \to \Cat$
(\cref{lem:yoneda}) take an adjunction $l \dashv r$ to
adjunctions of $\infty$-categories
\begin{equation}
\label{eq:hom-adjunctions}
l_{\natural} \dashv r_{\natural}\colon \Hom_{\A}(t,x) \rightleftarrows
\Hom_{\A}(t,y) \ , \qquad r^{\natural} \dashv l^{\natural}\colon \Hom_{\A}(x,t)
\rightleftarrows \Hom_{\A}(y,t) \ ,
\end{equation}
where for the second we use the equivalence
$\Adj \simeq \Adj\opcat$,
$l \mapsto r\opcat$, $r \mapsto l\opcat$,
which fixes the objects and preserves the unit and counit
\cite[Rem.~4.3]{haugseng2021laxmonads} (\cref{sec:appendix-models}).

Let
$L \dashv R$
be an adjunction of $(\infty,2)$-categories, with
$L\colon \D \to \C$,
unit $\eta$ and counit $\varepsilon$. For $d \in \D$ and $c \in \C$ the
composite
\begin{equation}
\label{eq:adjunction-homs}
\Hom_{\C}(Ld,c) \xrightarrow{\ R\ } \Hom_{\D}(RLd,Rc)
\xrightarrow{\ \eta_{d}^{\natural}\ } \Hom_{\D}(d,Rc)
\end{equation}
is an equivalence, natural in $d$ and $c$ as functors
$\D\opcat \times \C \to \Cat$,
with inverse
$g \mapsto \varepsilon_{c} \circ Lg$
by naturality of $\eta$ and $\varepsilon$ and by the triangle identities.

\begin{defi}
\label{def:adjunction-witness}
Let
$l\colon x \to y$
and
$r\colon y \to x$
be $1$-morphisms of $\A$. A $2$-morphism
$\eta\colon \mathrm{id}_{x} \Rightarrow rl$
\emph{witnesses $l \dashv r$ as unit} if there is an adjunction $l \dashv r$
with unit $\eta$. Dually, a $2$-morphism
$\varepsilon\colon lr \Rightarrow \mathrm{id}_{y}$
\emph{witnesses $l \dashv r$ as counit} if there is an adjunction $l \dashv r$
with counit $\varepsilon$.
\end{defi}

By \cref{thm:adj-lifting}(2) and its dual in $\A^{\mathrm{co}}$, the space of
adjunctions $l \dashv r$ with a given unit, resp.\ counit, will be empty or
contractible, so witnessing $l \dashv r$ as unit, resp.\ counit, is a
property. By \cref{thm:adj-lifting}(3), $\eta$ will witness $l \dashv r$ as
unit if and only if there are an
$\varepsilon\colon lr \Rightarrow \mathrm{id}_{y}$
and triangle identities
$l^{\natural}\varepsilon \cdot l_{\natural}\eta \simeq \mathrm{id}_{l}$
and
$r_{\natural}\varepsilon \cdot r^{\natural}\eta \simeq \mathrm{id}_{r}$,
and then $\varepsilon$ will witness $l \dashv r$ as counit.

\begin{rmk}[Lurie's definitions]
\label{rmk:adjunctions-lurie}
An adjunction is always one in the sense of \cref{def:adjunction}, i.e.\
homotopy coherent. Lurie defines adjoint functors of $\infty$-categories in two
other ways. Let
$l\colon C \to D$
and
$r\colon D \to C$
be functors of $\infty$-categories.
\begin{itemize}
\item Natural transformations
$\eta\colon \mathrm{id}_{C} \Rightarrow rl$
and
$\varepsilon\colon lr \Rightarrow \mathrm{id}_{D}$
are \emph{compatible up to homotopy} if
$l^{\natural}\varepsilon \cdot l_{\natural}\eta \simeq \mathrm{id}_{l}$
in $\func(C,D)$ and
$r_{\natural}\varepsilon \cdot r^{\natural}\eta \simeq \mathrm{id}_{r}$
in $\func(D,C)$ \cite[Tag~02EK]{kerodon}, and $l$ is a \emph{left adjoint of
$r$ in the sense of \cite{kerodon}} if some $\eta$ and $\varepsilon$ are
compatible up to homotopy \cite[Tag~02EL]{kerodon}.
\item The functors $l$ and $r$ are \emph{adjoint in the sense of \cite{htt}} if
both are associated with a map
$M \to \Delta^{1}$
that is a cartesian and a cocartesian fibration \cite[Def.~5.2.2.1]{htt}, and
$\eta$ is a \emph{unit transformation} if for all $c \in C$ and $d \in D$ the
map
\begin{equation*}
\mapp_{D}(lc,d) \longrightarrow \mapp_{C}(c,rd) \ , \qquad \varphi
\longmapsto r\varphi \circ \eta_{c} \ ,
\end{equation*}
is an equivalence \cite[Def.~5.2.2.7]{htt}.
\end{itemize}
The two definitions agree \cite[Tag~02FN]{kerodon}, and $\eta$ is compatible up
to homotopy with some $\varepsilon$ if and only if it is a unit transformation
\cite[Tag~02FX]{kerodon}. The lifting theorem for adjunctions, which we will
state as \cref{thm:adj-lifting}, compares Lurie's definitions with adjunctions
in $\Cat$:
\begin{enumerate}
\item $\eta$ witnesses $l \dashv r$ as unit if and only if it is compatible up
to homotopy with some $\varepsilon$, i.e.\ if and only if it is a unit
transformation. Indeed, the hom-$\infty$-categories of $\Cat$ are the functor
$\infty$-categories, with composition of functors. So for an adjunction $A$
with $A(l) = l$, $A(r) = r$ and unit $\eta$, the images of the triangle
identities of $\Adj$ show that the counit $A(\varepsilon)$ is compatible up to
homotopy with $\eta$. Conversely, $l$, $r$, $\eta$ and an $\varepsilon$
compatible up to homotopy with $\eta$ extend to an adjunction $l \dashv r$
with unit $\eta$ by \cref{thm:adj-lifting}(2).
\item There is an adjunction $l \dashv r$ if and only if $l$ and $r$ are
adjoint in the sense of \cite{htt}, i.e.\ if and only if $l$ is a left adjoint
of $r$ in the sense of \cite{kerodon}. Indeed, by (1) and
\cite[Prop.~5.2.2.8]{htt}, each means that there is a unit transformation
$\mathrm{id}_{C} \Rightarrow rl$.
\end{enumerate}
So the results of \cite{htt,ha,kerodon} on adjoint functors apply to
adjunctions in $\Cat$.
\end{rmk}

An adjunction can be recovered from its left adjoint, from its unit, or from
its unit and a counit together with a witness of the second triangle identity.
Item (1) below is the statement on objects of the mate lemma of
Abell\'an \cite[Thm.~5.1]{abellan2026bifibrations}, which we will state as
\cref{lem:mates}. For $\A = \Cat$, item (1) is the theorem of Riehl--Verity on
homotopy coherent adjunctions \cite{riehlverity2016adjunctions}.
Items (2) and
(3) follow from (1).

\begin{thm}
\label{thm:adj-lifting}
Let $\A$ be an $(\infty,2)$-category and let
$\adjsp{1}(\A)$,
$\adjsp{2}(\A)$,
$\adjsp{3}(\A)$
be the following spaces of adjunction data in $\A$:
\begin{itemize}
\item $\adjsp{1}(\A)$ is the full subspace of $\mapp(\Delta^{1},\A)$ on the
$1$-morphisms
$l\colon x \to y$, such that there exist
a $1$-morphism
$r\colon y \to x$,
$2$-morphisms
$\eta\colon \mathrm{id}_{x} \Rightarrow rl$
and
$\varepsilon\colon lr \Rightarrow \mathrm{id}_{y}$,
and invertible $ 3 $-morphisms (called triangle identities)
$l^{\natural}\varepsilon \cdot l_{\natural}\eta \simeq \mathrm{id}_{l}$
and
$r_{\natural}\varepsilon \cdot r^{\natural}\eta \simeq \mathrm{id}_{r}$;
\item $\adjsp{2}(\A)$ is the space of triples $(l,r,\eta)$ as above admitting
such an $\varepsilon$ and the invertible triangle identities;
\item $\adjsp{3}(\A)$ is the space of tuples
$(l,r,\eta,\varepsilon,\omega)$
of $l$, $r$, $\eta$, $\varepsilon$ as above,
with a choice of an invertible $ 3 $-morphism
$\omega\colon r_{\natural}\varepsilon \cdot r^{\natural}\eta \simeq
\mathrm{id}_{r}$.
\end{itemize}
Forgetting data gives maps
\begin{equation*}
\mapp_{\twoCat}(\Adj,\A) \longrightarrow \adjsp{3}(\A) \longrightarrow
\adjsp{2}(\A) \longrightarrow \adjsp{1}(\A) \ ,
\end{equation*}
the first of which sends $A$ to
$(A(l),A(r),A(\eta),A(\varepsilon),\omega_{A})$,
where $\omega_{A}$ is the image of the triangle identity
$r_{\natural}\varepsilon \cdot r^{\natural}\eta = \mathrm{id}_{r}$
of $\Adj$.

Then the three composites
\begin{enumerate}
\item
$\mapp_{\twoCat}(\Adj,\A) \to \adjsp{1}(\A)$,
\item
$\mapp_{\twoCat}(\Adj,\A) \to \adjsp{2}(\A)$,
\item
$\mapp_{\twoCat}(\Adj,\A) \to \adjsp{3}(\A)$
\end{enumerate}
are equivalences.
\end{thm}

The lifting theorem is the main tool for constructing adjunctions. It cuts off
the required data for $\Adj$ at dimension~$3$.

\begin{proof}
(1) follows from
\cite[Thm.~5.1]{abellan2026bifibrations}. Abell\'an's left adjoints are the
points of $\adjsp{1}(\A)$
\cite[Def.~4.1.1]{abellangagnahaugseng2024straightening}
(\cref{rmk:models-mates}).

Write
$\Phi_{i}\colon \mapp(\Adj,\A) \to \adjsp{i}(\A)$
for the three composites and
$\pi\colon \adjsp{2}(\A) \to \adjsp{1}(\A)$
for the forgetful map, so that
$\Phi_{1} = \pi\Phi_{2}$.

(2) As
$\Phi_{1} = \pi\Phi_{2}$
is an equivalence by (1), it suffices to show
that $\pi$ is an equivalence, i.e.\ that the fibres of $\pi$ are contractible.
Let
$l\colon x \to y$
be a point of $\adjsp{1}(\A)$. Let
\begin{equation*}
E := \Hom(y,x) \times_{\Hom(x,x)} \Hom(x,x)_{\mathrm{id}_{x}/}
\end{equation*}
be the pullback along
$l^{\natural}\colon \Hom(y,x) \to \Hom(x,x)$,
the $\infty$-category of pairs $(s,\tau)$ of a $1$-morphism
$s\colon y \to x$
and a $2$-morphism
$\tau\colon \mathrm{id}_{x} \Rightarrow s \circ l$.
The core $E^{\simeq}$ is the space of pairs that complete $l$ to a triple, and
$\adjsp{2}(\A)$ is a union of path components of the space of triples. So the
fibre of $\pi$ over $l$ is a union of path components of $E^{\simeq}$, and this
fibre is not empty. For objects $(r,\eta)$ and $(s,\tau)$ of $E$, the mapping
space from $(r,\eta)$ to $(s,\tau)$ is the fibre over $\tau$ of the map
\begin{equation*}
\mapp(r,s) \longrightarrow \mapp(\mathrm{id}_{x},s \circ l) \ , \qquad \sigma
\longmapsto l^{\natural}\sigma \cdot \eta \ ,
\end{equation*}
by \cite[Lemma~5.5.5.12]{htt}.

Let $(r,\eta)$ be a point of the fibre of $\pi$ over $l$, and choose a
$2$-morphism
$\varepsilon\colon l \circ r \Rightarrow \mathrm{id}_{y}$
and triangle identities. As in \eqref{eq:hom-adjunctions}, the functor
$\Hom_{\A}(-,x)$
takes $\eta$, $\varepsilon$ and the triangle identities to natural
transformations
$\mathrm{id} \Rightarrow l^{\natural} \circ r^{\natural}$
and
$r^{\natural} \circ l^{\natural} \Rightarrow \mathrm{id}$,
with components
$t_{\natural}\eta\colon t \Rightarrow t \circ r \circ l$
at
$t\colon x \to x$
and
$s_{\natural}\varepsilon\colon s \circ l \circ r \Rightarrow s$
at
$s\colon y \to x$,
which are compatible up to homotopy (\cref{rmk:adjunctions-lurie}). So the
natural transformation with components $t_{\natural}\eta$ is a unit
transformation \cite[Tag~02FX]{kerodon}. At
$t = \mathrm{id}_{x}$,
the definition of a unit transformation says that the map above is an
equivalence for every $s$, i.e.\ that $(r,\eta)$ is an initial object of $E$.

By the dual of \cite[Prop.~1.2.12.9]{htt}, the initial objects of $E$ span a
contractible full subcategory, a union of path components of $E^{\simeq}$. This
union contains the fibre of $\pi$ over $l$, a non-empty union of path components
of $E^{\simeq}$. So the fibre equals the space of initial objects and is
contractible. Hence $\Phi_{2}$ is an equivalence, and a $2$-morphism
$\eta\colon \mathrm{id}_{x} \Rightarrow r \circ l$
witnesses $l \dashv r$ as unit if and only if the map above is an equivalence
for every $s$.

(3) By (2), every point of $\adjsp{2}(\A)$ lies in the path component of some
$\Phi_{2}(A) = (l,r_{0},\eta_{0})$,
for an adjunction $A$ with
$A(l) = l\colon x \to y$,
$r_{0} = A(r)$,
$\eta_{0} = A(\eta)$
and
$\varepsilon_{0} = A(\varepsilon)$.
So it suffices to show that the fibres of the forgetful map
$\adjsp{3}(\A) \to \adjsp{2}(\A)$
over the points $\Phi_{2}(A)$ are contractible.

The fibre over $(l,r_{0},\eta_{0})$ is the space of pairs
$(\varepsilon',\omega)$
of an
$\varepsilon'\colon lr_{0} \Rightarrow \mathrm{id}_{y}$
with
$l^{\natural}\varepsilon' \cdot l_{\natural}\eta_{0} \simeq \mathrm{id}_{l}$
and an
$\omega\colon (r_{0})_{\natural}\varepsilon' \cdot r_{0}^{\natural}\eta_{0}
\simeq \mathrm{id}_{r_{0}}$.
That is, the fibre over $(l,r_{0},\eta_{0})$ is the fibre over
$\mathrm{id}_{r_{0}}$ of the map
\begin{equation*}
\mapp(lr_{0},\mathrm{id}_{y}) \longrightarrow \mapp(r_{0},r_{0}) \ , \qquad
\varepsilon' \longmapsto (r_{0})_{\natural}\varepsilon' \cdot
r_{0}^{\natural}\eta_{0} \ ,
\end{equation*}
restricted to the union of the path components of the $\varepsilon'$ with
$l^{\natural}\varepsilon' \cdot l_{\natural}\eta_{0} \simeq \mathrm{id}_{l}$.
As
$r_{0}^{\natural}\eta_{0}$
is the unit at $r_{0}$ of the adjunction
$l_{\natural} \dashv (r_{0})_{\natural}$
of \eqref{eq:hom-adjunctions}, the unrestricted map is an equivalence
(\cref{rmk:adjunctions-lurie}(1)), so the fibre of the unrestricted map over
$\mathrm{id}_{r_{0}}$
is contractible. This fibre is connected and contains
$(\varepsilon_{0},\omega_{A})$,
and $A$ takes the first triangle identity of $\Adj$ to an equivalence
$l^{\natural}\varepsilon_{0} \cdot l_{\natural}\eta_{0} \simeq \mathrm{id}_{l}$,
so the restriction does not change this fibre. So the fibre over
$(l,r_{0},\eta_{0})$
is contractible.
\end{proof}

\begin{lem}[composite adjunctions]
\label{lem:adj-composite}
Let $l \dashv r$, with
$l\colon x \to y$,
be an adjunction with unit $\eta$ and counit $\varepsilon$, and let
$l' \dashv r'$, with
$l'\colon y \to z$,
be an adjunction with unit $\eta'$ and counit $\varepsilon'$. Then there is an
adjunction
$l'l \dashv rr'$
with unit
$r_{\natural}l^{\natural}\eta' \cdot \eta$
and counit
$\varepsilon' \cdot l'_{\natural}r'^{\natural}\varepsilon$.
\end{lem}

\begin{proof}
By \cref{thm:adj-lifting}(3), it suffices to give the triangle identities.
For the first, the composite from top left to bottom right in
\begin{equation*}
\begin{tikzcd}[column sep=large]
l'l \ar[r, Rightarrow, "(l'l)_{\natural}\eta"] \ar[dr, equal] & l'lrl \ar[r,
Rightarrow,
"(l'lr)_{\natural}l^{\natural}\eta'"] \ar[d, Rightarrow,
"l'_{\natural}l^{\natural}\varepsilon"] & l'lrr'l'l \ar[d,
Rightarrow, "l'_{\natural}(r'l'l)^{\natural}\varepsilon"] \\
& l'l \ar[r, Rightarrow, "l'_{\natural}l^{\natural}\eta'"] \ar[dr,
equal] & l'r'l'l \ar[d,
Rightarrow, "(l'l)^{\natural}\varepsilon'"] \\
& & l'l
\end{tikzcd}
\end{equation*}
whose square is an interchange square \eqref{eq:interchange} and whose triangles
are triangle identities of $l \dashv r$ and $l' \dashv r'$, is equivalent to
$\mathrm{id}_{l'l}$. The second follows by $(-)^{\mathrm{co}}$.
\end{proof}

\begin{lem}[flipping an adjunction]
\label{lem:adj-flip}
Let $L \dashv R$, with
$L\colon \A \to \B$,
be an adjunction of $(\infty,2)$-categories with unit $u$ and counit $c$, and
let
$u^{L} \dashv u$
and
$c^{L} \dashv c$
be adjunctions in $\func(\A,\A)$ and $\func(\B,\B)$. Then there is an
adjunction $R \dashv L$ with unit
$c^{L}\colon \mathrm{id}_{\B} \Rightarrow LR$
and counit
$u^{L}\colon RL \Rightarrow \mathrm{id}_{\A}$.
Dually, for adjunctions
$u \dashv u^{R}$
and
$c \dashv c^{R}$,
there is an adjunction $R \dashv L$ with unit $c^{R}$ and counit $u^{R}$.
\end{lem}

\begin{proof}
As $\twoCat$ is cartesian closed, whiskering with a functor refines to a
functor of $(\infty,2)$-categories, so it preserves
adjunctions. Hence there are adjunctions
$L_{\natural}u^{L} \dashv L_{\natural}u$
and
$L^{\natural}c^{L} \dashv L^{\natural}c$
in $\func(\A,\B)$, and
$R^{\natural}u^{L} \dashv R^{\natural}u$
and
$R_{\natural}c^{L} \dashv R_{\natural}c$
in $\func(\B,\A)$. By \cref{lem:adj-composite}, they compose to adjunctions
\begin{equation*}
L_{\natural}u^{L} \cdot L^{\natural}c^{L} \dashv L^{\natural}c \cdot
L_{\natural}u \ , \qquad R^{\natural}u^{L} \cdot R_{\natural}c^{L} \dashv
R_{\natural}c \cdot R^{\natural}u \ .
\end{equation*}
The triangle identities
$L^{\natural}c \cdot L_{\natural}u \simeq \mathrm{id}_{L}$
and
$R_{\natural}c \cdot R^{\natural}u \simeq \mathrm{id}_{R}$
identify their right adjoints with identities. As an adjunction is determined
by its right adjoint (\cref{thm:adj-lifting}(1) in $(-)^{\mathrm{co}}$),
comparing with
$\mathrm{id} \dashv \mathrm{id}$
gives
$L_{\natural}u^{L} \cdot L^{\natural}c^{L} \simeq \mathrm{id}_{L}$
and
$R^{\natural}u^{L} \cdot R_{\natural}c^{L} \simeq \mathrm{id}_{R}$.
These are the triangle identities for the unit $c^{L}$ and the counit $u^{L}$,
so there is an adjunction $R \dashv L$ with unit $c^{L}$ and counit $u^{L}$ by
\cref{thm:adj-lifting}(3). The dual follows by applying $(-)^{\mathrm{co}}$ to
$\A$ and $\B$, which exchanges left and right adjoints in
$\func(\A,\A)$
and
$\func(\B,\B)$.
\end{proof}

\begin{defi}
\label{def:reflection}
An adjunction $l \dashv r$ in $\A$ is a \emph{reflection} if its counit
$\varepsilon$ is invertible, and a \emph{coreflection} if its unit $\eta$ is
invertible.
The left adjoint in a reflection is called a \emph{localization},
and the right adjoint in a coreflection a \emph{colocalization}.
A $1$-morphism is \emph{reflective} if it is the right adjoint of a reflection,
and \emph{coreflective} if it is the left adjoint of a coreflection.
\end{defi}

By \cref{thm:adj-lifting}(1) for $\A^{\mathrm{co}}$,
being reflective is a property of a $1$-morphism $r$,
independent of the choice of a left adjoint. By \cref{thm:adj-lifting}(1) for
$\A$, being coreflective is a property of a $1$-morphism $l$, independent of
the choice of a right adjoint.
As $r_{\natural}$ and $l_{\natural}$ on $\Hom_{\A}(t,-)$ form an adjunction with
counit
$\varepsilon_{\natural}$
and unit $\eta_{\natural}$ \eqref{eq:hom-adjunctions},
a right adjoint $r$ is reflective if and only if every $r_{\natural}$ is fully
faithful, and a left adjoint $l$ is coreflective if and only if every
$l_{\natural}$ is fully faithful.

%% file: preliminaries-03-monads.tex
\subsection{Monads and modules}
\label{subsec:prelim-monads}

Monads on $ (\infty, 2) $-categories are defined using
Lurie's formalism of homotopy coherent algebra, with the help of
the functor
$ \ucat \colon \twoCat \to \Cat $
discarding non-invertible $ 2 $-cells.

\begin{defi}
\label{def:monad}
Let $\D$ be an $(\infty,2)$-category.
\begin{enumerate}
\item A \emph{monad} on $\D$ is an associative algebra $T$ in the monoidal
$\infty$-category
$\ucat\func(\D,\D)$
\cite[Def.~4.1.1.6]{ha}, \cite[Def.~3.10]{heine2026monads}, with unit
$\eta\colon \mathrm{id}_{\D} \Rightarrow T$
and multiplication
$\mu\colon TT \Rightarrow T$.
\item For a monad $T$ on $\D$ and an $(\infty,2)$-category $K$, postcomposition
makes
$\ucat\func(K,\D)$
left tensored over
$\ucat\func(\D,\D)$,
naturally in $K$ \cite[Def.~2.61, Constr.~3.21]{heine2026monads}, so $T$
acts on it by
$T_{\natural} = T \circ -$.
The $(\infty,2)$-category of \emph{modules} is an $(\infty,2)$-category
$\modcat{T}{\D}$
with a functor
$U\colon \modcat{T}{\D} \to \D$
and a left $T_{\natural}$-module structure on $U$ in
$\ucat\func(\modcat{T}{\D},\D)$,
such that for every $(\infty,2)$-category $K$ the induced functor
\begin{equation}
\label{eq:modules-yoneda}
\ucat\func\bigl(K,\modcat{T}{\D}\bigr) \longrightarrow
\mathrm{LMod}_{T_{\natural}}\bigl(\ucat\func(K,\D)\bigr) \ , \qquad G
\mapsto UG \ ,
\end{equation}
is an equivalence, where the right-hand side is the $\infty$-category of left
$T_{\natural}$-modules \cite[Def.~4.2.1.13]{ha}.
\item The $1$-morphisms of $\modcat{T}{\D}$ are \emph{$T$-linear morphisms}
and its $2$-morphisms \emph{$T$-linear $2$-morphisms}.
\end{enumerate}
\end{defi}

By the Yoneda lemma, \eqref{eq:modules-yoneda} determines $U$ and its module
structure up to equivalence, already through the spaces
$\mapp(K,\modcat{T}{\D}) = \ucat\func(K,\modcat{T}{\D})^{\simeq}$.
As \eqref{eq:modules-yoneda} says that $U$ is an Eilenberg--Moore object of
$T$
\cite[Def.~3.22, Rem.~3.23]{heine2026monads} in the $(\infty,2)$-category of
$(\infty,2)$-categories, with hom-category
$\ucat\func(K,\D)$
from $K$ to $\D$ (in a larger universe if $\D$ is large), such $U$ exists by
\cite[Cor.~3.60]{heine2026monads}.

For $K = \Delta^{0}$, \eqref{eq:modules-yoneda} is
$\ucat\modcat{T}{\D} \simeq \mathrm{LMod}_{T}(\ucat\D)$.
So a module consists of an object $x$, an action $a\colon Tx \to x$ and higher
coherence data; abusing notation, we write it as $(x,a)$.
A $T$-linear morphism $(x,a) \to (y,b)$ consists of a $1$-morphism $f\colon x
\to y$,
an equivalence
$\varphi_{f}\colon b \circ Tf \simeq f \circ a$
and higher coherence data. By \eqref{eq:modules-yoneda} for $K = \wtc$, a
$T$-linear $2$-morphism from $(f,\varphi_{f})$ to $(g,\varphi_{g})$ consists of
a
$2$-morphism
$\sigma\colon f \Rightarrow g$
of $\D$, an equivalence from
$\varphi_{g} \cdot b_{\natural}T\sigma$
to
$a^{\natural}\sigma \cdot \varphi_{f}$
and higher coherence data.
If $\D$ is an $\infty$-category, then restriction along
$c\colon \wtc \to \Delta^{1}$
is an equivalence
$\func(\Delta^{1},\D) \simeq \func(\wtc,\D)$,
hence by \eqref{eq:modules-yoneda} also on
$\mapp(-,\modcat{T}{\D})$,
so
$\modcat{T}{\D} \simeq \mathrm{LMod}_{T}(\D)$
is an $\infty$-category as well.

\begin{rmk}[free modules]
\label{rmk:free-modules}
Let $T$ be a monad on $\D$. By the unit law
$\mu \cdot T_{\natural}\eta \simeq \mathrm{id}_{T}$,
$\eta\colon \mathrm{id}_{\D} \Rightarrow T$
exhibits $T$, with action $\mu$, as the free left $T_{\natural}$-module
generated by $\mathrm{id}_{\D}$ in
$\ucat\func(\D,\D)$
\cite[Def.~4.2.4.1]{ha}. By \eqref{eq:modules-yoneda} for
$K = \D$,
this module is $UF$ for a functor
$F\colon \D \to \modcat{T}{\D}$,
unique up to equivalence; in particular
$UF \simeq T$.
As \eqref{eq:modules-yoneda} is natural in $K$, restricting along an object
$z\colon \Delta^{0} \to \D$
shows that $\eta_{z}$ exhibits
$Fz = (Tz,\mu_{z})$
as the free $T$-module generated by $z$. So for every $T$-module $N$,
\begin{equation*}
\mapp_{\modcat{T}{\D}}(Fz,N) \longrightarrow \mapp_{\D}(z,UN) \ , \qquad
\varphi \longmapsto U\varphi \circ \eta_{z} \ ,
\end{equation*}
is an equivalence \cite[Cor.~4.2.4.6]{ha}. That is,
$\ucat\eta\colon \mathrm{id} \Rightarrow \ucat T \simeq
\ucat U\,\ucat F$
is a unit transformation, so it witnesses
$\ucat F \dashv \ucat U$
as unit (\cref{rmk:adjunctions-lurie}(1)).
\end{rmk}

\begin{rmk}[the $2$-categorical theory]
\label{rmk:monads-2cat}
This remark is informal and is not used in the paper. For a $2$-category $\D$,
regarded as an $(\infty,2)$-category, our notions have classical
counterparts. Only the underlying $\infty$-category of
$\func(\D,\D)$
enters the definition of monads, so the unit and associativity laws hold up to
invertible modifications. Truncating the coherence data of a monad on $\D$
should give a pseudomonad \cite{marmolejo1997doctrines}, and truncating the
coherence data of modules, $T$-linear morphisms and $T$-linear $2$-morphisms
should give pseudo-algebras, pseudo-morphisms and algebra $2$-cells.
\end{rmk}

We will use the following facts on underlying $\infty$-categories. The
$\infty$-category
$\ucat\modcat{T}{\D} \simeq \mathrm{LMod}_{T}(\ucat\D)$
only depends on the image of $T$ in
$\func(\ucat\D,\ucat\D)$,
a monad on $\ucat\D$ in the sense of
\cite[Def.~4.7.0.1]{ha}. On underlying $\infty$-categories, $U$ is conservative
\cite[Cor.~4.2.3.2]{ha}, it has the left adjoint $\ucat F$ of
\cref{rmk:free-modules}, and every $U$-split simplicial object of
$\ucat\modcat{T}{\D}$
has a colimit, which $U$ preserves
\cite[Ex.~4.7.2.5, Thm.~4.7.3.5]{ha}.

Let
$R\colon \C \to \D$
be a functor of $(\infty,2)$-categories with a left adjoint $L$, unit $\eta$
and counit $\varepsilon$. Postcomposition makes
$\ucat\func(\C,\D)$
left tensored over
$\ucat\func(\D,\D)$,
and
$R_{\natural}\varepsilon\colon RLR \Rightarrow R$
exhibits $RL$ as an endomorphism object of $R$ \cite[Def.~4.7.1.1]{ha},
\cite[Prop.~3.16(1)]{heine2026monads}, as in
one dimension \cite[Lemma~4.7.3.1]{ha}. That is, for
$h \in \ucat\func(\D,\D)$,
the map
$\mapp(h,RL) \to \mapp(hR,R)$,
$f \mapsto R_{\natural}\varepsilon \cdot R^{\natural}f$,
is an equivalence, with inverse
$g \mapsto L^{\natural}g \cdot h_{\natural}\eta$
by the triangle identities \cite[Prop.~3.16(1)]{heine2026monads}. So $RL$
refines to a monad $T$ on $\D$, and $R$ to a left $T_{\natural}$-module with
action
$R_{\natural}\varepsilon$,
uniquely up to equivalence \cite[Cor.~4.7.1.40]{ha}. The unit of $T$ is
$\eta$ and its multiplication
$\mu = R_{\natural}L^{\natural}\varepsilon$,
as under these equivalences they correspond to $\mathrm{id}_{R}$ and to
$R_{\natural}\varepsilon \cdot T_{\natural}R_{\natural}\varepsilon$,
by a triangle identity and the interchange law.

\begin{defi}
\label{def:monadic}
In this situation, $T$ is the \emph{monad} of $R$, and by
\eqref{eq:modules-yoneda} for
$K = \C$
the left $T_{\natural}$-module $R$ is $U\tilde{R}$ for a functor
$\tilde{R}\colon \C \to \modcat{T}{\D}$,
unique up to equivalence. The functor $R$ is \emph{monadic} if $\tilde{R}$ is an
equivalence.
\end{defi}

\begin{prop}[Barr--Beck--Lurie]
\label{prop:monadic}
A functor
$R\colon \C \to \D$
of $(\infty,2)$-categories with a left adjoint is monadic if and only if, for
every $(\infty,2)$-category $K$, the functor
$R_{\natural}\colon \ucat\func(K,\C) \to \ucat\func(K,\D)$
is conservative and every simplicial object of
$\ucat\func(K,\C)$
whose image under $R_{\natural}$ is split \cite[Def.~4.7.2.2]{ha} has a
colimit, which $R_{\natural}$ preserves.
\end{prop}

\begin{proof}
Heine proves this in every $(\infty,2)$-category
\cite[Cor.~3.37]{heine2026monads}, here in that of $(\infty,2)$-categories; we
spell out the argument. Let $L$, $\eta$, $\varepsilon$, $T$, $\mu$ and
$\tilde{R}$ be as in \cref{def:monadic}, and for an $(\infty,2)$-category $K$
let
\begin{equation*}
U_{K}\colon \mathrm{LMod}_{T_{\natural}}\bigl(\ucat\func(K,\D)\bigr)
\to \ucat\func(K,\D)
\end{equation*}
be the forgetful functor. As \eqref{eq:modules-yoneda} is natural in $K$, its
composite with
$\tilde{R}_{\natural}\colon \ucat\func(K,\C) \to
\ucat\func(K,\modcat{T}{\D})$
is the functor $\tilde{R}_{K}$ sending $G$ to $RG$ with the action
$G^{\natural}R_{\natural}\varepsilon$,
and
$U_{K}\tilde{R}_{K} \simeq R_{\natural}$.
By the Yoneda lemma, $\tilde{R}$ is an equivalence if and only if
every $\tilde{R}_{K}$ is. The functor $U_{K}$ is conservative, and
$U_{K}$-split simplicial objects have colimits, which $U_{K}$ preserves
\cite[Cor.~4.2.3.2, Lemma~4.7.3.12]{ha}. So if $\tilde{R}$ is an
equivalence, then
$R_{\natural} \simeq U_{K}\tilde{R}_{K}$
has these properties.

Conversely, we apply \cite[Cor.~4.7.3.16]{ha} to $\tilde{R}_{K}$ over
$\ucat\func(K,\D)$.
The functor $R_{\natural}$ has the left adjoint $L_{\natural}$, with unit
$\eta_{\natural}$, and $U_{K}$ has the left adjoint
$H \mapsto (TH,H^{\natural}\mu)$,
also with unit $\eta_{\natural}$ \cite[Cor.~4.2.4.8]{ha}. It remains to check
item (5) of \cite[Cor.~4.7.3.16]{ha}, and by \cite[Rem.~4.7.3.17]{ha} it
suffices to do so after applying $U_{K}$. Let
$H \in \ucat\func(K,\D)$.
The $T_{\natural}$-linear morphism
$(TH,H^{\natural}\mu) \to \tilde{R}_{K}(L_{\natural}H)$
corresponding, under the adjunction with right adjoint $U_{K}$, to
$H^{\natural}\eta$
has as underlying $1$-morphism the composite of
$T_{\natural}H^{\natural}\eta$
with the action
$H^{\natural}L^{\natural}R_{\natural}\varepsilon$
of
$\tilde{R}_{K}(L_{\natural}H)$,
i.e.\
$R_{\natural}(H^{\natural}L^{\natural}\varepsilon \cdot
L_{\natural}H^{\natural}\eta)$,
which is invertible by a triangle identity. As $R_{\natural}$ is conservative,
$\tilde{R}_{K}$ is an equivalence \cite[Cor.~4.7.3.16]{ha}.
\end{proof}

%% file: preliminaries-04-presentable.tex
\subsection{Presentable $(\infty,2)$-categories}
\label{subsec:prelim-presentable}

A \emph{presentable $(\infty,2)$-category} is a $\Cat$-module in $\prl$;
we write
$\tprl := \modcat{\Cat}{\prl}$
for the $\infty$-category of presentable $\infty$-categories with a
colimit-preserving $\Cat$-action (for the cartesian product) and $\Cat$-linear
left adjoints.
By \cite[Thm.~1.2]{heine2023enriched} (see also
\cite[Cor.~7.4.13]{gepnerhaugseng2015enriched} for the enrichment), $\tprl$
is equivalent to the
$\infty$-category of the $(\infty,2)$-categories $\D$ that are tensored over
$\Cat$, with
$\func(K,\Hom_{\D}(d,d'))^{\simeq} \simeq \mapp_{\D}(K \odot d,d')$,
and whose underlying $\infty$-category is presentable, with the left adjoint
functors of $(\infty,2)$-categories as $1$-morphisms; the action of
$K \in \Cat$
on $d$ is the tensor
$K \odot d$.

\begin{rmk}[$\Cat$-modules and $(\infty,2)$-categories]
\label{rmk:presentable-closed}
The passage from $\Cat$-modules to $(\infty,2)$-categories does not depend on
presentability. The cartesian product makes $\ucat\Cat$ a commutative algebra
in the $\infty$-category of large $\infty$-categories. A
\emph{$\Cat$-module} is a module over $\ucat\Cat$ in the $\infty$-category of
large $\infty$-categories, and a
\emph{$\Cat$-linear functor} is a morphism of $\Cat$-modules. We write
$K \odot x$
for the action of a small $\infty$-category $K$ on an object $x$ of a
$\Cat$-module. A symmetric monoidal functor $m$ from $\ucat\Cat$ to a
symmetric monoidal $\infty$-category $\mathcal{V}$ makes $\mathcal{V}$ a
$\Cat$-module with
$K \odot x = m(K) \otimes x$.
For a second such functor
$m'\colon \ucat\Cat \to \mathcal{V}'$,
a symmetric monoidal functor
$F\colon \mathcal{V} \to \mathcal{V}'$
together with an equivalence
$F \circ m \simeq m'$
of symmetric monoidal functors refines to a $\Cat$-linear functor
\cite[Cor.~3.4.1.7]{ha}.

The action of $\Cat$ on
a $\Cat$-module is \emph{closed} if for all objects $x$ and $y$ there is a
small $\infty$-category $\Hom(x,y)$ with
$\mapp(K,\Hom(x,y)) \simeq \mapp(K \odot x,y)$
naturally in $K$. Sending a $\Cat$-module with a closed action to the
$(\infty,2)$-category with the same underlying $\infty$-category and the
hom-$\infty$-categories $\Hom(x,y)$ is an equivalence from the
$\infty$-category of these $\Cat$-modules and $\Cat$-linear functors onto a
subcategory of the $\infty$-category of $(\infty,2)$-categories, whose objects
are the $(\infty,2)$-categories that are tensored over $\Cat$, with tensors
$K \odot x$
\cite[Thm.~1.1]{heine2023enriched}. Heine's equivalence holds for every
monoidal $\infty$-category in place of $\Cat$, and we apply Heine's equivalence
in a larger universe.

So we regard a $\Cat$-module with a closed action as an $(\infty,2)$-category,
and a $\Cat$-linear functor between two such $\Cat$-modules as a functor of
$(\infty,2)$-categories. The action of $\Cat$ on an object of $\tprl$ is
closed, as
$- \odot x$
preserves small colimits, and Heine's equivalence restricts on $\tprl$ to the
equivalence stated before this remark.

Heine's enriched $\infty$-categories agree with Gepner--Haugseng's
\cite[Def.~4.4, Cor.~6.8, Prop.~6.10(1)]{heine2023enriched}, and Heine's
enriched functor $\infty$-categories are internal homs for Heine's tensor
product of enriched $\infty$-categories
\cite[Thm.~1.2, Cor.~4.64]{heine2024weighted}, which for $\Cat$ is
equivalent to the cartesian product \cite[Def.~5.29]{heine2024weighted}.
Gepner--Haugseng's tensor product
\cite[Cor.~5.7.12]{gepnerhaugseng2015enriched} for $\Cat$ is equivalent to
the cartesian product as well
\cite[Def.~5.1.1, footnote~20]{liumazelgeereutterstroppelwedrich2024soergel}
(see also \cite[Ex.~2.5.11]{stefanich2020presentable}). So for $\Cat$,
Heine's enriched functor $\infty$-categories are equivalent to the
$(\infty,2)$-categories $\func(\A,\B)$. For the cartesian product, the functor
$\tprl \to \ucat\widehat{\twoCat}$
sending a $\Cat$-module to its $\Cat$-enrichment refines to a lax symmetric
monoidal functor
\cite[Prop.~4.1.7]{liumazelgeereutterstroppelwedrich2024soergel}, and, in a
larger universe, the functor sending a
$\Cat$-module in $\infty$-categories with small colimits to its
$\Cat$-enrichment refines to a lax symmetric monoidal functor as well
\cite[Thm.~7.21(2)]{heine2023enriched}.
\end{rmk}

Let $\D \in \tprl$. For $K \in \Cat$,
$\func(K,\Hom_{\D}(-,e))^{\simeq} \simeq \mapp_{\D}(K \odot -,e)$,
and $K \odot -$ preserves colimits. So, by the Yoneda lemma in $K$,
$\Hom_{\D}(-,e)$ turns colimits in $\ucat\D$ into limits of
$\infty$-categories. The functor
$\Hom_{\D}(t,-)$
preserves limits, as
$\func(K,\Hom_{\D}(t,-))^{\simeq} \simeq \mapp_{\D}(K \odot t,-)$.
So small limits and colimits in $\ucat\D$ are $(\infty,2)$-limits and
$(\infty,2)$-colimits. In particular all $(\infty,2)$-pushouts and
$(\infty,2)$-pullbacks exist.

For small $\A$, the pointwise tensors make
$\PSh(\A,\Cat) := \func(\A\opcat,\Cat)$
an object of $\tprl$, and restriction along the Yoneda embedding
$y\colon \A \to \PSh(\A,\Cat)$
is an equivalence
\begin{equation}
\label{eq:free-univ}
\func^{L}_{\Cat}\bigl(\PSh(\A,\Cat),\D\bigr) \xrightarrow{\ \simeq\ }
\func(\A,\D)
\end{equation}
for every $\D \in \tprl$, where the left-hand side is the full
sub-$(\infty,2)$-category of
$\func(\PSh(\A,\Cat),\D)$
on the $\Cat$-linear left adjoints. On underlying $\infty$-categories, this is
the universal property of enriched presheaf categories
\cite[Thm.~1.13]{heine2023enriched}, by the enriched Yoneda lemma
(\cref{lem:yoneda}). As $\D$ has tensors and small $(\infty,2)$-colimits,
$\func(X,\D)$
has pointwise tensors for every $(\infty,2)$-category $X$, and precomposition
with a functor, such as $y^{\natural}$, preserves pointwise tensors
(\cref{prop:models-weighted-limits}(2)). For
$X \in \tprl$,
the full sub-$(\infty,2)$-category of
$\func(X,\D)$
on the $\Cat$-linear left adjoints is closed under the pointwise tensors, as
$K \odot -$
is a $\Cat$-linear left adjoint on $\D$. In particular the left-hand side of
\eqref{eq:free-univ} is closed under the pointwise tensors. So for
$F$ and $G$ on the left-hand side, $y^{\natural}$ induces equivalences
\begin{equation*}
\begin{split}
\func\bigl(K,\Hom(F,G)\bigr)^{\simeq} &\simeq \mapp(K \odot F,G) \\
&\simeq \mapp(K \odot y^{\natural}F,y^{\natural}G) \\
&\simeq \func\bigl(K,\Hom(y^{\natural}F,y^{\natural}G)\bigr)^{\simeq}
\end{split}
\end{equation*}
naturally in $K \in \Cat$; hence \eqref{eq:free-univ} is fully faithful, and an
equivalence \cite[Cor.~5.3.8]{gepnerhaugseng2015enriched}.

A functor $f\colon \A \to \B$ induces the enriched left Kan extension
\begin{equation*}
\Lan_{f} := ((f\opcat)^{\natural})^{L}\colon \PSh(\A,\Cat) \longrightarrow
\PSh(\B,\Cat) \ ,
\end{equation*}
left adjoint to the restriction
$(f\opcat)^{\natural}$ along $f\opcat$. These make $\PSh(-,\Cat)$ a functor
$\twoCat \to \tprl$,
which preserves colimits, as
$\mapp_{\tprl}(\PSh(\A,\Cat),\D) \simeq \mapp(\A,\D)$
naturally in $\A$ and $\D$, by \eqref{eq:free-univ} on cores.

\begin{prop}[presentable $(\infty,2)$-categories]
\label{prop:presentable}
Let $\D \in \tprl$.
\begin{enumerate}
\item $\D$ is cotensored over $\Cat$, and its hom-$\infty$-categories are small.
\item Every $1$-morphism
$F\colon \D \to \E$
of $\tprl$ has a right adjoint $G$ in $\widehat{\twoCat}$, and $\ucat G$ is
right adjoint to $\ucat F$, hence accessible.
\item Limits and colimits in $\tprl$ are computed in $\prl$; limits in $\prl$
are computed in $\widehat{\Cat}$, and colimits in $\prl$ are the limits in
$\widehat{\Cat}$ of the right adjoints. Limits in $\tprl$ are also limits of
the underlying $(\infty,2)$-categories.
\end{enumerate}
\end{prop}

\begin{proof}
(1) $\D$ has cotensors \cite[Lemma~3.69,
(2)$\Rightarrow$(4)]{heine2024weighted}, as $\ucat\D$ is presentable and the
tensors $K \odot -$ preserve small colimits. The hom-$\infty$-categories of
$\D$ are small, as
$\func(K,\Hom_{\D}(d,e))^{\simeq} \simeq \mapp_{\D}(K \odot d,e)$
is small for every small $K$
\cite[Obs.~5.9.7, Obs.~5.9.8]{abellanhaugsengmartini2026free}.

(2) $F$ has a right adjoint $G$ by \cite[Thm.~1.2]{heine2023enriched}, as
above. As $\ucat$ preserves adjunctions
\cite[Prop.~2.1.5 and the remark after it]{abellanhaugsengmartini2026free},
$\ucat G$ is right adjoint to $\ucat F$, and right adjoints between
presentable $\infty$-categories are accessible \cite[Prop.~5.4.7.7]{htt}.

(3) The first two claims are \cite[Cor.~4.2.3.3, Cor.~4.2.3.5]{ha} and
\cite[Prop.~5.5.3.13, Cor.~5.5.3.4, Thm.~5.5.3.18]{htt}. Let
$\D = \lim_{i}\D_{i}$
be a limit in $\tprl$. Its action is pointwise, so
\begin{equation*}
\func\bigl(K,\Hom_{\D}(d,d')\bigr)^{\simeq} \simeq \mapp_{\D}(K \odot d,d')
\simeq \lim_{i}\mapp_{\D_{i}}(K \odot d_{i},d'_{i}) \simeq
\func\Bigl(K,\lim_{i}\Hom_{\D_{i}}(d_{i},d'_{i})\Bigr)^{\simeq}
\end{equation*}
naturally in $K \in \Cat$. As $\ucat$ and
$\mapp(\mathsf{C}_{K},-)$
preserve limits, the limit of the $\D_{i}$ in $\widehat{\twoCat}$ has the
underlying $\infty$-category
$\lim_{i}\ucat\D_{i} \simeq \ucat\D$
and the hom-$\infty$-categories
$\lim_{i}\Hom_{\D_{i}}(d_{i},d'_{i})$;
so the functor from $\D$ to the limit of the $\D_{i}$ in
$\widehat{\twoCat}$, induced by the projections, is an equivalence.
\end{proof}

\begin{lem}
\label{lem:presentable-ahm}
A functor of $(\infty,2)$-categories between objects of $\tprl$ is a
$1$-morphism of $\tprl$ if and only if it preserves tensors by small
$\infty$-categories and small colimits of the underlying $\infty$-categories.
\end{lem}

\begin{proof}
By \cite[Thm.~1.2]{heine2023enriched}, the $1$-morphisms of $\tprl$ are the
left adjoint functors of $(\infty,2)$-categories. The left adjoints between
objects of $\tprl$ are the functors that preserve small weighted colimits
\cite[Thm.~3.73(1)]{heine2024weighted}, i.e.\ tensors by small
$\infty$-categories and small colimits, by
\cite[Prop.~3.64(3)]{heine2024weighted} in a larger universe.
\end{proof}

\subsubsection*{The $(\infty,2)$-category $\prk$}
Let $\kappa$ be an uncountable regular cardinal.
A presentable $\infty$-category $S$ is \emph{$\kappa$-compactly generated} if
it is $\kappa$-accessible \cite[Def.~5.5.7.1]{htt}; then the full subcategory
$S^{\kappa} \subset S$
of $\kappa$-compact objects is essentially small \cite[Prop.~5.4.2.2]{htt} and
closed under $\kappa$-small colimits \cite[Cor.~5.3.4.15]{htt}, and
$S \simeq \Ind_{\kappa}(S^{\kappa})$.
A functor between $\kappa$-compactly generated $\infty$-categories is
\emph{$\kappa$-good} if it preserves small colimits and $\kappa$-compact objects
\cite[Not.~5.5.7.7]{htt}. We regard $\prk$ as the locally full
sub-$(\infty,2)$-category of $\widehat{\Cat}$ on the $\kappa$-compactly
generated $\infty$-categories and the $\kappa$-good functors, and $\catrex$ as
the locally full sub-$(\infty,2)$-category of $\Cat$ on the small
$\infty$-categories with $\kappa$-small colimits and the functors preserving
them, which we call \emph{$\kappa$-right exact}.

\begin{lem}
\label{lem:prk}
\leavevmode
\begin{enumerate}
\item The functor
$(-)^{\kappa} := \Hom_{\prk}(\Spc,-)\colon \prk \to \Cat$
sends $S$ to $S^{\kappa}$ and a $1$-morphism or $2$-morphism to its
restriction, and is an equivalence of $(\infty,2)$-categories
$\prk \simeq \catrex$,
with inverse $\Ind_{\kappa}$ on objects.
\item For a small $\infty$-category $K$,
$\func(K\opcat,\Spc) \in \prk$,
and restriction along the Yoneda embedding
$K \to \func(K\opcat,\Spc)^{\kappa}$
is an equivalence
$\Hom_{\prk}(\func(K\opcat,\Spc),S) \simeq \func(K,S^{\kappa})$
for
$S \in \prk$.
\item $\prk$ is presentable, and the Lurie tensor product is a symmetric
monoidal structure on it that preserves small colimits in each variable. The
functor
$\Cat \to \prk$,
$K \mapsto \func(K\opcat,\Spc)$,
preserves small colimits and refines to a symmetric monoidal functor; it makes
$\prk$ an object of $\tprl$, with tensors
$K \odot S = \func(K\opcat,\Spc) \otimes S$,
whose $\Cat$-enrichment is the $(\infty,2)$-category $\prk$.
\end{enumerate}
\end{lem}

\begin{proof}
All three parts rest on the fact that a colimit-preserving functor out of
$\func(K\opcat,\Spc)$
is determined by its values on the representables and is $\kappa$-good if and
only if these values are $\kappa$-compact, and on the same fact for
$\func(K\opcat,\Spc) \otimes S$
and the
$h_{k} \otimes s$
with
$s \in S^{\kappa}$.

(1) Evaluation at the point is an equivalence
$\Hom_{\prk}(\Spc,S) \simeq S^{\kappa}$
\cite[Thm.~5.1.5.6]{htt}, as the $\kappa$-compact objects of $\Spc$ are the
retracts of $\kappa$-small colimits of the point \cite[Prop.~5.3.4.17]{htt}
and $S^{\kappa}$ is closed under $\kappa$-small colimits and retracts
\cite[Cor.~5.3.4.15, Rem.~5.3.4.16]{htt}. Let $g\colon S \to S'$ be a
$1$-morphism of $\prk$. Under the equivalences for $S$ and $S'$,
$g_{\natural}$ corresponds to the restriction of $g$, which preserves
$\kappa$-small colimits, as $\kappa$-small colimits in $S^{\kappa}$ are
computed in $S$. On hom-$\infty$-categories, restriction identifies the
colimit-preserving functors
$S \simeq \Ind_{\kappa}(S^{\kappa}) \to S'$
with the functors
$S^{\kappa} \to S'$
preserving $\kappa$-small colimits
\cite[Prop.~5.3.5.10, Prop.~5.5.1.9]{htt}, hence $\Hom_{\prk}(S,S')$ with
$\Hom_{\catrex}(S^{\kappa},S'^{\kappa})$.
As $\kappa$ is uncountable, $\infty$-categories with $\kappa$-small colimits
are idempotent complete \cite[Rem.~5.5.7.9]{htt}, so $(-)^{\kappa}$ is
essentially surjective, with inverse $\Ind_{\kappa}$
\cite[Prop.~5.5.7.8, Prop.~5.5.7.10]{htt}, hence an equivalence of
$(\infty,2)$-categories \cite[Cor.~5.3.8]{gepnerhaugseng2015enriched}.

(2) $\func(K\opcat,\Spc)$ is $\kappa$-compactly generated
\cite[Prop.~5.3.5.12]{htt}, with $\kappa$-compact representables
\cite[Prop.~5.1.6.8]{htt}. By \cite[Thm.~5.1.5.6]{htt}, restriction along the
Yoneda embedding is an equivalence
\begin{equation*}
\func^{\mathrm{L}}\bigl(\func(K\opcat,\Spc),S\bigr) \simeq \func(K,S) \ ,
\end{equation*}
and a colimit-preserving functor is $\kappa$-good if and only if it sends the
representables to $\kappa$-compact objects, by \cite[Prop.~5.3.4.17]{htt} and
the closure properties of $S^{\kappa}$ used in (1).

(3) $\prk$ is presentable \cite[Lemma~5.3.2.9(2)]{ha}, and the Lurie tensor
product is a symmetric monoidal structure on it which preserves small colimits
in each variable \cite[Lemma~5.3.2.11(2),(4)]{ha}. A colimit-preserving functor
$\func(K\opcat,\Spc) \otimes S \to S'$
is a functor
$K \to \func^{\mathrm{L}}(S,S')$
\cite[Rem.~4.8.1.6]{ha}, \cite[Thm.~5.1.5.6]{htt}, and it is $\kappa$-good if
and only if this functor lands in the $\kappa$-good functors, as the
$h_{k} \otimes s$
with $s$ $\kappa$-compact generate the $\kappa$-compact objects of
$\func(K\opcat,\Spc) \otimes S$
under $\kappa$-small colimits \cite[Lemma~5.3.2.11(1)]{ha}. So
$\mapp_{\prk}(K \odot S,S') \simeq \func(K,\Hom_{\prk}(S,S'))^{\simeq}$.

The functor
$\Cat \to \prk$,
$K \mapsto \func(K\opcat,\Spc)$,
refines to a symmetric monoidal functor \cite[Rem.~4.8.1.8,
Lemma~5.3.2.11]{ha}. By \cite[Cor.~5.5.3.4, Thm.~5.5.3.18]{htt},
$\func((\colim_{i}K_{i})\opcat,\Spc)$
is the limit in $\widehat{\Cat}$ of the restriction functors, i.e.\ the
colimit in $\prl$ of the left adjoints of the restriction functors, which is
formed in $\prk$ \cite[Lemma~5.3.2.9(3)]{ha}. So the functor
$K \mapsto \func(K\opcat,\Spc)$
also preserves small colimits and makes $\prk$ a $\Cat$-module in $\prl$,
with
$K \odot S = \func(K\opcat,\Spc) \otimes S$.

The $\Cat$-enrichment of this $\Cat$-module \cite[Thm.~1.2]{heine2023enriched}
is the $(\infty,2)$-category $\prk$. Indeed, the forgetful functor
$U\colon \prk \to \widehat{\Cat}$
refines to a map of $\infty$-operads over
$\mathrm{LM}^{\otimes}$
\cite[Def.~4.2.1.12, Def.~4.2.1.19]{ha} from the $\infty$-operad of the
$\Cat$-module $\prk$
to the $\infty$-operad of $\widehat{\Cat}$ with the cartesian action of
$\Cat$, over the identity of $\Cat$, with structure maps
$K \times S \to \func(K\opcat,\Spc) \times S \to \func(K\opcat,\Spc)
\otimes S$
given by the Yoneda embedding and \cite[Prop.~4.8.1.15, Cor.~4.8.1.4]{ha}.
This map of $\infty$-operads corresponds to a functor of
$(\infty,2)$-categories \cite[Thm.~1.7, Cor.~8.17]{heine2023enriched}, in a
larger universe, which on hom-$\infty$-categories is
$F \mapsto F(h_{-} \otimes -)$,
the inclusion of the $\kappa$-good functors, by the above. So this functor of
$(\infty,2)$-categories is a locally full inclusion with image the
$\kappa$-compactly generated
$\infty$-categories and the $\kappa$-good functors, which is the
$(\infty,2)$-category $\prk$ by \cref{lem:locally-full-sub}.
\end{proof}

\subsubsection*{$\Cat$-modules in $\prk$}

\begin{lem}
\label{lem:presentable-kappa}
\leavevmode
\begin{enumerate}
\item $\Cat$, with the cartesian product, lies in $\mathrm{CAlg}(\prk)$.
\item The forgetful functor identifies
$\modcat{\Cat}{\prk}$
with the subcategory of $\tprl$ on the $\D$ such that $\ucat\D$ is
$\kappa$-compactly generated and $K \odot d$ is $\kappa$-compact for
$\kappa$-compact $K \in \Cat$ and $d \in \ucat\D$, and the $1$-morphisms
that preserve $\kappa$-compact objects.
\item Every object of $\tprl$ satisfies the conditions of (2) for some regular
cardinal in place of $\kappa$.
\end{enumerate}
\end{lem}

\begin{proof}
(1) $\Cat$ is compactly generated, with compact objects closed under finite
products \cite[Lemma~2.4]{aoki2025higher}. So it is $\kappa$-compactly
generated, and its $\kappa$-compact objects, the retracts of $\kappa$-small
colimits of compact ones, are closed under finite products
\cite[Prop.~5.4.2.9 and its proof, Lemma~5.4.2.4, Rem.~A.2.6.4]{htt}.
(2) A $\Cat$-module in $\prl$ is one in $\prk$ if and only if its underlying
$\infty$-category is $\kappa$-compactly generated and its action
$\Cat \otimes \ucat\D \to \ucat\D$
preserves $\kappa$-compact objects, as the Lurie tensor product of $\prl$
restricts to $\prk$ \cite[Lemma~5.3.2.11(2)]{ha}.
The $\kappa$-compact objects of
$\Cat \otimes \ucat\D$
are generated under $\kappa$-small colimits by the
$K \otimes d$
with $K$ and $d$ $\kappa$-compact \cite[Lemma~5.3.2.11(1)]{ha}, which the
action sends to the
$K \odot d$,
and the action preserves $\kappa$-small colimits.
(3) By \cite[Rem.~2.50]{heine2024weighted}, every object of $\tprl$ is
$\lambda$-compactly generated as a left tensored $\infty$-category over $\Cat$
for some regular cardinal $\lambda$, i.e.\ satisfies the conditions of (2) for
$\lambda$ in place of $\kappa$ \cite[Def.~2.49(4)]{heine2024weighted}.
\end{proof}

\begin{lem}
\label{lem:presentable-kappa-closure}
\leavevmode
\begin{enumerate}
\item The subcategory $\modcat{\Cat}{\prk}$ of $\tprl$
(\cref{lem:presentable-kappa}(2)) has small colimits, and its inclusion into
$\tprl$ preserves them. So a $1$-morphism of $\tprl$ out of the colimit of a
small diagram in $\modcat{\Cat}{\prk}$ to an object of
$\modcat{\Cat}{\prk}$ is $\kappa$-good if its composites with the
coprojections are. Moreover, $\modcat{\Cat}{\prk}$ is closed under the tensor
products of objects and of $1$-morphisms of $\tprl$.
\item Let $\A$ be a small $(\infty,2)$-category. Then $\PSh(\A,\Cat)$ lies in
$\modcat{\Cat}{\prk}$, its representables are $\kappa$-compact, and a
$1$-morphism
$G\colon \PSh(\A,\Cat) \to \mathcal{V}$
of $\tprl$ to an object of $\modcat{\Cat}{\prk}$ is $\kappa$-good if it sends
the representables to $\kappa$-compact objects.
\end{enumerate}
\end{lem}

\begin{proof}
(1) As the Lurie tensor product of $\prk$ preserves small colimits in each
variable (\cref{lem:prk}(3)), small colimits in $\modcat{\Cat}{\prk}$ exist and
are computed in $\prk$ \cite[Cor.~4.2.3.5]{ha}, hence in $\prl$
\cite[Lemma~5.3.2.9(3)]{ha}. So they are preserved by the inclusion into
$\tprl$, whose colimits are also computed in $\prl$
(\cref{prop:presentable}(3)). The second claim follows, as the mapping spaces
of the subcategory $\modcat{\Cat}{\prk}$ are unions of components of those of
$\tprl$. The tensor products of $\modcat{\Cat}{\prk}$ and of $\tprl$ are the
relative tensor products over $\Cat$ \cite[Thm.~4.5.2.1]{ha}, computed as
geometric realizations of bar constructions \cite[Thm.~4.4.2.8]{ha}. The
inclusion
$\prk \subset \prl$
preserves these, as it refines to a symmetric monoidal functor and preserves
small colimits
\cite[Lemma~5.3.2.9(3), Lemma~5.3.2.11(2)]{ha}. This gives the last claim.

(2) By \cite[Thm.~5.10, (2)$\Rightarrow$(1)]{heine2024weighted} for the
identity localization, $\PSh(\A,\Cat)$ is $\kappa$-compactly generated as a
left tensored $\infty$-category over $\Cat$
\cite[Def.~2.49(4)]{heine2024weighted}, which gives the first claim by
\cref{lem:presentable-kappa}(2). Let
$a \in \A$.
By \cref{lem:yoneda}(2),
$\mapp(y(a),H) \simeq H(a)^{\simeq}$
naturally in
$H \in \PSh(\A,\Cat)$.
As evaluation at $a$ preserves small colimits
(\cref{prop:models-weighted-limits}(2)) and the point is $\kappa$-compact in
$\Cat$ (\cref{lem:presentable-kappa}(1)), $y(a)$ is $\kappa$-compact. Let
$G^{R}$ be the right adjoint of $G$ (\cref{prop:presentable}(2)). By
\cref{lem:yoneda}(2) and \eqref{eq:adjunction-homs},
$G^{R}(v)(a) \simeq \Hom_{\mathcal{V}}(G(y(a)),v)$
naturally in
$v \in \mathcal{V}$.
For a $\kappa$-compact
$x \in \mathcal{V}$,
the functor
$\Hom_{\mathcal{V}}(x,-)$
preserves $\kappa$-filtered colimits. Indeed, $\Cat$ is $\kappa$-compactly
generated (\cref{lem:presentable-kappa}(1)),
$\func(K,\Hom_{\mathcal{V}}(x,-))^{\simeq} \simeq \mapp_{\mathcal{V}}(K \odot
x,-)$
for
$K \in \Cat$,
and $K \odot x$ is $\kappa$-compact for $\kappa$-compact $K$
(\cref{lem:presentable-kappa}(2)). So if the $G(y(a))$ are $\kappa$-compact,
then $G^{R}$ preserves $\kappa$-filtered colimits, as these are computed
pointwise in $\PSh(\A,\Cat)$ (\cref{prop:models-weighted-limits}(2)), and $G$
is $\kappa$-good \cite[Prop.~5.5.7.2(1)]{htt}.
\end{proof}

\begin{rmk}[other notions of presentability]
\label{rmk:presentable-notions}
Stefanich, Aoki and Scholze call presentable $(\infty,2)$-categories the
objects of
$\modcat{\prk}{\prk}$,
or rather of the colimit of these $\infty$-categories over $\kappa$
\cite{stefanich2020presentable}, \cite[Def.~1.2, Thm.~A]{aoki2025higher};
Scholze fixes $\kappa$, usually
$\kappa = \aleph_{1}$
\cite[Def.~1.15]{scholzegestalten}.
The functor
$\Cat \to \prk$,
$K \mapsto \func(K\opcat,\Spc)$,
refines to a morphism of $\mathrm{CAlg}(\prk)$, for the Lurie tensor product
on $\prk$, and exhibits $\prk$ as an idempotent algebra over $\Cat$ in $\tprl$
(\cref{ex:hybrid-prk}). As the inclusion
$\modcat{\Cat}{\prk} \subset \tprl$
preserves tensor products (\cref{lem:presentable-kappa-closure}(1)) and is
conservative, $\prk$ is an idempotent algebra over $\Cat$ in
$\modcat{\Cat}{\prk}$ as well. So restriction of scalars along
$\Cat \to \prk$
is a fully faithful functor
$\modcat{\prk}{\prk} \to \modcat{\Cat}{\prk}$
\cite[Cor.~3.4.1.9, Prop.~4.8.2.10]{ha}, whose image consists of the $\D$ for
which
$\D \simeq \Cat \otimes_{\Cat} \D \to \prk \otimes_{\Cat} \D$
is an equivalence. The unit $\Cat$ is not a $\prk$-module, so the notion of
Stefanich, Aoki and Scholze differs from ours
\cite[footnote~1]{aoki2025higher}, and is more restrictive. The development of
our main theorems does not use the $\prk$-enrichments anywhere, but many
results of this paper apply to
$\modcat{\prk}{\prk}$
by a base change along
$\Cat \to \prk$.
\end{rmk}

%% file: preliminaries-05-monoidal.tex
\subsection{Symmetric monoidal presentable $(\infty,2)$-categories}
\label{subsec:prelim-monoidal}

The relative tensor product
$\otimes := \otimes_{\Cat}$
is a symmetric monoidal structure on
$\tprl = \modcat{\Cat}{\prl}$,
with unit $\Cat$ \cite[Thm.~4.5.2.1]{ha}, as $\prl$ has small colimits
\cite[Cor.~5.5.3.4, Thm.~5.5.3.18]{htt} and the Lurie tensor product on
$\prl$ \cite[Prop.~4.8.1.15]{ha} preserves them in each variable
\cite[Rem.~4.8.1.24]{ha}. For the same reason, $\otimes$ preserves small
colimits in each variable \cite[Cor.~4.4.2.15]{ha}.
A \emph{symmetric monoidal presentable $(\infty,2)$-category} is an object of
$\mathrm{CAlg}(\tprl) \simeq \mathrm{CAlg}(\prl)_{\Cat/}$
\cite[Cor.~3.4.1.7]{ha}, i.e.\ a presentably symmetric monoidal
$\infty$-category $\D$ with a symmetric monoidal left adjoint
$\Cat \to \D$,
which gives the $\Cat$-action. We write $\mathbb{1}$ for its unit and
$\mu\colon \D^{\otimes n} \to \D$
for its multiplications. The forgetful functor
$\fgt{(-)}\colon \mathrm{CAlg}(\tprl) \to \tprl$
is conservative \cite[Lemma~3.2.2.6]{ha} and has the left adjoint
$\mathrm{Sym}(X) = \bigoplus_{n \geq 0}\mathrm{Sym}^{n}(X)$,
with
$\mathrm{Sym}^{n}(X) = (X^{\otimes n})_{h\Sigma_{n}}$
\cite[Constr.~3.1.3.9, Ex.~3.1.3.14]{ha}, and
$\mathrm{CAlg}(\tprl)$
has small colimits \cite[Cor.~3.2.3.3]{ha}, its coproducts being tensor
products \cite[Prop.~3.2.4.7]{ha}.

For
$X, Z \in \tprl$
the $\Cat$-linear left adjoints form an object
$\func^{L}_{\Cat}(X,Z)$
of $\tprl$ with
\begin{equation*}
\mapp(W \otimes X,Z) \simeq \mapp(W,\func^{L}_{\Cat}(X,Z))
\end{equation*}
naturally in $W$, by \cite[Prop.~2.17]{reutterzetto2025marked} and by
\cite[Prop.~2.19]{reutterzetto2025marked} for
$Q = V = \Cat$
and
$P = X$.

The underlying $(\infty,2)$-category of
$\func^{L}_{\Cat}(X,Z)$
is equivalent to the full sub-$(\infty,2)$-category $\mathcal{F}$ of
$\func(X,Z)$
on the $\Cat$-linear left adjoints of \eqref{eq:free-univ}. Both are tensored
over $\Cat$, with tensors given by postcomposition with the
$K \odot -$.
For
$\func^{L}_{\Cat}(X,Z)$,
$K \in \Cat$
acts by precomposition with
$K \odot -$
\cite[Prop.~2.19]{reutterzetto2025marked}. As the functors in
$\func^{L}_{\Cat}(X,Z)$
are $\Cat$-linear, this action is equivalent to postcomposition with
$K \odot -$.
For $\mathcal{F}$, postcomposition with
$K \odot -$
gives the pointwise tensors of
$\func(X,Z)$
(\cref{prop:models-weighted-limits}(2)), under which $\mathcal{F}$ is closed
by the paragraph containing \eqref{eq:free-univ}. So it suffices to identify
the underlying $\infty$-categories compatibly with the tensors
(\cref{rmk:presentable-closed}). For a small $\infty$-category $J$, the
representability gives
\begin{equation*}
\func\bigl(J,\func^{L}_{\Cat}(X,Z)\bigr)^{\simeq} \simeq
\mapp\bigl(\func(J\opcat,\Spc) \otimes X,Z\bigr) \simeq
\mapp\bigl(X,\func(J,Z)\bigr)
\end{equation*}
naturally in $J$ and in $Z$, by \cite[Thm.~5.1.5.6]{htt}, for the pointwise
tensors of $\func(J,Z)$; \cref{lem:presentable-presheaves}(1) for
$\A = J\opcat$
will show that the pointwise tensors make $\func(J,Z)$ an object of $\tprl$.
As tensors and small colimits in
$\func(J,Z)$
are pointwise, a functor
$X \to \func(J,Z)$
is a $\Cat$-linear left adjoint if and only if the corresponding functor
$J \to \func(X,Z)$
takes values in $\mathcal{F}$ (\cref{lem:presentable-ahm}). So the Yoneda
lemma in $J$ gives an equivalence of the underlying $\infty$-categories,
compatible with the tensors by the naturality in $Z$.

It follows that
$\func^{L}_{\Cat}(-,Z)$
turns colimits of $\tprl$ into limits of $(\infty,2)$-categories
(\cref{prop:presentable}(3)).

\subsubsection*{Symmetric monoidal $(\infty,2)$-categories and modules}
\begin{lem}
\label{lem:presentable-monoidal}
Sending a $\Cat$-module to its $\Cat$-enrichment induces a functor
\begin{equation*}
\mathrm{CAlg}(\tprl) \longrightarrow
\mathrm{CAlg}(\ucat\widehat{\twoCat},\times) \ ,
\end{equation*}
the \emph{enrichment functor}. So for
$\D \in \mathrm{CAlg}(\tprl)$,
the $\Cat$-enrichment of $\D$ refines to a commutative monoid in
$\widehat{\twoCat}$ for the cartesian product, i.e.\ a symmetric monoidal
$(\infty,2)$-category. In particular its multiplication is a functor
$\D \times \D \to \D$
of $(\infty,2)$-categories, which on objects and $1$-morphisms is the tensor
product of $\D$.
\end{lem}

\begin{proof}
The functor
$\tprl \to \ucat\widehat{\twoCat}$
sending a $\Cat$-module to its $\Cat$-enrichment refines to a lax symmetric
monoidal functor for the cartesian product (\cref{rmk:presentable-closed}).
So this functor induces the enrichment functor, and commutative algebras for
the cartesian product are equivalent to commutative monoids
\cite[Prop.~2.4.2.5]{ha}.
\end{proof}

Cnossen--Lenz--Linskens define symmetric monoidal $2$-categories as
product-preserving functors out of the $\infty$-category of spans of finite
sets \cite[\S 5]{cnossenlenzlinskens2025universal}, which amount to commutative
monoids \cite[Prop.~C.1]{bachmannhoyois2021norms}. So the symmetric monoidal
$(\infty,2)$-categories of \cref{lem:presentable-monoidal} are symmetric
monoidal $2$-categories in the sense of Cnossen--Lenz--Linskens.

\begin{lem}
\label{lem:prk-monoidal}
The Lurie tensor product makes $\prk$ a symmetric monoidal presentable
$(\infty,2)$-category with the $\Cat$-action
of \cref{lem:prk}(3); so $\prk$ refines to a symmetric monoidal
$(\infty,2)$-category, i.e.\ a commutative monoid in $\widehat{\twoCat}$ for
the cartesian product. In particular
$\otimes\colon \prk \times \prk \to \prk$
refines to a functor of $(\infty,2)$-categories, the Lurie tensor product on
objects and $1$-morphisms; we write
$\alpha \otimes \beta$
for its value on $2$-morphisms.
\end{lem}

\begin{proof}
The symmetric monoidal refinement of the colimit-preserving functor
$\Cat \to \prk$
of \cref{lem:prk}(3) makes $\prk$ an object of
$\mathrm{CAlg}(\prl)_{\Cat/} \simeq \mathrm{CAlg}(\tprl)$
\cite[Cor.~3.4.1.7]{ha}, with the stated action; so
\cref{lem:presentable-monoidal} applies.
\end{proof}

\begin{lem}
\label{lem:presentable-modules}
Let
$\D \in \mathrm{CAlg}(\tprl)$,
with tensor product $\otimes$ and unit $\mathbb{1}$, let $A$ be a commutative
algebra in $\ucat\D$, and let
$\modcat{A}{\D}$
be the $\infty$-category of $A$-modules in $\ucat\D$, with the relative
tensor product $\otimes_{A}$ \cite[Thm.~4.5.2.1]{ha} and the forgetful functor
$U\colon \modcat{A}{\D} \to \ucat\D$.
\begin{enumerate}
\item $\modcat{A}{\D}$ is presentable, $\otimes_{A}$ preserves small colimits
in each variable, and the free module functor
$A \otimes -$,
left adjoint to $U$, refines to a symmetric monoidal functor.
\item With the $\Cat$-action induced by
$A \otimes -$,
$\modcat{A}{\D}$
is an object of
$\mathrm{CAlg}(\tprl)$,
and
$A \otimes -$
is a $1$-morphism of
$\mathrm{CAlg}(\tprl)$.
\item $U$ refines to a functor of $(\infty,2)$-categories right adjoint to
$A \otimes -$,
so
$\Hom_{\modcat{A}{\D}}(A \otimes d,M) \simeq \Hom_{\D}(d,UM)$
naturally in
$d \in \D$
and
$M \in \modcat{A}{\D}$.
\end{enumerate}
\end{lem}

\begin{proof}
(1) As
$\modcat{A}{\D} \simeq \mathrm{LMod}_{A}(\ucat\D)$
\cite[Cor.~4.5.1.6]{ha}, it is presentable \cite[Cor.~4.2.3.7(1)]{ha}, with
colimits computed in $\ucat\D$ \cite[Cor.~4.2.3.5]{ha}, and $\otimes_{A}$,
a relative tensor product of bimodules \cite[Thm.~4.5.2.1(2)]{ha}, preserves
small colimits in each variable \cite[Cor.~4.4.2.15]{ha}, as $\otimes$ does.
The unit map
$\mathbb{1} \to A$
induces a symmetric monoidal functor
$\modcat{\mathbb{1}}{\D} \to \modcat{A}{\D}$
\cite[Thm.~4.5.3.1, Rem.~4.5.3.2]{ha}, left adjoint to restriction of scalars,
as
$\mathrm{Mod}(\ucat\D) \to \mathrm{CAlg}(\ucat\D)$
is a cartesian and cocartesian fibration \cite[Cor.~4.5.1.6, Cor.~4.2.3.2,
Lemma~4.5.3.6]{ha}, \cite[Cor.~5.2.2.5]{htt}. Under
$\modcat{\mathbb{1}}{\D} \simeq \ucat\D$
\cite[Prop.~4.2.4.9]{ha}, restriction of scalars is $U$, so this functor is
the free module functor
$A \otimes -$
\cite[Cor.~4.2.4.8]{ha}.

(2) By \cite[Cor.~3.4.1.7]{ha},
$\mathrm{CAlg}(\tprl) \simeq \mathrm{CAlg}(\prl)_{\Cat/}$,
so the $\Cat$-action of $\D$ is induced by a symmetric monoidal left adjoint
$\Cat \to \ucat\D$,
$K \mapsto K \odot \mathbb{1}$.
By (1), its composite with
$A \otimes -$
makes
$\modcat{A}{\D}$
an object of
$\mathrm{CAlg}(\prl)_{\Cat/}$,
and
$A \otimes -$
a $1$-morphism under $\Cat$.

(3) By \cref{prop:presentable}(2),
$A \otimes -$
has a right adjoint in $\widehat{\twoCat}$, whose underlying functor is right
adjoint to
$A \otimes -$
on underlying $\infty$-categories, hence equivalent to $U$. So the equivalence
is the composite of $U$ with restriction along the unit
$d \to U(A \otimes d)$,
which is an equivalence for every adjunction of $(\infty,2)$-categories
\eqref{eq:adjunction-homs}.
\end{proof}

The forgetful functor $U$ of \cref{lem:presentable-modules} preserves
tensors and cotensors. Indeed, for
$K \in \Cat$
and
$N \in \modcat{A}{\D}$,
$K \odot N \simeq (A \otimes (K \odot \mathbb{1})) \otimes_{A} N$
(\cref{lem:presentable-modules}(2)), so that
$U(K \odot N) \simeq K \odot UN$
\cite[Prop.~4.4.3.14, Prop.~4.4.3.16]{ha}, and $U$ is a right adjoint in
$\widehat{\twoCat}$ (\cref{lem:presentable-modules}(3)).

\subsubsection*{Internal homs}
Internal homs will be partial right adjoints of the multiplication, and
$\B$-valued homs partial right adjoints of an action.
The following lemma, the $(\infty,2)$-categorical version of
\cite[Ex.~3.1.17]{haugsenghebestreitlinskensnuiten2020mates}, shows that
partial right adjoints form a functor.

\begin{lem}[partial right adjoints]
\label{lem:hybrid-partial-adjoints}
Let
$F\colon \A \times \B \to \C$
be a functor of $(\infty,2)$-categories such that $F(a,-)$ is a left adjoint
for every $a \in \A$. Then there is a functor
$G\colon \A\opcat \times \C \to \B$
with
\begin{equation}
\label{eq:hybrid-partial-adjoints}
\Hom_{\C}(F(a,b),c) \simeq \Hom_{\B}(b,G(a,c))
\end{equation}
naturally in $a$, $b$ and $c$, i.e.\ as functors
$\A\opcat \times \B\opcat \times \C \to \Cat$.
It is unique up to equivalence, and $G(a,-)$ is right adjoint to $F(a,-)$ for
every $a \in \A$.
\end{lem}

\begin{proof}
Let
$H\colon \A\opcat \times \C \to \func(\B\opcat,\Cat)$,
$(a,c) \mapsto \Hom_{\C}(F(a,-),c)$,
be obtained by currying from the composite of
$F\opcat \times \mathrm{id}_{\C}$
with the functor
$\Hom_{\C}\colon \C\opcat \times \C \to \Cat$
given by uncurrying the enriched Yoneda embedding of $\C$. The enriched Yoneda
embedding
$y\colon \B \to \func(\B\opcat,\Cat)$
is fully faithful (\cref{lem:yoneda}(1)), hence a locally
full inclusion whose image is the full sub-$(\infty,2)$-category of
representable functors. Let $G_{a}$ be
right adjoint to $F(a,-)$. By \eqref{eq:adjunction-homs},
$H(a,-) \simeq yG_{a}$
for every $a$. So $H$ sends the objects of
$\A\opcat \times \C$
to representable functors, and
$H \simeq yG$
for a functor $G$, unique up to equivalence
(\cref{lem:locally-full-sub}). This is
\eqref{eq:hybrid-partial-adjoints}, which determines $G$ in the same way.
Finally
$yG(a,-) \simeq H(a,-) \simeq yG_{a}$,
so
$G(a,-) \simeq G_{a}$,
as
$\func(\C,y)$
is a locally full inclusion as well.
\end{proof}

For
$\D \in \mathrm{CAlg}(\tprl)$,
let
$t\colon \D \to \func^{L}_{\Cat}(\D,\D)$,
$z \mapsto - \otimes z$,
be obtained from the multiplication by currying. Every
$- \otimes z$
is a $1$-morphism of $\tprl$, so it has a right adjoint $[z,-]$ in
$\widehat{\twoCat}$ (\cref{prop:presentable}(2)). By
\cref{lem:hybrid-partial-adjoints}
for the functor
$\D \times \D \to \D$,
$(z,y) \mapsto y \otimes z$,
given by uncurrying $t$, they form a functor, the \emph{internal hom}
$[-,-]\colon \D\opcat \times \D \to \D$,
with
\begin{equation}
\label{eq:hybrid-internal-hom}
\Hom_{\D}(y \otimes z,x) \simeq \Hom_{\D}(y,[z,x])
\end{equation}
naturally in $y$, $z$ and $x$.

Restriction of scalars along a $1$-morphism
$\theta\colon (\B,\otimes) \to (\D,\otimes)$
of $\mathrm{CAlg}(\tprl)$ makes $\D$ a $\B$-module, with the action
$(R,x) \mapsto \theta(R) \otimes x$.
The right adjoints of the action in the variable $R$ form the $\B$-valued hom
of $\D$, by the following lemma.

\begin{lem}[$\B$-valued homs]
\label{lem:valued-homs}
Let $(\B,\otimes)$ and $(\D,\otimes)$ be commutative algebras of $\tprl$, and
let
$\theta\colon (\B,\otimes) \to (\D,\otimes)$
be a $1$-morphism of $\mathrm{CAlg}(\tprl)$.
\begin{enumerate}
\item There is a functor
$\Homs_{\D}\colon \D\opcat \times \D \to \B$,
the \emph{$\B$-valued hom} of $\D$, with
\begin{equation}
\label{eq:valued-homs}
\Hom_{\D}(\theta(R) \otimes x,y) \simeq \Hom_{\B}(R,\Homs_{\D}(x,y))
\end{equation}
naturally in
$R \in \B$
and
$x, y \in \D$.
The functor $\Homs_{\D}$ is unique up to equivalence.
\item Let $K$ be an $(\infty,2)$-category, and let
$M, N\colon K \to \B$
be functors. Every natural transformation from
$\Hom_{\B}(-,M(-))$
to
$\Hom_{\B}(-,N(-))$,
as functors
$\B\opcat \times K \to \widehat{\Cat}$,
is induced by a natural transformation
$M \Rightarrow N$,
unique up to equivalence. If the given natural transformation is invertible,
then the natural transformation
$M \Rightarrow N$
is invertible.
\end{enumerate}
\end{lem}

\begin{proof}
(1) For
$x \in \D$,
the composite
$\theta(-) \otimes x$
of the $1$-morphisms $\theta$ and
$- \otimes x$
of $\tprl$ has a right adjoint (\cref{prop:presentable}(2)). So
\cref{lem:hybrid-partial-adjoints} applies to the functor
$\D \times \B \to \D$,
$(x,R) \mapsto \theta(R) \otimes x$.

(2) Let
$j\colon \B \to \func(\B\opcat,\widehat{\Cat})$
be the enriched Yoneda embedding. The functor $j$ is fully faithful
(\cref{lem:yoneda}(1)), hence a locally full inclusion whose image is the full
sub-$(\infty,2)$-category of representable functors. So
\begin{equation*}
j_{\natural}\colon \func(K,\B) \longrightarrow
\func\bigl(K,\func(\B\opcat,\widehat{\Cat})\bigr)
\end{equation*}
is a locally full inclusion whose image contains every natural transformation
from
$j_{\natural}M$
to
$j_{\natural}N$
(\cref{lem:fun-locally-full}). So $j_{\natural}$ induces an equivalence from
$\Hom_{\func(K,\B)}(M,N)$
to the hom-$\infty$-category from
$j_{\natural}M$
to
$j_{\natural}N$.
Under currying,
$j_{\natural}M$
and
$j_{\natural}N$
correspond to
$\Hom_{\B}(-,M(-))$
and
$\Hom_{\B}(-,N(-))$.
A natural transformation with invertible components is invertible, and $j$
reflects equivalences, as $j$ is fully faithful.

\end{proof}

\begin{lem}[duals]
\label{lem:duals}
Let
$(\mathcal{V},\otimes)$
be a commutative algebra of $\tprl$, with unit $\mathbb{1}$ and internal hom
$[-,-]$ \eqref{eq:hybrid-internal-hom}. For
$P \in \mathcal{V}$,
let
$\mathrm{ev}_{P}\colon [P,\mathbb{1}] \otimes P \to \mathbb{1}$
be the $1$-morphism that corresponds to the identity of $[P,\mathbb{1}]$. Let
$P$ be a dualizable object of
$(\ucat\mathcal{V},\otimes)$.
\begin{enumerate}
\item The $1$-morphism
$G \otimes [P,\mathbb{1}] \to [P,G]$
that corresponds to
$G \otimes \mathrm{ev}_{P}$
is invertible for every
$G \in \mathcal{V}$.
So
$\mathrm{ev}_{P}$ exhibits $[P,\mathbb{1}]$ as a dual of $P$, and
\begin{equation}
\label{eq:duals}
\Hom_{\mathcal{V}}(C \otimes P,G) \simeq
\Hom_{\mathcal{V}}(C,G \otimes [P,\mathbb{1}])
\end{equation}
naturally in
$C, G \in \mathcal{V}$
and in $P$. The inverse of \eqref{eq:duals} sends a $1$-morphism
$g\colon C \to G \otimes [P,\mathbb{1}]$
to
$(G \otimes \mathrm{ev}_{P}) \circ (g \otimes P)$.
For a commutative algebra $(\B,\otimes)$ of $\tprl$ and a $1$-morphism
$\theta\colon (\B,\otimes) \to (\mathcal{V},\otimes)$
of $\mathrm{CAlg}(\tprl)$, the $\B$-valued hom of $\mathcal{V}$
(\cref{lem:valued-homs}) satisfies
\begin{equation*}
\Homs_{\mathcal{V}}(C \otimes P,G) \simeq
\Homs_{\mathcal{V}}(C,G \otimes [P,\mathbb{1}])
\end{equation*}
naturally in $C$, $G$ and $P$, by an equivalence that corresponds under
\eqref{eq:valued-homs} to \eqref{eq:duals} for
$\theta(R) \otimes C$
in place of $C$, with the associativity constraint, naturally in
$R \in \B$.
\item The object $[P,\mathbb{1}]$ is dualizable, and the $1$-morphism
$P \to [[P,\mathbb{1}],\mathbb{1}]$
that corresponds to $\mathrm{ev}_{P}$ and the symmetry is invertible.
\item Let
$\Phi\colon (\mathcal{V},\otimes) \to (\mathcal{W},\otimes)$
be a $1$-morphism of $\mathrm{CAlg}(\tprl)$. Then $\Phi P$ is dualizable, and
the $1$-morphism
$\Phi[P,\mathbb{1}] \to [\Phi P,\mathbb{1}]$
that corresponds to
$\Phi(\mathrm{ev}_{P})$
is invertible.
\end{enumerate}
The $1$-morphisms of (1)--(3) are natural in all objects $P$ of
$\mathcal{V}$, so the equivalences are natural in the dualizable objects.
\end{lem}

\begin{proof}
(1) Let
$e\colon P^{\vee} \otimes P \to \mathbb{1}$
be the evaluation of a duality datum \cite[Def.~4.6.1.1]{ha}. By
\cite[Lemma~4.6.1.6]{ha}, for every $G$ the $1$-morphism
$G \otimes e$
exhibits
$G \otimes P^{\vee}$
as an exponential of $G$ by $P$, as
$G \otimes \mathrm{ev}'_{P}$
exhibits $[P,G]$, for the counit $\mathrm{ev}'_{P}$ of
$- \otimes P \dashv [P,-]$.
So the $1$-morphism
$G \otimes P^{\vee} \to [P,G]$
that corresponds to
$G \otimes e$
is invertible. For
$G = \mathbb{1}$,
this is an equivalence
$P^{\vee} \simeq [P,\mathbb{1}]$
under which $e$ corresponds to $\mathrm{ev}_{P}$. This gives
\eqref{eq:duals}, the composite of \eqref{eq:hybrid-internal-hom} and the
composition with the inverse of the equivalence
$\gamma\colon G \otimes [P,\mathbb{1}] \simeq [P,G]$
that corresponds to
$G \otimes \mathrm{ev}_{P}$.
So the inverse of \eqref{eq:duals} sends $g$ to the composite of
$(\gamma \circ g) \otimes P$
and the counit
$[P,G] \otimes P \to G$,
which is
$(G \otimes \mathrm{ev}_{P}) \circ (g \otimes P)$
by the definition of $\gamma$.

For the $\B$-valued homs, \eqref{eq:duals} for
$\theta(R) \otimes C$
in place of $C$, with the associativity constraint, is natural in
$R \in \B$.
So \eqref{eq:valued-homs} and \cref{lem:valued-homs}(2) give the equivalence
of $\B$-valued homs.

(2) and (3) Duality data are symmetric in the two
objects, as $\otimes$ is symmetric \cite[Rem.~4.6.1.12]{ha}, and are
preserved by symmetric monoidal functors, as duals are detected by duality data
in the homotopy category \cite[Lemma~4.6.1.6(1)]{ha}. So (2) and (3)
follow from (1) for
$[P,\mathbb{1}]$
and for $\Phi P$.
The $1$-morphisms of (1)--(3) are defined for all objects by the counits
$\mathrm{ev}_{P}$, which are natural in $P$.
\end{proof}

\subsubsection*{Presheaves}
\begin{lem}
\label{lem:presentable-psh-monoidal}
The restriction to $\ucat\Cat$ of the functor $\PSh(-,\Cat)$ of the paragraph
after \eqref{eq:free-univ},
\begin{equation*}
\PSh(-,\Cat)\colon \ucat\Cat \longrightarrow \tprl \ , \qquad
K \mapsto \PSh(K,\Cat) \ , \quad \varphi \mapsto \Lan_{\varphi} \ ,
\end{equation*}
refines to a symmetric monoidal functor from the cartesian product to the
tensor product of $\tprl$. The equivalences
$\PSh(K,\Cat) \otimes \PSh(K',\Cat) \simeq \PSh(K \times K',\Cat)$
of this refinement send the image of
$(\Hom_{K}(-,k),\Hom_{K'}(-,k'))$
under the functor
$\PSh(K,\Cat) \times \PSh(K',\Cat) \to \PSh(K,\Cat) \otimes
\PSh(K',\Cat)$
to
$\Hom_{K \times K'}(-,(k,k'))$,
naturally in $k \in K$ and $k' \in K'$.
\end{lem}

\begin{proof}
On $\ucat\Cat$, the functor $\PSh(-,\Cat)$ is determined by the equivalences
\begin{equation*}
\mapp_{\tprl}\bigl(\PSh(K,\Cat),\mathcal{Y}\bigr) \simeq
\mapp(K,\ucat\mathcal{Y})
\end{equation*}
of restriction along the Yoneda embeddings \eqref{eq:free-univ}, natural in
$K$ and in
$\mathcal{Y} \in \tprl$.
Let
$P\colon \ucat\Cat \to \prl$
be the functor
$K \mapsto \func(K\opcat,\Spc)$
with
$\mapp_{\prl}(P(K),S) \simeq \mapp(K,S)$
naturally in $K$ and in
$S \in \prl$,
by restriction along the Yoneda embeddings
\cite[Thm.~5.1.5.6, Cor.~5.3.6.10]{htt}. It refines to a symmetric monoidal
functor from the cartesian product to the Lurie tensor product, whose
equivalences
$P(K) \otimes P(K') \simeq P(K \times K')$
are compatible with the Yoneda embeddings
\cite[Rem.~4.8.1.8 and the proof of Prop.~4.8.1.3]{ha}. The base change
$- \otimes \Cat\colon \prl \to \tprl$
is left adjoint to the forgetful functor \cite[Cor.~4.2.4.8]{ha} and refines
to a symmetric monoidal functor \cite[Rem.~4.5.3.2]{ha}. So
$P(-) \otimes \Cat$
refines to a symmetric monoidal functor with
$\mapp_{\tprl}(P(K) \otimes \Cat,\mathcal{Y}) \simeq \mapp(K,\ucat\mathcal{Y})$
naturally in $K$ and $\mathcal{Y}$. By the Yoneda lemma, it is equivalent to
$\PSh(-,\Cat)$, compatibly with the functors from $K$. This gives the
refinement and the last claim.
\end{proof}

\begin{lem}[tensor products with presheaves]
\label{lem:presentable-presheaves}
Let $\A$ be a small $(\infty,2)$-category and
$Y \in \tprl$.
\begin{enumerate}
\item The functor
$\PSh(\A,\Cat) \times Y \to \func(\A\opcat,Y)$,
$(W,v) \mapsto W(-) \odot v$,
induces an equivalence
$\PSh(\A,\Cat) \otimes Y \simeq \func(\A\opcat,Y)$
in $\tprl$, for the pointwise tensors of
$\func(\A\opcat,Y)$,
and
\begin{equation*}
\Hom_{\func(\A\opcat,Y)}\bigl(\Hom_{\A}(-,a) \odot v,F\bigr) \simeq
\Hom_{Y}(v,F(a))
\end{equation*}
naturally in
$a \in \A$,
$v \in Y$
and
$F \in \func(\A\opcat,Y)$.
\item Let
$G\colon \func(\A\opcat,Y) \to Z$
be a $1$-morphism of $\tprl$, and let
$G'\colon \A\opcat \times Z \to Y$
be the partial right adjoint of
$(a,v) \mapsto G(\Hom_{\A}(-,a) \odot v)$
(\cref{lem:hybrid-partial-adjoints}). Then the right adjoint of $G$ sends
$z \in Z$
to
$G'(-,z)$.
\item Let
$f\colon \A \to \B$
be a functor to a small $(\infty,2)$-category. Under (1) for $\A$ and $\B$,
the functor
$\Lan_{f} \otimes Y$
sends
$\Hom_{\A}(-,a) \odot v$
to
$\Hom_{\B}(-,fa) \odot v$
naturally in
$a \in \A$
and
$v \in Y$,
and its right adjoint is equivalent to
$(f\opcat)^{\natural}\colon \func(\B\opcat,Y) \to \func(\A\opcat,Y)$.
\end{enumerate}
\end{lem}

\begin{proof}
(1) The equivalence is \cite[Prop.~5.18(1) and its proof]{heine2024weighted}
for the empty collection of diagrams, as Heine's enriched functor
$\infty$-categories are equivalent to the $\func(\A\opcat,Y)$
(\cref{rmk:presentable-closed}). Postcomposition with the adjunction
$- \odot v \dashv \Hom_{Y}(v,-)$,
which is natural in $v$ by \cref{lem:hybrid-partial-adjoints} for
$(v,K) \mapsto K \odot v$,
is an adjunction between $\PSh(\A,\Cat)$ and
$\func(\A\opcat,Y)$,
so by \cref{lem:yoneda}(2)
\begin{equation*}
\Hom_{\func(\A\opcat,Y)}\bigl(\Hom_{\A}(-,a) \odot v,F\bigr) \simeq
\Hom_{\PSh(\A,\Cat)}\bigl(\Hom_{\A}(-,a),\Hom_{Y}(v,F(-))\bigr) \simeq
\Hom_{Y}(v,F(a))
\end{equation*}
naturally in $a$, $v$ and $F$.

(2) For
$F = G^{R}z$,
with $G^{R}$ the right adjoint of $G$, the equivalence of (1) and
\eqref{eq:adjunction-homs} show that
$(a,z) \mapsto (G^{R}z)(a)$
is a partial right adjoint of
$(a,v) \mapsto G(\Hom_{\A}(-,a) \odot v)$,
hence equivalent to $G'$ by the uniqueness in
\cref{lem:hybrid-partial-adjoints}.

(3) As $\Lan_{f}$ is left adjoint to $(f\opcat)^{\natural}$,
$\Lan_{f}\Hom_{\A}(-,a) \simeq \Hom_{\B}(-,fa)$
naturally in $a$, by \cref{lem:yoneda}. So, under (1),
$\Lan_{f} \otimes Y$
sends
$\Hom_{\A}(-,a) \odot v$
to
$\Hom_{\B}(-,fa) \odot v$
naturally in $a$ and $v$, and by the equivalence of (1) for $\B$,
$(a,F) \mapsto F(fa)$
is a partial right adjoint of this functor. So the claim on the right adjoint
follows from (2).
\end{proof}

\begin{rmk}[currying]
\label{rmk:presentable-currying}
Let $K$ and $K'$ be small $\infty$-categories. Let $Y$ be an object of
$\tprl$. Let
$F\colon \PSh(K',\Cat) \to Y$
be a $1$-morphism of $\tprl$. Let
$\tau\colon \PSh(K \times K',\Cat) \to \PSh(K,\Cat) \otimes \PSh(K',\Cat)$
be the equivalence of \cref{lem:presentable-psh-monoidal}. Let
$c\colon \PSh(K \times K',\Cat) \to \func(K\opcat,\PSh(K',\Cat))$
be the equivalence
$d \mapsto (k \mapsto d(k,-))$.
Let
$\varepsilon\colon \PSh(K,\Cat) \otimes Y \to \func(K\opcat,Y)$
be the equivalence of \cref{lem:presentable-presheaves}(1). Then
\begin{equation}
\label{eq:presentable-currying}
\varepsilon\,(\PSh(K,\Cat) \otimes F)\,\tau \simeq F_{\natural}c
\end{equation}
as $1$-morphisms of $\tprl$. Indeed, $F_{\natural}c$ preserves tensors and
small colimits, which are computed pointwise
(\cref{prop:models-weighted-limits}(2)), so
$F_{\natural}c$
is a $1$-morphism of $\tprl$ (\cref{lem:presentable-ahm}). As $F$ is
$\Cat$-linear,
$F_{\natural}c$
sends
$\Hom_{K \times K'}(-,(k,k'))$
to
$\Hom_{K}(-,k) \odot F\Hom_{K'}(-,k')$,
in the notation of \cref{lem:presentable-presheaves}(1), naturally in
$k \in K$
and
$k' \in K'$.
By \cref{lem:presentable-psh-monoidal} and
\cref{lem:presentable-presheaves}(1), the $1$-morphism
$\varepsilon\,(\PSh(K,\Cat) \otimes F)\,\tau$
of $\tprl$ sends
$\Hom_{K \times K'}(-,(k,k'))$
to
$\Hom_{K}(-,k) \odot F\Hom_{K'}(-,k')$
as well, naturally in $k$ and $k'$. So \eqref{eq:presentable-currying} holds
by \eqref{eq:free-univ}.
\end{rmk}

\begin{lem}[$\tprl$ inside $\widehat{\twoCat}$]
\label{lem:presentable-two-category}
Let $\tprl$ be the $\Cat$-module given by the symmetric monoidal functor
$\PSh(-,\Cat)$
of \cref{lem:presentable-psh-monoidal}, so
$K \odot X = \PSh(K,\Cat) \otimes X$
(\cref{rmk:presentable-closed}).
\begin{enumerate}
\item In a larger universe, $\tprl$ is the underlying $\infty$-category of an
$(\infty,2)$-category, the locally full sub-$(\infty,2)$-category of
$\widehat{\twoCat}$
on the objects and the $1$-morphisms of $\tprl$. The hom-$\infty$-categories
of this $(\infty,2)$-category are the
$\ucat\func^{L}_{\Cat}(X,Z)$,
and
\begin{equation*}
\mapp(K \odot X,Z) \simeq \mapp\bigl(K,\ucat\func^{L}_{\Cat}(X,Z)\bigr)
\end{equation*}
naturally in $K \in \Cat$.
\item Under the correspondence of \cref{rmk:presentable-closed}, in a larger
universe, the $(\infty,2)$-category of the $\Cat$-module $\tprl$ is equivalent
to the $(\infty,2)$-category of (1), compatibly with the equivalences of the
underlying $\infty$-categories with $\tprl$.
So for a $\Cat$-module $\mathcal{M}$ with a closed action, every $\Cat$-linear
functor
$\mathcal{M} \to \tprl$
gives a functor of $(\infty,2)$-categories
$\mathcal{M} \to \widehat{\twoCat}$,
and every $\Cat$-linear functor
$\mathcal{M} \to \func(\Delta^{1},\tprl)$,
for the pointwise action of $\Cat$ on
$\func(\Delta^{1},\tprl)$,
gives a functor of $(\infty,2)$-categories
$\Delta^{1} \times \mathcal{M} \to \widehat{\twoCat}$.
\end{enumerate}
\end{lem}

\begin{proof}
(1) Sending a $\Cat$-module to its $\Cat$-enrichment is an equivalence from
$\tprl$ onto a subcategory of
$\ucat\widehat{\twoCat}$
\cite[Thm.~1.2]{heine2023enriched}. The objects and the $1$-morphisms of this
subcategory satisfy the hypotheses of \cref{lem:locally-full-sub}, and the
underlying $\infty$-category of the resulting locally full
sub-$(\infty,2)$-category is this subcategory. Its hom-$\infty$-categories are
the full subcategories of the
$\ucat\func(X,Z)$
on the $\Cat$-linear left adjoints, which are the
$\ucat\func^{L}_{\Cat}(X,Z)$.
The equivalence of the statement is the composite
\begin{equation*}
\mapp(\PSh(K,\Cat) \otimes X,Z) \simeq
\mapp\bigl(\PSh(K,\Cat),\func^{L}_{\Cat}(X,Z)\bigr) \simeq
\mapp\bigl(K,\ucat\func^{L}_{\Cat}(X,Z)\bigr)
\end{equation*}
of the adjunction of the internal hom
$\func^{L}_{\Cat}(X,Z)$
and of \eqref{eq:free-univ}.

(2) Let
$\widehat{\mathcal{W}}$
be the $\infty$-category of modules over $\Cat$
in the symmetric monoidal $\infty$-category of $\infty$-categories with small
colimits and functors preserving small colimits \cite[Cor.~4.8.1.4]{ha}. It
contains $\tprl$ as a full subcategory closed under the tensor product. Let
$G$ be the forgetful functor from
$\widehat{\mathcal{W}}$
to large
$\infty$-categories, which refines to a lax symmetric monoidal functor for
the cartesian product.
Sending a module to its $\Cat$-enrichment is a lax symmetric monoidal functor
$U\colon \widehat{\mathcal{W}} \to \ucat\widehat{\twoCat}$,
in a larger universe, for the cartesian product
(\cref{rmk:presentable-closed}). The functor $U$ has a left
adjoint $Q$ relative to $\finstar$, so $Q$ is symmetric monoidal and the unit
of
$Q \dashv U$
is a symmetric monoidal transformation
\cite[Prop.~4.47(2), Cor.~5.1]{heine2024weighted}.
We will proceed in three steps.
\begin{enumerate}
\item We will show that the restriction of $Q$ to $\ucat\Cat$ is equivalent
to the symmetric monoidal functor $\PSh(-,\Cat)$.
\item We will show that $U$ gives a functor $V$ of $(\infty,2)$-categories
that is equivalent to the inclusion of (1).
\item We will deduce the claims on $\Cat$-linear functors to $\tprl$ and to
$\func(\Delta^{1},\tprl)$.
\end{enumerate}

The underlying $\infty$-category of $U(X)$ is $G(X)$.
So the restriction of $Q$ to
$\ucat\Cat$
and the symmetric monoidal functor $\PSh(-,\Cat)$ are both left adjoint to
$G$ on small $\infty$-categories, relative to $\finstar$ (proof of
\cref{lem:presentable-psh-monoidal}, \cite[Cor.~7.3.2.7]{ha}). Hence they are
equivalent symmetric monoidal functors, and the component at $K$ of the unit
of
$Q \dashv U$
is the Yoneda embedding
$K \to \PSh(K,\Cat)$.

The symmetric monoidal functor $\PSh(-,\Cat)$ makes
$\widehat{\mathcal{W}}$
a
$\Cat$-module, and $\tprl$ is closed under the action. The cartesian product
makes
$\ucat\widehat{\twoCat}$
a $\Cat$-module with
a closed action, in a larger universe, whose $(\infty,2)$-category is
$\widehat{\twoCat}$, as
$\mapp(K \times \A,\B) \simeq \mapp(K,\ucat\func(\A,\B))$
naturally in $K$. The restriction of the symmetric monoidal functor $Q$ to
$\ucat\Cat$ is equivalent to $\PSh(-,\Cat)$ as a symmetric monoidal functor,
so $Q$ refines to a $\Cat$-linear functor (\cref{rmk:presentable-closed}).
Hence its right adjoint $U$ refines to a map of
$\infty$-operads over
$\mathrm{LM}^{\otimes}$
\cite[Def.~4.2.1.12, Def.~4.2.1.19]{ha} between the $\infty$-operads of the two
$\Cat$-modules, over the identity of $\Cat$ \cite[Cor.~7.3.2.7]{ha}. Its
structure maps are the functors
$K \times U(X) \to U(K \odot X)$
that send $(k,x)$ to the image of
$(\Hom_{K}(-,k),x)$,
by the description of the unit of
$Q \dashv U$.
Such maps of $\infty$-operads give functors of $(\infty,2)$-categories
\cite[Thm.~1.7]{heine2023enriched}, in a larger universe.

Let $V$ be the functor of $(\infty,2)$-categories that the restriction of $U$
to $\tprl$ gives, from the $(\infty,2)$-category of the $\Cat$-module
$\tprl$ to $\widehat{\twoCat}$.
The functor of $\infty$-categories underlying $V$ is the
inclusion of (1). On hom-$\infty$-categories, $V$ gives the functors
$\ucat\func^{L}_{\Cat}(X,Z) \to \ucat\func(X,Z)$
that correspond, under the equivalence of (1), to precomposition with the
structure maps. These functors are equivalent to the inclusions by
\eqref{eq:free-univ}. So $V$ is a locally full inclusion on the objects and
the $1$-morphisms of $\tprl$, hence equivalent to the inclusion of the
$(\infty,2)$-category of (1) (\cref{lem:locally-full-sub}).

$\Cat$-linear functors between $\Cat$-modules with closed actions give
functors of $(\infty,2)$-categories, and their transformations give natural
transformations \cite[Thm.~1.7, Cor.~8.17]{heine2023enriched}, in a larger
universe. So a $\Cat$-linear functor
$\mathcal{M} \to \tprl$
gives, composed with $V$, a functor of $(\infty,2)$-categories
$\mathcal{M} \to \widehat{\twoCat}$.
A
$\Cat$-linear functor
$\mathcal{M} \to \func(\Delta^{1},\tprl)$
corresponds to a transformation between two $\Cat$-linear functors
$\mathcal{M} \to \tprl$,
so it gives a natural transformation between two functors of
$(\infty,2)$-categories
$\mathcal{M} \to \widehat{\twoCat}$,
i.e.\ a functor
$\Delta^{1} \times \mathcal{M} \to \widehat{\twoCat}$.
\end{proof}

\subsubsection*{Base change monoidal structures}
Let $\A$ be a small $(\infty,2)$-category. Finite products and small colimits
in
$\PSh(\A,\Cat)$
are computed pointwise (\cref{prop:models-weighted-limits}(1), (2)). As the
cartesian product of $\Cat$ preserves small colimits in each variable, the
cartesian product of
$\PSh(\A,\Cat)$
preserves small colimits in each variable. For a functor
$u\colon \A' \to \A$
of small $(\infty,2)$-categories, the restriction
$(u\opcat)^{\natural}\colon \PSh(\A,\Cat) \to \PSh(\A',\Cat)$
preserves finite products and small colimits
(\cref{prop:models-weighted-limits}(2)). So the cartesian products and the
restrictions form a functor from $\twoCat\opcat$ to
$\mathrm{CAlg}(\prl)$
\cite[Cor.~2.4.1.9, Rem.~4.8.1.9]{ha}. As $\mathrm{pt}$ is terminal in $\twoCat$
and
$(\PSh(\mathrm{pt},\Cat),\times) \simeq (\Cat,\times)$,
the functor from $\twoCat\opcat$ to
$\mathrm{CAlg}(\prl)$
lifts to a functor
\begin{equation*}
\twoCat\opcat \longrightarrow \mathrm{CAlg}(\prl)_{\Cat/} \simeq
\mathrm{CAlg}(\tprl) \ , \qquad \A \longmapsto (\PSh(\A,\Cat),\times) \ ,
\end{equation*}
\cite[Cor.~3.4.1.7]{ha}. For
$K \in \Cat$,
let
$\underline{K} \in \PSh(\A,\Cat)$
be the constant presheaf with value $K$. The $\Cat$-action of
$(\PSh(\A,\Cat),\times)$
is induced by the restriction along
$\A \to \mathrm{pt}$,
which sends $K$ to $\underline{K}$.
So the tensors of
$(\PSh(\A,\Cat),\times)$
by objects of $\Cat$ are computed pointwise
(\cref{prop:models-weighted-limits}(2)), and
$(\PSh(\A,\Cat),\times)$
refines the object
$\PSh(\A,\Cat)$
of $\tprl$ in \eqref{eq:free-univ}.

\begin{defi}
\label{def:base-change-monoidal}
Let $(\B,\otimes)$ be a commutative algebra of $\tprl$ and $\A$ a small
$(\infty,2)$-category. The \emph{base change monoidal structure} on
$\func(\A\opcat,\B)$
is the commutative algebra
\begin{equation}
\label{eq:base-change-monoidal}
(\func(\A\opcat,\B),\otimes) := (\PSh(\A,\Cat),\times) \otimes (\B,\otimes)
\end{equation}
of $\tprl$ \cite[Ex.~3.2.4.4]{ha}, with underlying object
$\PSh(\A,\Cat) \otimes \B \simeq \func(\A\opcat,\B)$
(\cref{lem:presentable-presheaves}(1)). As $(\Cat,\times)$ is the unit of
$\mathrm{CAlg}(\tprl)$,
$(\func(\A\opcat,\Cat),\otimes) \simeq (\PSh(\A,\Cat),\times)$
and
$(\func(\mathrm{pt},\B),\otimes) \simeq (\B,\otimes)$
in
$\mathrm{CAlg}(\tprl)$.
\end{defi}

\begin{lem}[base change monoidal structures]
\label{lem:base-change-monoidal}
Give the
$\func(\A\opcat,\B)$,
for small $(\infty,2)$-categories $\A$ and commutative algebras
$(\B,\otimes)$
of $\tprl$, the base change monoidal structures.
\begin{enumerate}
\item The base change monoidal structures form a functor
\begin{equation*}
\twoCat\opcat \times \mathrm{CAlg}(\tprl) \longrightarrow
\mathrm{CAlg}(\tprl) \ , \qquad
\bigl(\A,(\B,\otimes)\bigr) \longmapsto (\func(\A\opcat,\B),\otimes) \ ,
\end{equation*}
whose value at a functor
$u\colon \A' \to \A$
and a $1$-morphism
$F\colon (\B,\otimes) \to (\B',\otimes)$
refines
$F_{\natural}(u\opcat)^{\natural}\colon \func(\A\opcat,\B) \to
\func((\A')\opcat,\B')$.
\item For small $(\infty,2)$-categories $\A'$ and $\A$, the equivalence
$\func((\A')\opcat,\func(\A\opcat,\B)) \simeq
\func((\A' \times \A)\opcat,\B)$
refines to an equivalence in
$\mathrm{CAlg}(\tprl)$,
naturally in $\A'$ and $\A$.
\item Let $\A$ be a small $\infty$-category, and let
$P_{\A}(\B)$
be the pointwise symmetric monoidal $\infty$-category
$\func(\A\opcat,\ucat\B)$
of \cite[Rem.~2.1.3.4]{ha}, a functor of $\A$ through the restrictions and of
$(\B,\otimes)$ through the postcompositions. Then the equivalence
$\ucat\func(\A\opcat,\B) \simeq \func(\A\opcat,\ucat\B)$
(see the proof of \eqref{eq:prelim-end}) refines to an equivalence of
symmetric monoidal $\infty$-categories
\begin{equation*}
(\ucat\func(\A\opcat,\B),\otimes) \simeq P_{\A}(\B) \ ,
\end{equation*}
natural in $\A$ and $(\B,\otimes)$, with (1) as the functoriality of the
left-hand side. In particular, there is a functor
$\varepsilon_{\A}$
from $\A\opcat$ to the $\infty$-category of symmetric monoidal functors
$(\ucat\func(\A\opcat,\B),\otimes) \to (\ucat\B,\otimes)$
\cite[Def.~2.1.3.7]{ha} whose underlying functor
$\A\opcat \times \ucat\func(\A\opcat,\B) \to \ucat\B$
is equivalent to the evaluation. For a functor
$u\colon \A' \to \A$
of small $\infty$-categories,
$\varepsilon_{\A'}(-) \circ (u\opcat)^{\natural} \simeq
\varepsilon_{\A}(u(-))$,
for the symmetric monoidal structure on
$(u\opcat)^{\natural}$
given by (1). So
$(x \otimes y)(a) \simeq x(a) \otimes y(a)$
and
$\mathbb{1}(a) \simeq \mathbb{1}$,
naturally in $x$, $y$ and $a$.
\item Let $\A$ be a small $\infty$-category and
$\mathcal{O}^{\otimes}$
an
$\infty$-operad. The functors
$\Alg_{\mathcal{O}}(\varepsilon_{\A}(a))$
induce an equivalence
\begin{equation*}
\Alg_{\mathcal{O}}\bigl(\ucat\func(\A\opcat,\B),\otimes\bigr) \simeq
\func\bigl(\A\opcat,\Alg_{\mathcal{O}}(\ucat\B)\bigr) \ ,
\end{equation*}
natural in $\A$ and $(\B,\otimes)$.
\end{enumerate}
\end{lem}

\begin{proof}
The essential inputs are three citations. Tensor products of commutative
algebras are coproducts \cite[Prop.~3.2.4.7]{ha}, which gives (2). With the
universal property of coproducts, the uniqueness of cartesian symmetric
monoidal structures \cite[Cor.~2.4.1.8]{ha} identifies the base change
monoidal structures with the pointwise tensor products of
\cite[Rem.~2.1.3.4]{ha} on underlying $\infty$-categories, which is the
equivalence of (3). Evaluations refine to symmetric monoidal functors for
pointwise tensor products, and algebras for pointwise tensor products are
functors to algebras
\cite[Rem.~2.1.3.4]{ha}, which gives the rest of (3), and (4).

(1) We take for the functor of (1) the composite of the functor
$(\A,(\B,\otimes)) \mapsto ((\PSh(\A,\Cat),\times),(\B,\otimes))$
with the tensor product of
$\mathrm{CAlg}(\tprl)$.
For
$u\colon \A' \to \A$
and
$F\colon (\B,\otimes) \to (\B',\otimes)$,
the value at $(u,F)$ refines
$F_{\natural}(u\opcat)^{\natural}$,
as the equivalences of \cref{lem:presentable-presheaves}(1) are induced by the
functors
$(W,v) \mapsto W(-) \odot v$,
and
$W(u(-)) \odot F(v) \simeq F(W(u(-)) \odot v)$.

(2) Let
$\theta\colon (\PSh(\A',\Cat),\times) \otimes (\PSh(\A,\Cat),\times) \to
(\PSh(\A' \times \A,\Cat),\times)$
be the $1$-morphism of
$\mathrm{CAlg}(\tprl)$
induced by the restrictions along the projections, as tensor products of
commutative algebras are coproducts \cite[Prop.~3.2.4.7]{ha}. The
$1$-morphism $\theta$ is natural in $\A'$ and $\A$. Let
$j\colon \A' \times \A \to \PSh(\A',\Cat) \otimes \PSh(\A,\Cat)$
be the functor
$(a',a) \mapsto \Hom_{\A'}(-,a') \otimes \Hom_{\A}(-,a)$.
By adjunction and \eqref{eq:free-univ}, restriction along $j$ and along the
Yoneda embedding of
$\A' \times \A$
identify the $1$-morphisms of $\tprl$ out of
$\PSh(\A',\Cat) \otimes \PSh(\A,\Cat)$
and out of
$\PSh(\A' \times \A,\Cat)$
with the functors out of
$\A' \times \A$.
The composite of $j$ and the underlying $1$-morphism of $\theta$ is
equivalent to the Yoneda embedding of $\A' \times \A$, as
$\Hom_{\A'}(-,a') \times \Hom_{\A}(-,a) \simeq
\Hom_{\A' \times \A}(-,(a',a))$
naturally in $a'$ and $a$. So the underlying $1$-morphism of $\theta$ is an
equivalence, and $\theta$ is an equivalence, as the forgetful functor of
commutative algebras is conservative \cite[Lemma~3.2.2.6]{ha}. Let
$\theta_{\B}\colon (\func((\A')\opcat,\func(\A\opcat,\B)),\otimes) \to
(\func((\A' \times \A)\opcat,\B),\otimes)$
be the composite of the associativity equivalence of the tensor product of
$\mathrm{CAlg}(\tprl)$
and
$\theta \otimes (\B,\otimes)$,
an equivalence natural in $\A'$ and $\A$. Under
\cref{lem:presentable-presheaves}(1), the underlying $1$-morphism of
$\theta_{\B}$
and the equivalence of (2) both send
$\Hom_{\A'}(-,a') \odot (\Hom_{\A}(-,a) \odot v)$
to
$\Hom_{\A' \times \A}(-,(a',a)) \odot v$,
naturally in $a'$, $a$ and
$v \in \B$.
So $\theta_{\B}$ refines the equivalence of (2).

(3) and (4) We will proceed in three steps.
\begin{enumerate}
\item We will refine $P_{\A}(\B)$ to a commutative algebra of $\tprl$.
\item For $\B = \Cat$, we will construct an equivalence $\Psi_{\A}$ from
$(\PSh(\A,\Cat),\times)$
to $P_{\A}(\Cat)$, as both are cartesian.
\item For general $\B$, we will deduce an equivalence $\Phi_{\A}$ from
$(\func(\A\opcat,\B),\otimes)$
to $P_{\A}(\B)$, whose underlying symmetric monoidal functor will be the
equivalence of (3).
\end{enumerate}
The rest of (3), and (4), will then follow from \cite[Rem.~2.1.3.4]{ha}.

Small colimits in
$\func(\A\opcat,\ucat\B)$
are computed pointwise \cite[Cor.~5.1.2.3]{htt}. So the tensor product of
$P_{\A}(\B)$
preserves small colimits in each variable, and the restrictions and the
postcompositions with $1$-morphisms of
$\mathrm{CAlg}(\tprl)$
preserve small colimits. Hence $P_{\A}(\B)$ is a commutative algebra of
$\prl$, naturally in $\A$ and $(\B,\otimes)$ \cite[Rem.~4.8.1.9]{ha}. Let
$\eta\colon (\Cat,\times) \to (\B,\otimes)$
be the $1$-morphism of
$\mathrm{CAlg}(\tprl)$
from the initial object
$(\Cat,\times)$,
which sends $K$ to
$K \odot \mathbb{1}$.
Let
$c\colon (\ucat\B,\otimes) \to P_{\A}(\B)$
be the restriction along
$\A \to \mathrm{pt}$,
which sends $v$ to the constant presheaf $\underline{v}$. The composite
$c \circ \ucat\eta$
makes $P_{\A}(\B)$ an object of
$\mathrm{CAlg}(\prl)_{\Cat/} \simeq \mathrm{CAlg}(\tprl)$
\cite[Cor.~3.4.1.7]{ha}, naturally in $\A$ and $(\B,\otimes)$, and $c$ a
$1$-morphism of
$\mathrm{CAlg}(\tprl)$.
For
$u\colon \A' \to \A$,
let
$R'_{u}\colon P_{\A}(\B) \to P_{\A'}(\B)$
be the value at $u$ and the identity, a $1$-morphism of
$\mathrm{CAlg}(\tprl)$
that refines
$(u\opcat)^{\natural}$.

First let
$\B = \Cat$.
The pointwise cartesian product exhibits products in
$\func(\A\opcat,\ucat\Cat) \simeq \ucat\PSh(\A,\Cat)$
(see the proof of \eqref{eq:prelim-end}), and the unit of
$P_{\A}(\Cat)$
is a terminal object. So $P_{\A}(\Cat)$ and the underlying symmetric monoidal
$\infty$-category of
$(\PSh(\A,\Cat),\times)$
are cartesian \cite[Def.~2.4.0.1]{ha}, and the symmetric monoidal functors
from
$(\ucat\Cat,\times)$
that make $P_{\A}(\Cat)$ and
$(\PSh(\A,\Cat),\times)$
objects of
$\mathrm{CAlg}(\prl)_{\Cat/}$
both have the underlying functor
$K \mapsto \underline{K}$.
Let
$\Psi_{\A}\colon (\PSh(\A,\Cat),\times) \to P_{\A}(\Cat)$
be the refinement of the identity of
$\ucat\PSh(\A,\Cat)$
to an equivalence in
$\mathrm{CAlg}(\prl)_{\Cat/} \simeq \mathrm{CAlg}(\tprl)$,
natural in $\A$, which exists by \cite[Cor.~2.4.1.8, Cor.~2.4.1.9,
Rem.~4.8.1.9]{ha}, as both sides are cartesian and functorial in $\A$ through
the restrictions.

Now let $\B$ be general. Let
$G\colon P_{\A}(\Cat) \to P_{\A}(\B)$
be the postcomposition with $\eta$, a $1$-morphism of
$\mathrm{CAlg}(\tprl)$
natural in $\A$ and $(\B,\otimes)$. Let
$\Phi_{\A}\colon (\func(\A\opcat,\B),\otimes) \to P_{\A}(\B)$
be the $1$-morphism of
$\mathrm{CAlg}(\tprl)$
induced by
$G\Psi_{\A}$
and $c$, as tensor products of commutative algebras are coproducts
\cite[Prop.~3.2.4.7]{ha}; so $\Phi_{\A}$ is natural in $\A$ and
$(\B,\otimes)$. The underlying $1$-morphism of $\Phi_{\A}$ is induced by
$(W,v) \mapsto GW \otimes c(v) \simeq W(-) \odot v$,
as
$K \odot v \simeq \eta(K) \otimes v$.
So the underlying $1$-morphism of $\Phi_{\A}$ is equivalent to the
equivalence of \cref{lem:presentable-presheaves}(1), and $\Phi_{\A}$ is an
equivalence, as the forgetful functor of commutative algebras is conservative
\cite[Lemma~3.2.2.6]{ha}. Hence the underlying symmetric monoidal functor
$\ucat\Phi_{\A}$
of $\Phi_{\A}$ is an equivalence that refines the equivalence
$\ucat\func(\A\opcat,\B) \simeq \func(\A\opcat,\ucat\B)$,
naturally in $\A$ and $(\B,\otimes)$, which gives the equivalence of (3).

For the rest of (3), let $e_{\A}$ be the functor from $\A\opcat$ to the lax
symmetric monoidal functors from $P_{\A}(\B)$ to
$(\ucat\B,\otimes)$
that corresponds to the identity of $P_{\A}(\B)$, an algebra over the
$\infty$-operad of $P_{\A}(\B)$, under \cite[Rem.~2.1.3.4]{ha}. The values of
$e_{\A}$ are symmetric monoidal, as the tensor products of $P_{\A}(\B)$ are
computed pointwise, and the underlying functor
$\A\opcat \times \func(\A\opcat,\ucat\B) \to \ucat\B$
of $e_{\A}$ is the evaluation \cite[Rem.~2.1.3.4]{ha}. Let $\varepsilon_{\A}$
be the functor
$a \mapsto e_{\A}(a) \circ \ucat\Phi_{\A}$.
For
$u\colon \A' \to \A$,
the equivalences of \cite[Rem.~2.1.3.4]{ha} are natural in the
$\infty$-operad and in the restriction along
$u\opcat$,
so
$e_{\A'}(-) \circ \ucat R'_{u} \simeq e_{\A}(u(-))$.
The naturality of $\Phi_{\A}$ in $\A$ gives
$R'_{u} \circ \Phi_{\A} \simeq \Phi_{\A'} \circ (u\opcat)^{\natural}$
in
$\mathrm{CAlg}(\tprl)$,
for the refinement of
$(u\opcat)^{\natural}$
given by (1). Hence
$\varepsilon_{\A'}(-) \circ (u\opcat)^{\natural} \simeq
\varepsilon_{\A}(u(-))$.
The last claim of (3) follows from the symmetric monoidal structures of the
$\varepsilon_{\A}(a)$, which are natural in $a$. Finally, the functors
$\Alg_{\mathcal{O}}(e_{\A}(a))$
induce an equivalence
$\Alg_{\mathcal{O}}(P_{\A}(\B)) \simeq
\func(\A\opcat,\Alg_{\mathcal{O}}(\ucat\B))$,
natural in $\A$ and $(\B,\otimes)$ \cite[Rem.~2.1.3.4]{ha}. Precomposing
with the equivalence
$\Alg_{\mathcal{O}}(\ucat\Phi_{\A})$,
which is natural in $\A$ and $(\B,\otimes)$, gives (4), as
$\Alg_{\mathcal{O}}(\varepsilon_{\A}(a)) \simeq
\Alg_{\mathcal{O}}(e_{\A}(a)) \circ \Alg_{\mathcal{O}}(\ucat\Phi_{\A})$.
\end{proof}

\subsubsection*{Algebras}
For
$\D \in \mathrm{CAlg}(\tprl)$
and a small $(\infty,2)$-category $K$, we give
$\func(K,\D)$
the base change monoidal structure for
$\A = K\opcat$.
Precomposing the functor of \cref{lem:base-change-monoidal}(1) at $\D$ with
the involution $(-)\opcat$ of $\twoCat$ gives a functor
\begin{equation*}
\twoCat\opcat \longrightarrow \mathrm{CAlg}(\tprl) \ , \qquad
K \longmapsto (\func(K,\D),\otimes) \ ,
\end{equation*}
whose value at a functor
$u\colon K' \to K$
refines
$u^{\natural}$.
We write
$K \mapsto (\ucat\func(K,\D),\otimes)$
for its composite with the functor
$\mathrm{CAlg}(\tprl) \simeq \mathrm{CAlg}(\prl)_{\Cat/} \to
\mathrm{CAlg}(\ucat\widehat{\Cat})$
to underlying symmetric monoidal $\infty$-categories
\cite[Rem.~4.8.1.9]{ha}.

\begin{defi}
\label{def:calg}
Let
$\D \in \mathrm{CAlg}(\tprl)$
and let
$\mathcal{O}^{\otimes}$
be an $\infty$-operad \cite[Def.~2.1.1.10]{ha}. The
\emph{$(\infty,2)$-category of $\mathcal{O}$-algebras} in $\D$ is an
$(\infty,2)$-category
$\Alg_{\mathcal{O}}(\D)$
with an equivalence
\begin{equation}
\label{eq:calg-yoneda}
\ucat\func\bigl(-,\Alg_{\mathcal{O}}(\D)\bigr) \simeq
\Alg_{\mathcal{O}}\bigl(\ucat\func(-,\D),\otimes\bigr)
\end{equation}
of functors from
$\twoCat\opcat$
to
$\ucat\widehat{\Cat}$,
where the right-hand side denotes the composite of the functor
$K \mapsto (\ucat\func(K,\D),\otimes)$
and the functor
$\Alg_{\mathcal{O}}\colon \mathrm{CAlg}(\ucat\widehat{\Cat}) \to
\ucat\widehat{\Cat}$
that sends a symmetric monoidal $\infty$-category to its $\infty$-category of
$\mathcal{O}$-algebras \cite[Def.~2.1.2.7]{ha}. For the commutative
$\infty$-operad
$\mathrm{Fin}_{*}$,
we write
$\mathrm{CAlg}(\D) := \Alg_{\mathrm{Fin}_{*}}(\D)$,
call its objects \emph{commutative algebras} in $\D$, and write
$\fgt{(-)}\colon \mathrm{CAlg}(\D) \to \D$
for the functor whose postcompositions
$\ucat\func(K,\mathrm{CAlg}(\D)) \to \ucat\func(K,\D)$
correspond under \eqref{eq:calg-yoneda} to the forgetful functors
$\mathrm{CAlg}(\ucat\func(K,\D),\otimes) \to \ucat\func(K,\D)$,
as natural transformations of functors from
$\twoCat\opcat$
to
$\ucat\widehat{\Cat}$.
For a commutative algebra or a $1$-morphism $R$ of $\mathrm{CAlg}(\D)$,
we write $R$ also for $\fgt{R}$ where an object or a $1$-morphism of $\D$ is
meant, and we write $\fgt{R}$ only where $R$ and $\fgt{R}$ are compared.
\end{defi}

By the Yoneda lemma, \eqref{eq:calg-yoneda} determines
$\Alg_{\mathcal{O}}(\D)$
up to equivalence, already through the spaces
$\mapp(K,\Alg_{\mathcal{O}}(\D))$
for small $K$, as every $(\infty,2)$-category $X$ is the colimit of the small
$(\infty,2)$-categories over $X$. Likewise, the Yoneda lemma gives the functor
$\fgt{(-)}$,
unique up to equivalence.

For existence of
$\Alg_{\mathcal{O}}(\D)$,
we pass to a larger universe.
Let $\Phi$ be the functor
$K \mapsto \Alg_{\mathcal{O}}(\ucat\func(K,\D),\otimes)^{\simeq}$
from
$\twoCat\opcat$
to large spaces, the composite of the right-hand side of
\eqref{eq:calg-yoneda} and
$(-)^{\simeq}$.
For a symmetric
monoidal $\infty$-category $C$, the space
$\Alg_{\mathcal{O}}(C)^{\simeq}$
is equivalent to the space of symmetric monoidal functors
$\mathrm{Env}(\mathcal{O}) \to C$
out of the symmetric monoidal envelope of
$\mathcal{O}^{\otimes}$
\cite[Constr.~2.2.4.1, Prop.~2.2.4.9]{ha}, a mapping space of
$\mathrm{CAlg}(\ucat\widehat{\Cat})$.
The forgetful functor
$\mathrm{CAlg}(\ucat\widehat{\Cat}) \to \ucat\widehat{\Cat}$
detects limits \cite[Cor.~3.2.2.5]{ha}, and the functor
$K \mapsto \ucat\func(K,\D)$
takes colimits of small $(\infty,2)$-categories to limits, $\func(-,\D)$ and
$\ucat$ being right adjoints. So the functor
$K \mapsto (\ucat\func(K,\D),\otimes)$
to
$\mathrm{CAlg}(\ucat\widehat{\Cat})$
takes colimits to limits, and $\Phi$ takes colimits to limits. By
\cref{prop:models-large-representable}, $\Phi$ is represented by a large
$(\infty,2)$-category
$\Alg_{\mathcal{O}}(\D)$.
Then \eqref{eq:calg-yoneda} follows by the Yoneda lemma in the variable
$J \in \Cat$
from the equivalences
\begin{align*}
\mapp\bigl(J,\ucat\func(K,\Alg_{\mathcal{O}}(\D))\bigr)
&\simeq \mapp\bigl(J \times K,\Alg_{\mathcal{O}}(\D)\bigr) \\
&\simeq \Alg_{\mathcal{O}}\bigl(\ucat\func(J \times K,\D),\otimes\bigr)^{\simeq}
\\
&\simeq \func\bigl(J,\Alg_{\mathcal{O}}(\ucat\func(K,\D),\otimes)\bigr)^{\simeq}
\end{align*}
of functors of $(J,K)$ from
$\Cat\opcat \times \twoCat\opcat$
to large spaces, the last equivalence by \cref{lem:base-change-monoidal}(2) for
$J\opcat$ and $K\opcat$ and by \cref{lem:base-change-monoidal}(4) for
$J\opcat$ and
$(\func(K,\D),\otimes)$.

\begin{lem}
\label{lem:calg}
Let
$\D \in \mathrm{CAlg}(\tprl)$
and let
$\mathcal{O}^{\otimes}$
be an $\infty$-operad.
\begin{enumerate}
\item
$\ucat\Alg_{\mathcal{O}}(\D) \simeq \Alg_{\mathcal{O}}(\ucat\D)$.
\item A $1$-morphism
$F\colon \D \to \E$
of
$\mathrm{CAlg}(\tprl)$
induces a functor
$\Alg_{\mathcal{O}}(F)\colon \Alg_{\mathcal{O}}(\D) \to
\Alg_{\mathcal{O}}(\E)$
with
$\Alg_{\mathcal{O}}(F)_{\natural} \simeq \Alg_{\mathcal{O}}(F_{\natural})$
under \eqref{eq:calg-yoneda} for every small $(\infty,2)$-category $K$, where
$F_{\natural}\colon (\ucat\func(K,\D),\otimes) \to (\ucat\func(K,\E),\otimes)$
has the symmetric monoidal structure of
\cref{lem:base-change-monoidal}(1).
\end{enumerate}
\end{lem}

\begin{proof}
(1) The claim is \eqref{eq:calg-yoneda} for
$K = \Delta^{0}$,
as
$(\func(\Delta^{0},\D),\otimes) \simeq (\D,\otimes)$
(\cref{def:base-change-monoidal}).

(2) By \cref{lem:base-change-monoidal}(1), the $F_{\natural}$ form a natural
transformation of functors from $\twoCat\opcat$ to symmetric monoidal
$\infty$-categories. Applying $\Alg_{\mathcal{O}}$ to this natural
transformation, \eqref{eq:calg-yoneda} and the Yoneda lemma give
$\Alg_{\mathcal{O}}(F)$.
\end{proof}

\begin{lem}[presheaves of commutative algebras]
\label{lem:presheaves-calg}
Let $(\B,\otimes)$ be a commutative algebra of $\tprl$ and $\A$ a small
$\infty$-category. There is an equivalence of $(\infty,2)$-categories
\begin{equation*}
\mathrm{CAlg}(\func(\A\opcat,\B),\otimes) \simeq
\func(\A\opcat,\mathrm{CAlg}(\B))
\end{equation*}
compatible with the forgetful functors to
$\func(\A\opcat,\B)$.
For
$u\colon \A' \to \A$,
let $R_{u}$ be the value of \cref{lem:base-change-monoidal}(1) at $u$ and the
identity. Then the equivalences for $\A$ and $\A'$ identify
$\mathrm{CAlg}(R_{u})$
(\cref{lem:calg}(2)) with the restriction along $u\opcat$. On underlying
$\infty$-categories,
$\mathrm{CAlg}(\ucat\func(\A\opcat,\B),\otimes) \simeq
\func(\A\opcat,\mathrm{CAlg}(\ucat\B))$.
\end{lem}

\begin{proof}
For a small $(\infty,2)$-category $K$, \eqref{eq:calg-yoneda} for
$(\func(\A\opcat,\B),\otimes)$
and $K$, \cref{lem:base-change-monoidal}(2) for $K\opcat$ and $\A$, and
\eqref{eq:calg-yoneda} for $(\B,\otimes)$ and
$K \times \A\opcat$
give equivalences
\begin{equation*}
\ucat\func\bigl(K,\mathrm{CAlg}(\func(\A\opcat,\B),\otimes)\bigr) \simeq
\mathrm{CAlg}\bigl(\ucat\func(K \times \A\opcat,\B),\otimes\bigr) \simeq
\ucat\func\bigl(K,\func(\A\opcat,\mathrm{CAlg}(\B))\bigr) \ ,
\end{equation*}
natural in $K$ and $\A$ (\cref{lem:calg}(2)) and compatible with the
forgetful functors to
$\ucat\func(K \times \A\opcat,\B)$.
So the Yoneda lemma gives an equivalence of $(\infty,2)$-categories
compatible with the forgetful functors, and the naturality in $\A$ gives the
claim on the restrictions, as
$\mathrm{CAlg}(R_{u})_{\natural} \simeq \mathrm{CAlg}((R_{u})_{\natural})$
under \eqref{eq:calg-yoneda} (\cref{lem:calg}(2)). The claim on underlying
$\infty$-categories follows by \cref{lem:calg}(1), as
$\ucat\func(\A\opcat,-) \simeq \func(\A\opcat,\ucat-)$
(see the proof of \eqref{eq:prelim-end}).
\end{proof}

\begin{lem}
\label{lem:calg-presentable}
Let
$\D \in \mathrm{CAlg}(\tprl)$,
with unit $\mathbb{1}$, and let $\mathrm{Sym}$ be left adjoint to
$\fgt{(-)}\colon \mathrm{CAlg}(\ucat\D) \to \ucat\D$
\cite[Ex.~3.1.3.14]{ha}.
\begin{enumerate}
\item There is a cotensoring $ (-)^{-} $ of $\mathrm{CAlg}(\D)$
over $\Cat$, which is preserved by $\fgt{(-)}$.
\item There is a tensoring $ \odot $ of $\mathrm{CAlg}(\D)$ over $\Cat$,
and the tensoring exhibits $ \mathrm{CAlg}(\D) $ as an object of $ \tprl $.
\item For $K \in \Cat$ and $x \in \D$, there is an equivalence
\begin{equation*}
K \odot \mathrm{Sym}(x) \simeq \mathrm{Sym}\bigl(K \odot x\bigr) \ .
\end{equation*}
\item Let
$L\colon \D \to \E$
be a $1$-morphism of
$\mathrm{CAlg}(\tprl)$,
with right adjoint $\iota$ in $\widehat{\twoCat}$. Then
$\mathrm{CAlg}(L)$
(\cref{lem:calg}(2)) determines a $1$-morphism of $\tprl$, which
we still denote by $ \mathrm{CAlg}(L) $.
The right adjoint $G$ of $\mathrm{CAlg}(L)$ in
$\widehat{\twoCat}$ can be described by the equivalences
$G_{\natural} \simeq \mathrm{CAlg}(\iota_{\natural})$
under \eqref{eq:calg-yoneda} naturally in small $(\infty,2)$-categories $K$,
where $\iota_{\natural}$ has the lax symmetric monoidal structure
as the right adjoint of the symmetric monoidal functor
$L_{\natural}$ (\cite[Cor.~7.3.2.7]{ha}). In particular
$\ucat G \simeq \mathrm{CAlg}(\iota)$.
\end{enumerate}
\end{lem}

\begin{rmk}
The formula in (3) determines the tensoring of $ \mathrm{CAlg}(\D) $
over $ \Cat $. Indeed,
every
$R \in \mathrm{CAlg}(\D)$
is the colimit of a simplicial object $R_{\bullet}$ with terms of
the form
$\mathrm{Sym}(x_{n})$,
and then
$K \odot R $ is equivalent to
the colimit of $ K \odot R_{\bullet}$,
with terms
$\mathrm{Sym}(K \odot x_{n})$.
\end{rmk}

\begin{proof}
(1) Let $K \in \Cat$ and let $\A$ be an $(\infty,2)$-category. A functor
$\varphi\colon \mathsf{C}_{K} \to \A$
amounts to objects $\varphi(0)$ and $\varphi(1)$ with a functor
$\varphi_{01}\colon K \to \Hom_{\A}(\varphi(0),\varphi(1))$.
For a second one $\psi$, the fibre of
\begin{equation*}
\mapp(\varphi,\psi) \longrightarrow \mapp\bigl(\varphi(0),\psi(0)\bigr) \times
\mapp\bigl(\varphi(1),\psi(1)\bigr)
\end{equation*}
over $(u,v)$ is the space of equivalences
$v_{\natural}\varphi_{01} \simeq u^{\natural}\psi_{01}$
in
$\func(K,\Hom_{\A}(\varphi(0),\psi(1)))$,
by \eqref{eq:prelim-end} for
$\func(\Delta^{1},\A)$,
as
$\mapp(\Delta^{1},\func(\mathsf{C}_{K},\A)) \simeq
\mapp(\mathsf{C}_{K},\func(\Delta^{1},\A))$.
So $\psi_{01}$ exhibits $\psi(0)$, through
$u \mapsto u^{\natural}\psi_{01}$,
as representing the functor
\begin{equation*}
x \longmapsto \func\bigl(K,\Hom_{\A}(x,\psi(1))\bigr)^{\simeq}
\end{equation*}
if and only if the evaluation $\mathrm{ev}_{1}$ at $1$ induces equivalences
$\mapp(\varphi,\psi) \simeq \mapp(\varphi(1),\psi(1))$
for all $\varphi$. Hence such representing objects for all objects of $\A$
amount to a right adjoint of
$\mathrm{ev}_{1}\colon \ucat\func(\mathsf{C}_{K},\A) \to \ucat\A$
with invertible counit \cite[Prop.~5.2.4.2]{htt}.

For $\A = \D$, the cotensors (\cref{prop:presentable}(1)) thus give a right
adjoint $\tau$ of $\mathrm{ev}_{1}$, which sends $s$ to $s^{K}$ and $s$ with
the universal functor
$\lambda_{s}\colon K \to \Hom_{\D}(s^{K},s)$.
As $\mathrm{ev}_{1}$ refines to a symmetric monoidal functor for the base
change monoidal structures (\cref{lem:base-change-monoidal}(1)),
$\mathrm{CAlg}(\mathrm{ev}_{1})$
has the right adjoint
$\mathrm{CAlg}(\tau)$
\cite[Cor.~7.3.2.7, Rem.~7.3.2.13]{ha}, with invertible counit,
as $\fgt{(-)}$ is
conservative \cite[Lemma~3.2.2.6]{ha}; and \eqref{eq:calg-yoneda} for
$\mathsf{C}_{K}$ and $\Delta^{0}$ identifies
$\mathrm{CAlg}(\mathrm{ev}_{1})$
with $\mathrm{ev}_{1}$ for
$\A = \mathrm{CAlg}(\D)$.
So
$S^{K} := \mathrm{CAlg}(\mathrm{ev}_{0}\tau)(S)$,
with
$\fgt{(S^{K})} \simeq (\fgt{S})^{K}$,
represents
$R \mapsto \func(K,\Hom(R,S))^{\simeq}$
through a functor
$\lambda_{S}\colon K \to \Hom(S^{K},S)$
with
$\fgt{\lambda_{S}} \simeq \lambda_{\fgt{S}}$.
It is a cotensor. Indeed, the functor
$\Hom(R,S^{K}) \to \func(K,\Hom(R,S))$
induced by $\lambda_{S}$ is an equivalence on cores. On
$\func(\Delta^{1},-)^{\simeq}$
it becomes a map
$\mapp(R,(S^{K})^{\Delta^{1}}) \to \mapp(R,S^{\Delta^{1} \times K})$
natural in $R$, induced by a $1$-morphism
$(S^{K})^{\Delta^{1}} \to S^{\Delta^{1} \times K}$,
which $\fgt{(-)}$ takes to the corresponding equivalence of $\D$, as
$\fgt{\lambda_{S}} \simeq \lambda_{\fgt{S}}$.
So this $1$-morphism is invertible, $\fgt{(-)}$ being conservative,
and the functor
is an equivalence.

(2) The $\infty$-category
$\mathrm{CAlg}(\ucat\D)$
(\cref{lem:calg}(1)) is presentable \cite[Cor.~3.2.3.5]{ha}, and $\fgt{(-)}$ is
conservative and preserves limits and sifted colimits \cite[Cor.~3.2.2.5,
Prop.~3.2.3.1]{ha}. As
$\fgt{(S^{K})} \simeq (\fgt{S})^{K}$
naturally in $S$, and $(-)^{K}$ on $\ucat\D$ is right adjoint to
$K \odot -$,
hence accessible \cite[Prop.~5.4.7.7]{htt}, the functor $(-)^{K}$ on
$\mathrm{CAlg}(\ucat\D)$
preserves limits and $\kappa$-filtered colimits for some $\kappa$. So it has a
left adjoint
$K \odot -$
\cite[Cor.~5.5.2.9]{htt}. These are tensors, as
\begin{equation*}
\func\bigl(J,\Hom(K \odot R,S)\bigr)^{\simeq} \simeq \mapp(K \odot R,S^{J})
\simeq \mapp\bigl(R,(S^{J})^{K}\bigr) \simeq
\func\bigl(J,\func(K,\Hom(R,S))\bigr)^{\simeq}
\end{equation*}
naturally in $J \in \Cat$, by (1). So the tensoring exhibits
$\mathrm{CAlg}(\D)$
as an object of $\tprl$
\cite[Thm.~1.2]{heine2023enriched}.

(3) By (1),
$\mapp(K \odot \mathrm{Sym}(x),S) \simeq \mapp(x,(\fgt{S})^{K}) \simeq
\mapp(\mathrm{Sym}(K \odot x),S)$
naturally in $S$, and
$K \odot x \simeq (K \odot \mathbb{1}) \otimes x$,
as the $\Cat$-action of $\D$ is induced by the symmetric monoidal functor
$K \mapsto K \odot \mathbb{1}$.
As $\fgt{(-)}$ is conservative and preserves geometric realizations, $R$ is a
geometric realization of a simplicial object with terms of the form
$\mathrm{Sym}(x_{n})$
\cite[Thm.~4.7.3.5, Prop.~4.7.3.14]{ha}, which the left adjoint
$K \odot -$
preserves.

(4) The functor
$\mathrm{CAlg}(\ucat\D) \to \mathrm{CAlg}(\ucat\E)$
underlying
$\mathrm{CAlg}(L)$
has the right adjoint
$\mathrm{CAlg}(\iota)$,
whose counit $\varepsilon$ lies over the counit of
$L \dashv \iota$
\cite[Cor.~7.3.2.7, Rem.~7.3.2.13]{ha}. For
$R \in \mathrm{CAlg}(\D)$
and
$S \in \mathrm{CAlg}(\E)$,
the functor
\begin{equation*}
\Hom\bigl(R,\mathrm{CAlg}(\iota)S\bigr) \longrightarrow
\Hom\bigl(\mathrm{CAlg}(L)R,S\bigr)
\end{equation*}
induced by
$\mathrm{CAlg}(L)$
and $\varepsilon_{S}$ is an equivalence on cores. On
$\func(\Delta^{1},-)^{\simeq}$,
by (1) and the Yoneda lemma, it is induced by a $1$-morphism
$(\mathrm{CAlg}(\iota)S)^{\Delta^{1}} \to \mathrm{CAlg}(\iota)(S^{\Delta^{1}})$,
which $\fgt{(-)}$ takes to the equivalence
$(\iota\fgt{S})^{\Delta^{1}} \simeq \iota((\fgt{S})^{\Delta^{1}})$,
as $\iota$ preserves cotensors by \eqref{eq:adjunction-homs}. So this
$1$-morphism is invertible, $\fgt{(-)}$ being conservative,
and the functor is an
equivalence. Hence the functors
$\Hom(\mathrm{CAlg}(L)(-),S)$
are representable, i.e.\
$\mathrm{CAlg}(L)$
is a left adjoint, and a $1$-morphism of $\tprl$ by (2)
\cite[Thm.~1.2]{heine2023enriched}. For every small $(\infty,2)$-category $K$,
the
right adjoint $G$ of $\mathrm{CAlg}(L)$ in $\widehat{\twoCat}$
(\cref{prop:presentable}(2)) induces
a right adjoint $G_{\natural}$ of
$\mathrm{CAlg}(L)_{\natural}$
\eqref{eq:hom-adjunctions}. Under \eqref{eq:calg-yoneda},
$\mathrm{CAlg}(L)_{\natural} \simeq \mathrm{CAlg}(L_{\natural})$
(\cref{lem:calg}(2)), which has the right adjoint
$\mathrm{CAlg}(\iota_{\natural})$
\cite[Rem.~7.3.2.13]{ha}. So
$G_{\natural} \simeq \mathrm{CAlg}(\iota_{\natural})$,
as adjoints are unique.
\end{proof}

Tensors are not computed in $\D$. For a space $K$ and
$R, S \in \mathrm{CAlg}(\D)$,
\begin{equation*}
\func\bigl(K,\Hom(R,S)\bigr)^{\simeq} \simeq \mapp\bigl(K,\mapp(R,S)\bigr) \ ,
\end{equation*}
so
$K \odot R$
is a colimit of the constant $K$-indexed diagram at $R$ in
$\mathrm{CAlg}(\ucat\D)$;
e.g.\
$(\mathrm{pt} \sqcup \mathrm{pt}) \odot R \simeq R \otimes R$
\cite[Prop.~3.2.4.7]{ha}.

%% file: mates.tex
\section{Mate calculus}
\label{sec:mates}

This section collects the categorical calculations surrounding
\emph{mate squares},
including the mate lemma \cref{lem:mates}.

\input{mates-01-mates.tex}
\input{mates-02-adjunctions.tex}

%% file: mates-01-mates.tex
\subsection{Lax squares and mates}
\label{subsec:mates-mates}

In this subsection we introduce mates, an intuitive packaging of the
Beck--Chevalley $2$-morphisms. The mates of a lax square replace two parallel
edges by their adjoints, and every Beck--Chevalley condition in this paper asks
for an invertible mate.

\begin{defi}
\label{def:lax-square}
A \emph{lax square} in an $ (\infty, 2) $-category $\A$ is a diagram
\begin{equation*}
\begin{tikzcd}
A \ar[r, "f"] \ar[d, "g"'] & B \ar[d, "h"] \ar[dl, Rightarrow, shorten=3mm,
"\alpha"'] \\
C \ar[r, "k"'] & D
\end{tikzcd}
\end{equation*}
with a $2$-morphism
$\alpha\colon hf \Rightarrow kg$
from the top-right to the bottom-left composite.
It is a \emph{commutative square} if $\alpha$ is invertible.
\end{defi}

The \emph{transpose} of a commutative square,
its reflection in the diagonal through $A$ and $D$,
is the commutative square
\begin{equation*}
\begin{tikzcd}
A \ar[r, "g"] \ar[d, "f"'] & C \ar[d, "k"] \ar[dl, Rightarrow, shorten=3mm,
"\alpha ^{-1}"'] \\
B \ar[r, "h"'] & D
\end{tikzcd}
\end{equation*}
with
$\alpha^{-1}\colon kg \Rightarrow hf$.
So a commutative square has two underlying lax squares.

\textbf{Important Convention:} we speak of the mates,
or of the Beck--Chevalley condition,
of a commutative square only after fixing one of its two underlying lax squares.
This way we can avoid saying ``horizontal/vertical left/right mate".
In particular, it could happen that we draw a lax square and take its mate,
while the lax square is in fact commutative.
Drawing a square as a lax square by no means implies that the square is not
commutative.

\begin{constru}[mates]
\label{constr:mates}
Let $\alpha$ be the lax square of \cref{def:lax-square}.
\begin{enumerate}
\item If there are adjunctions $f^{L} \dashv f$ and $k^{L} \dashv k$,
the \emph{left mate} of $\alpha$ is the lax square
\begin{equation*}
\begin{tikzcd}
B \ar[r, "h"] \ar[d, "f^{L}"'] & D \ar[d, "k^{L}"] \ar[dl, Rightarrow,
shorten=3mm, "\lmate{\alpha}"'] \\
A \ar[r, "g"'] & C
\end{tikzcd}
\qquad
\lmate{\alpha}\colon k^{L}h \xRightarrow{(k^{L}h)_{\natural}\eta_{f}}
k^{L}hff^{L}
\xRightarrow{k^{L}_{\natural}(f^{L})^{\natural}\alpha} k^{L}kgf^{L}
\xRightarrow{(gf^{L})^{\natural}\varepsilon_{k}}
gf^{L} \ .
\end{equation*}
\item If there are adjunctions $g \dashv g^{R}$ and $h \dashv h^{R}$,
the \emph{right mate} of $\alpha$ is the lax square
\begin{equation*}
\begin{tikzcd}
C \ar[r, "g^{R}"] \ar[d, "k"'] & A \ar[d, "f"] \ar[dl, Rightarrow, shorten=3mm,
"\rmate{\alpha}"'] \\
D \ar[r, "h^{R}"'] & B
\end{tikzcd}
\qquad
\rmate{\alpha}\colon fg^{R} \xRightarrow{(fg^{R})^{\natural}\eta_{h}}
h^{R}hfg^{R}
\xRightarrow{h^{R}_{\natural}(g^{R})^{\natural}\alpha} h^{R}kgg^{R}
\xRightarrow{(h^{R}k)_{\natural}\varepsilon_{g}}
h^{R}k \ .
\end{equation*}
\end{enumerate}
Thus the left mate replaces the horizontal $1$-morphisms by their left adjoints
(rotating the square by $90^{\circ}$ to the left),
and the right mate replaces the vertical $1$-morphisms by their right adjoints
(rotating it to the right). Here $\eta$ and $\varepsilon$ denote units and
counits.
\end{constru}

\begin{defi}
\label{def:BC}
A lax square as drawn in \cref{def:lax-square} is said to be \emph{left
Beck--Chevalley} if $f$,
$k$ admit left adjoints and $\lmate{\alpha}$ is invertible,
and \emph{right Beck--Chevalley} if $g$,
$h$ admit right adjoints and $\rmate{\alpha}$ is invertible.
\end{defi}

Taking mates behaves as one would expect.

\begin{lem}[mate correspondence]
\label{lem:mate-correspondence}
Let $\alpha$ be the lax square of \cref{def:lax-square}, and let
$f^{L} \dashv f$
and
$k^{L} \dashv k$
be adjunctions.
\begin{enumerate}
\item Taking left mates and taking right mates, both with respect to these two
adjunctions, are mutually inverse equivalences of spaces
\begin{equation*}
\mapp_{\Hom(A,D)}(hf,kg) \rightleftarrows \mapp_{\Hom(B,C)}(k^{L}h,gf^{L}) \ ,
\end{equation*}
$\alpha \mapsto \lmate{\alpha}$
and
$\beta \mapsto \rmate{\beta}$,
fitting into the lax squares
\begin{equation*}
\begin{tikzcd}
A \ar[r, "f"] \ar[d, "g"'] & B \ar[d, "h"] \ar[dl, Rightarrow, shorten=3mm,
"\alpha"'] \\
C \ar[r, "k"'] & D
\end{tikzcd}
\qquad \text{and} \qquad
\begin{tikzcd}
B \ar[r, "h"] \ar[d, "f^{L}"'] & D \ar[d, "k^{L}"] \ar[dl, Rightarrow,
shorten=3mm, "\beta"'] \\
A \ar[r, "g"'] & C
\end{tikzcd}
\end{equation*}
\item Mates are compatible with horizontal and vertical pasting, and with
identity squares.
\item A $2$-morphism
$\beta\colon k^{L}h \Rightarrow gf^{L}$
is equivalent to $\lmate{\alpha}$ if and only if
\begin{equation}
\label{eq:lmate-char}
k_{\natural}\beta \cdot h^{\natural}\eta_{k} \simeq
(f^{L})^{\natural}\alpha \cdot h_{\natural}\eta_{f} \ .
\end{equation}
\end{enumerate}
\end{lem}

\begin{proof}
(1) By adjunctions
$ f ^{\natural} \dashv (f ^{L})^{\natural} $
and
$ (k ^{L})_{\natural}\dashv k _{\natural} $,
\begin{gather*}
\mapp(hf,kg) \simeq \mapp(h,kgf^{L}) \simeq \mapp(k^{L}h,gf^{L}) \ , \\
\alpha \mapsto (f^{L})^{\natural}\alpha \cdot h_{\natural}\eta_{f} \mapsto
(gf^{L})^{\natural}\varepsilon_{k} \cdot
k^{L}_{\natural}\bigl((f^{L})^{\natural}\alpha \cdot
h_{\natural}\eta_{f}\bigr) \simeq \lmate{\alpha} \ ,
\end{gather*}
with inverse
$\beta \mapsto (kg)_{\natural}\varepsilon_{f} \cdot
k_{\natural}f^{\natural}\beta \cdot
(hf)^{\natural}\eta_{k}$,
the right mate of $\beta$, with $f$, $k$ the right
adjoints of the vertical $1$-morphisms $f^{L}$, $k^{L}$.

(3) As above,
$\beta \mapsto k_{\natural}\beta \cdot h^{\natural}\eta_{k}$
is an equivalence
$\mapp(k^{L}h,gf^{L}) \simeq \mapp(h,kgf^{L})$.
So it suffices that it sends $\lmate{\alpha}$ to
$\gamma := (f^{L})^{\natural}\alpha \cdot h_{\natural}\eta_{f}$.
As
$\lmate{\alpha} \simeq (gf^{L})^{\natural}\varepsilon_{k} \cdot
k^{L}_{\natural}\gamma$,
$k_{\natural}\lmate{\alpha} \cdot h^{\natural}\eta_{k}$
is the composite along the left and the bottom of
\begin{equation*}
\begin{tikzcd}[column sep=large]
h \ar[r, "\gamma"] \ar[d, "h^{\natural}\eta_{k}"'] & kgf^{L}
\ar[d, "(kgf^{L})^{\natural}\eta_{k}"'] \ar[dr, equal] & \\
kk^{L}h \ar[r, "(kk^{L})_{\natural}\gamma"'] & kk^{L}kgf^{L} \ar[r,
"k_{\natural}(gf^{L})^{\natural}\varepsilon_{k}"'] & kgf^{L}
\end{tikzcd}
\end{equation*}
whose square is an interchange square \eqref{eq:interchange} and whose triangle
is a triangle identity.
So indeed
$k_{\natural}\lmate{\alpha} \cdot h^{\natural}\eta_{k}$
is equivalent to $\gamma$.

(2) The left mate of the lax square with horizontal $1$-morphisms $f$, identity
vertical $1$-morphisms and $2$-morphism $\mathrm{id}_{f}$ is
$(f^{L})^{\natural}\varepsilon_{f} \cdot f^{L}_{\natural}\eta_{f} \simeq
\mathrm{id}_{f^{L}}$
by a triangle identity. With respect to the adjunctions
$\mathrm{id} \dashv \mathrm{id}$
with identity unit and counit, the left mate of a lax square with identity
horizontal $1$-morphisms is filled with the same $2$-morphism.

For vertical pasting, let
$\alpha'\colon h'k \Rightarrow k'g'$
be a lax square with
$g'\colon C \to E$,
$h'\colon D \to F$
and
$k'\colon E \to F$,
where $k'$ has a left adjoint. The vertical pasting of $\alpha$ and $\alpha'$,
and the horizontal pasting of their left mates, are the lax squares
\begin{equation*}
\begin{tikzcd}
A \ar[r, "f"] \ar[d, "g"'] & B \ar[d, "h"] \ar[dl, Rightarrow, shorten=3mm,
"\alpha"'] \\
C \ar[r, "k"] \ar[d, "g'"'] & D \ar[d, "h'"] \ar[dl, Rightarrow, shorten=3mm,
"\alpha'"'] \\
E \ar[r, "k'"'] & F
\end{tikzcd}
\qquad\qquad
\begin{tikzcd}
B \ar[r, "h"] \ar[d, "f^{L}"'] & D \ar[r, "h'"] \ar[d, "k^{L}"] \ar[dl,
Rightarrow, shorten=3mm, "\lmate{\alpha}"'] & F \ar[d, "k'^{L}"] \ar[dl,
Rightarrow, shorten=3mm, "\lmate{\alpha'}"'] \\
A \ar[r, "g"'] & C \ar[r, "g'"'] & E
\end{tikzcd}
\end{equation*}
with
$P := g^{\natural}\alpha' \cdot h'_{\natural}\alpha\colon h'hf \Rightarrow
k'g'g$
and
$Q := g'_{\natural}\lmate{\alpha} \cdot h^{\natural}\lmate{\alpha'}\colon
k'^{L}h'h \Rightarrow
g'gf^{L}$.
We show
$\lmate{P} \simeq Q$,
with respect to
$f^{L} \dashv f$
and
$k'^{L} \dashv k'$.
By (3), it suffices that
$k'_{\natural}Q \cdot (h'h)^{\natural}\eta_{k'} \simeq (f^{L})^{\natural}P \cdot
(h'h)_{\natural}\eta_{f}$.
The left-hand side is the red composite and the right-hand side
the blue composite in the commutative diagram
\begin{equation*}
\begin{tikzcd}[column sep=large]
& h'h \ar[r, red, "(h'h)^{\natural}\eta_{k'}", "\texttt{\tiny red}"' sloped]
\ar[d, "h'_{\natural}h^{\natural}\eta_{k}"]
\ar[dl, blue, "(h'h)_{\natural}\eta_{f}"', "\texttt{\tiny blue}"' sloped]
& k'k'^{L}h'h \ar[d, red, "\texttt{\tiny red}"' sloped,
"k'_{\natural}h^{\natural}\lmate{\alpha'}"] \\
h'hff^{L} \ar[dr, blue, "h'_{\natural}(f^{L})^{\natural}\alpha"',
"\texttt{\tiny blue}" sloped]
& h'kk^{L}h \ar[r, "(k^{L}h)^{\natural}\alpha'"]
\ar[d, "(h'k)_{\natural}\lmate{\alpha}"] &
k'g'k^{L}h \ar[d, red, "(k'g')_{\natural}\lmate{\alpha}",
"\texttt{\tiny red}"' sloped] \\
& h'kgf^{L} \ar[r, blue, "(gf^{L})^{\natural}\alpha'"',
"\texttt{\tiny blue}" sloped]
& k'g'gf^{L}
\end{tikzcd}
\end{equation*}
whose upper square is \eqref{eq:lmate-char} for $\alpha'$, whiskered by $h$,
whose left region is \eqref{eq:lmate-char} for $\alpha$, whiskered by $h'$,
and whose lower square is an interchange square \eqref{eq:interchange}.

For horizontal pasting, let
$\alpha_{2}\colon h_{2}f_{2} \Rightarrow k_{2}h$
be a lax square with
$f_{2}\colon B \to B_{2}$,
$h_{2}\colon B_{2} \to D_{2}$
and
$k_{2}\colon D \to D_{2}$,
where $f_{2}$ and $k_{2}$ have left adjoints. The horizontal pasting of
$\alpha$ and $\alpha_{2}$, and the vertical pasting of their left mates, are
the lax squares
\begin{equation*}
\begin{tikzcd}
A \ar[r, "f"] \ar[d, "g"'] & B \ar[r, "f_{2}"] \ar[d, "h"] \ar[dl, Rightarrow,
shorten=3mm, "\alpha"'] & B_{2} \ar[d, "h_{2}"] \ar[dl, Rightarrow,
shorten=3mm, "\alpha_{2}"'] \\
C \ar[r, "k"'] & D \ar[r, "k_{2}"'] & D_{2}
\end{tikzcd}
\qquad\qquad
\begin{tikzcd}
B_{2} \ar[r, "h_{2}"] \ar[d, "f_{2}^{L}"'] & D_{2} \ar[d, "k_{2}^{L}"]
\ar[dl, Rightarrow, shorten=3mm, "\lmate{\alpha_{2}}"'] \\
B \ar[r, "h"] \ar[d, "f^{L}"'] & D \ar[d, "k^{L}"] \ar[dl, Rightarrow,
shorten=3mm, "\lmate{\alpha}"'] \\
A \ar[r, "g"'] & C
\end{tikzcd}
\end{equation*}
with
$\Pi := (k_{2})_{\natural}\alpha \cdot f^{\natural}\alpha_{2}\colon h_{2}f_{2}f
\Rightarrow k_{2}kg$
and
$\Lambda := (f_{2}^{L})^{\natural}\lmate{\alpha} \cdot
k^{L}_{\natural}\lmate{\alpha_{2}}\colon
k^{L}k_{2}^{L}h_{2} \Rightarrow gf^{L}f_{2}^{L}$.
We show
$\lmate{\Pi} \simeq \Lambda$,
with respect to the composite adjunctions
$f^{L}f_{2}^{L} \dashv f_{2}f$
and
$k^{L}k_{2}^{L} \dashv k_{2}k$,
whose units are
$(f_{2})_{\natural}(f_{2}^{L})^{\natural}\eta_{f} \cdot \eta_{f_{2}}$
and
$(k_{2})_{\natural}(k_{2}^{L})^{\natural}\eta_{k} \cdot \eta_{k_{2}}$
(\cref{lem:adj-composite}). By (3), it suffices that
\begin{equation*}
(k_{2}k)_{\natural}\Lambda \cdot
(k_{2})_{\natural}(k_{2}^{L}h_{2})^{\natural}\eta_{k}
\cdot h_{2}^{\natural}\eta_{k_{2}} \simeq (f^{L}f_{2}^{L})^{\natural}\Pi \cdot
(h_{2}f_{2})_{\natural}(f_{2}^{L})^{\natural}\eta_{f} \cdot
(h_{2})_{\natural}\eta_{f_{2}} \ .
\end{equation*}
The left-hand side is the red composite, and the right-hand side the blue
composite in the commutative diagram
\begin{equation*}
\begin{tikzcd}[column sep=huge]
h_{2} \ar[r, red, "h_{2}^{\natural}\eta_{k_{2}}", "\texttt{\tiny red}"']
\ar[d, blue, "(h_{2})_{\natural}\eta_{f_{2}}"', "\texttt{\tiny blue}" sloped]
& k_{2}k_{2}^{L}h_{2}
\ar[r, red, "(k_{2})_{\natural}(k_{2}^{L}h_{2})^{\natural}\eta_{k}",
"\texttt{\tiny red}"']
\ar[d, "(k_{2})_{\natural}\lmate{\alpha_{2}}"] &
k_{2}kk^{L}k_{2}^{L}h_{2}
\ar[d, red, "(k_{2}kk^{L})_{\natural}\lmate{\alpha_{2}}",
"\texttt{\tiny red}"' sloped] \\
h_{2}f_{2}f_{2}^{L} \ar[r, "(f_{2}^{L})^{\natural}\alpha_{2}"]
\ar[d, blue, "(h_{2}f_{2})_{\natural}(f_{2}^{L})^{\natural}\eta_{f}"',
"\texttt{\tiny blue}" sloped]
& k_{2}hf_{2}^{L} \ar[r, "(k_{2})_{\natural}(hf_{2}^{L})^{\natural}\eta_{k}"]
\ar[d, "(k_{2}h)_{\natural}(f_{2}^{L})^{\natural}\eta_{f}"] &
k_{2}kk^{L}hf_{2}^{L}
\ar[d, red, "(k_{2}k)_{\natural}(f_{2}^{L})^{\natural}\lmate{\alpha}",
"\texttt{\tiny red}"' sloped] \\
h_{2}f_{2}ff^{L}f_{2}^{L}
\ar[r, blue, "(ff^{L}f_{2}^{L})^{\natural}\alpha_{2}"',
"\texttt{\tiny blue}" sloped] &
k_{2}hff^{L}f_{2}^{L} 
\ar[r, blue, "(k_{2})_{\natural}(f^{L}f_{2}^{L})^{\natural}\alpha"',
"\texttt{\tiny blue}" sloped] &
k_{2}kgf^{L}f_{2}^{L}
\end{tikzcd}
\end{equation*}
whose upper left square is \eqref{eq:lmate-char} for $\alpha_{2}$, whose lower
right square is \eqref{eq:lmate-char} for $\alpha$, whiskered by $k_{2}$ and
$f_{2}^{L}$, and whose other two squares are interchange squares.

Right mates are inverse to left mates by (1), hence compatible with pasting and
identity squares as well.
\end{proof}

\begin{lem}[the two mates are conjugate]
\label{lem:mates-conjugate}
Let $\alpha$ be the lax square of \cref{def:lax-square}, and let
$f^{L} \dashv f$,
$k^{L} \dashv k$,
$g \dashv g^{R}$
and
$h \dashv h^{R}$
be adjunctions. Then the right mate of the left lax square below, with respect
to the composite adjunctions
$gf^{L} \dashv fg^{R}$
and
$k^{L}h \dashv h^{R}k$,
is equivalent to the right lax square:
\begin{equation*}
\begin{tikzcd}
B \ar[r, "\mathrm{id}_{B}"] \ar[d, "gf^{L}"'] & B \ar[d, "k^{L}h"]
\ar[dl, Rightarrow, shorten=3mm, "\lmate{\alpha}"'] \\
C \ar[r, "\mathrm{id}_{C}"'] & C
\end{tikzcd}
\qquad\qquad
\begin{tikzcd}
C \ar[r, "fg^{R}"] \ar[d, "\mathrm{id}_{C}"'] & B \ar[d, "\mathrm{id}_{B}"]
\ar[dl, Rightarrow, shorten=3mm, "\rmate{\alpha}"'] \\
C \ar[r, "h^{R}k"'] & B
\end{tikzcd}
\end{equation*}
In particular,
$\alpha$ is left Beck--Chevalley if and only if it is right Beck--Chevalley,
assuming all of the relevant adjunctions exist.
\end{lem}

\begin{proof}
The composite adjunctions
$k^{L}h \dashv h^{R}k$
and
$gf^{L} \dashv fg^{R}$
have the unit
$h^{R}_{\natural}h^{\natural}\eta_{k} \cdot \eta_{h}$
and the counit
$\varepsilon_{g} \cdot g_{\natural}(g^{R})^{\natural}\varepsilon_{f}$,
respectively (\cref{lem:adj-composite}). Inserting them,
the right mate of the left square is
\begin{equation*}
(h^{R}k)_{\natural}\varepsilon_{g} \cdot
h^{R}_{\natural}(g^{R})^{\natural}\bigl((kg)_{\natural}\varepsilon_{f} \cdot
k_{\natural}f^{\natural}\lmate{\alpha} \cdot (hf)^{\natural}\eta_{k}\bigr) \cdot
(fg^{R})^{\natural}\eta_{h} \simeq (h^{R}k)_{\natural}\varepsilon_{g} \cdot
h^{R}_{\natural}(g^{R})^{\natural}\alpha \cdot (fg^{R})^{\natural}\eta_{h} =
\rmate{\alpha} \ ,
\end{equation*}
as right mates are inverse to left mates
(\cref{lem:mate-correspondence}(1)). For the last claim, horizontal pasting of
lax squares with identity horizontal $1$-morphisms is composition of
$2$-morphisms, so by \cref{lem:mate-correspondence} taking right mates of such
squares preserves and reflects invertibility.
\end{proof}

\begin{lem}[flipped mates]
\label{lem:mate-flip}
Let $\alpha$ be the lax square of \cref{def:lax-square} in $\twoCat$,
commutative, and let
$g \dashv g^{R}$
and
$h \dashv h^{R}$
be adjunctions whose units and counits are right adjoints in the
$(\infty,2)$-categories $\func(A,A)$, $\func(C,C)$, $\func(B,B)$ and
$\func(D,D)$. By \cref{lem:adj-flip}, there are adjunctions
$g^{R} \dashv g$
and
$h^{R} \dashv h$
with units $\varepsilon^{L}_{g}$ and $\varepsilon^{L}_{h}$ and counits
$\eta^{L}_{g}$ and $\eta^{L}_{h}$. Let
\begin{equation*}
\beta := (fg^{R})^{\natural}\eta^{L}_{h} \cdot
h^{R}_{\natural}(g^{R})^{\natural}\alpha^{-1} \cdot
(h^{R}k)_{\natural}\varepsilon^{L}_{g}\colon h^{R}k \Rightarrow fg^{R}
\end{equation*}
be the left mate of the transpose of $\alpha$, with $2$-morphism
$\alpha^{-1}\colon kg \Rightarrow hf$,
with respect to these adjunctions
$g^{R} \dashv g$
and
$h^{R} \dashv h$.
Then there is an adjunction
$\beta \dashv \rmate{\alpha}$
in $\func(C,B)$, with
$\rmate{\alpha}\colon fg^{R} \Rightarrow h^{R}k$
the right mate. So one of the two is invertible if and only if the other is.
Dually, if the units and counits are left adjoints, then there is an
adjunction
$\rmate{\alpha} \dashv \beta'$
for the left mate $\beta'$ of the transpose with respect to the adjunctions
$g^{R} \dashv g$
and
$h^{R} \dashv h$
with units $\varepsilon^{R}_{g}$ and $\varepsilon^{R}_{h}$ and counits
$\eta^{R}_{g}$ and $\eta^{R}_{h}$.
\end{lem}

\begin{proof}
Let the units and counits be right adjoints. By definition,
\begin{equation*}
\rmate{\alpha} = (h^{R}k)_{\natural}\varepsilon_{g} \cdot
h^{R}_{\natural}(g^{R})^{\natural}\alpha \cdot (fg^{R})^{\natural}\eta_{h} \ .
\end{equation*}
As whiskering preserves adjunctions (proof of \cref{lem:adj-flip}),
$(h^{R}k)_{\natural}\varepsilon^{L}_{g} \dashv
(h^{R}k)_{\natural}\varepsilon_{g}$
and
$(fg^{R})^{\natural}\eta^{L}_{h} \dashv (fg^{R})^{\natural}\eta_{h}$
in $\func(C,B)$, and the middle factors are inverse equivalences, hence
adjoint. So
$\beta \dashv \rmate{\alpha}$
by \cref{lem:adj-composite}, and $\beta$ is invertible if and only if
$\rmate{\alpha}$ is (\cref{thm:adj-lifting}(1) and its dual in
$\func(C,B)^{\mathrm{co}}$).
If the units and counits are
left adjoints, the same argument, with the dual of \cref{lem:adj-flip}, gives
$\rmate{\alpha} \dashv \beta'$
for the left mate $\beta'$ of the transpose with respect to the adjunctions with
units $\varepsilon^{R}_{g}$ and $\varepsilon^{R}_{h}$.
\end{proof}

\begin{defi}
\label{def:double-BC}
Let $\alpha$ be the lax square of \cref{def:lax-square}, and assume that it is
left Beck--Chevalley. Its \emph{mirror} is the commutative square
\begin{equation*}
\begin{tikzcd}
B \ar[r, "f^{L}"] \ar[d, "h"'] & A \ar[d, "g"] \ar[dl, Rightarrow, shorten=3mm,
"{\lmate{\alpha}}^{-1}"'] \\
D \ar[r, "k^{L}"'] & C
\end{tikzcd}
\end{equation*}
obtained by replacing $f$ and $k$ by their left adjoints. If $g$ and $h$ admit
right adjoints, the \emph{\dBC{} map} of $\alpha$ is the right
mate
$\delta\colon f^{L}h^{R} \Rightarrow g^{R}k^{L}$
of its mirror, and $\alpha$ is \emph{\dBC{}} if $\delta$ is
invertible. Cnossen--Lenz--Linskens call such squares biadjointable when
$\alpha$ is invertible \cite[Def.~2.1(4)]{cnossenlenzlinskens2025universal}.
\end{defi}

\begin{lem}[the \dBC{} map in the other order]
\label{lem:double-BC-order}
Let $\alpha$ be the lax square of \cref{def:lax-square}, let
$f^{L} \dashv f$,
$k^{L} \dashv k$,
$g \dashv g^{R}$
and
$h \dashv h^{R}$
be adjunctions, and let $\alpha$ be left Beck--Chevalley, equivalently right
Beck--Chevalley (\cref{lem:mates-conjugate}). Its \emph{right mirror} is the
commutative square
\begin{equation*}
\begin{tikzcd}
C \ar[r, "k"] \ar[d, "g^{R}"'] & D \ar[d, "h^{R}"] \ar[dl, Rightarrow,
shorten=3mm, "{\rmate{\alpha}}^{-1}"'] \\
A \ar[r, "f"'] & B
\end{tikzcd}
\end{equation*}
obtained by replacing $g$ and $h$ by their right adjoints. Then the \dBC{}
map $\delta$ of $\alpha$ is equivalent to the left mate of the
right mirror, with respect to
$f^{L} \dashv f$
and
$k^{L} \dashv k$.
So $\delta$ can be computed by taking either mate first.
\end{lem}

\begin{proof}
Let
$M = {\lmate{\alpha}}^{-1}\colon gf^{L} \Rightarrow k^{L}h$,
so that
$\delta = (g^{R}k^{L})_{\natural}\varepsilon_{h} \cdot
g^{R}_{\natural}(h^{R})^{\natural}M
\cdot (f^{L}h^{R})^{\natural}\eta_{g}$.
By \cref{lem:mate-correspondence}(1), it suffices to show that the right mate
of the lax square
\begin{equation*}
\begin{tikzcd}
D \ar[r, "h^{R}"] \ar[d, "k^{L}"'] & B \ar[d, "f^{L}"] \ar[dl, Rightarrow,
shorten=3mm, "\delta"'] \\
C \ar[r, "g^{R}"'] & A
\end{tikzcd}
\end{equation*}
with respect to
$k^{L} \dashv k$
and
$f^{L} \dashv f$
is
${\rmate{\alpha}}^{-1}$.
This right mate of $ \delta $ is
\begin{equation*}
\rmate{\delta} = (fg^{R})_{\natural}\varepsilon_{k} \cdot
f_{\natural}k^{\natural}\delta
\cdot (h^{R}k)^{\natural}\eta_{f}\colon
h^{R}k \Rightarrow fg^{R} \ ,
\end{equation*}
fitting into the diagram
\begin{equation*}
\begin{tikzcd}
\rmate{\delta}\colon
&h ^{R}k \arrow[r] \arrow[rd]
&f f ^{L}h ^{R}k \arrow[r] \arrow[d]
&f g ^{R}k ^{L}k \arrow[r] &fg ^{R}\\
 & &fg ^{R}gf ^{L}h ^{R}k \arrow[r] &fg ^{R}k ^{L}hh ^{R}k \arrow[u] \arrow[ur]
 & 
\end{tikzcd}
\end{equation*}
in $ \func (C, B) $, whose left triangle is the definition of the unit of
$ gf ^{L}\dashv fg ^{R} $
(\cref{lem:adj-composite}), whiskered by $h^{R}k$, whose square is the
definition of $\delta$, whiskered by $f$ and $k$, and whose right triangle is
the definition of the counit of
$ k ^{L}h \dashv h ^{R}k $
(\cref{lem:adj-composite}), whiskered by $fg^{R}$.
So $\rmate{\delta}$ is equivalent to the right mate of
$M$, as a lax square with identity horizontal $1$-morphisms, with respect to
the composite adjunctions
$ gf ^{L}\dashv fg ^{R} $
and
$ k ^{L}h \dashv h ^{R}k $.
By \cref{lem:mates-conjugate}, $\rmate{\alpha}$
is the right mate of $\lmate{\alpha}$ in the same sense. As taking right mates
of such squares is compatible with composition
(\cref{lem:mate-correspondence}(2)), the right mate of $M$ is inverse to
$\rmate{\alpha}$.
\end{proof}

\cref{lem:double-BC-order} is \cite[Lemmas~F.10, F.11]{cnossen2023thesis}
for lax squares in $\Cat$. For lax squares with invertible $2$-morphism in an
$(\infty,2)$-category, \cref{lem:double-BC-order} is
\cite[Rem.~2.2]{cnossenlenzlinskens2025universal}, whose $2$-categories are
$(\infty,2)$-categories.

\begin{lem}
\label{lem:double-BC-flip}
Let $\alpha$ be the lax square of \cref{def:lax-square} in $\twoCat$,
commutative and left Beck--Chevalley,
and let
$g \dashv g^{R}$
and
$h \dashv h^{R}$
be adjunctions whose units and counits are right adjoints in the
$(\infty,2)$-categories $\func(A,A)$, $\func(C,C)$, $\func(B,B)$ and
$\func(D,D)$, or are all left adjoints there. Then $\alpha$ is \dBC{}.
\end{lem}

\begin{proof}
Let the units and counits be right adjoints, and let $\eta_{g}$ be the unit of
$g \dashv g^{R}$
and $\varepsilon_{h}$ the counit of
$h \dashv h^{R}$.
By \cref{lem:adj-flip}, $\eta^{L}_{g}$ is the counit of an adjunction
$g^{R} \dashv g$
and $\varepsilon^{L}_{h}$ the unit of an adjunction
$h^{R} \dashv h$.
By \cref{lem:mate-flip} for the mirror of $\alpha$, with $h$ and $g$ in the
roles of $g$ and $h$, the \dBC{} map
$\delta\colon f^{L}h^{R} \Rightarrow g^{R}k^{L}$,
the right mate of the mirror, has the left adjoint
\begin{equation*}
\delta^{L} = (f^{L}h^{R})^{\natural}\eta^{L}_{g} \cdot
g^{R}_{\natural}(h^{R})^{\natural}\lmate{\alpha} \cdot
(g^{R}k^{L})_{\natural}\varepsilon^{L}_{h}\colon g^{R}k^{L} \Rightarrow
f^{L}h^{R}
\end{equation*}
in $\func(D,A)$, and $\delta$ is invertible if $\delta^{L}$ is.
Expanding $\lmate{\alpha}$, $\delta^{L}$ is the composite
of
\begin{gather*}
(g^{R}k^{L})_{\natural}\varepsilon^{L}_{h} \ , \qquad
(g^{R}k^{L}h)_{\natural}(h^{R})^{\natural}\eta_{f} \ , \qquad
(g^{R}k^{L})_{\natural}(f^{L}h^{R})^{\natural}\alpha \ , \\
g^{R}_{\natural}(gf^{L}h^{R})^{\natural}\varepsilon_{k} \qquad \text{and}
\qquad (f^{L}h^{R})^{\natural}\eta^{L}_{g} \ .
\end{gather*}
By \cref{lem:adj-composite}, this is the left mate of $\alpha$, regarded as a
lax square with horizontal $1$-morphisms $hf$, $kg$ and identities as vertical
ones, with respect to the composite adjunctions
$f^{L}h^{R} \dashv hf$
and
$g^{R}k^{L} \dashv kg$.
As $\alpha$ is invertible, so is this left mate
(\cref{lem:mate-correspondence}(2)). So $\delta^{L}$ is invertible, and hence
so is $\delta$. If the units and counits are left adjoints, the dual part of
\cref{lem:mate-flip} gives a right adjoint of $\delta$, to which the same
computation applies.
\end{proof}

\begin{rmk}
\label{rmk:mates-memo}
If $\alpha$ is commutative with transpose $\alpha^{\mathrm{T}}$,
the left mate of $\alpha^{\mathrm{T}}$ replaces $g$,
$h$ by their left adjoints and its right mate replaces $f$,
$k$ by their right adjoints (if the adjoints exist);
by our convention these are mates of
$\alpha^{\mathrm{T}}$, not of $\alpha$.
\end{rmk}

%% file: mates-02-adjunctions.tex
\subsection{Morphisms between adjunctions}
\label{subsec:mates-morphisms}

The objects of $\func(\Adj,\E)$ are the adjunctions in $\E$, and its
$1$-morphisms are natural transformations of
adjunctions. We first describe $\func(\Adj,\E)$ inside $\func(\Delta^{1},\E)$,
in the mate lemma, and then $\func(\Adj^{N},\E)$ inside
$\func((\Delta^{1})^{N},\E)$,
which describes \dBC{} squares.

Before stating the mate lemma, we explain where its Beck--Chevalley condition
comes from. A $1$-morphism of $\func(\Adj,\E)$ is a functor
$\Delta^{1} \times \Adj \to \E$,
i.e.\ an adjunction in $\func(\Delta^{1},\E)$, and its unit is a $2$-morphism
of $\func(\Delta^{1},\E)$, i.e.\ a commutative cube.
The cube forces the square of
the right adjoints to be the mate of the square of the left adjoints.

\begin{lem}[the unit cube]
\label{lem:unit-cube}
Let $\E$ be an $(\infty,2)$-category, and let
$u \dashv u^{R}$,
with
$u\colon x \to y$,
and
$u' \dashv u'^{R}$,
with
$u'\colon x' \to y'$,
be adjunctions in $\E$ with units $\eta$ and $\eta'$. Let
\begin{equation*}
\begin{tikzcd}
x \ar[r, "f_{0}"] \ar[d, "u"'] & x' \ar[d, "u'"] \ar[dl, Rightarrow,
shorten=3mm, "\varphi"'] \\
y \ar[r, "f_{1}"'] & y'
\end{tikzcd}
\qquad\qquad
\begin{tikzcd}
y \ar[r, "u^{R}"] \ar[d, "f_{1}"'] & x \ar[d, "f_{0}"] \ar[dl, Rightarrow,
shorten=3mm, "\psi"'] \\
y' \ar[r, "u'^{R}"'] & x'
\end{tikzcd}
\end{equation*}
be commutative squares,
$\varphi\colon u'f_{0} \simeq f_{1}u$
and
$\psi\colon f_{0}u^{R} \simeq u'^{R}f_{1}$,
i.e.\ $1$-morphisms
$\alpha = (u,u',\varphi)\colon f_{0} \to f_{1}$
and
$\beta = (u^{R},u'^{R},\psi)\colon f_{1} \to f_{0}$
of $\func(\Delta^{1},\E)$, and let
$\nu\colon \mathrm{id}_{f_{0}} \Rightarrow \beta\alpha$
be a $2$-morphism of $\func(\Delta^{1},\E)$ with components $\eta$ and
$\eta'$. Then
$\rmate{\varphi} \simeq \psi$,
the right mate being formed with
$u \dashv u^{R}$
and
$u' \dashv u'^{R}$;
in particular $\varphi$ is right Beck--Chevalley. Dually, if instead
$\nu\colon \alpha\beta \Rightarrow \mathrm{id}_{f_{1}}$
has components the counits of these adjunctions, then again
$\rmate{\varphi} \simeq \psi$.
\end{lem}

\begin{proof}
Let $\varepsilon$ be the counit of
$u \dashv u^{R}$,
so that
$\rmate{\varphi} = (u'^{R}f_{1})_{\natural}\varepsilon \cdot
u'^{R}_{\natural}(u^{R})^{\natural}\varphi \cdot (f_{0}u^{R})^{\natural}\eta'$.
By adjunction
($(u^{R})^{\natural} \dashv u^{\natural}$),
a $2$-morphism
$\mu\colon f_{0}u^{R} \Rightarrow u'^{R}f_{1}$
is determined by
$u^{\natural}\mu \cdot (f_{0})_{\natural}\eta\colon f_{0} \Rightarrow
u'^{R}f_{1}u$.
For
$\mu = \rmate{\varphi}$,
this is the composite from $f_{0}$ to
$u'^{R}f_{1}u$
through the upper right corner of
\begin{equation*}
\begin{tikzcd}[column sep=large]
f_{0} \arrow[r, "(f_{0})_{\natural}\eta"] \arrow[d,
"f_{0}^{\natural}\eta'"'] & f_{0}u^{R}u
\arrow[d, "(f_{0}u^{R}u)^{\natural}\eta'"] & \\
u'^{R}u'f_{0} \arrow[r, "(u'^{R}u'f_{0})_{\natural}\eta"] \arrow[d,
"u'^{R}_{\natural}\varphi"'] &
u'^{R}u'f_{0}u^{R}u \arrow[d, "u'^{R}_{\natural}(u^{R}u)^{\natural}\varphi"] &
\\
u'^{R}f_{1}u \arrow[r, "(u'^{R}f_{1}u)_{\natural}\eta"] \arrow[rr,
bend right=20, equal] &
u'^{R}f_{1}uu^{R}u \arrow[r, "(u'^{R}f_{1})_{\natural}u^{\natural}\varepsilon"]
& u'^{R}f_{1}u
\end{tikzcd}
\end{equation*}
whose squares are interchange squares \eqref{eq:interchange} and whose
triangle is a triangle identity of
$u \dashv u^{R}$.
So it is equivalent to
the composite along the left and the identity at the bottom,
$u'^{R}_{\natural}\varphi \cdot f_{0}^{\natural}\eta'$.

For
$\mu = \psi$
we use that $\nu$ is a $2$-morphism of $\func(\Delta^{1},\E)$ from
$\mathrm{id}_{f_{0}}$
to $\beta\alpha$.
There is the commutative cube
\begin{equation*}
\begin{tikzpicture}[commutative diagrams/every diagram, x=1.25cm, y=1.25cm,
eq/.style={commutative diagrams/equal},
over/.style={commutative diagrams/crossing over},
two/.style={commutative diagrams/Rightarrow}, hid/.style={densely dashed}]
\path (0,2.2) node (fTL) {$x'$} (3.4,2.2) node (fTR) {$y'$}
(3.4,0) node (fBR) {$x'$} (0,0) node (fBL) {$x'$}
(1.5,3.2) node (bTL) {$x$} (4.9,3.2) node (bTR) {$y$}
(4.9,1) node (bBR) {$x$} (1.5,1) node (bBL) {$x$};
\path[commutative diagrams/.cd, every arrow, every label]
(bBL) edge[eq, hid] (bTL) (bBL) edge[eq, hid] (bBR)
(bBL) edge[hid] node[swap, pos=.6] {$f_{0}$} (fBL)
(bTL) edge node {$u$} (bTR)
(bTR) edge node {$u^{R}$} (bBR)
(bTL) edge node[swap] {$f_{0}$} (fTL)
(bTR) edge node[swap] {$f_{1}$} (fTR)
(bBR) edge node {$f_{0}$} (fBR)
(fTL) edge[over] node[swap, pos=.2] {$u'$} (fTR)
(fTR) edge[over] node[swap, pos=.75] {$u'^{R}$} (fBR)
(fTL) edge[eq] (fBL) (fBL) edge[eq] (fBR)
(2.2,1.35) edge[two] node[swap] {$\eta'$} (2.95,1.85)
(1.9,2.5) edge[two] node {$\varphi$} (3.2,2.85)
(3.95,2) edge[two] node {$\psi^{-1}$} (4.45,1.35);
\end{tikzpicture}
\end{equation*}
whose front and back faces are $\eta'$ and $\eta$, whose top and right faces
are the squares $\varphi$ and $\psi^{-1}$ of $\alpha$ and $\beta$, pasting to
the square of $\beta\alpha$, and whose left and bottom faces are identity
squares, pasting to the square of
$\mathrm{id}_{f_{0}}$.
So the three visible faces paste to the same $2$-morphism as the three hidden
ones:
\begin{equation*}
u^{\natural}\psi^{-1} \cdot u'^{R}_{\natural}\varphi \cdot f_{0}^{\natural}\eta'
\simeq (f_{0})_{\natural}\eta\colon f_{0}
\Rightarrow f_{0}u^{R}u \ .
\end{equation*}
Hence
$u^{\natural}\psi \cdot (f_{0})_{\natural}\eta \simeq u'^{R}_{\natural}\varphi
\cdot f_{0}^{\natural}\eta'$
as well, and
$\rmate{\varphi} \simeq \psi$.
Counits follow by $(-)^{\mathrm{co}}$.
\end{proof}

The lemma applies to every adjunction
$\alpha \dashv \beta$
in $\func(\Delta^{1},\E)$ with unit $\nu$, as evaluation at $0$ and $1$
preserves adjunctions, i.e.\ to every $1$-morphism of $\func(\Adj,\E)$ from
$u \dashv u^{R}$
to
$u' \dashv u'^{R}$
with components $f_{0}$ and $f_{1}$. So the square $\varphi$ of left adjoints
of such a $1$-morphism is right Beck--Chevalley, with right mate its square
$\psi$ of right adjoints.
The mate lemma says that this is the only restriction.

\begin{lem}[mates, {\cite[Thm.~5.1]{abellan2026bifibrations}, \cref{rmk:models-mates}}]
\label{lem:mates}
Let $\E$ be an $(\infty,2)$-category.
\begin{enumerate}
\item
$\ell^{\natural}\colon \func(\Adj,\E) \to \func(\Delta^{1},\E)$
is a locally full inclusion. It exhibits $\func(\Adj,\E)$ as the locally full
sub-$(\infty,2)$-category whose objects are the left adjoints $u\colon x \to y$,
and whose $1$-morphisms from $u$ to $u'$ are the commutative squares for which
the lax square
\begin{equation*}
\begin{tikzcd}
x \ar[r, "f_{0}"] \ar[d, "u"'] & x' \ar[d, "u'"] \ar[dl, Rightarrow,
shorten=3mm, "\varphi"'] \\
y \ar[r, "f_{1}"'] & y'
\end{tikzcd}
\qquad \varphi\colon u'f_{0} \simeq f_{1}u \ ,
\end{equation*}
is right Beck--Chevalley, i.e.\
$\rmate{\varphi}\colon f_{0}u^{R} \Rightarrow u'^{R}f_{1}$
is invertible.
\item Dually,
$\rho^{\natural}\colon \func(\Adj,\E) \to \func(\Delta^{1},\E)$
is a locally full inclusion. It exhibits $\func(\Adj,\E)$ as the locally full
sub-$(\infty,2)$-category whose objects are the right adjoints $u\colon x \to
y$, and whose $1$-morphisms from $u$ to $u'$ are the commutative squares for
which the lax square
\begin{equation*}
\begin{tikzcd}
x \ar[r, "u"] \ar[d, "f_{0}"'] & y \ar[d, "f_{1}"] \ar[dl, Rightarrow,
shorten=3mm, "\psi"'] \\
x' \ar[r, "u'"'] & y'
\end{tikzcd}
\qquad \psi\colon f_{1}u \simeq u'f_{0} \ ,
\end{equation*}
is left Beck--Chevalley, i.e.\
$\lmate{\psi}\colon u'^{L}f_{1} \Rightarrow f_{0}u^{L}$
is invertible.
\end{enumerate}
\end{lem}

\begin{rmk}
\label{rmk:mates-2cat}
In
\cite[Thm.~5.1]{abellan2026bifibrations}, our right Beck--Chevalley squares are
called ``adjointable naturality squares''. Abell\'an's left adjoints are the
points of $\adjsp{1}$, the $1$-morphisms admitting a right adjoint, a unit, a
counit and the triangle identities
\cite[Def.~4.1.1]{abellangagnahaugseng2024straightening}.
\cref{lem:mates} also follows from the lax version
\cite[Cor.~4.8]{haugseng2021laxmonads}, in which $\ell^{\natural}$,
resp.\ $\rho^{\natural}$,
is an equivalence from adjunctions with colax, resp.\ lax, morphisms onto the
full sub-$(\infty,2)$-category of $\func(\Delta^{1},\E)$ on the left, resp.\
right, adjoints. Indeed, a morphism of adjunctions with left adjoint part
$\varphi$ has right adjoint part $\rmate{\varphi}$
\cite[Cor.~4.9]{haugseng2021laxmonads}, so it is strong if and only if
$\rmate{\varphi}$ is invertible.
(See also
\cref{prop:models-haugseng-adjunctions} and
\cref{prop:models-lax-transformations}(1).)
\end{rmk}

\begin{rmk}[equivalences satisfy mate conditions]
\label{rmk:mates-equivalences}
Let $\alpha$ be a commutative square of $\E$, drawn as in
\cref{def:lax-square}. If $f$ and $k$ are equivalences and $g$ and $h$ are
left adjoints, then $\alpha$ is right Beck--Chevalley. If $g$ and $h$ are
equivalences and $f$ and $k$ are right adjoints, then $\alpha$ is left
Beck--Chevalley.
If the equivalences are in fact the identities, the claim follows from
the triangle identities. In general, it follows from the identity case
and the compatibility of mate squares with pasting.
\end{rmk}

We can iterate the mate lemma to describe the $(\infty,2)$-category
$ \func (\Adj ^{N}, \E) $
inside
$ \func ((\Delta ^{1})^{N}, \E) $.
Before stating the iterated version we introduce some terminology.
We denote by
$ \pi _{i}\colon (\Delta ^{1})^{N}\to \Delta ^{1} $
the $ i $-th projection.
More generally, if
$ W = (w _{1},\ldots, w _{q}) $
is a tuple of indices in $ \{1,\ldots,N\} $, denote by
$ \pi _{W}\colon (\Delta ^{1})^{N} \to (\Delta ^{1})^{q} $
the map whose postcomposition with the $ i $-th projection
$ (\Delta ^{1})^{q}\to \Delta ^{1} $
is $ \pi _{w _{i}} $.
For a cube
$ C \colon (\Delta ^{1})^{N} \to \E $
and an index
$ 1\leq i\leq N $, an edge of direction $ i $ is an edge
$ \Delta ^{1} \to (\Delta ^{1})^{N} \xrightarrow{C} \E $,
where the former map projects to the identity at
$ \pi _{i} $ and to either $ 0 $ or $ 1 $ at $ \pi _{k},k\neq i $;
for a pair of indices $ 1\leq i<j\leq N $, a $ 2 $-face of direction $ (i,j) $
is a square
$ (\Delta ^{1})^{2}\to (\Delta ^{1})^{N} \xrightarrow{C} \E$,
where the former map projects to the identity at $ \pi _{(i,j)} $
and to either $ 0 $ or $ 1 $ at
$ \pi _{k},k\not\in \{i,j\} $.
We draw a $ 2 $-face of direction $ (i, j) $ with the edges of direction $ i $
horizontal.

\begin{cor}
\label{cor:mates-cubes}
Let $N \geq 1$
and
$\varepsilon_{1},\dots,\varepsilon_{N} \in \{\ell,\rho\}$,
and let
$J_{\varepsilon} := \varepsilon_{1} \times \dots \times
\varepsilon_{N}\colon (\Delta^{1})^{N} \to \Adj^{N}$.
Let
$C\colon (\Delta^{1})^{N} \to \E$
be a cube.
Then
$J_{\varepsilon}^{\natural}\colon \func(\Adj^{N},\E) \to
\func((\Delta^{1})^{N},\E)$
is a locally full inclusion with image described as follows:

The objects are cubes $ C $ whose edges of 
direction $i$ are left adjoints if
$\varepsilon_{i} = \ell$
and right adjoints if
$\varepsilon_{i} = \rho$,
and whose $2$-faces of directions $i < j$ are
\begin{itemize}
\item right Beck--Chevalley, with right Beck--Chevalley transpose, if
$\varepsilon_{i} = \varepsilon_{j} = \ell$,
\item left Beck--Chevalley, with left Beck--Chevalley transpose, if
$\varepsilon_{i} = \varepsilon_{j} = \rho$,
\item \dBC{} if
$(\varepsilon_{i},\varepsilon_{j}) = (\rho,\ell)$,
\item transposes of \dBC{} squares, if
$(\varepsilon_{i},\varepsilon_{j}) = (\ell,\rho)$.
\end{itemize}

The morphisms are
$\Phi\colon C \to C'$
between these cubes whose naturality squares at edges $e$ of direction $ i $,
drawn with $ C (e) $ and $ C' (e) $ vertical,
are right Beck--Chevalley if
$ \varepsilon _{i}=\ell $
and transposes of left Beck--Chevalley squares if
$ \varepsilon _{i}=\rho $.
\end{cor}

\begin{proof}
For
$N = 1$
this is \cref{lem:mates}. Let
$N \geq 2$
and
$\varepsilon' := (\varepsilon_{1},\dots,\varepsilon_{N-1})$,
assume the claim for $\varepsilon'$ and every $(\infty,2)$-category.
Up to a $ (-)^{\mathrm{co}} $ involution, we may assume that
$\varepsilon_{N} = \ell$
without loss of generality.
Factor
$J_{\varepsilon}^{\natural}$
as
\begin{align*}
\func\bigl(\Adj^{N-1},\func(\Adj,\E)\bigr)
\xrightarrow{\ (\ell^{\natural})_{\natural}\ }
&\func\bigl(\Adj^{N-1},\func(\Delta^{1},\E)\bigr) \\
\simeq&\func\bigl(\Delta^{1},\func(\Adj^{N-1},\E)\bigr)
\xrightarrow{\ (J_{\varepsilon'}^{\natural})_{\natural}\ }
\func\bigl(\Delta^{1},\func((\Delta^{1})^{N-1},\E)\bigr) \ ,
\end{align*}
with $\Delta^{1}$ the factor $N$. Both maps are locally full inclusions
by \cref{lem:mates}, the induction hypothesis and \cref{lem:fun-locally-full}.
So the composite is also a
locally full inclusion by \cref{lem:locally-full-pullback}.

Regard $C$ as a $1$-morphism from $C_{0}$ to $C_{1}$ of
$\func((\Delta^{1})^{N-1},\E)$,
where $ C _{0}, C _{1} $ are its restrictions to $0$ and $1$
in the factor $N$. Its naturality squares at
the edges of direction
$i < N$
are the $2$-faces $F$ of $C$ of directions $ (i, N) $.
By
\cref{lem:fun-locally-full} and the induction hypothesis, $C$ lies in the
image of
$(J_{\varepsilon'}^{\natural})_{\natural}$
if and only if its edges and $2$-faces of directions
$ \subset \{1,\ldots,N-1\} $
satisfy the conditions of the statement,
and every naturality square $F$ satisfies
\begin{enumerate}
\item[(a)] the transpose of $F$ is right Beck--Chevalley if
$\varepsilon_{i} = \ell$,
and $F$ is left Beck--Chevalley if
$\varepsilon_{i} = \rho$.
\end{enumerate}
Then $C$ lifts to
$\widetilde{C}\colon \Adj^{N-1} \to \func(\Delta^{1},\E)$,
which lies in the image of
$(\ell^{\natural})_{\natural}$
if and only if the edges of $C$ of direction $N$ are left adjoints and
$\widetilde{C}$ sends the $1$-morphisms of $\Adj^{N-1}$ to right
Beck--Chevalley squares, drawn with the edges of direction $N$ vertical
(\cref{lem:fun-locally-full}, \cref{lem:mates}(1)).

It remains to make the condition on the $1$-morphisms of $\Adj^{N-1}$ explicit.
These are composites of $1$-morphisms that are $l$ or $r$ in one factor and
identities in the others, and right Beck--Chevalley squares are closed under
pasting (\cref{lem:mate-correspondence}(2)).
So it suffices to consider the latter.

Let $i < N$, and let $F$ be a $2$-face of $C$ of direction $(i,N)$, with edges
$s\colon x \to y$ and $s'\colon x' \to y'$ of direction $i$ and edges
$p\colon x \to x'$ and $q\colon y \to y'$ of direction $N$.
Restricted to the factor $i$ of $\Adj^{N-1}$ at the vertices of $F$ in the
other factors, $\widetilde{C}$ is a functor
$\Adj \to \func(\Delta^{1},\E)$,
i.e.\ a $1$-morphism of $\func(\Adj,\E)$ with components $p$ and $q$.
Let $t\colon y \to x$ and $t'\colon y' \to x'$ be the other adjoints of $s$ and
$s'$ in its source and its target, so that it is a $1$-morphism from
$s \dashv t$ to $s' \dashv t'$ if
$\varepsilon_{i} = \ell$,
and from $t \dashv s$ to $t' \dashv s'$ if
$\varepsilon_{i} = \rho$.
Of $l$ and $r$, this functor sends the one that $\varepsilon_{i}$ selects to
$F$.
Let $F'$ be the commutative square to which it sends the other one.
We draw both with the edges of direction $N$ vertical:
\begin{equation*}
\begin{tikzcd}
x \ar[r, "s"] \ar[d, "p"'] & y \ar[d, "q"] \\
x' \ar[r, "s'"'] & y'
\end{tikzcd}
\qquad\qquad
\begin{tikzcd}
y \ar[r, "t"] \ar[d, "q"'] & x \ar[d, "p"] \\
y' \ar[r, "t'"'] & x'
\end{tikzcd}
\end{equation*}
As $i$ and $F$ vary, these squares are the images under $\widetilde{C}$ of all
the $1$-morphisms that are $l$ or $r$ in one factor and identities in the
others.
So $C$ lies in the image of
$J_{\varepsilon}^{\natural}$
if and only if,
besides the conditions on its edges and $2$-faces of directions
$ \subset \{1,\ldots,N-1\} $,
the edges of direction $N$ are left adjoints and every $F$ satisfies (a),
\begin{enumerate}
\item[(b)] $F$ is right Beck--Chevalley, and
\item[(c)] $F'$ is right Beck--Chevalley.
\end{enumerate}
It remains to compare (a), (b) and (c) with the conditions of the statement on
the $2$-faces of direction $(i,N)$.
By \cref{lem:unit-cube}, a functor
$\Adj \to \func(\Delta^{1},\E)$
sends $r$ to a square that, drawn with the right adjoints horizontal, is
equivalent to the right mate of the image of $l$, drawn with the left adjoints
vertical.

Let
$\varepsilon_{i} = \ell$.
Then $F'$ is equivalent to the right mate of the transpose of $F$.
So the left mate of $F'$ with respect to $s \dashv t$ and $s' \dashv t'$ is
equivalent to the transpose of $F$ (\cref{lem:mate-correspondence}(1)), which
is invertible.
Thus $F'$ is left, hence right, Beck--Chevalley (\cref{lem:mates-conjugate}),
and (c) always holds.
Conditions (a) and (b) say that $F$ is right Beck--Chevalley with right
Beck--Chevalley transpose.

Let
$\varepsilon_{i} = \rho$.
Then $F$ is equivalent to the right mate of the transpose of $F'$.
So the transpose of $F'$ is equivalent to the left mate of $F$ with respect to
$t \dashv s$ and $t' \dashv s'$ (\cref{lem:mate-correspondence}(1)), i.e.\
$F'$ is equivalent to the mirror of $F$.
Conditions (a) and (b) are equivalent (\cref{lem:mates-conjugate}), and (c)
says that the right mate of the mirror of $F$, the \dBC{} map of $F$, is
invertible.
So (a), (b) and (c) together say that $F$ is \dBC{}.
This gives the conditions on objects.

Let
$\Phi\colon C \to C'$
be a $1$-morphism between objects in the image, regarded as a $1$-morphism of
\begin{equation*}
\func\bigl(\Delta^{1},\func((\Delta^{1})^{N-1},\E)\bigr) \ .
\end{equation*}
By \cref{lem:fun-locally-full} and the induction hypothesis, it lies in the
image of
$(J_{\varepsilon'}^{\natural})_{\natural}$
if and only if its naturality squares at the edges of directions less than $N$
satisfy the condition of the statement, and its lift lies in the image of
$(\ell^{\natural})_{\natural}$
if and only if its components, the naturality squares of $\Phi$ at the edges
of direction $N$, are right Beck--Chevalley, drawn with those edges vertical
(\cref{lem:fun-locally-full}, \cref{lem:mates}(1)).
\end{proof}

\begin{lem}[pointwise adjunctions]
\label{lem:pointwise-adjunction}
Let $K$ and $\A$ be $(\infty,2)$-categories and let
$\alpha\colon F \Rightarrow G$
be a $1$-morphism of $\func(K,\A)$.
\begin{enumerate}
\item \cite[Cor.~4.2.12]{abellangagnahaugseng2024straightening} $\alpha$ is a
left adjoint if and only if every component $\alpha_{k}$ is a left adjoint and
every naturality square of $\alpha$ is right Beck--Chevalley
(\cref{rmk:models-mates}).
\item Let
$\beta\colon G \Rightarrow F$
be a $1$-morphism and
$\nu\colon \mathrm{id}_{F} \Rightarrow \beta\alpha$
a $2$-morphism of $\func(K,\A)$ such that $\nu_{k}$ witnesses
$\alpha_{k} \dashv \beta_{k}$
as unit for every $k \in K$. For
$g\colon k \to k'$
in $K$, let
$\varphi_{g}\colon \alpha_{k'} \circ Fg \simeq Gg \circ \alpha_{k}$
and
$n_{g}\colon Fg \circ \beta_{k} \simeq \beta_{k'} \circ Gg$
be the naturality equivalences of $\alpha$ and $\beta$. Then the right mate
$\rmate{\varphi_{g}}$, formed with the adjunctions
$\alpha_{k} \dashv \beta_{k}$
and
$\alpha_{k'} \dashv \beta_{k'}$
with units $\nu_{k}$ and $\nu_{k'}$, is equivalent to $n_{g}$.
In particular it is
invertible. Moreover $\nu$ witnesses
$\alpha \dashv \beta$
as unit. Dually for counits.
\end{enumerate}
\end{lem}

\begin{proof}
(1) As
$\func(\Adj,\func(K,\A)) \simeq \func(K,\func(\Adj,\A))$,
an adjunction in $\func(K,\A)$ with left adjoint $\alpha$ is a lift of
$\alpha\colon K \to \func(\Delta^{1},\A)$
along the locally full inclusion $\ell^{\natural}$ of \cref{lem:mates}(1),
and it
exists if and only if
$\alpha$ sends the objects and $1$-morphisms of $K$ into the image of
$\ell^{\natural}$.

(2) Restricted along
$g\colon \Delta^{1} \to K$,
$\nu$ is a $2$-morphism of $\func(\Delta^{1},\A)$ from
$\mathrm{id}_{Fg}$
to
$(\beta_{k},\beta_{k'},n_{g}) \circ (\alpha_{k},\alpha_{k'},\varphi_{g})$
with components $\nu_{k}$ and $\nu_{k'}$. So
$\rmate{\varphi_{g}} \simeq n_{g}$
by \cref{lem:unit-cube}, applied to adjunctions
$\alpha_{k} \dashv \beta_{k}$
and
$\alpha_{k'} \dashv \beta_{k'}$
with units $\nu_{k}$ and $\nu_{k'}$.

So $\alpha$ has a right adjoint $\beta'$ by (1), with unit $\nu'$ say, and by
adjunction
($\beta'^{\natural} \dashv \alpha^{\natural}$)
$\nu \simeq \alpha^{\natural}\tau \cdot \nu'$
for some
$\tau\colon \beta' \Rightarrow \beta$.
Its components are invertible, as
$(\beta_{k},\nu_{k})$
and
$(\beta'_{k},\nu'_{k})$
are right adjoints of $\alpha_{k}$ with units, hence initial objects of the
$\infty$-category of pairs of a $1$-morphism $s$ and a $2$-morphism
$\mathrm{id} \Rightarrow s \circ \alpha_{k}$
(proof of \cref{thm:adj-lifting}(2)); so $\tau$ is invertible, and
$\nu$ witnesses $\alpha \dashv \beta$ as unit (proof of
\cref{thm:adj-lifting}(2)). Counits follow by
$(-)^{\mathrm{co}}$.
\end{proof}

\begin{lem}[colimits in hom-$\infty$-categories]
\label{lem:hom-colimits}
Let $\A$ be an $(\infty,2)$-category, $a \in \A$ and $K$ a small
$\infty$-category.
Suppose that the tensor
$K \odot a$,
with the universal property
$\Hom_{\A}(K \odot a,-) \simeq \func(K,\Hom_{\A}(a,-))$
in $\func(\A,\Cat)$, exists in $\A$.
Let $u$ be the $1$-morphism
$K \odot a \to \mathrm{pt} \odot a \simeq a$
induced by
$K \to \mathrm{pt}$,
so that the components of $u^{\natural}$ are the
constant-diagram functors
$\Hom_{\A}(a,e) \to \func(K,\Hom_{\A}(a,e))$.
If every
$\Hom_{\A}(a,e)$
has $K$-indexed colimits and every $g_{\natural}$, for a $1$-morphism
$g\colon e \to e'$,
preserves them, then $u$ has a right adjoint
$c\colon a \to K \odot a$,
and
$c^{\natural}\colon \func(K,\Hom_{\A}(a,e)) \to \Hom_{\A}(a,e)$
is $\colim_{K}$, naturally in $e$.
\end{lem}

\begin{proof}
The component of $u^{\natural}$ at $e$ has the left adjoint $\colim_{K}$.
As $g_{\natural}$ is applied pointwise, the naturality square of
$u^{\natural}$ at $g$ has the left mate
$\colim_{K}(g_{\natural})_{\natural} \Rightarrow g_{\natural}\colim_{K}$,
the canonical map, which is invertible as $g_{\natural}$ preserves $K$-indexed
colimits. So the dual of \cref{lem:pointwise-adjunction}(1) gives an
adjunction
$l \dashv u^{\natural}$
in $\func(\A,\Cat)$, where the components of $l$ are the $\colim_{K}$.
As
$\A\opcat \to \func(\A,\Cat)$,
$x \mapsto \Hom_{\A}(x,-)$,
$f \mapsto f^{\natural}$,
is fully faithful (\cref{lem:yoneda}(1)),
$l = c^{\natural}$
for a unique
$c\colon a \to K \odot a$,
and the unit and counit of
$l \dashv u^{\natural}$,
with their triangle identities, lift uniquely to $\A\opcat$, where they
witness
$c \dashv u$
(\cref{thm:adj-lifting}(3)), i.e.\
$u \dashv c$
in $\A$.
\end{proof}

\begin{rmk}[\dBC{} squares]
\label{rmk:double-BC-squares}
Draw
$\Delta^{1} \times \Delta^{1}$
with the first factor horizontal. For
$N = 2$
and
$(\varepsilon_{1},\varepsilon_{2}) = (\rho,\ell)$,
\cref{cor:mates-cubes} says that
$(\rho \times \ell)^{\natural}\colon \func(\Adj \times \Adj,\E) \to
\func(\Delta^{1} \times \Delta^{1},\E)$
is a locally full inclusion whose objects are the commutative squares $\alpha$
as in \cref{def:lax-square} with $f$, $k$ right adjoints and $g$, $h$ left
adjoints that are \dBC{}, which is
\cite[Prop.~2.12(3)]{cnossenlenzlinskens2025universal}. The \dBC{} map of
such an $\alpha$ appears in a cross term. Let
$\Phi\colon \Adj \times \Adj \to \E$
with
$\Phi(\rho \times \ell) \simeq \alpha$.
Restricted along
$\mathrm{id} \times \ell$,
$\Phi$ is a $1$-morphism of $\func(\Adj,\E)$ from
$f^{L} \dashv f$
to
$k^{L} \dashv k$,
with naturality squares $\alpha$ at $r$ and
$\Phi(\ell \times \ell)$
at $l$, so
$\Phi(\ell \times \ell)$
is equivalent to the mirror of $\alpha$ (\cref{lem:unit-cube},
\cref{lem:mate-correspondence}(1)). Restricted along
$\ell \times \mathrm{id}$,
$\Phi$ is a $1$-morphism from
$h \dashv h^{R}$
to
$g \dashv g^{R}$,
with naturality squares the mirror at $l$ and the cross term
$\Phi(\ell \times \rho)$
at $r$. So, by \cref{lem:unit-cube}, the \dBC{} map of $\alpha$, the right mate
of its mirror, is equivalent to the $2$-morphism of the commutative square
$\Phi(\ell \times \rho)$,
drawn with the first factor vertical. In particular, it is invertible.
\end{rmk}

\begin{rmk}
\label{rmk:double-BC}
Let $\alpha$ be a commutative square as in \cref{def:lax-square} with $f$, $k$
right adjoints and $g$, $h$ left adjoints, and let it be left, equivalently
right (\cref{lem:mates-conjugate}), Beck--Chevalley. By \cref{lem:mates}, it is
then a morphism of adjunctions both from
$f^{L} \dashv f$
to
$k^{L} \dashv k$
and from
$g \dashv g^{R}$
to
$h \dashv h^{R}$.
Yet it need not underlie an adjunction in $\func(\Adj,\E)$,
which by \cref{cor:mates-cubes} means that it is moreover \dBC{}.

For example, if $ f\colon x\to y $ in $ \Cat $
has both adjoints $ f ^{L} $ and $ f ^{R} $,
the square
\begin{equation*}
\begin{tikzcd}
x \arrow[r, "\mathrm{id}"]\arrow[d, "\mathrm{id}"]
&x \arrow[d, "f"]\\
x \arrow[r, "f"]
&y
\end{tikzcd}
\end{equation*}
is left and right Beck--Chevalley if and only if $ f $ is fully faithful.
Double Beck--Chevalley, on the other hand, further asks
$ f ^{L}\simeq f ^{R} $.
\end{rmk}

%% file: hybrid.tex
\section{Two-dimensional localizations}
\label{sec:hybrid}

A \emph{two-dimensional localization} is a left adjoint that
makes the $1$-morphisms of a class $I$
left adjoints and those of a class $P$ right adjoints, with Beck--Chevalley
conditions along the squares of $I$ and $P$, and the squares of a class $Q$
\dBC{}, all at once and universally.
The right adjoint of a two-dimensional localization is a locally full inclusion
of the local objects and morphisms, similar to
the local object description of a Bousfield localization.
We will then discuss the compatibility of two-dimensional localizations
with symmetric monoidal structures.
Note that while it is possible to incorporate a Bousfield localization
into a two-dimensional localization, we refrain from adding more
complexity to the theory.
For applications like descent of \twoFF{}s, it is possible to
invert certain $ 1 $-morphisms after a two-dimensional localization stage.

\input{hybrid-01-local.tex}

\input{hybrid-02-stage.tex}

\input{hybrid-03-presentable.tex}
\input{hybrid-04-monoidal.tex}

%% file: hybrid-01-local.tex
\subsection{Local objects}
\label{subsec:hybrid-local}

The goal of this subsection is to define the category of local objects and
local morphisms, which finds the $ 2 $-dimensional localizations of
an $ (\infty, 2) $-category $ \D $ inside $ \D $ itself,
similar to how the Bousfield localization of an $ (\infty, 1) $-category
is realized as a full subcategory.

Let $\D$ be an $(\infty,2)$-category, and let
$I$,
$P \subset \func(\Delta^{1},\D)$
be locally full sub-$(\infty,2)$-categories. We write the objects of $I$ as
$i\colon x \to y$, and its $1$-morphisms, which are commutative squares, as
$\sigma = (a,b)\colon i \to i'$,
drawn with $i$ and $i'$ vertical as in \cref{lem:mates}(1); likewise
$p\colon x \to y$
and
$\tau = (a,b)\colon p \to p'$
for $P$, drawn with $p$ and $p'$ horizontal as in \cref{lem:mates}(2).
We will abuse notation and write $ \sigma\in I\cap P $ for a square
$ \sigma \in \D $ when the square $ \sigma $ lies in $ I $ when it is read as
a morphism between the vertical edges, and lies in $ P $ when it is read as
a morphism between the horizontal edges.
We will never use $ I\cap P $ for the intersection of the classes of
$ 1 $-morphisms.
Applying $\Hom_{\D}(-,z)$ reflects a square in its antidiagonal
(the diagonal through $x'$ and $y$), so $i^{\natural}$ is drawn
horizontal in (O2) and $p^{\natural}$ vertical in (O2') below.

Similar to a Bousfield localization, local objects and local morphisms
are placed on the second variable of $ \Hom $ for testing.

\begin{defi}
\label{def:hybrid-local-ip}
An object $z \in \D$ is \emph{$(I,P)$-local} if
\begin{enumerate}
\item[(O1)] for every object $i\colon x \to y$ of $I$, the functor
$i^{\natural}\colon \Hom_{\D}(y,z) \to \Hom_{\D}(x,z)$
has a left adjoint $(i^{\natural})^{L}$;
\item[(O2)] for every $1$-morphism
$\sigma = (a,b)\colon (i\colon x \to y) \to (i'\colon x' \to y')$
of $I$, the commutative square
\begin{equation*}
\begin{tikzcd}[column sep=large]
\Hom_{\D}(y',z) \ar[r, "i'^{\natural}"] \ar[d, "b^{\natural}"'] &
\Hom_{\D}(x',z) \ar[d, "a^{\natural}"] \ar[dl, Rightarrow, shorten=4mm] \\
\Hom_{\D}(y,z) \ar[r, "i^{\natural}"'] & \Hom_{\D}(x,z)
\end{tikzcd}
\end{equation*}
filled by $\sigma$ is left Beck--Chevalley, i.e.\
$(i^{\natural})^{L}a^{\natural} \Rightarrow b^{\natural}(i'^{\natural})^{L}$
is invertible;
\item[(O1')] for every object $p\colon x \to y$ of $P$, the functor
$p^{\natural}\colon \Hom_{\D}(y,z) \to \Hom_{\D}(x,z)$
has a right adjoint $(p^{\natural})^{R}$;
\item[(O2')] for every $1$-morphism
$\tau = (a,b)\colon (p\colon x \to y) \to (p'\colon x' \to y')$
of $P$, the commutative square
\begin{equation*}
\begin{tikzcd}[column sep=large]
\Hom_{\D}(y',z) \ar[r, "b^{\natural}"] \ar[d, "p'^{\natural}"'] &
\Hom_{\D}(y,z) \ar[d, "p^{\natural}"] \ar[dl, Rightarrow, shorten=4mm] \\
\Hom_{\D}(x',z) \ar[r, "a^{\natural}"'] & \Hom_{\D}(x,z)
\end{tikzcd}
\end{equation*}
filled by $\tau$ is right Beck--Chevalley, i.e.\
$b^{\natural}(p'^{\natural})^{R} \Rightarrow (p^{\natural})^{R}a^{\natural}$
is invertible.
\end{enumerate}
A $1$-morphism $g\colon z \to z'$ between $(I,P)$-local objects is
\emph{$(I,P)$-local} if
\begin{enumerate}
\item[(M)] for every object $i\colon x \to y$ of $I$, the square
\begin{equation*}
\begin{tikzcd}[column sep=large]
\Hom_{\D}(y,z) \ar[r, "i^{\natural}"] \ar[d, "g_{\natural}"'] &
\Hom_{\D}(x,z) \ar[d, "g_{\natural}"] \ar[dl, Rightarrow, shorten=4mm, "="'] \\
\Hom_{\D}(y,z') \ar[r, "i^{\natural}"'] & \Hom_{\D}(x,z')
\end{tikzcd}
\end{equation*}
given by associativity is left Beck--Chevalley, i.e.\
$(i^{\natural})^{L}g_{\natural} \Rightarrow g_{\natural}(i^{\natural})^{L}$
is invertible;
\item[(M')] for every object $p\colon x \to y$ of $P$, the square
\begin{equation*}
\begin{tikzcd}[column sep=large]
\Hom_{\D}(y,z) \ar[r, "g_{\natural}"] \ar[d, "p^{\natural}"'] &
\Hom_{\D}(y,z') \ar[d, "p^{\natural}"] \ar[dl, Rightarrow, shorten=4mm, "="'] \\
\Hom_{\D}(x,z) \ar[r, "g_{\natural}"'] & \Hom_{\D}(x,z')
\end{tikzcd}
\end{equation*}
given by associativity is right Beck--Chevalley, i.e.\
$g_{\natural}(p^{\natural})^{R} \Rightarrow (p^{\natural})^{R}g_{\natural}$
is invertible.
\end{enumerate}
Let
$\Pc_{I,P} \subset \D$
be the locally full sub-$(\infty,2)$-category of $(I,P)$-local objects and
$1$-morphisms.
\end{defi}

By \cref{lem:mate-correspondence}(2), $(I,P)$-local $1$-morphisms are closed
under composition and contain the identities, and both classes are closed
under equivalence, so $\Pc_{I,P}$ exists (\cref{lem:locally-full-sub}).
In particular, every equivalence between $(I,P)$-local objects is
$(I,P)$-local (\cref{rmk:mates-equivalences}). For
$P = \emptyset$,
resp.\
$I = \emptyset$,
only (O1), (O2) and (M), resp.\ (O1'), (O2') and (M'), remain, and
$\Pc_{I,P} = \Pc_{I,\emptyset} \cap \Pc_{\emptyset,P}$.
The
$(\emptyset,P)$-local objects and $1$-morphisms of $\D$ are the
$(P,\emptyset)$-local ones of $\D^{\mathrm{co}}$, so statements about
$\Pc_{I,\emptyset}$ dualize to $\Pc_{\emptyset,P}$ by $(-)^{\mathrm{co}}$.
We write $\{\sigma\}$ for the locally full sub-$(\infty,2)$-category of
$\func(\Delta^{1},\D)$ generated by a $1$-morphism or a commutative square
$\sigma$, and $\{s_{j}\}_{j}$, or just $\{s_{j}\}$, for the one whose objects
are the $1$-morphisms $s_{j}$ and whose $1$-morphisms are the equivalences. As
(O2) is closed under composition of squares and holds for identity squares,
hence for equivalences (\cref{lem:mate-correspondence}(2)), if $I$ is
generated by a class $S$ of objects and a class $T$ of $1$-morphisms, then
$\Pc_{I,\emptyset}$ is the intersection of the
$\Pc_{\{s\},\emptyset}$,
$s \in S$,
and the
$\Pc_{\{\sigma\},\emptyset}$,
$\sigma \in T$;
and an object is
$(\{\sigma\},\emptyset)$-local
if and only if it satisfies (O1) for the source and the target of $\sigma$ and
(O2) for $\sigma$. Likewise for $\Pc_{\emptyset,P}$.

Let $Q$ be a class of commutative squares of $\D$ in $I \cap P$, i.e.\ of
$1$-morphisms
$\sigma = (i,i')\colon (p\colon x \to y) \to (p'\colon x' \to y')$
of $P$, drawn with $p$, $p'$ horizontal, such that
$(p,p')\colon i \to i'$
is a $1$-morphism of $I$, drawn with $i$, $i'$ vertical. For every commutative
square $\sigma$ of $\D$ written in this way, in $Q$ or not, and $z \in \D$ let
$\Hom_{\D}(\sigma,z)$
be the commutative square
\begin{equation*}
\begin{tikzcd}[column sep=large]
\Hom_{\D}(y',z) \ar[r, "i'^{\natural}"] \ar[d, "p'^{\natural}"'] &
\Hom_{\D}(y,z) \ar[d, "p^{\natural}"] \ar[dl, Rightarrow, shorten=4mm] \\
\Hom_{\D}(x',z) \ar[r, "i^{\natural}"'] & \Hom_{\D}(x,z)
\end{tikzcd}
\end{equation*}
filled by $\sigma$ and read as a lax square.
It can be regarded as both
the square of (O2) for
$(p,p')\colon i \to i'$
and that of (O2') for $\sigma$. For $g\colon z \to z'$ let
$\Hom_{\D}(\sigma,g)\colon \Hom_{\D}(\sigma,z) \to \Hom_{\D}(\sigma,z')$
be postcomposition with $g$, a $1$-morphism of
$\func(\Delta^{1} \times \Delta^{1},\Cat)$.

For $ (I, P) $-local objects $ z $, we impose a further \dBC{} condition.

\begin{defi}
\label{def:hybrid-local}
Let $z$ be an $(I,P)$-local object, and let
$\sigma = (i,i')\colon p \to p'$
be in $Q$. Then $i^{\natural}$, $i'^{\natural}$ have left adjoints by (O1),
$p^{\natural}$, $p'^{\natural}$ have right adjoints by (O1'), and
$\Hom_{\D}(\sigma,z)$
is left Beck--Chevalley by (O2) for
$(p,p')\colon i \to i'$,
equivalently by (O2') for $\sigma$ (\cref{lem:mates-conjugate}). The object
$z$ satisfies (D) for $\sigma$ if
\begin{enumerate}
\item[(D)]
$\Hom_{\D}(\sigma,z)$
is \dBC{}, i.e.\ its \dBC{} map
\begin{equation*}
(i'^{\natural})^{L}(p^{\natural})^{R} \Longrightarrow
(p'^{\natural})^{R}(i^{\natural})^{L}\colon \Hom_{\D}(x,z) \to
\Hom_{\D}(y',z)
\end{equation*}
is invertible.
\end{enumerate}
An object $ z $ is said to be \emph{$(I,P,Q)$-local} if it satisfies (D) for
every $\sigma$ in $Q$.
All $ (I, P) $-local morphisms between $ (I, P, Q) $-local objects
are said to be $ (I, P, Q) $-local.
Let
$\Pc_{I,P,Q} \subset \D$,
or $\Pc_{I,P,Q}(\D)$ when $\D$ needs to be named, be the full
sub-$(\infty,2)$-category of $ \Pc _{I, P} $ spanned by the $ (I, P, Q) $-local
objects. Equivalently, it is the locally full sub-$(\infty,2)$-category of $\D$
spanned by
$(I,P,Q)$-local objects and $1$-morphisms.
\end{defi}

By \cref{cor:mates-cubes}, (D) says that
$\Hom_{\D}(\sigma,z)$
lies in the image of the locally full inclusion
$(\rho \times \ell)^{\natural}\colon \func(\Adj \times \Adj,\Cat) \to
\func(\Delta^{1} \times \Delta^{1},\Cat)$,
with the first factor horizontal. As for $\Pc_{I,P}$, $\Pc_{I,P,Q}$
exists by \cref{lem:mate-correspondence}(2) and \cref{lem:locally-full-sub},
and
$\Pc_{I,P,\emptyset} = \Pc_{I,P}$.

Postcomposing the enriched Yoneda embedding
$y\colon \D \to \func(\D\opcat,\Cat)$
(\cref{lem:yoneda}) with
$(\mathrm{ev}\opcat)^{\natural}$,
where
$\mathrm{ev}\colon \Delta^{1} \times I \to \D$,
and using
$(\Delta^{1})\opcat \simeq \Delta^{1}$
gives a functor
\begin{equation*}
R_{I}\colon \D \longrightarrow \func\bigl(I\opcat,\func(\Delta^{1},\Cat)\bigr)
\ , \qquad R_{I}(d)(i) = i^{\natural} \ ,
\end{equation*}
and likewise
$R_{P}\colon \D \to \func(P\opcat,\func(\Delta^{1},\Cat))$.
The functor $R_{I}$ sends a $1$-morphism
$\sigma\colon i \to i'$
of $I$ to the square of (O2) for $\sigma$, from $i'^{\natural}$ to
$i^{\natural}$, and $f\colon d \to d'$ to the transformation with components
$f_{\natural}$ whose naturality squares are the squares of (M).
Restricting $y$ along
$\mathrm{ev}\colon \coprod_{Q}(\Delta^{1} \times \Delta^{1}) \to \D$
and using the equivalence
$(\Delta^{1} \times \Delta^{1})\opcat \simeq \Delta^{1} \times \Delta^{1}$
that also exchanges the factors gives
\begin{equation*}
R_{Q}\colon \D \longrightarrow \prod_{Q}\func(\Delta^{1} \times \Delta^{1},\Cat)
\ , \qquad R_{Q}(d)(\sigma) = \Hom_{\D}(\sigma,d) \ .
\end{equation*}

\begin{thm}
\label{thm:hybrid-pullback}
Let
$V\colon \mathcal{T} \to \mathcal{B}$
be the functor
\begin{equation*}
\begin{gathered}
\func\bigl(I\opcat,\func(\Adj,\Cat)\bigr) \times
\func\bigl(P\opcat,\func(\Adj,\Cat)\bigr) \times
\prod_{Q}\func(\Adj \times \Adj,\Cat) \\
\xrightarrow{\ (\rho^{\natural})_{\natural} \times (\ell^{\natural})_{\natural}
\times \prod_{Q}(\rho \times \ell)^{\natural}\ }
\func\bigl(I\opcat,\func(\Delta^{1},\Cat)\bigr) \times
\func\bigl(P\opcat,\func(\Delta^{1},\Cat)\bigr) \times
\prod_{Q}\func(\Delta^{1} \times \Delta^{1},\Cat) \ .
\end{gathered}
\end{equation*}
Then $V$ is a locally full inclusion, and there are a functor
$\widetilde{R}\colon \Pc_{I,P,Q} \to \mathcal{T}$
and an equivalence
$\chi$ filling the commutative square
\begin{equation}
\label{eq:hybrid-pullback}
\begin{tikzcd}[column sep=large]
\Pc_{I,P,Q} \ar[r, "\widetilde{R}"] \ar[d, "\iota"'] & \mathcal{T}
\ar[d, "V"] \ar[dl, Rightarrow, shorten=4mm, "\chi"'] \\
\D \ar[r, "{(R_{I},R_{P},R_{Q})}"'] & \mathcal{B} \ .
\end{tikzcd}
\end{equation}
Moreover, the square is a pullback of $ (\infty,2) $-categories.
\end{thm}

\begin{rmk}
\label{rmk:hybrid-pullback}
As $V$ is a monomorphism, the pair $(\widetilde{R},\chi)$ is unique up to a
contractible space of choices. Thus the commutative square in the statement
does not involve any choice.

The functor
$\widetilde{R}$ sends $d$ to the adjunctions
$(i^{\natural})^{L} \dashv i^{\natural}$
and
$p^{\natural} \dashv (p^{\natural})^{R}$
and the squares
$\Hom_{\D}(\sigma,d)$
with their adjoints, and $\chi$ identifies their right adjoints, their left
adjoints and their underlying squares with the $i^{\natural}$, the
$p^{\natural}$ and the $\Hom_{\D}(\sigma,d)$.
\end{rmk}

The exchange of $\ell$ and $\rho$ reflects the contravariance of
$\Hom_{\D}(-,d)$, which takes left adjoints to right adjoints; for $Q$ it comes
with the exchange of the two factors of
$\Delta^{1} \times \Delta^{1}$,
as $\Hom_{\D}(-,d)$ reflects squares in their antidiagonal. The proof shows
more generally that a presheaf $X$ on $\D$ lies in the image of $V$ after
restriction along $\mathrm{ev}$ if and only if it satisfies (O1), (O2), (O1'),
(O2') and (D) with $X(s)$ in place of $s^{\natural}$, and that a
transformation between such presheaves does if and only if it satisfies (M)
and (M').

\begin{proof}
The pullback of $V$ along
$(R_{I},R_{P},R_{Q})$
is the fibre product over $\D$ of the pullbacks of the three factors of $V$
along $R_{I}$, $R_{P}$ and $R_{Q}$. We show that the factors are locally full
inclusions, so that $V$ and the fibre product are locally full inclusions
(\cref{lem:locally-full-pullback}), and that the image of the fibre product is
$\Pc_{I,P,Q}$. Then the fibre product is equivalent to $\iota$ over $\D$
(\cref{lem:locally-full-sub}), which gives $\widetilde{R}$ and $\chi$ such that
the square filled by $\chi$ is a pullback. The pair $(\widetilde{R},\chi)$ is
a point of the fibre of
$V_{\natural}\colon \mapp(\Pc_{I,P,Q},\mathcal{T}) \to
\mapp(\Pc_{I,P,Q},\mathcal{B})$
over
$(R_{I},R_{P},R_{Q})\iota$,
which is contractible as $V$ is a monomorphism. As
$\Pc_{I,P,Q}$
is the full sub-$(\infty,2)$-category of
$\Pc_{I,P} = \Pc_{I,\emptyset} \cap \Pc_{\emptyset,P}$
on the $(I,P,Q)$-local objects, it suffices to identify the first two pullbacks
with
the inclusions of
$\Pc_{I,\emptyset}$
and
$\Pc_{\emptyset,P}$,
and the third with that of a locally full sub-$(\infty,2)$-category whose
$(I,P)$-local objects are the $Q$-local ones and which contains the
$1$-morphisms of
$\Pc_{I,P}$
between them.

The functor
$(\rho^{\natural})_{\natural}$
is a locally full inclusion by \cref{lem:mates}(2) and
\cref{lem:fun-locally-full}, hence so is its pullback along $R_{I}$
(\cref{lem:locally-full-pullback}(1)). Its objects are the $d$ for which
$R_{I}(d)$
sends the objects and $1$-morphisms of $I\opcat$ into the image of
$\rho^{\natural}$,
and its $1$-morphisms are the
$f\colon d \to d'$
for which
$R_{I}(f) \in \func\bigl(\Delta^{1} \times I\opcat,\func(\Delta^{1},\Cat)\bigr)$
does (\cref{lem:locally-full-sub}). By \cref{lem:mates}(2),
$R_{I}(d)(i) = i^{\natural}$
lies in the image of $\rho^{\natural}$ if and only if it has a left adjoint,
which is
(O1), and the square $R_{I}(d)(\sigma)$ of (O2), a $1$-morphism from
$i'^{\natural}$ to $i^{\natural}$, if and only if it is left Beck--Chevalley,
which is (O2). Let $d$, $d'$ be $(I,\emptyset)$-local. Then $R_{I}(f)$
restricts to $R_{I}(d)$ on
$\{0\} \times I\opcat$
and to $R_{I}(d')$ on
$\{1\} \times I\opcat$,
and every other $1$-morphism of
$\Delta^{1} \times I\opcat$
is a composite of one in
$\{1\} \times I\opcat$
and one of the form
$(0 \to 1,\mathrm{id}_{i})$,
which $R_{I}(f)$ sends to the square of (M) at $i$.
As the image of $\rho^{\natural}$
is closed under composition, $R_{I}(f)$ sends all $1$-morphisms into it if and
only if the squares of (M) lie in it, i.e.\ are left Beck--Chevalley, which is
(M). So the first pullback is the inclusion of $\Pc_{I,\emptyset}$, and
likewise, with \cref{lem:mates}(1) in place of \cref{lem:mates}(2), the second
is that of $\Pc_{\emptyset,P}$.

The functor
$\prod_{Q}(\rho \times \ell)^{\natural}$
is a locally full inclusion by \cref{cor:mates-cubes} and
\cref{lem:fun-locally-full}, hence so is its pullback along $R_{Q}$, whose
objects $d$, resp.\ $1$-morphisms $f$, are those for which every
$R_{Q}(d)(\sigma) = \Hom_{\D}(\sigma,d)$,
resp.\
$R_{Q}(f)(\sigma) = \Hom_{\D}(\sigma,f)$,
lies in the image of
$(\rho \times \ell)^{\natural}$
(\cref{lem:locally-full-pullback}(1)). By \cref{cor:mates-cubes}, the
condition on $d$ says that every
$\Hom_{\D}(\sigma,d)$
is \dBC{}, which for $(I,P)$-local $d$ is (D), and that on $f$ holds for the
$1$-morphisms of
$\Pc_{I,P}$. Finally, by \cref{lem:mates} and \cref{cor:mates-cubes}, a
lift of
$(R_{I},R_{P},R_{Q})(d)$
along $V$ consists of adjunctions with right adjoints the $i^{\natural}$ and
with left adjoints the $p^{\natural}$, and of the squares
$\Hom_{\D}(\sigma,d)$
with their adjoints, so $\widetilde{R}$ and $\chi$ are as described in
\cref{rmk:hybrid-pullback}.
\end{proof}

Recall that the Beck--Chevalley conditions on $1$-morphisms arise
from the coherence of the adjunctions, as in
\cref{lem:unit-cube}.

For a commutative square
$\sigma = (i,i')\colon p \to p'$
of an $(\infty,2)$-category $\E$, drawn with $p$, $p'$ horizontal, being
\dBC{} needs $i$, $i'$ to be left adjoints and $p$,
$p'$ right adjoints, as for
$\Hom_{\D}(\sigma,z)$
in (D). By \cref{cor:mates-cubes}, the \dBC{} squares of $\E$ are the
image of the locally full inclusion
$(\rho \times \ell)^{\natural}\colon \func(\Adj \times \Adj,\E) \to
\func(\Delta^{1} \times \Delta^{1},\E)$,
with the first factor horizontal. The local objects detect them, and likewise
left and right adjoints and Beck--Chevalley squares:

\begin{lem}
\label{lem:hybrid-repr}
The following are equivalent:
\begin{enumerate}
\item Every object and every $1$-morphism of $\D$ is $(I,P,Q)$-local, i.e.\
$\Pc_{I,P,Q} = \D$;
\item The objects of $I$ are left adjoints and
its $1$-morphisms right Beck--Chevalley, the objects of $P$ are right adjoints
and its $1$-morphisms left Beck--Chevalley, and the squares of $Q$ are \dBC{}.
\end{enumerate}
\end{lem}

\begin{proof}
As $\Pc_{I,P}$ is the intersection of the
$\Pc_{\{s\},\emptyset}$
and
$\Pc_{\{\sigma\},\emptyset}$
over the objects $s$ and $1$-morphisms $\sigma$ of $I$ and of their analogues
for $P$, and $\Pc_{I,P,Q}$ is full in $\Pc_{I,P}$ on the $(I,P,Q)$-local
objects, it
suffices to treat these and (D) for the $\sigma \in Q$.
The enriched Yoneda embedding
$h\colon \D\opcat \to \func(\D,\Cat)$,
$d \mapsto \Hom_{\D}(d,-)$,
is fully faithful (\cref{lem:yoneda}(1)) and takes an
adjunction $l \dashv r$ of $\D$ to
$r^{\natural} \dashv l^{\natural}$
with the same unit and counit \eqref{eq:hom-adjunctions}. So
$s\colon x \to y$
is a left adjoint if and only if
$s^{\natural}\colon h(y) \to h(x)$
is a right adjoint. By
\cref{lem:pointwise-adjunction}(1), dualized, this holds if and only if its
components
$s^{\natural}\colon \Hom_{\D}(y,z) \to \Hom_{\D}(x,z)$
are right adjoints and its naturality squares, which are the squares of (M),
are left Beck--Chevalley, i.e.\ if and only if
$\Pc_{\{s\},\emptyset} = \D$.
For
$\sigma = (a,b)\colon s \to s'$
between left adjoints, $h$ takes the right mate
$as^{R} \Rightarrow s'^{R}b$
to the left mate of $h(\sigma)$, whose components are the $2$-morphisms of
(O2). As $h$ reflects invertibility and invertibility in $\func(\D,\Cat)$ is
tested on components, $\sigma$ is right Beck--Chevalley if and only if (O2)
holds for $\sigma$ at every object, i.e., by the first claim for $s$ and $s'$,
if and only if
$\Pc_{\{\sigma\},\emptyset} = \D$.
The claims for $P$ follow by $(-)^{\mathrm{co}}$.

Let
$\sigma = (i,i')\colon p \to p'$
be a square of $Q$, and let
$\Pc_{I,P} = \D$.
Then $i$ and $i'$ are left adjoints and $p$ and $p'$ right adjoints, as
objects of $I$ and $P$, and $\sigma$ is left Beck--Chevalley,
as a $1$-morphism of $P$.
As $h$ takes $l \dashv r$ to
$r^{\natural} \dashv l^{\natural}$
with the same unit and counit, it takes the \dBC{} map of $\sigma$, the right
mate of its mirror (\cref{def:double-BC}), to
the left mate of the right mirror of
$\Hom_{\D}(\sigma,-)$,
which is the \dBC{} map of
$\Hom_{\D}(\sigma,-)$
by \cref{lem:double-BC-order}; its components are those of (D). As $h$
is fully faithful and invertibility in $\func(\D,\Cat)$ is tested on
components, $\sigma$ is \dBC{} if and only if every object of $\D$ satisfies
(D) for $\sigma$.
\end{proof}

Locality is tested on hom-$\infty$-categories, so it transfers along
adjunctions.

\begin{prop}
\label{prop:hybrid-transfer}
\leavevmode
\begin{enumerate}
\item Let
$L \dashv R$
be an adjunction of $(\infty,2)$-categories with
$L\colon \D \to \C$,
let $L(I)$,
$L(P) \subset \func(\Delta^{1},\C)$
be the locally full sub-$(\infty,2)$-categories generated by the images of $I$
and $P$ under $L_{\natural}$, and let $L(Q)$ be the class of images of the
squares of $Q$. Then an object $c$ of $\C$ is
$(L(I),L(P),L(Q))$-local
if and only if $Rc$ is $(I,P,Q)$-local, and a $1$-morphism $g$ between such
objects is
$(L(I),L(P),L(Q))$-local
if and only if $Rg$ is $(I,P,Q)$-local.
\item Let $I'$,
$P' \subset \func(\Delta^{1},\D)$
be locally full sub-$(\infty,2)$-categories containing $I$, resp.\ $P$, whose
objects are coproducts
$\coprod_{k}K_{k} \odot s_{k}$
of tensors by small $\infty$-categories $K_{k}$, with each $s_{k}$ an object of
$I$, resp.\ $P$, or an identity. Then
$\Pc_{I',P',Q}$
is the full sub-$(\infty,2)$-category of
$\Pc_{I,P,Q}$
on the objects that satisfy (O2) for the $1$-morphisms of $I'$ and (O2') for
those of $P'$.
\end{enumerate}
\end{prop}

\begin{proof}
(1) The equivalence \eqref{eq:adjunction-homs} is natural in both variables.
So for a $1$-morphism $s$ and a commutative square $\sigma$ of $\D$ it
identifies $(Ls)^{\natural}$, $g_{\natural}$ and
$\Hom_{\C}(L\sigma,c)$
with $s^{\natural}$, $(Rg)_{\natural}$ and
$\Hom_{\D}(\sigma,Rc)$.
Hence the squares of \cref{def:hybrid-local-ip,def:hybrid-local} for the images
of the objects and $1$-morphisms of $I$ and $P$ and of the squares of $Q$, at
$c$ and $g$, are equivalent to those for $I$, $P$ and $Q$ at $Rc$ and $Rg$.

(2) As $I \subset I'$, every $(I',\emptyset)$-local object and $1$-morphism is
$(I,\emptyset)$-local. Conversely, we show that every object of
$\Pc_{I,\emptyset}$
satisfies (O1) and every $1$-morphism satisfies (M) for the objects of $I'$.
Let $\iota_{I}$ be the inclusion of
$\Pc_{I,\emptyset}$
into $\D$. A $1$-morphism
$s\colon x \to y$
of $\D$ gives the $1$-morphism
\begin{equation*}
s^{\natural}\colon \Hom_{\D}(y,\iota_{I}-) \Longrightarrow
\Hom_{\D}(x,\iota_{I}-)
\end{equation*}
of
$\func(\Pc_{I,\emptyset},\Cat)$,
whose components are the functors of (O1) and whose naturality squares are the
squares of (M). By \cref{lem:pointwise-adjunction}(1), dualized, it is a right
adjoint if and only if every object of
$\Pc_{I,\emptyset}$
satisfies (O1) and every $1$-morphism satisfies (M) for $s$. This holds for
the objects of $I$ by definition, and for identities. Let
$s = \coprod_{k}K_{k} \odot s_{k}$
be an object of $I'$. By the universal properties of coproducts and tensors,
$s^{\natural}$ is equivalent to the image of the family
$(s_{k}^{\natural})_{k}$
under the functor
\begin{equation*}
\prod_{k}\func(\Pc_{I,\emptyset},\Cat) \longrightarrow
\func(\Pc_{I,\emptyset},\Cat)
\ , \qquad (X_{k})_{k} \longmapsto \prod_{k}\func(K_{k},X_{k}(-)) \ .
\end{equation*}
This functor refines to a functor of $(\infty,2)$-categories, the product of
the cotensors by the $K_{k}$, so it preserves adjunctions.
Hence $s^{\natural}$ is a right
adjoint, as the $s_{k}^{\natural}$ are.
So
$\Pc_{I',\emptyset}$
is the full sub-$(\infty,2)$-category of
$\Pc_{I,\emptyset}$
on the objects satisfying (O2) for the $1$-morphisms of $I'$, and likewise for
$P'$ by $(-)^{\mathrm{co}}$. The claim follows, as
$\Pc_{I',P',Q}$
and
$\Pc_{I,P,Q}$
are the full sub-$(\infty,2)$-categories of
$\Pc_{I',\emptyset} \cap \Pc_{\emptyset,P'}$
and
$\Pc_{I,\emptyset} \cap \Pc_{\emptyset,P}$
on the objects satisfying (D) for the squares of $Q$.
\end{proof}

\begin{prop}
\label{prop:hybrid-adjunction}
Let
$L \dashv R$
be an adjunction with
$L\colon \D \to \C$.
\begin{enumerate}
\item The functor
$L_{\natural}\colon \func(\Delta^{1},\D) \to \func(\Delta^{1},\C)$
carries $I$ into the image of
$\ell^{\natural}$
and $P$ into that of $\rho^{\natural}$, and $L\sigma$ is \dBC{} for every
$\sigma$ in
$Q$, if and only if every object $Rc$ and every $1$-morphism $Rg$ is
$(I,P,Q)$-local.
\item If
$s\colon x \to y$
is a $1$-morphism of $\D$ with $Ls$ a left adjoint, then under
\eqref{eq:adjunction-homs} the functor
\begin{equation*}
((Ls)^{R})^{\natural}\colon \Hom_{\C}(Lx,c) \to \Hom_{\C}(Ly,c)
\end{equation*}
is left adjoint to
$s^{\natural}\colon \Hom_{\D}(y,Rc) \to \Hom_{\D}(x,Rc)$,
and likewise with right adjoints.
\end{enumerate}
\end{prop}

\begin{proof}
(1) By \cref{prop:hybrid-transfer}(1), every object $Rc$ and every
$1$-morphism $Rg$ is $(I,P,Q)$-local if and only if
$\Pc_{L(I),L(P),L(Q)} = \C$.
So this is \cref{lem:hybrid-repr} in $\C$.
(2) The Yoneda embedding of $\C\opcat$ takes
$Ls \dashv (Ls)^{R}$
to
$((Ls)^{R})^{\natural} \dashv (Ls)^{\natural}$,
and \eqref{eq:adjunction-homs} identifies $(Ls)^{\natural}$ with
$s^{\natural}$.
\end{proof}

\begin{exmp}
\label{ex:hybrid-pointed}
Let $\D = \Cat$, let
$u\colon \emptyset \to \mathrm{pt}$,
and let $\sigma$ be its pullback square along itself, with
$x = x' = y = \emptyset$,
$y' = \mathrm{pt}$,
$i = p = \mathrm{id}_{\emptyset}$
and
$i' = p' = u$.
\begin{enumerate}
\item A left adjoint of
$u^{\natural}\colon \Hom_{\Cat}(\mathrm{pt},z) \simeq z \to
\Hom_{\Cat}(\emptyset,z) \simeq \mathrm{pt}$
picks an initial object, so
$\Pc_{\{u\},\emptyset}$
consists of the $\infty$-categories with an initial object and the functors
preserving it, and
$\Pc_{\emptyset,\{u\}}$
of those with a terminal object and the functors preserving it. So
$\Pc_{\{u\},\{u\}}$
consists of the \emph{bipointed} $\infty$-categories, with an initial object $0$
and a terminal object $1$, and the functors preserving both.
\item
$\Hom_{\Cat}(\sigma,z)$
has the edges
$i'^{\natural} = p'^{\natural}\colon z \to \mathrm{pt}$
and identities of $\mathrm{pt}$. As $\sigma$ is its own transpose, it lies in
$I \cap P$
for
$I = P = \{\sigma\}$,
whose objects are $u$ and
$\mathrm{id}_{\emptyset}$.
The conditions (O2) and
(O2') for $\sigma$ are vacuous, so
$\Pc_{\{\sigma\},\{\sigma\}} = \Pc_{\{u\},\{u\}}$,
and the \dBC{} map of (D) is the $1$-morphism
$0 \to 1$.
So
$\Pc_{\{\sigma\},\{\sigma\},\{\sigma\}}$
consists of the \emph{pointed} $\infty$-categories, with a zero object, and the
functors preserving it; it is full in
$\Pc_{\{u\},\{u\}}$.
\item Let $I$ consist of the inclusions
$v\colon K \to K^{\triangleright}$
of finite sets into their cocones, and $P$ of the inclusions
$K \to K^{\triangleleft}$.
As $1$-morphisms from a cocone to a constant diagram at $w$ are the
$1$-morphisms from its cone point to $w$, a left adjoint of
$v^{\natural}\colon \func(K^{\triangleright},z) \to \func(K,z)$
sends $(x_{k})_{k}$ to a cocone with cone point
$\coprod_{k}x_{k}$,
and conversely finite coproducts give the left Kan extension along $v$. So
$\Pc_{I,\emptyset}$
consists of the $\infty$-categories with finite coproducts and the functors
preserving them, and dually for
$\Pc_{\emptyset,P}$. So
$\Pc_{I,P}$
consists of the $\infty$-categories with finite coproducts and finite products
and the functors preserving both, with no compatibility between them.
For example, a lattice
that is not distributive, such as
$\{0 < a,b,c < 1\}$,
lies in $\Pc_{I,P}$.
\item For finite simplicial sets $K$ and $L$, regarded as $\infty$-categories,
let
$c_{K}\colon K \to K^{\triangleright}$
and
$d_{L}\colon L \to L^{\triangleleft}$
be the inclusions into the cocone and the cone, and let $\sigma_{K,L}$ be the
commutative square
\begin{equation*}
\begin{tikzcd}[column sep=large]
K \times L \ar[r, "\mathrm{id} \times d_{L}"]
\ar[d, "c_{K} \times \mathrm{id}"'] &
K \times L^{\triangleleft} \ar[d, "c_{K} \times \mathrm{id}"] \\
K^{\triangleright} \times L \ar[r, "\mathrm{id} \times d_{L}"'] &
K^{\triangleright} \times L^{\triangleleft}
\end{tikzcd}
\end{equation*}
Let $I$, resp.\ $P$, be generated by the $\sigma_{K,L}$ as $1$-morphisms
between their vertical, resp.\ horizontal, edges, and let $Q$ consist of the
$\sigma_{K,L}$; for
$K = L = \emptyset$,
$\sigma_{K,L}$ is the square $\sigma$ of (2). As in (3), for $\func(L,z)$ in
place of $z$, a left adjoint of
$(c_{K} \times \mathrm{id})^{\natural}$
takes $K$-indexed colimits, and dually. So $\Pc_{I,P}$ consists of the
$\infty$-categories with finite colimits and finite limits and the functors
preserving both, the adjoints being the pointwise Kan extensions, for which
(O2) and (O2') hold. At
$X\colon K \times L \to z$,
the \dBC{} map of
$\Hom_{\Cat}(\sigma_{K,L},z)$
is invertible away from the pair of cone points, and there it is the
canonical map
$\colim_{K}\lim_{L}X \to \lim_{L}\colim_{K}X$.
So $\Pc_{I,P,Q}$ consists of the $\infty$-categories with finite colimits and
finite limits that commute with each other. One can check that these are the
\emph{stable} $\infty$-categories, in which pushout squares and pullback
squares coincide, with the exact functors
\cite[Prop.~1.1.3.4, Prop.~1.1.4.1]{ha}.
\end{enumerate}
\end{exmp}

%% file: hybrid-02-stage.tex
\subsection{Formally adding adjoints}
\label{subsec:hybrid-stage}

We define two-dimensional localizations as adjunctions that
formally add adjoints together with inverses to
the (double) Beck--Chevalley transformations.

\begin{defi}
\label{def:hybrid}
Let $ \D $ be an $ (\infty,2) $-category and
$I$, $P$ and $Q$ be as in \cref{def:hybrid-local}.
Let
$\mathrm{RAdj}_{I,P,Q}(\D)$
be the full subcategory of
$(\twoCat)_{/\D}$
on the right adjoints whose left adjoint 
$L\colon \D \to \C$
makes $I$ left adjoints, $P$ right adjoints and $Q$ \dBC{},
i.e.\ $Li$ is a left adjoint and $L\sigma$ right Beck--Chevalley for every
object $i$ and every $1$-morphism $\sigma$ of $I$, and $Lp$ is a right adjoint
and $L\tau$ left Beck--Chevalley for every object $p$ and every $1$-morphism
$\tau$ of $P$ (\cref{lem:mates}), and
$L\sigma$ is \dBC{} for every $\sigma$ in $Q$.

If
$\mathrm{RAdj}_{I,P,Q}(\D)$
has a terminal object
$R\colon \C \to \D$,
we write
$\D\monhyb{I}{P}{Q} := \C$
and call the left adjoint
$\D \to \D\monhyb{I}{P}{Q}$
of $R$ the \emph{two-dimensional localization} of $\D$ at $(I,P,Q)$.
\end{defi}

\begin{prop}
\label{prop:hybrid-mon-adjoin}
Let
$\iota\colon \Pc_{I,P,Q} \to \D$
be the inclusion.
\begin{enumerate}
\item A right adjoint
$R\colon \C \to \D$
lies in
$\mathrm{RAdj}_{I,P,Q}(\D)$
if and only if it factors through $\iota$, and the space of such
factorizations is then contractible.
\item If $\iota$ has a left adjoint $L$, then $\iota$ is a terminal object of
$\mathrm{RAdj}_{I,P,Q}(\D)$,
i.e.\ $L$ is the two-dimensional localization at $(I,P,Q)$, and
$\D\monhyb{I}{P}{Q} \simeq \Pc_{I,P,Q}$
over $\D$.
\end{enumerate}
\end{prop}

\begin{proof}
(1) By \cref{prop:hybrid-adjunction}(1), the left adjoint of $R$ makes $I$
left adjoints, $P$ right adjoints and $Q$ \dBC{} if and only if every object
$Rc$ and every $1$-morphism $Rg$ is $(I,P,Q)$-local, i.e.\ if and only if $R$
factors through the locally full inclusion $\iota$
(\cref{lem:locally-full-sub}); the space of
factorizations is contractible, as $\iota$ is a monomorphism.

(2) is clear from (1).
\end{proof}

\begin{thm}
\label{thm:hybrid-monadic}
Suppose that
$\iota\colon \Pc_{I,P,Q} \to \D$
has a left adjoint $L$, with counit $\varepsilon$, and let
$T := \iota L$
be its monad (\cref{def:monadic}). Then $\iota$ is monadic, i.e.\
$\Pc_{I,P,Q} \simeq \modcat{T}{\D}$
over $\D$. So
$U\colon \modcat{T}{\D} \to \D$
is a locally full inclusion with image $\Pc_{I,P,Q}$; in particular the space
of $T$-module structures on $d \in \D$ is either empty or contractible,
and non-empty
if and only if $d$ is $(I,P,Q)$-local.
\end{thm}

Using \cref{prop:monadic}, the proof is reduced to the following.

\begin{lem}
\label{lem:hybrid-split-colimits}
Let $K$ be an $(\infty,2)$-category. Then the functor
$\iota_{\natural}\colon \ucat\func(K,\Pc_{I,P,Q}) \to \ucat\func(K,\D)$
is conservative, and every simplicial object $q_{\bullet}$ of
$\ucat\func(K,\Pc_{I,P,Q})$
with
$\iota_{\natural}q_{\bullet}$
split \cite[Def.~4.7.2.2]{ha} has a colimit, which $\iota_{\natural}$
preserves.
\end{lem}

\begin{proof}
The locally full inclusion $\iota$ is conservative (paragraph before
\cref{lem:locally-full-sub}), and so is $\iota_{\natural}$,
as invertibility in $\func(K,-)$ is tested on components.

As $\func(K,-)$ and $\ucat$ preserve limits, applying them to the
pullback \eqref{eq:hybrid-pullback} of \cref{thm:hybrid-pullback}, in which
$V\colon \mathcal{T} \to \mathcal{B}$
forgets the adjoints of the adjunctions and \dBC{} squares of
$\infty$-categories and
$(R_{I},R_{P},R_{Q})$
sends $d$ to the functors $i^{\natural}$, $p^{\natural}$ and the squares
$\Hom_{\D}(\sigma,d)$,
gives a pullback of $\infty$-categories. So $q_{\bullet}$ consists of the
simplicial object
$\iota_{\natural}q_{\bullet}$
of
$\ucat\func(K,\D)$,
a simplicial object $F_{\bullet}$ of
$\ucat\func(K,\mathcal{T})$,
and an equivalence between their images in
$\ucat\func(K,\mathcal{B})$.

We show that
$\iota_{\natural}q_{\bullet}$
and $F_{\bullet}$ have colimits,
and that the two functors to
$\ucat\func(K,\mathcal{B})$
preserve them. Colimits of split simplicial objects exist and are preserved by
every functor \cite[Lemma~6.1.3.16]{htt}, so
$\colim \iota_{\natural}q_{\bullet}$
exists and is preserved by
$(R_{I},R_{P},R_{Q})_{\natural}$.
Moreover,
$\func(K,\mathcal{T})$
and
$\func(K,\mathcal{B})$
are products of $(\infty,2)$-categories of functors to $\Cat$, between which
$V_{\natural}$ is a product of restrictions, along
$\rho$, $\ell$ and $\rho \times \ell$.
So colimits in both exist and are computed pointwise in $\Cat$, and
$V_{\natural}$ preserves them (\cref{prop:models-weighted-limits}(1) and (2)).
In particular $\colim F_{\bullet}$ exists and is preserved by $V_{\natural}$.

Hence the colimit cocones of
$\iota_{\natural}q_{\bullet}$
and $F_{\bullet}$
have equivalent images in
$\ucat\func(K,\mathcal{B})$,
both being colimit cocones of the image of $q_{\bullet}$. So they define a
cocone of $q_{\bullet}$ in the pullback, which is a colimit cocone
\cite[Lemma~5.4.5.2, Lemma~5.4.5.4]{htt}. Its image under
$\iota_{\natural}$, a projection of the pullback, is the colimit cocone of
$\iota_{\natural}q_{\bullet}$,
so $\iota_{\natural}$ preserves the colimit of
$q_{\bullet}$.
\end{proof}

\begin{rmk}
\label{rmk:eilenberg-moore-enriched}
In the situation of \cref{thm:hybrid-monadic}, every $2$-morphism
$\alpha\colon f \Rightarrow g$
between $(I,P,Q)$-local $1$-morphisms
$f,g\colon \iota q \to \iota q'$
lifts uniquely to a $T$-linear $2$-morphism, as $U$ is a locally full
inclusion.
\end{rmk}

\begin{rmk}
\label{rmk:hybrid-compare-bousfield}
In contrast to a Bousfield localization, the monad $ \iota L $ is
in general not idempotent.
This is because the $(\infty,2)$-category of local objects and local
$1$-morphisms is not a full sub-$(\infty,2)$-category of $ \D $. Namely,
$L\iota x \not\simeq x$
in general, as
$\Hom_{\Pc_{I,P,Q}}(L\iota x,x') \simeq \Hom_{\D}(\iota x,\iota x')$
contains the non-local $1$-morphisms.

If we have only the class $ I $ or $ P $ while the other two are empty,
the monad would be (co)lax idempotent in the sense of Kock and Z\"oberlein
\cite{kock1995monads,zoberlein1976doctrines,kellylack1997propertylike}.
For a $2$-category $\D$ and a set $I$ of $1$-morphisms, the
$(I,\emptyset)$-local objects are the weakly left Kan injective ones, and
under cocompleteness and smallness assumptions on $\D$, Di Liberti, Lobbia
and Sousa prove that they are the modules over a lax idempotent monad
\cite[Def.~1.2, Prop.~1.14, Thm.~4.3]{dilibertilobbiasousa2022kz}.
But in general, the monad $ \iota L $ of a two-dimensional localization
$ L $
is neither lax idempotent nor colax idempotent.
\end{rmk}

We can perform two-dimensional localizations in steps.

\begin{prop}
\label{prop:hybrid-steps}
Let $(I_{1},P_{1},Q_{1})$ and $(I_{2},P_{2},Q_{2})$ be two triples as in
\cref{def:hybrid-local}, and suppose that the inclusion $\iota_{1}$ of
$\Pc_{1} := \Pc_{I_{1},P_{1},Q_{1}}$
into $\D$ has a left adjoint $L_{1}$. Let
$L_{1}(I_{2})$,
$L_{1}(P_{2}) \subset \func(\Delta^{1},\Pc_{1})$
be the locally full sub-$(\infty,2)$-categories generated by the images of
$I_{2}$ and $P_{2}$, and $L_{1}(Q_{2})$ the class of images of the squares of
$Q_{2}$.
\begin{enumerate}
\item As locally full sub-$(\infty,2)$-categories of $\D$,
\begin{equation*}
\Pc_{L_{1}(I_{2}),L_{1}(P_{2}),L_{1}(Q_{2})}(\Pc_{1}) = \Pc_{1} \cap
\Pc_{I_{2},P_{2},Q_{2}} \ .
\end{equation*}
If the inclusion $\iota_{2}$ of the left-hand side into $\Pc_{1}$ has a left
adjoint $L_{2}$, then $L_{2}L_{1}$ is left adjoint to the inclusion
$\iota_{1}\iota_{2}$ of
$\Pc_{1} \cap \Pc_{I_{2},P_{2},Q_{2}}$
into $\D$, with monad
$\iota_{1}(\iota_{2}L_{2})L_{1}$.
In particular, if the left adjoints $L_{I}$ of
$\Pc_{I,\emptyset} \to \D$
and $L_{P}$ of
$\Pc_{\emptyset,P} \to \D$
exist, then
\begin{equation*}
\Pc_{\emptyset,L_{I}(P)}(\Pc_{I,\emptyset}) = \Pc_{I,P} =
\Pc_{L_{P}(I),\emptyset}(\Pc_{\emptyset,P}) \ .
\end{equation*}
\item The inclusion $j$ of $\Pc_{I,P,Q}$ into $\Pc_{I,P}$ is full, on the $z$
for which the \dBC{} maps of the
$\Hom_{\D}(\sigma,z)$, $\sigma \in Q$, are invertible. If $j$ has a left
adjoint $L_{Q}$, the monad $jL_{Q}$ on $\Pc_{I,P}$ is idempotent.
\end{enumerate}
\end{prop}

\begin{proof}
(1) By \cref{prop:hybrid-transfer}(1) for
$L_{1} \dashv \iota_{1}$,
an object or a $1$-morphism of $\Pc_{1}$ is
$(L_{1}(I_{2}),L_{1}(P_{2}),L_{1}(Q_{2}))$-local
if and only if its image under $\iota_{1}$ is
$(I_{2},P_{2},Q_{2})$-local.
The adjunction
$L_{2}L_{1} \dashv \iota_{1}\iota_{2}$
is the composite, and the particular cases are
$\Pc_{I,\emptyset} \cap \Pc_{\emptyset,P} = \Pc_{I,P}$.

(2) The first claim holds by definition. As $j$ is fully faithful, the
counit of
$L_{Q} \dashv j$
is invertible, and so is the multiplication
$j_{\natural}L_{Q}^{\natural}\varepsilon$
of $jL_{Q}$.
\end{proof}

So in either order, when the inclusion of $\Pc_{I,P}$ into
$\Pc_{I,\emptyset}$,
resp.\ $\Pc_{\emptyset,P}$, has a left adjoint, the monad of
$\Pc_{I,P}$ (\cref{thm:hybrid-monadic}) is the composite
$\iota_{I}T'L_{I}$,
resp.\
$\iota_{P}T''L_{P}$,
of \cref{prop:hybrid-steps}(1), with $\iota_{I}$ and $\iota_{P}$ the
inclusions of
$\Pc_{I,\emptyset}$
and
$\Pc_{\emptyset,P}$
into $\D$, for a monad $T'$ on
$\Pc_{I,\emptyset}$,
resp.\ $T''$ on $\Pc_{\emptyset,P}$.
Note that the monads with respect to $ I $ and $ P $ alone,
constructed over $ \D $,
do not necessarily lift over one another.

%% file: hybrid-03-presentable.tex
\subsection{The presentable case}
\label{subsec:hybrid-presentable}

In this subsection $\D \in \tprl$ is a presentable $(\infty,2)$-category,
$I$,
$P \subset \func(\Delta^{1},\D)$
are \emph{essentially small} locally full sub-$(\infty,2)$-categories,
e.g.\ generated under composition and equivalence by sets of $1$-morphisms and
of commutative squares between them, and
$Q \subset I \cap P$
is an essentially small class of commutative squares as in
\cref{def:hybrid-local}. Presentability provides the left adjoint to
$\iota\colon \Pc_{I,P,Q} \to \D$
and identifies $\Pc_{I,P,Q}$ with a pushout.

\subsubsection*{The localization as a pushout}

\begin{defi}
\label{def:hybrid-pres}
By \eqref{eq:free-univ}, the evaluations
$\Delta^{1} \times I \to \D$,
$\Delta^{1} \times P \to \D$
and
$\coprod_{Q}(\Delta^{1} \times \Delta^{1}) \to \D$
are maps out of
$\PSh(\Delta^{1} \times I,\Cat)$,
$\PSh(\Delta^{1} \times P,\Cat)$
and
$\bigoplus_{Q}\PSh(\Delta^{1} \times \Delta^{1},\Cat)$
in $\tprl$. Let $\theta$ be the sum of the left Kan extensions
$\Lan_{\ell \times \mathrm{id}}$,
$\Lan_{\rho \times \mathrm{id}}$
and, for each square of $Q$,
$\Lan_{\rho \times \ell}$,
and let
$\D\langle I,P,Q\rangle$
be the pushout in $\tprl$
\begin{equation*}
\begin{tikzcd}[column sep=huge]
\PSh(\Delta^{1} \times I,\Cat) \oplus \PSh(\Delta^{1} \times P,\Cat) \oplus
\bigoplus_{Q}\PSh(\Delta^{1} \times \Delta^{1},\Cat) \ar[r, "\mathrm{ev}"]
\ar[d, "\theta"'] & \D \ar[d, "L"] \\
\PSh(\Adj \times I,\Cat) \oplus \PSh(\Adj \times P,\Cat) \oplus
\bigoplus_{Q}\PSh(\Adj \times \Adj,\Cat) \ar[r] & \D\langle I,P,Q\rangle
\end{tikzcd}
\end{equation*}
with the first factor of $\Adj \times \Adj$ horizontal. As
$\PSh(\emptyset,\Cat)$ is initial in $\tprl$ by \eqref{eq:free-univ}, the
summands for empty classes may be omitted.
\end{defi}

\begin{thm}
\label{thm:hybrid-presentable}
Let $\D \in \tprl$, let $I$,
$P \subset \func(\Delta^{1},\D)$
be essentially small locally full sub-$(\infty,2)$-categories and
$Q \subset I \cap P$
an essentially small class of commutative squares as in
\cref{def:hybrid-local}. Then
$L\colon \D \to \D\langle I,P,Q\rangle$
has a right adjoint, which is a locally full inclusion with image
$\Pc_{I,P,Q}$.
\end{thm}

\begin{rmk}
In the setting of the theorem,
$\D\langle I,P,Q\rangle \simeq \Pc_{I,P,Q}$
over $\D$, so
$\iota\colon \Pc_{I,P,Q} \to \D$
has the left adjoint $L$. Hence $L$ is the two-dimensional localization at
$(I,P,Q)$
(\cref{prop:hybrid-mon-adjoin}(2)), and $\iota$ is monadic
(\cref{thm:hybrid-monadic}).
\end{rmk}

\begin{proof}
\emph{The underlying $\infty$-category.}
The pushout in $\tprl$ is computed by the pullback in $\widehat{\Cat}$
along the
right adjoints (\cref{prop:presentable}(3)). By the enriched Yoneda lemma
(\cref{lem:yoneda}(2)), the right adjoints of the three components of
$\mathrm{ev}$ are
$d \mapsto \Hom_{\D}(\mathrm{ev}(-),d)$,
the underlying functors of $R_{I}$, $R_{P}$ and $R_{Q}$. That of the first
component of $\theta$ is
$((\ell \times \mathrm{id})\opcat)^{\natural}$,
which is
$(\rho^{\natural})_{\natural}\colon \func(I\opcat,\func(\Adj,\Cat)) \to
\func(I\opcat,\func(\Delta^{1},\Cat))$
under the equivalence
$\Adj \simeq \Adj\opcat$
of \eqref{eq:hom-adjunctions}, which preserves the unit and carries $\rho$ to
$\ell\opcat$. Likewise those of the other components are
$(\ell^{\natural})_{\natural}$
and
$(\rho \times \ell)^{\natural}$,
as the equivalence
$(\Delta^{1} \times \Delta^{1})\opcat \simeq \Delta^{1} \times \Delta^{1}$
used for $R_{Q}$ also exchanges the factors. So
$\ucat\D\langle I,P,Q\rangle$
is the pullback of the underlying $\infty$-categories of
\eqref{eq:hybrid-pullback}, with projection to $\ucat\D$ the right adjoint
$\iota$ of $L$. As $\ucat$ preserves limits, \cref{thm:hybrid-pullback}
identifies $\iota$ with the inclusion
$\ucat\Pc_{I,P,Q} \subset \ucat\D$.

\emph{The enrichment.}
By \cref{prop:presentable}(2), $L$ has a right adjoint in $\widehat{\twoCat}$,
whose underlying functor is $\iota$; we denote it by $\iota$ as well.
As $L$ is $\Cat$-linear, $\iota$ preserves cotensors, by adjunction. For
$q,q' \in \D\langle I,P,Q\rangle$
and $K \in \Cat$ we get
\begin{equation*}
\func\bigl(K,\Hom_{\D\langle I,P,Q\rangle}(q,q')\bigr)^{\simeq}
\simeq \mapp(q,(q')^{K}) \subset \mapp_{\D}(\iota q,(\iota q')^{K})
\simeq \func\bigl(K,\Hom_{\D}(\iota q,\iota q')\bigr)^{\simeq} \ ,
\end{equation*}
where by the first part the left-hand side consists of the
$(I,P,Q)$-local
$g\colon \iota q \to (\iota q')^{K}$.
Under
$\Hom_{\D}(-,(\iota q')^{K}) \simeq \func(K,\Hom_{\D}(-,\iota q'))$,
the adjoints of (O1) and (O1') for
$(\iota q')^{K}$
are obtained by applying $\func(K,-)$ to those for $\iota q'$, compatibly with
evaluation at $k \in K$ and with units and counits. So the mates of (M) and
(M') for $g$ evaluate at $k$ to those for
$g_{k}\colon \iota q \to \iota q'$,
and $g$ is $(I,P,Q)$-local if and only if every $g_{k}$ is, i.e.\ if and
only if the corresponding functor
$K \to \Hom_{\D}(\iota q,\iota q')$
lands in the full subcategory of $(I,P,Q)$-local $1$-morphisms. By Yoneda
in $K$,
$\Hom_{\D\langle I,P,Q\rangle}(q,q') \to
\Hom_{\D}(\iota q,\iota q')$
is the inclusion of this full subcategory
$\Hom_{\Pc_{I,P,Q}}(\iota q,\iota q')$.
So the enriched $\iota$ is locally fully faithful, and $\iota^{\simeq}$ is a
monomorphism by the first part, i.e.\ $\iota$ is a locally full inclusion with
image $\Pc_{I,P,Q}$.
\end{proof}

We unpack the universal property of the pushout more.

To ease notation, we let
\begin{equation*}
\mathsf{A} := (\Delta^{1} \times I) \sqcup (\Delta^{1} \times P) \sqcup
\textstyle\coprod_{Q}(\Delta^{1} \times \Delta^{1}) \ , \qquad
\mathsf{B} := (\Adj \times I) \sqcup (\Adj \times P) \sqcup
\textstyle\coprod_{Q}(\Adj \times \Adj) \ ,
\end{equation*}
let
$J := (\ell \times \mathrm{id}) \sqcup (\rho \times \mathrm{id}) \sqcup
\coprod_{Q}(\rho \times \ell)\colon \mathsf{A} \to \mathsf{B}$,
and let
$\mathrm{ev}\colon \mathsf{A} \to \D$
be the evaluation, with the first factor of
$\Delta^{1} \times \Delta^{1}$
horizontal as in \cref{def:hybrid-pres}, so that $\theta$ is
$\Lan_{J}$
and \cref{def:hybrid-pres} is the pushout of $\theta$ along
$\mathrm{ev}\colon \PSh(\mathsf{A},\Cat) \to \D$.
For every $(\infty,2)$-category $\mathcal{X}$, the functor
$J^{\natural}\colon \func(\mathsf{B},\mathcal{X}) \to
\func(\mathsf{A},\mathcal{X})$
is a locally full inclusion, by \cref{lem:mates},
\cref{lem:fun-locally-full} and \cref{cor:mates-cubes}, and a functor
$F\colon \D \to \mathcal{X}$
makes $I$ left adjoints, $P$ right adjoints and $Q$ \dBC{} if
and only if $F\mathrm{ev}$ lies in its image
(\cref{lem:locally-full-sub}). The objects of $I$, resp.\ $P$, which include
the vertical, resp.\ horizontal, edges of the squares of $Q$, are the
$1$-morphisms that $L$ makes left, resp.\ right, adjoints.

\begin{lem}
\label{lem:hybrid-maps-out}
Let
$\mathcal{X} \in \tprl$.
Restriction along $L$ is a locally full inclusion
\begin{equation*}
L^{\natural}\colon \func^{L}_{\Cat}(\Pc_{I,P,Q},\mathcal{X}) \longrightarrow
\func^{L}_{\Cat}(\D,\mathcal{X}) \ .
\end{equation*}
Its image consists of the $F$ that make $I$ left adjoints, $P$ right adjoints
and $Q$ \dBC{}, and of the $1$-morphisms
$\alpha\colon F \Rightarrow G$
whose naturality squares at the objects $w$ of $I$, drawn with $F(w)$ and
$G(w)$ vertical, are right Beck--Chevalley, and at the objects $w$ of $P$,
drawn with $F(w)$ and $G(w)$ horizontal, are left Beck--Chevalley.
\end{lem}

\begin{proof}
The conditions say that the right adjoints are $(I,P,Q)$-local. Indeed, by
\cref{prop:hybrid-adjunction}(1), $F$ makes $I$ left adjoints, $P$ right
adjoints and $Q$ \dBC{} if and only if its right adjoint $F^{R}$
sends the objects and $1$-morphisms of
$\mathcal{X}$ to $(I,P,Q)$-local ones. Let
$\alpha\colon F \Rightarrow G$
be a $1$-morphism between such functors, and let
$c \in \mathcal{X}$.
Under \eqref{eq:adjunction-homs}, the functors
$\alpha_{y}^{\natural}\colon \Hom_{\mathcal{X}}(Gy,c) \to
\Hom_{\mathcal{X}}(Fy,c)$,
natural in $y \in \D$, are postcomposition with a $1$-morphism
$\alpha^{R}_{c}\colon G^{R}c \to F^{R}c$
(\cref{lem:yoneda}(1)). So
$\Hom_{\mathcal{X}}(-,c)$
sends the naturality square of $\alpha$ at an object $w$ of $I$, resp.\ $P$,
to the square of (M), resp.\ (M'), for $w$ and $\alpha^{R}_{c}$. As in the
proof of \cref{lem:hybrid-repr}, the naturality squares of $\alpha$ satisfy
the stated conditions if and only if every $\alpha^{R}_{c}$ is
$(I,P,Q)$-local.

We turn to the proof.
By \cref{thm:hybrid-presentable}, $L$ is the pushout of
\cref{def:hybrid-pres}, which
$\func^{L}_{\Cat}(-,\mathcal{X})$
turns into a pullback. By \eqref{eq:free-univ},
it exhibits $L^{\natural}$ as the
base change of $J^{\natural}$ along
$F \mapsto F\mathrm{ev}$.
So $L^{\natural}$ is a locally full inclusion by
\cref{lem:locally-full-pullback}(1), whose image consists of the $F$ and
$\alpha$ such that $F\mathrm{ev}$ and
$\mathrm{ev}^{\natural}\alpha$
send the objects and $1$-morphisms of $\mathsf{A}$, resp.\
$\Delta^{1} \times \mathsf{A}$,
into the image of $J^{\natural}$
(\cref{lem:locally-full-sub}). As in the proof of \cref{thm:hybrid-pullback},
by \cref{lem:mates} and \cref{cor:mates-cubes}, this is the stated
condition.
\end{proof}

\subsubsection*{Classes generated under colimits}

Sometimes we would like to consider large classes $(I,P,Q)$ generated by a
small set under colimits, for instance the classes that $(I,P,Q)$ induces on
the modules over a commutative algebra of $\D$. \Cref{thm:hybrid-presentable}
asks for essentially small classes. The following lemma shows that the
conditions on local objects and $1$-morphisms pass to colimits formed along
squares of the classes. So they only have to be imposed on the generating
set, to which the theorem applies.

\begin{lem}
\label{lem:hybrid-colimits}
Let $E$ be an object of $\tprl$, with classes $(I,P,Q)$ as in
\cref{def:hybrid-local}, not necessarily essentially small. Let
$g\colon z \to z'$
be an $(I,P,Q)$-local $1$-morphism between $(I,P,Q)$-local objects of $E$,
and let $K$ be a small $\infty$-category.
\begin{enumerate}
\item Let
$X\colon K \to \ucat I$
be a diagram, with colimit $i$ in
$\ucat\func(\Delta^{1},E)$
and cone squares
$c_{k}\colon X(k) \to i$.
Then $z$ satisfies (O1) for $i$ and (O2) for the $c_{k}$, and $g$ satisfies
(M) for $i$.
\item Let
$\sigma\colon i \to j$
be a commutative square to another $1$-morphism $j$
for which $z$ satisfies (O1).
Then $z$ satisfies (O2) for $\sigma$ if and only if it satisfies (O2) for
every
$\sigma c_{k}$.
\item The dual statements of (1) and (2) hold for $P$, with (O1'),
(O2') and (M').
\item Let
$Y\colon K \to \ucat\func(\Delta^{1} \times \Delta^{1},E)$
be a diagram of squares
$Y(k) = (i_{k},i'_{k})\colon p_{k} \to p'_{k}$
of $Q$, such that for every morphism
$k \to k'$
of $K$ the faces
$p_{k} \to p_{k'}$
and
$p'_{k} \to p'_{k'}$
of the transition cube lie in $P$, and the faces
$i_{k} \to i_{k'}$
and
$i'_{k} \to i'_{k'}$
lie in $I$. Then $z$ satisfies (D) for the colimit of $Y$.
\end{enumerate}
So adding these colimits, cone squares and squares $\sigma$ to the classes
does not change the local objects and $1$-morphisms.
\end{lem}

\begin{proof}
Let $W\colon A\to A'$ be one of
$\rho\colon \Delta^{1} \to \Adj$,
$\ell\colon \Delta^{1} \to \Adj$
and
$\rho \times \ell\colon \Delta^{1} \times \Delta^{1} \to \Adj \times \Adj$.
The restriction
$W^{\natural}\colon \func(A',\Cat) \to \func(A,\Cat)$
is a locally full inclusion (\cref{lem:mates,cor:mates-cubes}). So its
underlying functor is a monomorphism of $\infty$-categories, and it preserves
small limits, which are computed pointwise on both sides
(\cref{prop:models-weighted-limits}(2)). Let $D$ be a small diagram in
$\ucat\func(A,\Cat)$
whose objects and morphisms lie in the image of $W^{\natural}$. Then the limit
of $D$ and its projections lie in the image,
as those are formed in $ \func (A', \Cat) $ and preserved by $ W ^{\natural} $.
Moreover, a morphism from an object $ Y $ of
the image of $ W ^{\natural} $ to the limit $ \lim D $
lies in the image of $ W ^{\natural} $ if and only if its composites with
the projections do.
The forward direction is the closure under composition of the image.
The converse follows by writing $ Y $ as the limit of a constant diagram.

(1) and (2) We write
$\Hom_{E}(w,z)$
for the functor $w^{\natural}$ of (O1), an object of
$\func(\Delta^{1},\Cat)$,
and
$\Hom_{E}(\tau,z)$
and
$\Hom_{E}(w,g)$
for the squares of (O2) and (M), which are morphisms of it. By
\cref{lem:mates}(2), $z$ satisfies (O1) for $w$ if and only if
$\Hom_{E}(w,z)$
lies in the image of $\rho^{\natural}$, and then (O2) for $\tau$, resp.\ (M)
for $g$ and $w$, says that
$\Hom_{E}(\tau,z)$,
resp.\
$\Hom_{E}(w,g)$,
lies in the image.

The functor
$\Hom_{E}(-,z)$
sends colimits of $\ucat E$ to limits, as $E$ has cotensors. So
$\Hom_{E}(i,z)$
is the limit of the
$\Hom_{E}(X(k),z)$,
a diagram in the image of $\rho^{\natural}$, with the projections
$\Hom_{E}(c_{k},z)$.
This gives (O1) for $i$ and (O2) for the $c_{k}$.
Moreover, it shows (2), as
$\Hom_{E}(\sigma c_{k},z)$
is the composite of
$\Hom_{E}(\sigma,z)$
with the projection. The square
\begin{equation*}
\begin{tikzcd}[column sep=huge]
\Hom_{E}(i,z) \ar[r, "{\Hom_{E}(i,g)}"] \ar[d, "{\Hom_{E}(c_{k},z)}"'] &
\Hom_{E}(i,z') \ar[d, "{\Hom_{E}(c_{k},z')}"] \\
\Hom_{E}(X(k),z) \ar[r, "{\Hom_{E}(X(k),g)}"'] & \Hom_{E}(X(k),z')
\end{tikzcd}
\end{equation*}
has the projections as vertical morphisms. There is an equivalence between
the two composites of the square, by the functoriality of
$\Hom_{E}(-,-)$
in both variables, and the morphisms
$\Hom_{E}(c_{k},z)$
and
$\Hom_{E}(X(k),g)$
lie in the image. So
$\Hom_{E}(i,g)$
lies in the image, and $g$ satisfies (M) for $i$.

(3) Apply $ (-)^{\mathrm{co}} $.

(4) Let $q$ be the colimit of $Y$. Its edges are colimits as in (1) and (3),
and its square of (O2) is left Beck--Chevalley by the last claim of (1). The
squares
$\Hom_{E}(Y(k),z)$
lie in the image of
$(\rho \times \ell)^{\natural}$,
as $z$ satisfies (D) for the $Y(k)$ (paragraph after \cref{def:hybrid-local}),
and so do the morphisms between them, as their naturality squares are the
squares of (O2) and (O2') for the faces of the transition cubes
(\cref{cor:mates-cubes}). So their limit
$\Hom_{E}(q,z)$
lies in the image, i.e.\ $z$ satisfies (D) for $q$.
\end{proof}

The following pattern will be useful for $(\infty,2)$-categories of modules
(\cref{prop:hybrid-modules}) and for coefficients
(\cref{prop:6ff-coefficients}). Let
$E$ and $S$ be objects of $\tprl$,
and let
$T\colon \D \times S \to E$
be a functor of $(\infty,2)$-categories such that $T(d,-)$ preserves small
colimits of the underlying $\infty$-categories for every $d \in \D$. It
induces a functor
$\func(\Delta^{1},\D) \times S \to \func(\Delta^{1},E)$,
$(w,s) \mapsto T(w,s)$.
For a $1$-morphism
$\sigma\colon w \to w'$
of $\func(\Delta^{1},\D)$ and a $1$-morphism
$\gamma\colon s \to s'$
of $S$, we write
$T(\sigma,s)\colon T(w,s) \to T(w',s)$
and
$T(w,\gamma)\colon T(w,s) \to T(w,s')$
for the images of $(\sigma,s)$ and $(w,\gamma)$, which are commutative squares
in $E$.

Let
$I_{T} \subset \func(\Delta^{1},E)$
be the locally full sub-$(\infty,2)$-category generated by the $1$-morphisms
$ T (w, s) $ for $ w\in I $ and $ s \in S $,
and the commutative squares
\begin{itemize}
\item $ T (\sigma, s) $,
$ \sigma\colon w\to w' $
in $ I $ and $ s\in S $;
\item $ T (w, \gamma) $, $ w\in I $ and
$ \gamma\colon s\to s' $
in $ S $.
\end{itemize}
between those edges.
Let $P_{T}$ be generated likewise by $P$, and
let $Q_{T}$ be the class of the squares
$T(\sigma,s)$
with $\sigma$ in $Q$.
Then $ Q _{T} $ lies in
$I_{T} \cap P_{T}$.
Let $\lambda$ be a regular cardinal such that $\ucat S$ is
$\lambda$-accessible \cite[Def.~5.4.2.1]{htt}, and let
$I_{T}^{\lambda} \subset I_{T}$,
$P_{T}^{\lambda} \subset P_{T}$
and
$Q_{T}^{\lambda} \subset Q_{T}$
be defined in the same way, with $s$ and $\gamma$ ranging over the
$\lambda$-compact objects of $\ucat S$ and the $1$-morphisms between them.

\begin{cor}
\label{cor:hybrid-generated}
The classes
$I_{T}^{\lambda}$,
$P_{T}^{\lambda}$
and
$Q_{T}^{\lambda}$
are essentially small,
and
$\Pc_{I_{T},P_{T},Q_{T}}(E) =
\Pc_{I_{T}^{\lambda},P_{T}^{\lambda},Q_{T}^{\lambda}}(E)$
as locally full sub-$(\infty,2)$-categories of $ E $.
\end{cor}

\begin{proof}
The classes $I$, $P$ and $Q$ are essentially small, the $\lambda$-compact
objects of $\ucat S$ form an essentially small $\infty$-category
\cite[Prop.~5.4.2.2]{htt}, and the hom-$\infty$-categories of $S$ are small
(\cref{prop:presentable}(1)). So the three classes with superscript $\lambda$
are generated by sets of $1$-morphisms and of commutative squares, hence
essentially small.

It remains to show that
$ (I _{T}^{\lambda}, P _{T}^{\lambda}, Q _{T}^{\lambda}) $-local
objects and
morphisms satisfy the local object/morphism
conditions for the generators of $I_{T}$, $P_{T}$ and $Q_{T}$.
Let $\sigma\colon w\to w'$ be a $1$-morphism
of $I$, and let
$\gamma\colon s \to s'$
be a $1$-morphism of $S$. The object $s$ is the colimit of a small
$\lambda$-filtered diagram of $\lambda$-compact objects $s_{\alpha}$, and $s'$
likewise of objects $s'_{\beta}$. So
$T(w,s)$
is the colimit of the diagram of the
$T(w,s_{\alpha})$
and the squares
$T(w,s_{\alpha} \to s_{\alpha'})$,
which lies in $I_{T}^{\lambda}$, with the cone squares
$T(w,s_{\alpha} \to s)$.
By \cref{lem:hybrid-colimits}(1), $z$ satisfies (O1) for
$T(w,s)$
and (O2) for these cone squares, and $g$ satisfies (M) for
$T(w,s)$.

The composite of
$T(\sigma,s)$
with the cone square
$ T (w, s _{\alpha}\to s) $
is
equivalent to the composite of
$T(\sigma,s_{\alpha})$
with the cone square
$ T (w', s _{\alpha}\to s) $.
As $s_{\alpha}$ is $\lambda$-compact,
$s_{\alpha} \to s \to s'$
factors through some
$s'_{\beta} \to s'$,
so the composite of
$T(w,\gamma)$
with the cone square
$ T (w, s _{\alpha}\to s) $
is
equivalent to the composite of
$T(w,s_{\alpha} \to s'_{\beta})$
with the cone square
$ T (w, s' _{\beta}\to s') $.
As (O2) is closed under composition, $z$ satisfies (O2) for
$T(\sigma,s)$
and
$T(w,\gamma)$
by \cref{lem:hybrid-colimits}(2). Likewise for $P$. For
$\sigma$ in $Q$, the square
$T(\sigma,s)$
is the colimit of the
$T(\sigma,s_{\alpha})$,
whose transition cubes have the faces
$T(p,s_{\alpha} \to s_{\alpha'})$
in $P_{T}^{\lambda}$ and
$T(i,s_{\alpha} \to s_{\alpha'})$
in $I_{T}^{\lambda}$, for the edges $p$ and $i$ of $\sigma$. So $z$ satisfies
(D) for it by \cref{lem:hybrid-colimits}(4).
\end{proof}

\begin{rmk}
\label{rmk:hybrid-colimits}
In \cref{lem:hybrid-colimits}, the squares along which the colimits are formed
have to lie in the classes. Indeed, (O1) does not pass to colimits in
$\func(\Delta^{1},E)$
along arbitrary commutative squares, as a limit of right adjoints along
squares that are not left Beck--Chevalley need not be a right adjoint.
\end{rmk}

\begin{lem}
\label{lem:hybrid-induced}
Let $S$ and $E$ be objects of $\tprl$, let
$\tau\colon \D \otimes S \to E$
be a $1$-morphism of $\tprl$, and let
$T\colon \D \times S \to \D \otimes S \xrightarrow{\tau} E$
be the composition.
Let
$L_{T}\colon E \to E_{T}$
be a pushout in $\tprl$ of
$L \otimes S\colon \D \otimes S \to \Pc_{I,P,Q} \otimes S$
along $\tau$. Then $L_{T}$ is the two-dimensional localization of $E$ at the
classes
$(I_{T},P_{T},Q_{T})$.

Moreover, let
$ G\colon \D\opcat \times E \to S $
be the partial right adjoint
of $T$ (\cref{lem:hybrid-partial-adjoints}). Then an object $ e $ is
$ (I _{T}, P _{T}, Q _{T}) $-local
if and only if $ G (-, e) $, as a functor $ \D \to S\opcat $,
makes $ I $ left adjoints, $ P $ right adjoints and $ Q $ \dBC{};
a $1$-morphism $ g $ between
$ (I _{T}, P _{T}, Q _{T}) $-local
objects is
$ (I _{T}, P _{T}, Q _{T}) $-local
if and only if
$ G (-, g) $, as a functor
$ \D \to \func (\Delta ^{1}, S)\opcat $,
makes $ I $ left adjoints, $ P $ right adjoints and $ Q $ \dBC{}.
\end{lem}

\begin{proof}
Let $\mathsf{A}$, $\mathsf{B}$, $J$, $\mathrm{ev}$ and
$\theta = \Lan_{J}$
be those of the paragraph before \cref{lem:hybrid-maps-out}.

By
\cref{thm:hybrid-presentable}, $L$ is a pushout of $\theta$ along
$\mathrm{ev}\colon \PSh(\mathsf{A},\Cat) \to \D$.
As
$- \otimes S$
preserves pushouts,
$L \otimes S$
is a pushout of
$\theta \otimes S$
along
$\mathrm{ev} \otimes S$.
So $L_{T}$ is a pushout of
$\theta \otimes S$
along
$\tau \circ (\mathrm{ev} \otimes S)$.
Under the equivalence
\begin{equation*}
\mathrm{PSh}(-, \Cat)\otimes S \simeq \func ((-)\opcat, S)
\end{equation*}
of \cref{lem:presentable-presheaves}(1), the right adjoint of
$\theta \otimes S$
is equivalent to $(J\opcat)^{\natural}$,
and that of
$\tau\circ (\mathrm{ev} \otimes S)$
to
$e \mapsto G(\mathrm{ev}(-),e)$.

By \cref{prop:presentable}(3), the underlying $\infty$-category of $E_{T}$ is
the pullback of the underlying functors of these right adjoints. As in the
proof of \cref{thm:hybrid-presentable}, the right adjoints preserve cotensors,
so the Yoneda lemma in
$K \in \Cat$
identifies the hom-$\infty$-categories of $E_{T}$ with those of the pullback
of $(\infty,2)$-categories.
So $\iota_{T}$, the right adjoint to $ L _{T} $, is a pullback of
$(J\opcat)^{\natural}\colon \func(\mathsf{B}\opcat,S) \to
\func(\mathsf{A}\opcat,S)$
along
$e \mapsto G(\mathrm{ev}(-),e)$.
The functor $(J\opcat)^{\natural}$ is a locally full inclusion, by the
paragraph before \cref{lem:hybrid-maps-out} for $S\opcat$, as
$\func(K\opcat,S) \simeq \func(K,S\opcat)\opcat$
for every $(\infty,2)$-category $K$. So $\iota_{T}$ is a locally full
inclusion, whose image consists of the objects $e$ and the $1$-morphisms $g$
such that
$G(\mathrm{ev}(-),e)$
and
$G(\mathrm{ev}(-),g)$
lie in the image of
$(J\opcat)^{\natural} $.

For an object
$e$ of $E$, let $F_{e}$ be $G(-,e)$, as a functor
$\D \to S\opcat$.
Again by the paragraph before \cref{lem:hybrid-maps-out},
$G(\mathrm{ev}(-),e)$
lies in this image if and only if $F_{e}$
makes $I$ left adjoints, $P$ right adjoints and $Q$ \dBC{}. The $1$-morphisms
of
$\func(\mathsf{A}\opcat,S)$
are the functors
$\mathsf{A}\opcat \to \func(\Delta^{1},S)$,
and those in the image of $(J\opcat)^{\natural}$ are the objects of the image
of $(J\opcat)^{\natural}$ for
$\func(\Delta^{1},S)$.
So
$G(\mathrm{ev}(-),g)$
lies in the image if and only if
$G(-,g)\colon \D \to \func(\Delta^{1},S)\opcat$
makes $I$ left adjoints, $P$ right adjoints and $Q$ \dBC{}.

Finally we check that an object $ e $ is $(I_{T},P_{T},Q_{T})$-local
if and only if $G(\mathrm{ev}(-),e)$
lies in the image of $(J\opcat)^{\natural}$, and likewise for $g$.

Using the natural equivalences
\begin{equation*}
\Hom _{E} (T (d, s), e) \simeq \Hom _{S} (s, G (d, e))\ ,
\end{equation*}
we can translate the local object and morphism conditions from $ \Hom _{E} $
to $ \Hom _{S} $.
For an object $ w\colon d\to d' $ in $ I $, (O1) for $ T (w, s) $
translates to the induced
\begin{equation*}
\Hom _{S}(s, G (d', e)) \to \Hom _{S} (s, G (d, e))
\end{equation*}
being a right adjoint.
In $S\opcat$, the induced functor is the precomposition
\begin{equation*}
F_{e}(w)^{\natural}\colon \Hom_{S\opcat}(F_{e}(d'),s) \to
\Hom_{S\opcat}(F_{e}(d),s) \ ,
\end{equation*}
so (O1) for $T(w,s)$ translates to (O1) for $F_{e}(w)$ at the object $s$ of
$S\opcat$. Likewise, for a $1$-morphism $\sigma$ of $I$ and a $1$-morphism
$\gamma\colon s \to s'$
of $S$, (O2) for $T(\sigma,s)$ translates to (O2) for $F_{e}(\sigma)$ at $s$,
and (O2) for $T(w,\gamma)$ to (M) for $F_{e}(w)$ at $\gamma$, read as a
$1$-morphism
$s' \to s$
of $S\opcat$. Dually for $P$, and (D) for $T(\sigma,s)$ with $\sigma$ in $Q$
translates to (D) for $F_{e}(\sigma)$ at $s$. As (O2) and (O2') are closed under
composition of squares, it suffices to check them on the generators of $I_{T}$
and $P_{T}$ (paragraph after \cref{def:hybrid-local-ip}). So $e$ is
$(I_{T},P_{T},Q_{T})$-local if and only if every object and every $1$-morphism
of $S\opcat$ is local for the locally full sub-$(\infty,2)$-categories of
$\func(\Delta^{1},S\opcat)$
generated by the images of $I$ and $P$ under $F_{e}$ and the class of the
images of the squares of $Q$. By
\cref{lem:hybrid-repr}, this says that $F_{e}$ makes $I$ left adjoints,
$P$ right adjoints and $Q$ \dBC{}, as Beck--Chevalley squares are closed
under composition (\cref{lem:mate-correspondence}(2)).

Let
$g\colon e \to e'$
be a $1$-morphism between $(I_{T},P_{T},Q_{T})$-local objects. Let
$\alpha\colon F_{e'} \Rightarrow F_{e}$
be $G(-,g)$, as a transformation of functors
$\D \to S\opcat$.
For an object
$w\colon d \to d'$
of $I$, (M) for $T(w,s)$ translates to (O2) at $s$ for the naturality square
$\alpha_{w} = (\alpha_{d},\alpha_{d'})\colon F_{e'}(w) \to F_{e}(w)$,
read as a $1$-morphism of
$\func(\Delta^{1},S\opcat)$.
As $F_{e'}(w)$ and $F_{e}(w)$ are left adjoints, \cref{lem:hybrid-repr} for the
class generated by $\alpha_{w}$ shows that $g$ satisfies (M) for every
$T(w,s)$ if and only if $\alpha_{w}$ is right Beck--Chevalley, i.e.\ if and
only if
$\alpha_{w}$, read as a $1$-morphism
$\alpha_{d} \to \alpha_{d'}$
of
$\func(\Delta^{1},S\opcat)$,
is a left adjoint (\cref{lem:pointwise-adjunction}(1)). Dually for $P$ and
(M'). Under
$\func(\Delta^{1},S)\opcat \simeq \func(\Delta^{1},S\opcat)$,
the functor $G(-,g)$ corresponds to
$d \mapsto \alpha_{d}$.
Given these adjoints, its values at the $1$-morphisms of $I$ and $P$ are right,
resp.\ left, Beck--Chevalley and those at the squares of $Q$ are \dBC{}, as the
evaluations at $0$ and $1$ preserve adjunctions and mates, invertibility in
$\func(\Delta^{1},S\opcat)$
is pointwise, and $F_{e}$ and $F_{e'}$ make $I$ left adjoints, $P$ right
adjoints and $Q$ \dBC{}. So $g$ is $(I_{T},P_{T},Q_{T})$-local if and only if
$G(-,g)$ makes $I$ left adjoints, $P$ right adjoints and $Q$ \dBC{}.

Hence the image of $\iota_{T}$ is
$\Pc_{I_{T},P_{T},Q_{T}}(E)$,
so $L_{T}$ is the two-dimensional localization of $E$ at
$(I_{T},P_{T},Q_{T})$
(\cref{lem:locally-full-sub}, \cref{prop:hybrid-mon-adjoin}(2)).
\end{proof}

%% file: hybrid-04-monoidal.tex
\subsection{Symmetric monoidal structures}
\label{subsec:hybrid-monoidal}

In one dimension, a symmetric monoidal structure descends to a Bousfield
localization when tensoring with an object preserves local equivalences
\cite[Ex.~2.2.1.7, Prop.~2.2.1.9]{ha}, and the localization is then universal
among symmetric monoidal functors inverting them \cite[Prop.~4.1.7.4]{ha}. We
give the two-dimensional analogue for presentable $(\infty,2)$-categories.

In the rest of this subsection, let
$\D \in \mathrm{CAlg}(\tprl)$,
with the internal hom $[-,-]$ as in \eqref{eq:hybrid-internal-hom}
and the multiplication
$\mu_{2}\colon \D \otimes \D \to \D$.
Moreover,
let the classes $I$, $P$ and $Q$ be as in \cref{thm:hybrid-presentable}, with
$\mathsf{A}$, $\mathsf{B}$,
$J$ and $\mathrm{ev}$ as in the paragraph before
\cref{lem:hybrid-maps-out}, and let
$\Pc := \Pc_{I,P,Q}$,
with the adjunction
$L \dashv \iota$
and its counit $\varepsilon$.

We say that $L$ refines to a symmetric monoidal functor if $\Pc$ has a
symmetric monoidal structure $\circledast$ and $L$ lifts to a symmetric
monoidal functor
$(\D,\otimes) \to (\Pc,\circledast)$,
i.e.\ to a $1$-morphism of $\mathrm{CAlg}(\tprl)$. The space of refinements of
$L$ is the fibre over $L$ of the map of cores
$(\mathrm{CAlg}(\tprl)_{\D/})^{\simeq} \to ((\tprl)_{\D/})^{\simeq}$
induced by the forgetful functor
$\fgt{(-)}\colon \mathrm{CAlg}(\tprl) \to \tprl$.
As we will prove in \cref{thm:hybrid-monoidal}, it is either empty or
contractible.

We start by deducing
some necessary conditions for the existence of refinements from
explicit calculations. We will prove in \cref{thm:hybrid-monoidal} that those
conditions are in fact sufficient. Suppose that $L$ refines to a symmetric
monoidal functor
$(\D,\otimes) \to (\Pc,\circledast)$,
and let $[-,-]_{\circledast}$ be the internal hom of $(\Pc,\circledast)$. Then
$L(y \otimes z) \simeq Ly \circledast Lz$
naturally in
$y, z \in \D$,
so by \eqref{eq:adjunction-homs} and \eqref{eq:hybrid-internal-hom}, for $\D$
and for $(\Pc,\circledast)$,
\begin{equation*}
\Hom_{\D}(y,[z,\iota x]) \simeq \Hom_{\Pc}(L(y \otimes z),x) \simeq
\Hom_{\Pc}(Ly \circledast Lz,x) \simeq \Hom_{\D}(y,\iota[Lz,x]_{\circledast})
\end{equation*}
naturally in
$y, z \in \D$
and
$x \in \Pc$.
So $[-,\iota -]$ and
$\iota[L-,-]_{\circledast}$
are partial right adjoints of the same functor
$(z,y) \mapsto L(y \otimes z)$,
and by the uniqueness in \cref{lem:hybrid-partial-adjoints},
there is an equivalence
\begin{equation}
\label{eq:hybrid-monoidal-hom}
[-,\iota -] \simeq \iota[L-,-]_{\circledast}
\end{equation}
of functors
$\D\opcat \times \Pc \to \D$.
Hence, for $1$-morphisms
$u\colon z \to z'$
of $\D$ and
$g\colon x \to x'$
of $\Pc$, the object
$[z,\iota x] \simeq \iota[Lz,x]_{\circledast}$
lies in $\Pc$, and
$[u,\iota x] \simeq \iota[Lu,x]_{\circledast}$
and
$[z,\iota g] \simeq \iota[Lz,g]_{\circledast}$
are $1$-morphisms of $\Pc$.

Moreover, let
$x \in \Pc$,
and let
$w\colon a \to b$
and
$w'\colon a' \to b'$
be objects of $I$ and $P$ respectively.
As $L$ makes $I$ left adjoints and $P$ right
adjoints (\cref{thm:hybrid-presentable}), $Lw$ and $Lw'$ extend along $\ell$
and $\rho$ to functors
$\hat{w}, \hat{w}'\colon \Adj \to \Pc$.
Using the equivalence
$\Adj \simeq \Adj\opcat$
of \eqref{eq:hom-adjunctions} in both factors, let
$\Phi\colon \Adj \times \Adj \to \Cat$
be the functor
$(c,d) \mapsto \Hom_{\Pc}(\hat{w}(c) \circledast \hat{w}'(d),x)$.
By \eqref{eq:adjunction-homs}, for the commutative square
$w \otimes w' := (w \otimes a',w \otimes b')\colon a \otimes w' \to b \otimes
w'$,
$\Phi(\rho \times \ell)$,
drawn with the first factor horizontal, is equivalent to
$\Hom_{\Pc}(L(w \otimes w'),x) \simeq \Hom_{\D}(w \otimes w',\iota x)$,
drawn with
$(w \otimes b')^{\natural}$
and
$(w \otimes a')^{\natural}$
horizontal. So this square is \dBC{} (\cref{cor:mates-cubes}), and its \dBC{}
map is equivalent to the $2$-morphism of the cross term
$\Phi(\ell \times \rho) \simeq
\Hom_{\Pc}(\hat{w}(r) \circledast \hat{w}'(l),x)$,
drawn with the first factor vertical (\cref{rmk:double-BC-squares}).

We summarize the discussion above into the following
notion of compatibility.

\begin{defi}
\label{def:hybrid-compatible}
The classes $(I,P,Q)$ are \emph{compatible} with $\otimes$ if for all
$1$-morphisms
$u\colon z \to z'$
of $\D$ and
$g\colon x \to x'$
of $\Pc$, and all objects
$w\colon a \to b$
of $I$ and
$w'\colon a' \to b'$
of $P$:
\begin{enumerate}
\item[(C1)] $[z,\iota x]$ lies in $\Pc$;
\item[(C2)]
$[u,\iota x]\colon [z',\iota x] \to [z,\iota x]$
is a $1$-morphism of $\Pc$;
\item[(C3)]
$[z,\iota g]\colon [z,\iota x] \to [z,\iota x']$
is a $1$-morphism of $\Pc$;
\item[(C4)] for the commutative square
$w \otimes w' := (w \otimes a',w \otimes b')\colon a \otimes w' \to b \otimes
w'$,
drawn with $a \otimes w'$ and $b \otimes w'$ horizontal, the square
$\Hom_{\D}(w \otimes w',\iota x)$,
\begin{equation*}
\begin{tikzcd}[column sep=huge]
\Hom_{\D}(b \otimes b',\iota x) \ar[r, "(w \otimes b')^{\natural}"]
\ar[d, "(b \otimes w')^{\natural}"'] &
\Hom_{\D}(a \otimes b',\iota x) \ar[d, "(a \otimes w')^{\natural}"]
\ar[dl, Rightarrow, shorten=4mm] \\
\Hom_{\D}(b \otimes a',\iota x) \ar[r, "(w \otimes a')^{\natural}"'] &
\Hom_{\D}(a \otimes a',\iota x)
\end{tikzcd}
\end{equation*}
is \dBC{}.
\end{enumerate}
\end{defi}

\begin{rmk}
Note that the \dBC{} condition (C4) is imposed even if $ Q = \emptyset $.
\end{rmk}

Now we state the main theorem of this subsection.

\begin{thm}
\label{thm:hybrid-monoidal}
The $(\infty,2)$-category $\Pc$ inherits a symmetric monoidal structure
$\circledast$ for which $L$ refines to a symmetric monoidal functor
$(\D,\otimes) \to (\Pc,\circledast)$
if and only if $(I,P,Q)$ is compatible with
$\otimes$.

In this case the space of refinements of $L$ is contractible.
Moreover, every refinement of $L$ exhibits $\Pc$ as an idempotent algebra over
$\D$.
\end{thm}

\begin{rmk}
While the monad $ \iota L $ of the two-dimensional localization is
usually not idempotent on $ \D $, its categorified version $L$ exhibits $\Pc$ as
an
idempotent algebra over $\D$. The idempotence of $ L\colon\D \to \Pc $ justifies
calling
$ L $ a \emph{localization}.
\end{rmk}

Now we start the proof of the main theorem.

\subsubsection*{Idempotence}

Let $\modcat{\D}{\tprl}$ be the $\infty$-category of $\D$-modules in $\tprl$,
symmetric monoidal under the relative tensor product $\otimes_{\D}$, with unit
$\D$, which preserves small colimits in each variable
\cite[Thm.~4.5.2.1, Cor.~4.4.2.15]{ha}. Sending a commutative algebra to its
unit gives
$\mathrm{CAlg}(\modcat{\D}{\tprl}) \simeq \mathrm{CAlg}(\tprl)_{\D/}$
\cite[Cor.~3.4.1.7]{ha}. The forgetful functor to $\tprl$, which we also
denote by $\fgt{(-)}$, or omit when there is no risk of confusion,
is conservative and preserves colimits
\cite[Cor.~4.2.3.2, Cor.~4.2.3.5]{ha}, and it has the left adjoint
$X \mapsto \D \otimes X$,
the free $\D$-module, with $\D$ acting on the left factor
\cite[Cor.~4.2.4.8]{ha}. So, by the fold map criterion
\cite[Lemma~5.5.6.15]{htt}, dualized, a $\D$-linear map is an epimorphism of
$\modcat{\D}{\tprl}$ if and only if its underlying $1$-morphism is an
epimorphism of
$\tprl$, and epimorphisms are stable under $\otimes_{\D}$ in each variable.
The $1$-morphism $L$ is an epimorphism of $\tprl$. Indeed, by
\cref{prop:presentable}(3), the underlying $\infty$-category of
$\Pc \sqcup_{\D} \Pc$
is equivalent to the pullback of $\ucat\iota$ along itself,
and the underlying functor of
the right adjoint of the fold map
$\Pc \sqcup_{\D} \Pc \to \Pc$
is equivalent to the diagonal of $\ucat\iota$, which is an equivalence, as
$\iota$, hence $\ucat\iota$, is a monomorphism.
For an epimorphism
$j\colon \D \to B$
and a $1$-morphism
$k\colon \D \to C$,
the space of $1$-morphisms from $j$ to $k$ under $\D$ is empty or contractible
\cite[Lemma~5.5.5.12]{htt}. An epimorphism $j$ with a left inverse $r$ is an
equivalence, as
$jrj \simeq j$
gives
$jr \simeq \mathrm{id}$.

We will show that (C1)--(C3) say that $L$ lifts to a $\D$-linear map,
uniquely up to a contractible space of choices, and that under (C4) the lift
exhibits $\Pc$ as an idempotent object of $\modcat{\D}{\tprl}$.
Both are proved through computation on right adjoints.
The following computation of the right adjoints of the action of
$ \D $-modules will reappear several times.

For a $\D$-module $E$, with action
$\nu_{E}\colon \D \otimes E \to E$,
let
$\lambda_{E}\colon \D \to \func^{L}_{\Cat}(E,E)$
be the $1$-morphism obtained from $\nu_{E}$ by currying, and let
$[-,-]_{E}\colon \D\opcat \times E \to E$
be the partial right adjoint of
$(d,e) \mapsto \lambda_{E}(d)(e)$
(\cref{lem:hybrid-partial-adjoints}), so that $[d,-]_{E}$ is right adjoint to
the action of $d$ on $E$.
If we take $ E $ to be $ \D $, there is an equivalence
$[-,-]_{\D} \simeq [-,-]$.
For a $\D$-linear map
$h\colon E \to E'$
and the right adjoint $h^{R}$ of $h$, both
$h^{R}[-,-]_{E'}$
and
$[-,h^{R}-]_{E}$
are partial right adjoints of
$(d,e) \mapsto h(\lambda_{E}(d)(e)) \simeq \lambda_{E'}(d)(he)$,
so by the uniqueness in \cref{lem:hybrid-partial-adjoints},
there is an equivalence
\begin{equation}
\label{eq:hybrid-linear-hom}
h^{R}[d,e']_{E'} \simeq [d,h^{R}e']_{E}
\end{equation}
naturally in
$d \in \D$
and
$e' \in E'$.

The classes $(I,P,Q)$ induce classes on every $\D$-module $E$. Let
$T\colon \D \times E \to E$
be the action
$(d,e) \mapsto d \otimes e := \lambda_{E}(d)(e)$,
which is equivalent to the functor of \cref{lem:hybrid-induced} for
$\tau = \nu_{E}$.
So $[-,-]_{E}$ is a partial right adjoint of $T$. We write
$w \otimes e$,
$\sigma \otimes e$
and
$w \otimes \gamma$
for the $1$-morphisms $T(w,e)$ and the commutative squares $T(\sigma,e)$ and
$T(w,\gamma)$ of the paragraph before \cref{cor:hybrid-generated}, and
$(I_{E},P_{E},Q_{E}) := (I_{T},P_{T},Q_{T})$
for the classes that they generate. We call these the classes \emph{induced by
the action}. They are not essentially small, but they have the same local
objects and $1$-morphisms as essentially small classes
(\cref{cor:hybrid-generated}).
Applying \cref{lem:hybrid-induced}, we have the following.

\begin{lem}
\label{lem:hybrid-base-change}
Let $E$ be a $\D$-module, and let
$ L _{E}\colon E\to \Pc _{E} $
be a pushout of
$ L \otimes E $
along $ \nu _{E} $ in $ \modcat{\D}{\tprl} $, with $\D$ acting on the factor
$E$ of
$\D \otimes E$
and
$\Pc \otimes E$.
Then $ L _{E} $
is equivalent under $E$ to the two-dimensional localization of $E$ at the
classes
$(I_{E},P_{E},Q_{E})$
induced by the action. 

Moreover, an object $e$ of $E$ is $(I_{E},P_{E},Q_{E})$-local if and only if
$[-,e]_{E}$, as a functor
$\D \to E\opcat$,
makes $I$ left adjoints, $P$ right adjoints and $Q$ \dBC{}. A $1$-morphism
$g$ between such objects is $(I_{E},P_{E},Q_{E})$-local if and only if
$[-,g]_{E}$, as a functor
$\D \to \func(\Delta^{1},E)\opcat$,
makes $I$ left adjoints, $P$ right adjoints and $Q$ \dBC{}.
\end{lem}

\begin{proof}
The forgetful functor
$ \modcat{\D}{\tprl}\to \tprl $
preserves pushouts.
\end{proof}

\begin{prop}
\label{prop:hybrid-compatible}
The classes $(I,P,Q)$ satisfy (C1)--(C3) if and only if $L$ lifts to a
$\D$-linear map. In this case, for the $\D$-linear map $L_{\D}$ of
\cref{lem:hybrid-base-change} for
$E = \D$,
there is an equivalence
$\fgt{L_{\D}} \simeq L$
under $\D$, which exhibits $L_{\D}$ as a lift of $L$, and the space of lifts
of $L$ is contractible.
\end{prop}

\begin{proof}
By \cref{lem:hybrid-base-change} for
$E = \D$,
the right adjoint of $L_{\D}$ is a locally full inclusion with image
$\Pc_{I_{\D},P_{\D},Q_{\D}}(\D)$.
We first show
that this image consists of the objects $z$ such that every $[c,z]$ lies in
$\Pc$ and every $[u,z]$ is a $1$-morphism of $\Pc$, for objects $c$ and
$1$-morphisms $u$ of $\D$, and of the $1$-morphisms $g$ such that every
$[c,g]$ is a $1$-morphism of $\Pc$.

Let
$c \in \D$.
The functor
$- \otimes c$
is left adjoint to $[c,-]$. So, by \cref{prop:hybrid-transfer}(1), an object
$z$ satisfies (O1), (O1'), (O2), (O2') and (D) for the
$w \otimes c$
and
$\sigma \otimes c$
if and only if $[c,z]$ is $(I,P,Q)$-local, and a $1$-morphism $g$ between such
objects satisfies (M) and (M') for the
$w \otimes c$
if and only if $[c,g]$ is $(I,P)$-local. Let
$u\colon c \to c'$
be a $1$-morphism of $\D$. The equivalence \eqref{eq:hybrid-internal-hom} is
natural in all variables. So it identifies the squares of (O2) and (O2') for
$w \otimes u$
at $z$ with the squares of (M) and (M') for $w$ and
$[u,z]\colon [c',z] \to [c,z]$.
As (O2) and (O2') are closed under composition of squares, the claim follows.

With
$c = \mathbb{1}$,
as
$[\mathbb{1},-] \simeq \mathrm{id}$,
the image lies in $\Pc$, and by definition it contains $\Pc$ if and only if
(C1)--(C3) hold. In this case the right adjoint of $L_{\D}$ and $\iota$ are
locally full inclusions with the same image, hence equivalent over $\D$
(\cref{lem:locally-full-sub}), so there is an equivalence
$\fgt{L_{\D}} \simeq L$
under $\D$, which exhibits $L_{\D}$ as a lift of $L$. Conversely, let $L$
lift to a $\D$-linear map, and let $\Pc$ carry the $\D$-module structure of
the lift. Then
$\iota[d,x]_{\Pc} \simeq [d,\iota x]$
naturally in
$d \in \D$
and
$x \in \Pc$
by \eqref{eq:hybrid-linear-hom}, so $[z,\iota x]$, $[u,\iota x]$ and
$[z,\iota g]$ are equivalent to the images under $\iota$ of an object and of
$1$-morphisms of $\Pc$, and (C1)--(C3) hold.

Finally, let
$h\colon \D \to E$
be a lift of $L$, i.e.\ a $\D$-linear map with an equivalence
$\varphi\colon \Pc \simeq \fgt{E}$
under $\D$. Let
$k\colon \Pc \otimes \D \to E$
be the $\D$-linear extension of $\varphi$, with $\D$ acting on the factor
$\D$ of
$\Pc \otimes \D$.
Both
$k(L \otimes \D)$
and
$h\nu_{\D}$
are $\D$-linear maps
$\D \otimes \D \to E$,
with $\D$ acting on the right factor, and $\D$-linear extensions of
$\varphi L \simeq \fgt{h}$.
So
$k(L \otimes \D) \simeq h\nu_{\D}$,
and by the pushout property of $L_{\D}$, the maps $k$ and $h$ define a
$\D$-linear map
$\Pc_{\D} \to E$
under $\D$. The underlying $1$-morphism of this $\D$-linear map lies in the
space of $1$-morphisms under $\D$ from $\fgt{L_{\D}}$ to $\fgt{h}$, which is
contractible, as
$\fgt{L_{\D}} \simeq L \simeq \fgt{h}$
under $\D$ and $L$ is an epimorphism. This space contains the composite
equivalence
$\fgt{L_{\D}} \simeq \fgt{h}$,
so the underlying $1$-morphism is an equivalence. Hence the $\D$-linear map
$\Pc_{\D} \to E$
is an equivalence, as $\fgt{(-)}$ is conservative. So the space of lifts is
equivalent to the fibre over
$L$
of the map from the component of $L_{\D}$ in
$((\modcat{\D}{\tprl})_{\D/})^{\simeq}$
to the component of $L$ in
$((\tprl)_{\D/})^{\simeq}$.
The spaces of endomorphisms under $\D$ of $L$ and of $L_{\D}$ are
contractible, as $L$ is an epimorphism and as $L_{\D}$ is an epimorphism, by
$\fgt{L_{\D}} \simeq L$.
So these components are contractible, and the space
of lifts is contractible.
\end{proof}

With the $ \D $-module structure on $ \Pc $ settled, we turn to its
idempotence.
Let $(I,P,Q)$ satisfy (C1)--(C3), so that the equivalence
$\fgt{L_{\D}} \simeq L$
under $\D$ of \cref{prop:hybrid-compatible} exhibits $L_{\D}$ as a lift of
$L$ to a $\D$-linear map. We denote this lift again by $L$, and its target
again by $\Pc$.
For every $\D$-module $E$, the $\D$-linear map
$L \otimes_{\D} E$
is then equivalent under $E$ to $L_{E}$.
Indeed,
$- \otimes_{\D} E$
preserves pushouts, and
$(X \otimes \D) \otimes_{\D} E \simeq X \otimes E$
naturally in
$X \in \tprl$,
with $\D$ acting on the factor $\D$ of
$X \otimes \D$
and on the factor $E$ of
$X \otimes E$
\cite[Prop.~4.4.3.14, Prop.~4.4.3.16]{ha}. Under this equivalence,
$\nu_{\D} \otimes_{\D} E$
corresponds to $\nu_{E}$.
So both
$L_{\D} \otimes_{\D} E$
and $L_{E}$ are pushouts of
$L \otimes E$
along $\nu_{E}$.

\begin{prop}
\label{prop:hybrid-idempotent}
Let $(I,P,Q)$ satisfy (C1)--(C4), and let $L$ also denote the lift of $L$ to
a $\D$-linear map of \cref{prop:hybrid-compatible}. Then
$L$ exhibits $\Pc$ as an idempotent object of $\modcat{\D}{\tprl}$, i.e.\
$L \otimes_{\D} \Pc\colon \Pc \to \Pc \otimes_{\D} \Pc$
is an equivalence \cite[Def.~4.8.2.1, Rem.~4.8.2.6]{ha}.
\end{prop}

\begin{proof}
By the paragraph before the proposition,
$L \otimes_{\D} \Pc$
is equivalent under $\Pc$ to $L_{\Pc}$.
So by \cref{lem:hybrid-base-change} for
$E = \Pc$,
the right adjoint of
$ L\otimes _{\D} \Pc $
is a locally full inclusion with image
$\Pc_{I_{\Pc},P_{\Pc},Q_{\Pc}}(\Pc)$.
We show that every object and every $1$-morphism of $\Pc$ is
$(I_{\Pc},P_{\Pc},Q_{\Pc})$-local.
Then
$L \otimes_{\D} \Pc$
would be an equivalence, and thus $L$ would exhibit $\Pc$ as an idempotent
object.

By \eqref{eq:hybrid-linear-hom} for $L$,
$\iota[d,x]_{\Pc} \simeq [d,\iota x]$
naturally in
$d \in \D$
and
$x \in \Pc$.
Let
$x \in \Pc$.
The object $\iota x$ is
$(I_{\D},P_{\D},Q_{\D})$-local,
as $\iota$ and the right adjoint of $L_{\D}$ have the same image, by the
equivalence
$\fgt{L_{\D}} \simeq L$
under $\D$ (\cref{prop:hybrid-compatible}).
So
$[-,\iota x]\colon \D \to \D\opcat$
makes $I$ left adjoints, $P$ right adjoints and $Q$ \dBC{} by
\cref{lem:hybrid-base-change} for
$E = \D$.
In particular, for every object $s$ of $I$ or $P$, the $1$-morphism
$[s,\iota x]$
has an adjoint $t$ in $\D$, a left adjoint if $s$ lies in $I$ and a right
adjoint if $s$ lies in $P$.
Note that
$ [s, \iota x]\simeq \iota [s, x]_{\Pc} $
is a $1$-morphism of $\Pc$.
Conceptually, the \dBC{} condition (C4) says that the adjoints of the
$[s,\iota x]$
are $1$-morphisms of $\Pc$ as well.
We will make this precise below. As $\iota$ is
locally full, the units and counits of these adjunctions will then lie in $\Pc$.
Moreover, $\iota$ reflects invertible $2$-morphisms.
So in this case
$[-,x]_{\Pc}\colon \D \to \Pc\opcat$
will make $I$ left adjoints, $P$ right adjoints and $Q$ \dBC{}, as its composite
with $\iota$ does. Hence $x$ will be
$(I_{\Pc},P_{\Pc},Q_{\Pc})$-local
(\cref{lem:hybrid-base-change} for
$E = \Pc$).

Let $ t $ be the adjoint to $ [s, \iota x] $ as in the last paragraph.
Now we show that (C4) implies that $t$ is a $1$-morphism of $\Pc$.
That $t$ is a $1$-morphism of $\Pc$ is a condition on squares, as its source and
target lie in $\Pc$ by (C1). Let $e$ be an object of $I$ or $P$, and let
$\xi_{s} := \rho$
if $s$ lies in $I$ and
$\xi_{s} := \ell$
if $s$ lies in $P$, and likewise $\xi_{e}$.
The functor
$\Hom_{\D}(e,-)\colon \D \to \func(\Delta^{1},\Cat)$,
$z \mapsto e^{\natural}$,
sends the objects and $1$-morphisms of $\Pc$ into the image of the locally
full inclusion
$\xi_{e}^{\natural}\colon \func(\Adj,\Cat) \to \func(\Delta^{1},\Cat)$
(\cref{lem:mates}), and $t$ satisfies (M), resp.\ (M'), for $e$ if and only
if its image lies there.
(C2) implies that $[s,\iota x]$ is a $1$-morphism of $\Pc$, and so
$ \Hom _{\D}(e, -) $
sends $[s,\iota x]$ into the image of
$ \xi _{e}^{\natural} $.
The functor $ \Hom _{\D}(e, -) $ sends $ t $ to an adjoint of
$\Hom_{\D}(e,[s,\iota x])$
in
$ \func (\Delta ^{1}, \Cat) $.
As
$\xi_{e}^{\natural}$
is a locally full inclusion,
$ \Hom _{\D}(e,t) $
lies in the image of
$\xi_{e}^{\natural}$
if and only if the image under
$\Hom_{\D}(e,-)$
of the adjunction between $ [s, \iota x] $ and $ t $ lifts along
$\xi_{e}^{\natural}$
to an adjunction of
$\func(\Adj,\Cat)$,
i.e.\ if and only if the square
\begin{equation*}
\Hom_{\D}(e,[s,\iota x]) \simeq \Hom_{\D}(s \otimes e,\iota x) \ ,
\end{equation*}
drawn with the edges
$[s,\iota x]_{\natural}$
horizontal, lies in the image of
$(\xi_{s} \times \xi_{e})^{\natural}\colon
\func(\Adj \times \Adj,\Cat) \to \func(\Delta^{1} \times \Delta^{1},\Cat)$.

By \cref{cor:mates-cubes}, this is a Beck--Chevalley
condition on the square alone. If $s$ and $e$ both lie in $I$, the square has
to be left Beck--Chevalley with left Beck--Chevalley transpose. This holds
automatically. Indeed, these two conditions are equivalent to (M) for
$[e,\iota x]$ and $s$, and for
$[s,\iota x]$ and $e$, which hold by (C2). Likewise if $s$ and $e$ both lie in
$P$. If $s$ lies in $I$ and $e$ in $P$, the square has to be \dBC{},
which holds by
(C4) for $s$, $e$ and $x$. If $s$ lies in $P$ and $e$ in $I$, its transpose
has to be \dBC{}, which holds by (C4) for $e$, $s$ and $x$.
Hence $t$ satisfies (M)
for every object $e$ of $I$ and (M') for every object $e$ of $P$, i.e.\ $t$ is
a $1$-morphism of $\Pc$.

Finally, we treat $ 1 $-morphisms
$f\colon x \to x'$ of $\Pc$. As $\iota f$ is
$(I_{\D},P_{\D},Q_{\D})$-local,
$[-,\iota f]\colon \D \to \func(\Delta^{1},\D)\opcat$
makes $I$ left adjoints, $P$ right adjoints and $Q$ \dBC{}
(\cref{lem:hybrid-base-change} for
$E = \D$).
Let
$s\colon c \to c'$
be an object of $I$ or $P$. The adjoint in
$\func(\Delta^{1},\D)$
of
$[s,\iota f]\colon [c',\iota f] \to [c,\iota f]$
is a commutative square. Two of its edges are $[c,\iota f]$ and
$[c',\iota f]$, which are $1$-morphisms of $\Pc$ by (C3). The other two
edges are adjoints of $[s,\iota x]$ and $[s,\iota x']$, as evaluation at the
objects of $\Delta^{1}$ preserves adjunctions, and these adjoints are
$1$-morphisms of $\Pc$ by the above. So the square is a $1$-morphism of the
locally full
sub-$(\infty,2)$-category
$\func(\Delta^{1},\Pc)$
of
$\func(\Delta^{1},\D)$,
since a commutative square of $\D$ lies in
$\func(\Delta^{1},\Pc)$
if and only if its vertices and edges lie in $\Pc$.
So the relevant adjoints lie in
$ \func (\Delta ^{1}, \Pc) $
and consequently
$[-,f]_{\Pc}\colon \D \to \func(\Delta^{1},\Pc)\opcat$
makes $I$ left adjoints and $P$ right adjoints.
Furthermore, for $\sigma$ in $Q$, the \dBC{} map of
$[\sigma,f]_{\Pc}$
is a $2$-morphism of
$\func(\Delta^{1},\Pc)$.
The postcomposition
$\iota_{\natural}\colon \func(\Delta^{1},\Pc) \to \func(\Delta^{1},\D)$
sends this \dBC{} map to the \dBC{} map of
$[\sigma,\iota f]$,
which is invertible.
As $\iota_{\natural}$ is a locally full inclusion, $\iota_{\natural}$
reflects invertible $2$-morphisms. So
$[-,f]_{\Pc}$
makes $Q$ \dBC{}.
We conclude that $f$ is
$(I_{\Pc},P_{\Pc},Q_{\Pc})$-local.
\end{proof}

\begin{proof}[Proof of \cref{thm:hybrid-monoidal}]
Necessity of (C1)--(C4) was shown in the
paragraphs before \cref{def:hybrid-compatible}.

Conversely,
let $(I,P,Q)$ be compatible with $\otimes$.
By \cref{prop:hybrid-compatible,prop:hybrid-idempotent}, $L$ lifts to a
$\D$-linear map that exhibits
$ \Pc $ as an idempotent object of $ \modcat{\D}{\tprl} $, so
\cite[Prop.~4.8.2.9]{ha} shows that this map lifts to the unit of an
idempotent commutative algebra of $ \modcat{\D}{\tprl} $,
i.e.\ to a refinement of $L$ \cite[Cor.~3.4.1.7]{ha}.
Moreover, every refinement of $L$ to a symmetric monoidal functor exhibits
$\Pc$ as an idempotent algebra over $\D$, since the unit of this algebra lifts
$L$, an epimorphism.
So, by \cite[Prop.~4.8.2.9]{ha}, the space of refinements is equivalent to
the space of lifts of $L$ to a $\D$-linear map, which is contractible
(\cref{prop:hybrid-compatible}).
\end{proof}

\begin{cor}
\label{cor:hybrid-universal}
Let $(I,P,Q)$ be compatible with $\otimes$, and let
$L\colon (\D,\otimes) \to (\Pc,\circledast)$
be the refinement of $L$ of \cref{thm:hybrid-monoidal}. For
$\mathcal{X} \in \mathrm{CAlg}(\tprl)$,
restriction along $L$ is a monomorphism of spaces
\begin{equation*}
\mapp_{\mathrm{CAlg}}((\Pc,\circledast),\mathcal{X}) \longrightarrow
\mapp_{\mathrm{CAlg}}((\D,\otimes),\mathcal{X}) \ ,
\end{equation*}
whose image consists of the components of the $F$ such that $\fgtomit{F}$ makes
$I$ left adjoints,
$P$ right adjoints and $Q$ \dBC{}.
\end{cor}

\begin{proof}
Since $L$ exhibits $\Pc$ as an idempotent algebra over $\D$
(\cref{thm:hybrid-monoidal}), the extension of scalars
\begin{equation*}
\modcat{\D}{\tprl} \longrightarrow \modcat{\Pc}{\tprl}
\end{equation*}
is a localization, and refines to a symmetric monoidal functor.
So the base change
\begin{equation*}
\mathrm{CAlg}(\modcat{\D}{\tprl}) \longrightarrow
\mathrm{CAlg}(\modcat{\Pc}{\tprl})
\end{equation*}
induced by this refinement is also a localization.
In particular, a commutative $ \D $-algebra $ A $ lifts to a commutative
$ \Pc $-algebra if and only if the map
$ A \otimes _{\D} (\D \xrightarrow{L} \Pc) $
is an equivalence,
and such lifts are then unique up to a contractible space of choices.

It remains to show that
$L \otimes_{\D} \mathcal{X}$
is an equivalence if and only if $\fgtomit{F}$ makes $I$ left adjoints,
$P$ right
adjoints and $Q$ \dBC{}. If
$L \otimes_{\D} \mathcal{X}$
is an equivalence, then, by the first paragraph, there are a $1$-morphism
$\varphi\colon (\Pc,\circledast) \to \mathcal{X}$
of
$\mathrm{CAlg}(\tprl)$
and an equivalence
$\varphi L \simeq F$.
So
$\fgtomit{F} \simeq \fgtomit{\varphi}L$
makes $I$ left adjoints, $P$ right adjoints and $Q$ \dBC{}, as $L$ makes $I$
left adjoints, $P$ right adjoints and $Q$ \dBC{}
(\cref{thm:hybrid-presentable}).

Conversely, let $\fgtomit{F}$ make $I$ left adjoints, $P$ right adjoints and $Q$
\dBC{}. Then the classes
$(I_{\mathcal{X}},P_{\mathcal{X}},Q_{\mathcal{X}})$
induced by the action already consist of adjoints and (double)
Beck--Chevalley squares of $\mathcal{X}$. Indeed, the action of an object
$d$ of $\D$ on $\mathcal{X}$ is equivalent to
$Fd \otimes -$,
naturally in $d$, and functors preserve adjunctions and (double) Beck--Chevalley
squares. Let
$w$ be an
object and $\sigma$ a $1$-morphism of $I$. Then
$w \otimes e \simeq Fw \otimes e$
is a left adjoint and
$\sigma \otimes e$
is right Beck--Chevalley for every
$e \in \mathcal{X}$.
Moreover
$Fw \otimes -$
is a left adjoint of
$\func(\mathcal{X},\mathcal{X})$,
so its naturality squares
$w \otimes \gamma$
are right Beck--Chevalley (\cref{lem:pointwise-adjunction}(1)). Likewise for
$P$, and the squares of $Q_{\mathcal{X}}$ are \dBC{}. As Beck--Chevalley
squares are closed under composition (\cref{lem:mate-correspondence}(2)),
every object and every $1$-morphism of $\mathcal{X}$ is
$(I_{\mathcal{X}},P_{\mathcal{X}},Q_{\mathcal{X}})$-local
(\cref{lem:hybrid-repr}). By the paragraph before
\cref{prop:hybrid-idempotent},
$L \otimes_{\D} \mathcal{X}$
is equivalent under $\mathcal{X}$ to $L_{\mathcal{X}}$.
So, by \cref{lem:hybrid-base-change} for
$E = \mathcal{X}$,
the right adjoint of
$\fgt{(L \otimes_{\D} \mathcal{X})}$
is a locally full inclusion whose image contains all objects and
$1$-morphisms, hence an equivalence. So
$L \otimes_{\D} \mathcal{X}$
is an equivalence, as $\fgt{(-)}$ is conservative.
\end{proof}

\subsubsection*{The tensor product of local objects}

\begin{rmk}[the induced tensor product]
\label{rmk:hybrid-circledast}
Let $(I,P,Q)$ be compatible with $\otimes$,
and let $\circledast$ be the symmetric monoidal structure on $\Pc$ of
\cref{thm:hybrid-monoidal}. As $L$ refines to a symmetric monoidal functor
$(\D,\otimes) \to (\Pc,\circledast)$,
the unit of $\circledast$ is equivalent to $L\mathbb{1}$, and
$L(z \otimes z') \simeq Lz \circledast Lz'$
naturally in $z$, $z'$. As $L$ has the right adjoint $\iota$,
$\iota$ underlies the right adjoint of the refinement of $L$ relative to the
commutative $\infty$-operad, a lax symmetric monoidal functor of underlying
$\infty$-categories \cite[Cor.~7.3.2.7]{ha}, and there is an adjunction
$\mathrm{CAlg}(L) \dashv \mathrm{CAlg}(\iota)$
between
$\mathrm{CAlg}(\ucat\D,\otimes)$
and
$\mathrm{CAlg}(\ucat\Pc,\circledast)$
\cite[Rem.~7.3.2.13]{ha}.
\end{rmk}

\begin{lem}
\label{lem:hybrid-multilinear}
Let $(I,P,Q)$ be compatible with $\otimes$, let $n \geq 1$, and let
$e_{1},\dots,e_{n},x \in \Pc$.
Denote by
$ \varepsilon _{e _{i}}\colon L \iota e _{i}\to e _{i} $
the component of the counit of $ L\dashv \iota $ at $ e _{i} $.
Precomposition with
$\varepsilon_{e_{1}} \circledast \dots \circledast \varepsilon_{e_{n}}$
is a fully faithful functor
\begin{equation*}
\Hom_{\Pc}(e_{1} \circledast \dots \circledast e_{n},x) \longrightarrow
\Hom_{\Pc}(L\iota e_{1} \circledast \dots \circledast L\iota e_{n},x) \simeq
\Hom_{\D}(\iota e_{1} \otimes \dots \otimes \iota e_{n},\iota x) \ .
\end{equation*}
Its essential image consists of the \emph{multilinear} $f$,
i.e.\ those for which,
for every $k$, the image under \eqref{eq:hybrid-internal-hom}
$\iota e_{k} \to [\bigotimes_{l \neq k}\iota e_{l},\iota x]$
of $f$ is a $1$-morphism of $\Pc$.
\end{lem}

\begin{proof}
Let $[-,-]_{\circledast}$ be the internal hom of $(\Pc,\circledast)$, so
that
$\iota[Ld,x]_{\circledast} \simeq [d,\iota x]$
\eqref{eq:hybrid-monoidal-hom}. For $e \in \Pc$, the
composite of
$\varepsilon_{e}^{\natural}\colon \Hom_{\Pc}(e,x) \to \Hom_{\Pc}(L\iota e,x)$
with \eqref{eq:adjunction-homs} is equivalent to the functor
$\Hom_{\Pc}(e,x) \to \Hom_{\D}(\iota e,\iota x)$
induced by $\iota$, by a triangle identity. So this composite is fully
faithful with image the $1$-morphisms of $\Pc$. This is the case
$n = 1$.

In general, let
$Y_{k} := L\iota e_{1} \circledast \dots \circledast L\iota e_{k-1}
\circledast e_{k+1} \circledast \dots \circledast e_{n}$.
Up to the symmetry, our functor is equivalent to the composite over
$k = 1, \dots, n$
of the precompositions with
$Y_{k} \circledast \varepsilon_{e_{k}}$,
each of which corresponds to
$\varepsilon_{e_{k}}^{\natural}$
on
$\Hom_{\Pc}(-,[Y_{k},x]_{\circledast})$
under the internal hom of $\circledast$,
hence fully faithful with image the $1$-morphisms of $\Pc$, by the case
$n = 1$. So the composite is fully faithful, and $f$ lies in its image if and
only if, by descending induction on $k$, the image under the internal hom of
$\circledast$ and \eqref{eq:adjunction-homs}
$g_{k}\colon \iota e_{k} \to \iota[Y_{k},x]_{\circledast}$
of its preimage under the steps after the $k$-th is a $1$-morphism of $\Pc$.
The image of $f$ under \eqref{eq:hybrid-internal-hom} in the $k$-th variable is
equivalent to $rg_{k}$, with
\begin{equation*}
r := \iota[L\iota e_{1} \circledast \dots \circledast L\iota e_{k-1}
\circledast \varepsilon_{e_{k+1}} \circledast \dots \circledast
\varepsilon_{e_{n}},x]_{\circledast} \ ,
\end{equation*}
a $1$-morphism of $\Pc$, which is fully faithful as $r_{\natural}$ is
equivalent to a composite of precompositions with the $\varepsilon_{e_{l}}$,
$l > k$, as
above. By \cref{lem:mate-correspondence}(2), the mates of (M) and (M') for
$rg_{k}$ are equivalent to pastings of the mates for $r$ and for $g_{k}$; as
the mates for $r$ are invertible and $r_{\natural}$ is conservative, $g_{k}$
is a $1$-morphism of $\Pc$ if and only if $rg_{k}$ is a $1$-morphism of
$\Pc$.
\end{proof}

\begin{cor}
\label{cor:hybrid-calg}
Let $(I,P,Q)$ be compatible with $\otimes$. Then there is a locally full
inclusion
\begin{equation*}
\mathrm{CAlg}(\iota)\colon \mathrm{CAlg}(\Pc,\circledast) \longrightarrow
\mathrm{CAlg}(\D,\otimes)
\end{equation*}
of $(\infty,2)$-categories, whose underlying functor is equivalent to the
functor $\mathrm{CAlg}(\iota)$ of \cref{rmk:hybrid-circledast}.
Its image consists of the commutative algebras $R$ with
$\fgtomit{R} \in \Pc$
whose multiplication is multilinear, i.e.\ has a $1$-morphism of $\Pc$ as
image under \eqref{eq:hybrid-internal-hom}
$\fgtomit{R} \to [\fgtomit{R},\fgtomit{R}]$,
and of the $1$-morphisms $\varphi$ such that $\fgtomit{\varphi}$ is a
$1$-morphism
of
$\Pc$.
\end{cor}

\begin{proof}
The refinement of $L$ of \cref{thm:hybrid-monoidal} is a $1$-morphism
$(\D,\otimes) \to (\Pc,\circledast)$
of $\mathrm{CAlg}(\tprl)$. So \cref{lem:calg-presentable}(4) gives a right
adjoint
$G\colon \mathrm{CAlg}(\Pc,\circledast) \to \mathrm{CAlg}(\D,\otimes)$
of $\mathrm{CAlg}(L)$ in $\widehat{\twoCat}$. By the same lemma, $\ucat G$ is
equivalent to the functor of \cref{rmk:hybrid-circledast} induced on
commutative algebras by the lax symmetric monoidal refinement
$\iota^{\otimes}$ of $\iota$. We show that $G$ is a locally full inclusion
with the stated image. We first describe $\ucat G$, using
\cref{lem:hybrid-multilinear}. We then describe the hom-$\infty$-categories
of $G$, using that $G$ preserves cotensors.

\emph{The underlying functor.}
The map $\iota^{\otimes}$ is a monomorphism on the cores of the underlying
$\infty$-categories, as $\iota$ is a locally full inclusion. We now describe
$\iota^{\otimes}$ on multimorphisms.

Let
$n \geq 0$
and
$e_{1},\dots,e_{n},x \in \Pc$.
Let
$y := e_{1} \circledast \dots \circledast e_{n}$,
$y' := L\iota e_{1} \circledast \dots \circledast L\iota e_{n}$
and
$\psi := \varepsilon_{e_{1}} \circledast \dots \circledast
\varepsilon_{e_{n}}\colon y' \to y$.
Under the adjunction $ L\dashv \iota $, $ \psi $ corresponds to the comparison
map
\begin{equation*}
\iota e _{1} \otimes \cdots \otimes \iota e _{n} \to
\iota (e _{1} \circledast \cdots \circledast e _{n}) \simeq \iota y
\end{equation*}
of the lax symmetric monoidal functor $ \iota ^{\otimes} $.

The multimorphisms from
$(e_{1},\dots,e_{n})$
to $x$ in $\Pc$ correspond to the $1$-morphisms
$f\colon y \to x$.
The map $\iota^{\otimes}$ sends the multimorphism that corresponds to $f$ to
the multimorphism that corresponds to the composite
$\iota e_{1} \otimes \dots \otimes \iota e_{n} \to \iota y \to \iota x$
of the structure map of $\iota^{\otimes}$ with $\iota f$.
Under the adjunction $ L \dashv \iota $, this composite corresponds to
$f\psi$.

Hence, under the adjunction equivalence
\begin{equation*}
\mapp _{\D} (\iota e _{1}\otimes \cdots \otimes\iota e _{n}, \iota x)
\simeq
\mapp _{\Pc} (L \iota e _{1} \circledast \cdots \circledast L \iota e _{n}, x)
\ ,
\end{equation*}
the mapping of
$\iota^{\otimes}$ on these multimorphisms corresponds to
$\psi^{\natural}\colon \mapp(y,x) \to \mapp(y',x)$.
This map is an equivalence for
$n = 0$, as $\psi$ is then equivalent to the identity of the unit of
$\circledast$.
For
$n \geq 1$,
this map is a monomorphism, whose image consists of the components of the
multilinear multimorphisms (\cref{lem:hybrid-multilinear}).

The inert morphisms exhibit the fibres of an $\infty$-operad over the
$\langle n \rangle$
as powers of its underlying $\infty$-category, and the mapping spaces of the
$\infty$-operad as products of multimorphism spaces. So
$\iota^{\otimes}$ is a monomorphism of $\infty$-categories over
$\mathrm{Fin}_{*}$. Hence $\iota^{\otimes}$ is a locally full inclusion and
conservative
(\cref{rmk:monomorphisms}, paragraph before \cref{lem:locally-full-sub}).
By \cref{lem:locally-full-sub}, a functor from
$J \times \mathrm{Fin}_{*}$,
with
$J \in \Cat$,
to the $\infty$-operad of
$(\ucat\D,\otimes)$
has a contractible space of lifts along $\iota^{\otimes}$ if the functor
sends objects and $1$-morphisms into the image of $\iota^{\otimes}$. Otherwise
the functor has no lift.

The map $\iota^{\otimes}$ reflects inert morphisms. To see this, let $g$ be
a morphism over an inert map of $\mathrm{Fin}_{*}$ such that
$\iota^{\otimes}$ sends $g$ to an inert morphism. Then there are an inert
morphism $g'$, a morphism $h$ over an identity and an equivalence
$g \simeq hg'$.
The map $\iota^{\otimes}$ also sends $g'$ to an inert morphism, so
$\iota^{\otimes}$ sends $h$ to an equivalence. As $\iota^{\otimes}$ is
conservative, $h$ is an equivalence, and $g$ is inert.

A commutative algebra is a section of the $\infty$-operad over
$\mathrm{Fin}_{*}$ that sends inert maps to inert morphisms
\cite[Def.~2.1.3.1]{ha}. So every lift along $\iota^{\otimes}$ of a commutative
algebra is a commutative algebra. Hence, as monomorphisms of
$ \infty $-categories are preserved under functor categories,
$\ucat G$ is a monomorphism of
$\infty$-categories. The image of $\ucat G$ consists of the commutative
algebras, and of the morphisms between them, that take values in the image of
$\iota^{\otimes}$.

We now describe this image. Let $R$ be a commutative algebra of
$(\ucat\D,\otimes)$, so a functor from $ \mathrm{Fin}_{*} $
to
$ (\ucat \D)^{\otimes} $.
For
$n \geq 0$,
let
$m_{n}\colon (\fgt{R})^{\otimes n} \to \fgt{R}$
be the $n$-ary multiplication of $R$, i.e.\ the morphism that corresponds
to the value of $R$ at the active map
$\langle n \rangle \to \langle 1 \rangle$.
The values of $R$ on objects correspond to the tuples
$(\fgt{R},\dots,\fgt{R})$,
and the values of $R$ on morphisms are equivalent to composites of inert
morphisms and of tuples of the $m_{n}$, by the inert-active factorization
system.
The image of $\iota^{\otimes}$ contains the inert morphisms
between objects of the image, as $\iota^{\otimes}$ preserves inert morphisms.
So $R$
takes values in the image of $\iota^{\otimes}$ if and
only if
$\fgt{R} \in \Pc$
and $m_{n}$ is multilinear for every
$n \geq 1$.
The components of a morphism $\varphi$ between two such commutative algebras
correspond to powers of $\fgt{\varphi}$.
So $\varphi$ takes values in the image of
$\iota^{\otimes}$ if and only if $\fgt{\varphi}$ is a $1$-morphism of $\Pc$.

It remains to show that every $m_{n}$ is multilinear if $m_{2}$ is
multilinear. Suppose
that
$\fgtomit{R} \in \Pc$,
and let
$a\colon \fgtomit{R} \to [\fgtomit{R},\fgtomit{R}]$
be the image of $m_{2}$ under \eqref{eq:hybrid-internal-hom}. By symmetry,
$m_{2}$ is multilinear if and only if
$a$ is a $1$-morphism of $\Pc$. Assume this. The map $m_{1}$ is
equivalent to the identity of $\fgtomit{R}$, hence multilinear. For
$n \geq 2$,
there is an equivalence
$m_{n} \simeq m_{2}(m_{n-1} \otimes \fgtomit{R})$.
So the image of $m_{n}$ under \eqref{eq:hybrid-internal-hom} in the last
variable is equivalent to
$[m_{n-1},\fgtomit{R}] \circ a$.
The map
$[m_{n-1},\fgtomit{R}]$
is a $1$-morphism of $\Pc$, by (C1) and (C2). So this image of $m_{n}$ is a
$1$-morphism of $\Pc$. The images of $m_{n}$ in the other variables are
$1$-morphisms of $\Pc$ as well, by $\Sigma_{n}$-equivariance.
Hence the image of $\ucat G$ consists of the
objects and $1$-morphisms described in the statement.

\emph{The hom-$\infty$-categories.}
Let $R$ and $S$ be commutative algebras of
$(\Pc,\circledast)$,
and let
$J \in \Cat$.
By \cref{lem:calg-presentable}(1), there is a cotensor $S^{J}$, which comes
with an equivalence
$\func(J,\Hom(R,S))^{\simeq} \simeq \mapp(R,S^{J})$
natural in $R$, and the forgetful functor preserves this cotensor, so that
$\fgt{(S^{J})} \simeq (\fgt{S})^{J}$.
The same holds for
$(\D,\otimes)$.
The functors $G$ and $\iota$ are right adjoints in $\widehat{\twoCat}$. So
they preserve cotensors, by \eqref{eq:adjunction-homs}. Hence the map
\begin{equation*}
\func\bigl(J,\Hom(R,S)\bigr)^{\simeq} \longrightarrow
\func\bigl(J,\Hom(GR,GS)\bigr)^{\simeq}
\end{equation*}
induced by $G$ corresponds to the map
$\mapp(R,S^{J}) \to \mapp(GR,G(S^{J}))$
induced by $\ucat G$. By the first part, the latter map is a monomorphism,
whose image consists of the components of the
$\varphi\colon GR \to G(S^{J})$
such that
$\fgt{\varphi}\colon \iota\fgt{R} \to \iota((\fgt{S})^{J})$
is a $1$-morphism of $\Pc$.

We now express this condition in terms of the functor
$\varphi'\colon J \to \Hom(GR,GS)$
corresponding to $\varphi$. As $\fgt{(-)}$ preserves cotensors, $\fgt{\varphi}$
corresponds to the composite of $\varphi'$ with
$\fgt{(-)}\colon \Hom(GR,GS) \to \Hom_{\D}(\iota\fgt{R},\iota\fgt{S})$.
There is an equivalence
$\mapp_{\Pc}(\fgt{R},(\fgt{S})^{J}) \simeq
\func(J,\Hom_{\Pc}(\fgt{R},\fgt{S}))^{\simeq}$,
and
$\Hom_{\Pc}(\fgt{R},\fgt{S}) \to \Hom_{\D}(\iota\fgt{R},\iota\fgt{S})$
is fully faithful, with image the $1$-morphisms of $\Pc$. So
$\fgt{\varphi}$ is a $1$-morphism of $\Pc$ if and only if this composite sends
the
objects of $J$ to $1$-morphisms of $\Pc$.

Let
$G_{R,S}\colon \Hom(R,S) \to \Hom(GR,GS)$
be the functor induced by $G$. For
$J = \Delta^{0}$,
the above shows that $G_{R,S}$ is, on cores, a monomorphism, whose image
consists of the components of the $\varphi$ such that $\fgt{\varphi}$ is a
$1$-morphism of $\Pc$. For
$J = \Delta^{1}$,
the above shows that $G_{R,S}$ is, on the cores of
$\func(\Delta^{1},-)$,
a monomorphism, whose image consists of the components of the morphisms
between such $\varphi$. So $G_{R,S}$ is fully faithful, with these $\varphi$
as image. Hence $G$ is a
locally full inclusion with the stated image.
\end{proof}

\begin{exmp}
\label{ex:hybrid-stable}
Let $\D$ be the unit $\Cat$ of $\tprl$, with the cartesian product, so that
$[z,x] \simeq \func(z,x)$,
and let $(I,P,Q)$ be the classes of \cref{ex:hybrid-pointed}(4), so that $\Pc$
consists of the stable $\infty$-categories and the exact functors. These
classes are compatible with $\times$. Indeed, for a stable $\infty$-category
$x$, the $\infty$-category $\func(z,x)$ is stable, with pointwise finite
limits and colimits \cite[Prop.~1.1.3.1]{ha}, \cite[Cor.~5.1.2.3]{htt}, which
gives (C1)--(C3). After
permuting the factors, the square
$w \times w'$
of (C4) is equivalent to a square of the form
$\sigma_{K,L} \times M$,
so (C4) holds by (D) for the stable $\infty$-category $\func(M,x)$. Hence
\cref{thm:hybrid-monoidal} gives a tensor product $\circledast$ of stable
$\infty$-categories, for which
$\Hom_{\Pc}(e \circledast e',x)$
is equivalent to the full subcategory of
$\func(e \times e',x)$
on the functors that are exact in each variable
(\cref{lem:hybrid-multilinear}). The image of the locally full inclusion
$\mathrm{CAlg}(\iota)$
(\cref{cor:hybrid-calg}) consists of the symmetric monoidal
$\infty$-categories whose underlying $\infty$-category is stable and whose
tensor product is exact in each variable, and of the symmetric monoidal
functors between them whose underlying functor is exact.

In contrast, the classes of \cref{ex:hybrid-pointed}(3), for which
$Q = \emptyset$,
satisfy (C1)--(C3) but not (C4), as for
$w = w' = u$
the \dBC{} map of (C4) is equivalent to the $1$-morphism
$0 \to 1$
of \cref{ex:hybrid-pointed}(2).
\end{exmp}

\begin{exmp}
\label{ex:hybrid-prk}
Let $\D$ be $\Cat$, with the cartesian product, so that
$[z,x] \simeq \func(z,x)$,
and let $\kappa$ be an uncountable regular
cardinal. For the $\kappa$-small simplicial sets $K$, regarded as
$\infty$-categories, let
$c_{K}\colon K \to K^{\triangleright}$
be the inclusions into the cocones, and let
$(I,P,Q) := (\{c_{K}\}_{K},\emptyset,\emptyset)$,
where $I$ is essentially small, as the $K$ form a set up to isomorphism. As in
\cref{ex:hybrid-pointed}(3), with $K$-indexed colimits in place of finite
coproducts, $\Pc$ consists of the small $\infty$-categories with
$\kappa$-small colimits and the functors preserving them, i.e.\
$\Pc = \catrex$.
So
$\catrex \simeq \prk$
(\cref{lem:prk}(1)) is the target of the two-dimensional localization of
$\Cat$ at $(I,P,Q)$.

Our
formalism applies for $ \prk $ as there is only a
set of colimits to enforce; the whole of $\prl$ needs more care, and we leave
it aside.

For the symmetric monoidal structure, we show that
$ (I, P, Q) $ as above are compatible with $\times$. Indeed, for
$z \in \Cat$
and
$x \in \catrex$,
the $\infty$-category $\func(z,x)$ has $\kappa$-small colimits, computed
pointwise \cite[Cor.~5.1.2.3]{htt}, which gives (C1)--(C3), and (C4) is
vacuous as
$P = \emptyset$.
Hence \cref{thm:hybrid-monoidal} gives a tensor product $\circledast$ on
$\catrex$, for which
$\Hom_{\catrex}(e \circledast e',x)$
is equivalent to the full subcategory of
$\func(e \times e',x)$
on the functors that preserve $\kappa$-small colimits in each variable
(\cref{lem:hybrid-multilinear}), and $L$ exhibits
$(\catrex,\circledast)$
as an idempotent algebra over $\Cat$.

Under the equivalence
$(-)^{\kappa}\colon \prk \to \catrex$,
the two-dimensional localization
$L\colon \Cat\to \catrex$
corresponds to the functor
$\func((-)\opcat,\Spc)\colon \Cat \to \prk$
of \cref{lem:prk}(3), as the composition
$ \iota \circ (-)^{\kappa} $
is right adjoint to
$\func((-)\opcat,\Spc)$
by \cref{lem:prk}(2).
So
$\func((-)\opcat,\Spc)$
exhibits $\prk$, with the Lurie tensor product, as an
idempotent algebra over $\Cat$.
\end{exmp}

\subsubsection*{Modules}

In the rest of this subsection, let $(I,P,Q)$ be compatible with $\otimes$,
let $\circledast$ be the symmetric monoidal structure on $\Pc$ of
\cref{thm:hybrid-monoidal}, and let $F$ be a commutative algebra of
$(\ucat\D,\otimes)$.
Let $\modcat{F}{\D}$ be as in \cref{lem:presentable-modules}, with the
forgetful functor $U$. The
construction
$A \mapsto \modcat{A}{\D}$
sends the commutative algebras of $\ucat\D$ to commutative algebras under
$\ucat\D$, with the free module functors as units
\cite[Rem.~4.5.3.2, Cor.~4.8.5.21]{ha}. So the $1$-morphism
$F \otimes -\colon \D \to \modcat{F}{\D}$
of $\mathrm{CAlg}(\tprl)$ (\cref{lem:presentable-modules}(2)) exhibits
$\modcat{F}{\D}$, with the relative tensor product $\otimes_{F}$, as a
commutative algebra of $\modcat{\D}{\tprl}$, under the equivalence
$\mathrm{CAlg}(\modcat{\D}{\tprl}) \simeq \mathrm{CAlg}(\tprl)_{\D/}$.
An object $d$ of $\D$ acts on an $F$-module $N$ through the
free module functor, by
$d \otimes N := (F \otimes d) \otimes_{F} N$,
so that
$U(d \otimes N) \simeq d \otimes UN$.

Let
$(I_{F},P_{F},Q_{F})$
be the classes induced by the action of $\D$ on
$\modcat{F}{\D}$,
as in the paragraph before \cref{lem:hybrid-base-change}.

\begin{prop}
\label{prop:hybrid-modules}
Let $\modcat{LF}{\Pc}$ be the $(\infty,2)$-category of modules as in
\cref{lem:presentable-modules}.
\begin{enumerate}
\item There is an equivalence
$\Pc \otimes_{\D} \modcat{F}{\D} \simeq \modcat{LF}{\Pc}$
of commutative algebras of $\modcat{\Pc}{\tprl}$.
\item The functor 
\begin{equation*}
L _{F} \colon \modcat{F}{\D}\to \modcat{LF}{\Pc}\ ,
\end{equation*}
the base change of $ L $ along
$ \D \to \modcat{F}{\D} $
followed by the equivalence of (1),
is equivalent under $\modcat{F}{\D}$ to the two-dimensional localization of
$\modcat{F}{\D}$ at $(I_{F},P_{F},Q_{F})$.
\end{enumerate}
\end{prop}

\begin{proof}
(1)
Loosely speaking, the equivalence follows from \cite[Thm.~4.8.4.6]{ha}.
We explain the details and also the symmetric monoidal structure.
We first reduce (1) to a pushout of commutative algebras of $\prl$. We then
construct the square in question, and show that it is a pushout by the cited
theorem.

\emph{Reduction to a pushout.}
Since $ \D $ is a $ \Cat $-algebra, a $ \D $-module structure
on a presentable $ \infty $-category determines a $ \Cat $-module compatible
with the $ \Cat $-linear structure on $ \D $.
More precisely,
\cite[Cor.~3.4.1.9]{ha} implies that
\begin{equation*}
\modcat{\D}{\tprl} \simeq \modcat{\D}{\prl}
\end{equation*}
as symmetric monoidal $\infty$-categories, and likewise for $\Pc$, so we may
compute in $\prl$. Sending a commutative algebra of $\modcat{\Pc}{\prl}$ to
its unit gives an equivalence
\begin{equation*}
\mathrm{CAlg}(\modcat{\Pc}{\prl}) \simeq \mathrm{CAlg}(\prl)_{\ucat\Pc/}
\end{equation*}
\cite[Cor.~3.4.1.7]{ha}, and likewise for $\D$. Under these equivalences, the
base change to $\Pc$ of a commutative algebra under $\ucat\D$ corresponds to
its pushout along $L$ \cite[Prop.~3.2.4.7]{ha}. So it suffices to show that the
free module functor
$LF \circledast -\colon \ucat\Pc \to \modcat{LF}{\Pc}$
is a pushout in $\mathrm{CAlg}(\prl)$ of
$F \otimes -\colon \ucat\D \to \modcat{F}{\D}$
along $L$.

\emph{The square.}
The theorem cited above and \cite[Thm.~4.8.5.16]{ha} are stated for the
$\infty$-categories with $\mathcal{K}$-indexed colimits, for a small
collection $\mathcal{K}$ of simplicial sets. We apply them to the
$\infty$-categories with small colimits and the functors preserving small
colimits, in a larger universe, as in \cite[Notation~4.8.5.10]{ha}. Among
these, the construction
$(\C,A) \mapsto (\C,\modcat{A}{\C})$
refines to a symmetric monoidal functor from the monoidal $\infty$-categories
with an algebra to the monoidal $\infty$-categories with a left-tensored
$\infty$-category \cite[Thm.~4.8.5.16]{ha}. On commutative algebras, the
induced functor sends a symmetric monoidal $\infty$-category $\C$ with a
commutative algebra $A$ to the free module functor
$\C \to \modcat{A}{\C}$,
with its symmetric monoidal refinement \cite[Cor.~4.8.5.21]{ha}. So the
induced functor sends the map
$(\ucat\D,F) \to (\ucat\Pc,LF)$
of commutative algebras given by $L$ and the identity of $LF$ to a commutative
square of symmetric monoidal functors that preserve small colimits, from
$F \otimes -$
to
$LF \circledast -$,
with $L$ on the left.

\emph{The pushout.}
We show that this square is a pushout of commutative algebras of
$\infty$-categories with small colimits.
We have the desired comparison map and the forgetful functor
$ \mathrm{CAlg}(\prl) \to \prl $
is conservative,
so we can use \cite[Thm.~4.8.4.6]{ha}.

More precisely, the pushout of
$\ucat\Pc$ and $\modcat{F}{\D}$ under $\ucat\D$ among these is equivalent to the
relative
tensor product
$\ucat\Pc \otimes_{\ucat\D} \modcat{F}{\D}$
\cite[Cor.~3.4.1.7, Prop.~3.2.4.7, Thm.~4.5.2.1]{ha}. So we have to show that
the functor
$\ucat\Pc \otimes_{\ucat\D} \modcat{F}{\D} \to \modcat{LF}{\Pc}$
induced by the square is an equivalence.
Let $\ucat\Pc$ be tensored over $\ucat\D$ through $L$. Then
$\modcat{LF}{\Pc}$ is equivalent to the $\infty$-category of $F$-modules in
$\ucat\Pc$. Under this equivalence, the induced functor corresponds to the
equivalence
$(x,N) \mapsto x \otimes N$
of \cite[Thm.~4.8.4.6]{ha}.

The vertices of the square are presentable, and the functor from
$\mathrm{CAlg}(\prl)$
to the commutative algebras of $\infty$-categories with small colimits is
fully faithful \cite[Prop.~4.8.1.15]{ha}. So the square is also a pushout of
$\mathrm{CAlg}(\prl)$.

(2) Let
$E := \modcat{F}{\D}$.
By (1),
$L_{F} \simeq L \otimes_{\D} E$
under $E$, and
$L \otimes_{\D} E \simeq L_{E}$
under $E$ by the paragraph before \cref{prop:hybrid-idempotent}.
So (2) follows from \cref{lem:hybrid-base-change} for $E$.
\end{proof}

\begin{prop}
\label{prop:hybrid-modules-localization}
Let $A$ be a commutative algebra of
$(\ucat\Pc,\circledast)$,
and let
$\varepsilon_{A}\colon L\iota A \to A$
be the counit at $A$ of
$\mathrm{CAlg}(L) \dashv \mathrm{CAlg}(\iota)$
(\cref{rmk:hybrid-circledast}). Then $\varepsilon_{A}$
exhibits $A$ as an idempotent commutative algebra of
$\modcat{L\iota A}{\Pc}$.
In particular, the base change
\begin{equation*}
A \circledast_{L\iota A} - \colon \modcat{L \iota A}{\Pc}
\to \modcat{A}{\Pc}
\end{equation*}
is a localization.
\end{prop}

\begin{proof}
For a commutative algebra $R$ of
$(\ucat\Pc,\circledast)$,
the composite of precomposition with $\varepsilon_{A}$ on mapping spaces of
commutative algebras,
$\mapp _{\mathrm{CAlg}(\Pc)}(A,R) \to \mapp _{\mathrm{CAlg}(\Pc)}(L\iota A,R)$,
with the equivalence
$\mapp _{\mathrm{CAlg}(\Pc)}(L\iota A,R) \simeq
\mapp _{\mathrm{CAlg}(\D)}(\iota A,\iota R)$
of the adjunction is equivalent to the map induced by $\mathrm{CAlg}(\iota)$,
by a triangle identity. The map induced by $\mathrm{CAlg}(\iota)$ is a
monomorphism of spaces, as
$\mathrm{CAlg}(\iota)$ underlies a locally full inclusion
(\cref{cor:hybrid-calg}), hence is a monomorphism of $\infty$-categories.
So $\varepsilon_{A}$ is an epimorphism in $ \mathrm{CAlg}(\Pc) $.
Under the equivalence
\begin{equation*}
\mathrm{CAlg}(\modcat{L\iota A}{\Pc}) \simeq
\mathrm{CAlg}(\ucat\Pc,\circledast)_{L\iota A/}
\end{equation*}
of \cite[Cor.~3.4.1.7]{ha}, the relative tensor product
$A \circledast_{L\iota A} A$
corresponds to a pushout of $\varepsilon_{A}$ along itself, under which the
multiplication of $A$ corresponds to the fold map. So, by the fold map
criterion \cite[Lemma~5.5.6.15]{htt}, dualized, the multiplication is an
equivalence, i.e.\ $\varepsilon_{A}$ exhibits $A$ as idempotent.
\end{proof}

Let
$\iota_{F}\colon \modcat{LF}{\Pc} \to \modcat{F}{\D}$
be the right adjoint of the functor $L_{F}$ of \cref{prop:hybrid-modules}. By
\cref{prop:hybrid-modules}(2), $\iota_{F}$ is a locally full inclusion, whose
image consists of the $(I_{F},P_{F},Q_{F})$-local objects and $1$-morphisms.
Let $\eta$ be the unit of
$L \dashv \iota$.
For a morphism
$c\colon R' \to R$
of commutative algebras of
$(\ucat\D,\otimes)$
and an $R$-module $M$, let $c_{*}M$ be the $R'$-module obtained from $M$ by
restriction of scalars along $c$ \cite[Cor.~4.2.3.2]{ha}, and likewise for
$(\ucat\Pc,\circledast)$
and for associative algebras.
We write $M$ also for the underlying object of a module $M$.
For
$y, z \in \D$
and
$x \in \Pc$,
the inverse of \eqref{eq:adjunction-homs} for
$L \dashv \iota$
and precomposition with the equivalence
$Ly \circledast Lz \simeq L(y \otimes z)$
of the symmetric monoidal refinement of $L$ are equivalences
\begin{equation}
\label{eq:hybrid-tensor-adjunction}
\Hom_{\D}(y \otimes z,\iota x) \simeq \Hom_{\Pc}(L(y \otimes z),x) \simeq
\Hom_{\Pc}(Ly \circledast Lz,x)
\end{equation}
natural in $y$, $z$ and $x$.
We describe $\iota_{F}$, and we show that the image of
$\mathrm{CAlg}(\iota)$
consists of the commutative algebras of
$(\D,\otimes)$
that are local as modules over themselves.

\begin{lem}
\label{lem:hybrid-local-modules}
Let $N$ be an $LF$-module, with action
$a\colon LF \circledast N \to N$.
\begin{enumerate}
\item The underlying object of the $F$-module $\iota_{F}N$ is equivalent to
$\iota N$, naturally in $N$. Let
$b\colon F \otimes \iota N \to \iota N$
correspond to the action of $\iota_{F}N$ under this equivalence. Under the
equivalence
\begin{equation*}
\Hom_{\D}(F \otimes \iota N,\iota N) \simeq \Hom_{\Pc}(L(F \otimes \iota N),N)
\simeq \Hom_{\Pc}(LF \circledast L\iota N,N)
\end{equation*}
of \eqref{eq:hybrid-tensor-adjunction} for
$y = F$,
$z = \iota N$
and
$x = N$,
the action $b$ corresponds to
$a \circ (LF \circledast \varepsilon_{N})$.
\item Let
$\sigma\colon \iota N \otimes F \to F \otimes \iota N$
be the symmetry of $\otimes$. The image of
$b \circ \sigma$
under the equivalence
\begin{equation*}
\Hom_{\D}(\iota N \otimes F,\iota N) \simeq \Hom_{\D}(\iota N,[F,\iota N])
\end{equation*}
of \eqref{eq:hybrid-internal-hom} for
$y = \iota N$,
$z = F$
and
$x = \iota N$
is a $1$-morphism of $\Pc$.
\item Let $A$ be a commutative algebra of
$(\ucat\Pc,\circledast)$.
Let
$c\colon F \to \iota A$
be a morphism of commutative algebras of
$(\ucat\D,\otimes)$.
Let
$c'\colon LF \to A$
correspond to $c$ under the adjunction
$\mathrm{CAlg}(L) \dashv \mathrm{CAlg}(\iota)$
of \cref{rmk:hybrid-circledast}. Then there is an equivalence
$\iota_{F}(c'_{*}A) \simeq c_{*}\iota A$
of $F$-modules.
\end{enumerate}
\end{lem}

\begin{proof}
(1) Let $\iota^{\otimes}$ be the lax symmetric monoidal refinement of $\iota$
of \cref{rmk:hybrid-circledast}, the right adjoint of the refinement of $L$
relative to the commutative $\infty$-operad. Let
$\mathrm{LMod}(\D)$
be the $\infty$-category of pairs $(R,M)$ of an associative algebra $R$ of
$(\ucat\D,\otimes)$
and a left $R$-module $M$, i.e.\ of algebras over the $\infty$-operad
$\mathrm{LM}$ \cite[Def.~4.2.1.13]{ha}. Let
$\mathrm{LMod}(\Pc)$
be the $\infty$-category of such pairs for
$(\ucat\Pc,\circledast)$.
For a morphism
$\psi\colon (R',M') \to (R,M)$
of
$\mathrm{LMod}(\D)$,
we call the image
$R' \to R$
of $\psi$ under the projection
$(R,M) \mapsto R$
the component of $\psi$ on the algebras, and the image
$M' \to M$
of $\psi$ under the forgetful functor
$(R,M) \mapsto M$
to $\ucat\D$ the component of $\psi$ on the modules, and likewise for
$\mathrm{LMod}(\Pc)$.
Let
$\Lambda\colon \mathrm{LMod}(\D) \to \mathrm{LMod}(\Pc)$
be composition with the refinement of $L$. Let
$\Gamma\colon \mathrm{LMod}(\Pc) \to \mathrm{LMod}(\D)$
be composition with $\iota^{\otimes}$. Then there is an adjunction
$\Lambda \dashv \Gamma$,
whose unit and counit have, on the algebras and on the modules, the components
of $\eta$ and of $\varepsilon$ \cite[Prop.~7.3.2.5, Rem.~7.3.2.13]{ha}. The
same holds for the $\infty$-categories of associative algebras, compatibly
with the projections
$(R,M) \mapsto R$.
The pair
$\Lambda(R,M)$
consists of the algebra $LR$ and an $LR$-module with underlying object $LM$.
The pair
$\Gamma(S,K)$
consists of the algebra $\iota S$ and an $\iota S$-module with underlying
object $\iota K$ and with an action equivalent to the composite
\begin{equation*}
\iota S \otimes \iota K \longrightarrow \iota(S \circledast K)
\longrightarrow \iota K
\end{equation*}
of the structure map of $\iota^{\otimes}$ and the image under $\iota$ of the
action of $K$.
The fibre of
$\mathrm{LMod}(\D)$
over $F$ is equivalent to $\modcat{F}{\D}$ \cite[Cor.~4.5.1.6]{ha}.
By the proof of \cref{prop:hybrid-modules}(1), the functor induced by
$\Lambda$ on the fibres over $F$ and $LF$, which is induced by $L$ on modules,
is equivalent to $L_{F}$. The projection
$(R,M) \mapsto R$
is a cartesian fibration. The cartesian morphisms of this projection are
the morphisms whose component on the modules is invertible, so the source of
a cartesian morphism over
$c\colon R' \to R$
with target $(R,M)$ is equivalent to
$(R',c_{*}M)$
in the fibre over $R'$ \cite[Cor.~4.2.3.2]{ha}.

Let $M$ be an $F$-module. The equivalence
\begin{equation*}
\mapp_{\mathrm{LMod}(\D)}\bigl((F,M),\Gamma(LF,N)\bigr) \simeq
\mapp_{\mathrm{LMod}(\Pc)}\bigl(\Lambda(F,M),(LF,N)\bigr)
\end{equation*}
of the adjunction
$\Lambda \dashv \Gamma$
lies over the equivalence
$\mapp(F,\iota LF) \simeq \mapp(LF,LF)$
of the adjunction on associative algebras, under which $\eta_{F}$ corresponds
to the identity. Let $N'$ be the $\iota LF$-module that corresponds to
$\Gamma(LF,N)$
under the equivalence of the fibre of
$\mathrm{LMod}(\D)$
over $\iota LF$ with
$\modcat{\iota LF}{\D}$.
Taking fibres over $\eta_{F}$ and over the identity gives
\begin{equation*}
\mapp_{\modcat{F}{\D}}(M,(\eta_{F})_{*}N') \simeq
\mapp_{\modcat{LF}{\Pc}}(L_{F}M,N)
\end{equation*}
naturally in $M$ and $N$. So
\begin{equation}
\label{eq:hybrid-local-restriction}
\iota_{F}N \simeq (\eta_{F})_{*}N' \ ,
\end{equation}
naturally in $N$. Let
$s\colon \iota LF \otimes \iota N \to \iota(LF \circledast N)$
be the structure map of $\iota^{\otimes}$. The underlying object of $N'$ is
equivalent to $\iota N$, and under this equivalence the action of $N'$
corresponds to
$\iota a \circ s$.
Hence the underlying object of $\iota_{F}N$ is equivalent to $\iota N$, and
\begin{equation*}
b \simeq \iota a \circ s \circ (\eta_{F} \otimes \iota N)\colon F \otimes \iota
N \longrightarrow \iota LF \otimes \iota N \longrightarrow \iota(LF
\circledast N) \longrightarrow \iota N \ .
\end{equation*}
Under the instance
\begin{equation*}
\Hom_{\D}\bigl(\iota LF \otimes \iota N,\iota(LF \circledast N)\bigr) \simeq
\Hom_{\Pc}(L\iota LF \circledast L\iota N,LF \circledast N)
\end{equation*}
of \eqref{eq:hybrid-tensor-adjunction} for
$y = \iota LF$,
$z = \iota N$
and
$x = LF \circledast N$,
the structure map $s$ corresponds to
$\varepsilon_{LF} \circledast \varepsilon_{N}$,
by the proof of \cref{cor:hybrid-calg} for
$n = 2$,
$e_{1} = LF$
and
$e_{2} = N$.
The equivalences \eqref{eq:hybrid-tensor-adjunction} are natural in $y$ and
$x$. So, by the naturality at
$\eta_{F}\colon F \to \iota LF$
and at
$a\colon LF \circledast N \to N$,
the action $b$ corresponds to
\begin{equation*}
a \circ (\varepsilon_{LF} \circledast \varepsilon_{N}) \circ (L\eta_{F}
\circledast L\iota N) \simeq a \circ (LF \circledast \varepsilon_{N})
\end{equation*}
under the instance of \eqref{eq:hybrid-tensor-adjunction} for
$y = F$,
$z = \iota N$
and
$x = N$,
by the triangle identity
$\varepsilon_{LF} \circ L\eta_{F} \simeq \mathrm{id}_{LF}$.

(2) Let $[-,-]_{\circledast}$ be the internal hom of $(\Pc,\circledast)$. Let
$\sigma'\colon N \circledast LF \to LF \circledast N$
be the symmetry of $\circledast$. Let
$a'\colon N \to [LF,N]_{\circledast}$
be the image of
$a \circ \sigma'$
under the instance
$\Hom_{\Pc}(N \circledast LF,N) \simeq \Hom_{\Pc}(N,[LF,N]_{\circledast})$
of \eqref{eq:hybrid-internal-hom} for $(\Pc,\circledast)$. Let
\begin{equation*}
\theta\colon [F,\iota N] \simeq \iota[LF,N]_{\circledast}
\end{equation*}
be the instance of \eqref{eq:hybrid-monoidal-hom} for
$z = F$
and
$x = N$.
By the construction of \eqref{eq:hybrid-monoidal-hom}, the composite of the
instance of \eqref{eq:hybrid-internal-hom} of the statement with
postcomposition with $\theta$ is equivalent to the composite
\begin{equation*}
\Hom_{\D}(\iota N \otimes F,\iota N) \simeq \Hom_{\Pc}(L\iota N \circledast
LF,N) \simeq \Hom_{\Pc}(L\iota N,[LF,N]_{\circledast}) \simeq
\Hom_{\D}(\iota N,\iota[LF,N]_{\circledast})
\end{equation*}
of \eqref{eq:hybrid-tensor-adjunction} for
$y = \iota N$,
$z = F$
and
$x = N$,
of \eqref{eq:hybrid-internal-hom} for $(\Pc,\circledast)$ and
$y = L\iota N$,
and of \eqref{eq:adjunction-homs} for
$d = \iota N$
and
$c = [LF,N]_{\circledast}$.
We follow
$b \circ \sigma$
through the three equivalences of the composite. Let
$\sigma''\colon L\iota N \circledast LF \to LF \circledast L\iota N$
be the symmetry of $\circledast$. As the equivalences
$L(y \otimes z) \simeq Ly \circledast Lz$
of the symmetric monoidal refinement of $L$ are compatible with the
symmetries, and by (1), the image of
$b \circ \sigma$
under the first equivalence is equivalent to
$a \circ (LF \circledast \varepsilon_{N}) \circ \sigma''$.
As the symmetry of $\circledast$ is natural,
\begin{equation*}
a \circ (LF \circledast \varepsilon_{N}) \circ \sigma'' \simeq a \circ \sigma'
\circ (\varepsilon_{N} \circledast LF) \ .
\end{equation*}
As \eqref{eq:hybrid-internal-hom} is natural in $y$, the image of
$a \circ \sigma' \circ (\varepsilon_{N} \circledast LF)$
under the second equivalence is equivalent to
$a' \circ \varepsilon_{N}$.
The image of
$a' \circ \varepsilon_{N}$
under the third equivalence is equivalent to
\begin{equation*}
\iota a' \circ \iota\varepsilon_{N} \circ \eta_{\iota N} \simeq \iota a' \ ,
\end{equation*}
by the triangle identity
$\iota\varepsilon_{N} \circ \eta_{\iota N} \simeq \mathrm{id}_{\iota N}$.
So the composite of $\theta$ with the image of
$b \circ \sigma$
under \eqref{eq:hybrid-internal-hom} is equivalent to $\iota a'$, a
$1$-morphism of $\Pc$. The equivalence $\theta$ of $\D$ is an equivalence
between objects of $\Pc$, hence $\theta$ and its inverse are $1$-morphisms of
$\Pc$. So the image of
$b \circ \sigma$
under \eqref{eq:hybrid-internal-hom} is a $1$-morphism of $\Pc$.

(3) The pair $(A,A)$ of the $A$-module $A$ is equivalent to the restriction
of the commutative algebra $A$ along the map of $\infty$-operads from
$\mathrm{LM}^{\otimes}$
to the commutative $\infty$-operad, and $\Gamma$ is defined by composition
with $\iota^{\otimes}$. So
$\Gamma(A,A) \simeq (\iota A,\iota A)$,
the $\iota A$-module $\iota A$. A morphism of
$\mathrm{LMod}(\Pc)$
or of
$\mathrm{LMod}(\D)$
is cartesian for the projection
$(R,M) \mapsto R$
if and only if the component on the modules is invertible
\cite[Cor.~4.2.3.2]{ha}. For a morphism $\psi$ of
$\mathrm{LMod}(\Pc)$,
the component on the modules of $\Gamma\psi$ is equivalent to the image under
$\iota$ of the component on the modules of $\psi$,
as $\iota^{\otimes}$ refines $\iota$.
So $\Gamma$ preserves cartesian morphisms. Let
$\varphi\colon (LF,c'_{*}A) \to (A,A)$
be a cartesian morphism over $c'$.
Then $\Gamma\varphi$ is a cartesian
morphism over $\iota c'$, with target
$\Gamma(A,A) \simeq (\iota A,\iota A)$.
Hence
$\Gamma(LF,c'_{*}A) \simeq (\iota LF,(\iota c')_{*}\iota A)$
in the fibre over $\iota LF$, by (1).
By \eqref{eq:hybrid-local-restriction} for
$N = c'_{*}A$,
\begin{equation*}
\iota_{F}(c'_{*}A) \simeq (\eta_{F})_{*}(\iota c')_{*}\iota A \simeq
(\iota c' \circ \eta_{F})_{*}\iota A \simeq c_{*}\iota A \ ,
\end{equation*}
where the last equivalence comes from
$c \simeq \iota c' \circ \eta_{F}$,
as $c'$ corresponds to $c$ under
$\mathrm{CAlg}(L) \dashv \mathrm{CAlg}(\iota)$.
\end{proof}

\begin{prop}[commutative algebras as local modules]
\label{prop:hybrid-calg-modules}
\begin{enumerate}
\item The commutative algebra $F$ lies in the image of
$\mathrm{CAlg}(\iota)$
(\cref{cor:hybrid-calg}) if and only if the $F$-module $F$ is
$(I_{F},P_{F},Q_{F})$-local.
\item Let $A$ be a commutative algebra of
$(\ucat\Pc,\circledast)$,
and let
$c\colon F \to \iota A$
be a morphism of commutative algebras of
$(\ucat\D,\otimes)$.
Then the $F$-module
$c_{*}\iota A$
is $(I_{F},P_{F},Q_{F})$-local.
\end{enumerate}
\end{prop}

\begin{proof}
(2) By \cref{lem:hybrid-local-modules}(3), the $F$-module
$c_{*}\iota A$
lies in the image of $\iota_{F}$.

(1) Suppose that there are a commutative algebra $A$ of
$(\ucat\Pc,\circledast)$
and an equivalence
$c\colon F \simeq \iota A$
of commutative algebras of
$(\ucat\D,\otimes)$.
Then the $F$-module $F$ is equivalent to
$c_{*}\iota A$,
hence $(I_{F},P_{F},Q_{F})$-local by (2) for $c$. Conversely,
suppose that the $F$-module $F$ is
$(I_{F},P_{F},Q_{F})$-local. Then there are an $LF$-module $N$ and an
equivalence
$e\colon F \simeq \iota_{F}N$
of $F$-modules. So
$\fgtomit{F} \in \Pc$,
by \cref{lem:hybrid-local-modules}(1). Let
$m\colon F \otimes F \to F$
be the multiplication of $F$, which is equivalent to the action of the
$F$-module $F$. Let
$b\colon F \otimes \iota N \to \iota N$
be as in \cref{lem:hybrid-local-modules}(1). Then
$e \circ m \simeq b \circ (F \otimes e)$,
as $e$ is a morphism of $F$-modules. Let $\tau$ be the symmetry of
$F \otimes F$,
and let
$\sigma\colon \iota N \otimes F \to F \otimes \iota N$
be the symmetry. Then
$m \circ \tau \simeq m$,
as $F$ is commutative, and
$(F \otimes e) \circ \tau \simeq \sigma \circ (e \otimes F)$,
as the symmetry of $\otimes$ is natural. So
\begin{equation*}
e \circ m \simeq e \circ m \circ \tau \simeq b \circ (F \otimes e) \circ \tau
\simeq b \circ \sigma \circ (e \otimes F) \ .
\end{equation*}
Let
$m'\colon \fgtomit{F} \to [\fgtomit{F},\fgtomit{F}]$
be the image of $m$ under \eqref{eq:hybrid-internal-hom} for
$y = z = x = F$.
Let
$b'\colon \iota N \to [F,\iota N]$
be the image of
$b \circ \sigma$
under \eqref{eq:hybrid-internal-hom} for
$y = \iota N$,
$z = F$
and
$x = \iota N$.
As \eqref{eq:hybrid-internal-hom} is natural in $y$ and $x$, the image of
$e \circ m$
under \eqref{eq:hybrid-internal-hom} for
$y = z = F$
and
$x = \iota N$
is equivalent to
$[F,e] \circ m'$,
and the image of
$b \circ \sigma \circ (e \otimes F)$
is equivalent to
$b' \circ e$.
So
\begin{equation*}
[F,e] \circ m' \simeq b' \circ e \ .
\end{equation*}
The $1$-morphism $b'$ is a $1$-morphism of $\Pc$, by
\cref{lem:hybrid-local-modules}(2). The equivalences $e$ and $[F,e]$ of $\D$
are equivalences between objects of $\Pc$, hence $1$-morphisms of $\Pc$ with
inverses in $\Pc$. So $m'$ is a $1$-morphism of $\Pc$. Hence $F$ lies in the
image of
$\mathrm{CAlg}(\iota)$,
by \cref{cor:hybrid-calg}.
\end{proof}

%% file: 6ff.tex
\section{Six-functor formalisms}
\label{sec:6ff}

As an application of two-dimensional localizations, we construct \twoFF{}s,
\threeFF{}s and six-functor formalisms. Throughout, $(\C,\sal,\kilib)$ is a
geometric setup (\cref{def:6ff-setup}), with $\sal$ and $\kilib$ in the roles of
the open and the proper morphisms. The two-dimensional localization $L$ of the
presheaves of $\infty$-categories on $\C$ that makes the morphisms of $\sal$
left adjoints and the morphisms of $\kilib$ right adjoints, with base change,
and the pullback squares of a morphism of $\kilib$ along a morphism of $\sal$
\dBC{}, will give the $(\infty,2)$-category of \twoFF{}s, with a locally full
inclusion $\iota$ as the right adjoint of $L$
(\cref{def:6ff-2ff,cor:6ff-hybrid,rmk:6ff-presheaves}). Base change to
$\B \in \tprl$ will give the \twoFF{}s with coefficients in $\B$, and the
presentable \twoFF{}s for $\B = \prk$, with $\kappa$ an uncountable regular
cardinal (\cref{prop:6ff-coefficients,ex:6ff-2ff-pr}). The \twoFF{}s with
coefficients will be functorial in $(\C,\sal,\kilib)$
(\cref{thm:6ff-functoriality,cor:6ff-functoriality-coefficients}). If $\C$ has
finite products, the cartesian product of presheaves will induce tensor products
of \twoFF{}s (\cref{cor:6ff-circledast}), and the \threeFF{}s and the
six-functor formalisms will be the commutative algebras for the tensor products
of \twoFF{}s and of presentable \twoFF{}s (\cref{def:6ff-3ff,def:6ff-6ff}). If
$\C$ has finite limits and $\sal$ and $\kilib$ are closed under diagonals,
$\iota$ will identify the \threeFF{}s with the presheaves of symmetric monoidal
$\infty$-categories whose underlying presheaves lie in the image of $\iota$ and
whose pushforwards satisfy the projection formula (\cref{cor:6ff-3ff}). Then the
$(\infty,2)$-categories of \twoFF{}s on the slices of $\C$ will form a presheaf
in the image of $\iota$, and with the tensor products a presheaf of commutative
algebras in the image of $\mathrm{CAlg}(\iota)$, in a larger universe and for
all morphisms in place of $\sal$ and the class $E$ generated by
$\sal \cup \kilib$ in place of $\kilib$
(\cref{thm:6ff-2ff-of-2ffs,thm:6ff-3ff-of-3ffs}). For a morphism $e$ of $E$, the
representable \twoFF{} of $e$ on the slice over the target of $e$ will be
dualizable, and the dual will define the mixed values of a \twoFF{} and the
exceptional pushforwards, with base change, without choosing factorizations
(\cref{prop:6ff-dualizable,def:6ff-shriek,prop:6ff-shriek-bc}). The modules over
a \threeFF{} will form the kernel $(\infty,2)$-category of the \threeFF{}
(\cref{def:6ff-kernel}). Factorizations of the
morphisms of $E$ into morphisms of $\sal \cup \kilib$ and truncatedness will
enter only in the comparisons with Cnossen--Lenz--Linskens
\cite{cnossenlenzlinskens2025universal}, Mann and Scholze
(\cref{sec:comparison}).

\input{6ff-01-presheaves.tex}

\input{6ff-02-coefficients.tex}
\input{6ff-03-functoriality.tex}
\input{6ff-05-tensor.tex}
\input{6ff-06-slices.tex}
\input{6ff-06-slices-projection.tex}
\input{6ff-06-slices-tensor.tex}
\input{6ff-07-duality-shriek.tex}

%% file: 6ff-01-presheaves.tex
\subsection{\twoFF{}s}
\label{subsec:6ff-presheaves}

The goal of this subsection is to define the $(\infty,2)$-category of
\twoFF{}s on a geometric setup
$(\C,\sal,\kilib)$
as a two-dimensional localization of the presheaves of $\infty$-categories on
$\C$. The image of the right adjoint $\iota$ of the localization will consist
of the presheaves whose pullbacks have left
adjoints along $\sal$ and right adjoints along $\kilib$, both satisfying base
change, with invertible \dBC{} maps (\cref{rmk:6ff-presheaves}).

\begin{defi}
\label{def:6ff-setup}
A \emph{geometric setup} is a triple $(\C,\sal,\kilib)$\footnotemark{}
of a small
$\infty$-category $\C$ and wide subcategories
$\sal, \kilib \subset \C$
closed under base change, i.e.\ pullbacks of morphisms of $\sal$ along all
morphisms of $\C$ exist and lie in $\sal$, and likewise for $\kilib$.
It is said to be
\emph{cancellative} if $\sal$ and $\kilib$ are closed under diagonals, i.e.\
for
$f\colon X \to Y$
in $\sal$ the diagonal
$\Delta_{f}\colon X \to X \times_{Y} X$
lies in $\sal$, and likewise for $\kilib$.
\end{defi}
\footnotetext{We take the classes $ \sal $ and $ \kilib $ as the primitives,
instead of the class $ E $ as in \cite[Def.~A.5.1]{mann2022padic}.}

We will discuss functoriality with respect to geometric setups
in a later subsection. For now, we fix one geometric setup
$(\C,\sal,\kilib)$.

Let
\begin{equation*}
\D := \func(\C\opcat,\Cat)
\end{equation*}
be the $(\infty,2)$-category of presheaves of $\infty$-categories on $\C$,
with the Yoneda embedding
$h\colon \C \to \D$,
$h_{X} \coloneq \mapp_{\C}(-,X)$.
For $F \in \D$ and
$f\colon X \to Y$
in $\C$ we write
$f^{*} \coloneq F(f)\colon F(Y) \to F(X)$,
and $f_{\sharp}$, $f_{*}$ for its left and right adjoints when they exist.

By the enriched Yoneda lemma (\cref{lem:yoneda}(2)),
$\Hom_{\D}(h_{X},F) \simeq F(X)$
naturally in $X$ and $F$, so
$h_{f}^{\natural} = f^{*}$,
and for
$\alpha\colon F \to G$
the functor $\alpha_{\natural}$ on $\Hom_{\D}(h_{X},F)$ is $\alpha_{X}$.

The $(\infty,2)$-category $\D$ is tensored over $\Cat$, with
$(K \odot G)(T) = K \times G(T)$,
computed pointwise (\cref{prop:models-weighted-limits}(1) and (2)).

We consider pullback squares
\begin{equation}
\label{eq:6ff-pullback}
\begin{tikzcd}
X' \ar[r, "a"] \ar[d, "f'"'] & X \ar[d, "f"] \\
Y' \ar[r, "b"'] & Y
\end{tikzcd}
\end{equation}
in $\C$, and write
$\sigma = (a,b)\colon f' \to f$
for the corresponding $1$-morphism of $\func(\Delta^{1},\C)$. For $F \in \D$,
the square of (O2) for
$h_{\sigma}\colon h_{f'} \to h_{f}$
at $F$ is
\begin{equation}
\label{eq:6ff-square}
\begin{tikzcd}[column sep=large]
F(Y) \ar[r, "f^{*}"] \ar[d, "b^{*}"'] & F(X) \ar[d, "a^{*}"] \ar[dl,
Rightarrow, shorten=4mm] \\
F(Y') \ar[r, "f'^{*}"'] & F(X')
\end{tikzcd}
\end{equation}
Its left mate, if $f_{\sharp}$ and $f'_{\sharp}$ exist, is the
\emph{Beck--Chevalley map}
$f'_{\sharp}a^{*} \Rightarrow b^{*}f_{\sharp}$
(\cref{constr:mates}(1)), the composite
\begin{equation*}
f'_{\sharp}a^{*} \Longrightarrow f'_{\sharp}a^{*}f^{*}f_{\sharp} \simeq
f'_{\sharp}f'^{*}b^{*}f_{\sharp} \Longrightarrow b^{*}f_{\sharp}
\end{equation*}
of the unit of
$f_{\sharp} \dashv f^{*}$,
the square and the counit of
$f'_{\sharp} \dashv f'^{*}$.
Drawn with $f'$ and $f$ horizontal, as for $P$,
$\sigma$ gives the square of (O2') for $h_{\sigma}$ at $F$,
\begin{equation}
\label{eq:6ff-square-kilib}
\begin{tikzcd}[column sep=large]
F(Y) \ar[r, "b^{*}"] \ar[d, "f^{*}"'] & F(Y') \ar[d, "f'^{*}"] \ar[dl,
Rightarrow, shorten=4mm] \\
F(X) \ar[r, "a^{*}"'] & F(X')
\end{tikzcd}
\end{equation}
the transpose of \eqref{eq:6ff-square}; its right mate, if $f_{*}$ and
$f'_{*}$ exist, is
$b^{*}f_{*} \Rightarrow f'_{*}a^{*}$
(\cref{constr:mates}(2)), the composite
\begin{equation*}
b^{*}f_{*} \Longrightarrow f'_{*}f'^{*}b^{*}f_{*} \simeq
f'_{*}a^{*}f^{*}f_{*} \Longrightarrow f'_{*}a^{*}
\end{equation*}
of the unit of
$f'^{*} \dashv f'_{*}$,
the square and the counit of
$f^{*} \dashv f_{*}$.

\begin{defi}
\label{def:6ff-2ff-classes}
Let
$J_{\sal} \subset \func(\Delta^{1},\D)$
be the locally full sub-$(\infty,2)$-category generated by the commutative
squares
$h_{\sigma}\colon h_{f'} \to h_{f}$
of the pullback squares
$\sigma\colon f' \to f$
as in \eqref{eq:6ff-pullback} with $f \in \sal$, drawn with $h_{f'}$ and
$h_{f}$ vertical, let
$K_{\kilib} \subset \func(\Delta^{1},\D)$
be generated by the
$h_{\sigma}\colon h_{f'} \to h_{f}$
of those with $f \in \kilib$, drawn with $h_{f'}$ and $h_{f}$ horizontal, and
let $Q$ be the class of the pullback squares
$h_{\sigma}\colon h_{f'} \to h_{f}$
of those with $f \in \kilib$ and $b \in \sal$, drawn with $h_{f'}$ and
$h_{f}$ horizontal. These lie in $K_{\kilib}$ and, transposed, in $J_{\sal}$,
as pullback squares of $b$ along $f$, so
$Q \subset J_{\sal} \cap K_{\kilib}$
with the orientations of the drawings.
\end{defi}

\begin{defi}
\label{def:6ff-2ff}
Let
$L\colon \D \to \twoFFcat(\C)$
be the two-dimensional localization of $\D$ at
$(J_{\sal},K_{\kilib},Q)$
(\cref{def:hybrid}), which exists by \cref{cor:6ff-hybrid}. We call
$\twoFFcat(\C)$ the $(\infty,2)$-category of \emph{\twoFF{}s} on $\C$. The
localization comes with an adjunction
$L \dashv \iota$,
whose right adjoint
$\iota\colon \twoFFcat(\C) \to \D$
exhibits $\twoFFcat(\C)$ as the locally full sub-$(\infty,2)$-category
$\Pc_{J_{\sal},K_{\kilib},Q}$
of $\D$ of the
$(J_{\sal},K_{\kilib},Q)$-local
objects and $1$-morphisms (\cref{cor:6ff-hybrid}). A \emph{\twoFF{}} on $\C$
is an object of $\twoFFcat(\C)$.
\end{defi}

\begin{rmk}
\label{rmk:6ff-presheaves}
The conditions on the
$(J_{\sal},K_{\kilib},Q)$-local
objects and $1$-morphisms, which form the image of $\iota$, unwind as
follows.
\begin{enumerate}
\item An object $F \in \D$ is $(J_{\sal},\emptyset)$-local if and only if for
every pullback square \eqref{eq:6ff-pullback} with $f \in \sal$, the functors
$f^{*}$ and $f'^{*}$ have left adjoints and \eqref{eq:6ff-square} is left
Beck--Chevalley, as this is (O1) and (O2) for the generators
$h_{\sigma}$
of $J_{\sal}$ (paragraph after \cref{def:hybrid-local-ip}). A $1$-morphism
$\alpha\colon F \to G$
between such objects is $(J_{\sal},\emptyset)$-local if and only if for every
$f\colon X \to Y$
in $\sal$ the left mate
$f_{\sharp}\alpha_{X} \Rightarrow \alpha_{Y}f_{\sharp}$
of its naturality square is invertible, as this is (M) at $h_{f}$ and the
objects of $J_{\sal}$ are, up to equivalence, the $h_{f}$ for $f \in \sal$,
since pullbacks of morphisms of $\sal$ lie in $\sal$.
\item Dually, an object $F \in \D$ is
$(\emptyset,K_{\kilib})$-local
if and only if for
every pullback square \eqref{eq:6ff-pullback} with $f \in \kilib$, the
functors $f^{*}$ and $f'^{*}$ have right adjoints and
\eqref{eq:6ff-square-kilib} is right Beck--Chevalley, and a $1$-morphism
$\alpha\colon F \to G$
between such objects is
$(\emptyset,K_{\kilib})$-local
if and only if the
right mate
$\alpha_{Y}f_{*} \Rightarrow f_{*}\alpha_{X}$
of its naturality square is invertible for every
$f\colon X \to Y$
in $\kilib$.
\item Let $F \in \D$ be
$(J_{\sal},K_{\kilib})$-local,
and let $h_{\sigma} \in Q$, for a pullback square \eqref{eq:6ff-pullback}
with $f \in \kilib$ and $b \in \sal$. Then
$\Hom_{\D}(h_{\sigma},F)$
is \eqref{eq:6ff-square-kilib}, which is \eqref{eq:6ff-square} for the
transposed pullback square, in which $a$ is the pullback of
$b \in \sal$, so it is left Beck--Chevalley by (1). As $a^{*}$, $b^{*}$ have
left adjoints and $f^{*}$, $f'^{*}$ right adjoints by (1) and (2), (D) for
$h_{\sigma}$ says that the \dBC{} map
$b_{\sharp}f'_{*} \Rightarrow f_{*}a_{\sharp}$
is invertible. So $F$ is $Q$-local, i.e.\ $F$ lies in the image of $\iota$,
if and only if these \dBC{} maps are invertible, and a $1$-morphism
between objects of the image of $\iota$ lies in the image of $\iota$ if and
only if the $1$-morphism is
$(J_{\sal},K_{\kilib})$-local
(\cref{def:hybrid-local}).
Hence $\twoFFcat(\C)$ is the full
sub-$(\infty,2)$-category of
$\Pc_{J_{\sal},K_{\kilib}}$
on the $F$ with invertible \dBC{} maps, and the left adjoint of its inclusion,
which exists by \cref{prop:hybrid-steps}(1) and \cref{thm:hybrid-presentable},
has an idempotent monad, as in \cref{prop:hybrid-steps}(2).
\end{enumerate}
\end{rmk}

\begin{cor}
\label{cor:6ff-hybrid}
The two-dimensional localization
$L\colon \D \to \twoFFcat(\C)$
of $\D$ at
$(J_{\sal},K_{\kilib},Q)$
exists. The right adjoint $\iota$ of $L$ exhibits $\twoFFcat(\C)$ as the
locally full sub-$(\infty,2)$-category
$\Pc_{J_{\sal},K_{\kilib},Q}$
of $\D$, and $\iota$ is monadic.
\end{cor}

\begin{proof}
By \cref{thm:hybrid-presentable}, as the pointwise tensors make
$\D = \PSh(\C,\Cat)$
an object of $\tprl$ (paragraph containing \eqref{eq:free-univ})
and $J_{\sal}$, $K_{\kilib}$ and $Q$ are generated by sets.
\end{proof}

\begin{lem}
\label{lem:6ff-immersion}
Let
$m\colon U \to X$
be a monomorphism of $\C$ and $F \in \D$.
\begin{enumerate}
\item If $m \in \sal$ and $F$ is $(J_{\sal},\emptyset)$-local, then
$m_{\sharp}$ is fully faithful.
\item If $m \in \kilib$ and $F$ is
$(\emptyset,K_{\kilib})$-local,
then
$m_{*}$ is fully faithful.
\end{enumerate}
\end{lem}

\begin{proof}
As $m$ is a monomorphism, \eqref{eq:6ff-pullback} with
$f = b = m$
and
$f' = a = \mathrm{id}_{U}$
is a pullback square. Its square \eqref{eq:6ff-square} is filled by the
identity, so its Beck--Chevalley map
$\mathrm{id} \Rightarrow m^{*}m_{\sharp}$
is the unit of
$m_{\sharp} \dashv m^{*}$,
and the right mate
$m^{*}m_{*} \Rightarrow \mathrm{id}$
of \eqref{eq:6ff-square-kilib} is the counit of
$m^{*} \dashv m_{*}$.
\end{proof}

\begin{rmk}
\label{rmk:6ff-immersions}
By \cref{lem:6ff-immersion}, a presheaf $F$ in the image of $\iota$ takes a
monomorphism
$m\colon U \to X$
in $\sal$ to the coreflection
$m_{\sharp} \dashv m^{*}$,
as for the extension by zero along an open immersion, and a monomorphism in
$\kilib$ to the reflection
$m^{*} \dashv m_{*}$,
as for a closed immersion.
\end{rmk}

%% file: 6ff-02-coefficients.tex
Now we turn to \twoFF{}s with coefficients in $ \B \in \tprl $.

Let
\begin{equation*}
\D_{\B} := \func(\C\opcat,\B)\simeq \D \otimes \B
\end{equation*}
be the $(\infty,2)$-category of presheaves on $\C$ with values in $\B$, with
the equivalence of \cref{lem:presentable-presheaves}(1).

\begin{defi}
\label{def:6ff-2ff-coefficients}
Let
\begin{equation*}
\twoFFcat^{\B}(\C) := \twoFFcat(\C) \otimes \B \ , \qquad
L^{\B} := L \otimes \B\colon \D_{\B} \simeq \D \otimes \B \longrightarrow
\twoFFcat^{\B}(\C) \ ,
\end{equation*}
with the tensor product of $\tprl$, and let $\iota^{\B}$ be the right adjoint
of $L^{\B}$ (\cref{prop:presentable}(2)). We call $\twoFFcat^{\B}(\C)$ the
$(\infty,2)$-category of \emph{\twoFF{}s with coefficients in $\B$} on
$\C$. A \emph{\twoFF{} with coefficients in $\B$} on $\C$ is an object of
$\twoFFcat^{\B}(\C)$.
\end{defi}

We unpack the definition. For
$G \in \D$
and
$R \in \B$
let
$G \odot R := G(-) \odot R \in \D_{\B}$,
the image of $(G,R)$ under the functor
$\D \times \B \to \D \otimes \B \simeq \D_{\B}$.
By \cref{lem:presentable-presheaves}(1),
\begin{equation}
\label{eq:6ff-coefficients}
\Hom_{\D_{\B}}(h_{X} \odot R,d) \simeq \Hom_{\B}(R,d(X))
\end{equation}
naturally in
$X \in \C$,
$R \in \B$
and
$d \in \D_{\B}$.
For a pullback square
$\sigma\colon f' \to f$
as in \eqref{eq:6ff-pullback} and a $1$-morphism
$\gamma\colon R \to R'$
of $\B$, we write
$h_{\sigma} \odot R\colon h_{f'} \odot R \to h_{f} \odot R$
and
$h_{f} \odot \gamma\colon h_{f} \odot R \to h_{f} \odot R'$
for the images of $(h_{\sigma},R)$ and $(h_{f},\gamma)$, which are commutative
squares of $\D_{\B}$. Let $\lambda$ be a regular cardinal such that $\ucat\B$
is $\lambda$-accessible, and let
$(J^{\B}_{\sal},K^{\B}_{\kilib},Q^{\B})$
be the classes
$(I_{T}^{\lambda},P_{T}^{\lambda},Q_{T}^{\lambda})$
of \cref{cor:hybrid-generated} for the classes
$(J_{\sal},K_{\kilib},Q)$
of $\D$ and the functor
$T(G,R) := G \odot R$,
which preserves small colimits in $R$, as they are pointwise in $\D_{\B}$. So
$J^{\B}_{\sal}$ is generated by the squares
$h_{\sigma} \odot R$
and
$h_{f} \odot \gamma$
with $f \in \sal$, and $K^{\B}_{\kilib}$ by those with $f \in \kilib$, for
$\lambda$-compact objects $R$ and $1$-morphisms $\gamma$ between them, and
$Q^{\B}$ is the class of the
$h_{\sigma} \odot R$
with $f \in \kilib$, $b \in \sal$ and $R$ $\lambda$-compact, with the
orientations of \cref{def:6ff-2ff-classes}. These classes are essentially
small, and their local objects and $1$-morphisms satisfy the local object
and local $ 1 $-morphism conditions for the similarly defined classes without
$ \lambda $-compactness
(\cref{cor:hybrid-generated}).

\begin{prop}
\label{prop:6ff-coefficients}
The functor $L^{\B}$ is the two-dimensional localization of $ \D _{\B} $ at
$(J^{\B}_{\sal},K^{\B}_{\kilib},Q^{\B})$.
\end{prop}

\begin{proof}
Let
$\tau\colon \D \otimes \B \to \D_{\B}$
be the equivalence of \cref{lem:presentable-presheaves}(1). The functor $T$
of \cref{lem:hybrid-induced} for $\tau$ sends $(G,R)$ to
$G \odot R$,
and
$L^{\B}\tau \simeq L \otimes \B$
by definition, so $L^{\B}$ is a pushout of
$L \otimes \B$
along $\tau$. By that lemma, $L^{\B}$ is the two-dimensional localization of
$\D_{\B}$ at
$(I_{T},P_{T},Q_{T})$,
hence at
$(J^{\B}_{\sal},K^{\B}_{\kilib},Q^{\B})$,
as these classes have the same local objects and $1$-morphisms
(\cref{cor:hybrid-generated}, \cref{prop:hybrid-mon-adjoin}(1)).
\end{proof}

\begin{rmk}
\label{rmk:6ff-coefficients-presheaves}
The two-dimensional localization adds adjunctions to $ \D _{\B} $
between the representable objects.
Upon testing against a presheaf, we get adjunctions in $ \B $.
More precisely, for
$d \in \D_{\B}$
and
$f\colon X \to Y$
in $\C$ we write
$f^{*} := d(f)\colon d(Y) \to d(X)$,
a $1$-morphism of $\B$, and $f_{\sharp}$, $f_{*}$ for its left and right
adjoints in $\B$ when they exist. Then $d$ lies in the image of
$\iota^{\B}$ if and only if
\begin{enumerate}
\item for every pullback square \eqref{eq:6ff-pullback} with $f \in \sal$, the
$1$-morphisms $f^{*}$ and $f'^{*}$ have left adjoints in $\B$, and the square
\eqref{eq:6ff-square} of $\B$, with $d$ in place of $F$, is left
Beck--Chevalley;
\item for every pullback square \eqref{eq:6ff-pullback} with $f \in \kilib$,
the $1$-morphisms $f^{*}$ and $f'^{*}$ have right adjoints in $\B$, and the
square \eqref{eq:6ff-square-kilib} of $\B$ is right Beck--Chevalley;
\item for every pullback square \eqref{eq:6ff-pullback} with $f \in \kilib$
and $b \in \sal$, the \dBC{} map
$b_{\sharp}f'_{*} \Rightarrow f_{*}a_{\sharp}$
of \eqref{eq:6ff-square-kilib} is invertible.
\end{enumerate}
A $1$-morphism
$\varphi\colon d \to d'$
between such objects lies in the image of $\iota^{\B}$
if and only if the left mate
$f_{\sharp}\varphi_{X} \Rightarrow \varphi_{Y}f_{\sharp}$
of its naturality square is invertible for every
$f\colon X \to Y$
in $\sal$, and the right mate
$\varphi_{Y}f_{*} \Rightarrow f_{*}\varphi_{X}$
for every
$f\colon X \to Y$
in $\kilib$. For
$\B = \Cat$
this is \cref{rmk:6ff-presheaves}. As there, nothing in these conditions uses
that $\B$ is presentable. For a functor from $\C\opcat$ to $\widehat{\Cat}$ or
to $\tprl$, we say that the functor \emph{lies in the image of $\iota$, in a
larger universe}, if the functor satisfies conditions (1)--(3), with adjoints
and mates of $1$-morphisms of $\widehat{\Cat}$ or of $\tprl$. Likewise, a
natural transformation between such functors \emph{lies in the image of
$\iota$, in a larger universe}, if the natural transformation satisfies the
condition on $1$-morphisms.
\end{rmk}

\begin{exmp}
\label{ex:6ff-2ff-pr}
We fix an uncountable regular cardinal $\kappa$
and take as coefficients the $(\infty,2)$-category $\prk$.
The $(\infty,2)$-category of \emph{presentable \twoFF{}s} on $\C$ is the
$(\infty,2)$-category
\begin{equation*}
\twoFFcat^{\prs}(\C) := \twoFFcat(\C) \otimes \prk
\end{equation*}
of \twoFF{}s with coefficients in $\prk$. A \emph{presentable \twoFF{}} on
$\C$ is an object of $\twoFFcat^{\prs}(\C)$.
We write $\prs$ in place of $\prk$ in the other notations as well, as in
$\D_{\prs}$ and $L^{\prs}$.

Note that $\prk$
is a two-dimensional localization of $\Cat$
(\cref{ex:hybrid-prk}). So the right adjoint
$\twoFFcat^{\prs}(\C) \to \twoFFcat(\C)$
of the base change of
$\Cat \to \prk$
is a locally full inclusion.

By \cref{rmk:6ff-coefficients-presheaves}, the adjunctions
$f_{\sharp} \dashv f^{*}$
for $f \in \sal$ and
$f^{*} \dashv f_{*}$
for $f \in \kilib$ of a presheaf in the image of $\iota^{\prs}$ are
adjunctions in $\prk$.
So for $i \in \sal$ and $p \in \kilib$ we have chains of adjunctions
$i_{\sharp} \dashv i^{*} \dashv i_{*}$
and
$p^{*} \dashv p_{*} \dashv p^{!}$
of large $\infty$-categories.
\end{exmp}

%% file: 6ff-03-functoriality.tex
\subsection{Functoriality}
\label{subsec:6ff-functoriality}

The goal of this subsection is to show that the two-dimensional localizations
$L\colon \D \to \twoFFcat(\C)$
are functorial in the geometric setup $(\C,\sal,\kilib)$, as $1$-morphisms of
$\tprl$ (\cref{thm:6ff-functoriality}).
As the tensor product of $\tprl$ is
functorial, the \twoFF{}s with coefficients inherit functoriality by base change
(\cref{cor:6ff-functoriality-coefficients}).
In order to formulate the functoriality,
we will define an $ (\infty,2) $-category $ \GS $ of geometric setups.
We will carry out the definition of $ \GS $ in two steps, first the underlying
$ \infty $-category and then a $ \Cat $-module structure.
So the symbol $ \ucat \GS $ is temporarily read as one piece, and will only
take its literal meaning after \cref{def:6ff-gs-module}.

\begin{defi}
\label{def:6ff-gs}
Let $\ucat\GS$ be the subcategory of
$\func(\Lambda^{2}_{2},\ucat\Cat)$
whose objects are the diagrams
$\sal \to \C \leftarrow \kilib$
of the inclusions of the two classes of a geometric setup $(\C,\sal,\kilib)$,
and whose morphisms are the natural transformations whose component
$\varphi\colon \C' \to \C$
sends the pullback squares \eqref{eq:6ff-pullback} of $\C'$ with
$f \in \sal' \cup \kilib'$
to pullback squares. These morphisms are called
the \emph{$1$-morphisms of geometric
setups}.
\end{defi}

Inclusions of subcategories are monomorphisms of $\ucat\Cat$. So on mapping
spaces, the projection
$\ucat\GS \to \ucat\Cat$,
$(\C,\sal,\kilib) \mapsto \C$,
is the inclusion of the union of the components of
$\mapp(\C',\C)$
of the functors that send $\sal'$ into $\sal$, $\kilib'$ into $\kilib$ and the
pullback squares \eqref{eq:6ff-pullback} of $\C'$ with
$f \in \sal' \cup \kilib'$
to pullback squares. We denote a $1$-morphism of geometric setups by its
component
$\varphi\colon \C' \to \C$.
In fact, we have the following.

\begin{lem}
\label{lem:6ff-gs-lift}
Let $W$ be an $\infty$-category and
$G\colon W \to \ucat\Cat$
a functor.
Assume that for each $ i\in W $ is given a geometric setup
$(G(i),\sal_{i},\kilib_{i})$,
such that the functors $G(g)$ are $1$-morphisms of geometric setups.
Then
there is a functor
$\tilde{G}\colon W \to \ucat\GS$
with
$\tilde{G}(i) \simeq (G(i),\sal_{i},\kilib_{i})$
whose composite with the projection
$\ucat\GS \to \ucat\Cat$
is equivalent to $G$.
\end{lem}

\begin{proof}
Let $W'$ be the full subcategory of
$W \times_{\ucat\Cat} \ucat\GS$
on the objects
$(i,(G(i),\sal_{i},\kilib_{i}))$.
The projection
$W' \to W$
is surjective on objects.
On mapping spaces,
the map
\begin{equation*}
\mapp _{W'}((i, (G (i), \sal _{i}, \kilib _{i})),
(j, (G (j), \sal _{j}, \kilib _{j})))
\to \mapp _{W} (i, j) 
\end{equation*}
is the base change of inclusions of components described in the
paragraph before the statement, along the map induced
by $ G $.
By the assumption on the
$G(g)$, the maps induced by $G$ factor through these inclusions. So
$W' \to W$
is an equivalence. Let $\tilde{G}$ be an inverse of
$W' \to W$
followed by the projection to $\ucat\GS$.
\end{proof}

\begin{thm}
\label{thm:6ff-functoriality}
There is a functor of $\infty$-categories
\begin{equation*}
\ucat\GS \longrightarrow \func(\Delta^{1},\tprl) \ , \qquad
(\C,\sal,\kilib) \mapsto \bigl(L_{\C}\colon \D(\C) \to \twoFFcat(\C)\bigr) \ ,
\end{equation*}
where $\D(\C)$ denotes
$\PSh(\C,\Cat)$
and $L_{\C}$ the two-dimensional localization, such that
the composite with the evaluation at $0$ is equivalent to the functoriality of
$\PSh(-,\Cat)\colon \ucat\Cat \to \tprl$
(paragraph after \eqref{eq:free-univ}), composed with the projection
$\ucat\GS \to \ucat\Cat$.
\end{thm}

The value of this functor at a $1$-morphism
$\varphi\colon (\C',\sal',\kilib') \to (\C,\sal,\kilib)$
of geometric setups is a commutative square of $\tprl$ whose top edge is
equivalent to the left Kan extension
$\Lan_{\varphi}\colon \D(\C') \to \D(\C)$.
We write
$\twoFFcat(\varphi)\colon \twoFFcat(\C') \to \twoFFcat(\C)$
for its bottom edge.
So the square is an equivalence
\begin{equation*}
\twoFFcat(\varphi)L_{\C'} \simeq L_{\C}\Lan_{\varphi} \ .
\end{equation*}
We will prove \proofref{thm:6ff-functoriality} after the proof of
\cref{lem:6ff-gs}.

Next we construct a $\Cat$-module structure on $\ucat\GS$, so that the functor
of \cref{thm:6ff-functoriality} can refine to a $\Cat$-linear functor
(\cref{thm:6ff-functoriality-linear}). \Cref{lem:6ff-gs-tensor} will define
a symmetric monoidal functor
$\ucat\Cat \to \ucat\GS$,
$K \mapsto (K,K^{\simeq},K^{\simeq})$,
and refine the projection
$\ucat\GS \to \ucat\Cat$
to a symmetric monoidal functor, both for the cartesian products.
The composite of the two is
equivalent to the identity as a symmetric monoidal functor. So the first makes
$\ucat\GS$ a $\Cat$-module with
\begin{equation*}
K \odot (\C,\sal,\kilib) \simeq (K \times \C,\ K^{\simeq} \times \sal,\
K^{\simeq} \times \kilib) \ ,
\end{equation*}
and the projection refines to a $\Cat$-linear functor, for the action of $\Cat$
on itself by the cartesian product (\cref{rmk:presentable-closed}).

\begin{defi}
\label{def:6ff-gs-module}
The \emph{$(\infty,2)$-category of geometric setups} $\GS$ is the
$\Cat$-module $\ucat\GS$ with this action.
\end{defi}

Besides $\GS$, we will use two $\Cat$-modules (\cref{rmk:presentable-closed}).
\begin{enumerate}
\item The $\infty$-category $\tprl$ is a $\Cat$-module by the action
$K \odot \D = \PSh(K,\Cat) \otimes \D$
of \cref{lem:presentable-two-category}, given by the symmetric monoidal functor
$\PSh(-,\Cat)$,
which therefore refines to a $\Cat$-linear functor.
\item The $\infty$-category
$\func(\Delta^{1},\tprl)$
is a $\Cat$-module by the pointwise tensor product
\cite[Rem.~2.1.3.4]{ha} and the functor
$K \mapsto \mathrm{id}_{\PSh(K,\Cat)}$,
and the evaluations at $0$ and $1$ refine to $\Cat$-linear functors.
\end{enumerate}

\begin{thm}[$\Cat$-action]
\label{thm:6ff-functoriality-linear}
The functor of \cref{thm:6ff-functoriality} refines to a $\Cat$-linear functor
$\GS \to \func(\Delta^{1},\tprl)$
whose composite with the evaluation at $0$ is equivalent, as a $\Cat$-linear
functor, to the composite of the projection
$\GS \to \Cat$
with
$\PSh(-,\Cat)$.
\end{thm}

We will prove \proofref{thm:6ff-functoriality-linear}
after \cref{lem:6ff-tensor-localization}.

The $2$-morphisms of $\GS$ will be the following transformations
(\cref{lem:6ff-gs}).

\begin{defi}
\label{def:6ff-cartesian}
Let
$X' = (\C',\sal',\kilib')$
and
$X = (\C,\sal,\kilib)$
be geometric setups. A natural transformation
$\alpha\colon \varphi \Rightarrow \psi$
of $1$-morphisms
$X' \to X$
of geometric setups is \emph{cartesian}, if for every
$s\colon T \to T'$
in
$\sal' \cup \kilib'$
the naturality square
\begin{equation}
\label{eq:6ff-cartesian}
\begin{tikzcd}
\varphi(T) \ar[r, "\alpha_{T}"] \ar[d, "\varphi(s)"'] & \psi(T) \ar[d,
"\psi(s)"] \\
\varphi(T') \ar[r, "\alpha_{T'}"'] & \psi(T')
\end{tikzcd}
\end{equation}
is a pullback square.
\end{defi}

Denote
$\Hom_{\GS}(X',X) \subset \func(\C',\C)$
the subcategory of the $1$-morphisms
$X' \to X$
of geometric setups and the cartesian transformations.
The notation a priori conflicts with that of $ \Hom $-categories in $ \GS $.
The following lemma says that the conflict is only apparent.

\begin{lem}
\label{lem:6ff-gs}
For geometric setups
$X' = (\C',\sal',\kilib')$
and
$X = (\C,\sal,\kilib)$
and a small $\infty$-category $K$, the equivalence
$\mapp(K \times \C',\C) \simeq \mapp(K,\func(\C',\C))$
restricts to an equivalence
\begin{equation*}
\mapp_{\ucat\GS}(K \odot X',X) \simeq \mapp\bigl(K,\Hom_{\GS}(X',X)\bigr) \ ,
\end{equation*}
natural in $K$. So the action of $\Cat$ on $\ucat\GS$ is closed, $\GS$ is an
$(\infty,2)$-category with the hom-$\infty$-categories
$\Hom_{\GS}(X',X)$
(\cref{rmk:presentable-closed}), and the projection
$\GS \to \Cat$
refines to a functor of $(\infty,2)$-categories that induces the inclusions
$\Hom_{\GS}(X',X) \subset \func(\C',\C)$
on hom-$\infty$-categories.
\end{lem}

We restrict the $ 2 $-morphisms in $ \GS $ to the cartesian transformations
because the functor of \cref{thm:6ff-functoriality} does not refine to all
natural transformations, and the failure comes from the naturality squares
\eqref{eq:6ff-cartesian}.

Let
$\alpha\colon \varphi \Rightarrow \psi$
be a natural transformation of $1$-morphisms
$ \varphi,\psi\colon (\C',\sal',\kilib') \to (\C, \sal,\kilib)$
of geometric setups, let
$s\colon T \to T'$
be a morphism in $ \C' $ that lies in $\sal'$, and let
$\tau_{s}\colon \varphi(s) \to \psi(s)$
be the naturality square \eqref{eq:6ff-cartesian} of $\alpha$ at $s$, as a
$1$-morphism of
$\func(\Delta^{1},\C)$.

Let
$h'\colon \C' \to \D(\C')$
and
$h\colon \C \to \D(\C)$
denote the Yoneda embeddings. By \eqref{eq:free-univ}, there is a natural
transformation
$\Lan_{\alpha}\colon \Lan_{\varphi} \Rightarrow \Lan_{\psi}$
whose restriction along $h'$ is equivalent to
$h_{\natural}\alpha\colon h\varphi \Rightarrow h\psi$.
Suppose given an extension of the functor of \cref{thm:6ff-functoriality} to
$\alpha$, consisting of a natural transformation
$\gamma\colon \twoFFcat(\varphi) \Rightarrow \twoFFcat(\psi)$
between $\Cat$-linear left adjoints
$\twoFFcat(\C') \to \twoFFcat(\C)$
and a commutative square
\begin{equation}
\label{eq:6ff-extension}
\begin{tikzcd}[column sep=large]
\twoFFcat(\varphi)L_{\C'} \ar[r, "(L_{\C'})^{\natural}\gamma"] \ar[d,
"\simeq"'] & \twoFFcat(\psi)L_{\C'} \ar[d, "\simeq"] \\
L_{\C}\Lan_{\varphi} \ar[r, "(L_{\C})_{\natural}\Lan_{\alpha}"'] &
L_{\C}\Lan_{\psi}
\end{tikzcd}
\end{equation}
of
$\func^{L}_{\Cat}(\D(\C'),\twoFFcat(\C))$
whose vertical edges are the equivalences of the paragraph after
\cref{thm:6ff-functoriality}.
We apply \cref{lem:hybrid-maps-out} to the two-dimensional localization
$L_{\C'}\colon \D(\C') \to \twoFFcat(\C')$
at the classes $J_{\sal'}$, $K_{\kilib'}$ and $Q$ of $\C'$
(\cref{cor:6ff-hybrid}) and to
$\mathcal{X} = \twoFFcat(\C)$,
so to the restriction
\begin{equation*}
(L_{\C'})^{\natural}\colon \func^{L}_{\Cat}(\twoFFcat(\C'),\twoFFcat(\C))
\longrightarrow \func^{L}_{\Cat}(\D(\C'),\twoFFcat(\C)) \ .
\end{equation*}
The naturality squares at the objects of $J_{\sal'}$ of a $1$-morphism in the
image of
$(L_{\C'})^{\natural}$,
drawn with the values of the source and the target at these objects vertical,
are then right Beck--Chevalley. In \eqref{eq:6ff-extension}, the top edge
$(L_{\C'})^{\natural}\gamma$
lies in the image of
$(L_{\C'})^{\natural}$
and the vertical edges are equivalences, so the bottom edge
$(L_{\C})_{\natural}\Lan_{\alpha}\colon L_{\C}\Lan_{\varphi} \Rightarrow
L_{\C}\Lan_{\psi}$
lies in the image of $(L_{\C'})^{\natural}$. As $s \in \sal'$, the
$1$-morphism
$h'_{s}\colon h'_{T} \to h'_{T'}$
of $\D(\C')$ is an object of $J_{\sal'}$. So the naturality square
\begin{equation*}
\begin{tikzcd}[column sep=large]
L_{\C}\Lan_{\varphi}h'_{T} \ar[r] \ar[d, "L_{\C}\Lan_{\varphi}h'_{s}"'] &
L_{\C}\Lan_{\psi}h'_{T} \ar[d, "L_{\C}\Lan_{\psi}h'_{s}"] \\
L_{\C}\Lan_{\varphi}h'_{T'} \ar[r] & L_{\C}\Lan_{\psi}h'_{T'}
\end{tikzcd}
\end{equation*}
of
$(L_{\C})_{\natural}\Lan_{\alpha}$
at $h'_{s}$ is right Beck--Chevalley. As the restriction of
$\Lan_{\alpha}$
along $h'$ is equivalent to
$h_{\natural}\alpha$,
the naturality square of
$(L_{\C})_{\natural}\Lan_{\alpha}$
at $h'_{s}$ is equivalent to
$L_{\C}h_{\tau_{s}}$.
So if the functor of \cref{thm:6ff-functoriality} extends to $\alpha$, then
the two-dimensional localization
$L_{\C}$
sends
$h_{\tau_{s}}$
to a right Beck--Chevalley square
\begin{equation*}
\begin{tikzcd}[column sep=large]
L_{\C}h_{\varphi(T)} \ar[r, "L_{\C}h_{\alpha_{T}}"] \ar[d,
"L_{\C}h_{\varphi(s)}"'] & L_{\C}h_{\psi(T)} \ar[d, "L_{\C}h_{\psi(s)}"] \\
L_{\C}h_{\varphi(T')} \ar[r, "L_{\C}h_{\alpha_{T'}}"'] & L_{\C}h_{\psi(T')}
\end{tikzcd}
\end{equation*}
of $\twoFFcat(\C)$.

If $\alpha$ is cartesian, then $\tau_{s}$ is a pullback square, so
$h_{\tau_{s}}$
is a generator of $J_{\sal}$ and
$L_{\C}h_{\tau_{s}}$
is right Beck--Chevalley.
But for general $ \alpha $, the square $ h _{\tau _{s}} $
is usually not a $ 1 $-morphism of $ J _{\sal} $, and there is no reason for
$ L _{\C}h _{\tau _{s}} $
to be right Beck--Chevalley.

Passing to right adjoints in \cref{thm:6ff-functoriality} gives the following
result on the right adjoints of the two-dimensional localizations and the
restrictions of presheaves.

\begin{cor}
\label{cor:6ff-restriction-adjoint}
Let
$\varphi\colon (\C',\sal',\kilib') \to (\C,\sal,\kilib)$
be a $1$-morphism of geometric setups, let
$\iota_{\C}\colon \twoFFcat(\C) \to \D(\C)$
be the right adjoint of $L_{\C}$, a locally full inclusion, and let
$\twoFFcat(\varphi)^{R}\colon \twoFFcat(\C) \to \twoFFcat(\C')$
be the right adjoint of
$\twoFFcat(\varphi)$.
Passing to right adjoints in the commutative square
$\twoFFcat(\varphi)L_{\C'} \simeq L_{\C}\Lan_{\varphi}$
of \cref{thm:6ff-functoriality} gives a commutative square
\begin{equation*}
\iota_{\C'}\twoFFcat(\varphi)^{R} \simeq (\varphi\opcat)^{\natural}\iota_{\C}
\ .
\end{equation*}
So the restriction
$(\varphi\opcat)^{\natural}$
sends the image of $\iota_{\C}$ into the image of $\iota_{\C'}$.
\end{cor}

Now we give the proofs.

\begin{lem}
\label{lem:6ff-gs-tensor}
\leavevmode
\begin{enumerate}
\item The $\infty$-category $\ucat\GS$ has finite products, with
\begin{equation*}
(\C,\sal,\kilib) \times (\C',\sal',\kilib') \simeq (\C \times \C',\ \sal \times
\sal',\ \kilib \times \kilib') \ ,
\end{equation*}
and the projection
$\ucat\GS \to \ucat\Cat$
preserves them.
\item There is a functor
$\ucat\Cat \to \ucat\GS$,
$K \mapsto (K,K^{\simeq},K^{\simeq})$,
which preserves finite products and whose composite with the projection
$\ucat\GS \to \ucat\Cat$
is equivalent to the identity. This functor and the projection refine to
symmetric monoidal functors for the cartesian products, whose composite is
equivalent to the identity as a symmetric monoidal functor.
\end{enumerate}
\end{lem}

\begin{proof}
(1) Limits in
$\C \times \C'$
are computed componentwise. So
$(\C \times \C',\sal \times \sal',\kilib \times \kilib')$
is a geometric setup, and a functor to
$\C \times \C'$
from the $\infty$-category of a geometric setup is a $1$-morphism of
geometric setups if and only if its two components are; in particular, the
projections are. On mapping spaces, the projection
$\ucat\GS \to \ucat\Cat$
is the inclusion of the union of the components of the $1$-morphisms of
geometric setups (paragraph after \cref{def:6ff-gs}). So the projections
exhibit this geometric setup as a product in $\ucat\GS$, and
$(\mathrm{pt},\mathrm{pt},\mathrm{pt})$
is a terminal object.

(2) Base changes of equivalences exist and are equivalences, so
$(K,K^{\simeq},K^{\simeq})$
is a geometric setup, whose pullback squares \eqref{eq:6ff-pullback} with
$f \in K^{\simeq}$
are the commutative squares in which $f$ and $f'$ are equivalences. Every
functor
$K \to K'$
preserves these, so it is a $1$-morphism of geometric setups.
The functor
$ K \mapsto (K, K ^{\simeq}, K ^{\simeq}) $
exists by
\cref{lem:6ff-gs-lift}.
It
preserves finite products by (1), as
$(K \times K')^{\simeq} = K^{\simeq} \times K'^{\simeq}$.
The rest is \cite[Cor.~2.4.1.8]{ha}.
\end{proof}

\begin{lem}
\label{lem:6ff-gs-squares}
Let $(\C,\sal,\kilib)$ be a geometric setup and $K$ a small
$\infty$-category. For a morphism
$u\colon k' \to k$
of $K$ and a pullback square
$\sigma\colon f' \to f$
of $\C$ as in \eqref{eq:6ff-pullback}, let
$u \times \sigma$
be the commutative square
\begin{equation*}
\begin{tikzcd}
(k',X') \ar[r, "{(u,a)}"] \ar[d, "{(\mathrm{id},f')}"'] & (k,X) \ar[d,
"{(\mathrm{id},f)}"] \\
(k',Y') \ar[r, "{(u,b)}"'] & (k,Y)
\end{tikzcd}
\end{equation*}
of
$K \times \C$.
Up to equivalence in
$\func(\Delta^{1} \times \Delta^{1},K \times \C)$,
the pullback squares \eqref{eq:6ff-pullback} of
$K \times \C$
with $f$ in
$K^{\simeq} \times \sal$
are the
$u \times \sigma$
with $f \in \sal$, and the pullback squares \eqref{eq:6ff-pullback} of
$K \times \C$
with $f$ in
$K^{\simeq} \times \kilib$
are the
$u \times \sigma$
with $f \in \kilib$. Moreover
$u \times \sigma$
is equivalent, in
$\func(\Delta^{1} \times \Delta^{1},K \times \C)$,
to the pasting of
$u \times \mathrm{id}_{f'}$
and
$\mathrm{id}_{k} \times \sigma$,
for the identities
$\mathrm{id}_{f'}\colon f' \to f'$
and $\mathrm{id}_{k}$.
\end{lem}

\begin{proof}
Pullbacks in
$K \times \C$
are computed componentwise, so
$u \times \sigma$
is a pullback square. Conversely, consider a pullback square of
$K \times \C$
with $f$ in
$K^{\simeq} \times \sal$.
The components in $K$ of $f$ and of its base change $f'$ are equivalences. So
the component of the square in $K$ is equivalent, in
$\func(\Delta^{1} \times \Delta^{1},K)$,
to the square with horizontal morphisms $u$ and vertical identities, where $u$
is the component of $a$. The component of the square in $\C$ is a pullback
square $\sigma$ with $f \in \sal$. The same argument applies with $\kilib$ in
place of $\sal$. The last claim holds componentwise, as the pasting of a
square with an identity square is equivalent to the square.
\end{proof}

\begin{proof}[Proof of \cref{lem:6ff-gs}]
We evaluate both sides and check the equivalence. Let
$\Phi\colon K \times \C' \to \C$
be a functor. Let
$K \to \func(\C',\C)$,
$k \mapsto \Phi_{k}$,
be the functor that corresponds to $\Phi$ under the equivalence
$\mapp(K \times \C',\C) \simeq \mapp(K,\func(\C',\C))$.

By the paragraph after \cref{def:6ff-gs}, the left side
$\mapp_{\ucat\GS}(K \odot X',X) \subset \mapp(K \times \C',\C)$
is the union of the components of the functors that send
$K^{\simeq} \times \sal'$
into $\sal$,
$K^{\simeq} \times \kilib'$
into $\kilib$ and the pullback squares \eqref{eq:6ff-pullback} of
$K \times \C'$
with $f$ in
$K^{\simeq} \times \sal'$
or
$K^{\simeq} \times \kilib'$
to pullback squares. Every morphism of
$K^{\simeq} \times \sal'$
is a composite of an equivalence and of a morphism
$(\mathrm{id}_{k},s)$
with $s \in \sal'$, and every morphism of
$K^{\simeq} \times \kilib'$
is a composite of an equivalence and of a morphism
$(\mathrm{id}_{k},s)$
with $s \in \kilib'$. So $\Phi$ sends
$K^{\simeq} \times \sal'$
into $\sal$ and
$K^{\simeq} \times \kilib'$
into $\kilib$ if and only if every $\Phi_{k}$ sends $\sal'$ into $\sal$ and
$\kilib'$ into $\kilib$.
For an object $k$ of $K$ and a pullback square $\sigma$ of $\C'$, the image of
$\mathrm{id}_{k} \times \sigma$
under $\Phi$, in the notation of \cref{lem:6ff-gs-squares}, is equivalent to
$\Phi_{k}(\sigma)$
in
$\func(\Delta^{1} \times \Delta^{1},\C)$.
For a morphism
$u\colon k' \to k$
of $K$ and a morphism $s$ of $\C'$, the image of
$u \times \mathrm{id}_{s}$
under $\Phi$ is equivalent, in
$\func(\Delta^{1} \times \Delta^{1},\C)$,
to the naturality square \eqref{eq:6ff-cartesian} of
$\Phi_{u}\colon \Phi_{k'} \Rightarrow \Phi_{k}$
at $s$. By \cref{lem:6ff-gs-squares}, as $\sal'$
and $\kilib'$ are closed under base change, and as pullback squares are
closed under pasting and under equivalence in
$\func(\Delta^{1} \times \Delta^{1},\C)$,
$\Phi$ sends the pullback squares of
$K \times \C'$
with $f$ in
$K^{\simeq} \times \sal'$
or
$K^{\simeq} \times \kilib'$
to pullback squares if and only if every $\Phi_{k}$ sends the pullback squares
of $\C'$ with
$f \in \sal' \cup \kilib'$
to pullback squares and every $\Phi_{u}$ is cartesian. So the left side is
the union of the components of the functors $\Phi$ such that every
$\Phi_{k}$ is a $1$-morphism of geometric setups and every $\Phi_{u}$ is
cartesian.

For a subcategory
$\E_{0} \subset \E$
of an $\infty$-category $\E$,
$\func(K,\E_{0}) \subset \func(K,\E)$
is the subcategory of the functors sending all morphisms into $\E_{0}$ and of
the transformations with components in $\E_{0}$. So the right side
\begin{equation*}
\mapp\bigl(K,\Hom_{\GS}(X',X)\bigr) \subset \mapp\bigl(K,\func(\C',\C)\bigr)
\end{equation*}
is the union of the components of the functors
$K \to \func(\C',\C)$
that send the objects of $K$ to $1$-morphisms of geometric setups and the
morphisms of $K$ to cartesian transformations. Hence the equivalence
\begin{equation*}
\mapp(K \times \C',\C) \simeq \mapp\bigl(K,\func(\C',\C)\bigr) \ ,
\end{equation*}
which sends $\Phi$ to the functor
$k \mapsto \Phi_{k}$,
$u \mapsto \Phi_{u}$,
restricts to an equivalence
\begin{equation*}
\mapp_{\ucat\GS}(K \odot X',X) \simeq \mapp\bigl(K,\Hom_{\GS}(X',X)\bigr) \ .
\end{equation*}

By \cref{lem:6ff-gs-tensor}(2), the projection
$\ucat\GS \to \ucat\Cat$
refines to a symmetric monoidal functor whose composite with the functor
from $\ucat\Cat$ is equivalent to the identity as a symmetric monoidal
functor. So the projection refines to a $\Cat$-linear functor, for the action
of $\Cat$ on itself by the cartesian product (\cref{rmk:presentable-closed}).
Hence the inclusions
$\mapp_{\ucat\GS}(K \odot X',X) \subset \mapp(K \times \C',\C)$
are natural in $K$, and so is the equivalence, as the inclusions
$\mapp(K,\Hom_{\GS}(X',X)) \subset \mapp(K,\func(\C',\C))$
and the equivalence
$\mapp(K \times \C',\C) \simeq \mapp(K,\func(\C',\C))$
are. So the action is closed, and the projection refines to a functor of
$(\infty,2)$-categories (\cref{rmk:presentable-closed}) whose effect on
hom-$\infty$-categories is the inclusion
$\Hom_{\GS}(X',X) \subset \func(\C',\C)$,
by the Yoneda lemma.
\end{proof}

\begin{proof}[Proof of \cref{thm:6ff-functoriality}]
\prooflabel{thm:6ff-functoriality}%
Let
$G\colon \ucat\GS \to \tprl$
be the composite of the projection
$\ucat\GS \to \ucat\Cat$
with $\PSh(-,\Cat)$, so
$G(\C,\sal,\kilib) = \D(\C)$
and
$G(\varphi) = \Lan_{\varphi}$.
Let $\mathcal{M}$ be the full subcategory of the pullback of
\begin{equation*}
\mathrm{ev}_{0}\colon \func(\Delta^{1},\tprl) \longrightarrow \tprl
\end{equation*}
along $G$ on the objects
$((\C,\sal,\kilib),L_{\C})$.
It suffices to show that the projection
$\mathcal{M} \to \ucat\GS$
is an equivalence. Then an inverse, followed by the projection to
$\func(\Delta^{1},\tprl)$,
gives the functor, whose composite with the evaluation at $0$ is equivalent
to $G$ by construction.

The projection is surjective on objects because every geometric setup
has the two-dimensional localization $L_{\C}$ (\cref{cor:6ff-hybrid}).
Let
$ W' \coloneq ((\C', \sal',\kilib'), L _{\C'}) $
and
$ W\coloneq ((\C,\sal,\kilib), L _{\C}) $
be two objects in $ \mathcal{M} $.
The map
\begin{equation*}
\mapp _{\mathcal{M}} (W', W) \to
\mapp _{\ucat\GS} ((\C',\sal',\kilib'), (\C,\sal,\kilib))
\end{equation*}
on the mapping spaces of the projection functor is the base change of
\begin{equation*}
\mapp _{\func (\Delta ^{1}, \tprl)} (L _{\C'}, L _{\C}) \to 
\mapp _{\tprl} (\D(\C'), \D(\C))
\end{equation*}
along the map induced by $ G $.
We fix a morphism of geometric setups
$ \varphi\colon \C'\to\C $,
so that the fibre of
$ \mapp _{\mathcal{M}}(W', W) $
over $ \varphi $
is equivalent to the fibre of
$ \mapp _{\func (\Delta ^{1}, \tprl)}(L _{\C'}, L _{\C}) $
over $ \Lan _{\varphi} $.
By \eqref{eq:prelim-end} for
$K = \Delta^{1}$,
this fibre is equivalent to the fibre over
$L_{\C}\Lan_{\varphi}$
of the map
\begin{equation*}
\mapp_{\tprl}\bigl(\twoFFcat(\C'),\twoFFcat(\C)\bigr)
\longrightarrow \mapp_{\tprl}\bigl(\D(\C'),\twoFFcat(\C)\bigr)
\end{equation*}
of precomposition with $L_{\C'}$.
Since $ L _{\C'} $ is an epimorphism of $\tprl$, as restriction along
$L_{\C'}$
is a locally full inclusion (\cref{lem:hybrid-maps-out}), this fibre is either
empty or contractible. We need to show that it is non-empty.
Using the universal property of $ L _{\C'} $ (\cref{lem:hybrid-maps-out}), it
suffices to show that
$ L _{\C}\circ \Lan _{\varphi} $
makes $ J _{\sal'} $ left adjoints, $ K _{\kilib'} $ right adjoints
and the class $Q$ of $\C'$ \dBC{}.
But this is true because $ \Lan _{\varphi} $ extends $ \varphi $,
which sends $\sal'$ into $\sal$, $\kilib'$ into $\kilib$ and the pullback
squares \eqref{eq:6ff-pullback} of $\C'$ with
$f \in \sal' \cup \kilib'$
to pullback squares. So every fibre of the map on the mapping spaces of the
projection functor is contractible, and the projection
$\mathcal{M} \to \ucat\GS$
is fully faithful, hence an equivalence.
\end{proof}

\begin{lem}
\label{lem:6ff-tensor-localization}
Let $(\C,\sal,\kilib)$ be a geometric setup and $K$ a small $\infty$-category.
Let $L_{K \times \C}$ be the two-dimensional localization for the geometric
setup
$K \odot (\C,\sal,\kilib)$.
Let
$\tau\colon \D(K \times \C) \to K \odot \D(\C)$
be the equivalence of \cref{lem:presentable-psh-monoidal}.
There are an equivalence
$e\colon \twoFFcat(K \times \C) \to K \odot \twoFFcat(\C)$
of $\tprl$ and an equivalence
$eL_{K \times \C} \simeq (K \odot L_{\C})\tau$
of $1$-morphisms of $\tprl$.
\end{lem}

\begin{proof}
Let
$c\colon \D(K \times \C) \to \func(K\opcat,\D(\C))$
be the equivalence
$d \mapsto (k \mapsto d(k,-))$.
We first show that $c$ sends the image of $\iota_{K \times \C}$ onto the
image of
$(\iota_{\C})_{\natural}$.
Let
$d \in \D(K \times \C)$.
For an object $k$ of $K$, let
$d_{k} := c(d)(k)$,
so that
$d_{k}(T) \simeq d(k,T)$
naturally in $k$ and
$T \in \C$.
For a morphism
$u\colon k' \to k$
of $K$, let
$d_{u} := c(d)(u)\colon d_{k} \to d_{k'}$.
Let
$g\colon X \to Y$
be a morphism of $\C$, and let
$\sigma\colon f' \to f$
be a pullback square of $\C$ as in \eqref{eq:6ff-pullback}. In the notation
of \cref{lem:6ff-gs-squares}, we draw the square \eqref{eq:6ff-square} of $d$
at
$u \times \mathrm{id}_{g}$
on the left and the naturality square of $d_{u}$ at $g$ on the right of
\begin{equation*}
\begin{tikzcd}[column sep=large]
d(k,Y) \ar[r, "{(\mathrm{id},g)^{*}}"] \ar[d, "{(u,\mathrm{id})^{*}}"'] &
d(k,X) \ar[d, "{(u,\mathrm{id})^{*}}"] \\
d(k',Y) \ar[r, "{(\mathrm{id},g)^{*}}"'] & d(k',X)
\end{tikzcd}
\qquad
\begin{tikzcd}
d_{k}(Y) \ar[r, "g^{*}"] \ar[d, "(d_{u})_{Y}"'] & d_{k}(X) \ar[d,
"(d_{u})_{X}"] \\
d_{k'}(Y) \ar[r, "g^{*}"'] & d_{k'}(X)
\end{tikzcd}
\end{equation*}
and the square \eqref{eq:6ff-square} of $d$ at
$\mathrm{id}_{k} \times \sigma$
on the left and the square \eqref{eq:6ff-square} of $d_{k}$ at $\sigma$ on
the right of
\begin{equation*}
\begin{tikzcd}[column sep=large]
d(k,Y) \ar[r, "{(\mathrm{id},f)^{*}}"] \ar[d, "{(\mathrm{id},b)^{*}}"'] &
d(k,X) \ar[d, "{(\mathrm{id},a)^{*}}"] \\
d(k,Y') \ar[r, "{(\mathrm{id},f')^{*}}"'] & d(k,X')
\end{tikzcd}
\qquad
\begin{tikzcd}
d_{k}(Y) \ar[r, "f^{*}"] \ar[d, "b^{*}"'] & d_{k}(X) \ar[d, "a^{*}"] \\
d_{k}(Y') \ar[r, "f'^{*}"'] & d_{k}(X')
\end{tikzcd}
\end{equation*}
Under the equivalences
$d_{k}(T) \simeq d(k,T)$,
the left square of each diagram is equivalent, as a commutative square of
$\Cat$, to the right square. Hence the transposed squares
\eqref{eq:6ff-square-kilib} are equivalent as well.

By \cref{lem:6ff-gs-squares},
as $\sal$ and $\kilib$ are closed under base change, and as Beck--Chevalley
squares are closed under pasting (\cref{lem:mate-correspondence}(2)) and
under equivalence, $d$ satisfies the conditions (1) and (2) of
\cref{rmk:6ff-coefficients-presheaves} with
$\B = \Cat$
for
$K \odot (\C,\sal,\kilib)$
if and only if $d$ satisfies the condition (1) at the squares
$\mathrm{id}_{k} \times \sigma$
with $f \in \sal$ and
$u \times \mathrm{id}_{g}$
with $g \in \sal$, and the condition (2) at the squares
$\mathrm{id}_{k} \times \sigma$
with $f \in \kilib$ and
$u \times \mathrm{id}_{g}$
with $g \in \kilib$. At the squares
$\mathrm{id}_{k} \times \sigma$,
the conditions (1) and (2) for $d$ hold if and only if the conditions (1) and
(2) hold for the $d_{k}$. If the $d_{k}$ satisfy the conditions (1) and (2),
then the conditions (1) and (2) for $d$ at the squares
$u \times \mathrm{id}_{g}$
say that the left mates of the naturality squares of the $d_{u}$ at the
$g \in \sal$ are invertible, and that the right mates of the naturality squares
of the $d_{u}$ at the $g \in \kilib$ are invertible.

A pullback square
$\rho$ of
$K \times \C$
with $f$ in
$K^{\simeq} \times \kilib$
and $b$ in
$K^{\simeq} \times \sal$
is equivalent, in
$\func(\Delta^{1} \times \Delta^{1},K \times \C)$,
to some
$\mathrm{id}_{k} \times \sigma$
with $f \in \kilib$ and $b \in \sal$, as the components in $K$ of the four
edges of $\rho$ are equivalences. So $d$ satisfies the condition (3) for
$K \odot (\C,\sal,\kilib)$
if and only if $d$ satisfies the condition (3) at the squares
$\mathrm{id}_{k} \times \sigma$
with $f \in \kilib$ and $b \in \sal$, hence if and only if the $d_{k}$ satisfy
the condition (3).

So by \cref{rmk:6ff-coefficients-presheaves}, $d$ lies in the image of
$\iota_{K \times \C}$
if and only if the $d_{k}$ and the $d_{u}$ lie in the image of
$\iota_{\C}$. Every
morphism of
$K^{\simeq} \times \sal$
is a composite of an equivalence and of a morphism
$(\mathrm{id}_{k},g)$
with $g \in \sal$, and every morphism of
$K^{\simeq} \times \kilib$
is a composite of an equivalence and of a morphism
$(\mathrm{id}_{k},g)$
with $g \in \kilib$. So by \cref{rmk:6ff-coefficients-presheaves}, a
$1$-morphism $\gamma$ between objects of the image of
$\iota_{K \times \C}$
lies in the image of
$\iota_{K \times \C}$
if and only if the components
$c(\gamma)_{k}$
of $c(\gamma)$ lie in the image of $\iota_{\C}$.

The right adjoint
$(\iota_{\C})_{\natural}$
of
$(L_{\C})_{\natural}$
is a locally full inclusion. The image of
$(\iota_{\C})_{\natural}$
consists of the functors
$K\opcat \to \D(\C)$
sending the objects and the morphisms of $K\opcat$ into the image of
$\iota_{\C}$, and of the natural transformations between
these functors whose components lie in the image of $\iota_{\C}$
(\cref{lem:fun-locally-full}). So the equivalence $c$ sends the image of the
locally full inclusion
$\iota_{K \times \C}$
onto the image of
$(\iota_{\C})_{\natural}$,
and $c$ restricts to an equivalence
$c'\colon \twoFFcat(K \times \C) \to \func(K\opcat,\twoFFcat(\C))$
with
$(\iota_{\C})_{\natural}c' \simeq c\,\iota_{K \times \C}$
(\cref{lem:locally-full-sub}). Passing to left adjoints gives
$c'L_{K \times \C} \simeq (L_{\C})_{\natural}c$.

Let
$\varepsilon\colon K \odot \twoFFcat(\C) \to \func(K\opcat,\twoFFcat(\C))$
be the equivalence of \cref{lem:presentable-presheaves}(1). Let $e$ be the
composite of $c'$ and
$\varepsilon^{-1}$.
As an equivalence, $e$ preserves tensors and small colimits, so $e$ is a
$1$-morphism of $\tprl$ (\cref{lem:presentable-ahm}). By
\eqref{eq:presentable-currying} for
$K' = \C$
and
$F = L_{\C}$,
$eL_{K \times \C} \simeq \varepsilon^{-1}(L_{\C})_{\natural}c \simeq
(K \odot L_{\C})\tau$.
\end{proof}

\begin{proof}[Proof of \cref{thm:6ff-functoriality-linear}]
\prooflabel{thm:6ff-functoriality-linear}%
Let $G$ and $\mathcal{M}$ be as in the proof of
\cref{thm:6ff-functoriality}. By \cref{lem:6ff-gs-tensor}(2) and
\cref{lem:presentable-psh-monoidal}, $G$ refines to a symmetric monoidal
functor whose composite with
$K \mapsto (K,K^{\simeq},K^{\simeq})$
is equivalent to $\PSh(-,\Cat)$ as a symmetric monoidal functor.
So $G$ refines to a $\Cat$-linear functor
(\cref{rmk:presentable-closed}), with the equivalences
$\D(K \times \C) \simeq K \odot \D(\C)$
of \cref{lem:presentable-psh-monoidal}. Let $\mathcal{Q}$ be the pullback of
$\mathrm{ev}_{0}\colon \func(\Delta^{1},\tprl) \to \tprl$
along $G$. Limits of $\Cat$-modules are computed on underlying
$\infty$-categories \cite[Cor.~4.2.3.3]{ha}, so $\mathcal{Q}$ is a
$\Cat$-module with $\Cat$-linear projections, and
$K \odot -$
sends an object
$((\C,\sal,\kilib),F)$
of $\mathcal{Q}$, for a $1$-morphism
$F\colon \D(\C) \to \mathcal{Y}$
of $\tprl$, to
$K \odot (\C,\sal,\kilib)$
with the composite of
$\D(K \times \C) \simeq K \odot \D(\C)$
and
$K \odot F$.
By \cref{lem:6ff-tensor-localization}, it sends
$((\C,\sal,\kilib),L_{\C})$
to an object equivalent to
$(K \odot (\C,\sal,\kilib),L_{K \times \C})$.
So the full subcategory $\mathcal{M}$ of $\mathcal{Q}$ is stable under the
action of $\Cat$, hence a $\Cat$-module with a $\Cat$-linear inclusion
\cite[Prop.~2.2.1.1]{ha}. The projection
$\mathcal{M} \to \GS$
is then a $\Cat$-linear functor and, by the proof of
\cref{thm:6ff-functoriality}, an equivalence of $\infty$-categories, hence an
equivalence of $\Cat$-modules \cite[Cor.~4.2.3.2]{ha}. An inverse,
followed by the projection to
$\func(\Delta^{1},\tprl)$,
refines the functor of \cref{thm:6ff-functoriality}, and its composite with
the evaluation at $0$ is equivalent to $G$ as a $\Cat$-linear functor.
\end{proof}

\begin{proof}[Proof of \cref{cor:6ff-restriction-adjoint}]
Let
$\twoFFcat(\varphi)^{R}$
be a right adjoint of
$\twoFFcat(\varphi)$
(\cref{prop:presentable}(2)). Passing to right adjoints in
$\twoFFcat(\varphi)L_{\C'} \simeq L_{\C}\Lan_{\varphi}$
gives
\begin{equation*}
\iota_{\C'}\twoFFcat(\varphi)^{R} \simeq (\varphi\opcat)^{\natural}\iota_{\C}
\ .
\end{equation*}
So
$(\varphi\opcat)^{\natural}\iota_{\C}$
factors through the locally full inclusion $\iota_{\C'}$, i.e.\
$(\varphi\opcat)^{\natural}$
sends the image of $\iota_{\C}$ into the image of $\iota_{\C'}$, and the
induced functor is equivalent to
$\twoFFcat(\varphi)^{R}$
(\cref{lem:locally-full-sub}).
\end{proof}

Finally we discuss the functoriality of \twoFF{}s with coefficients.

\begin{cor}[coefficients]
\label{cor:6ff-functoriality-coefficients}
Let $\B$ be an object of $\tprl$. For a geometric setup $(\C,\sal,\kilib)$ let
$\D_{\B}(\C) := \func(\C\opcat,\B) \simeq \D(\C) \otimes \B$,
let
$L^{\B}_{\C} = L_{\C} \otimes \B\colon \D_{\B}(\C) \to \twoFFcat^{\B}(\C)$
be the two-dimensional localization (\cref{prop:6ff-coefficients}), and let
$\iota^{\B}_{\C}$
be the right adjoint of $L^{\B}_{\C}$, a locally full inclusion. Let
$\varphi\colon (\C',\sal',\kilib') \to (\C,\sal,\kilib)$
be a $1$-morphism of geometric setups.
\begin{enumerate}
\item The restriction
$(\varphi\opcat)^{\natural}\colon \D_{\B}(\C) \to \D_{\B}(\C')$
has a left adjoint, again written $\Lan_{\varphi}$. Under the equivalences
$\D_{\B}(\C') \simeq \D(\C') \otimes \B$
and
$\D_{\B}(\C) \simeq \D(\C) \otimes \B$,
this left adjoint is equivalent to
$\Lan_{\varphi} \otimes \B$,
so this left adjoint is a $1$-morphism of $\tprl$. On underlying
$\infty$-categories, this left adjoint is equivalent to the left Kan extension
along $\varphi\opcat$. Moreover
$\Lan_{\varphi}(h_{T} \odot R) \simeq h_{\varphi(T)} \odot R$
naturally in
$T \in \C'$
and
$R \in \B$.
\item The composite of the functor of \cref{thm:6ff-functoriality} with
$- \otimes \B\colon \tprl \to \tprl$
is a functor
\begin{equation*}
\ucat\GS \longrightarrow \func(\Delta^{1},\tprl) \ , \qquad
(\C,\sal,\kilib) \mapsto \bigl(L^{\B}_{\C}\colon \D_{\B}(\C) \to
\twoFFcat^{\B}(\C)\bigr) \ ,
\end{equation*}
whose value at $\varphi$ is an equivalence
$\twoFFcat^{\B}(\varphi)L^{\B}_{\C'} \simeq L^{\B}_{\C}\Lan_{\varphi}$
with
$\twoFFcat^{\B}(\varphi) := \twoFFcat(\varphi) \otimes \B$.
This functor refines to a $\Cat$-linear functor
$\GS \to \func(\Delta^{1},\tprl)$,
the composite of the $\Cat$-linear functor of
\cref{thm:6ff-functoriality-linear} with
$- \otimes \B$,
hence to a functor of $(\infty,2)$-categories
$\Delta^{1} \times \GS \to \widehat{\twoCat}$
(\cref{lem:presentable-two-category}(2)).
\item The restriction
$(\varphi\opcat)^{\natural}$
is a $1$-morphism of $\tprl$ as well. Let
$\twoFFcat^{\B}(\varphi)^{R}\colon \twoFFcat^{\B}(\C) \to
\twoFFcat^{\B}(\C')$
be the right adjoint of
$\twoFFcat^{\B}(\varphi)$.
Passing to right adjoints in the equivalence
$\twoFFcat^{\B}(\varphi)L^{\B}_{\C'} \simeq L^{\B}_{\C}\Lan_{\varphi}$
of (2) gives a commutative square
\begin{equation*}
\iota^{\B}_{\C'}\twoFFcat^{\B}(\varphi)^{R} \simeq
(\varphi\opcat)^{\natural}\iota^{\B}_{\C} \ .
\end{equation*}
So the restriction
$(\varphi\opcat)^{\natural}$
sends the image of $\iota^{\B}_{\C}$ into the image of
$\iota^{\B}_{\C'}$.
\end{enumerate}
\end{cor}

\begin{proof}
(1) Under the equivalences
$\D_{\B}(\C) \simeq \D(\C) \otimes \B$
and
$\D_{\B}(\C') \simeq \D(\C') \otimes \B$,
the $1$-morphism
$\Lan_{\varphi} \otimes \B$
of $\tprl$ sends
$h_{T} \odot R$
to
$h_{\varphi(T)} \odot R$
naturally in $T$ and $R$, and the right adjoint of
$\Lan_{\varphi} \otimes \B$
is equivalent to
$(\varphi\opcat)^{\natural}$
(\cref{lem:presentable-presheaves}(3)). An adjunction between functors of
$(\infty,2)$-categories gives one on underlying $\infty$-categories
\cite[Prop.~2.1.5 and the remark after it]{abellanhaugsengmartini2026free},
and on underlying $\infty$-categories the left adjoint of
$(\varphi\opcat)^{\natural}$
is equivalent to the left Kan extension along $\varphi\opcat$
\cite[Prop.~4.3.3.7]{htt}.

(2) The composite is a functor, as
$- \otimes \B$
is a functor on $\tprl$, and its value at $(\C,\sal,\kilib)$ is
$L_{\C} \otimes \B = L^{\B}_{\C}$
(\cref{def:6ff-2ff-coefficients}). The functor
$- \otimes \B$
is the endomorphism of the free $\tprl$-module $\tprl$ that corresponds to
$\B$ \cite[Cor.~4.2.4.8]{ha}, so it is linear over $\tprl$, hence over $\Cat$,
and the composite refines to a $\Cat$-linear functor by
\cref{thm:6ff-functoriality-linear}. The value at $\varphi$ is an equivalence
$\twoFFcat^{\B}(\varphi)L^{\B}_{\C'} \simeq L^{\B}_{\C}(\Lan_{\varphi}
\otimes \B)$,
and
$\Lan_{\varphi} \otimes \B$
is equivalent to $\Lan_{\varphi}$ by (1).

(3) The restriction preserves tensors and small colimits, which are computed
pointwise (\cref{prop:models-weighted-limits}(2)), so the restriction is a
$1$-morphism of $\tprl$ (\cref{lem:presentable-ahm}). The rest follows from
(2) by passing to right adjoints, as in the proof of
\cref{cor:6ff-restriction-adjoint}, as
$\iota^{\B}_{\C'}$
is a locally full inclusion (\cref{prop:6ff-coefficients}).
\end{proof}

%% file: 6ff-05-tensor.tex
\subsection{Tensor products, \threeFF{}s and six-functor formalisms}
\label{subsec:6ff-3ff}

In this subsection, $\C$ has finite products, with terminal object
$\mathrm{pt}$, and $(\B,\otimes)$ is a commutative algebra of $\tprl$, with
unit $\mathbb{1}$. The main cases are $\Cat$, with the cartesian product, and
$\prk$, with the Lurie tensor product (\cref{lem:prk-monoidal}), whose units
are $\mathrm{pt}$ and $\Spc$. The tensor product
$\otimes\colon \B \times \B \to \B$
refines to a functor of $(\infty,2)$-categories
(\cref{lem:presentable-monoidal}).
Let $ F _{\B} $ be the unit map $ \Cat \to \B $, so that
\begin{equation*}
\Hom_{\B}(F_{\B}(K),R) \simeq \func(K,\Hom_{\B}(\mathbb{1},R))
\end{equation*}
naturally in $K$ and $R$.
For $\Cat$,
$F_{\B} \simeq \mathrm{id}$.
For $\prk$, $ F _{\B} $ can be taken to be the presheaf category functor
$K \mapsto \func(K\opcat,\Spc)$,
and
$\Hom_{\B}(\mathbb{1},R) \simeq R^{\kappa}$
(\cref{lem:prk}(1)).

For
$X \in \C$
let
$h^{\B}_{X} := F_{\B}h_{X}$,
so that
\begin{equation*}
\Hom_{\D_{\B}}(h^{\B}_{X},d) \simeq \Hom_{\B}(\mathbb{1},d(X))
\end{equation*}
naturally in $X$ and
$d \in \D_{\B}$.
For
$R \in \B$
let
$\underline{R} \in \D_{\B}$
be the constant functor with value $R$.

When $ \B = \Cat $,
we omit $\B$ from the notation, and for
$\B = \prk$
we write $\prs$ in place of $\B$, as in \cref{ex:6ff-2ff-pr}.
For
$d \in \D_{\B}$
and a morphism $f$ of $\C$, we write
$f^{*} := d(f)$,
and $f_{\sharp}$, $f_{*}$ for its adjoints in $\B$, when they exist.

Let
\begin{equation}
\label{eq:6ff-tensor-base-change}
(\D_{\B},\otimes) := (\D,\times) \otimes (\B,\otimes)
\end{equation}
be the base change of $ \D $ along $ F _{\B} $, a
commutative algebra of $\tprl$ with underlying object
$\D \otimes \B \simeq \D_{\B}$.
We denote
$ \odot\colon \D \times \B \to \D _{\B} $
the
bilinear multiplication.
Then
$(G \odot R) \otimes (G' \odot R') \simeq (G \times G') \odot (R \otimes R')$
naturally in
$G, G' \in \D$
and
$R, R' \in \B$,
and $(\D_{\B},\otimes)$ has the unit
$h_{\mathrm{pt}} \odot \mathbb{1}$.
In particular, as $h$ preserves products,
\begin{equation}
\label{eq:6ff-tensor-generators}
(h_{X} \odot R) \otimes (h_{Y} \odot R') \simeq h_{X \times Y} \odot (R
\otimes R')
\end{equation}
naturally in
$X, Y \in \C$
and
$R, R' \in \B$.
As $F_{\B}$ is $\Cat$-linear and sends $\mathrm{pt}$ to $\mathbb{1}$,
$G \odot \mathbb{1} \simeq F_{\B}G$
naturally in
$G \in \D$.
So
$h_{\mathrm{pt}} \odot \mathbb{1} \simeq h^{\B}_{\mathrm{pt}}$
and
$h^{\B}_{X} \otimes h^{\B}_{Y} \simeq h^{\B}_{X \times Y}$.
As
$h_{\mathrm{pt}} \odot R \simeq \underline{R}$,
also
$h_{T} \odot R \simeq (h_{T} \odot \mathbb{1}) \otimes (h_{\mathrm{pt}} \odot
R) \simeq h^{\B}_{T} \otimes \underline{R}$
naturally in
$T \in \C$
and
$R \in \B$.

\begin{prop}
\label{prop:6ff-compatible}
The classes
$(J_{\sal},K_{\kilib},Q)$
are compatible with the cartesian product of $\D$
(\cref{def:hybrid-compatible}).
\end{prop}

We will prove \proofref{prop:6ff-compatible} after
\cref{lem:6ff-internal-hom}.

\begin{cor}
\label{cor:6ff-circledast}
The classes
$(J^{\B}_{\sal},K^{\B}_{\kilib},Q^{\B})$
of \cref{prop:6ff-coefficients} are compatible with the tensor product
$\otimes$ of $\D_{\B}$. The symmetric monoidal structure $\circledast$ that
$\twoFFcat^{\B}(\C)$ inherits, for which $L^{\B}$ refines to a symmetric
monoidal functor (\cref{thm:hybrid-monoidal}), satisfies
\begin{equation*}
(\twoFFcat^{\B}(\C),\circledast) \simeq (\twoFFcat(\C),\circledast) \otimes
(\B,\otimes)
\end{equation*}
as commutative algebras of $\tprl$ under $(\D_{\B},\otimes)$.

It has the unit
$L^{\B}h^{\B}_{\mathrm{pt}}$
and
$L^{\B}(z \otimes z') \simeq L^{\B}z \circledast L^{\B}z'$
naturally in
$z, z' \in \D_{\B}$;
in particular
$L^{\B}h^{\B}_{X} \circledast L^{\B}h^{\B}_{Y} \simeq L^{\B}h^{\B}_{X \times
Y}$.

For objects $F$, $G$ and $H$ of $\twoFFcat^{\B}(\C)$, precomposition with
$\varepsilon_{F} \circledast \varepsilon_{G}$,
for the counit $\varepsilon$ of
$L^{\B} \dashv \iota^{\B}$,
is a fully faithful functor
\begin{equation*}
\Hom_{\twoFFcat^{\B}(\C)}(F \circledast G,H) \longrightarrow
\Hom_{\twoFFcat^{\B}(\C)}(L^{\B}\iota^{\B}F \circledast
L^{\B}\iota^{\B}G,H) \simeq
\Hom_{\D_{\B}}(\iota^{\B}F \otimes \iota^{\B}G,\iota^{\B}H) \ ,
\end{equation*}
whose image consists of the \emph{bilinear} $1$-morphisms, i.e.\ those whose
right adjoints
$\iota^{\B}F \to [\iota^{\B}G,\iota^{\B}H]$
and
$\iota^{\B}G \to [\iota^{\B}F,\iota^{\B}H]$
lie in the image of $\iota^{\B}$.
\end{cor}

\begin{proof}
By \cref{prop:6ff-compatible} and \cref{thm:hybrid-monoidal}, $L$ refines to
a $1$-morphism
$(\D,\times) \to (\twoFFcat(\C),\circledast)$
of $\mathrm{CAlg}(\tprl)$. Its tensor product with $(\B,\otimes)$ is a
$1$-morphism of $\mathrm{CAlg}(\tprl)$ out of $(\D_{\B},\otimes)$
\eqref{eq:6ff-tensor-base-change}, whose underlying $1$-morphism is $L^{\B}$
(\cref{def:6ff-2ff-coefficients}). So $L^{\B}$, the two-dimensional
localization at the essentially small classes
$(J^{\B}_{\sal},K^{\B}_{\kilib},Q^{\B})$
(\cref{prop:6ff-coefficients}), refines to a symmetric monoidal functor.
Hence these classes are compatible with $\otimes$, and the refinement is the
one of \cref{thm:hybrid-monoidal}, by the uniqueness there. The rest holds by
\cref{rmk:hybrid-circledast} and \cref{lem:hybrid-multilinear} for
$n = 2$.
\end{proof}

\begin{defi}
\label{def:6ff-3ff}
A \emph{\threeFF{} with coefficients in $\B$} on $\C$ is a commutative algebra
in
$(\twoFFcat^{\B}(\C),\circledast)$,
and a \emph{$1$-morphism} of these is a morphism of commutative algebras. Let
$\threeFFcat^{\B}(\C) := \mathrm{CAlg}(\twoFFcat^{\B}(\C),\circledast)$
be their $(\infty,2)$-category (\cref{def:calg}), with underlying
$\infty$-category
$\mathrm{CAlg}(\ucat\twoFFcat^{\B}(\C),\circledast)$
(\cref{lem:calg}(1)). A \emph{\threeFF{}} on $\C$ is a \threeFF{} with
coefficients in $\Cat$, i.e.\ a commutative algebra in
$(\twoFFcat(\C),\circledast)$,
and a \emph{$1$-morphism of \threeFF{}s} is a morphism of commutative
algebras; they form
$\threeFFcat(\C)$.
\end{defi}

\begin{defi}
\label{def:6ff-6ff}
A \emph{six-functor formalism} on $\C$ is a \threeFF{} with coefficients in
$\prk$, i.e.\ a commutative algebra in
$(\twoFFcat^{\prs}(\C),\circledast)$,
and a \emph{$1$-morphism of six-functor formalisms} is a morphism of commutative
algebras. They form the $(\infty,2)$-category
$\sixFFcat(\C) := \threeFFcat^{\prs}(\C) =
\mathrm{CAlg}(\twoFFcat^{\prs}(\C),\circledast)$.
\end{defi}

By \cref{cor:6ff-circledast} and \cref{rmk:hybrid-circledast}, the inclusion
$\iota^{\B}\colon \twoFFcat^{\B}(\C) \to \D_{\B}$
has a lax symmetric monoidal refinement,
which induces a forgetful functor
\begin{equation*}
\mathrm{CAlg}(\iota^{\B})\colon
\threeFFcat^{\B}(\C) \to \mathrm{CAlg}(\D_{\B},\otimes) \simeq
\func(\C\opcat,\mathrm{CAlg}(\B)) \ ,
\end{equation*}
with the equivalence of $(\infty,2)$-categories of
\cref{lem:presheaves-calg}.
By \cref{cor:hybrid-calg},
$\mathrm{CAlg}(\iota^{\B})$
is a locally full
inclusion of $(\infty,2)$-categories. Its image consists of the commutative
algebras whose underlying objects of $\D_{\B}$ lie in the image of
$\iota^{\B}$ and whose multiplications satisfy an additional
multilinear condition, and of the $1$-morphisms whose underlying
$1$-morphisms of $\D_{\B}$ lie in the image of $\iota^{\B}$.
So
$\mathrm{CAlg}(\iota^{\B})$
identifies \threeFF{}s with presheaves of
symmetric monoidal $\infty$-categories,
and six-functor formalisms with presheaves of
presentably symmetric monoidal $\infty$-categories, subject to conditions.
We will see that the multilinear condition translates to the projection
formulas of the literature (\cref{cor:6ff-3ff}). The
name \threeFF{} follows Scholze, and a comparison will be proved in
\cref{thm:6ff-scholze}.

Now we prove \cref{prop:6ff-compatible}.
For
$x \in \D$
and
$T \in \C$,
let
$\expo{x}{T} := [h_{T},x]$
be the internal hom of \eqref{eq:hybrid-internal-hom}, so that
\begin{equation}
\label{eq:6ff-exponential-hom}
\Hom_{\D}(y \times h_{T},x) \simeq \Hom_{\D}(y,\expo{x}{T})
\end{equation}
naturally in $y$, $T$ and $x$. The $\expo{x}{T}$ form a functor
$\expo{x}{(-)}\colon \C\opcat \to \D$,
which is natural in $x$. For
$f\colon T \to T'$
in $\C$, we write
$\expo{x}{f}\colon \expo{x}{T'} \to \expo{x}{T}$
for the value of $\expo{x}{(-)}$ at $f$. For
$U \in \C$,
\begin{equation}
\label{eq:6ff-exponential}
\expo{x}{T}(U) \simeq \Hom_{\D}(h_{U},\expo{x}{T}) \simeq \Hom_{\D}(h_{U} \times
h_{T},x) \simeq \Hom_{\D}(h_{T \times U},x) \simeq x(T \times U)
\end{equation}
naturally in $T$, $U$ and $x$, by the Yoneda lemma (\cref{lem:yoneda}(2)) for
$h_{U}$ and $\expo{x}{T}$, by \eqref{eq:6ff-exponential-hom} for
$y = h_{U}$,
as $h$ preserves products, and by the Yoneda lemma for
$h_{T \times U}$
and $x$. So
$\expo{x}{T} \simeq x(T \times -)$
and
$\expo{x}{f} \simeq x(f \times \mathrm{id}_{-})$.

We also observe that
products of morphisms in $\sal$ lie in $\sal$, as they are compositions of
base changes; and likewise for $\kilib$.

\begin{lem}
\label{lem:6ff-internal-hom}
\leavevmode
\begin{enumerate}
\item For
$z, x \in \D$,
the internal hom of \eqref{eq:hybrid-internal-hom} satisfies
\begin{equation*}
[z,x](T) \simeq \Hom_{\D}(z,\expo{x}{T})
\end{equation*}
naturally in
$T \in \C$,
$z$ and $x$. In particular
$[z,x](f) \simeq (\expo{x}{f})_{\natural}$
for every morphism $f$ of $\C$.
\item Let $x \in \D$ lie in the image of $\iota$. For
$f\colon T \to T'$
in $\sal$, resp.\ $\kilib$, the $1$-morphism $\expo{x}{f}$ has a left, resp.\
right, adjoint in $\D$, with components
$(f \times \mathrm{id}_{U})_{\sharp}$,
resp.\
$(f \times \mathrm{id}_{U})_{*}$.
For a pullback square $\sigma$ as in \eqref{eq:6ff-pullback}, the left mate
of the square $\expo{x}{\sigma}$ of the $1$-morphisms
$\expo{x}{a}$, $\expo{x}{b}$, $\expo{x}{f}$, $\expo{x}{f'}$
is invertible if
$f \in \sal$,
its right mate, drawn as in \eqref{eq:6ff-square-kilib}, if
$f \in \kilib$,
and its \dBC{} map if moreover $b \in \sal$.
\end{enumerate}
\end{lem}

\begin{proof}
(1) By the Yoneda lemma (\cref{lem:yoneda}(2)) for $h_{T}$ and $[z,x]$,
by \eqref{eq:hybrid-internal-hom} for
$y = h_{T}$,
by the symmetry of the cartesian product,
and by \eqref{eq:6ff-exponential-hom} for
$y = z$,
\begin{equation*}
[z,x](T) \simeq \Hom_{\D}(h_{T},[z,x]) \simeq \Hom_{\D}(h_{T} \times z,x) \simeq
\Hom_{\D}(z \times h_{T},x) \simeq \Hom_{\D}(z,\expo{x}{T})
\end{equation*}
naturally in $T$, $z$ and $x$.

(2) By \eqref{eq:6ff-exponential}, $\expo{x}{(-)}$ is equivalent to the
functor
$T \mapsto x(T \times -)$.
For
$f\colon T \to T'$
in $\sal$ and $ U\in \C $, the components
$(f \times \mathrm{id}_{U})^{*}$
of
$\expo{x}{f}\colon x (T'\times -) \to x (T\times -)$
at $ U $
have left adjoints, as
$f \times \mathrm{id}_{U} \in \sal$,
and the naturality square of $\expo{x}{f}$ at
$g\colon U \to U'$
is the square \eqref{eq:6ff-square} of $x$ at the pullback square
\begin{equation*}
\begin{tikzcd}
T\times U \arrow[r, "\mathrm{id}_{T}\times g"]
\arrow[d, "f\times \mathrm{id}_{U}"]
&T\times U' \arrow[d, "f\times \mathrm{id}_{U'}"] \\
T'\times U \arrow[r, "\mathrm{id}_{T'}\times g"]
&T'\times U'
\end{tikzcd}
\end{equation*}
which is left Beck--Chevalley (\cref{rmk:6ff-presheaves}(1)). So
$\expo{x}{f}$ is a right adjoint in $\D$
(\cref{lem:pointwise-adjunction}(1) and $(-)^{\mathrm{co}}$), and its left
adjoint has the components
$(f \times \mathrm{id}_{U})_{\sharp}$,
as evaluation at $U$ preserves adjunctions.
Likewise $\expo{x}{f}$ is a left adjoint
for $f \in \kilib$.

The square
$\expo{x}{\sigma}$
has as component at $ U $ the square \eqref{eq:6ff-square} of $x$
at the pullback square
$\sigma \times U$.
As evaluation at $U$ preserves mates and \dBC{} maps, and invertibility in
$\D$ is tested on components, the claim on $\expo{x}{\sigma}$ follows from
\cref{rmk:6ff-presheaves}.
\end{proof}

\begin{proof}[Proof of \cref{prop:6ff-compatible}]
\prooflabel{prop:6ff-compatible}%
For
$z, y \in \D$,
\cref{lem:6ff-internal-hom}(1) gives an equivalence
\begin{equation*}
[z,y] \simeq \Hom_{\D}(z,\expo{y}{(-)})
\end{equation*}
of functors
$\C\opcat \to \Cat$,
naturally in $z$ and $y$. We will deduce (C1)--(C3) from the equivalence
$[z,y] \simeq \Hom_{\D}(z,\expo{y}{(-)})$
and \cref{lem:6ff-internal-hom}(2).

Let $x \in \D$ lie in the image of $\iota$. Let
$z \in \D$.
Let
$f\colon X \to Y$
be a morphism of $\C$.

(C1) We show that $[z,x]$ lies in the image of $\iota$. Let
$\sigma = (a,b)\colon f' \to f$
be a pullback square as in \eqref{eq:6ff-pullback}. By the equivalence
$[z,x] \simeq \Hom_{\D}(z,\expo{x}{(-)})$,
the square \eqref{eq:6ff-square} of $[z,x]$ at $\sigma$ is equivalent to the
image under
$\Hom_{\D}(z,-)$
of the square $\expo{x}{\sigma}$ of \cref{lem:6ff-internal-hom}(2). The functor
$\Hom_{\D}(z,-)\colon \D \to \Cat$
of $(\infty,2)$-categories preserves adjunctions, mates and \dBC{} maps.
Suppose
$f \in \sal$.
Then the base change $f'$ of $f$ lies in $\sal$.
So $\expo{x}{f}$ and $\expo{x}{f'}$ have
left adjoints, and the left mate of $\expo{x}{\sigma}$ is invertible, by
\cref{lem:6ff-internal-hom}(2). Hence $[z,x](f)$ and $[z,x](f')$ have left
adjoints, and the square \eqref{eq:6ff-square} of $[z,x]$ at $\sigma$ is left
Beck--Chevalley. Dually, if
$f \in \kilib$,
then $[z,x](f)$ and $[z,x](f')$ have right adjoints, and the square
\eqref{eq:6ff-square-kilib} of $[z,x]$ at $\sigma$ is right Beck--Chevalley.
Suppose
$f \in \kilib$
and
$b \in \sal$.
Then the \dBC{} map of $\expo{x}{\sigma}$ is invertible, by
\cref{lem:6ff-internal-hom}(2). Hence the \dBC{} map
$b_{\sharp}f'_{*} \Rightarrow f_{*}a_{\sharp}$
of $[z,x]$ is invertible. So $[z,x]$ lies in the image of $\iota$, by
\cref{rmk:6ff-presheaves}.

(C2) Let
$u\colon z \to z'$
be a $1$-morphism of $\D$. We show that
$[u,x]\colon [z',x] \to [z,x]$
lies in the image of $\iota$. Let
$u^{\natural}\colon \Hom_{\D}(z',-) \to \Hom_{\D}(z,-)$
be the $1$-morphism of
$\func(\D,\Cat)$
induced by $u$. By the naturality in $z$ of the equivalence
$[z,x] \simeq \Hom_{\D}(z,\expo{x}{(-)})$,
the naturality square of $[u,x]$ at $f$ is equivalent to the naturality square
of $u^{\natural}$ at $\expo{x}{f}$. Suppose
$f \in \sal$.
By \cref{lem:6ff-internal-hom}(2), $\expo{x}{f}$ has a left adjoint
$(\expo{x}{f})^{L}$.
Let
$A\colon \Adj \to \D$
be the adjunction
$(\expo{x}{f})^{L} \dashv \expo{x}{f}$.
Precomposition with $A$ sends $u^{\natural}$ to a $1$-morphism
$A^{\natural}u^{\natural}$
of
$\func(\Adj,\Cat)$.
The image of
$A^{\natural}u^{\natural}$
under $\rho^{\natural}$ is equivalent to the naturality square of
$u^{\natural}$ at $\expo{x}{f}$. So the naturality square of $[u,x]$ at $f$ is
left
Beck--Chevalley, by \cref{lem:mates}(2). Dually, if
$f \in \kilib$,
the naturality square of $[u,x]$ at $f$ is right Beck--Chevalley, by
\cref{lem:mates}(1). As $[z,x]$ and $[z',x]$ lie in the image of $\iota$
by (C1), $[u,x]$ lies in the image of $\iota$, by
\cref{rmk:6ff-presheaves}.

(C3) Let
$g\colon x \to x'$
be a $1$-morphism of $\D$ in the image of $\iota$. We show that
$[z,g]\colon [z,x] \to [z,x']$
lies in the image of $\iota$. The construction of $\expo{x}{(-)}$ is
functorial in
$x$, so $g$ induces a $1$-morphism
$\expo{g}{(-)}\colon \expo{x}{(-)} \to \expo{x'}{(-)}$
of
$\func(\C\opcat,\D)$.
By the naturality in $y$ of the equivalence
$[z,y] \simeq \Hom_{\D}(z,\expo{y}{(-)})$,
the naturality square of $[z,g]$ at $f$ is equivalent to the image under
$\Hom_{\D}(z,-)$
of the naturality square
$(\expo{g}{Y},\expo{g}{X})\colon \expo{x}{f} \to \expo{x'}{f}$
of $\expo{g}{(-)}$ at $f$. Let
$U \in \C$.
Evaluation at $U$ sends
$(\expo{g}{Y},\expo{g}{X})$
to the naturality square of $g$ at
$f \times \mathrm{id}_{U}\colon X\times U \to Y\times U$.
Evaluation at $U$ preserves adjunctions and mates. Suppose
$f \in \sal$.
Then $\expo{x}{f}$ and $\expo{x'}{f}$ have left adjoints, by
\cref{lem:6ff-internal-hom}(2), and evaluation at $U$ sends the left mate of
$(\expo{g}{Y},\expo{g}{X})$
to the left mate of the naturality square of $g$ at
$f \times \mathrm{id}_{U}$.
The base change
$f \times \mathrm{id}_{U}$
of $f$ lies in $\sal$. So the left mate of the naturality square of $g$ at
$f \times \mathrm{id}_{U}$
is invertible, as $g$ lies in the image of $\iota$
(\cref{rmk:6ff-presheaves}(1)). As $U$ is arbitrary and invertibility in $\D$
is tested on components, the left mate of
$(\expo{g}{Y},\expo{g}{X})$
is invertible. As
$\Hom_{\D}(z,-)$
preserves mates, the naturality square of $[z,g]$ at $f$ is left
Beck--Chevalley. Dually, if
$f \in \kilib$,
the naturality square of $[z,g]$ at $f$ is right Beck--Chevalley.
As $[z,x]$ and $[z,x']$ lie in the image of $\iota$ by (C1), $[z,g]$ lies
in the image of $\iota$, by \cref{rmk:6ff-presheaves}.

(C4) Up to equivalence, the objects of $J_{\sal}$ are the $h_{m}$ for the
morphisms $m$ of $\sal$ (\cref{rmk:6ff-presheaves}(1)), and similarly the
objects of $K_{\kilib}$ are the $h_{n}$ for the morphisms $n$ of $\kilib$. Let
$m\colon V \to V'$
be a morphism of $\sal$. Let
$n\colon W \to W'$
be a morphism of $\kilib$. It suffices to show (C4) for
$w = h_{m}$
and
$w' = h_{n}$,
as (C4) is invariant under equivalences of $w$ and $w'$. As $h$ preserves
products, the commutative square
\begin{equation*}
h_{m} \times h_{n} := (h_{m} \times h_{W},h_{m} \times h_{W'})\colon h_{V}
\times h_{n} \to h_{V'} \times h_{n}
\end{equation*}
of (C4) is equivalent to $h_{\tau}$, for the pullback square
\begin{equation*}
\tau := (m \times \mathrm{id}_{W},m \times \mathrm{id}_{W'})\colon
\mathrm{id}_{V} \times n \to \mathrm{id}_{V'} \times n \ .
\end{equation*}
The base change
$\mathrm{id}_{V'} \times n$
of $n$ lies in $\kilib$, and the base change
$m \times \mathrm{id}_{W'}$
of $m$ lies in $\sal$. So $h_{\tau}$ lies in $Q$, and the local object $x$
satisfies (D) for $h_{\tau}$, i.e.\ the square
$\Hom_{\D}(h_{\tau},x)$
is \dBC{}. Hence the square
$\Hom_{\D}(h_{m} \times h_{n},x)$
of (C4) is \dBC{}.
\end{proof}

%% file: 6ff-06-slices.tex
\subsection{\twoFF{} of \twoFF{}s}
\label{subsec:6ff-slices}

In this subsection $(\C,\sal,\kilib)$ is a cancellative geometric setup, $\C$
has finite limits, with terminal object $\mathrm{pt}$, and $\B$ is an object
of $\tprl$, with the notation of \cref{rmk:6ff-coefficients-presheaves}. The
main cases are $\Cat$ and $\prk$.
We will show that
the $(\infty,2)$-categories of \twoFF{}s with coefficients in $\B$ on the
slices of $\C$ form a presheaf on $\C$ with values in $\tprl$. This presheaf
lies in the image of $\iota$, in a larger universe, for the
geometric setup $(\C,\C,E)$, for the wide subcategory $E$ generated by
$\sal$ and $\kilib$ (\cref{thm:6ff-2ff-of-2ffs}(1)).
So loosely speaking
$ X\mapsto \twoFFcat (\C _{/X}) $
is a \twoFF{},
with a universe enlargement for size reasons.
The slices have two functorialities, along the postcompositions
$\Sigma_{f}$ and along the pullbacks $f^{\times}$. The transition functors
$f^{*}$ of this presheaf are the functoriality of \twoFF{}s along the
$f^{\times}$, and the functoriality $f_{\sharp}$ of \twoFF{}s along the
$\Sigma_{f}$ is left adjoint to $f^{*}$
(\cref{def:6ff-slice-functors,prop:6ff-slice-adjunctions}). There are
equivalences
$f_{\sharp}L^{\B}_{X} \simeq L^{\B}_{Y}\presh{f}_{\sharp}$
and
$f^{*}L^{\B}_{Y} \simeq L^{\B}_{X}\presh{f}^{*}$
for the two-dimensional localizations $L^{\B}_{X}$ and $L^{\B}_{Y}$ and the
left Kan extensions $\presh{f}_{\sharp}$ and $\presh{f}^{*}$ of presheaves
along $\Sigma_{f}$ and along $f^{\times}$ (\cref{def:6ff-slice-functors}).
For
$f \in E$,
there is moreover a (non-canonical) equivalence
$f_{\sharp} \simeq f_{*}$
with the right adjoint $f_{*}$ of $f^{*}$.
If $\B$ lies in $\modcat{\Cat}{\prk}$, e.g.\ for $\Cat$ and $\prk$, the
underlying $\infty$-categories also form a presheaf with values in $\prk$,
which lies in the image of the inclusion $\iota^{\prs}$ of $(\C,\C,E)$
(\cref{thm:6ff-2ff-of-2ffs}(2)).

For $X \in \C$, the slice $\C_{/X}$ is small and has pullbacks, computed in
$\C$. Let $\sal_{X}$, $\kilib_{X}$ be the classes of its morphisms whose image
in $\C$ lies in $\sal$, resp.\ $\kilib$. They are closed under base change
and diagonals, as these are computed in $\C$, so
$(\C_{/X},\sal_{X},\kilib_{X})$
is a cancellative geometric setup.
Let
$\D_{\B,X} := \func((\C_{/X})\opcat,\B)$,
and let
$L^{\B}_{X}\colon \D_{\B,X} \to \twoFFcat^{\B}_{X} := \twoFFcat^{\B}(\C_{/X})$
be the two-dimensional localization, with right adjoint $\iota^{\B}_{X}$
(\cref{def:6ff-2ff-coefficients}, \cref{prop:6ff-coefficients}). The functor
$\iota^{\B}_{X}$ is a locally full inclusion, whose image is described by
the conditions of \cref{rmk:6ff-coefficients-presheaves} for
$(\C_{/X},\sal_{X},\kilib_{X})$.
We write $\iota^{\B}_{X}$ wherever an object or a $1$-morphism of
$\twoFFcat^{\B}_{X}$ is regarded as a presheaf or as a $1$-morphism of
presheaves. We omit $\B$ for
$\B = \Cat$
and write $\prs$ in place of $\B$ for
$\B = \prk$.
For $F \in \D_{\B,X}$ and a morphism $s$ of $\C_{/X}$ we
keep writing $s^{*} := F(s)$, and $s_{\sharp}$, $s_{*}$ for its adjoints. The
forgetful functor
$\C_{/\mathrm{pt}} \to \C$
is an equivalence \cite[Def.~1.2.12.3, Cor.~1.2.12.5]{htt} of geometric
setups, through which we identify $\C_{/\mathrm{pt}}$ with $\C$, and
$\D_{\B,\mathrm{pt}}$,
$\twoFFcat^{\B}_{\mathrm{pt}}$,
$L^{\B}_{\mathrm{pt}}$,
$\iota^{\B}_{\mathrm{pt}}$
with $\D_{\B}$, $\twoFFcat^{\B}(\C)$, $L^{\B}$, $\iota^{\B}$.
Let
$E \subset \C$
be the wide subcategory generated by
$\sal \cup \kilib$.

\begin{lem}
\label{lem:6ff-E}
$E$ is closed under base change, so $(\C,\C,E)$ is a geometric setup.
\end{lem}

\begin{proof}
Base change preserves composites, by the pasting lemma for pullbacks, so $E$
is closed under base change, as $\sal$ and $\kilib$ are.
\end{proof}

For
$f\colon X \to Y$
in $\C$, postcomposition
$\Sigma_{f}\colon \C_{/X} \to \C_{/Y}$
is left adjoint to the pullback
$f^{\times}\colon \C_{/Y} \to \C_{/X}$,
$S \mapsto S \times_{Y} X$.
Both functors preserve pullback squares, $\Sigma_{f}$ as pullbacks in the
slices are computed in $\C$ and $f^{\times}$ as a right adjoint. Both preserve
the classes, so both are $1$-morphisms of geometric setups.

For
$f\colon X \to Y$
in $\C$, the unit of
$\Sigma_{f} \dashv f^{\times}$
at
$t\colon T \to X$
is the graph
$\Gamma_{T} := (\mathrm{id}_{T},t)\colon T \to T \times_{Y} X$,
the base change of $\Delta_{f}$ along
$t \times_{Y} \mathrm{id}_{X}$,
and the counit at
$s\colon S \to Y$
is the projection
$\mathrm{pr}_{S}\colon S \times_{Y} X \to S$,
the base change of $f$ along $s$.

\begin{lem}
\label{lem:6ff-slices-gs}
\leavevmode
\begin{enumerate}
\item The geometric setups
$(\C_{/X},\sal_{X},\kilib_{X})$
and the $1$-morphisms $\Sigma_{f}$ form a functor
$\C \to \GS$,
and the same geometric setups and the $1$-morphisms $f^{\times}$ form a
functor
$\C\opcat \to \GS$.
\item For
$f\colon X \to Y$
in $\C$, the naturality squares
\begin{equation}
\label{eq:6ff-slice-squares}
\begin{tikzcd}
S \times_{Y} X \ar[r, "\mathrm{pr}_{S}"] \ar[d, "g \times_{Y} X"'] & S \ar[d,
"g"] \\
S' \times_{Y} X \ar[r, "\mathrm{pr}_{S'}"'] & S'
\end{tikzcd}
\qquad
\begin{tikzcd}
T \ar[r, "\Gamma_{T}"] \ar[d, "g"'] & T \times_{Y} X \ar[d, "g \times_{Y} X"]
\\
T' \ar[r, "\Gamma_{T'}"'] & T' \times_{Y} X
\end{tikzcd}
\end{equation}
of $\mathrm{pr}$ and $\Gamma$ at all morphisms
$g\colon S \to S'$
of $\C_{/Y}$, resp.\
$g\colon T \to T'$
of $\C_{/X}$, are pullback squares. So there is an adjunction
$\Sigma_{f} \dashv f^{\times}$
in $\GS$ with unit $\Gamma$ and counit $\mathrm{pr}$.
\item For a pullback square \eqref{eq:6ff-pullback} in $\C$, the left mate
$\Sigma_{a}f'^{\times} \Rightarrow f^{\times}\Sigma_{b}$
of the commutative square
$f'^{\times}b^{\times} \simeq a^{\times}f^{\times}$
of the functor of (1), drawn with $b^{\times}$ and $a^{\times}$ horizontal,
with respect to
$\Sigma_{b} \dashv b^{\times}$
and
$\Sigma_{a} \dashv a^{\times}$
is invertible.
\end{enumerate}
\end{lem}

\begin{proof}
(1) The functor
$\C \to \Cat$,
$X \mapsto \C_{/X}$,
$f \mapsto \Sigma_{f}$,
is the straightening of the cartesian fibration
\begin{equation*}
\mathrm{ev}_{0}\colon \func(\Delta^{1},\C\opcat) \longrightarrow \C\opcat
\end{equation*}
\cite[Cor.~2.4.7.12]{htt}, followed by $(-)\opcat$. With the classes
$\sal_{X}$ and $\kilib_{X}$, its values are geometric setups and its
transition functors are $1$-morphisms of geometric setups, so it lifts to
$\ucat\GS$ (\cref{lem:6ff-gs-lift}). The evaluation
$\mathrm{ev}_{1}\colon \func(\Delta^{1},\C) \to \C$
is a cartesian fibration, as $\C$ has pullbacks \cite[Lemma~6.1.1.1]{htt},
with the slices as fibres. Its straightening is a functor
$\C\opcat \to \Cat$,
$X \mapsto \C_{/X}$,
$f \mapsto f^{\times}$.
The $f^{\times}$ are $1$-morphisms of geometric setups, so this functor lifts
to $\ucat\GS$ as well.

(2) The first square is a pullback square as
$S \times_{Y} X \simeq S \times_{S'} (S' \times_{Y} X)$,
and the second as its composite with the base change square of $g$ along
$\mathrm{pr}_{T'}\colon T' \times_{Y} X \to T'$
is the identity square of $g$. So $\Gamma$ and $\mathrm{pr}$ are $2$-morphisms
of $\GS$, and the triangle identities of
$\Sigma_{f} \dashv f^{\times}$
in $\Cat$ are triangle identities in $\GS$, as the hom-$\infty$-categories of
$\GS$ are subcategories of those of $\Cat$ (\cref{lem:6ff-gs}). So
\cref{thm:adj-lifting}(3) applies.

(3) The component of the mate at
$T' \to Y'$
is the composite of the base change
$T' \times_{Y'} X' \to (T' \times_{Y} Y') \times_{Y'} X'$
of the graph of $T' \to Y'$ with the projection
$(T' \times_{Y} Y') \times_{Y'} X' \simeq (T' \times_{Y} X) \times_{X} X'
\to T' \times_{Y} X$,
so it is the canonical map
$T' \times_{Y'} X' \to T' \times_{Y} X$,
which is invertible as
$X' \simeq Y' \times_{Y} X$.
An invertible natural transformation is cartesian, so the mate is invertible
in $\GS$.
\end{proof}

\begin{defi}
\label{def:6ff-slice-functors}
Let
$f\colon X \to Y$
be a morphism of $\C$. On presheaves, let
\begin{equation*}
\presh{f}_{\sharp} := \Lan_{\Sigma_{f}}\colon \D_{\B,X} \to \D_{\B,Y}
\qquad \text{and} \qquad
\presh{f}^{*} := \Lan_{f^{\times}}\colon \D_{\B,Y} \to \D_{\B,X}
\end{equation*}
be the left Kan extensions (\cref{cor:6ff-functoriality-coefficients}(1)). Let
$\presh{f}_{*} := ((f^{\times})\opcat)^{\natural}\colon \D_{\B,X} \to
\D_{\B,Y}$
be the restriction along $f^{\times}$, the right adjoint of
$\presh{f}^{*}$, so
$(\presh{f}_{*}F)(S) = F(S \times_{Y} X)$
for
$F \in \D_{\B,X}$.
By the cartesian closedness of $\twoCat$,
$\func((-)\opcat,\B)$
refines to a functor of $(\infty,2)$-categories reversing $1$- and
$2$-morphisms. So
$\func((-)\opcat,\B)$
takes
$\Sigma_{f} \dashv f^{\times}$
to an adjunction
$(\Sigma_{f}\opcat)^{\natural} \dashv \presh{f}_{*}$
with unit and counit the restrictions along the counit and the unit of
$\Sigma_{f} \dashv f^{\times}$.
By the uniqueness of left adjoints,
$\presh{f}^{*} \simeq (\Sigma_{f}\opcat)^{\natural}$
compatibly with the units and the counits. So
$\presh{f}_{\sharp} \dashv \presh{f}^{*}$,
$(\presh{f}^{*}H)(T) \simeq H(\Sigma_{f}T)$
for
$H \in \D_{\B,Y}$,
and the unit
$\nu\colon \mathrm{id} \Rightarrow \presh{f}_{*}\presh{f}^{*}$
and the counit
$\kappa\colon \presh{f}^{*}\presh{f}_{*} \Rightarrow \mathrm{id}$
satisfy
$(\nu_{H})_{S} \simeq \mathrm{pr}_{S}^{*}$
and
$(\kappa_{F})_{T} \simeq \Gamma_{T}^{*}$.
The mark distinguishes these functors of presheaves from the following
functors
$f_{\sharp}$, $f^{*}$ and $f_{*}$
between $\twoFFcat^{\B}_{X}$ and $\twoFFcat^{\B}_{Y}$. The $1$-morphisms
$\Sigma_{f}$ and $f^{\times}$ of geometric setups give two functorialities of
\twoFF{}s with coefficients in $\B$
(\cref{cor:6ff-functoriality-coefficients}(2)). Let
\begin{equation*}
f_{\sharp} := \twoFFcat^{\B}(\Sigma_{f})\colon \twoFFcat^{\B}_{X} \to
\twoFFcat^{\B}_{Y} \qquad \text{and} \qquad
f^{*} := \twoFFcat^{\B}(f^{\times})\colon \twoFFcat^{\B}_{Y} \to
\twoFFcat^{\B}_{X}
\end{equation*}
be the functoriality along $\Sigma_{f}$ and the functoriality along
$f^{\times}$. Both are $1$-morphisms of $\tprl$, and they come with
commutative squares
\begin{equation}
\label{eq:6ff-slice-sharp}
f_{\sharp}L^{\B}_{X} \simeq L^{\B}_{Y}\presh{f}_{\sharp}
\end{equation}
and
\begin{equation}
\label{eq:6ff-slice-pullback}
f^{*}L^{\B}_{Y} \simeq L^{\B}_{X}\presh{f}^{*} \ .
\end{equation}
Let
$f_{*}\colon \twoFFcat^{\B}_{X} \to \twoFFcat^{\B}_{Y}$
be the right adjoint of $f^{*}$. Passing to right adjoints in
\eqref{eq:6ff-slice-pullback} gives a commutative square
\begin{equation}
\label{eq:6ff-slice-lower-star}
\iota^{\B}_{Y}f_{*} \simeq \presh{f}_{*}\iota^{\B}_{X}
\end{equation}
(\cref{cor:6ff-functoriality-coefficients}(3)), so
$(\iota^{\B}_{Y}f_{*}F)(S) \simeq (\iota^{\B}_{X}F)(S \times_{Y} X)$
for
$F \in \twoFFcat^{\B}_{X}$.
For
$F \in \twoFFcat^{\B}(\C)$
and
$x\colon X \to \mathrm{pt}$,
let
$F|_{X} := x^{*}F \in \twoFFcat^{\B}_{X}$.
\end{defi}

We show that the functor $f^{*}$
is also right adjoint to $f_{\sharp}$,
so that we have a chain of adjunctions of large $ (\infty,2) $-categories
\begin{equation*}
f _{\sharp} \dashv f ^{*} \dashv f _{*},
f ^{*}\colon \twoFFcat^{\B}_{Y} \to \twoFFcat^{\B}_{X}\ .
\end{equation*}

\begin{prop}[the two functorialities]
\label{prop:6ff-slice-adjunctions}
Let
$f\colon X \to Y$
be a morphism of $\C$.
\begin{enumerate}
\item The functoriality of \twoFF{}s with coefficients in $\B$ sends the
adjunction
$\Sigma_{f} \dashv f^{\times}$
in $\GS$ (\cref{lem:6ff-slices-gs}(2)) to an adjunction
$f_{\sharp} \dashv f^{*}$.
So $f^{*}$ is both the functoriality along $f^{\times}$ and a right adjoint of
the functoriality $f_{\sharp}$ along $\Sigma_{f}$. The two-dimensional
localizations $L^{\B}_{X}$ and $L^{\B}_{Y}$ form a $1$-morphism from the
adjunction
$\presh{f}_{\sharp} \dashv \presh{f}^{*}$
to the adjunction
$f_{\sharp} \dashv f^{*}$,
with the commutative squares \eqref{eq:6ff-slice-sharp} of left adjoints and
\eqref{eq:6ff-slice-pullback} of right adjoints. So the left mate of
\eqref{eq:6ff-slice-pullback} with respect to the two adjunctions is
equivalent to \eqref{eq:6ff-slice-sharp}, hence invertible.
\item Passing to right adjoints in \eqref{eq:6ff-slice-sharp} gives a
commutative square
\begin{equation}
\label{eq:6ff-slice-star}
\iota^{\B}_{X}f^{*} \simeq \presh{f}^{*}\iota^{\B}_{Y} \ ,
\end{equation}
equivalent to the right mate of \eqref{eq:6ff-slice-pullback} with respect to
$L^{\B}_{Y} \dashv \iota^{\B}_{Y}$
and
$L^{\B}_{X} \dashv \iota^{\B}_{X}$.
So
$(\iota^{\B}_{X}f^{*}H)(T) \simeq (\iota^{\B}_{Y}H)(\Sigma_{f}T)$
for
$H \in \twoFFcat^{\B}_{Y}$,
and
$(\iota^{\B}_{X}F|_{X})(T \to X) \simeq (\iota^{\B}F)(T)$
for
$F \in \twoFFcat^{\B}(\C)$.
\item The adjunction
$f^{*} \dashv f_{*}\colon \twoFFcat^{\B}_{Y} \rightleftarrows
\twoFFcat^{\B}_{X}$
has a unit and a counit, again written $\nu$ and $\kappa$, with the following
property. Under
\eqref{eq:6ff-slice-star} and \eqref{eq:6ff-slice-lower-star},
$\iota^{\B}_{Y}$ sends the component of the unit at
$H \in \twoFFcat^{\B}_{Y}$
to the component
$\nu_{\iota^{\B}_{Y}H}$
of the unit of presheaves, and $\iota^{\B}_{X}$ sends the component of the
counit at
$F \in \twoFFcat^{\B}_{X}$
to the component
$\kappa_{\iota^{\B}_{X}F}$
of the counit of presheaves, naturally in $H$ and $F$.
\end{enumerate}
\end{prop}

\begin{proof}
(1) Let
$H\colon \Delta^{1} \times \GS \to \widehat{\twoCat}$
be the functor of $(\infty,2)$-categories of
\cref{cor:6ff-functoriality-coefficients}(2). Functors preserve adjunctions.
So the restriction of $H$ to
$\{1\} \times \GS$
sends
$\Sigma_{f} \dashv f^{\times}$
to an adjunction
$f_{\sharp} \dashv f^{*}$,
and $H$ sends
$\Sigma_{f} \dashv f^{\times}$
to a $1$-morphism of
$\func(\Adj,\widehat{\twoCat})$
from
$\presh{f}_{\sharp} \dashv \presh{f}^{*}$
to
$f_{\sharp} \dashv f^{*}$
with components $L^{\B}_{X}$ and $L^{\B}_{Y}$, whose squares of left adjoints
and of right adjoints are \eqref{eq:6ff-slice-sharp} and
\eqref{eq:6ff-slice-pullback}. So the left mate of
\eqref{eq:6ff-slice-pullback} is equivalent to \eqref{eq:6ff-slice-sharp}
(paragraph before \cref{lem:mates}, \cref{lem:mate-correspondence}(1)).

(2) By (1), $f^{*}$ is a right adjoint of
$f_{\sharp} = \twoFFcat^{\B}(\Sigma_{f})$,
and $\presh{f}^{*}$ is a right adjoint of
$\presh{f}_{\sharp} = \Lan_{\Sigma_{f}}$
(\cref{def:6ff-slice-functors}).
So \cref{cor:6ff-functoriality-coefficients}(3) for the $1$-morphism
$\Sigma_{f}$ of geometric setups gives \eqref{eq:6ff-slice-star} and the
formula for $\iota^{\B}_{X}f^{*}H$, and the formula for $\iota^{\B}_{X}F|_{X}$
is the case of
$x\colon X \to \mathrm{pt}$,
as
$\Sigma_{x}\colon \C_{/X} \to \C$
sends $T \to X$ to $T$.
By \cref{lem:mates-conjugate}, the right mate of
\eqref{eq:6ff-slice-pullback} with respect to
$L^{\B}_{Y} \dashv \iota^{\B}_{Y}$
and
$L^{\B}_{X} \dashv \iota^{\B}_{X}$
is equivalent to the right mate of the left mate of
\eqref{eq:6ff-slice-pullback}, drawn with identities as horizontal
$1$-morphisms, with respect to the composite adjunctions
$L^{\B}_{Y}\presh{f}_{\sharp} \dashv \presh{f}^{*}\iota^{\B}_{Y}$
and
$f_{\sharp}L^{\B}_{X} \dashv \iota^{\B}_{X}f^{*}$.
By (1), this left mate is equivalent to \eqref{eq:6ff-slice-sharp}, so this
right mate is equivalent to \eqref{eq:6ff-slice-star}.

(3) We draw \eqref{eq:6ff-slice-star} as the lax square
\begin{equation*}
\begin{tikzcd}
\twoFFcat^{\B}_{Y} \ar[r, "\iota^{\B}_{Y}"] \ar[d, "f^{*}"'] & \D_{\B,Y}
\ar[d, "\presh{f}^{*}"] \ar[dl, Rightarrow, shorten=3mm, "\varphi"'] \\
\twoFFcat^{\B}_{X} \ar[r, "\iota^{\B}_{X}"'] & \D_{\B,X}
\end{tikzcd}
\qquad \varphi\colon \presh{f}^{*} \circ \iota^{\B}_{Y} \simeq
\iota^{\B}_{X} \circ f^{*} \ .
\end{equation*}
We will show that $\varphi$ is the square of left adjoints of a $1$-morphism
of
$\func(\Adj,\widehat{\twoCat})$
from
$f^{*} \dashv f_{*}$
to
$\presh{f}^{*} \dashv \presh{f}_{*}$,
and that the unit and the counit of this $1$-morphism give the claim.

By (2), $\varphi$ is equivalent to the right mate of
\eqref{eq:6ff-slice-pullback} with respect to
$L^{\B}_{Y} \dashv \iota^{\B}_{Y}$
and
$L^{\B}_{X} \dashv \iota^{\B}_{X}$.
So the left mate of $\varphi$ with respect to these two adjunctions is
equivalent to \eqref{eq:6ff-slice-pullback}
(\cref{lem:mate-correspondence}(1)). By \cref{lem:mates-conjugate}, the right
mate of $\varphi$ with respect to
$f^{*} \dashv f_{*}$
and
$\presh{f}^{*} \dashv \presh{f}_{*}$
is equivalent to the right mate of this left mate, drawn with identities as
horizontal $1$-morphisms, with respect to the composite adjunctions
$f^{*} \circ L^{\B}_{Y} \dashv \iota^{\B}_{Y} \circ f_{*}$
and
$L^{\B}_{X} \circ \presh{f}^{*} \dashv \presh{f}_{*} \circ \iota^{\B}_{X}$.
As this left mate is equivalent to \eqref{eq:6ff-slice-pullback}, this right
mate is equivalent to the square \eqref{eq:6ff-slice-lower-star} obtained by
passing to right adjoints in \eqref{eq:6ff-slice-pullback}. Hence the right
mate of $\varphi$ is equivalent to \eqref{eq:6ff-slice-lower-star}. In
particular, $\varphi$ is right Beck--Chevalley.

By \cref{lem:mates}(1), $\varphi$ is therefore the square of left adjoints of
a $1$-morphism of
$\func(\Adj,\widehat{\twoCat})$
with components $\iota^{\B}_{Y}$ and $\iota^{\B}_{X}$, from the adjunction
$f^{*} \dashv f_{*}$
to the adjunction
$\presh{f}^{*} \dashv \presh{f}_{*}$
with unit $\nu$ and counit $\kappa$ (\cref{def:6ff-slice-functors}). This
$1$-morphism is a functor
$\Delta^{1} \times \Adj \to \widehat{\twoCat}$,
i.e.\ an adjunction in
$\func(\Delta^{1},\widehat{\twoCat})$
between $\iota^{\B}_{Y}$ and $\iota^{\B}_{X}$. Let
\begin{equation*}
\psi\colon \iota^{\B}_{Y} \circ f_{*} \simeq \presh{f}_{*} \circ
\iota^{\B}_{X}
\end{equation*}
be its square of right adjoints. By \cref{lem:unit-cube}, $\psi$ is
equivalent to the right mate of $\varphi$, hence to
\eqref{eq:6ff-slice-lower-star}.
The unit of this adjunction is a $2$-morphism of
$\func(\Delta^{1},\widehat{\twoCat})$
whose components are a unit
$\nu'\colon \mathrm{id} \Rightarrow f_{*} \circ f^{*}$
of
$f^{*} \dashv f_{*}$
and the unit $\nu$ of presheaves. As in the proof of \cref{lem:unit-cube},
this $2$-morphism gives an equivalence
\begin{equation*}
(f^{*})^{\natural}\psi \cdot (\iota^{\B}_{Y})_{\natural}\nu' \simeq
(\presh{f}_{*})_{\natural}\varphi \cdot (\iota^{\B}_{Y})^{\natural}\nu
\colon \iota^{\B}_{Y} \Longrightarrow \presh{f}_{*} \circ \iota^{\B}_{X}
\circ f^{*} \ ,
\end{equation*}
which is the claim on the unit. Likewise, the counit of this adjunction is a
$2$-morphism of
$\func(\Delta^{1},\widehat{\twoCat})$
whose components are a counit
$\kappa'\colon f^{*} \circ f_{*} \Rightarrow \mathrm{id}$
of
$f^{*} \dashv f_{*}$
and the counit $\kappa$ of presheaves. So this $2$-morphism gives an
equivalence
\begin{equation*}
(\iota^{\B}_{X})_{\natural}\kappa' \cdot (f_{*})^{\natural}\varphi \simeq
(\iota^{\B}_{X})^{\natural}\kappa \cdot (\presh{f}^{*})_{\natural}\psi
\colon \presh{f}^{*} \circ \iota^{\B}_{Y} \circ f_{*} \Longrightarrow
\iota^{\B}_{X} \ ,
\end{equation*}
which is the claim on the counit. In the statement, $\nu'$ and $\kappa'$ are
written again $\nu$ and $\kappa$.
\end{proof}

\begin{thm}[the \twoFF{} of \twoFF{}s]
\label{thm:6ff-2ff-of-2ffs}
Let
$X \mapsto \twoFFcat^{\B}_{X}$,
$f \mapsto f^{*}$,
be the presheaf of the functorialities along the pullbacks $f^{\times}$, the
composite of the functor
$\C\opcat \to \ucat\GS$,
$X \mapsto (\C_{/X},\sal_{X},\kilib_{X})$,
$f \mapsto f^{\times}$,
of \cref{lem:6ff-slices-gs}(1) with the functor
$\ucat\GS \to \tprl$,
$(\C,\sal,\kilib) \mapsto \twoFFcat^{\B}(\C)$,
$\varphi \mapsto \twoFFcat^{\B}(\varphi)$,
given by \cref{cor:6ff-functoriality-coefficients}(2).
\begin{enumerate}
\item The presheaf
$X \mapsto \twoFFcat^{\B}_{X}$
is a functor
$\C\opcat \to \tprl$
that lies in the image of $\iota$, in a larger universe
(\cref{rmk:6ff-coefficients-presheaves}), for the geometric setup
$(\C,\C,E)$ of \cref{lem:6ff-E}. So in a larger universe, in which
$\widehat{\twoCat}$ is presentable and the action of $\widehat{\Cat}$ by the
cartesian product makes $\widehat{\twoCat}$ an object of the $\tprl$ of that
universe, the composite of
$X \mapsto \twoFFcat^{\B}_{X}$
with the inclusion of \cref{lem:presentable-two-category}(1) lies in the image
of
\begin{equation*}
\iota\colon\twoFFcat{}^{\widehat{\twoCat}}(\C, \C, E)
\to \mathrm{PSh}(\C, \widehat{\twoCat})\ .
\end{equation*}
For
$f \in E$,
there is a (non-canonical) equivalence
$f_{\sharp} \simeq f_{*}$.
\item Let $\B$ lie in the subcategory $\modcat{\Cat}{\prk}$ of $\tprl$
(\cref{lem:presentable-kappa}(2)). Then
$X \mapsto \twoFFcat^{\B}_{X}$
factors through $\modcat{\Cat}{\prk}$, and the composite of
$X \mapsto \twoFFcat^{\B}_{X}$
with the forgetful functor
$\modcat{\Cat}{\prk} \to \ucat\prk$
lies in the image of the inclusion $\iota^{\prs}$ of the geometric setup
$(\C,\C,E)$.
\end{enumerate}
\end{thm}

We will prove \proofref{thm:6ff-2ff-of-2ffs} after
\cref{lem:6ff-compactly-generated}. Unpacked, \cref{thm:6ff-2ff-of-2ffs}(1)
needs four calculations, all based on the adjunctions
$f_{\sharp} \dashv f^{*}$
and
$f^{*} \dashv f_{*}$
that the adjunctions
$\Sigma_{f} \dashv f^{\times}$
in $\GS$ induce (\cref{prop:6ff-slice-adjunctions}). The inclusions
$\iota^{\B}_{X}$ only serve to compute the units and counits of the
adjunctions
$f^{*} \dashv f_{*}$,
as restrictions of presheaves.
\begin{enumerate}
\item For every pullback square \eqref{eq:6ff-pullback} in $\C$, the
Beck--Chevalley map
$b^{*}f_{*} \Rightarrow f'_{*}a^{*}$
is invertible, which gives condition (2) of
\cref{rmk:6ff-coefficients-presheaves}, even for all morphisms in place of
$E$. This Beck--Chevalley map is the right mate of the commutative square
$f'^{*}b^{*} \simeq a^{*}f^{*}$,
and it is invertible if and only if the left mate
$a_{\sharp}f'^{*} \Rightarrow f^{*}b_{\sharp}$
of this commutative square is invertible (\cref{lem:mates-conjugate}). This
left mate will be the image of an invertible mate of the adjunctions
$\Sigma_{b} \dashv b^{\times}$
and
$\Sigma_{a} \dashv a^{\times}$
in $\GS$ (\cref{prop:6ff-slice-restriction}(1)).
\item The Beck--Chevalley map
$f'_{\sharp}a^{*} \Rightarrow b^{*}f_{\sharp}$
is invertible, which gives condition (1). This Beck--Chevalley map will be the
image of the invertible mate of the first calculation for the transposed
pullback square (\cref{prop:6ff-slice-restriction}(2)).
\item For
$f \in E$,
the \dBC{} map
$b_{\sharp}f'_{*} \Rightarrow f_{*}a_{\sharp}$
is invertible, which is condition (3). As \dBC{} squares are closed under
vertical pasting, factorizations of $f$ into morphisms of
$\sal \cup \kilib$
reduce the third calculation to
$f \in \sal$
and to
$f \in \kilib$.
For
$f \in \sal$,
the unit and the counit of
$f^{*} \dashv f_{*}$
will be right adjoints, as $\sal$ is closed under diagonals, and dually for
$f \in \kilib$
(\cref{prop:6ff-adjoint-units}). These adjoint units and counits and the second
calculation for the transposed pullback square will make the \dBC{} map
invertible, by a formal argument (\cref{lem:double-BC-flip,prop:6ff-slice-dbc}).
\item For
$f \in E$,
the right adjoint $f_{*}$ is a $1$-morphism of $\tprl$, which gives
conditions (1)--(3) with adjoints and mates of $1$-morphisms of $\tprl$.
Flipping the adjoint units and counits of the third calculation will make
$f_{*}$ also left adjoint to $f^{*}$, first for
$f \in \sal \cup \kilib$
(\cref{prop:6ff-ambidexterity}) and then, along factorizations, for
$f \in E$
(\cref{cor:6ff-ambidexterity}), so that $f_{*}$ is equivalent to the
$1$-morphism $f_{\sharp}$ of $\tprl$.
\end{enumerate}
For \cref{thm:6ff-2ff-of-2ffs}(2), the $\twoFFcat^{\B}_{X}$ will lie in
$\modcat{\Cat}{\prk}$, and the $f^{*}$, the $f_{\sharp}$ and, for
$f \in E$,
the
$f_{*} \simeq f_{\sharp}$
will be $\kappa$-good, by the description of the two-dimensional localization
as a pushout (\cref{lem:6ff-compactly-generated}).

For
$f \in E$,
the equivalence
$f_{\sharp} \simeq f_{*}$
of \cref{thm:6ff-2ff-of-2ffs}(1) will come from an adjunction
$f_{*} \dashv f^{*}$
that \cref{cor:6ff-ambidexterity} builds from
a choice of
a factorization of $f$ into
morphisms of $\sal \cup \kilib$.

\begin{rmk}
\label{rmk:6ff-6ff-of-6ffs}
By \cref{thm:6ff-2ff-of-2ffs}(1), every morphism of $\C$ behaves like an open
one for the \twoFF{} of \twoFF{}s, with $f_{\sharp}$ in the role of the
exceptional pushforward, and the morphisms of $E$ also behave like proper
ones, with a (non-canonical) equivalence
$f_{\sharp} \simeq f_{*}$.
\Cref{thm:6ff-2ff-of-2ffs}(2) applies to
$\B = \Cat$
and
$\B = \prk$
(\cref{lem:presentable-kappa}(1), \cref{rmk:presentable-notions}).
Every $\B \in \tprl$ lies in $\modcat{\Cat}{\prk}$ for arbitrarily large
uncountable regular cardinals in place of $\kappa$, by
\cref{lem:presentable-kappa}(3) and the enlargement of cardinals of
\cite[Prop.~5.4.2.9 and its proof, Lemma~5.4.2.4, Def.~A.2.6.3]{htt}, as in
the proof of \cref{lem:presentable-kappa}(1). So
\cref{thm:6ff-2ff-of-2ffs}(2) applies to every $\B$, once $\kappa$ is large
enough.
\end{rmk}

The rest of this subsection proves \cref{thm:6ff-2ff-of-2ffs}.

\begin{prop}
\label{prop:6ff-slice-restriction}
Let
$f\colon X \to Y$
be a morphism of $\C$.
\begin{enumerate}
\item For every pullback square \eqref{eq:6ff-pullback} in $\C$, the right mate
$b^{*}f_{*} \Rightarrow f'_{*}a^{*}$
of the commutative square
$f'^{*}b^{*} \simeq a^{*}f^{*}$
of functors between the $\twoFFcat^{\B}_{-}$, drawn with $f^{*}$ and $f'^{*}$
vertical, is invertible.
\item For every pullback square \eqref{eq:6ff-pullback} in $\C$, the
Beck--Chevalley map
$f'_{\sharp}a^{*} \Rightarrow b^{*}f_{\sharp}$
is invertible.
\end{enumerate}
\end{prop}

\begin{proof}
Let
$H\colon \Delta^{1} \times \GS \to \widehat{\twoCat}$
be the functor of $(\infty,2)$-categories of
\cref{cor:6ff-functoriality-coefficients}(2), and let $\twoFFcat^{\B}$ also
denote the restriction of $H$ to
$\{1\} \times \GS$.

(1) The commutative square
$f'^{*}b^{*} \simeq a^{*}f^{*}$
is the image under $\twoFFcat^{\B}$ of the commutative square
$f'^{\times}b^{\times} \simeq a^{\times}f^{\times}$
of \cref{lem:6ff-slices-gs}(3). Functors preserve mates. So the left mate
$a_{\sharp}f'^{*} \Rightarrow f^{*}b_{\sharp}$
of
$f'^{*}b^{*} \simeq a^{*}f^{*}$,
drawn with $b^{*}$ and $a^{*}$ horizontal, with respect to
$b_{\sharp} \dashv b^{*}$
and
$a_{\sharp} \dashv a^{*}$
(\cref{prop:6ff-slice-adjunctions}(1)), is the image under $\twoFFcat^{\B}$ of
the invertible mate of \cref{lem:6ff-slices-gs}(3). So this left mate is
invertible, and the right mate
$b^{*}f_{*} \Rightarrow f'_{*}a^{*}$
is invertible as well (\cref{lem:mates-conjugate}).

(2) The Beck--Chevalley map
$f'_{\sharp}a^{*} \Rightarrow b^{*}f_{\sharp}$
is the left mate of the commutative square
$a^{*}f^{*} \simeq f'^{*}b^{*}$,
drawn with $f^{*}$ and $f'^{*}$ horizontal, with respect to
$f_{\sharp} \dashv f^{*}$
and
$f'_{\sharp} \dashv f'^{*}$.
So this Beck--Chevalley map is the image under $\twoFFcat^{\B}$ of the
invertible mate of \cref{lem:6ff-slices-gs}(3) for the transposed pullback
square.
\end{proof}

\begin{prop}
\label{prop:6ff-adjoint-units}
Let
$f\colon X \to Y$
be a morphism of $\sal$.
\begin{enumerate}
\item For
$F \in \twoFFcat^{\B}_{X}$,
there is an adjunction
$\kappa^{L}_{F} \dashv \kappa_{F}$
in $\twoFFcat^{\B}_{X}$, where the image under $\iota^{\B}_{X}$ of
$\kappa^{L}_{F}\colon F \to f^{*}f_{*}F$
has the components
$(\Gamma_{T})_{\sharp}$,
the left adjoints of the restrictions $\Gamma_{T}^{*}$ of
$\iota^{\B}_{X}F$.
For
$H \in \twoFFcat^{\B}_{Y}$,
there is an adjunction
$\nu^{L}_{H} \dashv \nu_{H}$
in $\twoFFcat^{\B}_{Y}$, where the image under $\iota^{\B}_{Y}$ of
$\nu^{L}_{H}\colon f_{*}f^{*}H \to H$
has the components
$(\mathrm{pr}_{S})_{\sharp}$,
the left adjoints of the restrictions $\mathrm{pr}_{S}^{*}$ of
$\iota^{\B}_{Y}H$.
\item There are adjunctions
$\kappa^{L} \dashv \kappa$
in
$\func(\twoFFcat^{\B}_{X},\twoFFcat^{\B}_{X})$
and
$\nu^{L} \dashv \nu$
in
$\func(\twoFFcat^{\B}_{Y},\twoFFcat^{\B}_{Y})$,
where $\kappa^{L}$ and $\nu^{L}$ have the components $\kappa^{L}_{F}$ and
$\nu^{L}_{H}$.
\end{enumerate}
Dually, for
$f \in \kilib$,
there are adjunctions
$\kappa_{F} \dashv \kappa^{R}_{F}$
and
$\nu_{H} \dashv \nu^{R}_{H}$
in $\twoFFcat^{\B}_{X}$ and $\twoFFcat^{\B}_{Y}$, where the images of
$\kappa^{R}_{F}$ and $\nu^{R}_{H}$ under $\iota^{\B}_{X}$ and
$\iota^{\B}_{Y}$ have the components
$(\Gamma_{T})_{*}$ and
$(\mathrm{pr}_{S})_{*}$,
and these form adjunctions
$\kappa \dashv \kappa^{R}$
and
$\nu \dashv \nu^{R}$.
\end{prop}

\begin{proof}
Let
$f \in \sal$.
As $\sal$ is closed under diagonals, the $\Gamma_{T}$, base changes of
$\Delta_{f}$, lie in $\sal_{X}$, and
the $\mathrm{pr}_{S}$ lie in $\sal_{Y}$ as base changes of $f$.

(1) Let
$d := \iota^{\B}_{X}F$.
The adjoints and the mates
below are formed in $\B$, as in \cref{rmk:6ff-coefficients-presheaves}. By
\cref{prop:6ff-slice-adjunctions}(3),
$\iota^{\B}_{X}\kappa_{F}$
is equivalent to the component
$\kappa_{d}\colon \presh{f}^{*}\presh{f}_{*}d \to d$
of the counit of presheaves.
The components $\Gamma_{T}^{*}$ of $\kappa_{d}$ have the left adjoints
$(\Gamma_{T})_{\sharp}$,
and the naturality squares of $\kappa_{d}$ are left Beck--Chevalley
(\cref{lem:6ff-slices-gs}(2)). So by \cref{lem:pointwise-adjunction}(1),
dualized, there is an adjunction
$k \dashv \kappa_{d}$
in $\D_{\B,X}$, where $k$ has the components
$(\Gamma_{T})_{\sharp}$,
and the naturality squares of $k$ are the naturality squares of $\kappa_{d}$
with the $\Gamma^{*}$ replaced by their left adjoints, filled by the inverses
of the Beck--Chevalley maps (\cref{lem:mates}). The source $d$ and the
target
$\presh{f}^{*}\presh{f}_{*}d \simeq \iota^{\B}_{X}f^{*}f_{*}F$
of $k$ lie in the image of $\iota^{\B}_{X}$. We show that $k$ lies in
the image of $\iota^{\B}_{X}$. As $\iota^{\B}_{X}$ is a locally full
inclusion, the adjunction
$k \dashv \kappa_{d}$
is then the image under $\iota^{\B}_{X}$ of an adjunction
$\kappa^{L}_{F} \dashv \kappa_{F}$
in $\twoFFcat^{\B}_{X}$.
Let
$g\colon T \to T'$
be in $\sal_{X}$. The left mate
$(g \times_{Y} X)_{\sharp}(\Gamma_{T})_{\sharp} \Rightarrow
(\Gamma_{T'})_{\sharp}g_{\sharp}$
of the naturality square of $k$ at $g$ is invertible if and only
if its right mate with respect to the adjunctions
$(\Gamma_{T})_{\sharp} \dashv \Gamma_{T}^{*}$
and
$(\Gamma_{T'})_{\sharp} \dashv \Gamma_{T'}^{*}$
is invertible (\cref{lem:mates-conjugate}), and this right mate is the
naturality equivalence of $\kappa_{d}$ at $g$
(\cref{lem:mate-correspondence}(1)).
Let
$p\colon T \to T'$
be in $\kilib_{X}$. The naturality square of $k$ at $p$, drawn
with $p^{*}$ and
$(p \times_{Y} X)^{*}$
vertical, is the mirror (\cref{def:double-BC}) of
\eqref{eq:6ff-square-kilib} for the pullback square
\eqref{eq:6ff-slice-squares} of $\Gamma$ at $g = p$, so the right mate
$(\Gamma_{T'})_{\sharp}p_{*} \Rightarrow (p \times_{Y}
X)_{*}(\Gamma_{T})_{\sharp}$
is the \dBC{} map of $d$ at that square, with
$p \times_{Y} X \in \kilib$
and
$\Gamma_{T'} \in \sal$
in the roles of $f$ and $b$ in \eqref{eq:6ff-pullback}. This \dBC{} map is
invertible by condition (3) of \cref{rmk:6ff-coefficients-presheaves} for
$d$. The same two
arguments
apply to
$\iota^{\B}_{Y}\nu_{H}$,
with the pullback squares \eqref{eq:6ff-slice-squares} of $\mathrm{pr}$, in
which
$\mathrm{pr}_{S'} \in \sal$
plays the role of $b$.

(2) By (1) and \cref{lem:pointwise-adjunction}(1), dualized, in
$\func(\twoFFcat^{\B}_{X},\twoFFcat^{\B}_{X})$,
it remains to show that the naturality squares of $\kappa$ at the
$1$-morphisms
$\varphi\colon F \to F'$
of $\twoFFcat^{\B}_{X}$ are left Beck--Chevalley. The locally full inclusion
$\iota^{\B}_{X}$ preserves adjunctions and mates, and $\iota^{\B}_{X}$ is
conservative on $2$-morphisms (paragraph before \cref{lem:locally-full-sub}).
So the left mate
$\kappa^{L}_{F'}\varphi \Rightarrow f^{*}f_{*}\varphi \circ \kappa^{L}_{F}$
is invertible if the components of its image under $\iota^{\B}_{X}$ are
invertible. Let
$\psi := \iota^{\B}_{X}\varphi$.
By (1), the component at $T$ of this image is the left mate
$(\Gamma_{T})_{\sharp}\psi_{T} \Rightarrow
\psi_{T \times_{Y} X}(\Gamma_{T})_{\sharp}$
of the naturality square of $\psi$ at
$\Gamma_{T} \in \sal_{X}$,
which is invertible as $\psi$ lies in the image of $\iota^{\B}_{X}$
(\cref{rmk:6ff-coefficients-presheaves}). Likewise for $\nu$, at
the
$\mathrm{pr}_{S} \in \sal_{Y}$.

The case
$f \in \kilib$
is dual, with \cref{lem:pointwise-adjunction}(1) as stated,
\cref{lem:mates-conjugate} for the right mates of the naturality squares of
$\iota^{\B}_{X}\kappa^{R}_{F}$
and
$\iota^{\B}_{Y}\nu^{R}_{H}$
at the
morphisms of $\kilib_{X}$, resp.\
$\kilib_{Y}$, and the \dBC{} maps of $\iota^{\B}_{X}F$, resp.\
$\iota^{\B}_{Y}H$, for their left mates
at those of $\sal_{X}$, resp.\ $\sal_{Y}$ (now with $\Gamma_{T'}$, resp.\
$\mathrm{pr}_{S'}$, in the role of $f \in \kilib$).
\end{proof}

\begin{prop}
\label{prop:6ff-slice-dbc}
For every pullback square \eqref{eq:6ff-pullback} in $\C$ with $f \in E$, the
commutative square
$f'^{*}b^{*} \simeq a^{*}f^{*}$
of functors between the $\twoFFcat^{\B}_{-}$, drawn with $f^{*}$ and $f'^{*}$
vertical, is \dBC{}, i.e.\ its \dBC{} map
$b_{\sharp}f'_{*} \Rightarrow f_{*}a_{\sharp}$
is invertible.
\end{prop}

\begin{proof}
By \cref{lem:mate-correspondence}(2), the mirror and the \dBC{} map of a
vertical pasting of left Beck--Chevalley squares are the pastings of those of
the factors, so \dBC{} squares are closed under vertical pasting. A
factorization of $f$ into morphisms of
$\sal \cup \kilib$
and its base changes along $b$ write \eqref{eq:6ff-pullback} as a vertical
pasting of pullback squares, whose squares of restrictions, drawn with the
restrictions along the factors of $f$ and $f'$ vertical, paste vertically to
$f'^{*}b^{*} \simeq a^{*}f^{*}$.
So we may assume
$f \in \sal$,
or dually
$f \in \kilib$;
then also $f' \in \sal$, resp.\ $f' \in \kilib$. The square is left
Beck--Chevalley by \cref{prop:6ff-slice-restriction}(2) for the transposed
pullback square, and the units and counits of
$f^{*} \dashv f_{*}$
and
$f'^{*} \dashv f'_{*}$
are right, resp.\ left, adjoints by \cref{prop:6ff-adjoint-units}. So
\cref{lem:double-BC-flip} applies.
\end{proof}

\begin{prop}
\label{prop:6ff-ambidexterity}
Let
$f\colon X \to Y$
be a morphism of $\sal$. There is an adjunction
$f_{*} \dashv f^{*}\colon \twoFFcat^{\B}_{X} \rightleftarrows
\twoFFcat^{\B}_{Y}$
with unit $\kappa^{L}$ and counit $\nu^{L}$ (\cref{prop:6ff-adjoint-units}).
So
$f_{\sharp} \simeq f_{*}$,
by the equivalence that identifies the unit of
$f_{\sharp} \dashv f^{*}$
with $\kappa^{L}$. Dually, for
$f \in \kilib$,
there is an adjunction
$f_{*} \dashv f^{*}$
with unit $\kappa^{R}$ and counit $\nu^{R}$, so that
$f_{\sharp} \simeq f_{*}$
by the equivalence that identifies the unit of
$f_{\sharp} \dashv f^{*}$
with $\kappa^{R}$.
\end{prop}

\begin{proof}
By \cref{lem:adj-flip}, applied to
$f^{*} \dashv f_{*}$
(\cref{prop:6ff-slice-adjunctions}(3)) with $u = \nu$ and $c = \kappa$, and
the adjunctions
$\nu^{L} \dashv \nu$
and
$\kappa^{L} \dashv \kappa$
of \cref{prop:6ff-adjoint-units}(2). For
$f \in \kilib$,
by the dual of \cref{lem:adj-flip}, with the adjunctions
$\nu \dashv \nu^{R}$
and
$\kappa \dashv \kappa^{R}$.
\end{proof}

\begin{cor}
\label{cor:6ff-ambidexterity}
Let
$e\colon X \to Y$
be a morphism of $E$ with a factorization
$e = e_{n} \circ \dots \circ e_{1}$
into morphisms
$e_{j} \in \sal \cup \kilib$,
each taken in $\sal$ or in $\kilib$. Then the composite
(\cref{lem:adj-composite}) of the adjunctions
$(e_{j})_{*} \dashv e_{j}^{*}$
of \cref{prop:6ff-ambidexterity}, for the classes in which the $e_{j}$ are
taken, is an adjunction
$e_{*} \dashv e^{*}\colon \twoFFcat^{\B}_{X} \rightleftarrows
\twoFFcat^{\B}_{Y}$.
So
$e_{\sharp} \simeq e_{*}$,
by the equivalence that identifies the units of
$e_{\sharp} \dashv e^{*}$
and of this adjunction, which depends a priori on the factorization.
\end{cor}

\begin{proof}
As
$\Sigma_{e} \simeq \Sigma_{e_{n}} \cdots \Sigma_{e_{1}}$
and
$e^{\times} \simeq e_{1}^{\times} \cdots e_{n}^{\times}$,
we have
$e^{*} \simeq e_{1}^{*} \cdots e_{n}^{*}$
and
$e_{*} \simeq (e_{n})_{*} \cdots (e_{1})_{*}$.
\end{proof}

\begin{lem}
\label{lem:6ff-compactly-generated}
Let $\B$ lie in $\modcat{\Cat}{\prk}$, and let
$\varphi\colon (\C',\sal',\kilib') \to (\C'',\sal'',\kilib'')$
be a $1$-morphism of geometric setups, with the notation of
\cref{cor:6ff-functoriality-coefficients}. Then $\D_{\B}(\C')$ and
$\twoFFcat^{\B}(\C')$ lie in $\modcat{\Cat}{\prk}$, and $L^{\B}_{\C'}$ and
$\twoFFcat^{\B}(\varphi)$
are $\kappa$-good.
\end{lem}

\begin{proof}
Let first
$\B = \Cat$.
Then
$\D(\C') = \PSh(\C',\Cat)$
lies in $\modcat{\Cat}{\prk}$, by \cref{lem:presentable-kappa-closure}(2).
Consider the pushout of
\cref{def:hybrid-pres},
whose bottom edge is named $ c $ here,
for $\D(\C')$ and the classes
$(J_{\sal'},K_{\kilib'},Q)$
of \cref{def:6ff-2ff-classes}. By \cref{thm:hybrid-presentable} and the remark
after it, its $1$-morphism $L$ is equivalent under $\D(\C')$ to $L_{\C'}$,
as both are left adjoint to $\iota_{\C'}$. Its other
corners are sums of $(\infty,2)$-categories $\PSh(\A,\Cat)$ with $\A$ small,
so they lie in $\modcat{\Cat}{\prk}$, by \cref{lem:presentable-kappa-closure}(1)
and (2). The functor
$\mathrm{ev}$ sends the representables to the sources and targets of the
$h_{f}$, which are representable, and $\theta$ sends representables to
representables (\cref{lem:presentable-presheaves}(3)). So $\mathrm{ev}$ and
$\theta$ are $\kappa$-good, by \cref{lem:presentable-kappa-closure}(1) and (2),
and by
\cref{lem:presentable-kappa-closure}(1), $\twoFFcat(\C')$ lies in
$\modcat{\Cat}{\prk}$, and $L_{\C'}$ and the other coprojection $c$ of the
pushout are $\kappa$-good.

Let
$F\colon \twoFFcat(\C') \to \mathcal{V}$
be a $1$-morphism of $\tprl$ to an object of $\modcat{\Cat}{\prk}$ such that
$FL_{\C'}$ is $\kappa$-good. As $\ell$ and $\rho$ are bijective on objects,
every representable of a summand of the source of $c$ is the image under
$\theta$ of a representable. As
$Fc\theta \simeq FL_{\C'}\mathrm{ev}$,
$Fc$ is $\kappa$-good, by \cref{lem:presentable-kappa-closure}(1) and (2).
So $F$ is $\kappa$-good, by
\cref{lem:presentable-kappa-closure}(1). For
$F = \twoFFcat(\varphi)$,
we have
$FL_{\C'} \simeq L_{\C''}\Lan_{\varphi}$
(\cref{thm:6ff-functoriality}). Here $L_{\C''}$ is $\kappa$-good, by the above
for $\C''$, and so is $\Lan_{\varphi}$, by
\cref{lem:presentable-kappa-closure}(2), as it sends representables to
representables (\cref{cor:6ff-functoriality-coefficients}(1)). So
$\twoFFcat(\varphi)$ is $\kappa$-good.

For general $\B$, we have
$\D_{\B}(\C') \simeq \D(\C') \otimes \B$,
$\twoFFcat^{\B}(\C') = \twoFFcat(\C') \otimes \B$,
$L^{\B}_{\C'} = L_{\C'} \otimes \B$
and
$\twoFFcat^{\B}(\varphi) = \twoFFcat(\varphi) \otimes \B$
(\cref{def:6ff-2ff-coefficients,cor:6ff-functoriality-coefficients}). So the
claims follow from the case
$\B = \Cat$
and \cref{lem:presentable-kappa-closure}(1).
\end{proof}

\begin{proof}[Proof of \cref{thm:6ff-2ff-of-2ffs}]
\prooflabel{thm:6ff-2ff-of-2ffs}%
(1) The presheaf
$X \mapsto \twoFFcat^{\B}_{X}$
is a functor
$\C\opcat \to \tprl$
by construction. Condition (1) of \cref{rmk:6ff-coefficients-presheaves} for
$(\C,\C,E)$ holds by \cref{prop:6ff-slice-adjunctions}(1) and
\cref{prop:6ff-slice-restriction}(2), condition (2) holds even for all
morphisms in place of $E$, by \cref{def:6ff-slice-functors} and
\cref{prop:6ff-slice-restriction}(1), and condition (3) holds by
\cref{prop:6ff-slice-dbc}. For
$f \in E$,
\cref{cor:6ff-ambidexterity} gives an equivalence
$f_{\sharp} \simeq f_{*}$
for any factorization of $f$ into morphisms of $\sal \cup \kilib$. So the
right adjoint
$f_{*} \simeq f_{\sharp}$
is a $1$-morphism of $\tprl$ (\cref{def:6ff-slice-functors}), and conditions
(1)--(3) hold with adjoints and mates of $1$-morphisms of $\tprl$.

(2) By \cref{lem:6ff-compactly-generated} for the geometric setups
$(\C_{/X},\sal_{X},\kilib_{X})$
and the $1$-morphisms $\Sigma_{f}$ and $f^{\times}$ of geometric setups
(\cref{lem:6ff-slices-gs}(1)), the $\twoFFcat^{\B}_{X}$ lie in
$\modcat{\Cat}{\prk}$, and $f_{\sharp}$ and
$f^{*} = \twoFFcat^{\B}(f^{\times})$
are $\kappa$-good. For
$f \in E$,
so is
$f_{*} \simeq f_{\sharp}$,
by (1). So
$X \mapsto \twoFFcat^{\B}_{X}$
factors through the subcategory $\modcat{\Cat}{\prk}$. Passing to underlying
$\infty$-categories preserves adjunctions and
mates \cite[Prop.~2.1.5 and the remark after
it]{abellanhaugsengmartini2026free},
and an adjunction of large $\infty$-categories between $\kappa$-good functors
lies in $\prk$, as
$\prk \subset \widehat{\Cat}$
is locally full. So (1) gives conditions (1)--(3) of
\cref{rmk:6ff-coefficients-presheaves} for $(\C,\C,E)$ and $\prk$.
\end{proof}

%% file: 6ff-06-slices-projection.tex
\subsection{Projection formula}
\label{subsec:6ff-projection}

In this subsection $(\C,\sal,\kilib)$ is a cancellative geometric setup, $\C$
has finite limits, with terminal object $\mathrm{pt}$, and $(\B,\otimes)$ is a
commutative algebra of $\tprl$, with the notation fixed before
\cref{prop:6ff-compatible}, and for the slices before
\cref{thm:6ff-2ff-of-2ffs}. For
$X \in \C$
and
$S \in \C_{/X}$
let
$h^{\B}_{S} := h_{S} \odot \mathbb{1} \in \D_{\B,X}$.

We will show that a commutative algebra $d$ of presheaves with values in
$\B$ lies in the image of
$\mathrm{CAlg}(\iota^{\B})$
if and only if the underlying presheaf of $d$ lies in the image of
$\iota^{\B}$ and $d$ satisfies the projection formulas
(\cref{cor:6ff-3ff}). By \cref{cor:hybrid-calg}, the condition beyond the
underlying presheaf is the multilinearity of the multiplication of $d$. The
proof compares the multilinearity with the projection formulas on the slices
of $\C$ (\cref{prop:6ff-multilinear-projection}).

\subsubsection*{Tensor products on the slices}

For $X \in \C$, the slice $\C_{/X}$ has finite products, the fibre products
$S \times_{X} S'$, with terminal object $\mathrm{id}_{X}$. So
\cref{cor:6ff-circledast} gives a symmetric monoidal structure
$\circledast_{X}$ on $\twoFFcat^{\B}_{X}$, with unit
$L^{\B}_{X}h^{\B}_{\mathrm{id}_{X}}$.
For the tensor product $\otimes$ of $\D_{\B,X}$ defined by
\eqref{eq:6ff-tensor-base-change} for $\C_{/X}$, $L^{\B}_{X}$ refines
to a $1$-morphism
$(\D_{\B,X},\otimes) \to (\twoFFcat^{\B}_{X},\circledast_{X})$
of $\mathrm{CAlg}(\tprl)$ (\cref{cor:6ff-circledast},
\cref{thm:hybrid-monoidal}), so
$L^{\B}_{X}(z \otimes z') \simeq L^{\B}_{X}z \circledast_{X} L^{\B}_{X}z'$.
Through the identification of
$\C_{/\mathrm{pt}}$
with $\C$, we identify
$(\twoFFcat^{\B}_{\mathrm{pt}},\circledast_{\mathrm{pt}})$
with
$(\twoFFcat^{\B}(\C),\circledast)$,
for the tensor product $\circledast$ of \cref{cor:6ff-circledast}.

For
$X \in \C$
and
$b \in \B$,
let
$\underline{b} \in \D_{\B,X}$
be the constant functor with value $b$. The constant functors form a
$1$-morphism
$(\B,\otimes) \to (\D_{\B,X},\otimes)$
of $\mathrm{CAlg}(\tprl)$, the value of \cref{lem:base-change-monoidal}(1) at
the functor
$\C_{/X} \to \mathrm{pt}$.
So for a commutative algebra $R$ of
$(\ucat\B,\otimes)$,
$\underline{R}$ is a commutative algebra of
$(\ucat\D_{\B,X},\otimes)$.

Let
$X \in \C$,
with the morphism
$x\colon X \to \mathrm{pt}$.
The restriction along
$\Sigma_{x}\colon \C_{/X} \to \C$
refines
$\presh{x}^{*} \simeq (\Sigma_{x}\opcat)^{\natural}$
(\cref{def:6ff-slice-functors}) to a $1$-morphism
$\presh{x}^{*}\colon (\D_{\B},\otimes) \to (\D_{\B,X},\otimes)$
of $\mathrm{CAlg}(\tprl)$
(\cref{lem:base-change-monoidal}(1)). For an object or a $1$-morphism $z$ of
$\D_{\B}$, let
$z|_{X} := \presh{x}^{*}(z)$,
an object or a $1$-morphism of $\D_{\B,X}$. So an object $z|_{X}$ has the
value $z(S)$ at
$s\colon S \to X$,
and a $1$-morphism $j|_{X}$ has the component $j_{S}$ at $s$. For a
commutative algebra $d$ of
$(\ucat\D_{\B},\otimes)$,
i.e.\ a functor
$\C\opcat \to \mathrm{CAlg}(\ucat\B)$
(\cref{lem:base-change-monoidal}(4)), $d|_{X}$ is a commutative algebra of
$(\ucat\D_{\B,X},\otimes)$.
As $\mathrm{id}_{X}$ is a terminal object of $\C_{/X}$, there is a natural
transformation from the identity functor of $\C_{/X}$ to the constant functor
with value $\mathrm{id}_{X}$, whose component at
$s\colon S \to X$
is $s$ \cite[Def.~1.2.12.3, Cor.~1.2.12.5]{htt}. For an object $z$ of
$\D_{\B}$, the image of this natural transformation under $z|_{X}$ is a
$1$-morphism
\begin{equation*}
c_{X}\colon \underline{z(X)} \longrightarrow z|_{X}
\end{equation*}
of $\D_{\B,X}$, whose component at $s$ is
$s^{*}\colon z(X) \to z(S)$.
The natural transformation sends a morphism
$g\colon s' \to s$
of $\C_{/X}$, with
$s'\colon S' \to X$,
to the commutative square of $\C_{/X}$ with the vertices $s'$, $s$,
$\mathrm{id}_{X}$ and $\mathrm{id}_{X}$. So the naturality square of $c_{X}$
at $g$ is the commutative square
\begin{equation}
\label{eq:6ff-restriction-square}
\begin{tikzcd}
z(X) \ar[r, equal] \ar[d, "s^{*}"'] & z(X) \ar[d, "s'^{*}"] \\
z(S) \ar[r, "g^{*}"'] & z(S')
\end{tikzcd}
\end{equation}
given by the functor $z$ and
$s' = s \circ g$.
For a commutative algebra $d$, the image under $d|_{X}$, as a functor to
$\mathrm{CAlg}(\ucat\B)$,
refines $c_{X}$ to a morphism of commutative algebras of
$(\ucat\D_{\B,X},\otimes)$.

The symmetric monoidal structure of $\presh{x}^{*}$
yields an equivalence
$z|_{X} \otimes z'|_{X} \simeq (z \otimes z')|_{X}$,
natural in
$z, z' \in \D_{\B}$.
The component at $s$ of this equivalence corresponds to the identity of
$z(S) \otimes z'(S)$
under the equivalences of \cref{lem:base-change-monoidal}(3) for $\C_{/X}$
and for $\C$, as taking the value at $s$ after $\presh{x}^{*}$ is equivalent
to taking the value at $S$, also as symmetric monoidal functors and naturally
in $s$ (\cref{lem:base-change-monoidal}(3) for $\Sigma_{x}$). Through this
equivalence, for a $1$-morphism
$j\colon z \otimes z' \to z''$
of $\D_{\B}$, we regard $j|_{X}$ as a $1$-morphism
$z|_{X} \otimes z'|_{X} \to z''|_{X}$
of $\D_{\B,X}$, with the component
$j_{S}\colon z(S) \otimes z'(S) \to z''(S)$
at $s$.

\subsubsection*{Projection formulas}

\begin{defi}
\label{def:6ff-projection}
By \cref{lem:base-change-monoidal}(4), a commutative algebra $d$ of
$(\ucat\D_{\B},\otimes)$
amounts to a functor
$\C\opcat \to \mathrm{CAlg}(\ucat\B)$.
We write
$\fgtomit{d} \in \D_{\B}$
also for its underlying object, and
$\otimes_{X}\colon d(X) \otimes d(X) \to d(X)$
for the multiplication of $d(X)$, a $1$-morphism of $\B$. Let
$f\colon X \to Y$
be a morphism of $\C$. The value of the morphism $f^{*}$ of commutative
algebras at the active morphism
$\langle 2 \rangle \to \langle 1 \rangle$
\cite[Def.~2.1.2.1, Def.~2.1.3.1]{ha} is a commutative square
$\otimes_{X}(f^{*} \otimes f^{*}) \simeq f^{*}\otimes_{Y}$
of $\B$, given by the symmetric monoidal structure of $f^{*}$. The
\emph{projection square} of $d$ at $f$ is the vertical pasting
\begin{equation}
\label{eq:projection-square}
\begin{tikzcd}[column sep=huge]
d(Y) \otimes d(Y) \ar[r, "\mathrm{id} \otimes f^{*}"] \ar[d, equal] &
d(Y) \otimes d(X) \ar[d, "f^{*} \otimes \mathrm{id}"] \\
d(Y) \otimes d(Y) \ar[r, "f^{*} \otimes f^{*}"] \ar[d, "\otimes_{Y}"'] &
d(X) \otimes d(X) \ar[d, "\otimes_{X}"] \\
d(Y) \ar[r, "f^{*}"'] & d(X)
\end{tikzcd}
\end{equation}
of the commutative square
$f^{*} \otimes f^{*} \simeq (f^{*} \otimes \mathrm{id})(\mathrm{id} \otimes
f^{*})$,
the image under $\otimes$ of a pair of degenerate commutative squares, with
the value of $f^{*}$ at the active morphism. Both squares are functorial in
the morphism $f^{*}$ of commutative algebras, so the projection square is the
value at $f^{*}$ of a functor from
$\func(\Delta^{1},\mathrm{CAlg}(\ucat\B))$
to
$\func(\Delta^{1} \times \Delta^{1},\ucat\B)$.
If $f^{*}$ has a left adjoint $f_{\sharp}$ in $\B$, then
$\mathrm{id} \otimes f^{*}$
has the left adjoint
$\mathrm{id} \otimes f_{\sharp}$,
as $\otimes$ refines to a functor of $(\infty,2)$-categories
(\cref{lem:presentable-monoidal}), and the left mate of the projection square
is the \emph{projection map}
\begin{equation*}
f_{\sharp}\otimes_{X}(f^{*} \otimes \mathrm{id}) \Longrightarrow
\otimes_{Y}(\mathrm{id} \otimes f_{\sharp}) \ , \qquad \text{written} \quad
f_{\sharp}(f^{*}B \otimes A) \to B \otimes f_{\sharp}A \ .
\end{equation*}
If $f^{*}$ has a right adjoint $f_{*}$ in $\B$, the right mate of the
transposed square is the \emph{projection map}
\begin{equation*}
\otimes_{Y}(\mathrm{id} \otimes f_{*}) \Longrightarrow
f_{*}\otimes_{X}(f^{*} \otimes \mathrm{id}) \ , \qquad \text{written} \quad
B \otimes f_{*}A \to f_{*}(f^{*}B \otimes A) \ .
\end{equation*}
Let $\fgtomit{d}$ lie in the image of $\iota^{\B}$. Then $d$
\emph{satisfies the projection formulas} if the first projection map is
invertible for every $f \in \sal$ and the second for every $f \in \kilib$.
\end{defi}

\begin{cor}
\label{cor:6ff-3ff}
The functor
\begin{equation*}
\mathrm{CAlg}(\iota^{\B})\colon \threeFFcat^{\B}(\C) \longrightarrow
\mathrm{CAlg}(\D_{\B},\otimes)
\end{equation*}
of \cref{cor:hybrid-calg} is a locally full inclusion of
$(\infty,2)$-categories. Its image consists of the commutative algebras $d$,
such
that the underlying object in $\D_{\B}$ lies in the image of $\iota^{\B}$ and
$d$ satisfies the projection formulas, i.e.\ the projection square
\eqref{eq:projection-square}
is left Beck--Chevalley when $ f\in \sal $ and
the transpose of the projection
square is right Beck--Chevalley when $ f\in \kilib $;
and of the $\varphi$ whose underlying $1$-morphism of $\D_{\B}$ lies in the
image of $\iota^{\B}$.

Moreover, when the underlying object of $ d $ lies in the image of
$ \iota ^{\B} $, the projection formulas can be checked on generators
of $ \sal $ and $ \kilib $ under composition.
\end{cor}

We explain informally why \cref{cor:6ff-3ff} holds, writing as if the values
of $d$ had objects. By \cref{cor:hybrid-calg}, the condition on $d$ beyond the
underlying presheaf is that the naturality square of the $1$-morphism
$\theta\colon \fgtomit{d} \to [\fgtomit{d},\fgtomit{d}]$
at $f$ has an invertible mate with respect to
$f_{\sharp} \dashv f^{*}$
for
$f \in \sal$,
and with respect to
$f^{*} \dashv f_{*}$
for
$f \in \kilib$.
An object $\varphi$ of $[d,d](X)$ is a family of $1$-morphisms
$\varphi_{T}\colon d(T) \to d(T)$
for
$t\colon T \to X$,
compatible with the restrictions, and $\theta_{X}(A)$ is the family of the
$1$-morphisms
$- \otimes t^{*}A$.
Let
$f\colon X \to Y$
be a morphism of $\sal$, and let
\begin{equation*}
\begin{tikzcd}
X' \ar[r, "s'"] \ar[d, "f'"'] & X \ar[d, "f"] \\
S \ar[r, "s"'] & Y
\end{tikzcd}
\end{equation*}
be a pullback square of $\C$. The $1$-morphism
$f^{*}\colon [d,d](Y) \to [d,d](X)$
sends a family $\psi$ to the family whose component at
$t\colon T \to X$
is the component of $\psi$ at
$f \circ t$.
We claim that the left adjoint
$f_{\sharp}\colon [d,d](X) \to [d,d](Y)$
of $f^{*}$ sends a family $\varphi$ to the family with the component
\begin{equation*}
(f_{\sharp}\varphi)_{S} \simeq f'_{\sharp} \circ \varphi_{X'} \circ
f'^{*}\colon d(S) \longrightarrow d(X') \longrightarrow d(X')
\longrightarrow d(S)
\end{equation*}
at $s$.
These components are then
compatible with the restrictions by base change for
$d$.

Indeed,
the object $f_{\sharp}\varphi$ is determined by the property that the
morphisms
$f_{\sharp}\varphi \to \psi$
correspond to the morphisms
$\varphi \to f^{*}\psi$,
for every object $\psi$ of $[d,d](Y)$. A morphism between families consists
of compatible $2$-morphisms between the components. We check the property
for the family with the components above. By the adjunction
$f'_{\sharp} \dashv f'^{*}$
between $d(X')$ and $d(S)$, a $2$-morphism
\begin{equation*}
f'_{\sharp} \circ \varphi_{X'} \circ f'^{*} \Longrightarrow \psi_{S}
\end{equation*}
between $1$-morphisms
$d(S) \to d(S)$
corresponds to a $2$-morphism
\begin{equation*}
\varphi_{X'} \circ f'^{*} \Longrightarrow f'^{*} \circ \psi_{S} \simeq
\psi_{X'} \circ f'^{*}
\end{equation*}
between $1$-morphisms
$d(S) \to d(X')$,
where the equivalence is the compatibility of $\psi$ with the restriction
$f'^{*}$. Such $2$-morphisms for all $s$ correspond to $2$-morphisms
$\varphi_{T} \Rightarrow \psi_{T}$
for all
$t\colon T \to X$,
i.e.\ to a morphism
$\varphi \to f^{*}\psi$.

By the formula for $f_{\sharp}$,
$f_{\sharp}\theta_{X}(A)$
sends
$B \in d(S)$
to
$f'_{\sharp}(f'^{*}B \otimes s'^{*}A)$,
while
$\theta_{Y}(f_{\sharp}A)$
sends $B$ to
$B \otimes s^{*}f_{\sharp}A \simeq B \otimes f'_{\sharp}s'^{*}A$.
The comparison between the two is in fact equivalent to the
projection map of $d$ at $f'$, and for
$s = \mathrm{id}_{Y}$
the projection map of $d$ at $f$.

This explanation is not a proof for two reasons. First, the values of $d$
are objects of an arbitrary $\B$, with no objects of their own, and $[d,d]$
is defined by a universal property in $\D_{\B}$. So the families and the
formula for $f_{\sharp}\varphi$ have to be replaced by statements about
$1$-morphisms into $[d,d](Y)$. Second, the explanation compares only the
sources and the targets of two $2$-morphisms, and a commutative square of
$\B$ is not determined by its edges. The projection square is defined by the
commutative algebra structure of $f^{*}$, and the naturality square of
$\theta$ by the internal hom of $\D_{\B}$. An equivalence between the two has
to be obtained from the functoriality of these constructions.
The second point involves numerous calculations on equivalences of squares,
which can not be omitted for coherence reasons.
We apologize to the reader for the length of the proof.

\begin{rmk}
\label{rmk:6ff-monoidality}
The projection formulas ask for adjunctions in $\B$, not for adjunctions of
commutative algebras. For $d$ in the image of
$\mathrm{CAlg}(\iota^{\B})$
and $f \in \sal$, the left adjoint
$f_{\sharp}$ is not symmetric monoidal in general. Indeed, the left mates
$f_{\sharp}(A \otimes B) \to f_{\sharp}A \otimes f_{\sharp}B$
and
$f_{\sharp}\mathbb{1} \to \mathbb{1}$
of the squares that express the compatibility of $f^{*}$ with the
multiplications and with the units need not be invertible, also for
six-functor formalisms.
\end{rmk}

The rest of the subsection is devoted to the proof of
\proofref{cor:6ff-3ff}.

\subsubsection*{Restriction to the slices}

The functors $f^{*}$ between the \twoFF{}s on the slices refine to symmetric
monoidal functors, so that the restriction of presheaves to a slice preserves
the image of
$\mathrm{CAlg}(\iota^{\B})$
(\cref{lem:6ff-slice-3ff}). We show this first, and then Frobenius reciprocity
for the restrictions of presheaves.

We make the tensor products on the slices functorial along the pullbacks
$f^{\times}$, like the \twoFF{} of \twoFF{}s. Symmetric monoidal structures on
functors between cartesian symmetric monoidal $\infty$-categories are
conditions, the preservation of finite products \cite[Cor.~2.4.1.8]{ha}, also
under $(\Cat,\times)$ when the unit $1$-morphisms from $(\Cat,\times)$ are
fully faithful, as the identity functor of $\Cat$ has a contractible space of
endomorphisms \cite[Thm.~10.1]{barwickschommerpries2021unicity}. So
the $(\C_{/X},\times)$ form a functor to
$\mathrm{CAlg}(\ucat\Cat,\times)$
along the right adjoints $f^{\times}$ of \cref{lem:6ff-slices-gs}(1)
\cite[Cor.~2.4.1.9, Rem.~2.4.2.6]{ha}. Composing with $\PSh(-,\Cat)$
(\cref{lem:presentable-psh-monoidal}) and tensoring with $(\B,\otimes)$ gives
a functor
$X \mapsto (\D_{\B,X},\otimes)$.
For $\B = \Cat$, the values are again cartesian, with the fully faithful
unit
$K \mapsto \underline{K}$,
as $\mathrm{id}_{X}$ is terminal and
$h_{S} \otimes h_{T} \simeq h_{S \times_{X} T}$
for $S, T \in \C_{/X}$. So the value at $X$ is equivalent to
\eqref{eq:6ff-tensor-base-change} for $\C_{/X}$, and whether we use
$\presh{f}^{*} = \Lan_{f^{\times}}$
or the restriction
$(\Sigma_{f}\opcat)^{\natural}$
of \cref{lem:base-change-monoidal}(1) does not matter, by
\cref{def:6ff-slice-functors}. Tensoring with $(\B,\otimes)$ gives the same
for every $\B$.

\begin{lem}
\label{lem:6ff-slice-monoidal}
Let
$f\colon X \to Y$
be a morphism of $\C$. Then
$f^{*}\colon \twoFFcat^{\B}_{Y} \to \twoFFcat^{\B}_{X}$
refines to a $1$-morphism
$(\twoFFcat^{\B}_{Y},\circledast_{Y}) \to (\twoFFcat^{\B}_{X},\circledast_{X})$
of $\mathrm{CAlg}(\tprl)$ together with a refinement of the commutative square
\eqref{eq:6ff-slice-pullback} to an equivalence of $1$-morphisms
$(\D_{\B,Y},\otimes) \to (\twoFFcat^{\B}_{X},\circledast_{X})$
of $\mathrm{CAlg}(\tprl)$, uniquely up to a contractible space of choices.
Moreover, the refinement is compatible with composition in $ \C $.
\end{lem}

\begin{proof}
The $1$-morphism
$L^{\B}_{X}\presh{f}^{*}\colon (\D_{\B,Y},\otimes) \to
(\twoFFcat^{\B}_{X},\circledast_{X})$
of $\mathrm{CAlg}(\tprl)$ has an underlying functor equivalent to
$f^{*}L^{\B}_{Y}$
by \eqref{eq:6ff-slice-pullback}, which makes the classes
$(J^{\B}_{\sal_{Y}},K^{\B}_{\kilib_{Y}},Q^{\B}_{Y})$
of \cref{prop:6ff-coefficients} for $\C_{/Y}$ left adjoints,
right adjoints and
\dBC{},
as $L^{\B}_{Y}$ does and $f^{*}$ refines to a functor of
$(\infty,2)$-categories.
So by the universal property of the refinement of $L^{\B}_{Y}$
(\cref{cor:hybrid-universal}), the space of pairs of a $1$-morphism
$G\colon (\twoFFcat^{\B}_{Y},\circledast_{Y}) \to
(\twoFFcat^{\B}_{X},\circledast_{X})$
of $\mathrm{CAlg}(\tprl)$ and an equivalence
$L^{\B}_{X}\presh{f}^{*} \simeq GL^{\B}_{Y}$
of $1$-morphisms of $\mathrm{CAlg}(\tprl)$ is contractible. For such a pair,
this equivalence and \eqref{eq:6ff-slice-pullback} give
$\fgt{G}L^{\B}_{Y} \simeq f^{*}L^{\B}_{Y}$,
where $f^{*}$ is a $1$-morphism of $\tprl$ (\cref{thm:6ff-2ff-of-2ffs}(1)). As
restriction along $L^{\B}_{Y}$ is
a locally full inclusion (\cref{lem:hybrid-maps-out}),
hence the inclusion of a union of components on cores, the space of equivalences
$\fgt{G} \simeq f^{*}$
inducing this one is contractible. This gives the refinements and their
uniqueness.

For a composite
$f = ee'$,
the composite of the refinements for $e$ and $e'$, with the pasting of the
refinements of the squares \eqref{eq:6ff-slice-pullback} for $e'$ and $e$, is
such a pair for $f$, as the values of the functor
$X \mapsto (\D_{\B,X},\otimes)$
and of the functor of \cref{cor:6ff-functoriality-coefficients}(2) compose,
and
$f^{\times} \simeq e'^{\times}e^{\times}$.
So the pair is equivalent to the refinement for $f$.
\end{proof}

\begin{lem}[restriction of \threeFF{}s]
\label{lem:6ff-slice-3ff}
Let
$f\colon X \to Y$
be a morphism of $\C$, and let $A$ be a commutative algebra of
$(\ucat\twoFFcat^{\B}_{Y},\circledast_{Y})$.
Then there is an equivalence
$\presh{f}^{*}\iota^{\B}_{Y}A \simeq \iota^{\B}_{X}f^{*}A$
of commutative algebras of
$(\ucat\D_{\B,X},\otimes)$,
for the symmetric monoidal functor $\presh{f}^{*}$ of presheaves and the
refinement of $f^{*}$ of \cref{lem:6ff-slice-monoidal}. In particular, for a
commutative algebra $d$ of
$(\ucat\D_{\B},\otimes)$
in the image of
$\mathrm{CAlg}(\iota^{\B})$
and
$X \in \C$,
the commutative algebra $d|_{X}$ lies in the image of
$\mathrm{CAlg}(\iota^{\B}_{X})$.
\end{lem}

\begin{proof}
By \cref{lem:6ff-slice-monoidal}, there is a commutative square
$L^{\B}_{X}\presh{f}^{*} \simeq f^{*}L^{\B}_{Y}$
of $1$-morphisms of $\mathrm{CAlg}(\tprl)$ that refines
\eqref{eq:6ff-slice-pullback}.
On commutative algebras, the commutative square induces a commutative square
\begin{equation*}
\mathrm{CAlg}(L^{\B}_{X})\mathrm{CAlg}(\presh{f}^{*}) \simeq
\mathrm{CAlg}(f^{*})\mathrm{CAlg}(L^{\B}_{Y})
\end{equation*}
of functors. Let
\begin{equation*}
\beta\colon \mathrm{CAlg}(\presh{f}^{*})\mathrm{CAlg}(\iota^{\B}_{Y})
\Longrightarrow
\mathrm{CAlg}(\iota^{\B}_{X})\mathrm{CAlg}(f^{*})
\end{equation*}
be the right mate of the induced square with respect to the adjunctions
$\mathrm{CAlg}(L^{\B}_{Y}) \dashv \mathrm{CAlg}(\iota^{\B}_{Y})$
and
$\mathrm{CAlg}(L^{\B}_{X}) \dashv \mathrm{CAlg}(\iota^{\B}_{X})$
of \cref{rmk:hybrid-circledast}. The units and counits of these adjunctions
are the units and counits of
$L^{\B}_{Y} \dashv \iota^{\B}_{Y}$
and
$L^{\B}_{X} \dashv \iota^{\B}_{X}$
on underlying objects \cite[Prop.~7.3.2.5, Rem.~7.3.2.13]{ha}. So the
underlying natural transformation of $\beta$ is the right mate of
\eqref{eq:6ff-slice-pullback}, which is equivalent to the commutative square
\eqref{eq:6ff-slice-star} (\cref{prop:6ff-slice-adjunctions}(2)).
As the forgetful functor of commutative
algebras is conservative \cite[Lemma~3.2.2.6]{ha}, $\beta$ is invertible. The
component of $\beta$ at $A$ is the equivalence of the statement. The last
claim is the case of
$x\colon X \to \mathrm{pt}$,
under the identification of $\C_{/\mathrm{pt}}$ with $\C$.
\end{proof}

\begin{lem}[Frobenius reciprocity]
\label{lem:6ff-slice-frobenius}
Let
$f\colon X \to Y$
be a morphism of $\C$. For
$w \in \D_{\B,Y}$
and
$z \in \D_{\B,X}$,
let
\begin{equation*}
p_{w,z}\colon \presh{f}_{\sharp}(\presh{f}^{*}w \otimes z) \longrightarrow
\presh{f}_{\sharp}(\presh{f}^{*}w \otimes \presh{f}^{*}\presh{f}_{\sharp}z)
\simeq
\presh{f}_{\sharp}\presh{f}^{*}(w \otimes \presh{f}_{\sharp}z)
\longrightarrow
w \otimes \presh{f}_{\sharp}z
\end{equation*}
be the composite of the image under $\presh{f}_{\sharp}$ of
$\presh{f}^{*}w$ tensored with the unit at $z$, the image under
$\presh{f}_{\sharp}$ of the equivalence of the symmetric monoidal structure
of
$\presh{f}^{*}\colon (\D_{\B,Y},\otimes) \to (\D_{\B,X},\otimes)$
at $w$ and $\presh{f}_{\sharp}z$, and the counit at
$w \otimes \presh{f}_{\sharp}z$.
Then $p_{w,z}$ is invertible.
\end{lem}

\begin{proof}
As
$\C_{/X} \simeq (\C_{/Y})_{/f}$
over $\C_{/Y}$, $\Sigma_{f}$ is a right fibration
\cite[Cor.~2.1.2.2]{htt}, dualized. So $\Sigma_{f}\opcat$ is a cocartesian
fibration whose fibre over
$s\colon S \to Y$
is the space
$\mapp_{\C_{/Y}}(s,f)$
\cite[Prop.~2.4.2.4, \S 1.2.2, Cor.~4.2.1.8]{htt},
on which $\presh{f}^{*}w$ is constant with value
$w(S)$ (\cref{def:6ff-slice-functors}).
By \cref{cor:6ff-functoriality-coefficients}(1) and
\cite[Prop.~4.3.3.10]{htt} for
$\Sigma_{f}\opcat$
and
$\mathrm{id}_{(\C_{/Y})\opcat}$,
the unit
$z \to \presh{f}^{*}\presh{f}_{\sharp}z$
exhibits
$(\presh{f}_{\sharp}z)(S)$
as the colimit in $\B$ of the restriction of $z$ to this fibre, with the
components
$z(\sigma) \to (\presh{f}_{\sharp}z)(S)$,
$\sigma \in \mapp_{\C_{/Y}}(s,f)$,
as colimit maps. By a triangle identity, the component
$(\presh{f}_{\sharp}\presh{f}^{*}w)(S) \to w(S)$
of the counit restricts along each colimit map
$w(S) \simeq (\presh{f}^{*}w)(\sigma) \to (\presh{f}_{\sharp}\presh{f}^{*}w)(S)$
to the identity. By \cref{lem:base-change-monoidal}(3) for $\C_{/X}$ and
$\C_{/Y}$, the evaluations at the objects of $\C_{/X}$ and $\C_{/Y}$ refine to
symmetric monoidal functors, naturally in the object. By
\cref{lem:base-change-monoidal}(3) for $\Sigma_{f}$, the evaluation at $\sigma$
after $\presh{f}^{*}$ is equivalent to the evaluation at $s$, also as
symmetric
monoidal functors and naturally in $\sigma$ in the fibre over $s$. So the
component of
$p_{w,z}$ at $S$
restricts along the colimit map at $\sigma$ to $w(S)$ tensored with the colimit
map at $\sigma$. That is, the component of $p_{w,z}$ at $S$ is the canonical
map
\begin{equation*}
\colim_{\sigma \in \mapp_{\C_{/Y}}(s,f)}\bigl(w(S) \otimes z(\sigma)\bigr)
\longrightarrow
w(S) \otimes \Bigl(\colim_{\sigma \in \mapp_{\C_{/Y}}(s,f)}z(\sigma)\Bigr) \ ,
\end{equation*}
which is invertible, as the tensor product of the commutative algebra
$(\B,\otimes)$ of $\tprl$ preserves small colimits in each variable. As
invertibility in
$\D_{\B,Y}$ is tested on components, $p_{w,z}$ is invertible.
\end{proof}

\subsubsection*{Multilinearity and projection formulas}

\begin{prop}[multilinearity and projection formulas]
\label{prop:6ff-multilinear-projection}
Let $d$ be a commutative algebra of
$(\ucat\D_{\B},\otimes)$
whose underlying object $\fgtomit{d}$ lies in the image of $\iota^{\B}$.
Let
$\theta\colon \fgtomit{d} \to [\fgtomit{d}, \fgtomit{d}]$
correspond under \eqref{eq:hybrid-internal-hom} to the multiplication
$m\colon \fgtomit{d} \otimes \fgtomit{d} \to \fgtomit{d}$
of $d$.

Let
$f\colon X \to Y$
be a morphism of $\sal$.
We draw the naturality square of $ \theta $ at $ f $, a commutative square
in $ \B $
\begin{equation}
\label{eq:square-matching-theta-naturality-square}
\begin{tikzcd}
d(Y) \ar[r, "f ^{*}"] \ar[d, "\theta_{Y}"'] & d(X) \ar[d, "\theta_{X}"]
\ar[dl, Rightarrow, shorten=5mm]\\
{[d, d](Y)} \ar[r, "f ^{*}"'] & {[d, d](X)} \ .
\end{tikzcd}
\end{equation}

If the naturality square
\eqref{eq:square-matching-theta-naturality-square}
is left Beck--Chevalley,
then the projection square \eqref{eq:projection-square} of $ d $ at $ f $ is
left Beck--Chevalley.
Conversely, if the projection square of $ d $
at every base change of $ f $ is left Beck--Chevalley,
then the naturality square
\eqref{eq:square-matching-theta-naturality-square}
is left Beck--Chevalley.

The same holds for
$f \in \kilib$, with the right mates of the transposed squares
in place of the left mates.
\end{prop}

In the rest of this subsection, $d$ is a commutative algebra of
$(\ucat\D_{\B},\otimes)$
whose underlying object $\fgtomit{d}$ lies in the image of $\iota^{\B}$, and
$\theta$ and $m$ are as in \cref{prop:6ff-multilinear-projection}. Let
\begin{equation*}
e\colon \fgtomit{d} \otimes [\fgtomit{d},\fgtomit{d}] \longrightarrow
[\fgtomit{d},\fgtomit{d}] \otimes \fgtomit{d}
\longrightarrow \fgtomit{d}
\end{equation*}
be the composite of the symmetry with the evaluation, the $1$-morphism that
corresponds to the identity of
$[\fgtomit{d},\fgtomit{d}]$
under \eqref{eq:hybrid-internal-hom}. The
source of $e$ has the factor $\fgtomit{d}$ on the left, so that the squares
of $e$ have the shape of the projection square \eqref{eq:projection-square}.
For
$S \in \C$,
we regard the component $e_{S}$ of $e$ as a $1$-morphism
$d(S) \otimes [d,d](S) \to d(S)$
of $\B$, through the equivalence
$(z \otimes z')(S) \simeq z(S) \otimes z'(S)$
of \cref{lem:base-change-monoidal}(3), natural in
$z, z' \in \D_{\B}$
and $S$. The object
$[\fgtomit{d},\fgtomit{d}]$
lies in the image of $\iota^{\B}$, by
\eqref{eq:hybrid-monoidal-hom} for the refinement of $L^{\B}$ to a
$1$-morphism
$(\D_{\B},\otimes) \to (\twoFFcat^{\B}(\C),\circledast)$
of $\mathrm{CAlg}(\tprl)$ (\cref{cor:6ff-circledast},
\cref{thm:hybrid-monoidal}). For a morphism $f$ of $\C$, we write $f^{*}$
for the value at $f$ of each of the presheaves $\fgtomit{d}$ and
$[\fgtomit{d},\fgtomit{d}]$,
and
$f_{\sharp}$, $f_{*}$ for the adjoints of $f^{*}$, as in
\cref{rmk:6ff-coefficients-presheaves}. We give the source and the target of
$f^{*}$ at each use.

We will prove \proofref{prop:6ff-multilinear-projection} after
\cref{lem:6ff-projection-evaluation}. The proof has five steps.
\begin{enumerate}
\item We will show that the projection square of $d$ at $f$ is equivalent to
a vertical pasting of two commutative squares
(\cref{lem:6ff-projection-evaluation}), as
$m \simeq e \circ (\mathrm{id} \otimes \theta)$.
The upper
square is the tensor product of $d(Y)$ with the naturality square
\eqref{eq:square-matching-theta-naturality-square}. The lower square is built
from $e$. We will call the lower square the evaluation square
\eqref{eq:6ff-evaluation-square} at $f$.
\item We will show that the restriction to the slice $\C_{/Y}$ preserves
internal homs (\cref{lem:6ff-slice-internal-hom}), and so the three squares
of the first step (\cref{lem:6ff-slice-reduction}). In $\C_{/Y}$, the
morphism $f$ is a morphism to the terminal object. So in the next two steps
we will assume that
$Y = \mathrm{pt}$.
\item For
$f \in \sal$,
we will show that the evaluation square at $f$ is left Beck--Chevalley
(\cref{lem:6ff-evaluation-squares}), as the factor $d(\mathrm{pt})$ is the
value of a constant presheaf (\cref{lem:6ff-slice-constant}). So if the
naturality square \eqref{eq:square-matching-theta-naturality-square} is left
Beck--Chevalley, then the vertical pasting is left Beck--Chevalley, which
gives the first implication.
\item For the converse, let
$\beta\colon f_{\sharp} \circ \theta_{X} \Rightarrow
\theta_{\mathrm{pt}} \circ f_{\sharp}$
be the left mate of the naturality square
\eqref{eq:square-matching-theta-naturality-square}, a $2$-morphism between
$1$-morphisms
$d(X) \to [d,d](\mathrm{pt})$.
For
$S \in \C$,
with the morphism
$s\colon S \to \mathrm{pt}$,
the functor
$p \mapsto e_{S} \circ \bigl(\mathrm{id} \otimes (s^{*} \circ p)\bigr)$
sends $1$-morphisms
$d(X) \to [d,d](\mathrm{pt})$
to $1$-morphisms
$d(S) \otimes d(X) \to d(S)$.
We will show that $\beta$ is invertible if its images under these functors
are invertible for all $S$ (\cref{lem:6ff-evaluation-detection}). Let $f'$ be
the base change of $f$ along $s$. By the first and the third step for $f'$,
we will show that the image of $\beta$ for $S$ is invertible if the
projection square of $d$ at $f'$ is left Beck--Chevalley.
\item We will show that projection squares compose
(\cref{lem:6ff-projection-composition}), which gives the last claim of
\cref{cor:6ff-3ff}.
\end{enumerate}

For a commutative algebra
$(\mathcal{V},\otimes)$
of $\tprl$ and
$z \in \mathcal{V}$,
$[z,-]$ is right adjoint to
$- \otimes z$,
by an adjunction whose equivalence \eqref{eq:adjunction-homs} is equivalent
to \eqref{eq:hybrid-internal-hom} for fixed $z$
(\cref{lem:hybrid-partial-adjoints}). For
$g\colon y \to [z,x]$,
we say that $g$ corresponds to its image
$y \otimes z \to x$
under \eqref{eq:hybrid-internal-hom}. The component at $x$ of the counit of
$- \otimes z \dashv [z,-]$
corresponds to the identity of $[z,x]$. A $1$-morphism
$g\colon y \to [z,x]$
corresponds to the composite of
$g \otimes \mathrm{id}_{z}$
with the component at $x$ of the counit. As \eqref{eq:hybrid-internal-hom}
is an equivalence of hom-$\infty$-categories, the same holds for
$2$-morphisms between $1$-morphisms
$y \to [z,x]$.
We write $[-,-]$ for the internal homs of
$(\D_{\B,X},\otimes)$,
for all
$X \in \C$,
and of
$(\B,\otimes)$.
In the rest of this subsection, we write every composite of $1$-morphisms
with $\circ$.

The tensor product of $\B$ refines to a functor
$\B \times \B \to \B$
of $(\infty,2)$-categories (\cref{lem:presentable-monoidal}). For commutative
squares $A$ and $A'$ of $\B$, we write
$A \otimes A'$
for the image of the pair $(A,A')$ under this functor, a commutative square
of $\B$. For
$b \in \B$,
we write
$b \otimes A$
for the tensor product of the identity square of $b$ with $A$. The tensor
product of commutative squares is compatible with horizontal and vertical
pasting in both variables. Functors of $(\infty,2)$-categories preserve
adjunctions and the mates formed with them. So the left mate of
$A \otimes A'$
is the tensor product of the left mates of $A$ and of $A'$. In particular,
if $A$ is left Beck--Chevalley, then
$b \otimes A$
is left Beck--Chevalley, and the left mate of
$b \otimes A$
is the tensor product of $\mathrm{id}_{b}$ with the left mate of $A$. The
same holds for the right mates of the transposes.

The following lemma shows that the restrictions between the slices preserve
internal homs.

\begin{lem}[restriction of internal homs]
\label{lem:6ff-slice-internal-hom}
Let
$f\colon X \to Y$
be a morphism of $\C$, and let
$w, v \in \D_{\B,Y}$.
Let
\begin{equation*}
\chi\colon \presh{f}^{*}([w,v]) \longrightarrow
[\presh{f}^{*}(w),\presh{f}^{*}(v)]
\end{equation*}
correspond under \eqref{eq:hybrid-internal-hom} to the composite
\begin{equation*}
\presh{f}^{*}([w,v]) \otimes \presh{f}^{*}(w) \longrightarrow
\presh{f}^{*}([w,v] \otimes w) \longrightarrow \presh{f}^{*}(v) \ ,
\end{equation*}
where the first arrow is the symmetric monoidal structure of $ \presh{f}^{*} $,
and the second is $ \presh{f}^{*} $ of the evaluation
$ [w, v]\otimes w \to v $.
Then $\chi$ is invertible.
\end{lem}

\begin{proof}
Let $\mu$ be the symmetric monoidal structure of
$\presh{f}^{*}\colon (\D_{\B,Y},\otimes) \to (\D_{\B,X},\otimes)$,
with the components
$\mu_{z,z'}\colon \presh{f}^{*}(z) \otimes \presh{f}^{*}(z') \to
\presh{f}^{*}(z \otimes z')$.
Let
$k\colon [w,v] \otimes w \to v$
be the evaluation, the $1$-morphism that corresponds to the identity of
$[w,v]$ under \eqref{eq:hybrid-internal-hom}. So $\chi$ corresponds to
$\presh{f}^{*}(k) \circ \mu_{[w,v],w}$.
Let $\eta$ and $\varepsilon$ be the unit and the counit of
$\presh{f}_{\sharp} \dashv \presh{f}^{*}$.
Let
$u \in \D_{\B,X}$.
By \eqref{eq:adjunction-homs} and \eqref{eq:hybrid-internal-hom},
\begin{align*}
\Hom(u,\presh{f}^{*}([w,v])) &\simeq \Hom(\presh{f}_{\sharp}(u),[w,v])
\simeq \Hom(\presh{f}_{\sharp}(u) \otimes w,v) \ , \\
\Hom(u,[\presh{f}^{*}(w),\presh{f}^{*}(v)]) &\simeq
\Hom(u \otimes \presh{f}^{*}(w),\presh{f}^{*}(v)) \simeq
\Hom(\presh{f}_{\sharp}(u \otimes \presh{f}^{*}(w)),v) \ .
\end{align*}
We show that under these equivalences, postcomposition with $\chi$
corresponds to precomposition with the composite
\begin{equation*}
p'\colon \presh{f}_{\sharp}(u \otimes \presh{f}^{*}(w)) \longrightarrow
\presh{f}_{\sharp}\bigl(\presh{f}^{*}(\presh{f}_{\sharp}(u)) \otimes
\presh{f}^{*}(w)\bigr)
\simeq \presh{f}_{\sharp}\bigl(\presh{f}^{*}(\presh{f}_{\sharp}(u) \otimes
w)\bigr)
\longrightarrow \presh{f}_{\sharp}(u) \otimes w
\end{equation*}
of
$\presh{f}_{\sharp}(\eta_{u} \otimes \mathrm{id}_{\presh{f}^{*}(w)})$,
the image of
$\mu_{\presh{f}_{\sharp}(u),w}$
under $\presh{f}_{\sharp}$ and the component
$\varepsilon_{\presh{f}_{\sharp}(u) \otimes w}$.
Let
$\alpha\colon u \to \presh{f}^{*}([w,v])$
be a $1$-morphism. Let
$\alpha'\colon \presh{f}_{\sharp}(u) \to [w,v]$
correspond to $\alpha$ under \eqref{eq:adjunction-homs}, so that
$\alpha \simeq \presh{f}^{*}(\alpha') \circ \eta_{u}$.
Let
$\alpha''\colon \presh{f}_{\sharp}(u) \otimes w \to v$
correspond to $\alpha'$ under \eqref{eq:hybrid-internal-hom}, so that
$\alpha'' \simeq k \circ (\alpha' \otimes \mathrm{id}_{w})$.
By the definition of $\chi$, the $1$-morphism
$\chi \circ \alpha$
corresponds to
$\presh{f}^{*}(k) \circ \mu_{[w,v],w} \circ (\alpha \otimes
\mathrm{id}_{\presh{f}^{*}(w)})$.
The image of this $1$-morphism in
$\Hom(\presh{f}_{\sharp}(u \otimes \presh{f}^{*}(w)),v)$
is
\begin{align*}
&\varepsilon_{v} \circ \presh{f}_{\sharp}\bigl(\presh{f}^{*}(k)
\circ \mu_{[w,v],w} \circ (\alpha \otimes
\mathrm{id}_{\presh{f}^{*}(w)})\bigr) \\
\simeq{}& \varepsilon_{v} \circ \presh{f}_{\sharp}\bigl(\presh{f}^{*}(k)
\circ \mu_{[w,v],w} \circ (\presh{f}^{*}(\alpha') \otimes
\mathrm{id}_{\presh{f}^{*}(w)}) \circ (\eta_{u} \otimes
\mathrm{id}_{\presh{f}^{*}(w)})\bigr) \\
\simeq{}& \varepsilon_{v} \circ
\presh{f}_{\sharp}\bigl(\presh{f}^{*}(\alpha'') \circ
\mu_{\presh{f}_{\sharp}(u),w} \circ (\eta_{u} \otimes
\mathrm{id}_{\presh{f}^{*}(w)})\bigr) \simeq \alpha'' \circ p' \ ,
\end{align*}
by the substitution
$\alpha \simeq \presh{f}^{*}(\alpha') \circ \eta_{u}$,
then the naturality of $\mu$, and then the naturality of $\varepsilon$.
These equivalences are
natural in $\alpha$, as functors of hom-$\infty$-categories.

Let $\sigma$ be the symmetry of $\otimes$, with the components
$\sigma_{z,z'}\colon z \otimes z' \to z' \otimes z$.
As $\mu$ is a symmetric monoidal structure \cite[Def.~2.1.3.7]{ha}, there
are equivalences
\begin{equation*}
\presh{f}^{*}(\sigma_{z,z'}) \circ \mu_{z,z'} \simeq \mu_{z',z} \circ
\sigma_{\presh{f}^{*}(z),\presh{f}^{*}(z')}
\end{equation*}
for
$z, z' \in \D_{\B,Y}$.
With the naturality of $\sigma$ and of $\varepsilon$, these equivalences give
\begin{equation*}
p' \simeq \sigma_{w,\presh{f}_{\sharp}(u)} \circ p_{w,u} \circ
\presh{f}_{\sharp}(\sigma_{u,\presh{f}^{*}(w)})
\end{equation*}
for the $1$-morphism $p_{w,u}$ of \cref{lem:6ff-slice-frobenius}, which is
invertible. So postcomposition with $\chi$ is an equivalence
$\Hom(u,\presh{f}^{*}([w,v])) \simeq
\Hom(u,[\presh{f}^{*}(w),\presh{f}^{*}(v)])$
for every $u$, and $\chi$ is invertible (\cref{lem:yoneda}(1)).
\end{proof}

The following lemma tests on internal homs whether a $1$-morphism out of a
tensor product with a constant presheaf lies in the image.

\begin{lem}[constant presheaves]
\label{lem:6ff-slice-constant}
Let
$b \in \B$,
and let
$\underline{b} \in \D_{\B}$
be the constant functor with value $b$.
\begin{enumerate}
\item There is an equivalence
$[\underline{b},-] \simeq ([b,-])_{\natural}$
of endofunctors of
$\ucat\D_{\B}$
under which the counit of
$- \otimes \underline{b} \dashv [\underline{b},-]$
corresponds to the counit of the adjunction
$(- \otimes b)_{\natural} \dashv ([b,-])_{\natural}$
given by postcomposition with the underlying adjunction of
$- \otimes b \dashv [b,-]$
\eqref{eq:hom-adjunctions}, through the equivalences
$(z \otimes \underline{b})(S) \simeq z(S) \otimes b$
of \cref{lem:base-change-monoidal}(3), natural in
$z \in \ucat\D_{\B}$
and
$S \in \C$.
\item Let
$z, z' \in \D_{\B}$
lie in the image of $\iota^{\B}$. Then
$\underline{b} \otimes z$
lies in the image of $\iota^{\B}$. Let
$a\colon \underline{b} \otimes z \to z'$
be a $1$-morphism of $\D_{\B}$, and let
$\tau\colon z \otimes \underline{b} \to \underline{b} \otimes z$
be the symmetry. If the $1$-morphism
$z \to [\underline{b},z']$
that corresponds to
$a \circ \tau$
under \eqref{eq:hybrid-internal-hom} lies in the image of
$\iota^{\B}$,
then $a$ lies in the image of $\iota^{\B}$.
\end{enumerate}
\end{lem}

\begin{proof}
(1) As $\C$ is an $\infty$-category,
$\ucat\D_{\B} \simeq \func(\C\opcat,\ucat\B)$.
By \cref{lem:base-change-monoidal}(3),
$(z \otimes \underline{b})(S) \simeq z(S) \otimes b$
naturally in
$z \in \ucat\D_{\B}$
and
$S \in \C$,
as
$\underline{b}(S) \simeq b$
naturally in $S$. So the underlying functor of
$- \otimes \underline{b}$
is equivalent to
$(- \otimes b)_{\natural}$.
The underlying functors of an adjunction of
$(\infty,2)$-categories form an adjunction
\cite[Prop.~2.1.5 and the remark after it]{abellanhaugsengmartini2026free}, so
$- \otimes \underline{b} \dashv [\underline{b},-]$
gives an adjunction between endofunctors of
$\ucat\D_{\B}$,
with the same counit, whose left adjoint is the underlying functor of
$- \otimes \underline{b}$.
The adjunction
$(- \otimes b)_{\natural} \dashv ([b,-])_{\natural}$
of the statement has the left adjoint
$(- \otimes b)_{\natural}$.
As the space of adjunctions with a given left adjoint is contractible
(\cref{thm:adj-lifting}(1)), the right adjoints
$[\underline{b},-]$
and
$([b,-])_{\natural}$
are equivalent, compatibly with the counits.

(2) By \cref{lem:base-change-monoidal}(3), there is an equivalence
$(\underline{b} \otimes z)(S) \simeq b \otimes z(S)$,
natural in
$S \in \C$.
The functor
$b \otimes -$
refines to a functor of $(\infty,2)$-categories
(\cref{lem:presentable-monoidal}), which preserves adjunctions and the mates
formed with them. The object $z$ satisfies conditions (1)--(3) of
\cref{rmk:6ff-coefficients-presheaves}.
So
$\underline{b} \otimes z$
satisfies conditions (1)--(3).

Let
$\psi\colon z \to [\underline{b},z']$
correspond to
$a \circ \tau$.
Let
$n\colon [\underline{b},z'] \otimes \underline{b} \to z'$
be the component at $z'$ of the counit of
$- \otimes \underline{b} \dashv [\underline{b},-]$.
Then
$a \circ \tau \simeq n \circ (\psi \otimes \mathrm{id}_{\underline{b}})$,
so
\begin{equation*}
a \simeq n \circ (\psi \otimes \mathrm{id}_{\underline{b}}) \circ \tau^{-1}
\colon \underline{b} \otimes z \longrightarrow z \otimes \underline{b}
\longrightarrow [\underline{b},z'] \otimes \underline{b} \longrightarrow z'
\ .
\end{equation*}
Let $\varepsilon$ be the counit of
$- \otimes b \dashv [b,-]$
on $\B$. Let
$g\colon S' \to S$
be a morphism of $\sal$. The $1$-morphisms
$g^{*}\colon z(S) \to z(S')$
and
$g^{*}\colon z'(S) \to z'(S')$
have left adjoints $g_{\sharp}$ in $\B$. The naturality square of $a$ at $g$
is the vertical pasting of the naturality squares of $\tau^{-1}$, of
$\psi \otimes \mathrm{id}_{\underline{b}}$
and of $n$ at $g$. Through the equivalences of
\cref{lem:base-change-monoidal}(3) and of (1), natural in $S$,
this vertical pasting
is equivalent to the vertical pasting
\begin{equation*}
\begin{tikzcd}[column sep=huge]
b \otimes z(S) \ar[r, "\mathrm{id} \otimes g^{*}"] \ar[d, "\simeq"'] &
b \otimes z(S') \ar[d, "\simeq"] \\
z(S) \otimes b \ar[r, "g^{*} \otimes \mathrm{id}"]
\ar[d, "\psi_{S} \otimes \mathrm{id}"'] &
z(S') \otimes b \ar[d, "\psi_{S'} \otimes \mathrm{id}"] \\
{[b,z'(S)] \otimes b} \ar[r, "{[b,g^{*}] \otimes \mathrm{id}}"]
\ar[d, "\varepsilon"'] & {[b,z'(S')] \otimes b} \ar[d, "\varepsilon"] \\
z'(S) \ar[r, "g^{*}"'] & z'(S')
\end{tikzcd}
\end{equation*}
whose upper vertical edges are the components of $\tau^{-1}$ and whose lower
vertical edges are components of $\varepsilon$. The upper square has invertible
vertical edges, so the upper square is left Beck--Chevalley
(\cref{rmk:mates-equivalences}). The middle square is the image under
$- \otimes b$
of the naturality square of $\psi$ at $g$. The naturality square of $\psi$
at $g$ is left Beck--Chevalley, as $\psi$ lies in the image of
$\iota^{\B}$
(\cref{rmk:6ff-coefficients-presheaves}). So the middle square is left
Beck--Chevalley. The lower square is the naturality square of $\varepsilon$ at
$g^{*}\colon z'(S) \to z'(S')$.
The counit $\varepsilon$ is a natural transformation between functors of
$(\infty,2)$-categories
$\B \to \B$.
So the naturality squares of $\varepsilon$ treat $z'(S)$ and $z'(S')$ as
objects of $\B$ and $g^{*}$ as a $1$-morphism of $\B$, without reference to
$\C$. As $g^{*}$ has the left adjoint $g_{\sharp}$ in $\B$, $\varepsilon$ is
also natural at
$g_{\sharp}$ and at the unit and the counit of
$g_{\sharp} \dashv g^{*}$.
So the lower square is left Beck--Chevalley (\cref{lem:mates}(2)).
So the vertical pasting is left Beck--Chevalley
(\cref{lem:mate-correspondence}(2)), and the naturality square of $a$ at $g$
is left Beck--Chevalley.

Dually, let $g$ be a morphism of $\kilib$. The transposes of the three
squares are right Beck--Chevalley, by \cref{rmk:mates-equivalences}, as
$\psi$ lies in the image of $\iota^{\B}$, and by \cref{lem:mates}(1) for
the adjunction
$g^{*} \dashv g_{*}$.
So the transpose of the naturality square of $a$ at $g$ is right
Beck--Chevalley. By \cref{rmk:6ff-coefficients-presheaves}, $a$ lies in the
image of $\iota^{\B}$.
\end{proof}

Let
$f\colon X \to Y$
be a morphism of $\C$. The \emph{evaluation square} at $f$ is the vertical
pasting
\begin{equation}
\label{eq:6ff-evaluation-square}
\begin{tikzcd}[column sep=huge]
d(Y) \otimes {[d,d](Y)} \ar[r, "\mathrm{id} \otimes f^{*}"] \ar[d, equal] &
d(Y) \otimes {[d,d](X)} \ar[d, "f^{*} \otimes \mathrm{id}"] \\
d(Y) \otimes {[d,d](Y)} \ar[r, "f^{*} \otimes f^{*}"] \ar[d, "e_{Y}"'] &
d(X) \otimes {[d,d](X)} \ar[d, "e_{X}"] \\
d(Y) \ar[r, "f^{*}"'] & d(X)
\end{tikzcd}
\end{equation}
of the tensor product of the two degenerate commutative squares
\begin{equation}
\label{eq:6ff-degenerate-squares}
\begin{tikzcd}
d(Y) \ar[r, equal] \ar[d, equal] & d(Y) \ar[d, "f^{*}"] \\
d(Y) \ar[r, "f^{*}"'] & d(X)
\end{tikzcd}
\qquad \text{and} \qquad
\begin{tikzcd}
{[d,d](Y)} \ar[r, "f^{*}"] \ar[d, equal] & {[d,d](X)} \ar[d, equal] \\
{[d,d](Y)} \ar[r, "f^{*}"'] & {[d,d](X)}
\end{tikzcd}
\end{equation}
with the naturality square of $e$ at $f$, the lower square of
\eqref{eq:6ff-evaluation-square}. If both $1$-morphisms $f^{*}$ have left
adjoints $f_{\sharp}$ in $\B$, then
$\mathrm{id} \otimes f^{*}$
has the left adjoint
$\mathrm{id} \otimes f_{\sharp}$,
as for the projection square (\cref{def:6ff-projection}), and the left mate
of the evaluation square is a $2$-morphism
\begin{equation*}
f_{\sharp} \circ e_{X} \circ (f^{*} \otimes \mathrm{id}_{[d,d](X)})
\Longrightarrow e_{Y} \circ (\mathrm{id}_{d(Y)} \otimes f_{\sharp})
\end{equation*}
between $1$-morphisms
$d(Y) \otimes [d,d](X) \to d(Y)$.

Let
$Y \in \C$,
with the morphism
$y\colon Y \to \mathrm{pt}$.
Recall the restriction $z|_{Y}$ of an object or a $1$-morphism $z$ of
$\D_{\B}$ to the slice $\C_{/Y}$, defined before \cref{def:6ff-projection}.
A $1$-morphism $j|_{Y}$ has the component $j_{S}$ at
$s\colon S \to Y$.
Let
$j\colon z \to z'$
be a $1$-morphism of $\D_{\B}$, and let
$g\colon s' \to s$
be a morphism of $\C_{/Y}$, with
$s'\colon S' \to Y$.
The naturality square of $j|_{Y}$ at $g$ is the naturality square
\begin{equation*}
\begin{tikzcd}
z(S) \ar[r, "g^{*}"] \ar[d, "j_{S}"'] & z(S') \ar[d, "j_{S'}"] \\
z'(S) \ar[r, "g^{*}"'] & z'(S')
\end{tikzcd}
\end{equation*}
of $j$ at the morphism
$\Sigma_{y}(g)\colon S' \to S$
of $\C$. The same holds for a $1$-morphism
$j\colon z \otimes z' \to z''$
of $\D_{\B}$, with $j|_{Y}$ regarded as a $1$-morphism
$z|_{Y} \otimes z'|_{Y} \to z''|_{Y}$.

The following lemma shows that the restriction to a slice preserves the
squares of $d$, so that proofs may assume that the target is terminal.

\begin{lem}[restriction to a slice]
\label{lem:6ff-slice-reduction}
Let
$Y \in \C$,
with the morphism
$y\colon Y \to \mathrm{pt}$.
We form the notions of this subsection also for the geometric setup
$(\C_{/Y},\sal_{Y},\kilib_{Y})$,
with the terminal object $\mathrm{id}_{Y}$, and for the commutative algebra
$d|_{Y}$ of
$(\ucat\D_{\B,Y},\otimes)$.
\begin{enumerate}
\item The underlying object of $d|_{Y}$ lies in the image of
$\iota^{\B}_{Y}$.
\item Let $g$ be a morphism of $\C_{/Y}$, and let
$f := \Sigma_{y}(g)$
be the image of $g$ in $\C$. Then each of the projection square
\eqref{eq:projection-square}, the naturality square
\eqref{eq:square-matching-theta-naturality-square} of $\theta$ and the
evaluation square \eqref{eq:6ff-evaluation-square}, formed for $d|_{Y}$ at
$g$, is equivalent to the same square formed for $d$ at $f$.
\end{enumerate}
\end{lem}

\begin{proof}
(1) The underlying object of $d|_{Y}$ is $\fgtomit{d}|_{Y}$. As
$\fgtomit{d}$ lies in the image of $\iota^{\B}$, the object
$\fgtomit{d}|_{Y}$ lies in the image of $\iota^{\B}_{Y}$
\eqref{eq:6ff-slice-star}.

(2) Let $X$ and $W$ be the source and the target of $f$, and let $t'$ and
$t$ be the source and the target of $g$.

\emph{The projection squares.}
The commutative algebra $d|_{Y}$ is the composite of
$\Sigma_{y}\opcat$
with the functor
$d\colon \C\opcat \to \mathrm{CAlg}(\ucat\B)$.
So the morphism $g^{*}$ of commutative algebras for $d|_{Y}$ is the morphism
$f^{*}$ of commutative algebras for $d$, and the two projection squares are
the values at this morphism of the functor of \cref{def:6ff-projection}.

\emph{The naturality squares of $\theta$.}
Let
$k\colon [\fgtomit{d},\fgtomit{d}] \otimes \fgtomit{d} \to \fgtomit{d}$
be the evaluation. Let
$h := [\fgtomit{d}|_{Y},\fgtomit{d}|_{Y}]$,
an object of $\D_{\B,Y}$, and let
\begin{equation*}
\chi\colon [\fgtomit{d},\fgtomit{d}]|_{Y} \longrightarrow h
\end{equation*}
be the $1$-morphism of \cref{lem:6ff-slice-internal-hom} for the morphism
$y\colon Y \to \mathrm{pt}$
and
$w = v = \fgtomit{d}$,
where we identify $\D_{\B,\mathrm{pt}}$ with $\D_{\B}$. So $\chi$
corresponds to $k|_{Y}$ under \eqref{eq:hybrid-internal-hom}, and $\chi$ is
invertible. Let $\theta'$ be the $1$-morphism $\theta$ formed for $d|_{Y}$.
We show that
$\theta' \simeq \chi \circ \theta|_{Y}$.
As $\chi$ corresponds to $k|_{Y}$, the composite
$\chi \circ \theta|_{Y}$
corresponds to
\begin{equation*}
k|_{Y} \circ (\theta|_{Y} \otimes \mathrm{id}_{\fgtomit{d}|_{Y}}) \simeq
\bigl(k \circ (\theta \otimes \mathrm{id}_{\fgtomit{d}})\bigr)|_{Y} \simeq
m|_{Y} \ ,
\end{equation*}
where the first equivalence is the naturality of the symmetric monoidal
structure of $\presh{y}^{*}$, and the second equivalence holds as $\theta$
corresponds to $m$. The $1$-morphism $m|_{Y}$ is the multiplication of
$d|_{Y}$, as $d|_{Y}$ is the image of $d$ under the symmetric monoidal
functor $\presh{y}^{*}$. So
$\chi \circ \theta|_{Y}$
corresponds to the multiplication of $d|_{Y}$, and
$\theta' \simeq \chi \circ \theta|_{Y}$.
So the naturality square of $\theta'$ at $g$ is equivalent to the vertical
pasting
\begin{equation*}
\begin{tikzcd}
d(W) \ar[r, "f^{*}"] \ar[d, "\theta_{W}"'] & d(X) \ar[d, "\theta_{X}"] \\
{[d,d](W)} \ar[r, "f^{*}"] \ar[d, "\chi_{t}"'] &
{[d,d](X)} \ar[d, "\chi_{t'}"] \\
h(t) \ar[r, "g^{*}"'] & h(t')
\end{tikzcd}
\end{equation*}
of the naturality square \eqref{eq:square-matching-theta-naturality-square}
of $\theta$ at $f$ with the naturality square $K$ of $\chi$ at $g$. As
$\chi$ is invertible, the vertical edges of $K$ are invertible.
So the naturality
square of $\theta'$ at $g$ is equivalent to the naturality square of
$\theta$ at $f$.

\emph{The evaluation squares.}
Let $k'$ be the evaluation
$h \otimes \fgtomit{d}|_{Y} \to \fgtomit{d}|_{Y}$,
and let $e'$ be the $1$-morphism $e$ formed for $d|_{Y}$. The $1$-morphism
$\chi$ corresponds to $k|_{Y}$ and to
$k' \circ (\chi \otimes \mathrm{id}_{\fgtomit{d}|_{Y}})$.
So
$k|_{Y} \simeq k' \circ (\chi \otimes \mathrm{id}_{\fgtomit{d}|_{Y}})$.
The $1$-morphisms $e$ and $e'$ are the composites of the symmetries with $k$
and with $k'$, and the symmetric monoidal structure of $\presh{y}^{*}$ is
compatible with the symmetries \cite[Def.~2.1.3.7]{ha}. So by the naturality
of the symmetry,
\begin{equation*}
e|_{Y} \simeq e' \circ (\mathrm{id}_{\fgtomit{d}|_{Y}} \otimes \chi) \ .
\end{equation*}
We consider the vertical pastings
\begin{equation*}
\begin{tikzcd}[column sep=large]
d(W) \otimes {[d,d](W)} \ar[r, "\mathrm{id} \otimes f^{*}"] \ar[d, equal] &
d(W) \otimes {[d,d](X)} \ar[d, "f^{*} \otimes \mathrm{id}"] \\
d(W) \otimes {[d,d](W)} \ar[r, "f^{*} \otimes f^{*}"]
\ar[d, "\mathrm{id} \otimes \chi_{t}"'] &
d(X) \otimes {[d,d](X)} \ar[d, "\mathrm{id} \otimes \chi_{t'}"] \\
d(W) \otimes h(t) \ar[r, "f^{*} \otimes g^{*}"] \ar[d, "e'_{t}"'] &
d(X) \otimes h(t') \ar[d, "e'_{t'}"] \\
d(W) \ar[r, "f^{*}"'] & d(X)
\end{tikzcd}
\qquad
\begin{tikzcd}[column sep=large]
d(W) \otimes {[d,d](W)} \ar[r, "\mathrm{id} \otimes f^{*}"]
\ar[d, "\mathrm{id} \otimes \chi_{t}"'] &
d(W) \otimes {[d,d](X)} \ar[d, "\mathrm{id} \otimes \chi_{t'}"] \\
d(W) \otimes h(t) \ar[r, "\mathrm{id} \otimes g^{*}"] \ar[d, equal] &
d(W) \otimes h(t') \ar[d, "f^{*} \otimes \mathrm{id}"] \\
d(W) \otimes h(t) \ar[r, "f^{*} \otimes g^{*}"] \ar[d, "e'_{t}"'] &
d(X) \otimes h(t') \ar[d, "e'_{t'}"] \\
d(W) \ar[r, "f^{*}"'] & d(X)
\end{tikzcd}
\end{equation*}
In both pastings, the lower square is the naturality square of $e'$ at $g$.
Let $T$ and $J$ be the two degenerate commutative squares
\eqref{eq:6ff-degenerate-squares} at $f$. The upper square of the left
pasting is
$T \otimes J$.
By \cref{lem:base-change-monoidal}(3), the middle square of the left pasting
is the naturality square of
$\mathrm{id}_{\fgtomit{d}|_{Y}} \otimes \chi$
at $g$. As
$e|_{Y} \simeq e' \circ (\mathrm{id}_{\fgtomit{d}|_{Y}} \otimes \chi)$,
the lower two squares of the left pasting paste to the naturality square of
$e|_{Y}$ at $g$, which is the naturality square of $e$ at $f$, the lower
square of \eqref{eq:6ff-evaluation-square}. So the left pasting is
equivalent to the evaluation square of $d$ at $f$. The upper square of the
right pasting is
$d(W) \otimes K$,
and the lower two squares of the right pasting form the evaluation square
of $d|_{Y}$ at $g$. The upper two squares of the left pasting and the upper
two squares of the right pasting both paste to
$T \otimes K$,
as the tensor product of commutative squares is compatible with vertical
pasting. So the two pastings are equivalent. The vertical edges of
$d(W) \otimes K$
are invertible. So the evaluation square of $d$ at $f$ is equivalent to the
evaluation square of $d|_{Y}$ at $g$.
\end{proof}

Let
$x \in \B$
and
$S \in \C$,
with the morphism
$s\colon S \to \mathrm{pt}$.
The \emph{evaluation at $S$} is the functor
\begin{equation*}
\Hom_{\B}(x,[d,d](\mathrm{pt})) \longrightarrow
\Hom_{\B}(d(S) \otimes x,d(S)) \ , \qquad
p \longmapsto e_{S} \circ \bigl(\mathrm{id}_{d(S)} \otimes (s^{*} \circ
p)\bigr) \ ,
\end{equation*}
the composite of the postcomposition with
$s^{*}\colon [d,d](\mathrm{pt}) \to [d,d](S)$,
of the functor
$d(S) \otimes -$
and of the postcomposition with $e_{S}$.

The following lemma shows that the evaluations detect the invertible
$2$-morphisms between $1$-morphisms into a value of the internal hom.

\begin{lem}[detection by the evaluations]
\label{lem:6ff-evaluation-detection}
Let
$x \in \B$,
let
$p, p'\colon x \to [d,d](\mathrm{pt})$
be $1$-morphisms of $\B$, and let
$\alpha\colon p \Rightarrow p'$
be a $2$-morphism. If the image of $\alpha$ under the evaluation at $S$ is
invertible for every
$S \in \C$,
then $\alpha$ is invertible.
\end{lem}

\begin{proof}
Let
$r\colon \underline{[d,d](\mathrm{pt})} \to [\fgtomit{d},\fgtomit{d}]$
be the $1$-morphism $c_{\mathrm{pt}}$ for
$z = [\fgtomit{d},\fgtomit{d}]$,
defined before \cref{def:6ff-projection}, with the component
$s^{*}\colon [d,d](\mathrm{pt}) \to [d,d](S)$
at $S$. Here we identify $\D_{\B,\mathrm{pt}}$ with $\D_{\B}$. The constant
functor
$\B \to \D_{\B}$
(\cref{lem:base-change-monoidal}(1)) sends $\alpha$ to a $2$-morphism
$\underline{\alpha}\colon \underline{p} \Rightarrow \underline{p'}$
between $1$-morphisms
$\underline{x} \to \underline{[d,d](\mathrm{pt})}$.
Let
\begin{equation*}
\alpha' := r_{\natural}\underline{\alpha}\colon r \circ \underline{p}
\Longrightarrow r \circ \underline{p'} \ ,
\end{equation*}
a $2$-morphism between $1$-morphisms
$\underline{x} \to [\fgtomit{d},\fgtomit{d}]$
of $\D_{\B}$. For
$S \in \C$,
with the morphism
$s\colon S \to \mathrm{pt}$,
the component of $\alpha'$ at $S$ is the whiskering
$(s^{*})_{\natural}\alpha\colon s^{*} \circ p \Rightarrow s^{*} \circ p'$
with
$s^{*}\colon [d,d](\mathrm{pt}) \to [d,d](S)$.

Let
$k\colon [\fgtomit{d},\fgtomit{d}] \otimes \fgtomit{d} \to \fgtomit{d}$
be the evaluation, and let
$\tau\colon \fgtomit{d} \otimes \underline{x} \to \underline{x} \otimes
\fgtomit{d}$
be the symmetry. By the definition of $e$ and the naturality of the
symmetry, the functor
\begin{equation*}
\Hom_{\D_{\B}}(\underline{x},[\fgtomit{d},\fgtomit{d}]) \longrightarrow
\Hom_{\D_{\B}}(\fgtomit{d} \otimes \underline{x},\fgtomit{d}) \ , \qquad
j \longmapsto e \circ (\mathrm{id}_{\fgtomit{d}} \otimes j) \ ,
\end{equation*}
is equivalent to the functor
$j \mapsto k \circ (j \otimes \mathrm{id}_{\fgtomit{d}}) \circ \tau$,
the composite of the inverse of the equivalence
\eqref{eq:hybrid-internal-hom} with the precomposition with $\tau$.
So this functor is an equivalence of
$\infty$-categories. Let
\begin{equation*}
\delta := e_{\natural}(\mathrm{id}_{\fgtomit{d}} \otimes \alpha')
\end{equation*}
be the image of $\alpha'$ under this equivalence, a $2$-morphism between
$1$-morphisms
$\fgtomit{d} \otimes \underline{x} \to \fgtomit{d}$.
Through the equivalence
$(\fgtomit{d} \otimes \underline{x})(S) \simeq d(S) \otimes x$
of \cref{lem:base-change-monoidal}(3), the component of $\delta$ at $S$ is
\begin{equation*}
(e_{S})_{\natural}\bigl(\mathrm{id}_{d(S)} \otimes
(s^{*})_{\natural}\alpha\bigr) \ ,
\end{equation*}
the image of $\alpha$ under the evaluation at $S$. So every component of
$\delta$ is invertible. A $2$-morphism of $\D_{\B}$ is invertible if its
components are invertible \eqref{eq:prelim-end}. So $\delta$ is invertible,
and $\alpha'$ is invertible. So the component of $\alpha'$ at $\mathrm{pt}$
is invertible, and this component is equivalent to $\alpha$.
\end{proof}

The following lemma shows that the evaluation squares satisfy the
Beck--Chevalley conditions of the projection formulas.

\begin{lem}[evaluation squares]
\label{lem:6ff-evaluation-squares}
Let
$f\colon X \to Y$
be a morphism of $\C$. If
$f \in \sal$,
then the evaluation square \eqref{eq:6ff-evaluation-square} at $f$ is left
Beck--Chevalley. If
$f \in \kilib$,
then the transpose of the evaluation square at $f$ is right
Beck--Chevalley.
\end{lem}

\begin{proof}
We first reduce to the case that $Y$ is the terminal object $\mathrm{pt}$.
Let
$g\colon f \to \mathrm{id}_{Y}$
be the morphism of $\C_{/Y}$ given by $f$. The evaluation square at $f$ is
equivalent to the evaluation square of $d|_{Y}$ at $g$
(\cref{lem:6ff-slice-reduction}(2)). The geometric setup
$(\C_{/Y},\sal_{Y},\kilib_{Y})$
is cancellative, and $\C_{/Y}$ has finite limits. So the assumptions of this
subsection hold for this geometric setup and for $d|_{Y}$
(\cref{lem:6ff-slice-reduction}(1)). The target of $g$ is
the terminal object of $\C_{/Y}$, and
$g \in \sal_{Y}$
if
$f \in \sal$,
and
$g \in \kilib_{Y}$
if
$f \in \kilib$.
So we may assume that
$Y = \mathrm{pt}$.

Let
$b := d(\mathrm{pt})$,
and let
$c\colon \underline{b} \to \fgtomit{d}$
be the $1$-morphism $c_{\mathrm{pt}}$ for
$z = \fgtomit{d}$,
defined before \cref{def:6ff-projection}, with the component
$s^{*}\colon d(\mathrm{pt}) \to d(S)$
at $S$. Here we identify $\D_{\B,\mathrm{pt}}$ with $\D_{\B}$. Let
\begin{equation*}
a := e \circ (c \otimes \mathrm{id}_{[\fgtomit{d},\fgtomit{d}]})\colon
\underline{b} \otimes [\fgtomit{d},\fgtomit{d}] \longrightarrow
\fgtomit{d} \otimes [\fgtomit{d},\fgtomit{d}] \longrightarrow \fgtomit{d}
\ .
\end{equation*}

We first show that the naturality square of $a$ at $f$ is equivalent to the
evaluation square \eqref{eq:6ff-evaluation-square} at $f$, through the
equivalences
$(\underline{b} \otimes [\fgtomit{d},\fgtomit{d}])(S) \simeq b \otimes
[d,d](S)$
of \cref{lem:base-change-monoidal}(3). The naturality square of $a$ at $f$
is the vertical pasting of the naturality squares of
$c \otimes \mathrm{id}_{[\fgtomit{d},\fgtomit{d}]}$
and of $e$ at $f$. The naturality square of $e$ at $f$ is the lower square
of \eqref{eq:6ff-evaluation-square}. By \cref{lem:base-change-monoidal}(3),
the naturality square of
$c \otimes \mathrm{id}_{[\fgtomit{d},\fgtomit{d}]}$
at $f$ is the tensor product of the naturality squares of $c$ and of
$\mathrm{id}_{[\fgtomit{d},\fgtomit{d}]}$
at $f$. The naturality square of $c$ at $f$ is the square
\eqref{eq:6ff-restriction-square} for
$z = \fgtomit{d}$
and the morphism
$f \to \mathrm{id}_{\mathrm{pt}}$
of $\C_{/\mathrm{pt}}$ given by $f$, in which $s^{*}$ is the identity of
$d(\mathrm{pt})$. So the naturality square of $c$ at $f$ is the first square
of \eqref{eq:6ff-degenerate-squares}.
The naturality square of
$\mathrm{id}_{[\fgtomit{d},\fgtomit{d}]}$
at $f$ is the second square of \eqref{eq:6ff-degenerate-squares}. So the
naturality square of
$c \otimes \mathrm{id}_{[\fgtomit{d},\fgtomit{d}]}$
at $f$ is equivalent to the upper square of
\eqref{eq:6ff-evaluation-square}.

We now show that $a$ lies in the image of $\iota^{\B}$. Let
$\tau\colon [\fgtomit{d},\fgtomit{d}] \otimes \underline{b} \to
\underline{b} \otimes [\fgtomit{d},\fgtomit{d}]$
be the symmetry, and let
$\psi\colon [\fgtomit{d},\fgtomit{d}] \to [\underline{b},\fgtomit{d}]$
correspond to
$a \circ \tau$
under \eqref{eq:hybrid-internal-hom}. The objects $\fgtomit{d}$ and
$[\fgtomit{d},\fgtomit{d}]$
lie in the image of $\iota^{\B}$. So by \cref{lem:6ff-slice-constant}(2),
it suffices to show that $\psi$ lies in the image of $\iota^{\B}$. Let
$k\colon [\fgtomit{d},\fgtomit{d}] \otimes \fgtomit{d} \to \fgtomit{d}$
be the evaluation. By the definition of $e$ and the naturality of the
symmetry,
\begin{equation*}
a \circ \tau = e \circ (c \otimes \mathrm{id}_{[\fgtomit{d},\fgtomit{d}]})
\circ \tau \simeq k \circ (\mathrm{id}_{[\fgtomit{d},\fgtomit{d}]} \otimes
c) \ .
\end{equation*}
The identity of
$[\fgtomit{d},\fgtomit{d}]$
corresponds to $k$, and \eqref{eq:hybrid-internal-hom} is natural in the
right tensor factor. So
\begin{equation*}
\psi \simeq [c,\fgtomit{d}]\colon [\fgtomit{d},\fgtomit{d}] \longrightarrow
[\underline{b},\fgtomit{d}] \ .
\end{equation*}
By \eqref{eq:hybrid-monoidal-hom} for the refinement of $L^{\B}$ to a
$1$-morphism
$(\D_{\B},\otimes) \to (\twoFFcat^{\B}(\C),\circledast)$
of $\mathrm{CAlg}(\tprl)$, the object
$[\underline{b},\fgtomit{d}]$
lies in the image of $\iota^{\B}$, and
$[c,\fgtomit{d}]$
is the image under $\iota^{\B}$ of a $1$-morphism. So $\psi$ lies in the
image of $\iota^{\B}$, and $a$ lies in the image of $\iota^{\B}$.

If
$f \in \sal$,
then the naturality square of $a$ at $f$ is left Beck--Chevalley
(\cref{rmk:6ff-coefficients-presheaves}). So the evaluation square at $f$ is
left Beck--Chevalley. If
$f \in \kilib$,
then the transpose of the naturality square of $a$ at $f$ is right
Beck--Chevalley, and the transpose of the evaluation square at $f$ is right
Beck--Chevalley.
\end{proof}

The following lemma decomposes the projection square into the naturality
square of $\theta$ and the evaluation square.

\begin{lem}[the projection square as an evaluation]
\label{lem:6ff-projection-evaluation}
Let
$f\colon X \to Y$
be a morphism of $\C$, and let $\Theta$ be the naturality square
\eqref{eq:square-matching-theta-naturality-square} of $\theta$ at $f$. Then
the vertical pasting
\begin{equation}
\label{eq:6ff-projection-evaluation}
\begin{tikzcd}[column sep=huge]
d(Y) \otimes d(Y) \ar[r, "\mathrm{id} \otimes f^{*}"]
\ar[d, "\mathrm{id} \otimes \theta_{Y}"'] &
d(Y) \otimes d(X) \ar[d, "\mathrm{id} \otimes \theta_{X}"] \\
d(Y) \otimes {[d,d](Y)} \ar[r, "\mathrm{id} \otimes f^{*}"] \ar[d, "e_{Y}"'] &
d(Y) \otimes {[d,d](X)} \ar[d, "e_{X} \circ (f^{*} \otimes \mathrm{id})"] \\
d(Y) \ar[r, "f^{*}"'] & d(X)
\end{tikzcd}
\end{equation}
of
$d(Y) \otimes \Theta$
with the evaluation square \eqref{eq:6ff-evaluation-square} at $f$ is
equivalent to the projection square \eqref{eq:projection-square}
of $d$ at $f$.
\end{lem}

\begin{proof}
Let $T$ and $I$ be the degenerate commutative squares
\begin{equation*}
\begin{tikzcd}
d(Y) \ar[r, equal] \ar[d, equal] & d(Y) \ar[d, "f^{*}"] \\
d(Y) \ar[r, "f^{*}"'] & d(X)
\end{tikzcd}
\qquad \text{and} \qquad
\begin{tikzcd}
d(Y) \ar[r, "f^{*}"] \ar[d, equal] & d(X) \ar[d, equal] \\
d(Y) \ar[r, "f^{*}"'] & d(X)
\end{tikzcd}
\end{equation*}
The square $I$ is the naturality square of
$\mathrm{id}_{\fgtomit{d}}$
at $f$. By \cref{def:6ff-projection}, the projection square of $d$ at $f$ is
the vertical pasting of
$T \otimes I$
with the value of the morphism
$f^{*}\colon d(Y) \to d(X)$
of commutative algebras at the active morphism. We show in three steps that
the vertical pasting \eqref{eq:6ff-projection-evaluation} is equivalent to
this vertical pasting.

\emph{Step 1. The vertical pasting \eqref{eq:6ff-projection-evaluation} is
equivalent to the vertical pasting of
$T \otimes I$
with the naturality square \eqref{eq:6ff-projection-composite} of
$e \circ (\mathrm{id}_{\fgtomit{d}} \otimes \theta)$
at $f$.}
Let $J$ be the second square of \eqref{eq:6ff-degenerate-squares}, the
naturality square of
$\mathrm{id}_{[\fgtomit{d},\fgtomit{d}]}$
at $f$. The evaluation
square at $f$ is the vertical pasting of
$T \otimes J$
with the naturality square of $e$ at $f$, the lower square of
\eqref{eq:6ff-evaluation-square}. So both sides of the claim are vertical
pastings of three squares. The vertical pasting
\eqref{eq:6ff-projection-evaluation} consists of
$d(Y) \otimes \Theta$,
$T \otimes J$
and the naturality square of $e$ at $f$. The other vertical pasting consists
of
$T \otimes I$,
$I \otimes \Theta$
and the naturality square of $e$ at $f$, where the lower two squares form
\eqref{eq:6ff-projection-composite}. The lowest squares agree, so we compare
the vertical pastings of the upper two squares. The square $T$ is the vertical
pasting of the identity square of $d(Y)$ with $T$, and the square $\Theta$
is the vertical pasting of $\Theta$ with $J$. As the tensor product of
commutative squares is compatible with vertical pasting, the vertical pasting
of
$d(Y) \otimes \Theta$
with
$T \otimes J$
is equivalent to the commutative square
$T \otimes \Theta$,
\begin{equation*}
\begin{tikzcd}[column sep=huge]
d(Y) \otimes d(Y) \ar[r, "\mathrm{id} \otimes f^{*}"]
\ar[d, "\mathrm{id} \otimes \theta_{Y}"'] &
d(Y) \otimes d(X) \ar[d, "f^{*} \otimes \theta_{X}"] \\
d(Y) \otimes {[d,d](Y)} \ar[r, "f^{*} \otimes f^{*}"'] & d(X) \otimes {[d,d](X)}
\end{tikzcd}
\end{equation*}
The square $T$ is also the vertical pasting of $T$ with $I$, and the square
$\Theta$ is also the vertical pasting of $I$ with $\Theta$. So
$T \otimes \Theta$
is equivalent to the vertical pasting of
$T \otimes I$
with
$I \otimes \Theta$.
By \cref{lem:base-change-monoidal}(3),
$I \otimes \Theta$
is the naturality square of
$\mathrm{id}_{\fgtomit{d}} \otimes \theta$
at $f$, the upper square of the vertical pasting
\begin{equation}
\label{eq:6ff-projection-composite}
\begin{tikzcd}[column sep=huge]
d(Y) \otimes d(Y) \ar[r, "f^{*} \otimes f^{*}"]
\ar[d, "\mathrm{id} \otimes \theta_{Y}"'] &
d(X) \otimes d(X) \ar[d, "\mathrm{id} \otimes \theta_{X}"] \\
d(Y) \otimes {[d,d](Y)} \ar[r, "f^{*} \otimes f^{*}"] \ar[d, "e_{Y}"'] &
d(X) \otimes {[d,d](X)} \ar[d, "e_{X}"] \\
d(Y) \ar[r, "f^{*}"'] & d(X)
\end{tikzcd}
\end{equation}
The lower square is the naturality square of $e$ at $f$. So this vertical
pasting is the naturality square of
$e \circ (\mathrm{id}_{\fgtomit{d}} \otimes \theta)$
at $f$.

\emph{Step 2. The naturality square \eqref{eq:6ff-projection-composite} of
$e \circ (\mathrm{id}_{\fgtomit{d}} \otimes \theta)$
at $f$ is equivalent to the naturality square
\eqref{eq:6ff-multiplication-square} of $m$ at $f$.}
Let
$\tau\colon \fgtomit{d} \otimes \fgtomit{d} \to \fgtomit{d} \otimes
\fgtomit{d}$
be the symmetry. The $1$-morphism $\theta$ corresponds to $m$, and $\theta$
corresponds to the composite of
$\theta \otimes \mathrm{id}_{\fgtomit{d}}$
with the evaluation
$[\fgtomit{d},\fgtomit{d}] \otimes \fgtomit{d} \to \fgtomit{d}$.
By the definition of $e$ and the naturality of the symmetry, this composite
is equivalent to
$e \circ (\mathrm{id}_{\fgtomit{d}} \otimes \theta) \circ \tau$.
So
$e \circ (\mathrm{id}_{\fgtomit{d}} \otimes \theta) \circ \tau \simeq m$.
As $d$ is a commutative algebra,
$m \circ \tau \simeq m$.
As
$\tau \circ \tau \simeq \mathrm{id}$,
\begin{equation*}
e \circ (\mathrm{id}_{\fgtomit{d}} \otimes \theta) \simeq m \circ \tau
\simeq m \ .
\end{equation*}
So the naturality square \eqref{eq:6ff-projection-composite} of
$e \circ (\mathrm{id}_{\fgtomit{d}} \otimes \theta)$
at $f$ is equivalent to the naturality square
\begin{equation}
\label{eq:6ff-multiplication-square}
\begin{tikzcd}
(\fgtomit{d} \otimes \fgtomit{d})(Y) \ar[r, "f^{*}"] \ar[d, "m_{Y}"'] &
(\fgtomit{d} \otimes \fgtomit{d})(X) \ar[d, "m_{X}"] \\
d(Y) \ar[r, "f^{*}"'] & d(X)
\end{tikzcd}
\end{equation}
of $m$ at $f$, through the equivalences
$(\fgtomit{d} \otimes \fgtomit{d})(S) \simeq d(S) \otimes d(S)$
of \cref{lem:base-change-monoidal}(3).

\emph{Step 3. The naturality square \eqref{eq:6ff-multiplication-square} of
$m$ at $f$ is equivalent to the value
of
$f^{*}\colon d(Y) \to d(X)$
at the active morphism.}
We view $d$ as a functor
$\C\opcat \to \mathrm{CAlg}(\ucat\B)$
(\cref{lem:base-change-monoidal}(4)). Let $\Phi$ be a symmetric monoidal
functor
$(\ucat\D_{\B},\otimes) \to (\ucat\B,\otimes)$.
The multiplication of the commutative algebra $\Phi(d)$ of $\ucat\B$, i.e.\
the value of $\Phi(d)$ at the active morphism, is equivalent to the composite
of the equivalence
$\Phi(\fgtomit{d}) \otimes \Phi(\fgtomit{d}) \simeq
\Phi(\fgtomit{d} \otimes \fgtomit{d})$
of the symmetric monoidal structure of $\Phi$ with $\Phi(m)$, naturally in
$\Phi$. For
$S \in \C$,
let $\Phi$ be the symmetric monoidal functor that refines the evaluation at
$S$, naturally in $S$
(\cref{lem:base-change-monoidal}(3)). Then the commutative algebra
$\Phi(d)$ is equivalent to $d(S)$ (\cref{lem:base-change-monoidal}(4)),
and $\Phi(m)$ to
the component $m_{S}$. So there is a commutative square
\begin{equation*}
\begin{tikzcd}[column sep=large]
\fgtomit{d} \otimes \fgtomit{d} \ar[r, "m"] \ar[d, "\omega"'] &
\fgtomit{d} \ar[d, equal] \\
d(-) \otimes d(-) \ar[r, "q"'] & \fgtomit{d}
\end{tikzcd}
\end{equation*}
of
$\ucat\func(\C\opcat,\B)$,
where $\omega$ is the equivalence of \cref{lem:base-change-monoidal}(3), and
where $q$ is the composite of
$d\colon \C\opcat \to \mathrm{CAlg}(\ucat\B)$
with the functor
$\mathrm{CAlg}(\ucat\B) \to \func(\Delta^{1},\ucat\B)$
that sends a commutative algebra to its multiplication, the value at the
active morphism. The naturality square of $q$ at $f$ is the value of
$f^{*}\colon d(Y) \to d(X)$
at the active morphism, the lower square of \eqref{eq:projection-square}.
So the restriction of the commutative square along
$f$, a commutative cube whose four edges from front to back are invertible,
is an equivalence between the naturality square of $m$ at $f$ and the value
of $f^{*}$ at the active morphism.
We draw this restriction as the commutative cube
\begin{equation*}
\begin{tikzcd}[row sep=scriptsize, column sep=scriptsize]
& d(Y) \otimes d(Y) \ar[rr, "f^{*} \otimes f^{*}"] \ar[dd, "\otimes_{Y}" near
end] & & d(X) \otimes d(X) \ar[dd, "\otimes_{X}"] \\
(\fgtomit{d} \otimes \fgtomit{d})(Y) \ar[rr, crossing over]
\ar[dd, "m_{Y}"'] \ar[ur, "\omega_{Y}"] & &
(\fgtomit{d} \otimes \fgtomit{d})(X) \ar[ur, "\omega_{X}"'] \\
& d(Y) \ar[rr, "f^{*}" near start] & & d(X) \\
d(Y) \ar[rr, "f^{*}"'] \ar[ur, equal] & & d(X) \ar[ur, equal]
\ar[from=uu, crossing over, "m_{X}"' near start]
\end{tikzcd}
\end{equation*}
with the naturality square of $m$ at $f$ as front face and the value of
$f^{*}$ at the active morphism as back face.

By the three steps, the vertical pasting \eqref{eq:6ff-projection-evaluation}
is equivalent to the vertical pasting of
$T \otimes I$
with the value of
$f^{*}\colon d(Y) \to d(X)$
at the active morphism, the projection square of $d$ at $f$.
\end{proof}

\begin{proof}[Proof of \cref{prop:6ff-multilinear-projection}]
\prooflabel{prop:6ff-multilinear-projection}%
We prove the claims for
$f \in \sal$,
and then indicate the changes for
$f \in \kilib$.

Let $\Theta$ be the naturality square
\eqref{eq:square-matching-theta-naturality-square} of $\theta$ at $f$. Let
$N$ be the evaluation square \eqref{eq:6ff-evaluation-square} at $f$,
which is left Beck--Chevalley (\cref{lem:6ff-evaluation-squares}).
Let $M$ be the vertical pasting \eqref{eq:6ff-projection-evaluation} of
$d(Y) \otimes \Theta$
with $N$. By \cref{lem:6ff-projection-evaluation}, $M$ is equivalent to the
projection square of $d$ at $f$. So $M$ is left Beck--Chevalley if and only
if the projection square of $d$ at $f$ is left Beck--Chevalley.

\emph{From the naturality square to the projection square.}
Suppose that $\Theta$ is left Beck--Chevalley. Then
$d(Y) \otimes \Theta$
is left Beck--Chevalley. As $N$ is left Beck--Chevalley, the vertical pasting
$M$ is left Beck--Chevalley (\cref{lem:mate-correspondence}(2)). So the
projection square of $d$ at $f$ is left Beck--Chevalley.

\emph{From the projection squares to the naturality square.}
Suppose that the projection square of $d$ at every base change of $f$ is
left Beck--Chevalley. We first reduce to the case that $Y$ is the terminal
object $\mathrm{pt}$. Let
$g\colon f \to \mathrm{id}_{Y}$
be the morphism of $\C_{/Y}$ given by $f$. The pullbacks of $\C_{/Y}$ are
computed in $\C$, so the image in $\C$ of a base change of $g$ is a base
change of $f$. By \cref{lem:6ff-slice-reduction}(2), the projection square of
$d|_{Y}$ at every base change of $g$ is left Beck--Chevalley, and $\Theta$ is
equivalent to the naturality square
\eqref{eq:square-matching-theta-naturality-square} of $\theta$ formed for
$d|_{Y}$ at $g$.
The geometric setup
$(\C_{/Y},\sal_{Y},\kilib_{Y})$
is cancellative, and $\C_{/Y}$ has finite limits. So the assumptions of this
subsection hold for this geometric setup and for $d|_{Y}$
(\cref{lem:6ff-slice-reduction}(1)). The target of $g$ is the terminal object
of $\C_{/Y}$, and
$g \in \sal_{Y}$.
So we may assume that
$Y = \mathrm{pt}$.

Let
\begin{equation*}
\beta\colon f_{\sharp} \circ \theta_{X} \Longrightarrow \theta_{Y} \circ
f_{\sharp}
\end{equation*}
be the left mate of $\Theta$, a $2$-morphism between $1$-morphisms
$d(X) \to [d,d](Y)$,
with
$f_{\sharp}\colon [d,d](X) \to [d,d](Y)$
on the left-hand side and
$f_{\sharp}\colon d(X) \to d(Y)$
on the right-hand side. We show that $\beta$ is invertible. By
\cref{lem:6ff-evaluation-detection} for
$x = d(X)$,
it suffices to show that the image of $\beta$ under the evaluation at $S$ is
invertible for every
$S \in \C$.

Let
$S \in \C$,
with the morphism
$s\colon S \to Y$
to the terminal object, and let
\begin{equation*}
\begin{tikzcd}
X' \ar[r, "s'"] \ar[d, "f'"'] & X \ar[d, "f"] \\
S \ar[r, "s"'] & Y
\end{tikzcd}
\end{equation*}
be a pullback square of $\C$. The morphism $f'$ is a base change of $f$, and
$f' \in \sal$.
Let $\Theta'$ be the naturality square
\eqref{eq:square-matching-theta-naturality-square} of $\theta$ at $f'$, and
let $N'$ be
the evaluation square at $f'$. Let $M'$ be
the vertical pasting of
$d(S) \otimes \Theta'$
with $N'$. By \cref{lem:6ff-projection-evaluation} for $f'$, $M'$ is
equivalent to the projection square of $d$ at $f'$. So $M'$ is left
Beck--Chevalley. Let $\Gamma$ and $\Lambda$ be the squares
\eqref{eq:6ff-square} of $\fgtomit{d}$ and of
$[\fgtomit{d},\fgtomit{d}]$
for the pullback square,
\begin{equation*}
\begin{tikzcd}
d(Y) \ar[r, "f^{*}"] \ar[d, "s^{*}"'] & d(X) \ar[d, "s'^{*}"] \\
d(S) \ar[r, "f'^{*}"'] & d(X')
\end{tikzcd}
\qquad \text{and} \qquad
\begin{tikzcd}
{[d,d](Y)} \ar[r, "f^{*}"] \ar[d, "s^{*}"'] & {[d,d](X)} \ar[d, "s'^{*}"] \\
{[d,d](S)} \ar[r, "f'^{*}"'] & {[d,d](X')}
\end{tikzcd}
\end{equation*}
The squares $\Gamma$ and $\Lambda$ are left Beck--Chevalley
(\cref{rmk:6ff-coefficients-presheaves}(1)).

We view $\theta$ as a functor
$\C\opcat \times \Delta^{1} \to \ucat\B$.
The restriction of $\theta$ along the pullback square is a commutative cube,
with $\Gamma$ as top face, $\Lambda$ as bottom face, $\Theta$ as back face and
$\Theta'$ as front face.
We draw this commutative cube as
\begin{equation*}
\begin{tikzcd}[row sep=scriptsize, column sep=scriptsize]
& d(Y) \ar[dl, "s^{*}"'] \ar[rr, "f^{*}"] \ar[dd, "\theta_{Y}" near end] & &
d(X) \ar[dl, "s'^{*}"'] \ar[dd, "\theta_{X}"] \\
d(S) \ar[rr, crossing over, "f'^{*}" near end] \ar[dd, "\theta_{S}"'] & &
d(X') \\
& {[d,d](Y)} \ar[dl, "s^{*}"] \ar[rr, "f^{*}" near start] & &
{[d,d](X)} \ar[dl, "s'^{*}"] \\
{[d,d](S)} \ar[rr, "f'^{*}"'] & & {[d,d](X')}
\ar[from=uu, crossing over, "\theta_{X'}"' near start]
\end{tikzcd}
\end{equation*}
The left face and the right face are the naturality squares of $\theta$ at
$s$ and at $s'$.

The diagonal face of the cube from the edge
$f^{*}\colon d(Y) \to d(X)$
to the edge
$f'^{*}\colon [d,d](S) \to [d,d](X')$
is a commutative square. The diagonal face is equivalent to the vertical
pasting of the back face $\Theta$ with the bottom face $\Lambda$, and to the
vertical pasting of the top face $\Gamma$ with the front face $\Theta'$.
We apply
$d(S) \otimes -$
to the two vertical pastings, and paste $N'$ below. This gives equivalent
commutative squares, the vertical pastings
\begin{equation*}
\begin{tikzcd}[column sep=large]
d(S) \otimes d(Y) \ar[r, "\mathrm{id} \otimes f^{*}"]
\ar[d, "\mathrm{id} \otimes \theta_{Y}"'] &
d(S) \otimes d(X) \ar[d, "\mathrm{id} \otimes \theta_{X}"] \\
d(S) \otimes {[d,d](Y)} \ar[r, "\mathrm{id} \otimes f^{*}"]
\ar[d, "\mathrm{id} \otimes s^{*}"'] &
d(S) \otimes {[d,d](X)} \ar[d, "\mathrm{id} \otimes s'^{*}"] \\
d(S) \otimes {[d,d](S)} \ar[r, "\mathrm{id} \otimes f'^{*}"] \ar[d, "e_{S}"'] &
d(S) \otimes {[d,d](X')} \ar[d, "e_{X'} \circ (f'^{*} \otimes \mathrm{id})"] \\
d(S) \ar[r, "f'^{*}"'] & d(X')
\end{tikzcd}
\qquad
\begin{tikzcd}[column sep=large]
d(S) \otimes d(Y) \ar[r, "\mathrm{id} \otimes f^{*}"]
\ar[d, "\mathrm{id} \otimes s^{*}"'] &
d(S) \otimes d(X) \ar[d, "\mathrm{id} \otimes s'^{*}"] \\
d(S) \otimes d(S) \ar[r, "\mathrm{id} \otimes f'^{*}"]
\ar[d, "\mathrm{id} \otimes \theta_{S}"'] &
d(S) \otimes d(X') \ar[d, "\mathrm{id} \otimes \theta_{X'}"] \\
d(S) \otimes {[d,d](S)} \ar[r, "\mathrm{id} \otimes f'^{*}"] \ar[d, "e_{S}"'] &
d(S) \otimes {[d,d](X')} \ar[d, "e_{X'} \circ (f'^{*} \otimes \mathrm{id})"] \\
d(S) \ar[r, "f'^{*}"'] & d(X')
\end{tikzcd}
\end{equation*}
of
$d(S) \otimes \Theta$,
$d(S) \otimes \Lambda$
and $N'$, and of
$d(S) \otimes \Gamma$,
$d(S) \otimes \Theta'$
and $N'$.

The right pasting is the vertical pasting of
$d(S) \otimes \Gamma$
with $M'$. Both squares are left Beck--Chevalley, so the right pasting is
left Beck--Chevalley (\cref{lem:mate-correspondence}(2)). So the left pasting
is left Beck--Chevalley. Let $R$ be the vertical pasting of
$d(S) \otimes \Lambda$
with $N'$, the lower two squares of the left pasting. The square $R$ has the
left vertical edge
\begin{equation*}
e_{S} \circ (\mathrm{id}_{d(S)} \otimes s^{*})\colon d(S) \otimes [d,d](Y)
\longrightarrow d(S) \otimes [d,d](S) \longrightarrow d(S) \ .
\end{equation*}
The squares
$d(S) \otimes \Lambda$
and $N'$ are left Beck--Chevalley (\cref{lem:6ff-evaluation-squares} for
$f'$), so $R$ is left Beck--Chevalley. Let $\rho$ be the left mate of $R$.
The left pasting is the vertical pasting of
$d(S) \otimes \Theta$
with $R$, and the left mate of
$d(S) \otimes \Theta$
is
$\mathrm{id}_{d(S)} \otimes \beta$.
By \cref{lem:mate-correspondence}(2), the left mate of the left pasting is
\begin{equation*}
\bigl(e_{S} \circ (\mathrm{id}_{d(S)} \otimes
s^{*})\bigr)_{\natural}(\mathrm{id}_{d(S)} \otimes \beta) \cdot
(\mathrm{id}_{d(S)} \otimes \theta_{X})^{\natural}\rho \ .
\end{equation*}
This composite and $\rho$ are invertible. So the $2$-morphism
\begin{equation*}
\bigl(e_{S} \circ (\mathrm{id}_{d(S)} \otimes
s^{*})\bigr)_{\natural}(\mathrm{id}_{d(S)} \otimes \beta) \simeq
(e_{S})_{\natural}\bigl(\mathrm{id}_{d(S)} \otimes
(s^{*})_{\natural}\beta\bigr)
\end{equation*}
between $1$-morphisms
$d(S) \otimes d(X) \to d(S)$
is invertible. This $2$-morphism is the image of $\beta$ under the
evaluation at $S$.

\emph{The case
$f \in \kilib$.}
The same arguments apply to the transposes of the squares and to their right
mates, formed with the right adjoints $g_{*}$ of the $1$-morphisms $g^{*}$.
The transposes of $N$ and of $N'$ are right Beck--Chevalley by
\cref{lem:6ff-evaluation-squares}. The transposes of $\Gamma$ and of
$\Lambda$ are the squares \eqref{eq:6ff-square-kilib} of $\fgtomit{d}$ and
of
$[\fgtomit{d},\fgtomit{d}]$,
which are right Beck--Chevalley
(\cref{rmk:6ff-coefficients-presheaves}(2)).
\Cref{lem:6ff-evaluation-detection} is applied to the right mate
\begin{equation*}
\gamma\colon \theta_{Y} \circ f_{*} \Longrightarrow f_{*} \circ \theta_{X}
\end{equation*}
of the transpose of $\Theta$, a $2$-morphism between $1$-morphisms
$d(X) \to [d,d](Y)$.
\end{proof}

The following lemma shows that the Beck--Chevalley conditions of the
projection squares pass to composites.

\begin{lem}[composition of projection squares]
\label{lem:6ff-projection-composition}
Let
$g\colon X \to W$
and
$h\colon W \to Y$
be morphisms of $\C$. If the projection squares of $d$ at $g$ and at $h$ are
left Beck--Chevalley, then the projection square of $d$ at
$h \circ g$
is left Beck--Chevalley. If the transposes of the projection squares of $d$
at $g$ and at $h$ are right Beck--Chevalley, then the transpose of the
projection square of $d$ at
$h \circ g$
is right Beck--Chevalley.
\end{lem}

\begin{proof}
Let
$f := h \circ g$.
We consider the commutative diagram
\begin{equation*}
\begin{tikzcd}[column sep=large]
d(Y) \otimes d(Y) \ar[r, "\mathrm{id} \otimes h^{*}"] \ar[d, equal] &
d(Y) \otimes d(W) \ar[r, "\mathrm{id} \otimes g^{*}"]
\ar[d, "h^{*} \otimes \mathrm{id}"] &
d(Y) \otimes d(X) \ar[d, "h^{*} \otimes \mathrm{id}"] \\
d(Y) \otimes d(Y) \ar[r, "h^{*} \otimes h^{*}"] \ar[d, equal] &
d(W) \otimes d(W) \ar[r, "\mathrm{id} \otimes g^{*}"] \ar[d, equal] &
d(W) \otimes d(X) \ar[d, "g^{*} \otimes \mathrm{id}"] \\
d(Y) \otimes d(Y) \ar[r, "h^{*} \otimes h^{*}"] \ar[d, "\otimes_{Y}"'] &
d(W) \otimes d(W) \ar[r, "g^{*} \otimes g^{*}"] \ar[d, "\otimes_{W}"] &
d(X) \otimes d(X) \ar[d, "\otimes_{X}"] \\
d(Y) \ar[r, "h^{*}"'] & d(W) \ar[r, "g^{*}"'] & d(X)
\end{tikzcd}
\end{equation*}
of $\B$. The two lower squares are the values of the morphisms $h^{*}$ and
$g^{*}$ of commutative algebras at the active morphism. The four upper
squares are tensor products of degenerate commutative squares.

We first show that the pasting of the six squares is equivalent to the
projection square of $d$ at $f$. The values at the active morphism are given
by the functor
$\mathrm{CAlg}(\ucat\B) \to \func(\Delta^{1},\ucat\B)$
that sends a commutative algebra to its multiplication. So the horizontal
pasting of the two lower squares is the value of
$f^{*} \simeq g^{*} \circ h^{*}$
at the active morphism. The first tensor factors of the four upper squares
paste to the degenerate commutative square with the edges
$\mathrm{id}_{d(Y)}$,
$\mathrm{id}_{d(Y)}$,
$f^{*}$ and $f^{*}$. The second tensor factors paste to the degenerate
commutative square with two edges $f^{*}$ and two identity edges. As the
tensor product of commutative squares is compatible with pasting, the four
upper squares paste to the upper square of the projection square of $d$ at
$f$ (\cref{def:6ff-projection}).

The left column is the vertical pasting of the projection square of $d$ at
$h$ with an identity square. In the right column, the lower two squares
paste to the projection square of $d$ at $g$. The upper right square is the
tensor product of two degenerate commutative squares with two identity
edges each. So the left mate of the upper right square, formed with
$\mathrm{id} \otimes g_{\sharp} \dashv \mathrm{id} \otimes g^{*}$,
is an identity $2$-morphism (\cref{lem:mate-correspondence}(2)), and the
upper right square is left Beck--Chevalley. So if
the projection squares of $d$ at $g$ and at $h$ are left Beck--Chevalley,
then both columns are left Beck--Chevalley, and their horizontal pasting is
left Beck--Chevalley (\cref{lem:mate-correspondence}(2)). The same argument
applies to the transposes of the squares and their right mates.
\end{proof}

\begin{proof}[Proof of \cref{cor:6ff-3ff}]
\prooflabel{cor:6ff-3ff}%
The objects and
$1$-morphisms of
$\mathrm{CAlg}(\D_{\B},\otimes)$
are those of
$\mathrm{CAlg}(\ucat\D_{\B},\otimes)$
(\cref{lem:calg}(1)). By \cref{cor:6ff-circledast} and
\cref{cor:hybrid-calg},
$\mathrm{CAlg}(\iota^{\B})$
is a locally full inclusion, and a $1$-morphism $\varphi$ between commutative
algebras of the image lies in the image if and only if $\fgtomit{\varphi}$
lies in the image of $\iota^{\B}$. Recall that $d$ is an arbitrary commutative
algebra of
$(\ucat\D_{\B},\otimes)$
whose underlying object lies in the image of $\iota^{\B}$, and that
$\theta\colon \fgtomit{d} \to [\fgtomit{d},\fgtomit{d}]$
corresponds to the multiplication of $d$. By \cref{cor:hybrid-calg}, $d$ lies
in the image of
$\mathrm{CAlg}(\iota^{\B})$
if and only if $\theta$ is a $1$-morphism of the image of $\iota^{\B}$. The
object
$[\fgtomit{d},\fgtomit{d}]$
lies in the image of $\iota^{\B}$. So $\theta$
is a $1$-morphism of the image of $\iota^{\B}$ if and only if the naturality
square \eqref{eq:square-matching-theta-naturality-square} of $\theta$ at $f$
is left Beck--Chevalley for every
$f \in \sal$,
and the transpose of the naturality square of $\theta$ at $f$ is right
Beck--Chevalley for every
$f \in \kilib$
(\cref{rmk:6ff-coefficients-presheaves}). The classes $\sal$ and $\kilib$
are closed under base change. So by \cref{prop:6ff-multilinear-projection},
this holds if and only if the projection square of $d$ at $f$ is left
Beck--Chevalley for every
$f \in \sal$,
and the transpose of the projection square of $d$ at $f$ is right
Beck--Chevalley for every
$f \in \kilib$,
i.e.\ if and only if $d$ satisfies the projection formulas.

The last claim follows from
\cref{lem:6ff-projection-composition}.
\end{proof}

%% file: 6ff-06-slices-tensor.tex
\subsection{\threeFF{} of \twoFF{}s}
\label{subsec:6ff-slices-tensor}

In this subsection $(\C,\sal,\kilib)$ is a cancellative geometric setup, $\C$
has finite limits, with terminal object $\mathrm{pt}$, and $(\B,\otimes)$ is a
commutative algebra of $\tprl$, with the notation fixed before
\cref{prop:6ff-compatible}, and for the slices before
\cref{thm:6ff-2ff-of-2ffs}, and with the objects $h^{\B}_{S}$ and the tensor
products $\circledast_{X}$ fixed before \cref{cor:6ff-3ff}.
With their tensor products, the $(\infty,2)$-categories of \twoFF{}s with
coefficients in $\B$ on the slices form a presheaf on $\C$ with values in
$\mathrm{CAlg}(\tprl)$. We will show that
this presheaf of commutative algebras lies in the image of
$\mathrm{CAlg}(\iota)$,
in a larger universe, for the geometric setup $(\C,\C,E)$.
So we have a \threeFF{} of \twoFF{}s.

\Cref{cor:6ff-3ff} is stated for presheaves with
values in a commutative algebra of $\tprl$. To apply them to a presheaf with
values in $\mathrm{CAlg}(\tprl)$, we pass to large $(\infty,2)$-categories. In
a larger universe, $\widehat{\twoCat}$ is presentable and cartesian closed, so
the cartesian product and the action of $\widehat{\Cat}$ by the cartesian
product make $\widehat{\twoCat}$ a commutative algebra
$(\widehat{\twoCat},\times)$
of the $\tprl$ of the larger universe. On underlying
$\infty$-categories, the enrichment functor
\begin{equation*}
\mathrm{CAlg}(\tprl) \longrightarrow
\mathrm{CAlg}(\ucat\widehat{\twoCat},\times)
\end{equation*}
of \cref{lem:presentable-monoidal} is equivalent to the forgetful
functor from $\mathrm{CAlg}(\tprl)$ to the symmetric monoidal
$\infty$-categories, which \cref{lem:presentable-monoidal} states for the
tensor product of each object and which we use for $1$-morphisms and their
symmetric monoidal structures as well. The composite of
a functor
$\C\opcat \to \mathrm{CAlg}(\tprl)$
with the enrichment functor is a commutative algebra of presheaves on $\C$
with values in
$(\widehat{\twoCat},\times)$
(\cref{lem:base-change-monoidal}(4)). We say that the functor
\emph{lies in the image of $\mathrm{CAlg}(\iota)$, in a larger universe}, if
this commutative algebra lies in the image of
$\mathrm{CAlg}(\iota^{\widehat{\twoCat}})$,
formed in the larger universe.

\begin{thm}[the \threeFF{} of \twoFF{}s]
\label{thm:6ff-3ff-of-3ffs}
The symmetric monoidal structures $\circledast_{X}$ form a functor
\begin{equation*}
\C\opcat \longrightarrow \mathrm{CAlg}(\tprl) \ ,
\qquad X \mapsto (\twoFFcat^{\B}_{X},\circledast_{X}) \ ,
\end{equation*}
with a natural transformation from the functor
$X \mapsto (\D_{\B,X},\otimes)$
of the tensor products of \eqref{eq:6ff-tensor-base-change} and the left
Kan extensions $\presh{f}^{*}$ along the pullbacks $f^{\times}$,
whose components are the $1$-morphisms
$L^{\B}_{X}\colon (\D_{\B,X},\otimes) \to (\twoFFcat^{\B}_{X},\circledast_{X})$.
The pair is unique up to a contractible space of choices.
The underlying functor
$\C\opcat \to \tprl$
of
$X \mapsto (\twoFFcat^{\B}_{X},\circledast_{X})$
is equivalent to the \twoFF{} of \twoFF{}s
$X \mapsto \twoFFcat^{\B}_{X}$
of \cref{thm:6ff-2ff-of-2ffs}, and we write
$f^{*}\colon (\twoFFcat^{\B}_{Y},\circledast_{Y}) \to
(\twoFFcat^{\B}_{X},\circledast_{X})$
for the value at $f\colon X \to Y$. The functor
$X \mapsto (\twoFFcat^{\B}_{X},\circledast_{X})$
lies in the image of $\mathrm{CAlg}(\iota)$, in a larger universe, for the
geometric setup $(\C,\C,E)$ of \cref{lem:6ff-E}.
\end{thm}

We will prove \proofref{thm:6ff-3ff-of-3ffs},
\proofref{prop:6ff-slice-projection-sharp} and
\proofref{prop:6ff-slice-projection-star} after
the statements are written,
in the following steps.
\begin{enumerate}
\item The functor of \cref{thm:6ff-3ff-of-3ffs} and its uniqueness will come
from the universal property of the $1$-morphisms $L^{\B}_{X}$ of
$\mathrm{CAlg}(\tprl)$ (\cref{cor:hybrid-universal},
\cref{lem:6ff-localized-functor}). The same uniqueness in $\tprl$ will
identify the underlying functor with the \twoFF{} of \twoFF{}s, as both
receive natural transformations with the components $L^{\B}_{X}$ from the
functor of the left Kan extensions along the pullbacks $f^{\times}$.
\item The first projection maps will be invertible by Frobenius reciprocity
for the restrictions of presheaves (\cref{lem:6ff-slice-frobenius}), as the
$L^{\B}_{X}$ refine to symmetric monoidal functors and the equivalences
\eqref{eq:6ff-slice-pullback} refine to equivalences of symmetric monoidal
functors (\cref{lem:6ff-slice-monoidal}).
\item For
$f \in \sal$,
the second projection map at $f$ will be right adjoint to the first
projection map at $f$ for the flipped adjunction
$f_{*} \dashv f^{*}$
of \cref{prop:6ff-ambidexterity} (\cref{lem:mate-flip}). The case
$f \in \kilib$
is dual. As the underlying presheaf lies in the image of $\iota$ by
\cref{thm:6ff-2ff-of-2ffs}(1), the case of all
$f \in E$,
the composites of morphisms of
$\sal \cup \kilib$,
will follow from the composition of projection squares
(\cref{lem:6ff-projection-composition}) for $(\C,\C,E)$ and the coefficients
$(\widehat{\twoCat},\times)$.
\item The last claim of \cref{thm:6ff-3ff-of-3ffs} will then be
\cref{cor:6ff-3ff} for $(\C,\C,E)$.
\end{enumerate}

We isolate the projection formulas as propositions.
For now assume that the first claim of \cref{thm:6ff-3ff-of-3ffs} holds.
Let $d$ be the composite of
$X \mapsto (\twoFFcat^{\B}_{X},\circledast_{X})$
with the enrichment functor, a commutative algebra of presheaves on $\C$ with
values in
$(\widehat{\twoCat},\times)$,
in the larger universe. Let
$f\colon X \to Y$
be a morphism of $\C$. The value of $d$ at $f$ is the image of the
$1$-morphism $f^{*}$ of $\mathrm{CAlg}(\tprl)$ under the enrichment functor,
a morphism of commutative monoids of $\widehat{\twoCat}$. Its value at the
active morphism
$\langle 2 \rangle \to \langle 1 \rangle$
\cite[Def.~2.4.2.1]{ha} is a commutative square
$\circledast_{X} \circ (f^{*} \times f^{*}) \simeq f^{*} \circ
\circledast_{Y}$
of $(\infty,2)$-categories, which on underlying $\infty$-categories is given
by the symmetric monoidal structure of $\ucat f^{*}$. As
$f^{*} \times f^{*} \simeq (f^{*} \times \mathrm{id}) \circ (\mathrm{id}
\times f^{*})$,
we draw the projection square of $d$ at $f$ (\cref{def:6ff-projection}) as
\begin{equation}
\label{eq:6ff-action-square}
\begin{tikzcd}[column sep=huge]
\twoFFcat^{\B}_{Y} \times \twoFFcat^{\B}_{Y} \ar[r, "\mathrm{id} \times f^{*}"]
\ar[d, "\circledast_{Y}"'] &
\twoFFcat^{\B}_{Y} \times \twoFFcat^{\B}_{X}
\ar[d, "\circledast_{X} \circ (f^{*} \times \mathrm{id})"] \\
\twoFFcat^{\B}_{Y} \ar[r, "f^{*}"'] & \twoFFcat^{\B}_{X}
\end{tikzcd}
\end{equation}
The right vertical functor
$(H,F) \mapsto f^{*}H \circledast_{X} F$
is the action of $\twoFFcat^{\B}_{Y}$ on $\twoFFcat^{\B}_{X}$ through $f^{*}$,
and the square expresses that $f^{*}$ is linear over $\twoFFcat^{\B}_{Y}$. The
projection maps of $d$ at $f$ are the mates of this square with respect to the
adjunctions
$f_{\sharp} \dashv f^{*}$
and
$f^{*} \dashv f_{*}$
and their products with the identity of $\twoFFcat^{\B}_{Y}$.

\begin{prop}
\label{prop:6ff-slice-projection-sharp}
Let
$f\colon X \to Y$
be a morphism of $\C$. The first projection map $q$ of $d$ at $f$ is
invertible, i.e.\ the square \eqref{eq:6ff-action-square} is left
Beck--Chevalley. That is, the components
\begin{equation*}
q_{H,F}\colon f_{\sharp}(f^{*}H \circledast_{X} F) \longrightarrow
f_{\sharp}(f^{*}H \circledast_{X} f^{*}f_{\sharp}F) \simeq
f_{\sharp}f^{*}(H \circledast_{Y} f_{\sharp}F) \longrightarrow
H \circledast_{Y} f_{\sharp}F
\end{equation*}
of its left mate are invertible, for
$H \in \twoFFcat^{\B}_{Y}$
and
$F \in \twoFFcat^{\B}_{X}$.
By \cref{constr:mates}(1), $q_{H,F}$ is the composite of the unit at $F$, the
symmetric monoidal structure of $f^{*}$ and the counit. In particular
$f_{\sharp}f^{*}H \simeq H \circledast_{Y} L^{\B}_{Y}h^{\B}_{f}$
naturally in $H$, for the object $f$ of $\C_{/Y}$.
\end{prop}

\begin{prop}
\label{prop:6ff-slice-projection-star}
Let
$f\colon X \to Y$
be a morphism of $E$. The second projection map $\rho$ of $d$ at $f$ is
invertible, i.e.\ the transpose of the square \eqref{eq:6ff-action-square} is
right Beck--Chevalley. That is, the components
\begin{equation*}
\rho_{H,F}\colon H \circledast_{Y} f_{*}F \longrightarrow
f_{*}f^{*}(H \circledast_{Y} f_{*}F) \simeq
f_{*}(f^{*}H \circledast_{X} f^{*}f_{*}F) \longrightarrow
f_{*}(f^{*}H \circledast_{X} F)
\end{equation*}
of its right mate are invertible, for
$H \in \twoFFcat^{\B}_{Y}$
and
$F \in \twoFFcat^{\B}_{X}$.
By \cref{constr:mates}(2), $\rho_{H,F}$ is the composite of the unit, the
symmetric monoidal structure of $f^{*}$ and the counit at $F$.
\end{prop}

The rest of this subsection proves \cref{thm:6ff-3ff-of-3ffs} and
\cref{prop:6ff-slice-projection-sharp,prop:6ff-slice-projection-star}. We use
the functor
$X \mapsto (\D_{\B,X},\otimes)$
and the refinements of the $f^{*}$ of \cref{lem:6ff-slice-monoidal}.

\begin{lem}
\label{lem:6ff-E-cancellative}
The class $E$ is closed under diagonals. So $(\C,\C,E)$ is a cancellative
geometric setup.
\end{lem}

\begin{proof}
Let
$f\colon X \to Z$
and
$g\colon Z \to Y$
be morphisms of $\C$. The diagonal
$\Delta_{gf}\colon X \to X \times_{Y} X$
is the composite of
$\Delta_{f}\colon X \to X \times_{Z} X$
and the base change
$X \times_{Z} X \to X \times_{Y} X$
of $\Delta_{g}$ along
$X \times_{Y} X \to Z \times_{Y} Z$.
As $E$ is closed under composition and base change (\cref{lem:6ff-E}),
$\Delta_{gf}$ lies in $E$ if $\Delta_{f}$ and $\Delta_{g}$ lie in $E$. The
diagonals of the morphisms of
$\sal \cup \kilib$
lie in
$\sal \cup \kilib$,
as $(\C,\sal,\kilib)$ is cancellative. So the diagonal of every morphism of
$E$ lies in $E$, by induction on the length of a factorization into morphisms
of
$\sal \cup \kilib$.
\end{proof}

\begin{lem}[functors under localizations]
\label{lem:6ff-localized-functor}
Let $\mathcal{A}$ be an $\infty$-category, and let
$\mathfrak{D}\colon \C\opcat \to \mathcal{A}$
be a functor. For every
$X \in \C$,
let
$u_{X}\colon \mathfrak{D}(X) \to \mathfrak{P}_{X}$
be a morphism of $\mathcal{A}$ such that restriction along $u_{X}$ is the
inclusion of a union of components
$\mapp_{\mathcal{A}}(\mathfrak{P}_{X},Z) \to
\mapp_{\mathcal{A}}(\mathfrak{D}(X),Z)$
for every
$Z \in \mathcal{A}$.
Suppose that for every morphism
$f\colon X \to Y$
of $\C$ the morphism
$u_{X} \circ \mathfrak{D}(f)$
lies in the image of the restriction along $u_{Y}$. Then the pairs of a
functor
$\mathfrak{P}\colon \C\opcat \to \mathcal{A}$
and a natural transformation
$\mathfrak{D} \Rightarrow \mathfrak{P}$
whose components are the $u_{X}$ form a contractible space.
\end{lem}

\begin{proof}
Let
$\mathcal{M} \subset \func(\Delta^{1},\mathcal{A})$
be the full subcategory on the morphisms
$u\colon V \to W$
such that restriction along $u$ is the inclusion of a union of components
$\mapp_{\mathcal{A}}(W,Z) \to \mapp_{\mathcal{A}}(V,Z)$
for every $Z$. It contains the $u_{X}$. By \eqref{eq:prelim-end} for
$K = \Delta^{1}$,
the mapping spaces of $\mathcal{M}$ are the pullbacks
\begin{equation*}
\mapp_{\mathcal{M}}(u,u') \simeq \mapp(V,V') \times_{\mapp(V,W')} \mapp(W,W')
\ ,
\end{equation*}
so on mapping spaces
$\mathrm{ev}_{0}\colon \mathcal{M} \to \mathcal{A}$
is the inclusion of a union of components, as a base change of restriction
along $u$. Let $\mathcal{N}$ be the full subcategory of
$\C\opcat \times_{\mathcal{A}} \mathcal{M}$,
formed with $\mathfrak{D}$ and $\mathrm{ev}_{0}$, on the objects
$(X,u_{X})$.
Its projection to $\C\opcat$ is surjective on objects, and on mapping spaces
it is the base change of these inclusions along the maps induced by
$\mathfrak{D}$, which land in their images, as
$u_{X} \circ \mathfrak{D}(f)$
lies in the image of the restriction along $u_{Y}$. So
$\mathcal{N} \to \C\opcat$
is an equivalence. A pair as in the statement is a section of the projection
$\C\opcat \times_{\mathcal{A}} \func(\Delta^{1},\mathcal{A}) \to \C\opcat$
whose values lie in $\mathcal{N}$, i.e.\ a section of
$\mathcal{N} \to \C\opcat$,
and the space of sections of an equivalence is contractible. The functor
$\mathfrak{P}$ is the composite of a section with $\mathrm{ev}_{1}$.
\end{proof}

\begin{proof}[Proof of the first claims of \cref{thm:6ff-3ff-of-3ffs}]
\prooflabel{thm:6ff-3ff-of-3ffs}%
For every
$X \in \C$
and every object $\mathcal{X}$ of $\mathrm{CAlg}(\tprl)$, restriction along
the $1$-morphism
$L^{\B}_{X}\colon (\D_{\B,X},\otimes) \to
(\twoFFcat^{\B}_{X},\circledast_{X})$
is the inclusion of a union of components
\begin{equation*}
\mapp_{\mathrm{CAlg}}\bigl( (\twoFFcat^{\B}_{X},\circledast_{X}),
\mathcal{X} \bigr) \longrightarrow
\mapp_{\mathrm{CAlg}}\bigl( (\D_{\B,X},\otimes),\mathcal{X} \bigr)
\end{equation*}
(\cref{cor:hybrid-universal}). For
$f\colon X \to Y$
the $1$-morphism
$L^{\B}_{X} \circ \presh{f}^{*}\colon (\D_{\B,Y},\otimes) \to
(\twoFFcat^{\B}_{X},\circledast_{X})$
factors through $L^{\B}_{Y}$ (\cref{lem:6ff-slice-monoidal}). So by
\cref{lem:6ff-localized-functor} for
$\mathcal{A} = \mathrm{CAlg}(\tprl)$,
there is a functor
$X \mapsto (\twoFFcat^{\B}_{X},\circledast_{X})$
with a natural transformation from
$X \mapsto (\D_{\B,X},\otimes)$
with components the $L^{\B}_{X}$, unique up to a contractible space of choices.
By
the uniqueness in \cref{lem:6ff-slice-monoidal}, its value at $f$ is the
refinement of $f^{*}$, with the refinement of \eqref{eq:6ff-slice-pullback} as
naturality square.

We compare the underlying functor with the \twoFF{} of \twoFF{}s. Let
$\mathfrak{D}\colon \C\opcat \to \tprl$
be the underlying functor of
$X \mapsto (\D_{\B,X},\otimes)$,
with the values $\D_{\B,X}$ and $\presh{f}^{*}$. By construction and by
\cref{thm:6ff-functoriality}, the composite of
$f \mapsto f^{\times}$
with the functor of \cref{cor:6ff-functoriality-coefficients}(2) is a natural
transformation from $\mathfrak{D}$ to the \twoFF{} of \twoFF{}s whose
components are the $L^{\B}_{X}$. The forgetful functor
$\mathrm{CAlg}(\tprl) \to \tprl$
sends the pair of the first part to a second functor
$\C\opcat \to \tprl$
with a natural transformation from $\mathfrak{D}$ whose components are the
$L^{\B}_{X}$. Restriction along the $1$-morphism $L^{\B}_{X}$ of $\tprl$ is a
locally full inclusion, hence the inclusion of a union of components on
cores (\cref{lem:hybrid-maps-out}), and
$L^{\B}_{X} \circ \presh{f}^{*} \simeq f^{*} \circ L^{\B}_{Y}$
by \eqref{eq:6ff-slice-pullback}. So by \cref{lem:6ff-localized-functor} for
$\mathcal{A} = \tprl$,
the two pairs are equivalent. In particular the underlying functor of
$X \mapsto (\twoFFcat^{\B}_{X},\circledast_{X})$
is equivalent to the \twoFF{} of \twoFF{}s.
\end{proof}

\begin{proof}[Proof of \cref{prop:6ff-slice-projection-sharp}]
\prooflabel{prop:6ff-slice-projection-sharp}%
Let $\delta$ be the composite of
$X \mapsto (\D_{\B,X},\otimes)$
with the enrichment functor, and let
$L\colon \delta \to d$
be the morphism of commutative algebras with the components $L^{\B}_{X}$, the
image of the natural transformation of \cref{thm:6ff-3ff-of-3ffs} under the
enrichment functor. Let $\lambda$ be the naturality square of $L$ at $f$, a
refinement of \eqref{eq:6ff-slice-pullback} (proof of
\cref{thm:6ff-3ff-of-3ffs}). Let $A$ be the vertical pasting of the projection
square of $\delta$ at $f$ (\cref{def:6ff-projection}) with $\lambda$, and let
$B$ be the vertical pasting of
$\mathrm{id} \times \lambda$
with the square \eqref{eq:6ff-action-square}, the projection square of $d$ at
$f$,
\begin{equation*}
\begin{tikzcd}[column sep=large]
\D_{\B,Y} \times \D_{\B,Y} \ar[r, "\mathrm{id} \times \presh{f}^{*}"]
\ar[d, "\otimes"'] &
\D_{\B,Y} \times \D_{\B,X} \ar[d, "\otimes \circ (\presh{f}^{*} \times
\mathrm{id})"]
\\
\D_{\B,Y} \ar[r, "\presh{f}^{*}"] \ar[d, "L^{\B}_{Y}"'] & \D_{\B,X}
\ar[d, "L^{\B}_{X}"]
\ar[dl, Rightarrow, shorten=3mm, "\lambda"'] \\
\twoFFcat^{\B}_{Y} \ar[r, "f^{*}"'] & \twoFFcat^{\B}_{X}
\end{tikzcd}
\qquad
\begin{tikzcd}[column sep=large]
\D_{\B,Y} \times \D_{\B,Y} \ar[r, "\mathrm{id} \times \presh{f}^{*}"]
\ar[d, "L^{\B}_{Y} \times L^{\B}_{Y}"'] & \D_{\B,Y} \times \D_{\B,X}
\ar[d, "L^{\B}_{Y} \times L^{\B}_{X}"] \ar[dl, Rightarrow, shorten=5mm,
"\mathrm{id} \times \lambda"'] \\
\twoFFcat^{\B}_{Y} \times \twoFFcat^{\B}_{Y} \ar[r, "\mathrm{id} \times f^{*}"]
\ar[d, "\circledast_{Y}"'] & \twoFFcat^{\B}_{Y} \times \twoFFcat^{\B}_{X}
\ar[d, "\circledast_{X} \circ (f^{*} \times \mathrm{id})"] \\
\twoFFcat^{\B}_{Y} \ar[r, "f^{*}"'] & \twoFFcat^{\B}_{X}
\end{tikzcd}
\end{equation*}
We show that the squares $A$ and $B$ are equivalent. The value of the functor
of \cref{def:6ff-projection} at $\lambda$, a morphism from $\delta(f)$ to
$d(f)$, is a commutative cube with the projection squares of $\delta$ and of
$d$ at $f$ as front face and back face, and with the face
$\mathrm{id} \times \lambda$
between the upper horizontal edges and the face $\lambda$ between the lower
horizontal edges. The restriction
of the cube to the product of the horizontal direction with the diagonal of
the square formed by the vertical direction and the direction from front to
back is a commutative square, equivalent to $A$ and to $B$, as each of the two
$2$-simplices of
$\Delta^{1} \times \Delta^{1}$
contains the diagonal.

We form left mates with respect to
$\presh{f}_{\sharp} \dashv \presh{f}^{*}$,
$f_{\sharp} \dashv f^{*}$
and their products with identities. The left mate of the projection square of
$\delta$ at $f$ has the invertible components $p_{w,z}$ of
\cref{lem:6ff-slice-frobenius} (\cref{constr:mates}(1)), and the left mate of
$\lambda$ is invertible (\cref{prop:6ff-slice-adjunctions}(1)). So $A$ and $B$
are left Beck--Chevalley (\cref{lem:mate-correspondence}(2)). The left mate of
$\mathrm{id} \times \lambda$,
the product of the identity with the left mate of $\lambda$, is invertible. So
by \cref{lem:mate-correspondence}(2) for $B$,
$q_{L^{\B}_{Y}w,L^{\B}_{X}z}$
is invertible for all
$w \in \D_{\B,Y}$
and
$z \in \D_{\B,X}$.

As $f_{\sharp}$, $f^{*}$ and the $\circledast$ are $\Cat$-linear left adjoints
in each variable (\cref{def:6ff-slice-functors}, \cref{thm:6ff-2ff-of-2ffs}(1),
\cref{cor:6ff-circledast}),
$ q _{-,-} $ commutes with colimits in each variable.
The general case then follows by a bar resolution, thanks to the monadicity
(\cref{thm:hybrid-monadic}) of two-dimensional localizations.
\end{proof}

\begin{proof}[Proof of \cref{prop:6ff-slice-projection-star}]
\prooflabel{prop:6ff-slice-projection-star}%
Let
$f \in \sal$,
and let $\nu$ and $\kappa$ be the unit and the counit of
$f^{*} \dashv f_{*}$.
By \cref{prop:6ff-adjoint-units}(2), there are adjunctions
$\nu^{L} \dashv \nu$
and
$\kappa^{L} \dashv \kappa$,
and hence adjunctions
$\mathrm{id} \times \nu^{L} \dashv \mathrm{id} \times \nu$
and
$\mathrm{id} \times \kappa^{L} \dashv \mathrm{id} \times \kappa$,
as
$\mathrm{id} \times -$
refines to a functor of $(\infty,2)$-categories. So \cref{lem:mate-flip} for
the transpose of the square \eqref{eq:6ff-action-square} gives an adjunction
$\beta \dashv \rho$,
where $\beta$ has the components
\begin{equation*}
\begin{split}
\beta_{H,F}\colon f_{*}(f^{*}H \circledast_{X} F)
&\xrightarrow{f_{*}(f^{*}H \circledast_{X} \kappa^{L}_{F})}
f_{*}(f^{*}H \circledast_{X} f^{*}f_{*}F) \\
&\simeq f_{*}f^{*}(H \circledast_{Y} f_{*}F)
\xrightarrow{\nu^{L}_{H \circledast_{Y} f_{*}F}} H \circledast_{Y} f_{*}F \ ,
\end{split}
\end{equation*}
with the equivalence given by the symmetric monoidal structure of $f^{*}$. So
$\rho$ is invertible if and only if $\beta$ is.
The $2$-morphism $\beta$ is built from $f_{*}$, $\kappa^{L}$ and $\nu^{L}$.
The adjunction
$f^{*} \dashv f_{*}$,
with its unit $\nu$ and its counit $\kappa$, is unique up to a contractible
space of choices (\cref{thm:adj-lifting}(1)), and so are the left adjoints
$\nu^{L}$ and $\kappa^{L}$ of $\nu$ and $\kappa$ (\cref{thm:adj-lifting}(1) in
$(-)^{\mathrm{co}}$). So $\beta$ is unique up to a contractible space of
choices.

We show that $\beta$ is invertible. Let $\zeta$ and $\varepsilon$ be the unit
and the counit of
$f_{\sharp} \dashv f^{*}$.
Let
$\theta\colon f_{\sharp} \Rightarrow f_{*}$
be the equivalence of \cref{prop:6ff-ambidexterity}, with an equivalence
$(f^{*})_{\natural}\theta \cdot \zeta \simeq \kappa^{L}$
of $2$-morphisms
$\mathrm{id} \Rightarrow f^{*} \circ f_{*}$.
The space of adjunctions with right adjoint $f^{*}$ is contractible, and an
adjunction is determined by its right adjoint, its left adjoint and its unit
(\cref{thm:adj-lifting}(1) in $(-)^{\mathrm{co}}$, \cref{thm:adj-lifting}(2)).
So the pair of $\theta$ and this equivalence is unique up to a contractible
space of choices, and $\theta$ extends to an equivalence from the adjunction
$f_{\sharp} \dashv f^{*}$
to the adjunction
$f_{*} \dashv f^{*}$
with unit $\kappa^{L}$. By \cref{prop:6ff-ambidexterity}, the counit of the
latter is equivalent to $\nu^{L}$. So there is a (non-canonical) equivalence
$\nu^{L} \cdot (f^{*})^{\natural}\theta \simeq \varepsilon$
of $2$-morphisms
$f_{\sharp} \circ f^{*} \Rightarrow \mathrm{id}$,
of which we only use the existence. Let
$H \in \twoFFcat^{\B}_{Y}$
and
$F \in \twoFFcat^{\B}_{X}$.
Consider the diagram
\begin{equation*}
\begin{tikzcd}[column sep=huge]
f_{\sharp}(f^{*}H \circledast_{X} F) \ar[r, "\theta"]
\ar[d, "f_{\sharp}(f^{*}H \circledast_{X} \zeta_{F})"'] &
f_{*}(f^{*}H \circledast_{X} F)
\ar[d, "f_{*}(f^{*}H \circledast_{X} \kappa^{L}_{F})"] \\
f_{\sharp}(f^{*}H \circledast_{X} f^{*}f_{\sharp}F) \ar[r] \ar[d, "\simeq"'] &
f_{*}(f^{*}H \circledast_{X} f^{*}f_{*}F) \ar[d, "\simeq"] \\
f_{\sharp}f^{*}(H \circledast_{Y} f_{\sharp}F) \ar[r] \ar[d, "\varepsilon"'] &
f_{*}f^{*}(H \circledast_{Y} f_{*}F) \ar[d, "\nu^{L}"] \\
H \circledast_{Y} f_{\sharp}F \ar[r, "H \circledast_{Y} \theta_{F}"'] &
H \circledast_{Y} f_{*}F
\end{tikzcd}
\end{equation*}
whose left column is $q_{H,F}$ and whose right column is $\beta_{H,F}$. The
vertical equivalences are given by the symmetric monoidal structure of
$f^{*}$. The upper horizontal $1$-morphism is a component of $\theta$. The two
unlabeled $1$-morphisms are the composite of
$f_{\sharp}(f^{*}H \circledast_{X} f^{*}\theta_{F})$
with a component of $\theta$ and the composite of
$f_{\sharp}f^{*}(H \circledast_{Y} \theta_{F})$
with a component of $\theta$. There is an equivalence between the two
composites of the upper square, by the naturality of $\theta$ and by
$(f^{*})_{\natural}\theta \cdot \zeta \simeq \kappa^{L}$.
There is an equivalence between the two composites of the middle square, by
the naturality of $\theta$ and of the symmetric monoidal structure of
$f^{*}$.
There is an equivalence between the two composites of the lower square, by
the naturality of $\varepsilon$ and by
$\nu^{L} \cdot (f^{*})^{\natural}\theta \simeq \varepsilon$.
The horizontal $1$-morphisms are invertible, and $q_{H,F}$ is invertible by
\cref{prop:6ff-slice-projection-sharp}. So every $\beta_{H,F}$ is invertible,
and hence $\beta$ and $\rho$ are invertible.

Dually, let
$f \in \kilib$.
The dual parts of \cref{prop:6ff-adjoint-units} and of \cref{lem:mate-flip}
give an adjunction
$\rho \dashv \beta'$,
where $\beta'$ has the components of $\beta$ with $\kappa^{R}$ and $\nu^{R}$
in place of $\kappa^{L}$ and $\nu^{L}$. The argument above, with the dual part
of \cref{prop:6ff-ambidexterity}, shows that $\beta'$ is invertible. So $\rho$
is invertible.

Now let
$f \in E$,
a composite of morphisms of
$\sal \cup \kilib$.
As $(\C,\C,E)$ is a cancellative geometric setup
(\cref{lem:6ff-E-cancellative}) and the underlying presheaf of $d$ lies in the
image of $\iota$ by the first claims of \cref{thm:6ff-3ff-of-3ffs} and
\cref{thm:6ff-2ff-of-2ffs}(1), \cref{lem:6ff-projection-composition} applies to
$d$, for $(\C,\C,E)$ and the coefficients
$(\widehat{\twoCat},\times)$,
in the larger universe, and shows by induction on the number of factors of $f$
that $\rho$ is invertible.
\end{proof}

\begin{proof}[Proof of the last claim of \cref{thm:6ff-3ff-of-3ffs}]
The geometric setup $(\C,\C,E)$ is cancellative
(\cref{lem:6ff-E-cancellative}). By \cref{cor:6ff-3ff} for $(\C,\C,E)$ and
the coefficients
$(\widehat{\twoCat},\times)$,
in the larger universe, $d$ lies in the image of
$\mathrm{CAlg}(\iota^{\widehat{\twoCat}})$
if the underlying presheaf of $d$ lies in the image of $\iota$ and $d$
satisfies the projection formulas. The underlying presheaf of $d$, the
composite of the underlying functor of
$X \mapsto (\twoFFcat^{\B}_{X},\circledast_{X})$
with the functor
$\tprl \to \widehat{\twoCat}$,
lies in the image of $\iota$ by the first claims of
\cref{thm:6ff-3ff-of-3ffs} and \cref{thm:6ff-2ff-of-2ffs}(1). The first
projection maps of $d$ at the
morphisms of $\C$ are invertible by \cref{prop:6ff-slice-projection-sharp},
and the second projection maps of $d$ at the morphisms of $E$ by
\cref{prop:6ff-slice-projection-star}.
\end{proof}

%% file: 6ff-07-duality-shriek.tex
\subsection{Duality and lower shriek}
\label{subsec:6ff-duality}

In this subsection $(\C,\sal,\kilib)$ is a cancellative geometric setup, $\C$
has finite limits, with terminal object $\mathrm{pt}$, and
$(\B,\otimes)$ is a commutative algebra of $\tprl$, e.g.\ $\Cat$ or $\prk$.
We use the notation fixed before \cref{prop:6ff-compatible}. For the slices of
$\C$, we use the notation fixed before and in \cref{def:6ff-slice-functors},
e.g.\ the class $E$, the $(\infty,2)$-categories $\twoFFcat^{\B}_{X}$ of
\twoFF{}s with coefficients in $\B$ on the slices $\C_{/X}$, the two-dimensional
localizations $L^{\B}_{X}$ and the functors
$f_{\sharp} \dashv f^{*}$.
We also use the objects $h^{\B}_{S}$ and the tensor products
$\circledast_{X}$ fixed before \cref{cor:6ff-3ff}.
For a morphism
$e\colon X \to Y$
of $E$, the representable \twoFF{} of $e$ on the slice $\C_{/Y}$ will be
dualizable (\cref{prop:6ff-dualizable}). We will define the mixed value of a
\twoFF{} at $e$, an object of $\B$, as the $\B$-valued hom out of the image
in $\twoFFcat^{\B}(\C)$ of the dual of this representable \twoFF{}, and the
exceptional pushforwards between the
mixed values as the precompositions with the duals of the morphisms over $Y$,
with no factorization chosen (\cref{def:6ff-shriek}). The exceptional
pushforwards will satisfy base change (\cref{prop:6ff-shriek-bc}). Finally, we
will define the kernel $(\infty,2)$-category of a \threeFF{} $F$ with
coefficients in $\B$ on $\C$ as the $(\infty,2)$-category of $F$-modules in
$\twoFFcat^{\B}(\C)$
(\cref{def:6ff-kernel}).

For
$X \in \C$,
let
$\mathbb{1}_{X} := L^{\B}_{X}h^{\B}_{\mathrm{id}_{X}}$
be the unit of $\circledast_{X}$, and let $[-,-]_{X}$ be the internal hom of
$(\twoFFcat^{\B}_{X},\circledast_{X})$
\eqref{eq:hybrid-internal-hom}. As
$(\twoFFcat^{\B}_{X},\circledast_{X}) \simeq (\twoFFcat_{X},\circledast_{X})
\otimes (\B,\otimes)$
under
$(\D_{\B,X},\otimes)$
(\cref{cor:6ff-circledast}), restriction of scalars along the inclusion of the
factor $(\B,\otimes)$ \cite[Prop.~3.2.4.7]{ha} makes $\twoFFcat^{\B}_{X}$ the
free $\B$-module on $\twoFFcat_{X}$ \cite[Cor.~3.4.1.7, Thm.~4.5.3.1]{ha},
with the action
$(A,C) \mapsto L^{\B}_{X}(h_{\mathrm{id}_{X}} \odot A) \circledast_{X} C$
\eqref{eq:6ff-tensor-base-change}
for $ A\in \B $ and
$ C\in \twoFFcat{}^{\B}_{X} $.
We write $\Homs_{X}$ for the $\B$-valued
hom of $\twoFFcat^{\B}_{X}$ (\cref{lem:valued-homs}).

By \eqref{eq:valued-homs}, the equivalences
$L^{\B}_{X}(h_{\mathrm{id}_{X}} \odot A) \circledast_{X} L^{\B}_{X}h^{\B}_{S}
\simeq L^{\B}_{X}((h_{\mathrm{id}_{X}} \odot A) \otimes h^{\B}_{S}) \simeq
L^{\B}_{X}(h_{S} \odot A)$
of \cref{cor:6ff-circledast} and \eqref{eq:6ff-tensor-base-change},
\eqref{eq:adjunction-homs} for
$L^{\B}_{X} \dashv \iota^{\B}_{X}$,
and \eqref{eq:6ff-coefficients},
\begin{equation*}
\Hom_{\B}(A,\Homs_{X}(L^{\B}_{X}h^{\B}_{S},G)) \simeq
\Hom_{\twoFFcat^{\B}_{X}}(L^{\B}_{X}(h_{S} \odot A),G) \simeq
\Hom_{\D_{\B,X}}(h_{S} \odot A,\iota^{\B}_{X}G) \simeq
\Hom_{\B}(A,(\iota^{\B}_{X}G)(S))
\end{equation*}
naturally in
$A \in \B$,
$S \in \C_{/X}$
and
$G \in \twoFFcat^{\B}_{X}$.
So \cref{lem:valued-homs}(2) gives
\begin{equation}
\label{eq:6ff-yoneda}
\Homs_{X}(L^{\B}_{X}h^{\B}_{S},G) \simeq (\iota^{\B}_{X}G)(S)
\end{equation}
naturally in $S$ and $G$.

\begin{lem}
\label{lem:6ff-star-representables}
Let
$b\colon Y' \to Y$
be a morphism of $\C$.
\begin{enumerate}
\item
$b^{*}L^{\B}_{Y}h^{\B}_{S} \simeq L^{\B}_{Y'}h^{\B}_{b^{\times}S}$
naturally in
$S \in \C_{/Y}$,
compatibly with composition in $b$.
\item For
$U \in \C_{/Y}$,
let
$\mathrm{pr}_{U}\colon \Sigma_{b}b^{\times}U \to U$
be the counit of
$\Sigma_{b} \dashv b^{\times}$
at $U$, and let $\varepsilon$ be the counit of
$b_{\sharp} \dashv b^{*}$.
The composite
\begin{equation*}
L^{\B}_{Y}h^{\B}_{\Sigma_{b}b^{\times}U} \simeq
b_{\sharp}L^{\B}_{Y'}h^{\B}_{b^{\times}U} \simeq
b_{\sharp}b^{*}L^{\B}_{Y}h^{\B}_{U}
\xrightarrow{\varepsilon_{L^{\B}_{Y}h^{\B}_{U}}} L^{\B}_{Y}h^{\B}_{U}
\end{equation*}
of the inverse of \eqref{eq:6ff-slice-sharp}, the inverse of the equivalence
of (1) and the component of $\varepsilon$ is equivalent to
$L^{\B}_{Y}h^{\B}_{\mathrm{pr}_{U}}$,
as natural transformations between functors
$\C_{/Y} \to \twoFFcat^{\B}_{Y}$.
\end{enumerate}
\end{lem}

\begin{proof}
(1) By \cref{cor:6ff-functoriality-coefficients}(1) for $b^{\times}$,
$\presh{b}^{*}(h_{S} \odot A) \simeq h_{b^{\times}S} \odot A$
naturally in
$S \in \C_{/Y}$
and
$A \in \B$.
For the unit of $\B$ in place of $A$, the claim follows from the
equivalence
$b^{*}L^{\B}_{Y} \simeq L^{\B}_{Y'}\presh{b}^{*}$
\eqref{eq:6ff-slice-pullback}. These equivalences are compatible with
composition, as the squares \eqref{eq:6ff-slice-pullback} are values of the
functor of \cref{cor:6ff-functoriality-coefficients}(2), and left Kan
extensions of presheaves compose.

(2) On representable presheaves, the adjunction
$\presh{b}_{\sharp} \dashv \presh{b}^{*}$
restricts to
$\Sigma_{b} \dashv b^{\times}$,
under
$\presh{b}_{\sharp}h^{\B}_{V} \simeq h^{\B}_{\Sigma_{b}V}$
(\cref{cor:6ff-functoriality-coefficients}(1) for $\Sigma_{b}$)
and the equivalences
$\presh{b}^{*}h^{\B}_{U} \simeq h^{\B}_{b^{\times}U}$
of the proof of (1). So the counit of
$\presh{b}_{\sharp} \dashv \presh{b}^{*}$
at the representable presheaf $h^{\B}_{U}$ is equivalent to
$h^{\B}_{\mathrm{pr}_{U}}$,
naturally in $U$. As $L^{\B}_{Y'}$ and $L^{\B}_{Y}$ form a $1$-morphism
from the adjunction
$\presh{b}_{\sharp} \dashv \presh{b}^{*}$
to the adjunction
$b_{\sharp} \dashv b^{*}$,
with the squares \eqref{eq:6ff-slice-sharp} and
\eqref{eq:6ff-slice-pullback} (\cref{prop:6ff-slice-adjunctions}(1)),
the functor $L^{\B}_{Y}$ sends the counit of
$\presh{b}_{\sharp} \dashv \presh{b}^{*}$
to the counit $\varepsilon$, as $2$-morphisms
$L^{\B}_{Y}\presh{b}_{\sharp}\presh{b}^{*} \Rightarrow L^{\B}_{Y}$.
The restriction along
$h^{\B}\colon \C_{/Y} \to \D_{\B,Y}$
gives (2).
\end{proof}

An object of $\twoFFcat^{\B}_{X}$ is
\emph{dualizable} if it is a dualizable object of the symmetric monoidal
$\infty$-category
$(\ucat\twoFFcat^{\B}_{X},\circledast_{X})$
\cite[Def.~4.6.1.7]{ha}. For a dualizable object $P$, the object
$[P,\mathbb{1}_{X}]_{X}$
is a dual of $P$ (\cref{lem:duals}(1)).

\begin{prop}[dualizable representables]
\label{prop:6ff-dualizable}
Let
$e\colon X \to Y$
be a morphism of $E$. Then the object
$L^{\B}_{Y}h^{\B}_{e}$
of $\twoFFcat^{\B}_{Y}$ is dualizable, and its dual
\begin{equation*}
D_{X/Y} := [L^{\B}_{Y}h^{\B}_{e},\mathbb{1}_{Y}]_{Y}
\end{equation*}
is equivalent to
$e_{*}\mathbb{1}_{X}$.
\end{prop}

\begin{proof}
We suppress the symmetric monoidal structure of $e^{*}$ and the associativity
and unit constraints from the formulas in this proof. Let
$P := e_{\sharp}\mathbb{1}_{X}$
and
$Q := e_{*}\mathbb{1}_{X}$,
let
$\zeta\colon \mathbb{1}_{X} \to e^{*}P$
be the unit of
$e_{\sharp} \dashv e^{*}$
at $\mathbb{1}_{X}$, and let $\kappa$ be the counit of $e^{*} \dashv e_{*}$
(\cref{prop:6ff-slice-adjunctions}(3)).

By \eqref{eq:6ff-slice-sharp},
$P \simeq L^{\B}_{Y}h^{\B}_{e}$.
By \cref{prop:6ff-slice-projection-sharp}, the $1$-morphisms
$q_{D,\mathbb{1}_{X}}\colon e_{\sharp}e^{*}D \to D \circledast_{Y} P$
are invertible, and $q_{D,\mathbb{1}_{X}}$ is the composite of
$e_{\sharp}(e^{*}D \circledast_{X} \zeta)$
and the counit of
$e_{\sharp} \dashv e^{*}$
at
$D \circledast_{Y} P$.
So $q_{D,\mathbb{1}_{X}}$ corresponds to
$e^{*}D \circledast_{X} \zeta$
under
$e_{\sharp} \dashv e^{*}$
\eqref{eq:adjunction-homs}. As $e \in E$, the $1$-morphisms
$\rho_{C,\mathbb{1}_{X}}\colon C \circledast_{Y} Q \to e_{*}e^{*}C$
are invertible, and
$\rho_{C,\mathbb{1}_{X}}$
is the composite of the unit of
$e^{*} \dashv e_{*}$
at
$C \circledast_{Y} Q$
and
$e_{*}(e^{*}C \circledast_{X} \kappa_{\mathbb{1}_{X}})$
(\cref{prop:6ff-slice-projection-star}). The composite adjunction
$e_{\sharp}e^{*} \dashv e_{*}e^{*}$
(\cref{lem:adj-composite}) and the invertible $2$-morphisms
$q_{-,\mathbb{1}_{X}}\colon e_{\sharp}e^{*} \Rightarrow - \circledast_{Y} P$
and
$\rho_{-,\mathbb{1}_{X}}\colon - \circledast_{Y} Q \Rightarrow e_{*}e^{*}$
give an adjunction
$- \circledast_{Y} P \dashv - \circledast_{Y} Q$.
In particular,
$D_{X/Y} \simeq [P,\mathbb{1}_{Y}]_{Y} \simeq Q$
by \eqref{eq:hybrid-internal-hom}. By construction and
\cref{lem:adj-composite}, the equivalences \eqref{eq:adjunction-homs} of this
adjunction are given by the composites
\begin{equation*}
\Hom_{\twoFFcat^{\B}_{Y}}(D \circledast_{Y} P,C) \simeq
\Hom_{\twoFFcat^{\B}_{X}}(e^{*}D,e^{*}C) \simeq
\Hom_{\twoFFcat^{\B}_{Y}}(D,e_{*}e^{*}C) \simeq
\Hom_{\twoFFcat^{\B}_{Y}}(D,C \circledast_{Y} Q)
\end{equation*}
of the precomposition with $q_{D,\mathbb{1}_{X}}$, of the two adjunctions and
of the postcomposition with the inverse of
$\rho_{C,\mathbb{1}_{X}}$,
for
$C, D \in \twoFFcat^{\B}_{Y}$,
where the first equivalence sends $g$ to
$e^{*}g \circ (e^{*}D \circledast_{X} \zeta)$.

Let $\gamma$ be the counit of
$- \circledast_{Y} P \dashv - \circledast_{Y} Q$.
By \eqref{eq:adjunction-homs}, the inverses of the composite equivalences above
send $g$ to
$\gamma_{C} \circ (g \circledast_{Y} P)$.
So by \cite[Lemma~4.6.1.6]{ha},
$\gamma_{\mathbb{1}_{Y}}$
exhibits $Q$ as
a dual of $P$ if
$\gamma_{C} \simeq C \circledast_{Y} \gamma_{\mathbb{1}_{Y}}$
for every $C$. The composite equivalences above for
$D = C \circledast_{Y} Q$
send $\gamma_{C}$ to the identity of
$C \circledast_{Y} Q$.
As
$\rho_{C,\mathbb{1}_{X}}$
corresponds to
$e^{*}C \circledast_{X} \kappa_{\mathbb{1}_{X}}$
under
$e^{*} \dashv e_{*}$
\eqref{eq:adjunction-homs}, the first equivalence sends $\gamma_{C}$ to
$e^{*}C \circledast_{X} \kappa_{\mathbb{1}_{X}}$.
In particular, for
$C = \mathbb{1}_{Y}$,
$e^{*}\gamma_{\mathbb{1}_{Y}} \circ (e^{*}Q \circledast_{X} \zeta) \simeq
\kappa_{\mathbb{1}_{X}}$.
So the first equivalence also sends
$C \circledast_{Y} \gamma_{\mathbb{1}_{Y}}$
to
$e^{*}C \circledast_{X}
(e^{*}\gamma_{\mathbb{1}_{Y}} \circ (e^{*}Q \circledast_{X} \zeta))
\simeq e^{*}C \circledast_{X} \kappa_{\mathbb{1}_{X}}$,
and
$\gamma_{C} \simeq C \circledast_{Y} \gamma_{\mathbb{1}_{Y}}$.
\end{proof}

Let $E_{/Y}$ be the full subcategory of $\C_{/Y}$ on the morphisms of $E$
with target $Y$. For a morphism
$\varphi\colon X \to X'$
of $E_{/Y}$, let
\begin{equation*}
\varphi^{\vee}\colon D_{X'/Y} \longrightarrow D_{X/Y}
\end{equation*}
be the image of
$L^{\B}_{Y}h^{\B}_{\varphi}$
under
$[-,\mathbb{1}_{Y}]_{Y}$.
So the $D_{X/Y}$ and the $\varphi^{\vee}$ form a functor from
$(E_{/Y})\opcat$
to $\twoFFcat^{\B}_{Y}$. Let
\begin{equation*}
\omega\colon \mathbb{1}_{Y} \simeq [\mathbb{1}_{Y},\mathbb{1}_{Y}]_{Y} =
D_{Y/Y}
\end{equation*}
be the equivalence that corresponds to the unit constraint
$\mathbb{1}_{Y} \circledast_{Y} \mathbb{1}_{Y} \simeq \mathbb{1}_{Y}$
under \eqref{eq:hybrid-internal-hom}.

For a morphism
$e\colon X \to Y$
of $E$, let
\begin{equation*}
\mathrm{ev}_{X/Y}\colon L^{\B}_{Y}h^{\B}_{e} \circledast_{Y} D_{X/Y}
\longrightarrow \mathbb{1}_{Y}
\end{equation*}
be the composite of the symmetry and the $1$-morphism
$D_{X/Y} \circledast_{Y} L^{\B}_{Y}h^{\B}_{e} \to \mathbb{1}_{Y}$
that corresponds to the identity of $D_{X/Y}$ under
\eqref{eq:hybrid-internal-hom}. By \cref{lem:duals}(1) and (2),
$\mathrm{ev}_{X/Y}$
exhibits
$L^{\B}_{Y}h^{\B}_{e}$
as a dual of $D_{X/Y}$, and \eqref{eq:duals} and its $\B$-valued version give
equivalences
\begin{equation}
\label{eq:6ff-duality}
\begin{split}
\Hom_{\twoFFcat^{\B}_{Y}}(C \circledast_{Y} D_{X/Y},G) &\simeq
\Hom_{\twoFFcat^{\B}_{Y}}(C,G \circledast_{Y} L^{\B}_{Y}h^{\B}_{e}) \ , \\
\Homs_{Y}(C \circledast_{Y} D_{X/Y},G) &\simeq
\Homs_{Y}(C,G \circledast_{Y} L^{\B}_{Y}h^{\B}_{e}) \ ,
\end{split}
\end{equation}
naturally in
$C, G \in \twoFFcat^{\B}_{Y}$
and in
$e \in E_{/Y}$.
So for a morphism $\varphi$ of $E_{/Y}$, the precomposition with
$C \circledast_{Y} \varphi^{\vee}$
corresponds to the composition with
$G \circledast_{Y} L^{\B}_{Y}h^{\B}_{\varphi}$.

\begin{defi}[mixed values and exceptional pushforwards]
\label{def:6ff-shriek}
Let
$Y \in \C$,
with the morphism
$y\colon Y \to \mathrm{pt}$,
and let
$F \in \twoFFcat^{\B}(\C)$.
\begin{enumerate}
\item For a morphism
$e\colon X \to Y$
of $E$, the \emph{test object} of $e$ is the object
\begin{equation*}
T_{X/Y} := y_{\sharp}D_{X/Y}
\end{equation*}
of $\twoFFcat^{\B}(\C)$, and the \emph{mixed value} of $F$ at $e$ is the
object
\begin{equation*}
F(X/Y) := \Homs_{\mathrm{pt}}(T_{X/Y},F)
\end{equation*}
of $\B$.
\item For a morphism
$\varphi\colon X \to X'$
of $E_{/Y}$, the \emph{exceptional pushforward} is the $1$-morphism
\begin{equation*}
\varphi_{!} := \Homs_{\mathrm{pt}}(y_{\sharp}\varphi^{\vee},F)\colon
F(X/Y) \longrightarrow F(X'/Y)
\end{equation*}
of $\B$.
\end{enumerate}
\end{defi}

The test objects $T_{X/Y}$ and the $1$-morphisms
$y_{\sharp}\varphi^{\vee}$
form a functor from
$(E_{/Y})\opcat$
to $\twoFFcat^{\B}(\C)$. So the mixed values and the exceptional pushforwards
form a functor
$E_{/Y} \to \B$.
In particular, for composable morphisms
$ \varphi, \psi $ of $ E _{/Y} $,
$(\psi\varphi)_{!} \simeq \psi_{!}\varphi_{!}$.
As
$\mathbb{1}_{Y} = L^{\B}_{Y}h^{\B}_{\mathrm{id}_{Y}}$,
the inverse of $y_{\sharp}\omega$ and the square \eqref{eq:6ff-slice-sharp}
for $y$ give an equivalence
\begin{equation}
\label{eq:6ff-shriek-test-unit}
T_{Y/Y} = y_{\sharp}D_{Y/Y} \simeq y_{\sharp}\mathbb{1}_{Y} \simeq
L^{\B}h^{\B}_{Y} \ .
\end{equation}
So by \eqref{eq:6ff-yoneda} for $\mathrm{pt}$ and
$S = Y$,
\begin{equation*}
F(Y/Y) \simeq \Homs_{\mathrm{pt}}(L^{\B}h^{\B}_{Y},F) \simeq
(\iota^{\B}F)(Y) \ .
\end{equation*}
So a morphism
$e\colon X \to Y$
of $E$ has the exceptional pushforward
\begin{equation*}
e_{!}\colon F(X/Y) \longrightarrow F(Y/Y) \simeq (\iota^{\B}F)(Y) \ .
\end{equation*}

\begin{rmk}
\label{rmk:6ff-shriek-classical-shape}
In fact, for every morphism
$e\colon X \to Y$
of $E$, the object $L^{\B}_{Y}h^{\B}_{e}$ is self-dual, as
\begin{equation*}
L^{\B}_{Y}h^{\B}_{e} \simeq e_{\sharp}\mathbb{1}_{X} \simeq
e_{*}\mathbb{1}_{X} \simeq D_{X/Y}
\end{equation*}
by \eqref{eq:6ff-slice-sharp}, \cref{cor:6ff-ambidexterity} and
\cref{prop:6ff-dualizable}. So for
$y\colon Y \to \mathrm{pt}$,
$T_{X/Y} \simeq y_{\sharp}L^{\B}_{Y}h^{\B}_{e} \simeq L^{\B}h^{\B}_{X}$
and
$F(X/Y) \simeq (\iota^{\B}F)(X)$
\eqref{eq:6ff-yoneda}, and the exceptional pushforward $e_{!}$ has the same
shape
$(\iota^{\B}F)(X) \to (\iota^{\B}F)(Y)$
as the classical exceptional pushforward. However, there is only a
(non-canonical) equivalence
$e_{\sharp} \simeq e_{*}$,
which depends a priori on a factorization of $e$. So the equivalence
$F(X/Y) \simeq (\iota^{\B}F)(X)$
is determined only up to a non-canonical autoequivalence of
$(\iota^{\B}F)(X)$.
We will treat the morphisms of $\sal$ and of $\kilib$ in detail in
\cref{thm:6ff-shriek-adjoints}.
\end{rmk}

Let
$b\colon Y' \to Y$
be a morphism of $\C$, and let
$y' := y \circ b\colon Y' \to \mathrm{pt}$.
For a morphism
$e\colon X \to Y$
of $E$, let
$e'\colon X' \to Y'$
be the base change of $e$ along $b$. The $1$-morphism $b^{*}$ of
$\mathrm{CAlg}(\tprl)$ preserves dualizable
objects and their duals (\cref{lem:duals}(3)), and
$b^{*}L^{\B}_{Y}h^{\B}_{e} \simeq L^{\B}_{Y'}h^{\B}_{e'}$
naturally in $e$ (\cref{lem:6ff-star-representables}(1)). So
\begin{equation}
\label{eq:6ff-star-duals}
b^{*}D_{X/Y} \simeq D_{X'/Y'}
\end{equation}
naturally in
$e \in E_{/Y}$.
Let $\varepsilon$ be the counit of
$b_{\sharp} \dashv b^{*}$
(\cref{prop:6ff-slice-adjunctions}(1)). As
$\Sigma_{y'} \simeq \Sigma_{y} \circ \Sigma_{b}$,
the functoriality of \twoFF{}s gives an equivalence
$y'_{\sharp} \simeq y_{\sharp} \circ b_{\sharp}$
(\cref{def:6ff-slice-functors}). Let
\begin{equation}
\label{eq:6ff-shriek-test-bc}
\xi_{X/Y}\colon T_{X'/Y'} = y'_{\sharp}D_{X'/Y'} \simeq
y_{\sharp}b_{\sharp}b^{*}D_{X/Y}
\xrightarrow{y_{\sharp}\varepsilon_{D_{X/Y}}} y_{\sharp}D_{X/Y} = T_{X/Y}
\end{equation}
be the composite of the equivalence given by
$y'_{\sharp} \simeq y_{\sharp} \circ b_{\sharp}$
and \eqref{eq:6ff-star-duals} and of the image under $y_{\sharp}$ of the
component of $\varepsilon$ at $D_{X/Y}$. For
$F \in \twoFFcat^{\B}(\C)$,
we write
\begin{equation*}
b^{*} := \Homs_{\mathrm{pt}}(\xi_{X/Y},F)\colon
F(X/Y) \longrightarrow F(X'/Y')
\end{equation*}
for the precomposition with $\xi_{X/Y}$. So the exceptional pushforwards and
the $1$-morphisms $b^{*}$ of mixed values are precompositions with
$1$-morphisms between test objects, in the one $(\infty,2)$-category
$\twoFFcat^{\B}(\C)$.

\begin{prop}[base change]
\label{prop:6ff-shriek-bc}
Let
$b\colon Y' \to Y$
be a morphism of $\C$, let
$\varphi\colon X_{1} \to X_{2}$
be a morphism of $E_{/Y}$, and let
$\varphi'\colon X'_{1} \to X'_{2}$
be the base change of $\varphi$ along $b$, a morphism of $E_{/Y'}$. Then for
$F \in \twoFFcat^{\B}(\C)$
there is an equivalence
\begin{equation*}
b^{*}\varphi_{!} \simeq \varphi'_{!}b^{*}\colon
F(X_{1}/Y) \longrightarrow F(X'_{2}/Y') \ .
\end{equation*}
\end{prop}

\begin{proof}
We consider the diagram
\begin{equation}
\label{eq:6ff-shriek-bc}
\begin{tikzcd}[column sep=large]
T_{X'_{2}/Y'} \ar[r, "\simeq"] \ar[d, "y'_{\sharp}\varphi'^{\vee}"'] &
y_{\sharp}b_{\sharp}b^{*}D_{X_{2}/Y} \ar[r, "y_{\sharp}\varepsilon"]
\ar[d, "y_{\sharp}b_{\sharp}b^{*}\varphi^{\vee}"] &
T_{X_{2}/Y} \ar[d, "y_{\sharp}\varphi^{\vee}"] \\
T_{X'_{1}/Y'} \ar[r, "\simeq"'] &
y_{\sharp}b_{\sharp}b^{*}D_{X_{1}/Y} \ar[r, "y_{\sharp}\varepsilon"'] &
T_{X_{1}/Y}
\end{tikzcd}
\end{equation}
of $\twoFFcat^{\B}(\C)$. The right square is the image under $y_{\sharp}$ of
the naturality square of the counit $\varepsilon$ at
$\varphi^{\vee}\colon D_{X_{2}/Y} \to D_{X_{1}/Y}$.
The left square is the naturality square at $\varphi$ of the equivalences
$T_{X'/Y'} \simeq y_{\sharp}b_{\sharp}b^{*}D_{X/Y}$
of \eqref{eq:6ff-shriek-test-bc}, which are natural in
$e \in E_{/Y}$,
as the base change along $b$ sends $\varphi$ to $\varphi'$. The horizontal
composites are $\xi_{X_{2}/Y}$ and $\xi_{X_{1}/Y}$. So the pasting of the two
naturality squares is an invertible $2$-morphism
\begin{equation*}
y_{\sharp}\varphi^{\vee} \circ \xi_{X_{2}/Y} \simeq
\xi_{X_{1}/Y} \circ y'_{\sharp}\varphi'^{\vee}
\end{equation*}
between $1$-morphisms of test objects. The functor
$\Homs_{\mathrm{pt}}(-,F)$
(\cref{lem:valued-homs}(1)) sends this invertible $2$-morphism to an
equivalence
$b^{*}\varphi_{!} \simeq \varphi'_{!}b^{*}$,
which gives the claim.
\end{proof}

For $S \in \C$ we write $S \in E$ if the morphism
$S \to \mathrm{pt}$
lies in $E$. Let $F$ be a \threeFF{} with coefficients in $\B$ on $\C$, i.e.\ a
commutative algebra in
$(\twoFFcat^{\B}(\C),\circledast)$
(\cref{cor:hybrid-calg}). By \cref{lem:presentable-modules}, the
$\infty$-category
$\modcat{F}{\twoFFcat^{\B}(\C)}$
of $F$-modules in
$\ucat\twoFFcat^{\B}(\C)$
refines to an object of $\mathrm{CAlg}(\tprl)$, with the relative tensor
product $\otimes_{F}$, and the free module functor
$F \circledast -$
refines to a $1$-morphism of $\mathrm{CAlg}(\tprl)$, with the forgetful
functor as a right adjoint.

\begin{defi}
\label{def:6ff-kernel}
The \emph{kernel $(\infty,2)$-category} of $F$ is
\begin{equation*}
\FMLZ^{\B}_{F} := \modcat{F}{\twoFFcat^{\B}(\C)} \ .
\end{equation*}
Its \emph{free-representable} objects are the free modules
$F \circledast L^{\B}h^{\B}_{S}$,
$S \in \C$,
and we write $S$ for the object
$F \circledast L^{\B}h^{\B}_{S}$.
Let
$\FMLZ^{\B,E}_{F} \subset \FMLZ^{\B}_{F}$
be the full sub-$(\infty,2)$-category on the free-representable objects $S$
with $S \in E$.
\end{defi}

%% file: comparison.tex
\section{Comparison with Scholze and Cnossen--Lenz--Linskens}
\label{sec:comparison}

We compare \twoFF{}s, \threeFF{}s and six-functor formalisms with the
universal property of Cnossen--Lenz--Linskens
\cite{cnossenlenzlinskens2025universal} and with the $3$- and six-functor
formalisms of Mann and Scholze \cite{mann2022padic,scholze2025sixfunctors}.
We also show that the exceptional pushforwards of a \twoFF{} along $\sal$ and
along $\kilib$ are the left and the right adjoints of the restrictions, with
base change given by the Beck--Chevalley maps.

In this section $(\C,\sal,\kilib)$ is a cancellative
geometric setup, $\C$ has finite limits, with terminal object $\mathrm{pt}$,
and
$E \subset \C$
is the wide subcategory generated by
$\sal \cup \kilib$.
Moreover, $\B$ is either $\Cat$ or $\prk$, with the notation fixed before
\cref{prop:6ff-compatible}, and for the slices before
\cref{thm:6ff-2ff-of-2ffs,thm:6ff-3ff-of-3ffs}.
In this section we omit the inclusions $\iota^{\B}$ and $\iota^{\B}_{X}$ and
the forgetful functor
$\mathrm{CAlg}(\iota^{\B})$
from the notation. So we regard $\twoFFcat^{\B}(\C)$ as a locally full
sub-$(\infty,2)$-category of $\D_{\B}$, and $\twoFFcat^{\B}_{X}$ as a
locally full sub-$(\infty,2)$-category of $\D_{\B,X}$ for
$X \in \C$.
A \twoFF{} $F$ with coefficients in $\B$ on $\C$ has the values
$F(X) \in \B$
and the restrictions
$F(f)\colon F(Y) \to F(X)$
of the presheaf $\iota^{\B}F$. We regard a \threeFF{} with coefficients in
$\B$ on $\C$ as a functor
$\C\opcat \to \mathrm{CAlg}(\B)$.

\input{comparison-01-formalisms.tex}
\input{comparison-02-shriek.tex}

%% file: comparison-01-formalisms.tex
\subsection{Six-functor formalisms}
\label{subsec:comparison-formalisms}

The $(\infty,2)$-category of \twoFF{}s with coefficients in $\B$ is equivalent
to the $(\infty,2)$-category of functors to $\B$ out of the universal
$(\infty,2)$-category of Cnossen--Lenz--Linskens (\cref{thm:6ff-cll}). Through
its universal property, the \threeFF{}s with coefficients in $\B$
extend to $3$-functor formalisms, and for
$\B = \prk$
to six-functor formalisms, in the sense of Mann and Scholze
(\cref{thm:6ff-scholze}).

\begin{thm}[Cnossen--Lenz--Linskens]
\label{thm:6ff-cll}
Let
$u\colon \C\opcat \to \mathbb{B}$
be the universal $(\sal,\kilib)$-biadjointable functor of
\cite[Def.~2.9, Thm.~2.10]{cnossenlenzlinskens2025universal}
(\cref{thm:models-cll}(1)). The restriction
$u^{\natural}\colon \func(\mathbb{B},\B) \to \D_{\B}$
along $u$ factors through $\twoFFcat^{\B}(\C)$ by an equivalence of
$(\infty,2)$-categories
\begin{equation*}
\func(\mathbb{B},\B) \simeq \twoFFcat^{\B}(\C) \ .
\end{equation*}
\end{thm}

\begin{proof}
Let $\mathbb{D}$ be an $(\infty,2)$-category. In the terminology of
\cite[Def.~2.4]{cnossenlenzlinskens2025universal}, a functor
$\C\opcat \to \mathbb{D}$
is \emph{$(\sal,\kilib)$-biadjointable} if it satisfies conditions (1)--(3) of
\cref{rmk:6ff-coefficients-presheaves}, with adjoints and mates of
$1$-morphisms of $\mathbb{D}$. Here the \dBC{} squares are the biadjointable
squares of \cite[Def.~2.1(4)]{cnossenlenzlinskens2025universal}. A
transformation between $(\sal,\kilib)$-biadjointable functors is
\emph{$(\sal,\kilib)$-biadjointable} if it satisfies the conditions on
$1$-morphisms of \cref{rmk:6ff-coefficients-presheaves}.

By \cite[Def.~2.9]{cnossenlenzlinskens2025universal}, restriction along $u$ is
an
equivalence from
$\func(\mathbb{B},\mathbb{D})$
onto the locally full
sub-$(\infty,2)$-category of
$\func(\C\opcat,\mathbb{D})$
on the
$(\sal,\kilib)$-biadjointable functors and transformations. For
$\mathbb{D} = \B$,
this sub-$(\infty,2)$-category is $\twoFFcat^{\B}(\C)$, by
\cref{rmk:6ff-coefficients-presheaves}.
\end{proof}

The literature factors every morphism of the class $E$ into a morphism of
$\sal$ followed by a morphism of $\kilib$, and assumes that the morphisms of
$\sal \cap \kilib$
are truncated. We have avoided both assumptions so far, and
\cref{thm:6ff-shriek-adjoints} will not use them either. The comparison with
the formalisms of Mann and Scholze uses them. So in the rest of this
subsection $(\sal,\kilib)$ is a suitable decomposition in the following
sense.

\begin{defi}
\label{def:6ff-suitable}
The pair $(\sal,\kilib)$ is a \emph{suitable decomposition} if every morphism
of $E$ is a composite $p \circ i$ with $i \in \sal$ and $p \in \kilib$, and
every morphism of $\sal \cap \kilib$ is $n$-truncated for some $n \geq -2$,
which may depend on the morphism.
\end{defi}

\begin{lem}
\label{lem:6ff-cancellation}
The classes $\sal$ and $\kilib$ are left cancellable, i.e.\ for
$f\colon X \to Y$
and
$g\colon Y \to Z$
with $g \circ f \in \sal$ and $g \in \sal$ also $f \in \sal$, and likewise
for $\kilib$.
\end{lem}

\begin{proof}
The morphism $f$ is the composite
$\mathrm{pr}_{2} \circ \Gamma_{f}$
of the graph
$\Gamma_{f} := (\mathrm{id}_{X},f)\colon X \to X \times_{Z} Y$
and the projection
$\mathrm{pr}_{2}\colon X \times_{Z} Y \to Y$.
The graph $\Gamma_{f}$ is the base change of $\Delta_{g}$ along
$f \times_{Z} \mathrm{id}_{Y}\colon X \times_{Z} Y \to Y \times_{Z} Y$,
and $\mathrm{pr}_{2}$ is the base change of $g \circ f$ along $g$. Both lie
in $\sal$, as $\sal$ is closed under diagonals and base change. So
$f \in \sal$.
\end{proof}

So the assumptions on $(\C,\sal,\kilib)$ are the assumptions (1) of Scholze's
construction
\cite[Lecture~IV]{scholze2025sixfunctors}, and imply the assumptions of Mann
\cite[Def.~A.5.9]{mann2022padic} and the assumptions of
\cite[Conv.~3.1]{cnossenlenzlinskens2025universal} for
$I = \sal$
and
$P = \kilib$
(\cref{lem:6ff-cancellation}). The class $E$ consists of the composites
$p \circ i$
with $i \in \sal$ and $p \in \kilib$. It contains the equivalences, as a
wide subcategory, and is closed under base change (\cref{lem:6ff-E}), so
$(\C,E)$ is a geometric setup in the sense of
\cite[Def.~A.5.1]{mann2022padic}.

Let $\mathrm{Corr}(\C,E)$ be the symmetric monoidal $\infty$-category of
correspondences of Mann and Scholze
\cite[Def.~2.3, Def./Prop.~3.2, Def./Prop.~3.11]{scholze2025sixfunctors},
which contains $\C\opcat$ as the correspondences
$Y \xleftarrow{f} X \xrightarrow{=} X$.
A functor $D$ out of $\mathrm{Corr}(\C,E)$ \emph{extends} a functor out of
$\C\opcat$ if its restriction to $\C\opcat$ is equivalent to it. For a
morphism
$e\colon X \to Y$
of $E$, we write $e_{?}$ for the value of $D$ at the correspondence
$X \xleftarrow{=} X \xrightarrow{e} Y$.
The literature writes $e_{!}$ for this value. We keep $e_{!}$ for the
exceptional pushforward of \cref{def:6ff-shriek}.
A \emph{factorization} of $e$ is an equivalence
$e \simeq p \circ i$
with $i \in \sal$ and $p \in \kilib$.

The cartesian product of $\C$ makes
$\C\opcat$ a symmetric monoidal subcategory of $\mathrm{Corr}(\C,E)$, and a
functor
$\C\opcat \to \mathrm{CAlg}(\ucat\B)$
amounts to a lax symmetric monoidal functor
$\C\opcat \to \ucat\B$
\cite[Thm.~2.4.3.18]{ha}.

\begin{thm}
\label{thm:6ff-scholze}
Let $F$ be a \twoFF{} with coefficients in $\B$ on $\C$.
\begin{enumerate}
\item The functor $F$ extends to a functor
$D\colon \mathrm{Corr}(\C,E) \to \ucat\B$
such that
$e_{?} \simeq p_{*} \circ i_{\sharp}$
for every factorization
$e \simeq p \circ i$
of a morphism $e$ of $E$.
\item Let $F'$ be a \threeFF{} with coefficients in $\B$ on $\C$, with
underlying \twoFF{} $F$. Then the
functor $D$ of (1) refines to a lax symmetric monoidal functor that extends
$F'$. For
$\B = \Cat$,
this is a $3$-functor formalism \cite[Def.~2.4]{scholze2025sixfunctors}.
\item In the situation of (2), let
$\B = \prk$,
so that $F'$ is a six-functor formalism. Then the composite of $D$ with the
forgetful functor
$\ucat\prk \to \widehat{\Cat}$
is a six-functor formalism in the sense of Mann and Scholze
\cite[Def.~A.5.7]{mann2022padic}, \cite[Def.~2.5]{scholze2025sixfunctors}.
\end{enumerate}
\end{thm}

By \cref{cor:6ff-3ff}, the \threeFF{}s on $\C$ are exactly the functors
$\C\opcat \to \mathrm{CAlg}(\ucat\Cat)$
that satisfy the assumptions (2)--(4) of Scholze's construction
\cite[Lecture~IV]{scholze2025sixfunctors}, which are the assumptions (a)--(c)
of \cite[Prop.~A.5.10]{mann2022padic}. So for
$\B = \Cat$,
\cref{thm:6ff-scholze}(2) is the theorem of Mann and Liu--Zheng
\cite[Thm.~4.6]{scholze2025sixfunctors}, with the extension obtained from the
universal property of Cnossen--Lenz--Linskens, as in
\cite[Thm.~5.17]{cnossenlenzlinskens2025universal}.

\begin{proof}[Proof of \cref{thm:6ff-scholze}]
Let
$u\colon \C\opcat \to \mathbb{B}$
be the functor of \cref{thm:6ff-cll}. The assumptions of
\cite[Conv.~3.1]{cnossenlenzlinskens2025universal} hold
(\cref{lem:6ff-cancellation}). So, as Cnossen--Lenz--Linskens noted
\cite[\S 1]{cnossenlenzlinskens2025universal}, the underlying
$\infty$-category of $\mathbb{B}$ is equivalent to $\mathrm{Corr}(\C,E)$, by
an equivalence under which the underlying functor of $u$ corresponds to the
inclusion of $\C\opcat$
\cite[Thm.~4.20, Lemma~4.13]{cnossenlenzlinskens2025universal}
(\cref{thm:models-cll}(2)). Indeed, Cnossen--Lenz--Linskens present the
underlying $\infty$-category of $\mathbb{B}$ by the complete Segal space whose
space of $n$-simplices is the space of functors from the twisted arrow
category of $[n]$ to $\C$ that send the small squares to pullback squares and
the forward morphisms to $E$
\cite[Constr.~3.18, Lemma~4.13]{cnossenlenzlinskens2025universal}, and
Scholze takes these functors as the $n$-simplices of $\mathrm{Corr}(\C,E)$
\cite[Def./Prop.~3.2]{scholze2025sixfunctors}.

(1) Let
$\bar{F}\colon \mathbb{B} \to \B$
be the functor with
$\bar{F} \circ u \simeq F$
(\cref{thm:6ff-cll}), and let $D$ be the underlying functor of $\bar{F}$. Let
$e \simeq p \circ i$
be a factorization, with
$i\colon X \to M$
and
$p\colon M \to Y$.
In $\mathbb{B}$, the correspondence
$X \xleftarrow{=} X \xrightarrow{i} M$
is left adjoint to $u(i)$, and the correspondence
$M \xleftarrow{=} M \xrightarrow{p} Y$
is right adjoint to $u(p)$
\cite[proof of Prop.~4.14]{cnossenlenzlinskens2025universal}
(\cref{thm:models-cll}(2)). As $\bar{F}$ preserves adjunctions,
$i_{?} \simeq i_{\sharp}$
and
$p_{?} \simeq p_{*}$.
The composite of these two correspondences is
$X \xleftarrow{=} X \xrightarrow{e} Y$.
So
\begin{equation*}
e_{?} \simeq p_{?} \circ i_{?} \simeq p_{*} \circ i_{\sharp} \ .
\end{equation*}

(2) Let
$G\colon (\C^{\times})\opcat \to \B^{\otimes}$
be the lax symmetric monoidal functor corresponding to $F'$ under
\cite[Thm.~2.4.3.18]{ha}. As Cnossen--Lenz--Linskens noted
\cite[\S 5.3]{cnossenlenzlinskens2025universal}, $G$ is lax symmetric
monoidal $(\sal,\kilib)$-biadjointable in the sense of
\cite[Def.~5.13]{cnossenlenzlinskens2025universal} if and only if $F$ is
$(\sal,\kilib)$-biadjointable and $F'$ satisfies the projection formulas.
Indeed, writing as if the values of $F$ had objects, the lax structure of $G$
sends objects $A$ of $F(X)$ and $B$ of $F(Y)$ to
$\mathrm{pr}_{X}^{*}A \otimes \mathrm{pr}_{Y}^{*}B$.
Beyond the $(\sal,\kilib)$-biadjointability of $F$,
\cite[Def.~5.13]{cnossenlenzlinskens2025universal} asks that the naturality
squares of the lax structure at the morphisms
$f \times \mathrm{id}_{Y}$
have invertible left mates for $f$ in $\sal$ and invertible right mates for
$f$ in $\kilib$. Let
$f\colon X \to Z$
be a morphism of $\sal$. The graph
$(\mathrm{id}_{X},f)\colon X \to X \times Z$
and $f$ exhibit $X$ as the pullback of
$f \times \mathrm{id}_{Z}$
along the diagonal
$\Delta_{Z}\colon Z \to Z \times Z$.
By base change along this pullback square, restriction along $\Delta_{Z}$
turns the left mate at
$f \times \mathrm{id}_{Z}$
into the first projection map of $F'$ at $f$. Conversely, by base change
along the projections, the left mate at
$f \times \mathrm{id}_{Y}$
corresponds to the first projection map of $F'$ at
$f \times \mathrm{id}_{Y}$,
a base change of $f$. Dually for $f$ in $\kilib$, with right mates and second
projection maps. The $(\sal,\kilib)$-biadjointability of $F$ and the
projection formulas for $F'$ hold by \cref{cor:6ff-3ff}.

The classes $\sal$ and $\kilib$ are closed under products, and products of
pullback squares are pullback squares. So by
\cite[Thm.~5.14]{cnossenlenzlinskens2025universal} (\cref{thm:models-cll}(3)),
$\mathbb{B}$ has a symmetric monoidal structure for which $u$ refines to a
symmetric monoidal functor, and $G$ extends along $u$ to a lax symmetric
monoidal functor
$\bar{G}\colon \mathbb{B}^{\otimes} \to \B^{\otimes}$
\cite[Def.~5.12]{cnossenlenzlinskens2025universal}.

The underlying functor
$\mathbb{B} \to \B$
of $\bar{G}$ extends $F$ along $u$, so it is equivalent to $\bar{F}$
(\cref{thm:6ff-cll}). As Cnossen--Lenz--Linskens noted
\cite[\S 1]{cnossenlenzlinskens2025universal}, the underlying symmetric
monoidal $\infty$-category of $\mathbb{B}^{\otimes}$ is equivalent to
$\mathrm{Corr}(\C,E)$, with the symmetric monoidal structure of
\cite[Def./Prop.~3.11]{scholze2025sixfunctors}. Indeed, Cnossen--Lenz--Linskens
show that the cocartesian unstraightening of $\mathbb{B}^{\otimes}$ arises
from their construction of $\mathbb{B}$, applied to the cartesian
unstraightening of the cartesian structure of $\C$
\cite[\S 5.1]{cnossenlenzlinskens2025universal}. Scholze applies his
construction of $\mathrm{Corr}(\C,E)$ to the corresponding unstraightening
over finite pointed sets \cite[Def./Prop.~3.11]{scholze2025sixfunctors}, and
the two constructions agree on underlying $\infty$-categories, as at the start
of the proof. So the underlying lax symmetric monoidal functor of $\bar{G}$
refines $D$ and extends $F'$.

(3) Let $D'$ be the composite of the lax symmetric monoidal functor $D$ of
(2) with the forgetful functor
$\ucat\prk \to \widehat{\Cat}$,
which refines to a lax symmetric monoidal functor
\cite[Cor.~4.8.1.4, Prop.~4.8.1.15, Lemma~5.3.2.11(2)]{ha}. So $D'$ is a
$3$-functor formalism with values in large $\infty$-categories. The values of
$D'$ are presentable. The tensor products, the pullbacks $f^{*}$, the left
adjoints $i_{\sharp}$ for $i \in \sal$ and the right adjoints $p_{*}$ for
$p \in \kilib$ of $F'$ are $1$-morphisms of $\prk$ (\cref{ex:6ff-2ff-pr}).
So the functors
$- \otimes A$,
$f^{*}$ and
$e_{?} \simeq p_{*} \circ i_{\sharp}$
of $D'$ preserve small colimits, and they have right adjoints
\cite[Cor.~5.5.2.9]{htt}.
\end{proof}

%% file: comparison-02-shriek.tex
\subsection{Exceptional pushforwards}
\label{subsec:comparison-shriek}

In this subsection $F$ is a \twoFF{} with coefficients in $\B$ on $\C$. Let
$f\colon X \to Y$
be a morphism of $E$. The exceptional pushforward
$f_{!}\colon F(X/Y) \to F(Y/Y)$
is defined through the dual of the representable \twoFF{} of $f$ on $\C_{/Y}$,
with no factorization chosen (\cref{def:6ff-shriek}), and satisfies base
change (\cref{prop:6ff-shriek-bc}). We will show that for
$f \in \sal$,
the exceptional pushforward $f_{!}$ is the left adjoint of the restriction
$F(f)\colon F(Y) \to F(X)$,
and that the base change equivalence is the Beck--Chevalley map of $F$.
Dually, for
$f \in \kilib$,
the exceptional pushforward $f_{!}$ will be the right adjoint of $F(f)$.

\begin{thm}[exceptional pushforwards along $\sal$ and $\kilib$]
\label{thm:6ff-shriek-adjoints}
Let \eqref{eq:6ff-pullback} be a pullback square of $\C$ with $f \in \sal$.
Then the squares
\begin{equation}
\label{eq:6ff-shriek-adjoints}
\begin{tikzcd}[column sep=large]
F(X/Y) \ar[r, "f_{!}"] \ar[d, "b^{*}"'] & F(Y/Y) \ar[d, "b^{*}"] \\
F(X'/Y') \ar[r, "f'_{!}"'] & F(Y'/Y')
\end{tikzcd}
\qquad \text{and} \qquad
\begin{tikzcd}[column sep=large]
F(X) \ar[r, "F(f)^{L}"] \ar[d, "F(a)"'] & F(Y) \ar[d, "F(b)"] \\
F(X') \ar[r, "F(f')^{L}"'] & F(Y')
\end{tikzcd}
\end{equation}
of $\B$, with the equivalence
$b^{*}f_{!} \simeq f'_{!}b^{*}$
of the proof of \cref{prop:6ff-shriek-bc} and the Beck--Chevalley map of $F$
\eqref{eq:6ff-square} as $2$-morphisms, are equivalent as objects of
$\func(\Delta^{1} \times \Delta^{1},\B)$.
Dually, for $f \in \kilib$, the same holds with the right adjoints
$F(f)^{R}$ and $F(f')^{R}$ and their Beck--Chevalley map
\eqref{eq:6ff-square-kilib}.
\end{thm}

We will prove \proofref{thm:6ff-shriek-adjoints} after
\cref{lem:6ff-shriek-selfdual}, in two steps. Let
$f \in \sal$,
and let
$l\colon L^{\B}_{Y}h^{\B}_{f} \to \mathbb{1}_{Y}$
be the image of the morphism
$f \to \mathrm{id}_{Y}$
of $\C_{/Y}$.
\begin{enumerate}
\item The exceptional pushforward $f_{!}$ is the precomposition with the dual
of $l$. We will show that the object
$L^{\B}_{Y}h^{\B}_{f}$
is a dual of
$L^{\B}_{Y}h^{\B}_{f}$,
and that the dual of $l$ is equivalent to the right adjoint $r$ of $l$
(\cref{lem:6ff-shriek-selfdual}). The duality will come from the image of the
diagonal of $f$, which has a right adjoint as $l$ does.
\item So $f_{!}$ will be the precomposition with $r$, which is a left adjoint
of the precomposition with $l$, the restriction $F(f)$.
The base change equivalence is given by the naturality square of the
counit of
$b_{\sharp} \dashv b^{*}$
at the dual of $l$. We will show that the naturality square at $r$ is a left
adjoint, in
$\func(\Delta^{1},\B)$,
of the naturality square at $l$, which is the image under $F$ of the pullback
square. So the $2$-morphism of the naturality square at $r$ will be the
Beck--Chevalley map.
\end{enumerate}

\begin{lem}[self-duality]
\label{lem:6ff-shriek-selfdual}
Let
$f\colon X \to Y$
be a morphism of $\sal$, let $\varphi$ be the morphism
$f \to \mathrm{id}_{Y}$
of $\C_{/Y}$ given by $f$, and let
\begin{equation*}
l := L^{\B}_{Y}h^{\B}_{\varphi}\colon L^{\B}_{Y}h^{\B}_{f} \longrightarrow
\mathbb{1}_{Y} \ .
\end{equation*}
Then $l$ has a right adjoint
$r\colon \mathbb{1}_{Y} \to L^{\B}_{Y}h^{\B}_{f}$,
and the right adjoint $r$ of $l$ and the dual
\begin{equation*}
\varphi^{\vee} = [l,\mathbb{1}_{Y}]_{Y}\colon D_{Y/Y} \longrightarrow D_{X/Y}
\end{equation*}
of $l$ are equivalent, as objects of
$\func(\Delta^{1},\twoFFcat^{\B}_{Y})$.
In particular,
$L^{\B}_{Y}h^{\B}_{f} \simeq D_{X/Y}$,
so the object $L^{\B}_{Y}h^{\B}_{f}$ is a dual of $L^{\B}_{Y}h^{\B}_{f}$.
Dually, for
$f \in \kilib$,
the same holds with a left adjoint $r$ of $l$.
\end{lem}

\begin{proof}
Let
$f \in \sal$,
and let
$P := L^{\B}_{Y}h^{\B}_{f}$.
We suppress the associativity and unit constraints of $\circledast_{Y}$ from
the formulas in this proof. Let
$f \times f$
be the product of $f$ with itself in $\C_{/Y}$, the morphism
$X \times_{Y} X \to Y$,
and let
$\Delta\colon f \to f \times f$
be the diagonal. By \cref{cor:6ff-circledast} for $\C_{/Y}$,
$L^{\B}_{Y}h^{\B}_{S} \circledast_{Y} L^{\B}_{Y}h^{\B}_{T} \simeq
L^{\B}_{Y}h^{\B}_{S \times T}$
naturally in
$S, T \in \C_{/Y}$.
So
$c := L^{\B}_{Y}h^{\B}_{\Delta}$
is a $1$-morphism
$P \to P \circledast_{Y} P$.
The composites
$(\varphi \times f) \circ \Delta$
and
$(f \times \varphi) \circ \Delta$
are equivalent to the identity of $f$. So
\begin{equation}
\label{eq:6ff-shriek-counit}
(l \circledast_{Y} P) \circ c \simeq \mathrm{id}_{P} \simeq
(P \circledast_{Y} l) \circ c \ .
\end{equation}

The morphisms $\varphi$ and $\Delta$ lie in $\sal_{Y}$, as $\sal$ is closed
under diagonals. The two-dimensional localization $L^{\B}_{Y}$ makes the image
under $h^{\B}$ of a morphism of $\sal_{Y}$ a left adjoint, and the image of a
pullback square along a morphism of $\sal_{Y}$ right Beck--Chevalley
(\cref{prop:6ff-coefficients}, \cref{def:hybrid}). So $l$ has a right adjoint
$r\colon \mathbb{1}_{Y} \to P$,
and $c$ has a right adjoint
$m\colon P \circledast_{Y} P \to P$.
The functors
$P \circledast_{Y} -$
and
$- \circledast_{Y} P$
preserve adjunctions, as they refine to functors of $(\infty,2)$-categories.
So the right
adjoints of the three $1$-morphisms of \eqref{eq:6ff-shriek-counit} give
\begin{equation}
\label{eq:6ff-shriek-unit}
m \circ (r \circledast_{Y} P) \simeq \mathrm{id}_{P} \simeq
m \circ (P \circledast_{Y} r) \ .
\end{equation}
The square
\begin{equation*}
\begin{tikzcd}[column sep=large]
f \ar[r, "\Delta"] \ar[d, "\Delta"'] &
f \times f \ar[d, "\Delta \times f"] \\
f \times f \ar[r, "f \times \Delta"'] & f \times f \times f
\end{tikzcd}
\end{equation*}
of $\C_{/Y}$ is a pullback square, and
$\Delta \times f$
lies in $\sal_{Y}$. So the image of this square under
$L^{\B}_{Y}h^{\B}$
is right Beck--Chevalley, i.e.\ the right mate
\begin{equation}
\label{eq:6ff-shriek-frobenius}
c \circ m \simeq (m \circledast_{Y} P) \circ (P \circledast_{Y} c)
\end{equation}
of the $2$-morphism of the image, with respect to
$c \dashv m$
and
$c \circledast_{Y} P \dashv m \circledast_{Y} P$,
is invertible (\cref{lem:mates}(1)).

Let
\begin{equation*}
\beta := l \circ m\colon P \circledast_{Y} P \longrightarrow \mathbb{1}_{Y}
\qquad \text{and} \qquad
\gamma := c \circ r\colon \mathbb{1}_{Y} \longrightarrow P \circledast_{Y} P
\ .
\end{equation*}
By \eqref{eq:6ff-shriek-frobenius}, \eqref{eq:6ff-shriek-counit} and
\eqref{eq:6ff-shriek-unit},
\begin{equation*}
(\beta \circledast_{Y} P) \circ (P \circledast_{Y} \gamma) =
(l \circledast_{Y} P) \circ (m \circledast_{Y} P) \circ
(P \circledast_{Y} c) \circ (P \circledast_{Y} r) \simeq
(l \circledast_{Y} P) \circ c \circ m \circ (P \circledast_{Y} r) \simeq
\mathrm{id}_{P} \ .
\end{equation*}
The same computation with the two factors exchanged gives
$(P \circledast_{Y} \beta) \circ (\gamma \circledast_{Y} P) \simeq
\mathrm{id}_{P}$.
So $\beta$ is the evaluation of a duality datum that exhibits $P$ as a dual of
$P$ \cite[Def.~4.6.1.1]{ha}. Let
$\delta\colon P \to [P,\mathbb{1}_{Y}]_{Y} = D_{X/Y}$
be the $1$-morphism that corresponds to $\beta$ under
\eqref{eq:hybrid-internal-hom}. By the proof of \cref{lem:duals}(1), $\delta$
is invertible.

Recall the equivalence
$\omega\colon \mathbb{1}_{Y} \simeq [\mathbb{1}_{Y},\mathbb{1}_{Y}]_{Y} =
D_{Y/Y}$
that corresponds to the unit constraint of
$\circledast_{Y}$ under \eqref{eq:hybrid-internal-hom}. We show that
$\delta \circ r$
and
$\varphi^{\vee} \circ \omega$,
two $1$-morphisms
$\mathbb{1}_{Y} \to D_{X/Y}$,
both correspond to $l$ under \eqref{eq:hybrid-internal-hom}. By
the naturality of \eqref{eq:hybrid-internal-hom},
$\delta \circ r$
corresponds to
$\beta \circ (r \circledast_{Y} P) = l \circ m \circ (r \circledast_{Y} P)$,
which is equivalent to $l$ by \eqref{eq:6ff-shriek-unit}. By definition,
$\varphi^{\vee}$ is the image of $l$ under
$[-,\mathbb{1}_{Y}]_{Y}$,
and $\omega$ corresponds to the unit constraint. So by the naturality of
\eqref{eq:hybrid-internal-hom},
$\varphi^{\vee} \circ \omega$
corresponds to $l$. So there is an invertible $2$-morphism
$\delta \circ r \simeq \varphi^{\vee} \circ \omega$,
and the equivalences $\omega$ and $\delta$ with this invertible $2$-morphism
form an equivalence between $r$ and $\varphi^{\vee}$, as objects of
$\func(\Delta^{1},\twoFFcat^{\B}_{Y})$.

For
$f \in \kilib$,
the two-dimensional localization $L^{\B}_{Y}$ makes the image of a morphism
of $\kilib_{Y}$ a right adjoint, and the image of a pullback square along a
morphism of $\kilib_{Y}$ left Beck--Chevalley. So $l$ and $c$ have left
adjoints $r$ and $m$, and the same arguments apply with left adjoints and
left mates (\cref{lem:mates}(2)).
\end{proof}

\begin{proof}[Proof of \cref{thm:6ff-shriek-adjoints}]
\prooflabel{thm:6ff-shriek-adjoints}%
Let
$f \in \sal$.
Let $\varphi$, $l$ and $r$ be as in \cref{lem:6ff-shriek-selfdual}. By
\cref{lem:6ff-shriek-selfdual}, the right adjoint $r$ of $l$ and the dual
$\varphi^{\vee}$ of $l$ are equivalent, as objects of
$\func(\Delta^{1},\twoFFcat^{\B}_{Y})$.

Let
$y\colon Y \to \mathrm{pt}$,
and let $\varepsilon$ be the counit of
$b_{\sharp} \dashv b^{*}$,
a natural transformation between functors
$\twoFFcat^{\B}_{Y} \to \twoFFcat^{\B}_{Y}$.
The precompositions
\begin{equation*}
N(C) := \Homs_{\mathrm{pt}}(y_{\sharp}\varepsilon_{C},F)\colon
\Homs_{\mathrm{pt}}(y_{\sharp}C,F) \longrightarrow
\Homs_{\mathrm{pt}}(y_{\sharp}b_{\sharp}b^{*}C,F) \ ,
\end{equation*}
for
$C \in \twoFFcat^{\B}_{Y}$,
form a natural transformation between functors
$(\twoFFcat^{\B}_{Y})\opcat \to \B$,
the image of
$y_{\sharp}\varepsilon$
under
$\Homs_{\mathrm{pt}}(-,F)$
(\cref{lem:valued-homs}(1)). This natural transformation, a $1$-morphism of
the $(\infty,2)$-category of functors
$(\twoFFcat^{\B}_{Y})\opcat \to \B$,
corresponds to a functor
\begin{equation*}
N\colon (\twoFFcat^{\B}_{Y})\opcat \longrightarrow \func(\Delta^{1},\B)
\end{equation*}
of $(\infty,2)$-categories, which reverses the $1$-morphisms and preserves the
direction of the $2$-morphisms. The value of $N$ at a $1$-morphism
$g\colon C \to C'$
of $\twoFFcat^{\B}_{Y}$ is the naturality square $N(g)$ at $g$, a
$1$-morphism from $N(C')$ to $N(C)$ of
$\func(\Delta^{1},\B)$.
We proceed in four steps.

\emph{Step 1.} The first square of \eqref{eq:6ff-shriek-adjoints} is
equivalent to $N(\varphi^{\vee})$. Indeed, by the proof of
\cref{prop:6ff-shriek-bc}, the first square is the image under
$\Homs_{\mathrm{pt}}(-,F)$
of the pasting of the diagram \eqref{eq:6ff-shriek-bc} for $\varphi$. The
right square of \eqref{eq:6ff-shriek-bc} is the image under $y_{\sharp}$ of
the naturality square of $\varepsilon$ at $\varphi^{\vee}$, and
$\Homs_{\mathrm{pt}}(-,F)$
sends this image to $N(\varphi^{\vee})$.
The left square of \eqref{eq:6ff-shriek-bc}
is an equivalence of
$\func(\Delta^{1},\twoFFcat^{\B}(\C))$.

\emph{Step 2.} The functor $N$ sends an equivalence between $r$ and
$\varphi^{\vee}$ to an equivalence between $N(\varphi^{\vee})$ and $N(r)$, as
objects of
$\func(\Delta^{1} \times \Delta^{1},\B)$.

\emph{Step 3.} The square $N(l)$ is equivalent to the image
\eqref{eq:6ff-square} under $F$ of the pullback square of $f$ and $b$. Indeed,
for
$S \in \C_{/Y}$,
let
$\mathrm{pr}_{S}\colon \Sigma_{b}b^{\times}S \to S$
be the counit of
$\Sigma_{b} \dashv b^{\times}$.
By \cref{lem:6ff-star-representables}(2), the component of $\varepsilon$ at
$L^{\B}_{Y}h^{\B}_{S}$
is equivalent to
$L^{\B}_{Y}h^{\B}_{\mathrm{pr}_{S}}\colon
L^{\B}_{Y}h^{\B}_{\Sigma_{b}b^{\times}S} \to L^{\B}_{Y}h^{\B}_{S}$,
naturally in $S$. By \eqref{eq:6ff-slice-sharp} for $y$, the functor
$y_{\sharp}$ sends
$L^{\B}_{Y}h^{\B}_{\mathrm{pr}_{S}}$
to
$L^{\B}h^{\B}_{\Sigma_{y}\mathrm{pr}_{S}}$,
naturally in $S$. By \eqref{eq:6ff-yoneda} for $\mathrm{pt}$, the
precomposition with
$L^{\B}h^{\B}_{\Sigma_{y}\mathrm{pr}_{S}}$
is equivalent to the restriction
\begin{equation*}
F(\Sigma_{y}\mathrm{pr}_{S})\colon F(\Sigma_{y}S) \longrightarrow
F(\Sigma_{y}\Sigma_{b}b^{\times}S) \ ,
\end{equation*}
naturally in $S$. So the $1$-morphisms
$N(L^{\B}_{Y}h^{\B}_{S})$
and
$F(\Sigma_{y}\mathrm{pr}_{S})$
are equivalent, as functors
$(\C_{/Y})\opcat \to \func(\Delta^{1},\B)$
in the variable $S$. The values of these two functors at the morphism
$\varphi\colon f \to \mathrm{id}_{Y}$
are $N(l)$ and the image under
$F \circ \Sigma_{y}$
of the naturality square of $\mathrm{pr}$ at $\varphi$. The functor
$\Sigma_{y}$ sends the naturality square of $\mathrm{pr}$ at $\varphi$ to the
pullback square of $f$ and $b$.

\emph{Step 4.} The functor $N$ sends the adjunction
$l \dashv r$
to an adjunction
$N(r) \dashv N(l)$
in
$\func(\Delta^{1},\B)$.
So by Step~3, the square \eqref{eq:6ff-square}, a $1$-morphism from $F(b)$
to $F(a)$ of
$\func(\Delta^{1},\B)$,
has a left adjoint $k$ that is equivalent to $N(r)$, as objects of
$\func(\Delta^{1} \times \Delta^{1},\B)$.
The evaluations at $0$ and at $1$ preserve adjunctions, as functors
$\func(\Delta^{1},\B) \to \B$
of $(\infty,2)$-categories. So the horizontal $1$-morphisms of $k$ are left
adjoints $F(f)^{L}$ and $F(f')^{L}$ of $F(f)$ and of $F(f')$, and the units
of these two adjunctions are the components of the unit of the adjunction
between $k$ and the square \eqref{eq:6ff-square}. So by \cref{lem:unit-cube},
the right mate of the $2$-morphism of $k$ is equivalent to the $2$-morphism
of the square \eqref{eq:6ff-square}. So the $2$-morphism of $k$ is equivalent
to the left mate of the $2$-morphism of the square \eqref{eq:6ff-square}
(\cref{lem:mate-correspondence}(1)), which is the Beck--Chevalley map. So
$k$ is equivalent to the second square of \eqref{eq:6ff-shriek-adjoints}.

By Steps~1, 2 and~4, the first square of \eqref{eq:6ff-shriek-adjoints} is
equivalent to $N(\varphi^{\vee})$, to $N(r)$, to $k$ and to the second square.

For
$f \in \kilib$,
let $r$ be the left adjoint of $l$ of \cref{lem:6ff-shriek-selfdual}. The
functor $N$ sends the adjunction
$r \dashv l$
to an adjunction
$N(l) \dashv N(r)$.
So the same arguments give a right adjoint $k$ of the square
\eqref{eq:6ff-square} that is equivalent to $N(r)$. By \cref{lem:unit-cube},
the $2$-morphism of $k$ is equivalent to the right mate of the $2$-morphism
of the square \eqref{eq:6ff-square}, which is the Beck--Chevalley map
$F(b) \circ F(f)^{R} \Rightarrow F(f')^{R} \circ F(a)$
of \eqref{eq:6ff-square-kilib}.
\end{proof}

\begin{rmk}
\label{rmk:6ff-shriek-replaces}
The exceptional pushforward $e_{!}$ of a morphism $e$ of $E$
(\cref{def:6ff-shriek}) and the base change equivalence of
\cref{prop:6ff-shriek-bc} are canonical, as their definitions choose no
factorization of $e$. Let $(\sal,\kilib)$ be a suitable decomposition, and let
$D$ be the functor of \cref{thm:6ff-scholze}(1).
For
$f \in \sal$,
the $1$-morphism $f_{?}$ is a left adjoint of $F(f)$, and for
$f \in \kilib$,
the $1$-morphism $f_{?}$ is a right adjoint of $F(f)$ (proof of
\cref{thm:6ff-scholze}(1)). So by \cref{thm:6ff-shriek-adjoints}, for $f$ in
$\sal$ or in $\kilib$, the exceptional pushforward $f_{!}$ is equivalent to
$f_{?}$, as objects of
$\func(\Delta^{1},\B)$,
and the square of $f_{!}$ with the base change equivalence of
\cref{prop:6ff-shriek-bc} is equivalent to the square of the adjoints of
$F(f)$ with the Beck--Chevalley map of $F$. So the canonical exceptional
pushforward $e_{!}$, with the mixed values and the canonical base change
equivalence, can replace $e_{?}$.
\end{rmk}

%% file: appendix.tex
\appendix

\input{appendix-00-models.tex}

%% file: appendix-00-models.tex
\section{Results proved in models}
\label{sec:appendix-models}

Our $(\infty,2)$-categories are Gepner--Haugseng's
\cite{gepnerhaugseng2015enriched}. This appendix collects the results we use
whose proofs in the literature are carried out in a model of
$(\infty,2)$-categories, or rest on constructions made in one,
also when model-independent proofs exist. We state them in
$\twoCat$, here or in the text, with references, and give short proofs of what
the literature does not state. We discuss only the comparisons of the models
with $\twoCat$ that the cited proofs need. Where the
text uses one of them, it points here.

Results on Hinich's and Heine's enriched $\infty$-categories
\cite{hinich2020yoneda,heine2023enriched} apply directly, as these agree with
Gepner--Haugseng's \cite{macpherson2021operad,heine2023enriched}. Beyond the
comparison equivalences, which we will recall first, the results below need one
of the following comparisons.
\begin{itemize}
\item[(M1)] \emph{Gray tensor products} (\cref{subsec:models-gray}).
(Op)lax transformations, the $(\infty,2)$-categories
$\func(\A,\B)^{\mathrm{(op)lax}}$,
(op)lax arrow and slice $(\infty,2)$-categories, partially lax (co)limits and
the fibrations and straightening of
\cite{abellangagnahaugseng2024straightening,abellanhaugsengmartini2026free},
on which \cite{abellan2026bifibrations} builds, are defined through the Gray
tensor product of scaled simplicial sets \cite{gagnaharpazlanari2021gray};
Haugseng's (co)lax morphisms of adjunctions through an assumed Gray
tensor product \cite[Assumption~3.5]{haugseng2021laxmonads}. As far as we use
them, these comparisons are in the literature.
\item[(M2)] \emph{Segal presentations} (\cref{subsec:models-segal}).
Abell\'an--Gagna--Haugseng prove their results on locally full inclusions with
complete Segal $\Theta_{2}$-spaces, the universal $(\infty,2)$-categories of
Cnossen--Lenz--Linskens are built from double $\infty$-categories
\cite[\S 4.1]{cnossenlenzlinskens2025universal},
and we represent functors with large
values through complete $2$-fold Segal spaces in two universes.
\end{itemize}

\subsection{Comparison equivalences}
\label{subsec:models-comparison}

$\twoCat$ is equivalent to the localization of the category of categories
strictly enriched in quasi-categories at the Dwyer--Kan equivalences
\cite[Thm.~5.8]{haugseng2015rectification}, to the $\infty$-category of
complete Segal objects in $\Cat$ \cite[Thm.~7.18]{haugseng2015rectification} and
to that of complete $2$-fold Segal spaces
\cite[Cor.~7.21]{haugseng2015rectification}, hence
\cite{gagnaharpazlanari2022equivalence} to the $\infty$-categories underlying
the
other models, e.g.\ $\Theta_{2}$-spaces, scaled simplicial sets and
$2$-complicial sets. By Barwick--Schommer-Pries unicity
\cite[Thm.~10.1, Lemma~4.10]{barwickschommerpries2021unicity}, the
autoequivalences of $\twoCat$ form
the discrete group generated by $(-)\opcat$ and $(-)^{\mathrm{co}}$, so any two
comparison equivalences differ by one of these; the results we cite, taken
together with their duals, are invariant under them.

An equivalence of $\infty$-categories transports everything expressed through
the $\infty$-category $\twoCat$, such as mapping spaces, limits and colimits,
products and hence the internal homs $\func(\A,\B)$, and the objects
characterized by these notions, which include the gaunt
$(\infty,2)$-categories, e.g.\ $\Delta^{n}$, $\wtc$ and $\Adj$. The comparison
equivalences preserve gaunt $(\infty,2)$-categories up to $(-)\opcat$ and
$(-)^{\mathrm{co}}$
\cite[Thm.~10.1, Lemma~10.2]{barwickschommerpries2021unicity}. In particular,
an isomorphism of gaunt $2$-categories, such as
$\Adj \cong \Adj\opcat$
\cite[Rem.~4.3]{haugseng2021laxmonads}, is an equivalence in $\twoCat$. The
comparison equivalences also preserve the hom-$\infty$-categories. Indeed, for
objects $x,y$ of $\A$,
$\mapp_{\Cat}(K,\Hom_{\A}(x,y))$
is the fibre over $(x,y)$ of
$\mapp(\mathsf{C}_{K},\A) \to \A^{\simeq} \times \A^{\simeq}$,
and
$\mathsf{C}_{(-)}$,
left adjoint to
$(\A,x,y) \mapsto \Hom_{\A}(x,y)$
on $(\infty,2)$-categories under
$\mathrm{pt} \sqcup \mathrm{pt}$,
builds $\mathsf{C}_{K}$ from the gaunt
$\mathsf{C}_{\Delta^{n}}$
by colimits.

What does not transport automatically are constructions made in a model
without a characterization in $\twoCat$, such as the Gray tensor product and
the (op)lax transformations defined through the Gray tensor product (M1), and
computations with the data of a presentation, such as the levels of a Segal
object (M2). Such constructions and computations have to be compared with the
corresponding notions of $\twoCat$. Some of the cited proofs are moreover
incomplete or rest on assumptions, which we point out.

\subsection{Gray tensor products}
\label{subsec:models-gray}

Gagna--Harpaz--Lanari construct a Gray tensor product of scaled simplicial sets
that is associative \cite[Prop.~2.2]{gagnaharpazlanari2021gray} and a left
Quillen bifunctor \cite[Thm.~2.14]{gagnaharpazlanari2021gray}. This Gray
tensor product induces a monoidal structure on
$\twoCat$
that preserves colimits in each variable
\cite[Cor.~2.15]{gagnaharpazlanari2021gray}, hence is closed on both sides, and
$(\A \otimes \B)\opcat \simeq \B\opcat \otimes \A\opcat$
is evident in scaled simplicial sets
\cite[Rem.~2.4]{gagnaharpazlanari2021gray}.

Through the Gray tensor product of \cite{gagnaharpazlanari2021gray},
\cite{abellangagnahaugseng2024straightening,abellanhaugsengmartini2026free}
define lax transformations as functors out of
$\Delta^{1} \otimes \A$,
oplax transformations as functors out of
$\A \otimes \Delta^{1}$,
the $(\infty,2)$-categories
$\func(\A,\B)^{\mathrm{lax}}$
and
$\func(\A,\B)^{\mathrm{oplax}}$
through the right adjoint
$\func(\A,-)^{\mathrm{lax}}$
of
$- \otimes \A$
and the right adjoint
$\func(\A,-)^{\mathrm{oplax}}$
of
$\A \otimes -$,
the (op)lax arrow and slice $(\infty,2)$-categories, partially lax (co)limits,
and the fibrations and straightening equivalences
\cite[Thm.~3.5.4]{abellangagnahaugseng2024straightening} through which they
prove their results. The compatibility with $(-)^{\mathrm{co}}$,
$(\A \otimes \B)^{\mathrm{co}} \simeq \B^{\mathrm{co}} \otimes
\A^{\mathrm{co}}$,
is not easily accessible in scaled simplicial sets, and is assumed in
\cite[Obs.~2.2.11, (2.1)]{abellangagnahaugseng2024straightening}, pending a
comparison with \cite{campionmaehara2023gray}.

Haugseng instead extends the classical Gray tensor product of the strict
$2$-categories in $\Theta_{2}$ by colimits along Segal $\Theta_{2}$-spaces, and
assumes that the extension descends to $\twoCat$ and agrees with the classical
Gray tensor product on strict $2$-categories
\cite[Assumption~3.5]{haugseng2021laxmonads}, the last part only for gaunt
$2$-categories
\cite[footnote to Assumption~3.5]{haugseng2021laxmonads}. Maehara proves the
first two parts for $\Theta_{2}$-sets \cite{maehara2021gray}
\cite[Rem.~3.6]{haugseng2021laxmonads}.

Model-independent Gray tensor products exist. Campion--Maehara show that
Maehara's tensor product underlies a monoidal structure on $\twoCat$, closed on
both sides \cite[Thm.~3.3, Rem.~3.4]{campionmaehara2023gray}, and that it is the
unique such structure for which the inclusion
$\square \subset \twoCat$
of the Gray cubes
$(\Delta^{1})^{\otimes n}$,
with the classical Gray tensor product, refines to a strong monoidal functor
\cite[Cor.~3.5]{campionmaehara2023gray}. This characterization involves only
$\twoCat$ and the gaunt Gray cubes, so it transports along the comparison
equivalences, and this tensor product satisfies
$(\A \otimes \B)^{\mathrm{co}} \simeq \B^{\mathrm{co}} \otimes \A^{\mathrm{co}}$
\cite[Obs.~2.2.11]{abellangagnahaugseng2024straightening}. Campion constructs
Gray tensor products of $(\infty,n)$-categories \cite{campion2023gray}, and
Gepner--Heine that of $(\infty,\infty)$-categories in Gepner--Haugseng's
framework of iterated enrichment, with monoidal involutions $(-)\opcat$ and
$(-)^{\mathrm{co}}$ onto the reversed tensor product
\cite[Cor.~3.5.3, Prop.~3.5.9]{gepnerheine2026streetroberts}, together with
fibrations and Grothendieck constructions compatible with it
\cite{gepnerheine2026fibrations,gepnerheine2026colimits}.

\emph{(M1) in the literature:} Loubaton--Ruit collect the comparisons between
the Gray tensor products of the various models
\cite[\S 1.2]{loubatonruit2025squares}. The Gray tensor product of
\cite{gagnaharpazlanari2021gray} agrees with Verity's Gray tensor product of
$2$-complicial sets \cite[Cor.~2.11]{gagnaharpazlanari2021gray}. Verity's Gray
tensor product agrees with Loubaton's Gray tensor product
\cite[Rem.~1.4.19]{loubaton2025effectivity},
\cite[\S 1.2]{loubatonruit2025squares}, and Loubaton's Gray tensor product
agrees with Maehara's Gray tensor product, extended to presheaves of spaces on
$\Theta_{2}$
\cite[Constr.~2.14, Prop.~2.22]{loubatonruit2025squares}. Maehara's Gray
tensor product underlies the monoidal structure of
\cite{campionmaehara2023gray} \cite[Rem.~3.4]{campionmaehara2023gray}. These
identifications of functors
$\twoCat \times \twoCat \to \twoCat$
are unique, as the Gray tensor product has no non-trivial endomorphisms
\cite[Prop.~2.18]{loubatonruit2025squares}. So the constructions of
\cite{abellangagnahaugseng2024straightening,abellanhaugsengmartini2026free} are
characterized in $\twoCat$, and
\cite[(2.1)]{abellangagnahaugseng2024straightening} holds
\cite[Prop.~2.19]{loubatonruit2025squares}.

Haugseng extends the classical Gray tensor product on $\Theta_{2}$ in the same
way as Maehara, so \cite[Assumption~3.5(1), (2)]{haugseng2021laxmonads} hold
\cite[Constr.~2.14, Thm.~2.15]{loubatonruit2025squares}. Part (3) of the
assumption holds for the Gray tensor products of finitely many objects of
$\Theta_{2}$, e.g.\ the Gray cubes \cite[Cor.~7.11]{maehara2021gray}
\cite[Thm.~2.16]{loubatonruit2025squares}. Haugseng applies (3) beyond these
Gray tensor products only to identify Zaganidis's $2$-categories with the Gray
tensor products of
$\Adj$ and of the walking monad with the objects of $\Theta_{2}$
\cite[Rem.~4.12, before Thm.~5.6]{haugseng2021laxmonads}, for his monadicity
results \cite[Thm.~5.6, Cor.~5.8]{haugseng2021laxmonads}, which we do not use.

\begin{prop}[tensors, cotensors and $(\infty,2)$-(co)limits]
\label{prop:models-weighted-limits}
Tensors and cotensors by a small $\infty$-category $J$ are the weighted
colimits and limits of \cite[Def.~5.2.1]{abellanhaugsengmartini2026free} for
the weight $J$ on $\mathrm{pt}$, and $(\infty,2)$-colimits and
$(\infty,2)$-limits of functors from small $\infty$-categories are the weighted
colimits and limits for the constant weight $\mathrm{pt}$
\cite[Ex.~5.2.3, Ex.~5.2.5]{abellanhaugsengmartini2026free}.
\begin{enumerate}
\item $\Cat$ has tensors
$J \odot B \simeq J \times B$
and cotensors
$B^{J} \simeq \func(J,B)$
by small $\infty$-categories $J$, and small $(\infty,2)$-limits and
$(\infty,2)$-colimits
\cite[Cor.~5.2.10, Def.~5.2.11, Cor.~5.7.5]{abellanhaugsengmartini2026free}.
\item Let $K$ and $\E$ be $(\infty,2)$-categories. If $\E$ has tensors by small
$\infty$-categories and small $(\infty,2)$-colimits, then $\func(K,\E)$ has
tensors by small $\infty$-categories and small $(\infty,2)$-colimits, computed
pointwise and preserved by $f^{\natural}$ for every functor
$f\colon K' \to K$.
If $\E$ has cotensors by small $\infty$-categories and small
$(\infty,2)$-limits, then $\func(K,\E)$ has cotensors by small
$\infty$-categories and small $(\infty,2)$-limits, computed pointwise and
preserved by $f^{\natural}$ for every functor
$f\colon K' \to K$
\cite[Prop.~5.2.6, Cor.~5.4.3, Obs.~5.4.4,
Cor.~5.7.5]{abellanhaugsengmartini2026free}.
\end{enumerate}
\end{prop}

\begin{prop}[functorial Yoneda lemma]
\label{prop:models-yoneda}
For a small $(\infty,2)$-category $\A$, the functor
$\func(\A\opcat,\Cat) \to \func(\A\opcat,\Cat)$
sending $F$ to
$x \mapsto \Hom_{\func(\A\opcat,\Cat)}(\Hom_{\A}(-,x),F)$
is equivalent to the identity
\cite[Cor.~5.8.5]{abellanhaugsengmartini2026free}.
\end{prop}

\begin{prop}[lax and strong transformations]
\label{prop:models-lax-transformations}
Let $\A$, $\B$ and $\C$ be $(\infty,2)$-categories.
\begin{enumerate}
\item The functor
$\func(\A,\B) \to \func(\A,\B)^{\mathrm{(op)lax}}$
induced by the natural functors from Gray tensor products to cartesian
products exhibits $\func(\A,\B)$ as the wide locally full
sub-$(\infty,2)$-category of
$\func(\A,\B)^{\mathrm{(op)lax}}$
on the strong (op)lax transformations
\cite[Cor.~2.7.12]{abellangagnahaugseng2024straightening}.
\item Let
$F\colon \A \to \B$
be essentially surjective. Restriction
$\func(\B,\C) \to \func(\A,\C)$
is conservative on $1$-morphisms
\cite[Lemma~3.3.8]{abellanhaugsengmartini2026free}, and restriction
$\func(\B,\C)^{\mathrm{(op)lax}} \to \func(\A,\C)^{\mathrm{(op)lax}}$
is conservative on $2$-morphisms
\cite[Prop.~4.1.7(iii)]{abellanhaugsengmartini2026free}.
\end{enumerate}
\end{prop}

\begin{rmk}[the mate lemma and pointwise adjunctions]
\label{rmk:models-mates}
\Cref{lem:mates}, whose statement on objects is \cref{thm:adj-lifting}(1), is
\cite[Thm.~5.1]{abellan2026bifibrations}, which says that $\Adj$ corepresents
the functor taking $\E$ to the locally full sub-$(\infty,2)$-category of
$\func(\Delta^{1},\E)$
on the left adjoints and the right Beck--Chevalley squares
(\cref{rmk:mates-2cat}). \Cref{lem:pointwise-adjunction}(1), which we deduce
from \cref{lem:mates}(1), is also
\cite[Cor.~4.2.12]{abellangagnahaugseng2024straightening}.
Abell\'an builds on
\cite{abellangagnahaugseng2024straightening,abellanhaugsengmartini2026free},
and Abell\'an's left adjoints are those of
\cite[Def.~4.1.1]{abellangagnahaugseng2024straightening}, the $1$-morphisms
admitting a right adjoint, a unit, a counit and the triangle identities, i.e.\
the points of $\adjsp{1}(\E)$.
\end{rmk}

\begin{prop}[Haugseng]
\label{prop:models-haugseng-adjunctions}
Let $\E$ be an $(\infty,2)$-category, and let
$\func(\Adj,\E)^{\mathrm{lax}}$
and
$\func(\Adj,\E)^{\mathrm{colax}}$
be the $(\infty,2)$-categories of adjunctions in $\E$ with lax, resp.\ colax,
morphisms \cite[Def.~4.2]{haugseng2021laxmonads}.
\begin{enumerate}
\item $\rho^{\natural}$, resp.\ $\ell^{\natural}$, is an equivalence from
$\func(\Adj,\E)^{\mathrm{lax}}$,
resp.\
$\func(\Adj,\E)^{\mathrm{colax}}$,
onto the full sub-$(\infty,2)$-category of
$\func(\Delta^{1},\E)$
on the right, resp.\ left, adjoints \cite[Cor.~4.8]{haugseng2021laxmonads}.
\item Passing to the other adjoints and taking mates gives functors to
$(\infty,2)$-categories of lax squares \cite[Cor.~4.9]{haugseng2021laxmonads}.
That is, the left adjoint part of a morphism of
$\func(\Adj,\E)^{\mathrm{lax}}$
whose right adjoint part is the commutative square $\psi$ is the left mate of
$\psi$, and the right adjoint part of a morphism of
$\func(\Adj,\E)^{\mathrm{colax}}$
whose left adjoint part is the commutative square $\varphi$ is the right mate
of $\varphi$.
\end{enumerate}
\end{prop}

Haugseng proves (1) and (2) with Riehl--Verity's theorem for
$\func(Z,\E)^{\mathrm{colax}}$,
for every $(\infty,2)$-category $Z$ \cite[Thm.~4.4]{haugseng2021laxmonads},
i.e.\ \cref{thm:adj-lifting}(1) for it, and with his description of its
adjunctions \cite[Thm.~4.6]{haugseng2021laxmonads}. The proof of
\cite[Thm.~4.6]{haugseng2021laxmonads} is incomplete; its statement is
\cite[Cor.~4.2.10, Rem.~4.2.11]{abellangagnahaugseng2024straightening}.

\begin{prop}[restricting to locally full subfunctors]
\label{prop:models-restriction}
Let
$F\colon \A \to \widehat{\twoCat}$
be a functor, and for every object $a$ of $\A$ let
$F'(a) \subset F(a)$
be a locally full sub-$(\infty,2)$-category (\cref{lem:locally-full-sub}), such
that $F(g)$ carries $F'(a)$ into $F'(a')$ for every $1$-morphism
$g\colon a \to a'$,
and the components of $F(\alpha)$ at the objects of $F'(a)$ lie in $F'(a')$ for
every $2$-morphism
$\alpha\colon g \Rightarrow g'$.
Then the $F'(a)$ form a functor
$F'\colon \A \to \widehat{\twoCat}$
with a natural transformation
$F' \Rightarrow F$
whose components are the inclusions.
\end{prop}

\begin{proof}
Let
$\mathcal{L} \subset \func(\Delta^{1},\widehat{\twoCat})$
be the full sub-$(\infty,2)$-category on the locally full inclusions, and
$\mathrm{ev}_{0},\mathrm{ev}_{1}\colon \mathcal{L} \to \widehat{\twoCat}$
the evaluations. For locally full inclusions
$j\colon \D' \to \D$
and
$k\colon \E' \to \E$,
\eqref{eq:prelim-end} identifies
$\Hom_{\mathcal{L}}(j,k)$
with the pullback of
$k_{\natural}\colon \ucat\func(\D',\E') \to \ucat\func(\D',\E)$
along
$j^{\natural}\colon \ucat\func(\D,\E) \to \ucat\func(\D',\E)$.
By \cref{lem:fun-locally-full}, and as $\ucat$ preserves monomorphisms,
$k_{\natural}$ is the inclusion of the subcategory \cite[\S 1.2.11]{htt} on the
functors sending the objects and $1$-morphisms of $\D'$ into $\E'$ and the
transformations whose components lie in $\E'$. So
$\mathrm{ev}_{1}\colon \Hom_{\mathcal{L}}(j,k) \to \ucat\func(\D,\E)$
is the inclusion of the subcategory on the functors carrying $\D'$ into $\E'$
and the transformations whose components at the objects of $\D'$ lie in $\E'$.

The pullback
$\A \times_{\widehat{\twoCat}} \mathcal{L}$
of $F$ and $\mathrm{ev}_{1}$ has as hom-$\infty$-categories the pullbacks of
the hom-$\infty$-categories of $\A$ and $\mathcal{L}$ over the
hom-$\infty$-categories of
$\widehat{\twoCat}$, as
$\mapp(\mathsf{C}_{K},-)$
preserves limits. For an object $a$ of $\A$ let
$j_{a}\colon F'(a) \to F(a)$
be the inclusion, and let
$\A' \subset \A \times_{\widehat{\twoCat}} \mathcal{L}$
be the full sub-$(\infty,2)$-category on the objects equivalent to some
$(a,j_{a})$
(\cref{lem:locally-full-sub}). The projection
$p\colon \A' \to \A$
is an equivalence \cite[Cor.~5.3.8]{gepnerhaugseng2015enriched}. Indeed, $p$
is fully faithful, as
$\Hom_{\A}(a,b) \to \ucat\func(F(a),F(b))$
sends objects and morphisms into the subcategory
$\Hom_{\mathcal{L}}(j_{a},j_{b})$
by the hypotheses, hence factors through
$\Hom_{\mathcal{L}}(j_{a},j_{b})$,
so that the projection from the pullback
$\Hom_{\A'}((a,j_{a}),(b,j_{b}))$
to
$\Hom_{\A}(a,b)$
is an equivalence.

The map
$\A'^{\simeq} \to \A^{\simeq}$
is an equivalence as well. The fibre of
$\A'^{\simeq} \to \A^{\simeq}$
over $a$ is a union of components of the fibre of
$\mathcal{L}^{\simeq} \to \widehat{\twoCat}^{\simeq}$
over $F(a)$, the space of locally full inclusions into $F(a)$, whose components
are contractible and determined by the images (\cref{lem:locally-full-sub}). An
equivalence from
$(b,j_{b})$
to $(a,k)$ consists of an equivalence
$g\colon b \to a$
of $\A$ and an equivalence from $F(g)j_{b}$ to $k$ over $F(a)$. As $F(g)$
carries $F'(b)$ into $F'(a)$ and $F(g^{-1})$ carries $F'(a)$ into $F'(b)$, the
inclusion $k$ then has the same image as $j_{a}$. So the fibre of
$\A'^{\simeq} \to \A^{\simeq}$
over $a$ is the component of $j_{a}$.

Let $s$ be an inverse of $p$, and $\tau$ the composite of $s$ with
$\A' \to \A \times_{\widehat{\twoCat}} \mathcal{L} \to \mathcal{L} \subset
\func(\Delta^{1},\widehat{\twoCat})$,
a natural transformation from
$F' := \mathrm{ev}_{0}\tau$
to
$\mathrm{ev}_{1}\tau \simeq Fps \simeq F$,
whose component at $a$ is $\tau(a) \simeq j_{a}$. This needs (M1) only through
\eqref{eq:prelim-end}.
\end{proof}

\begin{prop}[passing to right adjoints, Abell\'an--Gagna--Haugseng]
\label{prop:models-right-adjoints}
Let $\A$ and $\E$ be $(\infty,2)$-categories, and let
$F\colon \A \to \E$
be a functor that sends every $1$-morphism of $\A$ to a left adjoint in $\E$.
\begin{enumerate}
\item There is a functor
$F^{R}\colon \A^{\mathrm{coop}} \to \E$
that sends an object $a$ to $F(a)$, a $1$-morphism $g$ to a right adjoint of
$F(g)$, and a $2$-morphism $\alpha$ to the conjugate of $F(\alpha)$. For a
functor
$G\colon \A' \to \A$,
$(FG)^{R} \simeq F^{R}G^{\mathrm{coop}}$.
\item Let
$H\colon \Delta^{1} \times \A \to \E$
be a functor that sends every $1$-morphism to a left adjoint in $\E$. Then
$H^{R}\colon (\Delta^{1})\opcat \times \A^{\mathrm{coop}} \to \E$
is a natural transformation from the functor
$(H|_{\{1\} \times \A})^{R}$
to the functor
$(H|_{\{0\} \times \A})^{R}$.
The component of this natural transformation at an object $a$ is a right
adjoint of the component of $H$ at $a$, and the naturality square at a
$1$-morphism $g$ is obtained from the naturality square of $H$ at $g$ by
passing to right adjoints.
\end{enumerate}
\end{prop}

\begin{proof}
(1) Let
$\E^{\mathrm{ladj}} \subset \E$
be the locally full sub-$(\infty,2)$-category on all objects and the left
adjoints, and let
$\E^{\mathrm{radj}} \subset \E$
be the locally full sub-$(\infty,2)$-category on all objects and the right
adjoints (\cref{lem:locally-full-sub}). Taking mates is an
equivalence
$(\E^{\mathrm{ladj}})^{\mathrm{coop}} \simeq \E^{\mathrm{radj}}$
that fixes the objects, sends a left adjoint to a right adjoint of it, and
sends a $2$-morphism to its conjugate
\cite[Thm.~4.3.6, Cor.~4.3.7]{abellangagnahaugseng2024straightening}. The
functor $F$ factors through $\E^{\mathrm{ladj}}$
(\cref{lem:locally-full-sub}). Let $F^{R}$ be the composite of
$F^{\mathrm{coop}}\colon \A^{\mathrm{coop}} \to
(\E^{\mathrm{ladj}})^{\mathrm{coop}}$
with this equivalence and the inclusion of $\E^{\mathrm{radj}}$. Then
$(FG)^{R} \simeq F^{R}G^{\mathrm{coop}}$
by construction. This is the functor of
\cite[Thm.~4.3.9]{abellangagnahaugseng2024straightening}.

(2) As
$(\Delta^{1} \times \A)^{\mathrm{coop}} \simeq (\Delta^{1})\opcat \times
\A^{\mathrm{coop}}$,
$H^{R}$ is a natural transformation from its restriction to
$\{1\} \times \A^{\mathrm{coop}}$
to its restriction to
$\{0\} \times \A^{\mathrm{coop}}$,
and these restrictions are
$(H|_{\{1\} \times \A})^{R}$
and
$(H|_{\{0\} \times \A})^{R}$
by (1). The component at $a$ is the image of the $1$-morphism
$(0 \to 1,\mathrm{id}_{a})$
of
$\Delta^{1} \times \A$,
hence a right adjoint of the component of $H$ at $a$. The naturality square
of $H$ at $g$ is the image under $H$ of an invertible $2$-morphism of
$\Delta^{1} \times \A$,
and $H^{R}$ sends this $2$-morphism to the conjugate of its image under $H$.
\end{proof}

\subsection{Segal presentations}
\label{subsec:models-segal}

Under the equivalence of $\twoCat$ with complete Segal objects in $\Cat$
\cite[Thm.~7.18]{haugseng2015rectification}, a categorical algebra with space of
objects $S$ goes to the left Kan extension of its underlying functor
$\Delta_{S}\opcat \to \Cat$
along
$\Delta_{S}\opcat \to \Delta\opcat$
\cite[Thm.~7.5]{haugseng2015rectification}. Its value at $[n]$ is the colimit
over $S^{\times(n+1)}$ of the products of hom-$\infty$-categories
\cite[proof of Prop.~7.9]{haugseng2015rectification}, and a colimit in $\Cat$
indexed by a space is the total $\infty$-category of the unstraightening, whose
fibres are the values \cite[Cor.~3.3.4.3]{htt}. So the comparison carries
$\Hom_{\A}(x,y)$
to the fibre of
$X_{1} \to X_{0} \times X_{0}$
over $(x,y)$, and composition to
$X_{1} \times_{X_{0}} X_{1} \simeq X_{2} \to X_{1}$;
for complete $2$-fold Segal spaces \cite[Cor.~7.21]{haugseng2015rectification},
apply this levelwise.

\begin{prop}[representability with large values]
\label{prop:models-large-representable}
In a larger universe, let $\Phi$ be a functor from $\twoCat\opcat$ to large
spaces that takes colimits to limits. Then
$\Phi \simeq \mapp(-,X)$
for a large $(\infty,2)$-category $X$.
\end{prop}

\begin{proof}
Let $S$ be the small set of morphisms of presheaves of spaces on
$\Delta \times \Delta$
whose local objects are the complete $2$-fold Segal spaces. The
$\infty$-category of these local presheaves is equivalent to $\twoCat$
\cite[Cor.~7.21]{haugseng2015rectification}, and, in the larger universe, the
$\infty$-category of the presheaves of large spaces on
$\Delta \times \Delta$
that are local for $S$ is equivalent to $\widehat{\twoCat}$, compatibly with
the inclusion
$\twoCat \subset \widehat{\twoCat}$.
Let $L$ be the left adjoint of the inclusion of the presheaves of spaces that
are local for $S$, regarded as a functor to $\twoCat$. Let $X$ be the presheaf
of large spaces on
$\Delta \times \Delta$
given by $\Phi$ on the images under $L$ of the representable presheaves. The
functors
$\Phi(L-)$
and
$\mapp(-,X)$
on presheaves of spaces take colimits to limits and agree on the representable
presheaves, so
$\Phi(L-) \simeq \mapp(-,X)$
\cite[Thm.~5.1.5.6]{htt}. As $L$ inverts $S$, the presheaf $X$ is local for
$S$, so $X$ corresponds to a large $(\infty,2)$-category, and
$\mapp(K,X) \simeq \Phi(LK) \simeq \Phi(K)$
for
$K \in \twoCat$.
\end{proof}

\begin{rmk}[locally full inclusions]
\label{rmk:models-locally-full}
Locally fully faithful functors and locally full inclusions, in the second form
of \cref{def:locally-full}, are defined in
\cite[Def.~2.5.3]{abellangagnahaugseng2024straightening}, and the two forms
agree by \cite[Obs.~2.5.4, Prop.~2.5.16]{abellangagnahaugseng2024straightening}.
Monomorphisms can be tested on $\wtc$ alone
\cite[Prop.~2.5.16]{abellangagnahaugseng2024straightening}, and
$\Delta^{0}$, $\Delta^{1}$ and $\wtc$ detect equivalences by the case $n = -2$
of \cite[Thm.~5.3.7(3)]{liumazelgeereutterstroppelwedrich2024soergel}.
That $G$ is locally fully faithful if and only if \eqref{eq:lff-square} is a
pullback is
\cite[Def.~2.5.5, Obs.~2.5.8]{abellangagnahaugseng2024straightening}.
The last assertion of \cref{lem:locally-full-sub} is
\cite[Cor.~2.5.15]{abellangagnahaugseng2024straightening},
as a functor of $\infty$-categories into $\ucat\B$ factors through the
subcategory $\ucat\A$ if and only if it sends objects into $O$ and morphisms
into $M$. The first assertion of \cref{lem:fun-locally-full} is
\cite[Cor.~2.7.14]{abellangagnahaugseng2024straightening}.

Abell\'an--Gagna--Haugseng use the existence in \cref{lem:locally-full-sub}
without comment, e.g.\ in
\cite[Thm.~3.5.4]{abellangagnahaugseng2024straightening}, and state neither
the uniqueness in \cref{lem:locally-full-sub} nor the images in
\cref{lem:locally-full-pullback} and \cref{lem:fun-locally-full}. We now prove
the existence, the uniqueness and the images.
\end{rmk}

\begin{proof}[Proof of \cref{lem:locally-full-sub}]
Let
$S \subset \ucat\B$
be the subcategory on the objects in $O$ and the morphisms in $M$
\cite[\S 1.2.11]{htt}. As $M$ is closed under equivalence in
$\func(\Delta^{1},\B)$
and contains the identities, $M$ contains the equivalences between objects of
$O$, so
$S^{\simeq} \to \B^{\simeq}$
is the inclusion of the components of $O$. Factor the composite of
$S \subset \ucat\B$
and the counit
$\ucat\B \to \B$
into a functor
$p\colon S \to \A$
surjective on objects and $1$-morphisms, followed by a locally fully faithful
functor
$G\colon \A \to \B$
\cite[Ex.~5.3.2, Thm.~5.3.7(1)]{liumazelgeereutterstroppelwedrich2024soergel}.

For objects $s,s'$ of $S$, let
\begin{equation*}
\mapp_{S}(s,s') \xrightarrow{\ a\ } \Hom_{\A}(ps,ps') \xrightarrow{\ b\ }
\Hom_{\B}(s,s')
\end{equation*}
be the functors induced by $p$ and by $G$. The composite $b \circ a$ has image
the $1$-morphisms in $M$. The functor $a$ is surjective on objects, and the
functor $b$ is fully faithful. So $b$ is the inclusion of the full subcategory
on the $1$-morphisms in $M$, and $a$ induces an equivalence
\begin{equation*}
\mapp_{S}(s,s') \simeq \mapp_{\ucat\A}(ps,ps') \ .
\end{equation*}
Hence
$\ucat p\colon S \to \ucat\A$
is fully faithful, and an equivalence, as $p$ is surjective on objects. So
$\A^{\simeq} \simeq S^{\simeq} \to \B^{\simeq}$
is the inclusion of the components of $O$, and $G$ is a locally full inclusion
as claimed.

Let
$G\colon \A \to \B$
and
$G'\colon \A' \to \B$
be two such locally full inclusions. As $G$ sends the objects of $\A$ into $O$
and its $1$-morphisms into $M$, the last assertion for $G'$
(\cref{rmk:models-locally-full}) makes the fibre of
$G'_{\natural}\colon \mapp(\A,\A') \to \mapp(\A,\B)$
over $G$ contractible, and by the dual of \cite[Lemma~5.5.5.12]{htt} this
fibre is
$\mapp_{\twoCat_{/\B}}(G,G')$.
So the full subcategory of
$\twoCat_{/\B}$
on such $G$ is non-empty with contractible mapping spaces, hence contractible,
and so is its core.
\end{proof}

\begin{proof}[Proof of \cref{lem:locally-full-pullback}]
Locally full inclusions are the functors right orthogonal to
$\bwtc \to \wtc$
and
$\mathrm{pt} \sqcup \mathrm{pt} \to \mathrm{pt}$
\cite[Obs.~2.5.8]{abellangagnahaugseng2024straightening}, hence closed under
composition and under limits in
$\func(\Delta^{1},\twoCat)$
\cite[Prop.~5.2.8.6(3), (8)]{htt}. The images in (1) and (2) follow from the
last assertion of \cref{lem:locally-full-sub} for
$K = \Delta^{0}, \Delta^{1}$,
as
$\mapp(K,-)$
preserves limits.
\end{proof}

\begin{proof}[Proof of \cref{lem:fun-locally-full}]
For an $(\infty,2)$-category $J$,
$\mapp(J,\func(K,-)) \simeq \mapp(J \times K,-)$,
so, by the last assertion of \cref{lem:locally-full-sub},
$\mapp(J,G_{\natural})$
is the inclusion of the components of the functors
$J \times K \to \B$
sending the objects into $O$ and the $1$-morphisms into $M$. As every
$1$-morphism $(a,b)$ of $J \times K$ is equivalent to
$(a,\mathrm{id})(\mathrm{id},b)$,
and $M$ is closed under composition and equivalence, a functor
$J \times K \to \B$
sends the $1$-morphisms into $M$ if it sends the $(a,\mathrm{id})$ and the
$(\mathrm{id},b)$ into $M$. For
$J = \Delta^{0}, \Delta^{1}$,
this gives the asserted image. The same computation gives the first assertion
without the lax transformations through which
\cite[Cor.~2.7.14]{abellangagnahaugseng2024straightening} is proved. Indeed,
it shows that every
$\mapp(J,G_{\natural})$
is a monomorphism, and, as $\wtc$ and $\bwtc$ have the same objects and
$1$-morphisms, that \eqref{eq:lff-square} is a pullback for $G_{\natural}$.
\end{proof}

Abell\'an--Gagna--Haugseng prove
\cite[Cor.~2.5.15, Prop.~2.5.16]{abellangagnahaugseng2024straightening} with
the presentation of $\twoCat$ by complete Segal $\Theta_{2}$-spaces
\cite[Obs.~2.1.13]{abellangagnahaugseng2024straightening}, e.g.\ the former
with the Yoneda and Segal colimits in
$\func(\Theta_{2}\opcat,\Spc)$,
as for \cite[Cor.~2.5.14]{abellangagnahaugseng2024straightening}.
These statements are expressed through the $\infty$-category $\twoCat$ and the
hom-$\infty$-categories of $(\infty,2)$-categories, so the comparison
equivalences carry them to $\twoCat$, and they need no further comparison.
Model-independent proofs of
\cite[Obs.~2.5.8, Cor.~2.5.15]{abellangagnahaugseng2024straightening} follow
from \cite[Thm.~5.3.7]{liumazelgeereutterstroppelwedrich2024soergel}
\cite[Rem.~2.5.9]{abellangagnahaugseng2024straightening}, constructed for
Gepner--Haugseng's $(\infty,2)$-categories
\cite[Def.~5.1.1]{liumazelgeereutterstroppelwedrich2024soergel}.

The results of Cnossen--Lenz--Linskens use more of the presentation. They build
the universal $(\infty,2)$-categories as horizontal fragments of double
$\infty$-categories, i.e.\ of complete Segal objects in complete Segal spaces,
given by spaces of maps out of
$\mathrm{Tw}[m] \times \mathrm{Tw}[n]$
\cite[Def.~4.1, Def.~4.5, Constr.~4.12]{cnossenlenzlinskens2025universal}, and
compute their hom-$\infty$-categories
\cite[Rem.~4.11]{cnossenlenzlinskens2025universal} and adjunctions
\cite[proof of Prop.~4.14]{cnossenlenzlinskens2025universal} with the squares
of the double $\infty$-category. They identify this double $\infty$-category
with that of lax squares in its horizontal fragment
\cite[proof of Prop.~4.17]{cnossenlenzlinskens2025universal}, defined through
the Gray tensor product of \cite{gagnaharpazlanari2021gray}
\cite[Def.~4.15, \S 6]{cnossenlenzlinskens2025universal}, and pass to symmetric
monoidal structures by Nuiten's straightening for $2$-cocartesian fibrations
\cite[Prop.~5.3]{cnossenlenzlinskens2025universal}.

The comparison also identifies the hom-$\infty$-categories,
composition and adjunctions of the horizontal fragments of \cite[\S
4.1]{cnossenlenzlinskens2025universal} with the corresponding notions of
$\twoCat$. Indeed, these horizontal fragments are complete $2$-fold Segal spaces
\cite[Def.~4.3, Def.~4.5]{cnossenlenzlinskens2025universal}. So by the above,
applied levelwise, their hom-$\infty$-categories and composition, which
Cnossen--Lenz--Linskens compute in the double $\infty$-category
\cite[Rem.~4.11]{cnossenlenzlinskens2025universal}, are those of their images
in $\twoCat$, and so are their adjunctions, which they exhibit by units and
counits \cite[proof of Prop.~4.14]{cnossenlenzlinskens2025universal}, by
\cref{thm:adj-lifting}(1).

\begin{thm}[Cnossen--Lenz--Linskens]
\label{thm:models-cll}
Let $(\C,\sal,\kilib)$ be a geometric setup, and let $E$ be
the class of composites of morphisms of $\sal$ and $\kilib$.
\begin{enumerate}
\item There is a universal $(\sal,\kilib)$-biadjointable functor
$u\colon \C\opcat \to \mathbb{B}_{\sal,\kilib}(\C)$
\cite[Def.~2.9, Thm.~2.10]{cnossenlenzlinskens2025universal}.
\item If $\sal$ and $\kilib$ are left cancellable and $(\sal,\kilib)$ is a
suitable decomposition (\cref{def:6ff-suitable}), as in
\cite[Conv.~3.1]{cnossenlenzlinskens2025universal}, then the underlying
$\infty$-category of
$\mathbb{B}_{\sal,\kilib}(\C)$
is equivalent to the $\infty$-category
$\mathrm{Corr}(\C,E)$
of correspondences \cite[Def./Prop.~3.2]{scholze2025sixfunctors}, by an
equivalence under which the underlying functor of
$u$ corresponds to the inclusion of
$\C\opcat$
\cite[\S 1, Constr.~4.12, Thm.~4.20,
Lemma~4.13]{cnossenlenzlinskens2025universal}.
For
$i\colon X \to M$
in $\sal$ and
$p\colon M \to Z$
in $\kilib$, the correspondence
$X \xleftarrow{=} X \xrightarrow{i} M$
is left adjoint to $u(i)$ and the correspondence
$M \xleftarrow{=} M \xrightarrow{p} Z$
is right adjoint to $u(p)$
\cite[proof of Prop.~4.14]{cnossenlenzlinskens2025universal}.
\item If moreover $\C$ has finite products, so that $\sal$ and $\kilib$ are
closed under products and products of pullback squares are pullback squares,
then
$\mathbb{B}_{\sal,\kilib}(\C)$
has a symmetric monoidal structure
$\mathbb{B}_{\sal,\kilib}(\C)^{\otimes}$
for which $u$ refines to a symmetric monoidal functor
$(\C^{\times})\opcat \to \mathbb{B}_{\sal,\kilib}(\C)^{\otimes}$,
and restriction along this symmetric monoidal functor is a locally full
inclusion of the $(\infty,2)$-categories of lax symmetric monoidal functors
\cite[Def.~5.12]{cnossenlenzlinskens2025universal} to a
symmetric monoidal $(\infty,2)$-category, with image the lax symmetric monoidal
$(\sal,\kilib)$-biadjointable functors and the transformations whose underlying
transformations are $(\sal,\kilib)$-biadjointable
\cite[Thm.~5.14]{cnossenlenzlinskens2025universal}.
\end{enumerate}
\end{thm}

Cnossen--Lenz--Linskens work model-independently except for the construction of
the universal $(\infty,2)$-categories as horizontal fragments
\cite[\S 4]{cnossenlenzlinskens2025universal}. (2) and (3) rest on it, so they
need the comparison above and, through
\cite[Prop.~4.17]{cnossenlenzlinskens2025universal}, (M1); (3) also rests on
Nuiten's straightening \cite[Prop.~5.3]{cnossenlenzlinskens2025universal},
constructed for Segal presentations. Their proof of (1) takes
\cref{lem:mates}(1) \cite[Thm.~2.11]{cnossenlenzlinskens2025universal} from
Elmanto--Haugseng \cite[Cor.~2.1.7]{elmantohaugseng2023bispans}, who use
Riehl--Verity's theorem, proved in categories strictly enriched in
quasi-categories. With \cref{lem:mates}(1) taken from
\cite[Thm.~5.1]{abellan2026bifibrations} instead, (1) and the functoriality of
$\mathbb{B}_{\sal,\kilib}(\C)$
in $(\C,\sal,\kilib)$ \cite[Cor.~2.14]{cnossenlenzlinskens2025universal},
deduced from it, need only (M1). Their other input from Elmanto--Haugseng, the
description of adjoints of natural transformations
\cite[Prop.~2.1.5]{elmantohaugseng2023bispans} in
\cite[Prop.~2.12(3)]{cnossenlenzlinskens2025universal}, rests on
\cite[Thm.~4.6]{haugseng2021laxmonads}, whose proof is incomplete. The case
of \cite[Prop.~2.1.5]{elmantohaugseng2023bispans} that
Cnossen--Lenz--Linskens use is
\cite[Cor.~4.2.12(2)]{abellangagnahaugseng2024straightening}, which needs
only (M1).